\documentclass[11pt,a4paper,reqno]{amsart}
\usepackage[utf8]{inputenc}
\usepackage[T1]{fontenc}
\usepackage{lmodern,amssymb,booktabs,microtype,array}
\usepackage{tikz}
\usetikzlibrary{arrows.meta}
\usepackage[hmargin=24mm,top=30mm,bottom=30mm]{geometry}
\usepackage[hidelinks,bookmarksdepth=1,bookmarksopen,bookmarksopenlevel=0]{hyperref}
\newcommand{\doilink}[1]{\url{https://doi.org/#1}}
\makeatletter
\renewcommand{\@settitle}{\begin{center}\LARGE\bfseries\@title\par\end{center}}
\renewcommand{\@setauthors}{%
  \begin{center}
  \vspace{1.2em}{\large\authors\par}\medskip
  \small Université de Lorraine, CNRS, Institut Élie Cartan de Lorraine,\\
  F-54000 Nancy, France\par\smallskip
  \href{mailto:aurelien.deya@univ-lorraine.fr}{\texttt{aurelien.deya@univ-lorraine.fr}}
  \end{center}\vspace{1.5em}}
\makeatother
\newcommand{\tableheading}[2]{%
 \parbox{\linewidth}{\centering\small\refstepcounter{table}\label{tab:#1}%
 \textbf{Table~\thetable.}\enspace #2}\par\nobreak\smallskip}

\hypersetup{pdftitle={Cubic NLS on the circle with white-noise initial data: a strong solution},
 pdfauthor={Aurélien Deya},pdflang={en},pdfsubject={Global Galerkin dynamics for the renormalized defocusing cubic Schrödinger equation}}
\theoremstyle{plain}
\newtheorem{theoreme}{Theorem}[section]
\newtheorem{proposition}[theoreme]{Proposition}
\newtheorem{lemme}[theoreme]{Lemma}
\newtheorem{corollaire}[theoreme]{Corollary}
\newtheorem*{maintheorem}{Main Theorem}
\theoremstyle{definition}
\newtheorem{definition}[theoreme]{Definition}
\theoremstyle{remark}
\newtheorem{remarque}[theoreme]{Remark}

\makeatletter
\providecommand*\@dotsep{4.5}
\newlength{\tocgrind}
\newlength{\tocnumw}
\newcommand*\tocnum[1]{\hb@xt@\@tempdima{#1\hfil}}
\def\toclevel@groupe{-1}\def\toclevel@part{0}
\renewcommand*\l@part{\@dottedtocline{0}{\tocgrind}{\tocnumw}}
\newcommand*\l@groupe[2]{\addpenalty{-\@highpenalty}\addvspace{5pt plus 1pt}%
 \begingroup\parindent\z@\leftskip\tocgrind\rightskip\@tocrmarg\parfillskip-\rightskip\@tempdima\tocgrind\interlinepenalty\@M
 \leavevmode\bfseries\hskip-\leftskip #1\nobreak\hfill\nobreak\hb@xt@\@pnumwidth{\hss #2}\par\endgroup\nobreak\vskip 1pt\relax}
\def\toclevel@ivgroup{0}
\newcommand*\l@ivgroup[2]{\par\addvspace{2.7pt}\noindent
  \hspace*{\tocgrind}{\itshape #1}\par\nobreak\vspace{1pt}}
\newcommand{\ivlevels}{\def\toclevel@part{1}\def\toclevel@section{2}\def\toclevel@subsection{3}%
 \hypersetup{bookmarksdepth=2}}
\makeatother
\newcommand{\schema}[3]{\par\addvspace{9pt plus 2pt}\noindent
 \begin{minipage}{\linewidth}\centering #2\par\vspace{5pt}
 \begin{minipage}{.92\linewidth}\small\refstepcounter{figure}\label{fig:#1}%
 \textbf{Figure~\thefigure.}\enspace #3\end{minipage}\end{minipage}\par\addvspace{9pt plus 2pt}}
\newcommand{\titrecourant}{CUBIC NLS WITH WHITE-NOISE INITIAL DATA}
\newcommand{\partid}{}

\renewcommand{\theequation}{\mbox{\partid.\arabic{equation}}}

\makeatletter
\newcommand{\partanchor}[2]{\begingroup\def\@currentlabel{#2}\label{part:#1}\endgroup}
\makeatother
\newcommand{\partref}[1]{\texorpdfstring{\ref{part:#1}}{#1}}
\newcommand{\groupbookmark}{}
\newcommand{\ivbookmark}{}
\newcommand{\groupetoc}[2]{%
  \renewcommand{\groupbookmark}{\phantomsection\partanchor{#1}{#1}%
    \addcontentsline{toc}{groupe}{\protect\tocnum{#1}#2}}}
\newcommand{\ivheading}[1]{%
  \renewcommand{\ivbookmark}{\phantomsection\addcontentsline{toc}{ivgroup}{#1}}}
\newcommand{\debutpartie}[3]{\par
 \ifdim\pagetotal>1pt\addvspace{23pt plus 3pt}\else\thispagestyle{plain}\fi
 \renewcommand{\partid}{#1}\setcounter{section}{0}\setcounter{equation}{0}%
 \begingroup\centering\interlinepenalty=10000
   \normalfont\scshape\noindent
   \groupbookmark\ivbookmark
   \phantomsection\ifnum#3=1 \partanchor{#1}{#1}\addcontentsline{toc}{part}{\protect\tocnum{#1}#2}\fi
   \markboth{PART #1}{\titrecourant}Part #1\par\nobreak\smallskip
   \normalfont\large\bfseries #2\par
 \endgroup\nobreak\bigskip
 \global\let\groupbookmark\empty\global\let\ivbookmark\empty}

\makeatletter
\newcommand{\bodyspacing}{%
  \raggedbottom
  \linespread{1.035}\selectfont
  \setlength{\parskip}{2.4pt plus .6pt minus .4pt}%
  \setlength{\parindent}{1.2em}%
  \setlength{\emergencystretch}{1.5em}%
  \clubpenalty=5000 \widowpenalty=5000 \displaywidowpenalty=3000
}
\def\thm@space@setup{%
  \thm@preskip=10pt plus 2pt minus 1.5pt
  \thm@postskip=7pt plus 1.5pt minus 1pt}
\renewcommand{\section}{\@startsection{section}{1}%
  \z@{15pt plus 3pt minus 2pt}{7pt plus 1pt}%
  {\normalfont\scshape\centering}}
\renewcommand{\subsection}{\@startsection{subsection}{2}%
  \z@{11pt plus 2pt minus 1pt}{4pt plus 1pt}%
  {\normalfont\bfseries}}
\makeatother
\newcommand{\proofstep}{\par\addvspace{6pt}\noindent}
\newcounter{proofstage}

\newcommand{\numberedstep}{\proofstep\refstepcounter{proofstage}}
\makeatletter
\newenvironment{resultitems}[1][(iii)]{%
  \settowidth{\leftmargini}{\normalfont#1\hspace{\labelsep}}%
  \begin{itemize}%
  \labelwidth=\dimexpr\leftmargin-\labelsep\relax
  \@beginparpenalty\@M
}{\end{itemize}}
\makeatother
\begin{document}
\title[Cubic NLS with white-noise initial data]{Cubic NLS on the circle with white-noise initial data:\\ a strong solution}
\author{Aurélien Deya}

\date{December 15, 2026}

\begin{abstract}
\normalsize\setlength{\baselineskip}{15pt}
We study the defocusing cubic nonlinear Schrödinger equation on the circle with complex white noise as initial data. At every Fourier cutoff the flow preserves the Gaussian law. We prove that, after renormalization by the mass, the entire sequence of Galerkin solutions constructed from the same initial noise converges. For each Fourier mode the convergence holds in mean square in the uniform norm on compact time intervals. The resulting global solution is strong in the probabilistic sense, since its entire trajectory is a measurable function of the initial noise. The limiting flow preserves white noise. This establishes the invariance of white noise for the renormalized cubic equation, which had been expected since the work of Oh, Quastel and Valkó.
\par\smallskip
We compare the Galerkin flows through their action on observables. We construct spectral coordinates for the Zakharov--Shabat system with white-noise potential, recover the noise from these coordinates almost surely, and show that the Galerkin flows act on them asymptotically by rotations. For coupling constant $q$, the Galerkin truncation adds $2\pi^2q^2/3$ to the frequency obtained by smoothing the potential, in every spectral gap. A separate estimate on high-frequency interactions yields convergence of trajectories and recovers the time integral of the nonlinearity from Fourier projections of the limiting solution.
\end{abstract}
\maketitle
\clearpage\thispagestyle{plain}
{\linespread{0.925}\small\tableofcontents}
\clearpage
\bodyspacing
\markboth{INTRODUCTION}{\titrecourant}
\begingroup
\renewcommand{\partid}{Intro}
\setcounter{section}{0}\setcounter{equation}{0}
\renewcommand{\theequation}{0.\arabic{equation}}
\phantomsection\addcontentsline{toc}{groupe}{\protect\tocnum{}Introduction}
\hypersetup{bookmarksdepth=0}
\section*{Introduction}
\hypersetup{bookmarksdepth=1}

\newcommand{\introsection}[2]{\pdfbookmark[0]{#1}{intro.#2}\subsection*{#1}}
\introsection{White noise and the cubic flow}{problem}

Choose the Fourier coefficients of a wave on the circle independently, each with the standard complex Gaussian law. Retain the modes from $-m$ to $m$ and evolve them by the Fourier--Galerkin approximation to the defocusing cubic Schrödinger equation. At any later time the coefficients are again independent standard complex Gaussians. The law of any fixed set of modes is therefore the same at every cutoff large enough to contain them.

Now keep the initial coefficients fixed and increase the cutoff. What becomes of the wave at a later time? Even for the spatial average, the invariance just described gives no information about the distance between two such evolutions. Indeed, writing $u^m_0(t)$ for this average, we have
\[
  \mathbb E|u^m_0(t)-u^n_0(t)|^2
  =2-2\mathop{\rm Re}\mathbb E\big[u^m_0(t)\overline{u^n_0(t)}\big].
\]
Invariance accounts for the first term. The second records the correlation between the two evolutions of the same initial field.

There is a choice of phase to be made before one can expect convergence. A mode interacts with every other mode through the total mass, and this mass grows without bound as the cutoff increases. We remove the corresponding rotation at each cutoff. In this frame the full sequence converges mode by mode. On any compact time interval, the maximum discrepancy between a mode and its limit tends to zero in mean square. The limiting flow is global and preserves white noise.

White noise is formally invariant under the cubic equation, because the mass is conserved. Oh, Quastel and Valkó~\cite{OQV12} showed that it is a weak limit of invariant measures, and its invariance has been expected since then~\cite{OQ16}. What was missing was a flow on its support~\cite{Oh10}. For the fourth-order equation such a flow was constructed by Oh, Tzvetkov and Wang~\cite{OTW20}. The present paper constructs one for the renormalized second-order equation, as the limit of the Galerkin approximations. Whether other approximations lead to the same flow is left open.

Two features of the result will be important. First, the comparison between different cutoffs takes place in the space of observables of the initial noise. The invariance of the Gaussian law then supplies precisely the stability estimate needed to pass from a special family of observables to all Fourier modes. The choice of this family draws on the complete integrability of the equation. Second, passage to the limit leaves a finite trace of the approximation in the rotation frequencies. We compute this correction explicitly.

\introsection{The equation and the main result}{result}

We use normalized Lebesgue measure on $\mathbb T=\mathbb R/\mathbb Z$ and write $e_k(x)=e^{2\pi\mathrm i kx}$. For a coupling constant $q>0$ the equation in the rotating frame reads
\begin{equation}\label{intro:nls}
 \partial_tu=\mathrm i\Big[-\frac{u_{xx}}{4\pi^2}
    +q\Big(|u|^2-2\int_{\mathbb T}|u|^2\Big)u\Big].
\end{equation}
The normalization of the Laplacian gives the linear evolution $e^{\mathrm i k^2t}$ on mode $k$. For smooth data, multiplying a solution of the unrenormalized equation by $e^{-2\mathrm i qt\|u(0)\|_2^2}$ gives a solution of \eqref{intro:nls}.

Let $\Omega=\mathbb C^{\mathbb Z}$ with its product Borel $\sigma$-algebra and let $\mu$ be the law under which the coordinate functions $g_k$ are independent with density $\pi^{-1}e^{-|z|^2}$ on $\mathbb C$. The random distribution
\[
 g(x)=\sum_{k\in\mathbb Z}g_k e_k(x)
\]
is complex white noise. Almost surely it belongs to $H^s(\mathbb T)$ for every $s<-\tfrac12$ and lies outside $H^{-1/2}(\mathbb T)$. In particular the rotation above has no direct meaning for $u(0)=g$.

Let $P_m$ denote the Fourier projection onto $|k|\le m$, and set $M_m(w)=\sum_{|k|\le m}|w_k|^2$. We solve
\begin{equation}\label{intro:gal}
 \partial_tu=\mathrm i\,P_m\Big[-\frac{u_{xx}}{4\pi^2}
       +q\big(|u|^2-2M_m(u)\big)u\Big],\qquad u(0)=P_mg .
\end{equation}
The equation is Hamiltonian and conserves $M_m$. Conservation of mass gives global existence, and Liouville's theorem gives invariance of the Gaussian measure on the active modes. We leave all other modes fixed at their initial values. With this convention the solutions $u^m(t;g)$ define flows $\Phi_m(t)$ on a single probability space $(\Omega,\mu)$.

For $K\ge|k|$, write
\[
 N^K_k(w)=\sum_{\substack{k_1-k_2+k_3=k\\|k_1|,|k_2|,|k_3|\le K}}
 w_{k_1}\overline{w_{k_2}}w_{k_3}-2M_K(w)w_k .
\]
There are two ways in which this polynomial enters the theorem. We first evaluate it on a solution at the same cutoff. We then evaluate it on a projection of the limiting trajectory.

\begin{maintheorem}
Let $q>0$. The following assertions hold for every $k\in\mathbb Z$ and every finite $T>0$.
\begin{resultitems}
\item[\textup{(i)}] \emph{Convergence of trajectories.} As $m\to\infty$, $u^m_k$ converges in $L^2(\Omega;C([-T,T]))$ to a process $u_k$ with continuous paths. For $0<a\le1$,
\[
 \sup_{m\ge0}\mathbb E\sup_{\substack{s,t\in[-T,T]\\|t-s|\le a}}
       |u^m_k(t)-u^m_k(s)|^2\le C_{k,T,q}\,a^{1/6}.
\]
\item[\textup{(ii)}] \emph{Invariant flow.} The maps $\Phi(t)g=(u_k(t;g))_{k\in\mathbb Z}$ preserve $\mu$, and the operators $Y\mapsto Y\circ\Phi(t)$ form a strongly continuous unitary group on $L^2(\mu)$. For every fixed pair $(s,t)\in\mathbb R^2$,
\[
 \Phi(t+s)=\Phi(s)\circ\Phi(t)\qquad\mu\text{-almost surely}.
\]
\item[\textup{(iii)}] \emph{Spectral representation.} There are real observables $I_a$, $a\in\mathbb N$, complex observables $Z_j$ and real frequencies $\Lambda_j$, $j\in\mathbb Z$, all in $L^8(\mu)$. The frequencies have moments of every finite order (Corollary~\ref{IVQ:cor:F}). The $I_a$ and $Z_j$ together generate the Borel $\sigma$-algebra of $\Omega$ modulo $\mu$-null sets. Each $\Lambda_j$ agrees almost surely with a Borel function of the $I_a$. For every fixed $t\in\mathbb R$, almost surely and simultaneously for all $a,j$,
\[
 I_a\circ\Phi(t)=I_a,\qquad Z_j\circ\Phi(t)=e^{\mathrm it\Lambda_j}Z_j .
\]
The right-hand sides give continuous modifications of these processes for which the rotation law holds at all times on a common event of probability one.
\item[\textup{(iv)}] \emph{Integral equation.} The processes $\int_0^\cdot N^m_k(u^m(s))\,ds$, $m\ge |k|$, converge in $L^2(\Omega;C([-T,T]))$ to a continuous process $R_k$. Almost surely, for all $t\in\mathbb R$,
\[
 u_k(t)=g_k+\mathrm i k^2\int_0^tu_k(s)\,ds+\mathrm i q R_k(t).
\]
\item[\textup{(v)}] \emph{Identification of the nonlinearity.} For every $0<p<\infty$,
\[
 \sup_{|t|\le T}\left\|R_k(t)-\int_0^t N^K_k(P_Ku(s))\,ds\right\|_{L^p(\mu)}
 =O_{k,T,q,p}(K^{-1/5})\qquad(K\to\infty).
\]
\end{resultitems}
\end{maintheorem}

The solution is \emph{strong} in the probabilistic sense. Its entire trajectory is a measurable function of the initial noise. In particular, the theorem specifies the joint law of the initial condition and the solution, and no subsequence enters the construction. The proof gives no rate of convergence in~(i). It does not establish almost sure convergence of the full sequence of paths.

Part~(v) gives the equation a meaning independent of any reference to the approximating trajectories once $u$ has been constructed. The distinction matters here. From the convergence of $u^m_k$ and the integrated equation one can read off the limit of $\int_0^tN^m_k(u^m(s))\,ds$ immediately. This argument alone gives no way to compute that limit from $P_Ku$. The estimate in (v) supplies such a procedure. Its supremum in time is outside the probability norm. We leave open whether the resulting integral equation determines a unique solution in a wider class of trajectories. The estimate in~(v) holds beyond an extremely large threshold (Remark~\ref{VID:rem:taille}), which also makes the constant in the modulus of continuity in~(i) very large.

\introsection{The critical regularity}{critical}

For the periodic nonlinear Schrödinger equation, the Gibbs measures studied by Bourgain~\cite{Bou94} and white noise arise from two different conservation laws. The quadratic part of the energy penalizes high frequencies. The mass assigns the same weight to every mode. A Gaussian measure built from the mass alone therefore puts as much variance in a mode of arbitrarily high frequency as in the spatial average. The interpolation between Gibbs measures and white noise constructed by Oh, Quastel and Valkó~\cite{OQV12} gives a precise sense in which invariant measures can approach this rough law. The problem of following individual initial conditions through the evolution remains.

Below $L^2$, even the choice of equation is consequential. The instability of the unrenormalized cubic flow at negative regularity was studied by Christ, Colliander and Tao~\cite{CCT03}. Guo and Oh~\cite{GO18} proved a nonexistence result for data in $H^s(\mathbb T)\setminus L^2(\mathbb T)$, $-\tfrac18<s<0$, in a solution concept requiring approximation by smooth solutions. For the role of mass renormalization in this regime we refer to Oh and Sulem~\cite{OS12}.

Two approaches to the renormalized problem come particularly close to the present setting. Colliander and Oh~\cite{CO12} established almost sure local well-posedness for a family of Gaussian data reaching Sobolev regularities $s>-\tfrac13$. Oh and Wang~\cite{OW21} obtained global well-posedness for a normal form equation in the Fourier--Lebesgue spaces $\mathcal F L^p(\mathbb T)$, $1\le p<\infty$. The latter scale measures summability of the Fourier coefficients themselves. With probability one, infinitely many of the $|g_k|$ exceed one, so even arbitrarily large finite $p$ leave white noise outside these spaces. A related problem in which randomness enters throughout the evolution is the equation driven by almost space-time white noise studied by Forlano, Oh and Wang~\cite{FOW20}.

In the probabilistic scaling of Deng, Nahmod and Yue~\cite{DNY22}, the cubic equation with white-noise data in one dimension is critical. The authors single out invariance of white noise for this equation in their discussion of the Gibbs measure problem~\cite{DNY24}. One can see a feature of this criticality in a single calculation. For $|k|\le m$ let
\[
 \mathcal D_m(k)=\{(a,b)\in\mathbb Z^2: ab\ne0,\ 
                  |k-a|,|k-b|,|k-a-b|\le m\}.
\]
Removing the two mass contributions from the cubic convolution gives
\begin{equation}\label{intro:profile}
 \partial_t v^m_k
 =\mathrm i q\Big(\sum_{(a,b)\in\mathcal D_m(k)}
 e^{-2\mathrm i abt}v^m_{k-a}\overline{v^m_{k-a-b}}v^m_{k-b}
      -|v^m_k|^2v^m_k\Big),\qquad
 v^m_k(t)=e^{-\mathrm i k^2t}u^m_k(t).
\end{equation}
The last term corrects for the intersection of the two diagonals, which was subtracted twice.

Consider just the first iterate of the sum in \eqref{intro:profile}, obtained by keeping the profiles at their initial values and integrating from $0$ to $t$. Apart from the factor $\mathrm i q$, it is
\[
 W^m_k(t)=\sum_{(a,b)\in\mathcal D_m(k)}
       \frac{1-e^{-2\mathrm i abt}}{2\mathrm i ab}\,
       g_{k-a}\overline{g_{k-a-b}}g_{k-b}.
\]
Each summand is already Wick ordered since the conjugated index differs from both other indices. In the second moment the two possible pairings exchange $a$ and $b$ or leave them fixed. When $a=b$ the fourth moment of a standard complex Gaussian gives the same factor of two. Consequently
\[
 \mathbb E|W^m_k(t)|^2
   =2\sum_{(a,b)\in\mathcal D_m(k)}
        \frac{\sin^2(abt)}{a^2b^2}.
\]
For fixed $k$ the limit is finite and independent of $k$. It is positive for $t\notin\pi\mathbb Z$, as the term $a=b=1$ shows. Thus time integration makes the first iterate well defined mode by mode, yet gives no decay of its variance as $|k|\to\infty$. Before integration the same calculation gives $2\,\#\mathcal D_m(k)$, which grows quadratically with $m$ for fixed $k$. These two observations explain both the value and the limits of the first integration by parts.

The order of the dispersion matters. Oh, Tzvetkov and Wang~\cite{OTW20} constructed invariant white-noise dynamics for the renormalized cubic fourth-order Schrödinger equation on the circle. With quadratic dispersion, the phase $-2ab$ in \eqref{intro:profile} is unchanged when all four frequencies are translated by the same integer. Thus a fixed interaction can travel arbitrarily far out in frequency without oscillating any faster.

A different precedent comes from the Korteweg--de Vries equation. On the circle, Quastel and Valkó~\cite{QV08} combined the low-regularity flow of Kappeler and Topalov~\cite{KT06} with the work of Cambronero and McKean~\cite{CM99}. Oh~\cite{Oh09} later gave an analytic proof of invariance. Killip, Murphy and Vişan~\cite{KMV20} treated the problem on the line. In the periodic Korteweg--de Vries problem, white noise lies almost surely in the domain $H^{-1}$ of a deterministic flow. Here we shall use the spectral theory of the equation to construct observables directly on the probability space carrying white noise.

\introsection{Comparing the flows through observables}{observables}

Return to the comparison of two cutoffs. Write
\[
 U_m(t)Y=Y\circ\Phi_m(t),\qquad Y\in L^2(\mu).
\]
Since $\Phi_m(t)$ preserves $\mu$ and has inverse $\Phi_m(-t)$, each $U_m(t)$ is unitary. Let $F$ be any approximation to the coordinate function $g_k$ in $L^2(\mu)$. Then
\begin{equation}\label{intro:comparison}
 \|u^m_k(t)-u^n_k(t)\|_2
 \le 2\|g_k-F\|_2+\|U_m(t)F-U_n(t)F\|_2 .
\end{equation}
The first term costs exactly the same at time $t$ as at time zero. We are free to choose $F$ solely for the simplicity of its evolution, provided we have enough such observables to approximate $g_k$.

The simplest candidates are conserved quantities. They cannot suffice. For instance, all observables of the initial field that are invariant under multiplication by a constant phase are orthogonal to $g_k$. For a smooth defocusing potential, the nonlinear Fourier transform of Grébert and Kappeler~\cite{GK14} supplies the missing phase information. Its complex coordinates evolve by rotations whose frequencies depend only on the integrals of motion. This suggests seeking observables of white noise for which
\begin{align*}
 U_m(t)I_a&\longrightarrow I_a, &
 U_m(t)Z_j&\longrightarrow e^{\mathrm i t\Lambda_j}Z_j .
\end{align*}
The convergence sought here is in $L^2(\mu)$, locally uniformly in $t$. There is no reason to expect identities at finite $m$. Projection of the cubic vector field onto the active Fourier modes changes its action on the spectral coordinates, even at a trigonometric polynomial.

Suppose for the moment that we have established these limits. They immediately extend to bounded Lipschitz functions of finitely many $I_a$ and $Z_j$. If the coordinates determine the initial noise almost surely, such functions are dense in $L^2(\mu)$. Indeed, condition first on a finite set of coordinates and then approximate the conditional expectation in the law of this finite vector. Inequality~\eqref{intro:comparison} now proves the Cauchy property. In particular, a \emph{measurable} inverse to the spectral map suffices. We need no estimate on its modulus of continuity, even on sets of large probability.

There is a second use of unitarity, this time in the verification of the rotation law. Let $A_m$ be the skew-adjoint generator of $U_m$. For an observable $Y$ we seek a function $G$ such that
\begin{equation}\label{intro:asymptotic}
 U_m(t)Y-Y=\int_0^t U_m(s)G\,ds+o_{L^2(\mu)}(1)
\end{equation}
uniformly on compact time intervals. The choices are $G=0$ for an invariant and $G=\mathrm i\Lambda_j Z_j$ for $Y=Z_j$. Once $\Lambda_j$ is itself asymptotically invariant, a Gronwall argument on $\{|\Lambda_j|\le A\}$, followed by $A\to\infty$, gives the desired rotation.

Why might \eqref{intro:asymptotic} be accessible when the vector field is so singular? Take $Y_m\in D(A_m)$ approximating $Y$, and pair the integrated error with a unit vector $w\in L^2(\mu)$. Moving the group onto $w$ gives
\[
 \left\langle w,\int_0^t U_m(s)(A_mY_m-G)\,ds\right\rangle
  =\langle v_t,A_mY_m-G\rangle,\qquad v_t=\int_0^t U_m(-s)w\,ds.
\]
We have $\|v_t\|_2\le |t|$ and $A_mv_t=w-U_m(-t)w$. Thus $\|A_mv_t\|_2\le2$, however large $m$ may be. It suffices to test the error on a bounded set in the graph norm of $A_m$. Part~\partref{I} makes this observation precise in Proposition~\ref{I:prop:dual}. The question it leaves us with is what the graph norm controls.

\introsection{The generator and the diagonals of its kernels}{generator}

The natural orthogonal decomposition of $L^2(\mu)$ is by Gaussian chaos. On a Wick monomial with holomorphic indices $k_1,\ldots,k_r$ and antiholomorphic indices $l_1,\ldots,l_s$ in the Galerkin range, the linear Schrödinger generator acts by multiplication by $\mathrm i\Omega$, where
\[
 \Omega=\sum_{\alpha=1}^r k_\alpha^2-\sum_{\beta=1}^s l_\beta^2 .
\]
The nonlinear generator couples three degrees. It may raise the degree by two, preserve it, or lower it by two. The first operation replaces one Fourier index by three, the second redistributes a pair, and the third is the negative adjoint of the first. The most immediate difficulty is already present in degree one. Replacing a single index by three produces a vector whose norm grows with the cutoff.

The new indices are spread over a wide range of modulations. For one replacement the change in $\Omega$ is, up to sign, $2ab$, precisely the phase in \eqref{intro:profile}. Prescribing a nonzero change therefore leaves a divisor problem. Using this observation for the coupled system of chaos coefficients, Part~\partref{III-A} proves that for $m\ge1$ and $v$ in the unit ball of the graph norm,
\[
 \|Q_E\Pi_d v\|_2\le C_{q,\eta}\,m^\eta(d+4)^3 E^{-1/2}
 \qquad(\eta>0).
\]
Here $\Pi_d$ projects onto degree $d$ and $Q_E$ onto a dyadic range of the free modulation of size $E$ (Theorem~\ref{IIIA:th:apriori}). This gain of half a power is useful even with the small loss in $m$. In the most delicate term, one uses the generator equation again at large modulation. A newly created triple may then merge back into a single index. The resulting signed sum must be estimated before taking absolute values.

To understand what remains at low modulation, consider a chaos coefficient written as a kernel in the spatial variables. The sums that occur when indices are combined in Fourier space amount to evaluating the kernel where two or three positions coincide. Even a bounded kernel, smooth for each strict ordering of its arguments, can have different limits at the same diagonal. This happens for the spectral observables because a transfer matrix records the order of the points along the circle. An arbitrary choice of values on the diagonals would be invisible in the original chaos expansion and could change the proposed derivative.

Part~\partref{III-B} prescribes these diagonal values by symmetric smoothing. We call the resulting limits \emph{contacts}. The criterion proved there separates two tasks. One needs quantitative estimates on the chaos coefficients, their contacts and their frequency tails. One must then identify the sum of the formal generator terms with the coefficients of an $L^2$ observable. Cancellation in this last step is essential. For example, a nonzero array of the form $c(a+a')$ fails to be square summable in $(a,a')$ even if $c$ has finite support. Arrays of precisely this form arise when a contact is reinserted into the equation. It is the combined expression that has a probabilistic meaning.

\introsection{Spectral data at white-noise regularity}{spectral}

We now describe the observables to which this analysis applies. Write $b=(2\pi^2q)^{1/2}$. The spatial equation in the Zakharov--Shabat representation~\cite{ZS72} is
\begin{equation}\label{intro:ZS}
 \partial_x F(x,\lambda)=
 \begin{pmatrix}
 -\mathrm i\lambda & \mathrm i b\,u(x)\\
 -\mathrm i b\,\overline{u(x)} & \mathrm i\lambda
 \end{pmatrix}F(x,\lambda),\qquad F(0,\lambda)=I .
\end{equation}
At $u=g$ the primitive of the potential is complex Brownian motion on $[0,1]$. This permits a stochastic interpretation of \eqref{intro:ZS} in the spatial variable. Two descriptions of the transfer will be useful. Its Wick expansion gives explicit chaos coefficients. Its construction by successive transfers across disjoint intervals gives the independence and geometric identities used in the inverse problem. Part~\partref{II} shows that these descriptions agree.

The trace $\Delta(\lambda)=\operatorname{tr}F(1,\lambda)$ is the discriminant. For smooth solutions of the full equation the monodromy evolves by conjugation, so its trace is conserved. For white noise we can still recognize this cancellation in the coefficients of the Wick series. They alternate between the two types of variable in cyclic order. This structure makes the contact identities explicit, and the zero-curvature equation gives the cancellation of the remaining terms. Part~\partref{III-C} thus proves \eqref{intro:asymptotic} with $Y=\Delta(\lambda)$ and $G=0$ for every real $\lambda$.

\medskip
\noindent\emph{How to label a gap.}
The gaps $G_i=[\lambda_i^-,\lambda_i^+]$ are the components of $\{|\Delta|\ge2\}$ on the real axis. We use their centers $t_i$ and squared half-widths $\varrho_i$. The invariants $I_a$ consist of these data and the values of $\Delta$ at rational energies. Continuity recovers the discriminant from the latter values. There is a subtlety in the converse step from the discriminant to the \emph{labeled} gaps. Ordering a doubly infinite family of intervals leaves an arbitrary integer shift. The canonical labels in Part~\partref{II-C} use a lifted angle of the transfer, while the trace alone gives no such angle directly.

The law of the noise fixes the origin. Under the shift of the Gaussian Fourier sequence the centered locations $t_i-\pi i$ form a stationary ergodic sequence. Choose a measurable provisional numbering from the discriminant, and write $c_n=t_{n+p}$ for its centers, where $p$ is the unknown integer shift. Then
\[
 \lim_{N\to\infty}\frac1N\sum_{n=1}^N(c_n-\pi n)
       =\mathbb E t_0+\pi p
       \qquad\text{almost surely}.
\]
The ergodic theorem applies simultaneously to all integer shifts, so $p$ may itself be random. This recovers $p$ from the discriminant. In particular, every gap observable used to define a frequency is measurable with respect to the rational discriminant values, up to null sets. Part~\partref{IV-Q} exploits this fact to deduce asymptotic invariance by approximation in the fixed law of the discriminant.

\medskip
\noindent\emph{From gap data to complex coordinates.}
The discriminant is constant along an isospectral motion. To locate a point on that orbit we also use the Dirichlet value $\mu_i$ in each gap and the logarithm $l_i$ of the absolute value of its multiplier. On smooth potentials these data determine the angles of the nonlinear Fourier transform. At white-noise regularity a difficulty arises even for one fixed coordinate $Z_j$. Gaps arbitrarily far from $j$ enter its phase, and the variables $l_i$ have no decay as $|i|\to\infty$.

We first solve a deterministic harmonic problem on the finite family of gaps $|i|\le L$. Its solution separates the part of the phase that decays most slowly. In the notation of Parts~\partref{IV-A} and \partref{IV-J} the resulting coordinate is
\[
 Z^L_j=R^L_j\exp(\mathrm i D^L_j),\qquad
 D^L_j=\sum_{\substack{|i|\le L\\i\ne j}}\frac{l_i}{\pi(j-i)}.
\]
The regular factor $R^L_j$ can be estimated by comparing the harmonic problems in two successive windows. The sum $D^L_j$ requires cancellation. Since all the $l_i$ come from the same potential, we cannot assume independence. Part~\partref{IV-K} uses localization in Fourier space to decorrelate distant ranks. For the derivatives, oscillation in the spatial variables and a symmetry between opposite ranks supply further cancellation. Estimates for the differences between successive windows yield convergence of $Z^L_j$ in every finite $L^p$ along dyadic windows. For the generator argument the same control must survive averaging near the diagonals of derivative kernels, uniformly in the scale of that averaging.

\medskip
\noindent\emph{Why asymmetric filters enter the proof.}
A spectral window $|i|\le L$ restricts the number of gaps in a coordinate. A Fourier filter $w$ changes the potential itself to $u_w=\sum_n w_ng_ne_n$. These are distinct approximations. To differentiate spectral data we work first at a smooth $u_w$. To estimate the data near the $i$-th gap, we move the energy origin by $\pi i$. This translates the Fourier filter, so a symmetric cutoff usually becomes asymmetric.

At the level of the primitive, this translation can produce a large deterministic contribution to the signed area. With the convention of Part~\partref{IV-B} the correction is
\[
 c(w)=\sum_{n\ne0}\frac{w_n^2}{4\pi n}.
\]
It vanishes for even weights and grows logarithmically for the one-sided cutoff $1\le n\le N$. Subtracting $c(w)(t-s)$ from the area over a spatial interval $[s,t]$ amounts to a change of spectral parameter in the transfer equation. Parts~\partref{IV-B} to \partref{IV-E} combine this observation with rough path estimates~\cite{FH20} and Gaussian concentration to control the transfer uniformly as the energy window moves. Parts~\partref{IV-F} to \partref{IV-I} use these bounds to pass to the limit in spatial kernels and their ordered values. This uniformity permits the two approximations, Fourier and spectral, to be removed in the same argument.

\introsection{The frequency seen by the Galerkin flow}{frequency}

There are two distinct effects on the frequency. The first is already present in the smooth equation. If $\omega_j$ denotes the frequency in the normalization of Grébert and Kappeler and $\mathfrak m=b^2\|v\|_2^2$ is the spectral mass of a regular potential $v$, the renormalized frequency on an open gap satisfies
\[
 4\pi^2\Lambda_j(v)=\omega_j-4\mathfrak m .
\]
Taking the two terms on the right separately to the white-noise limit would reintroduce the infinite mass. Part~\partref{IV-O} performs the subtraction within the contribution of each gap. The resulting formula
\[
 \Lambda_j(v)=j^2-\frac1{\pi^3}\sum_{\ell\in\mathbb Z} T_{j,\ell}(v)
\]
involves only gap data. Its finite-window form admits estimates uniform in the smoothing of $v$. Passing to the limit yields a random frequency $\Lambda^\infty_j$ with moments of every finite order.

The second effect appears when we compare differentiation along the smooth equation with the limiting action of the Galerkin generators. For a trigonometric polynomial $v$, the full renormalized vector field $X$ satisfies
\[
 dZ_j(v)[X(v)]=\mathrm i\Lambda_j(v)Z_j(v)
\]
by the identification with the smooth nonlinear Fourier transform in Parts~\partref{IV-N} and \partref{IV-O}. At $v=u_w$ we can compute the Wick coefficients of the left-hand side by Gaussian integration by parts. The right-hand side then has a direct limit as the filter is removed. To identify the derivative in \eqref{intro:asymptotic} we must still compare the two prescriptions for a contact.

Consider three positions, two holomorphic and one antiholomorphic. In the symmetric prescription all three are smoothed. Differentiation along $X$ keeps one position fixed at the point where the cubic vector field is evaluated. Write $O^\circ$, $O^+$ and $O^-$ for the three limits, according as no position, a holomorphic position, or the antiholomorphic position is fixed. With the remaining arguments suppressed, Part~\partref{IV-M} gives
\[
  2O^+-O^-=O^\circ-\frac{b^2}{3}J_+ ,
\]
where $J_+$ is the kernel with the three positions replaced by a single holomorphic one. The coefficient $1/3$ comes from the different weights given to the orders in which the three points approach one another. The analogous identity holds with both signs reversed. Contacts involving two or four positions give no discrepancy in the combined expression.

There are $n_+$ possible holomorphic positions and $n_-$ antiholomorphic ones in a coefficient of bidegree $(n_+,n_-)$. They enter with opposite signs. The discrepancy is therefore proportional to $n_+-n_-$. Under a constant phase rotation $Z_j$ acquires exactly one copy of the phase, so its nonzero coefficients have $n_+-n_-=1$. Part~\partref{IV-P} concludes that the asymptotic derivative is $\mathrm i\Lambda_j Z_j$, with
\begin{equation}\label{intro:shift}
 \boxed{\displaystyle \Lambda_j=\Lambda^\infty_j+\frac{qb^2}{3}
                  =\Lambda^\infty_j+\frac{2\pi^2q^2}{3}.}
\end{equation}
The correction is the same in every gap. It survives for symmetric filters, for which the spatial area correction $c(w)$ vanishes. Formula~\eqref{intro:shift} concerns the Galerkin scheme in \eqref{intro:gal}. Whether other approximation schemes produce the same correction remains open here.

\introsection{Recovering the initial field}{inverse}

We have described how to follow the spectral coordinates in time. To use \eqref{intro:comparison}, we must also know what they tell us at time zero. An injective map on smooth potentials can lose information in a limit, even if each coordinate converges in every finite $L^p$. We therefore prove injectivity directly on a set of full white-noise measure.

There are two inverse problems here. The first is to recover the potential from the discriminant and the \emph{signed Dirichlet divisor}, the collection of Dirichlet values together with the choice of multiplier at each one. The second is to recover this information from the complex coordinates. We explain them in the order in which they are proved.

In a real basis, let $G(x)$ be the transfer at energy zero. A change of frame by $G$ removes the distributional coefficient from \eqref{intro:ZS}. In the new frame the equation is a canonical system
\[
 J\,\partial_x U=\lambda H U,\qquad
 J=\begin{pmatrix}0&-1\\1&0\end{pmatrix},\qquad H=G^{\mathsf T}G .
\]
The Hamiltonian $H$ is continuous, positive definite and has determinant one. Part~\partref{V-C} derives the Weyl function from the spectral data and applies the inverse theorem of de Branges in the form given in~\cite{EKT18}. The determinant fixes the parametrization. There is still a loss of information to address. The matrix $G^{\mathsf T}G$ is unchanged by a rotation of the frame on the left. The special form of the noise in \eqref{intro:ZS} permits us to recover the missing angle from small increments of $H$, and then to recover the Brownian primitive. This step requires a pathwise reconstruction on a set stable under constant phase rotations.

For the second problem the useful quantities are differences of consecutive phases. Let $B_j$ be the band between gaps $j$ and $j+1$, let $\omega(\cdot,B_j)$ be its harmonic measure in the complement of the spectrum, and put $\sigma_i=\operatorname{sign}l_i$. The gaps are almost surely open and the Dirichlet values lie in their interiors. Part~\partref{V-D} proves
\[
 \frac{Z_j\overline{Z_{j+1}}}{|Z_jZ_{j+1}|}
   =-\exp\left(\mathrm i\pi\sum_i\sigma_i\,\omega(\mu_i,B_j)\right).
\]
Thus equality of the phases for two potentials imposes a condition on every period of a function built from their divisors. These conditions are exactly what is needed to make the function single-valued on the spectral surface. A growth argument in Part~\partref{V-E} reduces it to an affine function of a Weyl--Floquet function. Its zeros and poles then identify the two divisors up to the effect of a constant phase rotation of the potential.

At this point the distinction between relative and absolute phases is decisive. The displayed identity is insensitive to an overall rotation, while $Z_0$ is nonzero almost surely and transforms by that very rotation. Equality of $Z_0$ therefore removes the last ambiguity. To apply equivariance at an angle that may depend on the pair of potentials, Part~\partref{V-F} first chooses a suitable version of this coordinate. The Lusin--Souslin theorem turns the resulting injectivity into the measurable reconstruction required by \eqref{intro:comparison}.

\introsection{From individual times to trajectories}{time}

The argument with observables proves that for every $k$,
\[
 \sup_{|t|\le T}\mathbb E|u^m_k(t)-u^n_k(t)|^2\longrightarrow0
 \qquad(m,n\to\infty).
\]
The main theorem places the supremum \emph{inside} the expectation. To justify this exchange we return to the Fourier equation. This part of the proof uses the Gaussian law and the arithmetic of the dispersion. It is independent of the inverse spectral construction.

Write $B^K_k(t,v)$ for the right-hand side of \eqref{intro:profile} with $\mathcal D_K(k)$ in place of $\mathcal D_m(k)$. We compare two nonlinearities along the \emph{same} trajectory. The estimate proved in Part~\partref{VI-D} is, for $2\le p<\infty$, $0<\epsilon<1/4$ and sufficiently large $K$,
\begin{equation}\label{intro:tail}
 \sup_{\substack{m\ge K,\ |k|\le\sqrt K\\0\le t\le T}}
 \left\|\int_0^t
   \big(B^m_k(s,v^m(s))-B^K_k(s,v^m(s))\big)\,ds\right\|_{L^p(\mu)}
 \le C_{p,T,q,\epsilon} K^{-1/4+\epsilon}.
\end{equation}
The integrand itself has unbounded variance as $m$ increases. Every interaction in the difference, however, has $|ab|\ge K/4$ for $K\ge4$. Integration by parts divides its coefficient by $-2\mathrm i ab$. The boundary term can now be summed in mean square, as in the computation of $W^m_k$. The issue is what happens when the derivative falls on the profiles.

The derivative produces Wick polynomials of degrees one, three and five. A new interaction can cancel the oscillation of the old one. Conversely, another integration by parts on terms that still oscillate can increase the degree and generate yet more interactions. Part~\partref{VI-D} handles this by proving an estimate for a whole family of polynomials, with the degree allowed to grow logarithmically with the modulation threshold. At a fixed Galerkin cutoff, a sufficiently large threshold excludes every admissible interaction in this family. One can therefore argue downwards from a statement with zero left-hand side. The constants in the induction are independent of where the descent starts.

One term explains why the order of summation matters. A creation followed by a merging can return to low modulation. Estimating this contribution separately on each modulation range would leave a bound growing with the number of ranges, hence with the cutoff. The proof first adds the return operators and then uses cancellation in the signed sum. In degree one the cancellation is particularly transparent. At output frequency zero the relevant sum is
\[
 \sum_{\substack{ab\ne0\\ |a|,|b|,|a+b|\le N}}\frac1{ab}
     =-2\sum_{\ell=1}^N\frac1{\ell^2}.
\]
The sum of absolute values grows like $(\log N)^2$, whereas the difference of the signed sums at $m$ and $K$ is at most $2/K$ for every $m\ge K$. Part~\partref{VI-C} treats returns in higher degrees, where the incoming and outgoing indices need not coincide.

To see how \eqref{intro:tail} yields continuity, take $\epsilon=1/20$ and write $h=|t-s|$. The part below $K$ contributes at most $C_p(K+1)h$ to the $L^p$ norm of a profile increment, by Gaussian moments and stationarity. The two endpoints of the remaining integral cost $O(K^{-1/5})$. Taking $K$ of order $h^{-5/6}$ gives $O(h^{1/6})$ for each fixed mode. If $m<K$, the estimate on the low frequencies alone suffices. A quantitative form of Kolmogorov's criterion gives the modulus in (i). Approximation by a finite time grid now completes the passage to trajectories.

The same estimate identifies the nonlinearity. One first fixes $K$ and passes to the limit in the finitely many modes of $N^K_k(P_Ku^m)$. Restoring the linear phase in \eqref{intro:tail} by an integration by parts gives an error uniform in $m$, so that $K$ can then tend to infinity. This is the reason the theorem describes the equation satisfied by the limit using only the limit itself.

\phantomsection\label{intro:guide}\addcontentsline{toc}{part}{\protect\tocnum{}A guide to the proof}
\subsection*{A guide to the proof}

How much of the argument is needed to compare two Galerkin solutions at a single time? Almost all of the spectral analysis, but none of the estimates on time increments. Conversely, we can control the oscillations of each path without knowing the limit at a single positive time. Part~\partref{I} shows how these two arguments fit together.

\begin{center}
\begin{tikzpicture}[x=1mm,y=1mm,
 every node/.style={align=center,inner sep=0pt,font=\small},
 proofarrow/.style={-{Stealth[length=1.8mm,width=1.5mm]},line width=.48pt,draw=black!80},
 proofbox/.style={draw=black!55,line width=.4pt,inner ysep=2.1mm,inner xsep=1mm},
 citekey/.style={font=\footnotesize}]
\node[proofbox,text width=46mm] (st) at (0,0)
 {\textbf{Spectral transport}\\[2pt] (S) and (T)\\[2pt]
 Theorem~\ref{IVQ:th:ST}};
\node[proofbox,text width=43mm] (c) at (52,0)
 {\textbf{Reconstruction}\\[2pt] (C)\\[2pt]
 Theorem~\ref{VF:th:C}};
\node[proofbox,text width=46mm] (tail) at (105,0)
 {\textbf{High-frequency tail}\\[2pt] Integrated drift\\[2pt]
 Proposition~\ref{VID:prop:queue}};
\node[proofbox,text width=69mm] (fixed) at (26,-27)
 {\textbf{Convergence at deterministic times}\\[2pt]
 Theorem~\ref{I:th:conv}};
\node[proofbox,text width=46mm] (e) at (105,-27)
 {\textbf{Equicontinuity} (E)\\[2pt]
 Corollary~\ref{VID:cor:E}};
\node[proofbox,text width=69mm] (paths) at (26,-51)
 {\textbf{Convergence of trajectories}\\[2pt]
 Theorems~\ref{I:th:traj} and~\ref{I:th:flot}(iv)};
\node[proofbox,text width=61mm] (nl) at (98,-51)
 {\textbf{Identification of the nonlinearity}\\[2pt]
 Corollary~\ref{VID:cor:NL}};
\draw[proofarrow] (st.south) -- (st.south |- fixed.north);
\draw[proofarrow] (c.south) -- (c.south |- fixed.north);
\draw[proofarrow] (tail.south) -- (e.north);
\draw[proofarrow] (fixed.south) -- (paths.north);
\draw[proofarrow] (e.south) -- ++(0,-5) -| ([xshift=24mm]paths.north);
\draw[proofarrow] (paths.east) -- (nl.west);
\draw[proofarrow] (tail.east) -- ++(4,0) |- (nl.east);
\end{tikzpicture}
\end{center}

\noindent\emph{The two uses of the tail estimate.}
Part~\partref{VI-A} turns the tail bound into a modulus of continuity by choosing the projection rank as a function of the time increment. This is enough to pass from a finite grid to the whole time interval. The outer arrow records a second use of the same bound. Once the paths converge, we can hold the projection rank fixed, take the limit in a polynomial of finitely many modes, and only then remove the projection. The error in this last step is precisely what the tail estimate controls.

\medskip\noindent\emph{The role of the inverse problem.}
On the left, (T) describes the evolution of the spectral coordinates. To use \eqref{intro:comparison} we need to approximate $g_k$ by functions of those coordinates. Completeness (C) makes this possible. The passage from measurable recovery to approximation in $L^2(\mu)$ takes place in Part~\partref{I}. Part~\partref{V} constructs the inverse.

\clearpage
\pdfbookmark[1]{Following the spectral argument}{intro.routes}
\subsection*{Following the spectral argument}

Theorem~\ref{IIIB:th:critere} applies twice. For $Y=\Delta(\lambda)$, cyclicity of the trace makes the derivative vanish (Part~\partref{III-C}). For $Y=Z_j$, Part~\partref{IV} must answer two questions. Do the coefficients and their contacts decay fast enough? What do the terms of the derivative add up to?

\medskip\noindent\textbf{The data in a window \enspace\partref{IV-A}--\partref{IV-E}.}
Part~\partref{IV-A} constructs the coordinates from gaps and Dirichlet data in a finite window. For a first reading, turn from its statements to Part~\partref{IV-E}, where the random data are shown to meet the hypotheses. The intervening parts explain how the transfer matrix of Part~\partref{II} controls the estimates as the energy origin moves to a distant gap.

\medskip\noindent\textbf{From one gap to several \enspace\partref{IV-F}--\partref{IV-I}.}
Differentiating the transfer inserts a matrix at a prescribed position. When two positions coalesce, the order of the matrices matters. Parts~\partref{IV-F} and~\partref{IV-G} construct the kernels at one rank. The contact criterion of Part~\partref{IV-H} and the composition theorem of Part~\partref{IV-I} (Theorem~\ref{IVI:th:comp}) carry the estimates over to functions of all the data in a window.

\medskip\noindent\textbf{Removing the window \enspace\partref{IV-J}--\partref{IV-M}.}
Part~\partref{IV-J} treats white noise and its even Fourier filters together. Cancellation between opposite ranks (Theorem~\ref{IVK:th:som}) gives the bound on dyadic differences in Part~\partref{IV-L} (Theorem~\ref{IVM:th:diff}). This bound yields (R1)--(R3) for $Z_j$ in Theorem~\ref{IVL:th:Z} of the same part and permits the comparison of the two contact prescriptions in Part~\partref{IV-M}.

\medskip\noindent\textbf{Identifying the derivative \enspace\partref{IV-N}--\partref{IV-Q}.}
For the origin of the constant in \eqref{intro:shift}, start with the fixed-filter identity of Theorem~\ref{IVP:th:id}. In the limit (Theorem~\ref{IVP:th:lim} of the same part), the ordered kernels of Part~\partref{IV-M} give the discrepancy between the two prescriptions for a triple contact. To interpret it as a change of frequency one needs the smooth rotation law of Part~\partref{IV-O}, based on Part~\partref{IV-N}. Theorem~\ref{IVP:th:R4} gives (R4) conditional on the frequency limit (F). Corollary~\ref{IVQ:cor:F} supplies that limit. The other ingredient in (T) is the asymptotic invariance of the frequencies. Here one needs to recover the integer labels of the gaps from the discriminant (Theorem~\ref{IVQ:th:num}).

\medskip\noindent\textbf{Where the arguments meet.}
Part~\partref{V-A} explains which of these results enter the reconstruction. The right-hand branch of the diagram on page~\pageref{intro:guide} begins with the generator formulas of Part~\partref{III-A}. Part~\partref{VI-A} reduces equicontinuity to a bound on the integrated drift. The induction in Part~\partref{VI-D} uses the estimates between modulation bands from Part~\partref{VI-B} and the signed return from Part~\partref{VI-C}. Table~\ref{tab:plan} locates the conclusions used in Part~\partref{I}.

\begin{center}\small
\begin{tabular}{@{}l>{\raggedright}p{.34\textwidth}>{\raggedright\arraybackslash}p{.51\textwidth}@{}}
\toprule
\phantomsection\label{intro:symbols}Symbol & Meaning & Where the distinction matters\\
\midrule
$m$ & Galerkin cutoff in the flow & The initial noise is the same at every cutoff.\\[3pt]
$w$ & Fourier weights in the potential & Translating the energy shifts the filter in Part~\partref{IV-B}.\\[3pt]
$L$ & Size of the spectral window & Part~\partref{IV-J} keeps finitely many gaps even when the potential is white noise.\\[3pt]
$R$ & Resolution of a contact & Part~\partref{IV-L} chooses the window in terms of the resolution.\\[3pt]
$K$ & Projection rank in the drift & Part~\partref{VI-D} first sends $m$ to infinity at fixed $K$ when identifying the nonlinearity.\\
\bottomrule
\end{tabular}
\end{center}
\smallskip\noindent\emph{Numbering.} Results and equations carry the identifier of their part. Thus Theorem~\ref{IVQ:th:ST} is the seventh result of Section~1 of Part~\partref{IV-Q}, and \eqref{I:eq:gal} is the first equation of Part~\partref{I}. Sections are numbered within each part, and a reference to a section of another part always names that part. The index on page~\pageref{index:notation} lists the standing hypotheses and the principal notation.
\endgroup

\clearpage
\groupetoc{I}{The main theorem and its reduction to four hypotheses}
\begingroup
\providecommand{\E}{}\renewcommand{\E}{\mathbb E}
\providecommand{\C}{}\renewcommand{\C}{\mathbb C}
\providecommand{\R}{}\renewcommand{\R}{\mathbb R}
\providecommand{\Z}{}\renewcommand{\Z}{\mathbb Z}
\providecommand{\N}{}\renewcommand{\N}{\mathbb N}
\providecommand{\ii}{}\renewcommand{\ii}{\mathrm i}
\providecommand{\nn}{}\renewcommand{\nn}[1]{\|#1\|}
\providecommand{\Sp}{}\renewcommand{\Sp}{\mathcal S}
\providecommand{\F}{}\renewcommand{\F}{\mathcal F}
\makeatletter\def\toclevel@section{0}\makeatother
\debutpartie{I}{The main theorem and its reduction to four hypotheses}{0}
\noindent We first separate two questions about the Galerkin solutions. Do they approach one another at any prescribed time, uniformly over the choice of that time? Can we still compare them if we choose the time after observing the trajectory? For the first question we work with the unitary groups on $L^2(\mu)$. The second requires a uniform modulus of continuity. The distinction allows us to treat the spectral and temporal arguments independently.

\section{The four hypotheses}
\subsection{The equation and its truncations}
We retain the normalization of the introduction. On $\mathbb T=\R/\Z$ we write $u=\sum_ku_ke_k$, where $e_k(x)=e^{2\pi\ii kx}$. The projection $P_m$ retains the modes $|k|\le m$. Throughout, $q>0$ denotes the coupling constant.

The Galerkin system of rank $m$ is
\begin{equation}\label{I:eq:gal}
 \partial_tu=\ii P_m\Big[-\frac{u_{xx}}{4\pi^2}+q\big(|u|^2-2M_m(u)\big)u\Big],\qquad u=P_mu,\qquad M_m(u)=\sum_{|j|\le m}|u_j|^2 .
\end{equation}
In coordinates, for $|k|\le m$,
\begin{equation}\label{I:eq:galk}
 \dot u_k=\ii k^2u_k+\ii q\,N^m_k(u),\qquad
 N^m_k(u)=\sum_{\substack{k_1-k_2+k_3=k\\ |k_1|,|k_2|,|k_3|\le m}}u_{k_1}\overline{u_{k_2}}u_{k_3}-2M_m(u)\,u_k .
\end{equation}

\subsection{White noise}\label{I:sec:noise}
Equip $\Omega=\C^{\Z}$ with its product topology and Borel $\sigma$-algebra $\F$. Under the product measure $\mu$, the coordinate functions $g_k$ are independent centered complex Gaussians satisfying $\E g_k^2=0$ and $\E|g_k|^2=1$. The series $\sum_kg_ke_k$ represents complex white noise on $\mathbb T$. We write $L^p=L^p(\Omega,\F,\mu)$ and denote the corresponding norm by $\nn{\cdot}_p$ for $p\ge1$.

\subsection{The flows and their composition groups}
For $g\in\Omega$, let $t\mapsto(u^m_k(t;g))_{|k|\le m}$ be the solution of \eqref{I:eq:galk} started from $(g_k)_{|k|\le m}$. We set
\[
 \Phi_m(t)g=\big(u^m_k(t;g)\big)_{|k|\le m}\ \text{on the modes }|k|\le m,\qquad (\Phi_m(t)g)_k=g_k\ \text{for }|k|>m .
\]
Lemma~\ref{I:lem:flot} shows that $\Phi_m$ is a global flow that preserves $\mu$. For $Y\in L^p$, we set $U_m(t)Y=Y\circ\Phi_m(t)$. We write $u^m_k(t)=U_m(t)g_k$ for every $k$. It equals $g_k$ if $|k|>m$.

\begin{definition}[asymptotic derivative]\label{I:def:da}
Let $Y,G\in L^2$. We say that $G$ is an \emph{asymptotic derivative} of $Y$ if, for every $T<\infty$,
\begin{equation}\label{I:eq:da}
 \lim_{m\to\infty}\ \sup_{|t|\le T}\Big\|U_m(t)Y-Y-\int_0^tU_m(s)G\,ds\Big\|_2=0 .
\end{equation}
We say that $Y$ is \emph{asymptotically invariant} if $0$ is an asymptotic derivative of $Y$, that is, if $\sup_{|t|\le T}\nn{U_m(t)Y-Y}_2\to0$ for every $T$.
\end{definition}
The integral is a Bochner integral in $L^2$. It makes sense because $s\mapsto U_m(s)G$ is continuous (Lemma~\ref{I:lem:flot}).

\subsection{The hypotheses}
The reduction theorems concern an abstract family of functions on $\Omega$, subject to the following hypotheses. Theorem~\ref{I:th:principal} asserts that they hold for a spectral family of white noise.
\begin{itemize}
\item[\textbf{(S)}]\phantomsection\label{idx:S} \emph{Family of coordinates.} We are given measurable functions on $\Omega$, namely real functions $I_a$, $a\in\N$, complex functions $Z_j$, $j\in\Z$, and real functions $\Lambda_j$, $j\in\Z$. All of them are in $L^8$. We write $\Sp=\{I_a:a\in\N\}\cup\{Z_j:j\in\Z\}$.
\item[\textbf{(T)}] \emph{Asymptotic transport.} Each $I_a$ and each $\Lambda_j$ is asymptotically invariant. For each $j$, $\ii\Lambda_jZ_j$ is an asymptotic derivative of $Z_j$.
\item[\textbf{(C)}] \emph{Completeness.} The $\sigma$-algebra generated by $\Sp$ is $\F$, up to $\mu$-null sets. That is, for each $k\in\Z$, $g_k$ coincides $\mu$-almost surely with a $\sigma(\Sp)$-measurable function.
\item[\textbf{(E)}] \emph{Equicontinuity.} For all $k\in\Z$ and $T<\infty$,
\[
 \lim_{a\to0}\ \limsup_{m\to\infty}\ \E\sup_{\substack{s,t\in[-T,T]\\|t-s|\le a}}\big|u^m_k(t)-u^m_k(s)\big|^2=0 .
\]
\end{itemize}
In (T), $\Lambda_jZ_j\in L^4\subset L^2$ by (S). The hypotheses (S), (T), (C) concern deterministic times only. They assume no estimate on the differential of the flows.

\subsection{The statements}

We first fix the observation time and compare the flows in mean square. The estimate is uniform over bounded time intervals.\par\nopagebreak[3]
\begin{theoreme}[convergence at deterministic times]\label{I:th:conv}
Assume \textup{(S)}, \textup{(T)} and \textup{(C)}. Then, for all $k\in\Z$ and $T<\infty$,
\begin{equation}\label{I:eq:cauchy}
 \lim_{m,n\to\infty}\ \sup_{|t|\le T}\ \E\big|u^m_k(t)-u^n_k(t)\big|^2=0 .
\end{equation}
\end{theoreme}

To compare whole trajectories we must take the supremum in time before averaging over the noise. Hypothesis (E) allows us to do this by controlling the oscillations between successive points of a finite time grid.\par\nopagebreak[3]
\begin{theoreme}[convergence of trajectories]\label{I:th:traj}
Assume \textup{(S)}, \textup{(T)}, \textup{(C)} and \textup{(E)}. Then, for all $k\in\Z$ and $T<\infty$,
\begin{equation}\label{I:eq:cauchytraj}
 \lim_{m,n\to\infty}\ \E\sup_{|t|\le T}\big|u^m_k(t)-u^n_k(t)\big|^2=0 .
\end{equation}
\end{theoreme}

The first convergence result already determines the action of the limiting flow on observables. It is only in the last assertion, where we follow individual paths, that (E) enters again.\par\nopagebreak[3]
\begin{theoreme}[the limit flow]\label{I:th:flot}
Assume \textup{(S)}, \textup{(T)} and \textup{(C)}. For $t\in\R$ and $k\in\Z$, let $u_k(t)$ be the limit of $u^m_k(t)$ in $L^2$. Set $\Phi(t)g=(u_k(t)(g))_{k\in\Z}$, defined up to a null set.
\begin{resultitems}
\item[\textup{(i)}] $\Phi(t)$ preserves $\mu$. For every $Y\in L^2$ and every $T$, $\sup_{|t|\le T}\nn{U_m(t)Y-Y\circ\Phi(t)}_2\to0$.
\item[\textup{(ii)}] The formula $U(t)Y=Y\circ\Phi(t)$ defines a strongly continuous unitary group on $L^2$. For each fixed pair $(s,t)\in\R^2$, $\Phi(t+s)=\Phi(s)\circ\Phi(t)$ $\mu$-almost surely.
\item[\textup{(iii)}] For each fixed $t\in\R$, $\mu$-almost surely one has $I_a\circ\Phi(t)=I_a$ and $Z_j\circ\Phi(t)=e^{\ii t\Lambda_j}Z_j$ simultaneously for all $a$ and $j$. The processes $t\mapsto I_a\circ\Phi(t)$ and $t\mapsto Z_j\circ\Phi(t)$ admit the continuous modifications $t\mapsto I_a$ and $t\mapsto e^{\ii t\Lambda_j}Z_j$, respectively.
\item[\textup{(iv)}] Under \textup{(E)}, each $u_k$ has a version with continuous trajectories, to which $u^m_k$ converges in $L^2(\Omega;C([-T,T]))$, for every $T$. Moreover, for $m\ge|k|$, the integrated nonlinearity $R^m_k(t)=\int_0^tN^m_k(u^m(s))\,ds$ converges in $L^2(\Omega;C([-T,T]))$ to a continuous process $R_k$, and almost surely, for every $t$,
\begin{equation}\label{I:eq:int}
 u_k(t)=g_k+\ii k^2\int_0^tu_k(s)\,ds+\ii q\,R_k(t).
\end{equation}
\end{resultitems}
\end{theoreme}
The dependence of the trajectory on the initial noise is measurable, which gives a strong solution in the probabilistic sense. Equation~\eqref{I:eq:int} identifies $R_k$ by taking a limit along the Galerkin trajectories. Theorem~\ref{I:th:principal}(iii) gives a second description of $R_k$ using the limiting trajectory alone.

\subsection{The main theorem}

We now specify the observables for the cubic equation. The last assertion addresses a further question. Once the limiting path is known, can we recover the integrated nonlinearity without following the Galerkin paths that produced it?\par\nopagebreak[3]
\begin{theoreme}[main theorem]\label{I:th:principal}
Let $q>0$.
\begin{resultitems}
\item[\textup{(i)}] The family formed by the values $\Delta(\lambda)$, $\lambda\in\mathbb Q$, of the discriminant of white noise, the centers $t_i$ and squared half-widths $\varrho_i$ of its gaps, its coordinates $Z_j$ and its frequencies $\Lambda_j$ satisfies \textup{(S)}, \textup{(T)} and \textup{(C)}, and the Galerkin flows \eqref{I:eq:gal} satisfy \textup{(E)}. The conclusions of Theorems~\ref{I:th:conv}, \ref{I:th:traj} and~\ref{I:th:flot} therefore hold.
\item[\textup{(ii)}] For all $k\in\Z$ and $T<\infty$, there is $C$ such that, for every $m\ge0$ and every $a\in(0,1]$,
\[
 \E\sup_{\substack{s,t\in[-T,T]\\|t-s|\le a}}\big|u^m_k(t)-u^m_k(s)\big|^2\le C\,a^{1/6}.
\]
\item[\textup{(iii)}] For all $k\in\Z$, $T<\infty$ and $p<\infty$, there are $K_*$ and $C$ such that, for every $K\ge K_*$,
\[
 \sup_{|t|\le T}\Big\|R_k(t)-\int_0^tN^K_k\big(P_Ku(s)\big)\,ds\Big\|_{L^p}\le C\,K^{-1/5},\qquad P_Ku(s)=\big(u_j(s)\big)_{|j|\le K},
\]
where $N^K_k$ is the renormalized nonlinearity of rank $K$ defined in \eqref{I:eq:galk}.
\end{resultitems}
\end{theoreme}
Section~\ref{I:sec:prog} explains how Parts~\partref{II}--\partref{VI} imply this theorem. The result selects the limit of the stated Galerkin scheme. Uniqueness for the resulting integral equation remains open.

\section{The Galerkin flows}
\begin{lemme}\label{I:lem:flot}
Let $m\ge0$.
\begin{resultitems}
\item[\textup{(i)}] For every $g$, the solution of \eqref{I:eq:galk} is global, and $M_m$ is conserved. The map $(t,g)\mapsto\Phi_m(t)g$ is continuous from $\R\times\Omega$ to $\Omega$, and $\Phi_m(t+s)=\Phi_m(t)\circ\Phi_m(s)$.
\item[\textup{(ii)}] Each $\Phi_m(t)$ preserves $\mu$.
\item[\textup{(iii)}] For $1\le p<\infty$, $(U_m(t))_{t\in\R}$ is a strongly continuous group of isometries of $L^p$. It is unitary on $L^2$. For measurable $Y_1,\dots,Y_r$ and Borel $F$, $U_m(t)F(Y_1,\dots,Y_r)=F(U_m(t)Y_1,\dots,U_m(t)Y_r)$; in particular $U_m(t)(YY')=(U_m(t)Y)(U_m(t)Y')$.
\end{resultitems}
\end{lemme}
\begin{proof}
(i) The vector field of \eqref{I:eq:galk} is polynomial on $\C^{2m+1}$, hence locally Lipschitz. For $u=P_mu$, we have $\sum_{|k|\le m}\overline{u_k}\,(P_m(|u|^2u))_k=\int_{\mathbb T}|u|^4$. Hence
\[
 \frac{d}{dt}M_m(u)=2\,\Re\sum_{|k|\le m}\overline{u_k}\,\dot u_k
   =2\,\Re\Big(\ii\Big[\sum_kk^2|u_k|^2+q\int_{\mathbb T}|u|^4-2qM_m(u)^2\Big]\Big)=0 .
\]
The solution stays on a compact sphere, so it is global. Continuous dependence on $(t,\text{data})$ and the flow property are those of ordinary differential equations. Continuity for the product topology follows, since $\Phi_m(t)$ acts on finitely many coordinates only.

(ii) Set $H(u)=\sum_{|k|\le m}k^2|u_k|^2+\frac q2\int_{\mathbb T}|u|^4-qM_m(u)^2$ for $u=P_mu$. It is a real function, and \eqref{I:eq:galk} reads $\dot u_k=\ii\,\partial H/\partial\overline{u_k}$. The divergence of the vector field, computed in the coordinates $(u_k,\overline{u_k})$, is
\[
 \sum_{|k|\le m}\Big(\frac{\partial}{\partial u_k}\,\ii\frac{\partial H}{\partial\overline{u_k}}
        +\frac{\partial}{\partial\overline{u_k}}\,\overline{\ii\frac{\partial H}{\partial\overline{u_k}}}\Big)
 =\sum_{|k|\le m}\Big(\ii\frac{\partial^2H}{\partial u_k\partial\overline{u_k}}-\ii\frac{\partial^2H}{\partial\overline{u_k}\partial u_k}\Big)=0 .
\]
By Liouville's theorem, the flow preserves Lebesgue measure on $\C^{2m+1}$. It preserves $M_m$ by (i), hence also the measure with density $\pi^{-(2m+1)}e^{-M_m}$, which is the law of $(g_k)_{|k|\le m}$. The other coordinates are fixed and independent of these. Hence $\Phi_m(t)$ preserves $\mu$.

(iii) By (ii), $U_m(t)$ is well defined on equivalence classes and isometric on each $L^p$. The group property comes from (i), and $U_m(t)$ is invertible with inverse $U_m(-t)$. A surjective isometry of $L^2$ is unitary. The composition formula is immediate. For strong continuity, let $Y$ be a bounded continuous function of finitely many coordinates. By (i), $Y\circ\Phi_m(t)\to Y$ everywhere as $t\to0$, and dominated convergence gives $\nn{U_m(t)Y-Y}_p\to0$. These functions are dense in $L^p$, $p<\infty$, and the $U_m(t)$ are isometries. Continuity at $0$ therefore extends to all of $L^p$, and then to every $t$ by the group property.
\end{proof}

By Stone's theorem, $U_m(t)=e^{tA_m}$ on $L^2$, where $A_m$ is skew-adjoint with domain $D(A_m)$. We write $\langle\cdot,\cdot\rangle$ for the inner product of $L^2$.

\section{Asymptotic derivatives}
\subsection{A dual criterion}
To verify (T) we need to control the error $A_mY_m-G_m$ after integration along the flow. Integration in time puts the test vector in the domain of $A_m$. We can therefore measure this error in the dual of the graph norm, even when its $L^2$ norm grows with $m$.
\begin{proposition}[dual criterion]\label{I:prop:dual}
Let $Y,G\in L^2$. Assume there exist $Y_m\in D(A_m)$ and $G_m\in L^2$ such that $Y_m\to Y$ and $G_m\to G$ in $L^2$, and
\begin{equation}\label{I:eq:dual}
 \delta_m:=\sup\big\{|\langle v,A_mY_m-G_m\rangle|\ :\ v\in D(A_m),\ \nn v_2+\nn{A_mv}_2\le1\big\}\ \longrightarrow\ 0 .
\end{equation}
Then $G$ is an asymptotic derivative of $Y$.
\end{proposition}
\begin{proof}
Fix $T$ and take $|t|\le T$. Since $Y_m\in D(A_m)$, the fundamental theorem of calculus gives $U_m(t)Y_m-Y_m=\int_0^tU_m(s)A_mY_m\,ds$. Subtracting the proposed integral, we obtain
\[
 D_m(t):=U_m(t)Y_m-Y_m-\int_0^tU_m(s)G_m\,ds=\int_0^tU_m(s)\big(A_mY_m-G_m\big)\,ds .
\]
The gain comes from integrating the test vector. Indeed, for a unit vector $w\in L^2$, set $v_t=\int_0^tU_m(-s)w\,ds$. Unitarity gives $\langle w,U_m(s)x\rangle=\langle U_m(-s)w,x\rangle$ and hence $\langle w,D_m(t)\rangle=\langle v_t,A_mY_m-G_m\rangle$. Although $w$ need not lie in the domain of the generator, its time integral does. To see this, apply $U_m(h)$ to the integral defining $v_t$ and translate the integration interval. In the difference quotient only the two end intervals remain. Strong continuity then gives $v_t\in D(A_m)$ and $A_mv_t=w-U_m(-t)w$.

Thus $\nn{v_t}_2\le|t|$ and $\nn{A_mv_t}_2\le2$, uniformly in the choice of the test vector. The hypothesis gives $|\langle w,D_m(t)\rangle|\le(T+2)\delta_m$. Taking the supremum over unit vectors yields $\sup_{|t|\le T}\nn{D_m(t)}_2\le(T+2)\delta_m$. To return to the original observables, we use the isometry once more,
\[
 \Big\|U_m(t)Y-Y-\int_0^tU_m(s)G\,ds-D_m(t)\Big\|_2\le2\nn{Y-Y_m}_2+T\nn{G-G_m}_2 .
\]
Both errors vanish uniformly for $|t|\le T$.
\end{proof}

\subsection{From an asymptotic derivative to a rotation}

The derivative of a rotating coordinate involves a random frequency, which may itself vary along the approximating flow. Asymptotic invariance of the frequency suffices to control this variation.\par\nopagebreak[3]
\begin{proposition}[rotation]\label{I:prop:rot}
Let $Z\in L^8$ be complex and $\Lambda\in L^8$ real. Assume that $\Lambda$ is asymptotically invariant and that $\ii\Lambda Z$ is an asymptotic derivative of $Z$. Then, for every $T<\infty$,
\begin{equation}\label{I:eq:rot}
 \lim_{m\to\infty}\ \sup_{|t|\le T}\big\|U_m(t)Z-e^{\ii t\Lambda}Z\big\|_2=0 .
\end{equation}
\end{proposition}
\begin{proof}
Fix $T$. We compare the evolution of $Z$ with the rotation at its initial frequency. The difference $\psi_m(t)=U_m(t)Z-e^{\ii t\Lambda}Z$ depends continuously on $t$ in $L^2$ and satisfies $\nn{\psi_m(t)}_8\le2\nn Z_8$. The asymptotic derivative hypothesis gives
\[
 U_m(t)Z=Z+\ii\int_0^tU_m(s)(\Lambda Z)\,ds+r_m(t),\qquad \rho_m:=\sup_{|t|\le T}\nn{r_m(t)}_2\to0 .
\]
The exact rotation satisfies $e^{\ii t\Lambda}Z=Z+\ii\int_0^t\Lambda e^{\ii s\Lambda}Z\,ds$ both pointwise and in $L^2$, since $\Lambda Z\in L^4$. Lemma~\ref{I:lem:flot}(iii) gives $U_m(s)(\Lambda Z)=(U_m(s)\Lambda)(U_m(s)Z)$. Subtracting the two integral equations separates the change of frequency from the error in the rotating coordinate,
\begin{equation}\label{I:eq:psi}
 \psi_m(t)=\ii\int_0^t\Big[\big(U_m(s)\Lambda-\Lambda\big)\,U_m(s)Z+\Lambda\,\psi_m(s)\Big]\,ds+r_m(t).
\end{equation}
\emph{Variation of the frequency.} Hölder's inequality and the fact that $U_m(s)$ is an isometry on $L^4$ give $\nn{(U_m(s)\Lambda-\Lambda)U_m(s)Z}_2\le\nn{U_m(s)\Lambda-\Lambda}_4\nn Z_4$. To exploit asymptotic invariance we interpolate between $L^2$ and $L^8$,
\[
 \nn{U_m(s)\Lambda-\Lambda}_4\le\nn{U_m(s)\Lambda-\Lambda}_2^{1/3}\,\nn{U_m(s)\Lambda-\Lambda}_8^{2/3}\le\nn{U_m(s)\Lambda-\Lambda}_2^{1/3}\,(2\nn\Lambda_8)^{2/3}.
\]
Since $\Lambda$ is asymptotically invariant, we conclude that $\lambda_m:=\sup_{|s|\le T}\nn{(U_m(s)\Lambda-\Lambda)U_m(s)Z}_2\to0$.

\emph{Localization in frequency.} We have no uniform bound on the coefficient $\Lambda$ of the remaining error. Fix $A>0$ and let $\chi_A=\mathbf 1_{\{|\Lambda|\le A\}}$. This cutoff depends only on the initial field $g$, so we may take it through the time integral in \eqref{I:eq:psi}. After multiplication by $\chi_A$, the bound $\nn{\chi_A\Lambda\psi_m(s)}_2\le A\nn{\chi_A\psi_m(s)}_2$ shows that the continuous function $f_m(t)=\nn{\chi_A\psi_m(t)}_2$ satisfies, for $|t|\le T$,
\[
 f_m(t)\le T\lambda_m+\rho_m+A\Big|\int_0^tf_m(s)\,ds\Big| .
\]
Applying Gronwall's lemma in both time directions gives $\sup_{|t|\le T}f_m(t)\le(T\lambda_m+\rho_m)e^{AT}$. For fixed $A$ this upper bound vanishes as $m\to\infty$.

\emph{Removal of the cutoff.} On the complementary event, Hölder's inequality gives $\nn{(1-\chi_A)\psi_m(t)}_2\le\mu(|\Lambda|>A)^{1/4}\nn{\psi_m(t)}_4\le2\,\mu(|\Lambda|>A)^{1/4}\nn Z_4$ uniformly in $m$ and $t$. Combining the two estimates yields
\[
 \limsup_{m\to\infty}\ \sup_{|t|\le T}\nn{\psi_m(t)}_2\le2\,\mu(|\Lambda|>A)^{1/4}\nn Z_4 .
\]
The right-hand side tends to zero as $A\to\infty$.
\end{proof}

\section{Proof of Theorems \ref{I:th:conv} and \ref{I:th:traj}}
Assume (S), (T), (C). Enumerate $\Sp=(S_1,S_2,\dots)$. For $t\in\R$, define $S_i(t)$ by $S_i(t)=I_a$ if $S_i=I_a$, and $S_i(t)=e^{\ii t\Lambda_j}Z_j$ if $S_i=Z_j$. By (T) and Proposition~\ref{I:prop:rot}, for every $i$ and every $T$,
\begin{equation}\label{I:eq:transport}
 \lim_{m\to\infty}\ \sup_{|t|\le T}\nn{U_m(t)S_i-S_i(t)}_2=0 .
\end{equation}

\begin{lemme}[approximation]\label{I:lem:approx}
Under \textup{(C)}, for every $k$ and every $\varepsilon>0$, there exist $n\ge1$ and a bounded Lipschitz function $F$ of the first $n$ coordinates $(S_1,\dots,S_n)$, seen in a Euclidean space, such that $\nn{g_k-F(S_1,\dots,S_n)}_2\le\varepsilon$.
\end{lemme}
\begin{proof}
Put $\mathcal G_n=\sigma(S_1,\dots,S_n)$. The $\sigma$-algebras $\mathcal G_n$ increase to $\sigma(\Sp)$, and completeness gives $g_k=\E[g_k\,|\,\sigma(\Sp)]$ almost surely. By martingale convergence, $\E[g_k\,|\,\mathcal G_n]\to g_k$ in $L^2$. Thus observing finitely many coordinates suffices up to an arbitrarily small error.

It remains to make the approximating function Lipschitz. By the Doob--Dynkin lemma, $\E[g_k\,|\,\mathcal G_n]=f_n(S_1,\dots,S_n)$ for a Borel function $f_n$ square integrable with respect to the law $\nu_n$ of $(S_1,\dots,S_n)$. This is a finite Borel measure on a Euclidean space. Compactly supported continuous functions are dense in $L^2(\nu_n)$, and each can be approximated uniformly by Lipschitz functions of compact support. Choose $n$ so that the conditional expectation contributes less than $\varepsilon/2$ to the error, and then choose $F$ to account for the remaining $\varepsilon/2$.
\end{proof}

\begin{proof}[Proof of Theorem \ref{I:th:conv}]
Fix $k$ and $T$. Given $\varepsilon$, choose $n$ and $F$ as in Lemma~\ref{I:lem:approx}. Write $\mathrm{Lip}(F)$ for a Lipschitz constant of $F$ with respect to the $\ell^1$ norm. The approximation was made at time zero. By Lemma~\ref{I:lem:flot}(iii) its cost is unchanged at any later or earlier time. In particular, for $|t|\le T$,
\[
 \nn{u^m_k(t)-F(U_m(t)S_1,\dots,U_m(t)S_n)}_2=\nn{U_m(t)\big(g_k-F(S_1,\dots,S_n)\big)}_2\le\varepsilon .
\]
Moreover
\[
 \nn{F(U_m(t)S_1,\dots,U_m(t)S_n)-F(S_1(t),\dots,S_n(t))}_2\le\mathrm{Lip}(F)\sum_{i=1}^n\nn{U_m(t)S_i-S_i(t)}_2 ,
\]
which tends to zero uniformly in $|t|\le T$ by \eqref{I:eq:transport}. The term $F(S_1(t),\dots,S_n(t))$ does not depend on $m$. Hence
\[
 \limsup_{m,m'\to\infty}\ \sup_{|t|\le T}\nn{u^m_k(t)-u^{m'}_k(t)}_2\le2\varepsilon .
\]
We let $\varepsilon$ tend to zero.
\end{proof}

\begin{proof}[Proof of Theorem \ref{I:th:traj}]
Fix $k$ and $T$. We first compare the trajectories on a finite grid and then control the oscillation between grid points. Choose $a>0$ so that $T/a$ is an integer and set $t_i=ia$ for $|i|\le T/a$. Write $X=u^m_k-u^n_k$ and $\mathrm{osc}^m_a=\sup\{|u^m_k(t)-u^m_k(s)|:s,t\in[-T,T],|t-s|\le a\}$. For each $t\in[-T,T]$ there is a grid point $t_i$ within distance $a$. Consequently $|X(t)|\le|X(t_i)|+\mathrm{osc}^m_a+\mathrm{osc}^n_a$. Squaring and taking the supremum gives
\[
 \E\sup_{|t|\le T}|X(t)|^2\le3\sum_{|i|\le T/a}\E|X(t_i)|^2+3\,\E(\mathrm{osc}^m_a)^2+3\,\E(\mathrm{osc}^n_a)^2 .
\]
Keep $a$ fixed while $m,n\to\infty$. The sum contains only finitely many terms, each of which vanishes in the limit by \eqref{I:eq:cauchy}. Thus $\limsup_{m,n}\E\sup_{|t|\le T}|X|^2\le6\limsup_m\E(\mathrm{osc}^m_a)^2$. We can now send $a$ to zero by (E).
\end{proof}

\section{Proof of Theorem \ref{I:th:flot}}
Assume (S), (T), (C). By \eqref{I:eq:cauchy}, $u^m_k(t)$ converges in $L^2$ to a limit $u_k(t)$, uniformly in $|t|\le T$. We choose representatives and set $\Phi(t)g=(u_k(t)(g))_k$.

\emph{(i) Preservation of the law.} Restrict attention to finitely many modes. Under $\mu$ the vector $(u^m_k(t))_k$ has the law of $(g_k)_k$ for every cutoff and converges in $L^2$ to $(u_k(t))_k$. It follows that $\Phi(t)_*\mu$ and $\mu$ agree on all cylinder sets, so $\Phi(t)_*\mu=\mu$. In particular $Y\circ\Phi(t)$ depends only on the equivalence class of $Y$, and $Y\mapsto Y\circ\Phi(t)$ is an isometry on $L^2$.

We prove convergence of the composition operators first on cylinder functions $Y=F(g_{k_1},\dots,g_{k_r})$ with $F$ bounded and Lipschitz. For these functions,
\[
 \nn{U_m(t)Y-Y\circ\Phi(t)}_2\le\mathrm{Lip}(F)\sum_{i\le r}\nn{u^m_{k_i}(t)-u_{k_i}(t)}_2\ \longrightarrow\ 0
\]
uniformly for $|t|\le T$. Such functions are dense in $L^2$. For $Y\in L^2$ and any approximant $Y'$ of this form, the two isometries give $\nn{U_m(t)Y-Y\circ\Phi(t)}_2\le2\nn{Y-Y'}_2+\nn{U_m(t)Y'-Y'\circ\Phi(t)}_2$. Taking the limit first in the cutoff and then in the approximation proves (i).

\emph{(ii) The group law.} Write $U(t)Y=Y\circ\Phi(t)$. To pass to the limit in a product of two operators, we first hold the argument of the outer operator fixed. For $Y\in L^2$ and real $s,t$, write
\[
 U_m(t+s)Y=U_m(t)U_m(s)Y=U_m(t)\big(U_m(s)Y-U(s)Y\big)+U_m(t)U(s)Y .
\]
The first term tends to zero by the isometry and (i). In the second term the argument is fixed, so (i) gives the limit $U(t)U(s)Y$. The left-hand side converges to $U(t+s)Y$. This proves $U(t+s)=U(t)U(s)$, with $U(0)=I$. Each $U(t)$ is therefore a surjective isometry with inverse $U(-t)$. Strong continuity follows as well. For each $Y$, the map $t\mapsto U(t)Y$ is the locally uniform limit of the continuous maps $t\mapsto U_m(t)Y$.

To recover the flow law, take $Y=g_k$. The identity $U(t+s)g_k=U(t)(U(s)g_k)$ gives $u_k(t+s)=u_k(s)\circ\Phi(t)$ almost surely. Intersecting these events over the countable set of indices $k$ proves $\Phi(t+s)=\Phi(s)\circ\Phi(t)$ almost surely for the prescribed pair of times.

\emph{(iii) The coordinate processes.} Part (i) gives $U_m(t)S_i\to S_i\circ\Phi(t)$ in $L^2$, while \eqref{I:eq:transport} gives $U_m(t)S_i\to S_i(t)$. At any fixed $t$, uniqueness of the $L^2$ limit implies $S_i\circ\Phi(t)=S_i(t)$ almost surely, simultaneously for all $i$ by countability. The exceptional set may still depend on $t$. On the other hand, the paths $t\mapsto S_i(t)$ are continuous on the common event where all initial coordinates and frequencies are finite. They give the required continuous modifications.

\emph{(iv) The integral equation.} Assume (E). By \eqref{I:eq:cauchytraj} the sequence $(u^m_k)_m$ is Cauchy in the Banach space $L^2(\Omega;C([-T,T]))$. Evaluation at a fixed time is continuous in the uniform norm, so its limit $\tilde u_k$ satisfies $\tilde u_k(t)=u_k(t)$ almost surely for each $t$. This gives a continuous version of $u_k$, which we continue to denote by $u_k$. For $m\ge|k|$ we integrate \eqref{I:eq:galk} to obtain, for every $t$,
\[
 \ii q\,R^m_k(t)=u^m_k(t)-g_k-\ii k^2\int_0^tu^m_k(s)\,ds .
\]
The right-hand side converges in $L^2(\Omega;C([-T,T]))$ to $u_k(t)-g_k-\ii k^2\int_0^tu_k(s)\,ds$, since
\[
 \sup_{|t|\le T}\Big|\int_0^t(u^m_k-u_k)\,ds\Big|\le T\sup_{|s|\le T}|u^m_k(s)-u_k(s)| .
\]
Hence $R^m_k$ converges in this space to a continuous process $R_k$, and \eqref{I:eq:int} holds almost surely for all $|t|\le T$, then for all $t$ by taking integer $T$.\hfill$\square$

\medskip\noindent\emph{Recovering the continuous spectral processes by time averaging.}
Under \textup{(E)}, use the trajectory version of $\Phi$ from (iv). It is jointly measurable in $(t,g)$, by measurability of the path map and continuity of evaluation in the product topology. For Borel representatives of the coordinates, Fubini's theorem on $[-n,n]$, followed by intersection over $n$ and $i$, gives an event of probability one on which $S_i(\Phi(s)g)=S_i(s)(g)$ for Lebesgue-almost every $s$, simultaneously for all $i$. On this event all the compositions are locally integrable in time. For all $t\in\R$ and $h>0$, the average of $I_a(\Phi(s)g)$ over $[t,t+h]$ equals $I_a(g)$, and
\[
 \left|\frac1h\int_t^{t+h}Z_j(\Phi(s)g)\,ds-e^{\ii t\Lambda_j(g)}Z_j(g)\right|
 \le \frac h2\,|\Lambda_j(g)Z_j(g)|.
\]
Indeed $|e^{\ii r\Lambda_j}-1|\le r|\Lambda_j|$ for $r\ge0$. Thus the time averages recover the continuous modifications at every time. Identifying the given Borel representatives evaluated at $\Phi(t)g$ with these limits at every time would require a further argument.

\begin{remarque}
Theorems~\ref{I:th:conv} and~\ref{I:th:flot} can be viewed as a version of the Trotter--Kato approximation theorem for composition groups. Hypothesis (T) identifies the limiting action of the generators on the spectral coordinates, and (C) gives density of functions of these coordinates. Unitarity makes the approximation error uniform in time. Since the density argument is qualitative, it gives no rate of convergence in the Galerkin cutoff.
\end{remarque}

\section{Verification of the hypotheses: proof of the main theorem}\label{I:sec:prog}
Theorem~\ref{I:th:principal} rests on the following two statements, proved in Parts \partref{II} to \partref{VI}.
\begin{itemize}
\item[\textbf{A.}] \emph{There exists a family satisfying \textup{(S)}, \textup{(T)} and \textup{(C)} for the Galerkin flows \eqref{I:eq:gal}.} For the family of Theorem~\ref{I:th:principal}(i), (S) and (T) are Theorem~\ref{IVQ:th:ST}, and (C) is Theorem~\ref{VF:th:C}.
\item[\textbf{B.}] \emph{Hypothesis \textup{(E)} holds for the Galerkin flows \eqref{I:eq:gal}.} Part \partref{VI-A} reduces it to a tail estimate for the integrated nonlinearity (Theorems~\ref{VIA:th:queue} and~\ref{VIA:th:E}), which Part \partref{VI-D} establishes with exponent $1/5$ (Proposition~\ref{VID:prop:queue} and Corollary~\ref{VID:cor:E}).
\end{itemize}
\begin{proof}[Proof of Theorem~\ref{I:th:principal}]
(i) By A, Theorems~\ref{I:th:conv} and~\ref{I:th:flot}(i)--(iii) apply. By A and B, so do Theorem~\ref{I:th:traj} and Theorem~\ref{I:th:flot}(iv). (ii) This is Corollary~\ref{VID:cor:E}. (iii) This is Corollary~\ref{VID:cor:NL}, with $K_*=\max(M_*,k^2)$, where $M_*$ is the threshold of Theorem~\ref{VID:th:rec} of that part. The corollary uses Theorem~\ref{I:th:flot}(iv), hence A and B. For $p<2$, one uses the bound for $p=2$.
\end{proof}

\textbf{The family used.} The defocusing cubic equation is integrable. It has a Lax pair whose spatial operator is the Zakharov--Shabat system. Let $b=(2\pi^2q)^{1/2}$. For a potential $u$ on $\mathbb T$ and an energy $\lambda$, we consider
\[
 \partial_x\Psi=\Big(-\ii\lambda\begin{pmatrix}1&0\\0&-1\end{pmatrix}+\begin{pmatrix}0&\ii b\,u\\-\ii b\,\bar u&0\end{pmatrix}\Big)\Psi,\qquad \Psi(0)=I .
\]
Under $\mu$, the primitive $x\mapsto\int_0^xu$ of white noise is a complex Brownian motion on $[0,1]$. The system therefore makes sense as a Stratonovich stochastic differential equation in the space variable, and the discriminant $\Delta(\lambda)=\operatorname{tr}\Psi(1,\lambda)$ is defined almost surely for all energies. The family used is the following.
\begin{itemize}
\item The $I_a$ are spectral invariants, namely the values of $\Delta$ at rational energies (Part \partref{II-A}) and the centers and squared half-widths of the gaps of the periodic spectrum (Part \partref{II-C}).
\item The $Z_j$ are complex coordinates of Birkhoff type, one per gap, built from the Dirichlet spectrum and its multipliers (Corollary~\ref{IVM:cor:Z}).
\item The number $\Lambda_j$ is the frequency of the $j$-th coordinate, increased by the constant $2\pi^2q^2/3$, common to all $j$, which comes from the Galerkin truncation (Corollary~\ref{IVQ:cor:F}).
\end{itemize}

Table~\ref{tab:plan} records the inputs to the proof above. The first three rows concern the same family of observables. The last two use a single estimate on the integrated drift.
\begin{center}
\small
\tableheading{plan}{Where the hypotheses enter the proof}
\begin{tabular}{@{}>{\raggedright}p{.18\textwidth}>{\raggedright}p{.39\textwidth}>{\raggedright\arraybackslash}p{.36\textwidth}@{}}
\toprule
Input & Established in & Use in Part~\partref{I}\\
\midrule
(S) Coordinates & Theorem~\ref{IVQ:th:ST}, using Corollary~\ref{IVM:cor:Z}, for $Z_j$ & Integrability of the observables and of the products $\Lambda_j Z_j$\\[4pt]
(T) Transport & Theorem~\ref{IIIC:th:inv}, for $\Delta$ and Theorem~\ref{IVQ:th:ST}, for the full family & Comparison on functions of the spectral data and the rotation law in Theorem~\ref{I:th:flot}(iii)\\[4pt]
(C) Completeness & Theorem~\ref{VF:th:C}, following the reconstruction in Table~\ref{tab:inverse} & Passage to the Fourier modes in Theorem~\ref{I:th:conv}\\[4pt]
(E) Equicontinuity & Theorem~\ref{VIA:th:E}, with the tail estimate of Proposition~\ref{VID:prop:queue} & Convergence of paths in Theorem~\ref{I:th:traj} and the integral equation in Theorem~\ref{I:th:flot}(iv)\\[4pt]
Tail estimate & Corollary~\ref{VID:cor:NL}, using the same proposition at fixed projection rank & Identification of $R_k$ from the limiting path in Theorem~\ref{I:th:principal}(iii)\\
\bottomrule
\end{tabular}
\end{center}
\endgroup

\groupetoc{II}{The transfer matrix of white noise}
\begingroup
\providecommand{\E}{}\renewcommand{\E}{\mathbb E}
\providecommand{\C}{}\renewcommand{\C}{\mathbb C}
\providecommand{\Z}{}\renewcommand{\Z}{\mathbb Z}
\providecommand{\R}{}\renewcommand{\R}{\mathbb R}
\providecommand{\ii}{}\renewcommand{\ii}{\mathrm i}
\providecommand{\Sym}{}\renewcommand{\Sym}{\operatorname{Sym}}
\providecommand{\bk}{}\renewcommand{\bk}[1]{\langle#1\rangle}
\providecommand{\un}{}\renewcommand{\un}{\mathbf 1}
\providecommand{\fJ}{}\renewcommand{\fJ}{\mathfrak J}
\providecommand{\tn}{}\renewcommand{\tn}[1]{|\!|\!|#1|\!|\!|}
\renewcommand{\Im}{\operatorname{Im}}
\debutpartie{II-A}{Wick expansion of the transfer matrix and the discriminant}{1}
\noindent We begin with a spatial interval and a complex energy $\lambda$. Iterating the transfer equation orders the points of the interval. This ordering makes each term a multiple Gaussian integral and gives the factorial decay needed to sum the series. Taking the trace over one period then gives the discriminant in the form needed for the generator calculation in Part~\partref{III-C}.

\section{Multiple integrals}\label{IIA:sec:integrals}
We write $u=\sum_kg_ke_k$ formally, with $e_k(x)=e^{2\pi\ii kx}$ and $g_k$ independent standard complex Gaussians under $\mu$. We use the notation of Parts~\partref{III-A} and \partref{III-B} for index lists $z=(K;L)$, Wick monomials, the isometry $\iota$ on symmetric tensors and the symmetrization operator $\Sym$.

\subsection{Kernels in position}
For $n_+,n_-\ge0$, a \emph{kernel} is a function $k\in L^2([0,1]^{n_+}\times[0,1]^{n_-})$, written $k(s;t)$. Its Fourier coefficients are
\[
 \hat k(K;L)=\int k(s;t)\prod_{i=1}^{n_+}e^{2\pi\ii k_is_i}\prod_{j=1}^{n_-}e^{-2\pi\ii l_jt_j}\,ds\,dt,
\]
and $\|\hat k\|_{\ell^2}=\|k\|_{L^2}$. We set
\[
 I(k)=\sqrt{n_+!\,n_-!}\;\iota(\hat k)\ \in L^2(\mu).
\]
This is the formal integral of $k$ against the Wick product of the $u(s_i)$ and the $\bar u(t_j)$. The tensor of coefficients of $I(k)$ is $\sqrt{n_+!n_-!}\Sym\hat k$. We write $k\circ\sigma$ for the kernel $k$ permuted by $\sigma\in S_{n_+}\times S_{n_-}$, and $k^*(s;t)=\overline{k(t;s)}$, of bidegree $(n_-,n_+)$.
\begin{lemme}\label{IIA:lem:I}\leavevmode\par\nobreak
\begin{resultitems}
\item[\textup{(i)}] For two kernels of the same bidegree, $\bk{I(k),I(k')}=\sum_\sigma\bk{k,k'\circ\sigma}_{L^2}$. Two kernels of different bidegrees give orthogonal variables. In particular $\|I(k)\|\le\sqrt{n_+!n_-!}\,\|k\|$.
\item[\textup{(ii)}] We have $\overline{I(k)}=I(k^*)$.
\item[\textup{(iii)}] Let $y$ be the tensor of coefficients of $I(k)$ and $p\in\Z$. The tensor $\sqrt{n_+}\,y(p,\cdot)$, of bidegree $(n_+-1,n_-)$, is the tensor of coefficients of $\sum_{j=1}^{n_+}I(k^j_p)$, where $k^j_p$ is the Fourier coefficient of $k$ in its $j$-th holomorphic variable: $k^j_p=\int_0^1k|_{s_j=\varsigma}\,e^{2\pi\ii p\varsigma}\,d\varsigma$. Likewise for the antiholomorphic variables, with $e^{-2\pi\ii p\varsigma}$.
\end{resultitems}
\end{lemme}
\begin{proof}
(i) We have $\bk{I(k),I(k')}=n_+!n_-!\bk{\Sym\hat k,\Sym\hat k'}=n_+!n_-!\bk{\hat k,\Sym\hat k'}=\sum_\sigma\bk{\hat k,\hat k'\circ\sigma}$, and permuting variables of the same type commutes with the Fourier transform. We conclude by Parseval's identity. (ii) Here $\overline{w_{\alpha,\beta}}=w_{\beta,\alpha}$, and $\widehat{k^*}(K;L)=\overline{\hat k(L;K)}$. (iii) By partial symmetrization, $(\Sym\hat k)(p,K';L)=\frac1{n_+}\sum_j\Sym'\big[\hat k\text{ with its $j$-th holomorphic argument equal to }p\big]$, where $\Sym'$ symmetrizes the other arguments. The bracket is $\widehat{k^j_p}$, and $\sqrt{n_+}\sqrt{n_+!n_-!}/n_+=\sqrt{(n_+-1)!n_-!}$.
\end{proof}

\subsection{Ordered kernels}
A \emph{word} is a sequence $w=(\varepsilon_1,\dots,\varepsilon_n)$ of signs, with $n_+$ signs $+$ and $n_-$ signs $-$. Its \emph{chamber} $C_w$ is the set of $(s;t)$ such that $s_1<\dots<s_{n_+}$, $t_1<\dots<t_{n_-}$, and such that, the $n$ points being arranged in increasing order $x_1<\dots<x_n$, the point $x_i$ is an $s$ if $\varepsilon_i=+$ and a $t$ if $\varepsilon_i=-$. A kernel vanishing outside $C_w$ is called \emph{ordered with word $w$}. We write it as a function of $x=(x_1<\dots<x_n)$.
\begin{lemme}[isometry]\label{IIA:lem:ordre}
If $k$ and $k'$ are ordered with words $w$ and $w'$, of the same bidegree, then $\bk{I(k),I(k')}=\bk{k,k'}_{L^2}$ if $w=w'$, and $\bk{I(k),I(k')}=0$ otherwise. In particular $\|I(k)\|=\|k\|_{L^2}$.
\end{lemme}
\begin{proof}
Almost every point $(s;t)$ has its $n$ coordinates distinct. Such a point belongs to exactly one of the images $\sigma(C_{w''})$, where $w''$ ranges over words and $\sigma$ over permutations. Indeed, $w''$ is the sequence of types in increasing order, and $\sigma$ sorts each family. The supports of $k$ and of $k'\circ\sigma$ are therefore disjoint, up to a null set, unless $w=w'$ and $\sigma=\mathrm{id}$. We apply Lemma~\ref{IIA:lem:I}(i).
\end{proof}
This is the Itô isometry for iterated integrals, written without stochastic calculus.

\subsection{Translation}
For a trigonometric polynomial $f=\sum f_ke_k$ and a list $z$, we write $f^z=\prod_if_{z_i}\prod_j\overline{f_{z^-_j}}$, and $Y(\cdot+f)$ for the function $g\mapsto Y(g+f)$, where $g+f$ denotes $(g_k+f_k)_k$.
\begin{proposition}[translation]\label{IIA:prop:transl}
Let $Y\in L^2(\mu)$, with coefficients $y=(y_{n_+,n_-})$, and let $f$ be a trigonometric polynomial. Then $Y(\cdot+f)$ is integrable and
\[
 \E\,Y(g+f)=\sum_{n_+,n_-}\frac1{\sqrt{n_+!\,n_-!}}\sum_zy_{n_+,n_-}(z)\,f^z,
\]
the series being absolutely convergent, with sum of moduli $\le\|Y\|_2\,e^{\|f\|_2^2}$. For $Y=I(k)$, $\E\,I(k)(g+f)=\int k(s;t)\prod_if(s_i)\prod_j\overline{f(t_j)}\,ds\,dt$. The function $f\mapsto\E\,Y(g+f)$ determines $Y$.
\end{proposition}
\begin{proof}
The law of $g+f$ has density, with respect to $\mu$, $\varrho_f=\prod_k\exp(\bar f_kg_k+f_k\bar g_k-|f_k|^2)$, a finite product. By the generating function of Lemma~\ref{IIIA:lem:wick}, $\varrho_f=\sum_{\alpha,\beta}\bar f^\alpha f^\beta\,w_{\alpha,\beta}/(\alpha!\beta!)$ in $L^2(\mu)$, with norm $e^{\|f\|^2}$, where $\|f\|^2=\sum|f_k|^2$. Hence $Y\varrho_f\in L^1$ and $\E\,Y(g+f)=\E[Y\varrho_f]=\bk{\varrho_f,Y}$. Moreover,
\[
 \bk{\varrho_f,Y}=\sum_{\alpha,\beta}\frac{f^\alpha\bar f^\beta}{\alpha!\,\beta!}\bk{w_{\alpha,\beta},Y},\qquad\bk{w_{\alpha,\beta},\iota(y)}=\sqrt{n_+!\,n_-!}\;y(\alpha;\beta),
\]
where $y(\alpha;\beta)$ is the value of $y$ on the lists with occupations $(\alpha,\beta)$. There are $n_+!n_-!/(\alpha!\beta!)$ such lists. This gives the formula. By Cauchy--Schwarz, the sum of moduli in bidegree $(n_+,n_-)$ is at most $\|y_{n_+,n_-}\|\,\|f\|^{n_++n_-}/\sqrt{n_+!n_-!}$, and $\sum\|f\|^{2(n_++n_-)}/(n_+!n_-!)=e^{2\|f\|^2}$. For $Y=I(k)$, $y=\sqrt{n_+!n_-!}\Sym\hat k$ and $\sum_z\hat k(z)f^z=\int k\prod f\prod\bar f$ by Parseval. Finally, for $f$ with modes in a finite box, the series is a power series in the variables $f_k,\bar f_k$. Its coefficients, and hence all the $y(\alpha;\beta)$, are determined by its sum.
\end{proof}

\subsection{Two tools}
\begin{lemme}[Fourier tail]\label{IIA:lem:queue}
Let $\Phi:[0,1]\to\mathcal H$ take values in a Hilbert space, with $\|\Phi(s)\|^2\le\mathsf L$ and $\|\Phi(s)-\Phi(t)\|^2\le\mathsf L\,|s-t|$ for all $s,t$. Let $\hat\Phi(p)=\int_0^1\Phi(s)e^{2\pi\ii ps}ds$. Then, for every $R\ge1$, $\sum_{|p|\ge R}\|\hat\Phi(p)\|^2\le5\mathsf L/(2R)$.
\end{lemme}
\begin{proof}
Extend $\Phi$ by periodicity. For $0<\tau<1$, $\|\Phi(s+\tau)-\Phi(s)\|^2\le\mathsf L\tau$ if $s\le1-\tau$, and $\le4\mathsf L$ otherwise. Hence $\int_0^1\|\Phi(s+\tau)-\Phi(s)\|^2ds\le5\mathsf L\tau$, that is, by Parseval, $\sum_p|e^{2\pi\ii p\tau}-1|^2\|\hat\Phi(p)\|^2\le5\mathsf L\tau$. We average over $\tau\in[0,1/R]$. For $|p|\ge R$, we have $R\int_0^{1/R}|e^{2\pi\ii p\tau}-1|^2d\tau=2-2\frac{\sin(2\pi p/R)}{2\pi p/R}\ge1$, and $R\int_0^{1/R}5\mathsf L\tau\,d\tau=5\mathsf L/(2R)$.
\end{proof}
\textbf{Hypercontractivity} (Nelson \cite{Nel73}; see \cite{Jan97}, Chapter 5). If $Y$ is real and lies in the Wiener chaos of order $n$ of a Gaussian family, then $\|Y\|_p\le(p-1)^{n/2}\|Y\|_2$ for $2\le p<\infty$. The variables $\iota(c)$, $c$ of bidegree $(n_+,n_-)$, lie in the complexified chaos of order $n=n_++n_-$ of the family of real and imaginary parts of the $g_k$. Indeed, they are limits of polynomials of degree $n$ orthogonal to the polynomials of lower degree. Separating real and imaginary parts, we obtain
\begin{equation}\label{IIA:eq:hyper}
 \|\iota(c)\|_p\le2\,(p-1)^{n/2}\,\|c\|\qquad(2\le p<\infty).
\end{equation}

\section{The deterministic transfer matrix}
Let $b>0$, $\lambda\in\C$, and $f\in L^2(0,1)$. The Zakharov--Shabat system with potential $bf$ is
\[
 \partial_xF=\big(-\ii\lambda\sigma_3+\ii b\,Q[f]\big)F,\qquad F(0)=I,\qquad\sigma_3=\begin{pmatrix}1&0\\0&-1\end{pmatrix},\quad Q[f]=\begin{pmatrix}0&f\\-\bar f&0\end{pmatrix}.
\]
We write $F_{\rm det}(x,\lambda;f)$ for its solution, $E(x)=e^{-\ii\lambda x\sigma_3}$, and $e_{11},e_{12},e_{21},e_{22}$ for the matrix units.

For $n\ge0$ and $\varepsilon\in\{+,-\}$, let $w(n,\varepsilon)$ be the alternating word of length $n$ whose \emph{last} sign is $\varepsilon$. We define the ordered kernel, with word $w(n,\varepsilon)$,
\begin{equation}\label{IIA:eq:noyau}
 k_{n,\varepsilon}^{x,\lambda}(x_1,\dots,x_n)=\un_{0<x_1<\dots<x_n<x}\ \exp\Big(2\ii\lambda\sum_{i=1}^n\varepsilon_ix_i\Big),
\end{equation}
and $J_{n,\varepsilon}(x,\lambda;f)=\int k^{x,\lambda}_{n,\varepsilon}\prod_{i:\varepsilon_i=+}f(x_i)\prod_{i:\varepsilon_i=-}\overline{f(x_i)}\,dx$, with $J_{0,\pm}=1$.
\begin{lemme}\label{IIA:lem:det}\leavevmode\par\nobreak
\begin{resultitems}
\item[\textup{(i)}] The transfer matrix satisfies $F_{\rm det}(x,\lambda;f)=E(x)\,\tilde F$, with
\[
 \tilde F=\sum_{d\ge0}b^{2d}\big(J_{2d,+}\,e_{11}+J_{2d,-}\,e_{22}\big)+\ii\sum_{d\ge0}b^{2d+1}\big(J_{2d+1,+}\,e_{12}-J_{2d+1,-}\,e_{21}\big),
\]
the series being absolutely convergent.
\item[\textup{(ii)}] On the support of \eqref{IIA:eq:noyau}, $|\sum_i\varepsilon_ix_i|\le x$. Hence $|k^{x,\lambda}_{n,\varepsilon}|\le e^{2|\Im\lambda|x}$ and $\|k^{x,\lambda}_{n,\varepsilon}\|^2_{L^2}\le e^{4|\Im\lambda|x}x^n/n!$.
\item[\textup{(iii)}] We have $\big(k^{x,\lambda}_{n,\varepsilon}\big)^*=k^{x,\bar\lambda}_{n,-\varepsilon}$, and, for $j\in\Z$, $k^{x,\lambda+\pi j}_{n,\varepsilon}=k^{x,\lambda}_{n,\varepsilon}\cdot\prod_{i:\varepsilon_i=+}e_j(x_i)\prod_{i:\varepsilon_i=-}\overline{e_j(x_i)}$.
\end{resultitems}
\end{lemme}
\begin{proof}
(i) Set $\tilde F=E(-x)F_{\rm det}$. Then $\partial_x\tilde F=\ii b\,\tilde Q(x)\tilde F$ with $\tilde Q(y)=E(-y)Q[f](y)E(y)=f(y)e^{2\ii\lambda y}e_{12}-\overline{f(y)}e^{-2\ii\lambda y}e_{21}$. The Picard series is $\tilde F=\sum_n(\ii b)^n\int_{0<x_1<\dots<x_n<x}\tilde Q(x_n)\cdots\tilde Q(x_1)\,dx$. It converges absolutely, since the term of order $n$ is at most $(b\,e^{2|\Im\lambda|x}\|f\|_{L^1})^n/n!$. A product of $e_{12}$'s and $e_{21}$'s vanishes unless they alternate. If the leftmost factor is $e_{12}$, the product equals $e_{11}$ for even $n$ and $e_{12}$ for odd $n$. If it is $e_{21}$, the product equals $e_{22}$ or $e_{21}$, respectively. The factor at $x_i$ carries $f(x_i)e^{2\ii\lambda x_i}$ if it is $e_{12}$, that is, if $\varepsilon_i=+$, and $-\overline{f(x_i)}e^{-2\ii\lambda x_i}$ otherwise. The number of signs $-$ is $d$ for $n=2d$, $d$ for $w(2d+1,+)$ and $d+1$ for $w(2d+1,-)$. We conclude by $(\ii b)^{2d}(-1)^d=b^{2d}$ and $(\ii b)^{2d+1}(-1)^d=\ii b^{2d+1}$.

(ii) The alternating sum of an increasing sequence in $[0,x]$ can be grouped into consecutive differences of the same sign, plus possibly an isolated term. Its modulus is therefore $\le x$. The volume of the simplex is $x^n/n!$.

(iii) Conjugation changes $\lambda$ into $\bar\lambda$ and the sign of the exponent. Exchanging the types of the variables changes each $\varepsilon_i$ into $-\varepsilon_i$. The second identity is $e^{2\ii\pi j\varepsilon_ix_i}=e_j(x_i)$ or $\overline{e_j(x_i)}$.
\end{proof}

\section{The transfer matrix of white noise}
\begin{definition}\label{IIA:def:transfer}
For $x\in[0,1]$, $\lambda\in\C$, $n\ge0$ and $\varepsilon=\pm$, we set $\fJ_{n,\varepsilon}(x,\lambda)=I\big(k^{x,\lambda}_{n,\varepsilon}\big)$, with $\fJ_{0,\pm}=1$, and
\[
 F(x,\lambda)=e^{b^2x/2}\,E(x)\Big[\sum_{d\ge0}b^{2d}\big(\fJ_{2d,+}\,e_{11}+\fJ_{2d,-}\,e_{22}\big)+\ii\sum_{d\ge0}b^{2d+1}\big(\fJ_{2d+1,+}\,e_{12}-\fJ_{2d+1,-}\,e_{21}\big)\Big].
\]
\end{definition}
This is the series of Lemma~\ref{IIA:lem:det} in which each product of values of $u$ and $\bar u$ is replaced by its Wick product, multiplied by $e^{b^2x/2}$. We write $\theta_j$ for the shift $(\theta_jg)_k=g_{k-j}$, which preserves $\mu$. Formally it changes $u$ into $ue_j$.
\begin{theoreme}\label{IIA:th:transfert}\leavevmode\par\nobreak
\begin{resultitems}
\item[\textup{(i)}] \emph{Norms.} We have $\|\fJ_{n,\varepsilon}(x,\lambda)\|_2=\|k^{x,\lambda}_{n,\varepsilon}\|_{L^2}\le e^{2|\Im\lambda|x}\sqrt{x^n/n!}$, with equality to $\sqrt{x^n/n!}$ for real $\lambda$. The $\fJ_{n,\varepsilon}(x,\lambda)$, for distinct $(n,\varepsilon)$ and $n\ge1$, are pairwise orthogonal.
\item[\textup{(ii)}] \emph{Moments.} The series of $F(x,\lambda)$ converges in every $L^p(\mu)$, and there is a version of $F$ such that, almost surely, $\lambda\mapsto F(x,\lambda)$ is entire for every rational $x$ and for $x=1$. For all $p<\infty$ and $\varrho<\infty$,
\[
 \E\sup_{|\lambda|\le\varrho}\|F(x,\lambda)\|^p\le C(p,\varrho,b)<\infty .
\]
\item[\textup{(iii)}] \emph{Symmetries.} Almost surely, for every $\lambda$: $F(x,\lambda)=\sigma_1\overline{F(x,\bar\lambda)}\sigma_1$, with $\sigma_1=e_{12}+e_{21}$; and, for $j\in\Z$,
\[
 F(x,\lambda+\pi j)=e^{-\ii\pi jx\sigma_3}\;F(x,\lambda)\circ\theta_j .
\]
In particular the law of $\lambda\mapsto e^{\ii\pi jx\sigma_3}F(x,\lambda+\pi j)$ does not depend on $j$, and the bound of \textup{(ii)} holds for $\sup_{|\lambda-\pi j|\le\varrho}$, uniformly in $j$.
\item[\textup{(iv)}] \emph{Translation.} For every trigonometric polynomial $f$, $\E\,F(x,\lambda)(g+f)=e^{b^2x/2}\,F_{\rm det}(x,\lambda;f)$.
\end{resultitems}
\end{theoreme}
\begin{proof}
(i) The kernel $k^{x,\lambda}_{n,\varepsilon}$ is ordered with word $w(n,\varepsilon)$: Lemma~\ref{IIA:lem:ordre}, and Lemma~\ref{IIA:lem:det}(ii). Two distinct pairs $(n,\varepsilon)$ give different bidegrees or different words.

(ii) Expanding the exponential in \eqref{IIA:eq:noyau} gives $k^{x,\lambda}_{n,\varepsilon}=\sum_{r\ge0}\lambda^rk_{n,\varepsilon,r}$, with
\[
 k_{n,\varepsilon,r}=\un_{0<x_1<\dots<x_n<x}\,\frac1{r!}\Big(2\ii\sum_i\varepsilon_ix_i\Big)^r,\qquad\|k_{n,\varepsilon,r}\|_{L^2}\le\frac{(2x)^r}{r!}\sqrt{\frac{x^n}{n!}} .
\]
These kernels are ordered. Set $\fJ_{n,\varepsilon,r}=I(k_{n,\varepsilon,r})$. By \eqref{IIA:eq:hyper},
\[
 \sum_{n,r}b^n\varrho^r\,\|\fJ_{n,\varepsilon,r}\|_p\le2\sum_{n,r}\big(b\sqrt{p-1}\big)^n\sqrt{\frac{x^n}{n!}}\ \frac{(2x\varrho)^r}{r!}<\infty .
\]
Hence $\sum_{n,r}b^n\varrho^r|\fJ_{n,\varepsilon,r}|$ lies in $L^p$, and is finite almost surely for every integer $\varrho$. On this event, $\sum_r\lambda^r\sum_nb^n\fJ_{n,\varepsilon,r}$ is a power series with infinite radius, which coincides in $L^p$ with $\sum_nb^n\fJ_{n,\varepsilon}(x,\lambda)$ for each $\lambda$. This is the stated version, for a countable family of $x$. The factor $e^{b^2x/2}E(x)$ is entire. The supremum over $|\lambda|\le\varrho$ is bounded by the sum of moduli, which gives the bound.

(iii) Lemmas~\ref{IIA:lem:I}(ii) and~\ref{IIA:lem:det}(iii) give $\overline{\fJ_{n,\varepsilon}(x,\lambda)}=\fJ_{n,-\varepsilon}(x,\bar\lambda)$. Conjugation of $F(x,\bar\lambda)$ interchanges the coefficients of $e_{11}$ and $e_{22}$. Taking account of $\overline{\ii}=-\ii$, it also interchanges those of $e_{12}$ and $e_{21}$, while $E(x)$ becomes $\sigma_1E(x)\sigma_1$. This proves the first symmetry at each fixed $\lambda$. Applying it on a countable dense set and using analyticity gives the identity simultaneously for all $\lambda$ on a single event of probability one.

For the second symmetry we trace the energy translation through the Fourier expansion. By Lemma~\ref{IIA:lem:det}(iii), the coefficient of $k^{x,\lambda+\pi j}_{n,\varepsilon}$ at $(K;L)$ equals that of $k^{x,\lambda}_{n,\varepsilon}$ at $(K+j;L+j)$. A change of index gives $\sum_zc(z+j)w_{[z]}=\sum_zc(z)w_{[z-j]}$, and $w_{[z-j]}=w_{[z]}\circ\theta_j$. Thus $\fJ_{n,\varepsilon}(x,\lambda+\pi j)=\fJ_{n,\varepsilon}(x,\lambda)\circ\theta_j$, while the free factor $E(x)$ becomes $e^{-\ii\pi jx\sigma_3}E(x)$.

(iv) By Proposition~\ref{IIA:prop:transl}, $\E\,\fJ_{n,\varepsilon}(x,\lambda)(g+f)=J_{n,\varepsilon}(x,\lambda;f)$. We may sum term by term, because the linear form $Y\mapsto\E\,Y(g+f)$ is continuous on $L^2(\mu)$. We conclude by Lemma~\ref{IIA:lem:det}(i).
\end{proof}

\section{The discriminant}
\begin{definition}
We define the discriminant by
\[
 \Delta(\lambda)=F_{11}(1,\lambda)+F_{22}(1,\lambda)=e^{b^2/2}\sum_{d\ge0}b^{2d}\big(e^{-\ii\lambda}\,\fJ_{2d,+}(1,\lambda)+e^{\ii\lambda}\,\fJ_{2d,-}(1,\lambda)\big) .
\]
\end{definition}
We use the notation of Part \partref{III-B} for tensors: $\|\cdot\|_d$, $\tn\cdot$, and $\un_{>R}$, the indicator of the lists of radius $>R$.
\begin{theoreme}\label{IIA:th:disc}\leavevmode\par\nobreak
\begin{resultitems}
\item[\textup{(i)}] $\Delta$ has a version that is entire in $\lambda$, with $\E\sup_{|\lambda-\pi j|\le\varrho}|\Delta(\lambda)|^p\le C(p,\varrho,b)$ for all $p,\varrho<\infty$ and $j\in\Z$. We have $\overline{\Delta(\lambda)}=\Delta(\bar\lambda)$, so $\Delta$ is real on $\R$, and $\Delta(\lambda+\pi j)=(-1)^j\,\Delta(\lambda)\circ\theta_j$.
\item[\textup{(ii)}] We have $\E\,\Delta(\lambda)=2e^{b^2/2}\cos\lambda$ and, for real $\lambda$, $\E\,\Delta(\lambda)^2=e^{2b^2}+1+2e^{b^2}\cos2\lambda$. The variance of $\Delta(\lambda)$ is $(e^{b^2}-1)^2$.
\item[\textup{(iii)}] The coefficients of $\Delta(\lambda)$ vanish outside the bidegrees $(d,d)$, and
\[
 y^\lambda_{d,d}=e^{b^2/2}\,b^{2d}\,d!\;\Sym\Big[e^{-\ii\lambda}\,\widehat{k^{1,\lambda}_{2d,+}}+e^{\ii\lambda}\,\widehat{k^{1,\lambda}_{2d,-}}\Big],\qquad\|y^\lambda_{d,d}\|\le\frac{2\,e^{b^2/2+3|\Im\lambda|}\,b^{2d}}{\sqrt{(2d)!}} .
\]
Explicitly, for $K,L\in\Z^d$,
\[
 \widehat{k^{1,\lambda}_{2d,+}}(K;L)=\int_{0<x_1<\dots<x_{2d}<1}\prod_{j=1}^de^{2\ii(\pi k_j+\lambda)x_{2j}}\,e^{-2\ii(\pi l_j+\lambda)x_{2j-1}}\,dx,
\]
and $\widehat{k^{1,\lambda}_{2d,-}}(K;L)$ is obtained by exchanging the roles of $x_{2j}$ and $x_{2j-1}$. In particular $\tn{y^\lambda}<\infty$.
\item[\textup{(iv)}] \emph{Tails.} For real $\lambda$ and $R\ge1$,
\[
 \|\un_{>R}\,y^\lambda_{d,d}\|^2\le\frac{10\,e^{b^2}(2\lambda^2+1)\,b^{4d}\,(2d)^2}{(2d-2)!\;R}\quad(d\ge1),\qquad\tn{\un_{>R}\,y^\lambda}\le\frac{C(b)\,(1+|\lambda|)}{\sqrt R}.
\]
\end{resultitems}
\end{theoreme}
\begin{proof}
(i) This is Theorem~\ref{IIA:th:transfert}(ii),(iii): the trace of $\sigma_1\overline M\sigma_1$ is $\overline{\operatorname{tr}M}$, and $e^{-\ii\pi j\sigma_3}=(-1)^jI$.

(ii) The expectation is the term $d=0$. For real $\lambda$, the terms of the series are pairwise orthogonal, with norms $b^{2d}/\sqrt{(2d)!}$ for $d\ge1$, by Theorem~\ref{IIA:th:transfert}(i). Hence $\E\Delta^2=e^{b^2}\big(4\cos^2\lambda+2\sum_{d\ge1}b^{4d}/(2d)!\big)=e^{b^2}(2\cos2\lambda+2\cosh b^2)$.

(iii) The word $w(2d,\pm)$ has $d$ signs of each kind, and the tensor of $I(k)$ is $d!\Sym\hat k$. The norm is that of the variable, bounded by (i) of Theorem~\ref{IIA:th:transfert} with $|e^{\mp\ii\lambda}|\le e^{|\Im\lambda|}$. In $w(2d,+)$ the even positions carry $+$, which gives the formula. The series $\sum_d(1+2d)^8b^{2d}/\sqrt{(2d)!}$ converges.

(iv) Let $d\ge1$, $y=y^\lambda_{d,d}$ and $Y_d=\iota(y)$. By symmetry of $y$, $\|\un_{>R}y\|^2\le d\,\|\un_{|z_1|>R}\,y\|^2+d\,\|\un_{|z^-_1|>R}\,y\|^2$. We treat the first term. For $\varsigma\in[0,1]$, we freeze the $j$-th holomorphic variable of $k^{1,\lambda}_{2d,\varepsilon}$ at the value $\varsigma$. We obtain a kernel $\kappa^\varsigma_{j,\varepsilon}$ of the $2d-1$ other variables, which are ordered. Its word is $w(2d,\varepsilon)$ with one $+$ sign removed. Set
\[
 \Phi(\varsigma)=e^{b^2/2}\,b^{2d}\sum_{\varepsilon=\pm}e^{-\ii\varepsilon\lambda}\sum_{j=1}^dI\big(\kappa^\varsigma_{j,\varepsilon}\big)\ \in L^2(\mu).
\]
By Lemma~\ref{IIA:lem:I}(iii), $\sqrt d\,y(p,\cdot)$ is the tensor of $\hat\Phi(p)$, so $d\,\|\un_{|z_1|>R}y\|^2=\sum_{|p|>R}\|\hat\Phi(p)\|^2$. We bound the increments of $\Phi$. If the frozen variable is the $i$-th in the order, then
\[
 \kappa^\varsigma_{j,\varepsilon}=\un_{0<x_1<\dots<x_{i-1}<\varsigma<x_{i+1}<\dots<x_{2d}<1}\;e^{2\ii\lambda\varsigma}\prod_{l\ne i}e^{2\ii\lambda\varepsilon_lx_l}.
\]
For $\varsigma<\varsigma'$, the difference $\kappa^\varsigma_{j,\varepsilon}-\kappa^{\varsigma'}_{j,\varepsilon}$ is again ordered, with the same word. Where both indicators equal $1$, its modulus is $|e^{2\ii\lambda\varsigma}-e^{2\ii\lambda\varsigma'}|\le2|\lambda|(\varsigma'-\varsigma)$, on a set of volume $\le1/(2d-1)!$. The two indicators differ only if $x_{i-1}\in[\varsigma,\varsigma')$ or $x_{i+1}\in(\varsigma,\varsigma']$, a set of volume $\le2(\varsigma'-\varsigma)/(2d-2)!$, where the difference has modulus $1$. By Lemma~\ref{IIA:lem:ordre},
\[
 \big\|I(\kappa^\varsigma_{j,\varepsilon})-I(\kappa^{\varsigma'}_{j,\varepsilon})\big\|^2=\big\|\kappa^\varsigma_{j,\varepsilon}-\kappa^{\varsigma'}_{j,\varepsilon}\big\|^2_{L^2}\le\frac{(4\lambda^2+2)\,(\varsigma'-\varsigma)}{(2d-2)!},\qquad\big\|I(\kappa^\varsigma_{j,\varepsilon})\big\|^2\le\frac1{(2d-1)!}.
\]
By the triangle inequality over the $2d$ terms, $\Phi$ satisfies the hypotheses of Lemma~\ref{IIA:lem:queue} with $\mathsf L=e^{b^2}b^{4d}(2d)^2(4\lambda^2+2)/(2d-2)!$. Hence $d\,\|\un_{|z_1|>R}y\|^2\le5\mathsf L/(2R)$. The second term is identical, and $5\mathsf L/R$ is the stated bound. The sum $\sum_d(1+2d)^8b^{2d}(2d)/\sqrt{(2d-2)!}$ converges.
\end{proof}

Summing the estimates over the chaos orders gives the first of the bounds on the discriminant that we shall use in Part~\partref{III-C}.\par\nopagebreak[3]
\begin{corollaire}\label{IIA:cor:S}
For every real $\lambda$, $\Delta(\lambda)$ is a real variable, in every $L^p(\mu)$, and its coefficients satisfy hypothesis \textup{(R1)} and the part of \textup{(R3)} that concerns $y$, with $s=1/2$.
\end{corollaire}

\section{Stochastic interpretation of the transfer}
\begin{remarque}[interpretation]
Let $W(x)=g_0x+\sum_{k\ne0}g_k(e_k(x)-1)/(2\pi\ii k)$ be the Brownian primitive of the noise. The series for $e^{-b^2x/2}F(x,\lambda)$ is the iterated-integral expansion associated with the Itô equation $dF_I=-\ii\lambda\sigma_3F_I\,dx+\ii b\,dQ\,F_I$, with $dQ=Q[dW]$. The factor $e^{b^2x/2}$ accounts for the conversion to Stratonovich form. This interpretation motivates the normalization. Our arguments use the series itself and the approximation by step potentials in Part~\partref{II-B}.
\end{remarque}
\begin{remarque}[coupling]
The transfer construction allows arbitrary $b>0$. The zero-curvature calculation of Part~\partref{III-C} fixes $b^2=2\pi^2q$ for the equation considered here.
\end{remarque}
\textbf{Use for the invariants.} To conclude that $\Delta(\lambda)$ is asymptotically invariant, Part \partref{III-C} computes, by Theorem~\ref{IIIB:th:critere}, the contacts of $y^\lambda$ and establishes (R2), with the corresponding tails, then proves (R4) with $G=0$, that is, that the formal generator annihilates $y^\lambda$. By Theorem~\ref{IIA:th:transfert}(iv), this last point reduces to the isospectrality of the cubic flow on the deterministic transfer matrix, plus two identities on the contacts.
\endgroup

\begingroup
\providecommand{\E}{}\renewcommand{\E}{\mathbb E}
\providecommand{\C}{}\renewcommand{\C}{\mathbb C}
\providecommand{\Z}{}\renewcommand{\Z}{\mathbb Z}
\providecommand{\R}{}\renewcommand{\R}{\mathbb R}
\providecommand{\ii}{}\renewcommand{\ii}{\mathrm i}
\providecommand{\bk}{}\renewcommand{\bk}[1]{\langle#1\rangle}
\providecommand{\un}{}\renewcommand{\un}{\mathbf 1}
\providecommand{\fJ}{}\renewcommand{\fJ}{\mathfrak J}
\providecommand{\cF}{}\renewcommand{\cF}{\mathcal F}
\providecommand{\tr}{}\renewcommand{\tr}{\operatorname{tr}}
\providecommand{\HS}{}\renewcommand{\HS}{\mathrm{HS}}
\debutpartie{II-B}{The cocycle property and approximation by step potentials}{1}
\noindent The Wick series gives direct access to the coefficients of the transfer. To study the spectrum we also need to compose transfers across adjacent intervals and to follow their action on directions. Approximation by step potentials gives these identities on a common event of probability one.

\section{The cocycle and the monodromy matrix}\label{IIB:sec:cocycle}
We keep the notation of Part \partref{II-A}: $b>0$, $E(x)=e^{-\ii\lambda x\sigma_3}$, $Q[\zeta]=\begin{pmatrix}0&\zeta\\-\bar\zeta&0\end{pmatrix}$, kernels and integrals $I(k)$, alternating words $w(n,\varepsilon)$. Matrix norms are operator norms, except $\|\cdot\|_\HS$.

\textbf{Transfer matrix between two points.} For $0\le x'\le x\le1$, let
\[
 k^{x,x';\lambda}_{n,\varepsilon}(x_1,\dots,x_n)=\un_{x'<x_1<\dots<x_n<x}\,\exp\Big(2\ii\lambda\sum_i\varepsilon_i(x_i-x')\Big),
\]
an ordered kernel with word $w(n,\varepsilon)$, and $\fJ_{n,\varepsilon}(x,x';\lambda)=I(k^{x,x';\lambda}_{n,\varepsilon})$. We set
\[
 F(x,x';\lambda)=e^{\frac{b^2}2(x-x')}E(x-x')\Big[\sum_{d\ge0}b^{2d}\big(\fJ_{2d,+}e_{11}+\fJ_{2d,-}e_{22}\big)+\ii\sum_{d\ge0}b^{2d+1}\big(\fJ_{2d+1,+}e_{12}-\fJ_{2d+1,-}e_{21}\big)\Big],
\]
the $\fJ$ being taken at $(x,x';\lambda)$. Thus $F(x,0;\lambda)$ is the transfer matrix $F(x,\lambda)$ of Part \partref{II-A}. For an interval $J\subset[0,1]$, we write $\cF_J$ for the $\sigma$-algebra generated by the variables $I(\phi)$, $\phi\in L^2(0,1)$ vanishing outside $J$, seen as a kernel of bidegree $(1,0)$. It is the $\sigma$-algebra of the noise on $J$.
\begin{theoreme}[cocycle]\label{IIB:th:cocycle}
For $0\le x''\le x'\le x\le1$ and $\lambda\in\C$:
\begin{resultitems}
\item[\textup{(i)}] $F(x,x';\lambda)$ is $\cF_{[x',x]}$-measurable; the $\sigma$-algebras of intervals with disjoint interiors are independent;
\item[\textup{(ii)}] almost surely, $F(x,x'';\lambda)=F(x,x';\lambda)\,F(x',x'';\lambda)$;
\item[\textup{(iii)}] for real $\lambda$, $\E\|F(x,x';\lambda)\|_\HS^2=2e^{2b^2(x-x')}$; for $p<\infty$ and $|\lambda|\le\varrho$, $\|F(x,x';\lambda)-I\|_p\le C(p,\varrho,b)\sqrt{x-x'}$.
\end{resultitems}
\end{theoreme}
\textbf{Step potentials.} For $n\ge0$, let $h=2^{-n}$, $I_j=((j-1)h,jh]$ and $\xi_j=I(\un_{I_j})$, $1\le j\le2^n$. These are the dyadic increments of the primitive of the noise, independent complex Gaussians with variance $h$. Let $u_n=\sum_j(\xi_j/h)\un_{I_j}$, and let $F_n(x,x';\lambda)$ be the transfer matrix from $x'$ to $x$ of the Zakharov--Shabat system with potential $b\,u_n$. It is the product, over the pieces of $(x',x]$ cut out by the dyadic points, of the matrices $\exp\big(\vartheta(-\ii\lambda h\sigma_3+\ii b\,Q[\xi_j])\big)$, where $\vartheta h$ is the length of the piece and $I_j$ the interval containing it.
\begin{theoreme}[approximation]\label{IIB:th:approx}
For real $\lambda$ and $0\le x'\le x\le1$, $F_n(x,x';\lambda)\to F(x,x';\lambda)$ in $L^2(\mu)$ as $n\to\infty$. Moreover $\E\|F_n(x,x';\lambda)\|^2_\HS\le C(\varrho,b)$ for all $n$, $x'\le x$ and $|\lambda|\le\varrho$.
\end{theoreme}

The approximation allows us to carry two properties of the classical transfer over to white noise. The first is a matrix identity at real energies. The second describes how the transfer varies with the energy.\par\nopagebreak[3]
\begin{theoreme}[structure]\label{IIB:th:structure}
There is a version of $F$ such that, almost surely:
\begin{resultitems}
\item[\textup{(i)}] $(x,\lambda)\mapsto F(x,\lambda)$ is continuous on $[0,1]\times\R$, and $\lambda\mapsto F(1,\lambda)$ is entire;
\item[\textup{(ii)}] for all $x\in[0,1]$ and $\lambda\in\R$, $F(x,\lambda)\in SU(1,1)$: $F^*\sigma_3F=\sigma_3$ and $\det F=1$; moreover $\det F(1,\lambda)=1$ for all $\lambda\in\C$;
\item[\textup{(iii)}] for every $\lambda\in\R$,
\begin{align*}
 \partial_\lambda F(1,\lambda)&=-\ii\int_0^1F(1,\lambda)\,F(x,\lambda)^{-1}\sigma_3F(x,\lambda)\,dx,\\
 \ii\,F(1,\lambda)^*\sigma_3\,\partial_\lambda F(1,\lambda)&=\int_0^1F(x,\lambda)^*F(x,\lambda)\,dx,
\end{align*}
and the latter matrix is Hermitian positive definite.
\end{resultitems}
For this version, $F(x,x';\lambda)=F(x,\lambda)F(x',\lambda)^{-1}$ almost surely, for each $(x,x',\lambda)$.
\end{theoreme}
The positivity identity is the one that, for a regular potential, makes the rotation of the solutions monotone in $\lambda$. It is the starting point of the numbering of the gaps.

\section{Independence and translation}
\begin{lemme}\label{IIB:lem:indep}\leavevmode\par\nobreak
\begin{resultitems}
\item[\textup{(i)}] If $J_1,\dots,J_r$ are intervals with disjoint interiors, the $\sigma$-algebras $\cF_{J_i}$ are independent.
\item[\textup{(ii)}] If a kernel $k$ vanishes outside $J^{n_+}\times J^{n_-}$, then $I(k)$ is $\cF_J$-measurable.
\item[\textup{(iii)}] If $Y\in L^2(\mu)$ is $\cF_J$-measurable and $f$ is a trigonometric polynomial, $Y(\cdot+f)$ is $\cF_J$-measurable.
\end{resultitems}
\end{lemme}
\begin{proof}
(i) By Parseval's identity, the variables $I(\phi)$ form a complex Gaussian family with $\E[\overline{I(\phi)}I(\psi)]=\bk{\phi,\psi}$ and $\E[I(\phi)I(\psi)]=0$. If two test functions have essentially disjoint supports, both pairings vanish. Joint Gaussianity then gives independence.

(ii) Choose an orthonormal basis $(\psi_a)$ of $L^2(0,1)$ adapted to the decomposition into functions supported on $J$ and functions vanishing on $J$. The variables $G_a=I(\psi_a)$ are independent standard complex Gaussians. The advantage of this basis is that it makes spatial localization visible in each Wick monomial.

Indeed, Wick products are intrinsic to the Gaussian space and multilinear (\cite{Jan97}, Chapter~3). If $k$ is a tensor product of functions $\psi_{a_i}$ in the holomorphic variables and $\overline{\psi_{b_j}}$ in the antiholomorphic variables, then $I(k)$ is the Wick product of the $G_{a_i}$ and the $\overline{G_{b_j}}$. It is therefore a polynomial in these variables. A kernel supported on $J^{n_+}\times J^{n_-}$ is an $L^2$ limit of finite linear combinations of such tensors involving only basis functions supported on $J$. Continuity of $I$ proves the claim.

(iii) The identity $I(\phi)(g+f)=I(\phi)(g)+\int\phi f$ shows that translation changes each generator of $\cF_J$ by a deterministic constant.
\end{proof}

\section{The cocycle}
\begin{proof}[Proof of Theorem~\ref{IIB:th:cocycle}]
(i) The kernels $k^{x,x';\lambda}_{n,\varepsilon}$ are supported on $[x',x]^n$. The assertion follows from Lemma~\ref{IIB:lem:indep}(i),(ii).

(iii) For real $\lambda$ the calculation in Theorem~\ref{IIA:th:transfert}(i), gives $\|\fJ_{n,\varepsilon}(x,x';\lambda)\|^2_2=(x-x')^n/n!$. The terms of different orders $n\ge1$ are orthogonal. Writing $L=x-x'$ and adding the even and odd series for the four entries, we find that the sum of their squared norms is $e^{b^2L}\big(2\sum_db^{4d}L^{2d}/(2d)!+2\sum_db^{4d+2}L^{2d+1}/(2d+1)!\big)=2e^{2b^2L}$.

For the increment estimate, separate the deterministic term by writing $F-I=(e^{b^2L/2}E(L)-I)+e^{b^2L/2}E(L)\big[\cdots\big]_{n\ge1}$. The first term is $O(L)$. By hypercontractivity (Part~\partref{II-A}, \eqref{IIA:eq:hyper}), the second has norm at most $C\sum_{n\ge1}(b\sqrt{p-1})^n\sqrt{L^n/n!}\le C'\sqrt L$.

(ii) We prove the cocycle identity by comparing expectations under deterministic translations. Let $f$ be a trigonometric polynomial and denote by $F_{\rm det}(x,x';f)$ the transfer from $x'$ to $x$ for the potential $bf$. The proof of Theorem~\ref{IIA:th:transfert}(iv), now starting at $x'$, gives $\E\,F(x,x';\lambda)(g+f)=e^{b^2(x-x')/2}F_{\rm det}(x,x';f)$. The two adjacent intervals have disjoint interiors. By (i) and Lemma~\ref{IIB:lem:indep}(iii), the translates $F(x,x')(\cdot+f)$ and $F(x',x'')(\cdot+f)$ remain independent. It follows that
\begin{align*}
 \E\big[\big(F(x,x')F(x',x'')\big)(g+f)\big]&=e^{b^2(x-x')/2}F_{\rm det}(x,x';f)\;e^{b^2(x'-x'')/2}F_{\rm det}(x',x'';f)\\
 &=e^{b^2(x-x'')/2}F_{\rm det}(x,x'';f),
\end{align*}
by the deterministic cocycle identity. The same expression equals $\E\,F(x,x'')(g+f)$. Independence also places the product $F(x,x')F(x',x'')$ in $L^2(\mu)$. Proposition~\ref{IIA:prop:transl} now identifies the two $L^2(\mu)$ random variables from their averaged translates.
\end{proof}

\section{Step potentials}
We fix real $\lambda$ with $|\lambda|\le\varrho$. The constants $C$ depend on $\varrho$, $b$ and, when a trigonometric polynomial $f$ is involved, on $\|f\|_\infty$. Let $\xi$ be a centered complex Gaussian with variance $h\le1$, $\phi\in\C$, and
\[
 M_\phi=-\ii\lambda h\sigma_3+\ii b\,Q[\xi+\phi],\qquad M=M_0,\qquad\kappa_\phi^2=b^2|\xi+\phi|^2-\lambda^2h^2 .
\]
We have $M_\phi^2=\kappa_\phi^2I$, since $\sigma_3$ and $Q$ anticommute and $Q[\zeta]^2=-|\zeta|^2I$.
\begin{lemme}\label{IIB:lem:local}
Let $0<\vartheta\le1$.
\begin{resultitems}
\item[\textup{(i)}] If $|\phi|\le c\,h$, then $\big\|\E\,e^{\vartheta M_\phi}-I-\vartheta(-\ii\lambda h\sigma_3+\ii b\,Q[\phi])-\tfrac12\vartheta^2b^2h\,I\big\|\le C(c)\,h^2$.
\item[\textup{(ii)}] We have $\E\big[e^{\vartheta M^*}e^{\vartheta M}\big]=t_{\vartheta,h}\,I$ with $|t_{\vartheta,h}-1-2\vartheta^2b^2h|\le Ch^2$.
\end{resultitems}
\end{lemme}
\begin{proof}
(i) We write $e^{\vartheta M_\phi}=I+\vartheta M_\phi+\frac{\vartheta^2}2\kappa^2_\phi I+\frac{\vartheta^3}6\kappa_\phi^2M_\phi+R$ with $\|R\|\le\|M_\phi\|^4e^{\|M_\phi\|}$. Since $\|M_\phi\|\le\varrho h+b|\xi|+bch$ and $|\xi|/\sqrt h$ has a fixed law with a Gaussian tail, $\E\|R\|\le Ch^2$. Next, $\E M_\phi=-\ii\lambda h\sigma_3+\ii bQ[\phi]$, $\E\kappa_\phi^2=b^2(h+|\phi|^2)-\lambda^2h^2$, and $\E[\kappa_\phi^2M_\phi]=O(h^2)$. Indeed, $\E[|\xi+\phi|^2(\xi+\phi)]=2h\phi+|\phi|^2\phi$, since the odd moments of $\xi$ vanish.

(ii) The adjoint $M^*=\ii\lambda h\sigma_3+\ii bQ[\xi]$ has the same square $\kappa^2I$, $\kappa=\kappa_0$. With $e^{\vartheta M}=\cosh(\vartheta\kappa)I+\frac{\sinh(\vartheta\kappa)}\kappa M$,
\[
 e^{\vartheta M^*}e^{\vartheta M}=\cosh^2(\vartheta\kappa)\,I+\frac{\sinh(\vartheta\kappa)\cosh(\vartheta\kappa)}\kappa\,(M+M^*)+\frac{\sinh^2(\vartheta\kappa)}{\kappa^2}\,M^*M .
\]
Now $M+M^*=2\ii b\,Q[\xi]$ and $M^*M=(\lambda^2h^2+b^2|\xi|^2)I-2b\lambda h\,\sigma_3Q[\xi]$. The terms linear in $\xi$, multiplied by functions of $|\xi|$, have zero expectation. What remains is a multiple of the identity, with $t_{\vartheta,h}=\E\big[\cosh(2\vartheta\kappa)+2\lambda^2h^2\sinh^2(\vartheta\kappa)/\kappa^2\big]$. These functions are entire in $\kappa^2$. The second term is $O(h^2)$, and $\E\cosh(2\vartheta\kappa)=1+2\vartheta^2\E\kappa^2+O(\E[|\kappa|^4e^{2|\kappa|}])=1+2\vartheta^2b^2h+O(h^2)$.
\end{proof}

\begin{proof}[Proof of Theorem~\ref{IIB:th:approx}]
Let $P_1,\dots,P_r$ be the pieces of $(x',x]$, in order, of lengths $\vartheta_ih$, contained in distinct dyadic intervals $I_{j_i}$. Only $P_1$ and $P_r$ can have $\vartheta_i<1$. Then $F_n(x,x')=e^{\vartheta_rM^{(r)}}\cdots e^{\vartheta_1M^{(1)}}$, where $M^{(i)}$ is the matrix $M$ for $\xi=\xi_{j_i}$. The factors are independent.

\emph{Norm.} Conditioning successively, Lemma~\ref{IIB:lem:local}(ii) gives $\E[F_n^*F_n]=\prod_it_{\vartheta_i,h}\,I$. There are between $(x-x')/h-2$ and $(x-x')/h$ full pieces. Hence $\E\|F_n(x,x')\|_\HS^2=2\prod_it_{\vartheta_i,h}$ is bounded by $2e^{C}$, and tends to $2e^{2b^2(x-x')}=\E\|F(x,x')\|^2_\HS$.

\emph{Averaged translates.} Let $f$ be a trigonometric polynomial and $\phi_j=\int_{I_j}f$, of modulus $\le\|f\|_\infty h$. Since $\xi_j(g+f)=\xi_j(g)+\phi_j$, independence gives $\E\,F_n(x,x')(g+f)=\mathsf E_r\cdots\mathsf E_1$ with $\mathsf E_i=\E\,e^{\vartheta_iM_{\phi_{j_i}}}$. Let $X(y)=e^{b^2(y-x')/2}F_{\rm det}(y,x';f)$, the solution of $X'=B(y)X$, $X(x')=I$, with $B=-\ii\lambda\sigma_3+\frac{b^2}2+\ii bQ[f]$. On a full piece $I_j=(y_-,y_+]$, the Picard series gives $X(y_+)X(y_-)^{-1}=I+\int_{I_j}B+O(h^2)=I+h(-\ii\lambda\sigma_3+\frac{b^2}2)+\ii bQ[\phi_j]+O(h^2)$, and by Lemma~\ref{IIB:lem:local}(i) this is $\mathsf E_i+O(h^2)$. On a partial piece, both matrices are $I+O(h)$. Let $e_i$ be the discrepancy between $\mathsf E_i\cdots\mathsf E_1$ and the value of $X$ at the end of the piece $P_i$. Since $\|\mathsf E_i\|\le1+Ch$ and $X$ is bounded, $e_i\le(1+Ch)e_{i-1}+Ch^2$ for a full piece and $e_i\le(1+Ch)e_{i-1}+Ch$ for a partial piece. Hence $e_r\le e^{C}(Ch^2\cdot h^{-1}+2Ch)\to0$, which gives
\[
 \E\,F_n(x,x')(g+f)\ \longrightarrow\ e^{b^2(x-x')/2}F_{\rm det}(x,x';f)=\E\,F(x,x')(g+f).
\]
\emph{Conclusion.} The densities $\varrho_f$ of Proposition~\ref{IIA:prop:transl} span a dense subspace of $L^2(\mu)$, since a variable orthogonal to all of them is zero. The sequence $F_n(x,x')$ is bounded in $L^2$, and $\bk{\varrho_f,F_n(x,x')}\to\bk{\varrho_f,F(x,x')}$ for every $f$. It therefore converges weakly to $F(x,x')$. Since the norms also converge, the convergence is strong.
\end{proof}

\section{Structure}
\begin{proof}[Proof of Theorem~\ref{IIB:th:structure}]
\emph{(i) Continuity.} Let $\varrho<\infty$, $p>4$, $x'\le x$ and real $|\lambda|,|\lambda'|\le\varrho$. By the cocycle, $F(x,\lambda)-F(x',\lambda)=(F(x,x';\lambda)-I)F(x',\lambda)$, a product of independent factors. Hence, by Theorem~\ref{IIB:th:cocycle}(iii) and the moments of Part \partref{II-A}, $\|F(x,\lambda)-F(x',\lambda)\|_p\le C\sqrt{x-x'}$. On the other hand the series in $\lambda$ of the proof of Theorem~\ref{IIA:th:transfert}(ii), whose terms are bounded uniformly in $x$, gives $\|F(x,\lambda)-F(x,\lambda')\|_p\le C|\lambda-\lambda'|$. Thus
\[
 \E\|F(x,\lambda)-F(x',\lambda')\|^p\le C\big(|x-x'|^{p/2}+|\lambda-\lambda'|^p\big),
\]
with $p/2>2$: Kolmogorov's criterion (\cite{RY99}, Theorem I.2.1) gives a continuous version on $[0,1]\times[-\varrho,\varrho]$, for every integer $\varrho$. At $x=1$ it coincides with the entire version of Part \partref{II-A}, both being continuous and almost surely equal at each rational $\lambda$.

\emph{(ii) Structure.} For fixed $(x,\lambda)$, $\lambda$ real, $F_n(x,\lambda)$ is the transfer matrix of a system whose generator $U=-\ii\lambda\sigma_3+\ii bQ$ satisfies $U^*\sigma_3+\sigma_3U=0$ and $\tr U=0$. Hence $F_n^*\sigma_3F_n=\sigma_3$ and $\det F_n=1$. By Theorem~\ref{IIB:th:approx}, a subsequence converges almost surely to $F(x,\lambda)$, which satisfies the same identities. They hold almost surely for all rational $(x,\lambda)$, hence everywhere by continuity. The function $\det F(1,\lambda)-1$ is entire and vanishes on $\R$.

\emph{Two points.} By (ii), $F(x',\lambda)$ is invertible, and the cocycle gives $F(x,x';\lambda)=F(x,\lambda)F(x',\lambda)^{-1}$ almost surely for each $(x,x',\lambda)$.

\emph{(iii) Derivative.} For the step potential, the variation of constants formula gives
\[
 \partial_\lambda F_n(1,\mu)=-\ii\int_0^1F_n(1,x;\mu)\,\sigma_3\,F_n(x,0;\mu)\,dx .
\]
Hence, for real $\lambda_1<\lambda_2$,
\[
 F_n(1,\lambda_2)-F_n(1,\lambda_1)=-\ii\int_{\lambda_1}^{\lambda_2}\!\!\int_0^1F_n(1,x;\mu)\,\sigma_3\,F_n(x,0;\mu)\,dx\,d\mu .
\]
By Theorem~\ref{IIB:th:approx} and the Cauchy--Schwarz inequality, for each $(x,\mu)$ the integrand converges in $L^1(\mu)$ to $F(1,x;\mu)\sigma_3F(x,0;\mu)$, and its $L^1$ norm is bounded uniformly. By dominated convergence in $(x,\mu)$, the right-hand side converges in $L^1(\mu)$, while the left-hand side converges in $L^2$. By Fubini's theorem and the two-point identity, we deduce that, almost surely, with the continuous version,
\[
 F(1,\lambda_2)-F(1,\lambda_1)=-\ii\int_{\lambda_1}^{\lambda_2}\Psi(\mu)\,d\mu,\qquad\Psi(\mu)=\int_0^1F(1,\mu)F(x,\mu)^{-1}\sigma_3F(x,\mu)\,dx,
\]
for all rational $\lambda_1<\lambda_2$, hence for all real ones. Since $\Psi$ is continuous, $\partial_\lambda F(1,\lambda)=-\ii\Psi(\lambda)$.

\emph{Positivity.} For real $\lambda$, $F^{-1}=\sigma_3F^*\sigma_3$ by (ii). Hence
\[
 F(1)^*\sigma_3F(1)\,F(x)^{-1}\sigma_3F(x)=\sigma_3F(x)^{-1}\sigma_3F(x)=F(x)^*F(x),
\]
and, multiplying the differentiation formula on the left by $\ii F(1)^*\sigma_3$,
\[
 \ii\,F(1,\lambda)^*\sigma_3\,\partial_\lambda F(1,\lambda)=\int_0^1F(x,\lambda)^*F(x,\lambda)\,dx .
\]
Each matrix $F(x,\lambda)^*F(x,\lambda)$ is Hermitian positive with determinant $1$, hence positive definite, and the integral of a continuous function of such matrices is too.
\end{proof}

\begin{remarque}[Fourier truncation]
The dyadic averages in Theorem~\ref{IIB:th:approx} form a martingale. They give a convenient approximation for proving structural identities. The criterion of Part~\partref{III-B} applies directly to observables of the full noise, so this step requires no comparison with the Fourier cutoff in the Galerkin equation.
\end{remarque}

\medskip\noindent Theorem~\ref{IIB:th:structure} now allows us to follow a direction continuously as the energy varies. This is the starting point for the labeling of the gaps.
\endgroup

\begingroup
\providecommand{\E}{}\renewcommand{\E}{\mathbb E}
\providecommand{\PP}{}\renewcommand{\PP}{\mathbb P}
\providecommand{\C}{}\renewcommand{\C}{\mathbb C}
\providecommand{\Z}{}\renewcommand{\Z}{\mathbb Z}
\providecommand{\R}{}\renewcommand{\R}{\mathbb R}
\providecommand{\ii}{}\renewcommand{\ii}{\mathrm i}
\providecommand{\un}{}\renewcommand{\un}{\mathbf 1}
\providecommand{\fJ}{}\renewcommand{\fJ}{\mathfrak J}
\providecommand{\cN}{}\renewcommand{\cN}{\mathcal N}
\providecommand{\HS}{}\renewcommand{\HS}{\mathrm{HS}}
\renewcommand{\Im}{\operatorname{Im}}
\debutpartie{II-C}{Rotation, spectral gaps and Dirichlet values}{1}
\noindent Follow a fixed initial direction through one period and vary the energy. Its lifted angle decreases strictly, so each prescribed turn picks out a unique Dirichlet value. This observation gives a common indexing of the Dirichlet values and the gaps. It also converts a Gaussian law at fixed energy into a Gaussian law for the location of a spectral point.

\section{The rotation and the spectral data}
We use the notation of Parts \partref{II-A} and \partref{II-B}, and the continuous version of $F$ from Theorem~\ref{IIB:th:structure}. We write $T(\lambda)=F(1,\lambda)$, $\Delta=\operatorname{tr}T$, $\theta_k$ for the shift $(\theta_kg)_j=g_{j-k}$, $\sigma_1=e_{12}+e_{21}$, and, for $\gamma\in\R$, $e_\gamma=(e^{\ii\gamma/2},e^{-\ii\gamma/2})^T$. Thus $e_0=(1,1)^T$ spans the Dirichlet line.

\begin{theoreme}[complex energies]\label{IIC:th:complexe}\leavevmode\par\nobreak
\begin{resultitems}
\item[\textup{(i)}] For every $\lambda\in\C$ and $0\le x'\le x\le1$, $F_n(x,x';\lambda)\to F(x,x';\lambda)$ in $L^2(\mu)$.
\item[\textup{(ii)}] There is a version of $F$ such that, almost surely, $(x,\lambda)\mapsto F(x,\lambda)$ is continuous on $[0,1]\times\C$ and entire in $\lambda$ for every $x$, with, for all $x$ and $\lambda$: $\det F(x,\lambda)=1$, $\ F(x,\lambda)=\sigma_1\overline{F(x,\bar\lambda)}\sigma_1$, and
\begin{equation}\label{IIC:eq:expansion}
 T(\lambda)^*\sigma_3T(\lambda)-\sigma_3=2\,\Im\lambda\int_0^1F(x,\lambda)^*F(x,\lambda)\,dx .
\end{equation}
\item[\textup{(iii)}] Almost surely, $\Delta(\lambda)\notin[-2,2]$ for every non-real $\lambda$: the zeros of $\Delta^2-4$ are real.
\end{resultitems}
\end{theoreme}
For real $\lambda$, \eqref{IIC:eq:expansion} gives back $T\in SU(1,1)$. From now on we work on the event of probability one where (ii), (iii) and Theorem~\ref{IIB:th:structure} hold.

\textbf{Rotation.} A vector $v\in\C^2$ is called \emph{real} if $v=\sigma_1\bar v$, that is, $v=r(e^{\ii\psi},e^{-\ii\psi})^T$ with $r\ge0$. For real $\lambda$, $F(x,\lambda)$ preserves real vectors. We define $\psi_\gamma(x,\lambda)$ and $r_\gamma(x,\lambda)>0$ by
\[
 F(x,\lambda)\,e_\gamma=r_\gamma\,(e^{\ii\psi_\gamma},e^{-\ii\psi_\gamma})^T,\qquad\psi_\gamma\text{ continuous in }(x,\lambda,\gamma),\quad\psi_\gamma(0,\lambda)=\gamma/2,
\]
and the \emph{rotation} $D(\lambda,\gamma)=2\psi_\gamma(1,\lambda)-\gamma$. We set $D^+(\lambda)=\max_\gamma D(\lambda,\gamma)$, $D^-(\lambda)=\min_\gamma D(\lambda,\gamma)$ and $\vartheta(\lambda)=D(\lambda,0)$.
\begin{theoreme}[rotation]\label{IIC:th:rotation}
Almost surely:
\begin{resultitems}
\item[\textup{(i)}] $D$ is continuous, $2\pi$-periodic in $\gamma$, of class $C^1$ in $\lambda$ with
\[
 \partial_\lambda D(\lambda,\gamma)=-\frac1{r_\gamma(1,\lambda)^2}\int_0^1\big|F(x,\lambda)e_\gamma\big|^2dx<0 ;
\]
\item[\textup{(ii)}] $D^+$ and $D^-$ are continuous and strictly decreasing, and $0\le D^+-D^-<2\pi$;
\item[\textup{(iii)}] for every $k\in\Z$, $D(\lambda+\pi k,\gamma)=D(\lambda,\gamma)\circ\theta_k-2\pi k$;
\item[\textup{(iv)}] as $\lambda\to\pm\infty$, $\vartheta(\lambda)/\lambda\to-2$; hence $\vartheta$, $D^+$ and $D^-$ are decreasing bijections of $\R$ onto $\R$.
\end{resultitems}
\end{theoreme}

As the energy increases, each of the three rotation functions crosses any prescribed level exactly once. Figure~\ref{fig:rotation} illustrates the construction. At the levels $-2\pi j$, the two extreme rotations locate the gap edges and the rotation of the Dirichlet line selects a point between them.\par\nopagebreak[3]
\begin{theoreme}[gaps and Dirichlet values]\label{IIC:th:lacunes}
For $j\in\Z$, let $\lambda_j^+$, $\lambda_j^-$ and $\mu_j$ be the solutions of $D^+(\lambda_j^+)=D^-(\lambda_j^-)=\vartheta(\mu_j)=-2\pi j$, and $G_j=[\lambda_j^-,\lambda_j^+]$. Almost surely:
\begin{resultitems}
\item[\textup{(i)}] we have $\mu_{j-1}<\lambda_j^-\le\mu_j\le\lambda_j^+<\mu_{j+1}$. The $G_j$ are pairwise disjoint and arranged in order;
\item[\textup{(ii)}] the gaps satisfy $\{\lambda\in\R:|\Delta(\lambda)|\ge2\}=\bigcup_jG_j$; on $G_j$, $(-1)^j\Delta\ge2$, with equality exactly at the endpoints; if $\lambda_j^-=\lambda_j^+$, then $T=(-1)^jI$ at this point;
\item[\textup{(iii)}] at each Dirichlet value, we have $T(\mu_j)e_0=\rho_je_0$ with $\rho_j$ real and $(-1)^j\rho_j>0$; the $\mu_j$ are the only reals at which $e_0$ is an eigenvector of $T$;
\item[\textup{(iv)}] under shifts, we have $\lambda^\pm_{j+k}=\pi k+\lambda^\pm_j\circ\theta_k$, $\ \mu_{j+k}=\pi k+\mu_j\circ\theta_k$, $\ \rho_{j+k}=(-1)^k\rho_j\circ\theta_k$.
\end{resultitems}
\end{theoreme}

\schema{rotation}{%
\begin{tikzpicture}[x=1mm,y=1mm,font=\small,>={Stealth[length=1.7mm]}]
 \draw[black!45,dashed,line width=.3pt] (-2,38)--(113,38) node[right,black]{$-2\pi j$};
 \draw[black!45,dashed,line width=.3pt] (-2,12)--(113,12) node[right,black]{$-2\pi(j+1)$};
 \foreach \x in {22,32,43} \draw[black!40,line width=.25pt] (\x,38)--(\x,-12);
 \foreach \x in {72,83,94} \draw[black!40,line width=.25pt] (\x,12)--(\x,-12);
 \draw[line width=.6pt] plot[smooth] coordinates {(0,53)(20,45.8)(43,38)(62,29.5)(80,19)(94,12)(110,5.5)};
 \draw[line width=.6pt,densely dashed] plot[smooth] coordinates {(0,49.5)(15,44.5)(32,38)(50,29.5)(70,19.5)(83,12)(110,1)};
 \draw[line width=.6pt] plot[smooth] coordinates {(0,46)(10,43)(22,38)(40,30)(60,20)(72,12)(90,5)(110,-3.5)};
 \node at (57,35.5) {$D^+$}; \node at (48.5,21.5) {$D^-$}; \node[right] at (110,1) {$\vartheta$};
 \draw[->,line width=.4pt] (-2,-12)--(118,-12) node[below]{$\lambda$};
 \draw[line width=2.6pt] (22,-12)--(43,-12); \draw[line width=2.6pt] (72,-12)--(94,-12);
 \filldraw[fill=white,line width=.5pt] (32,-12) circle (1.05); \filldraw[fill=white,line width=.5pt] (83,-12) circle (1.05);
 \node[below] at (22,-13.5) {$\lambda_j^-$}; \node[below] at (32,-13.5) {$\mu_j$}; \node[below] at (43,-13.5) {$\lambda_j^+$};
 \node[below] at (72,-13.5) {$\lambda_{j+1}^-$}; \node[below] at (83,-13.5) {$\mu_{j+1}$}; \node[below] at (94,-13.5) {$\lambda_{j+1}^+$};
 \node[below,font=\footnotesize] at (32.5,-20) {gap $G_j$: $(-1)^j\Delta\ge2$};
 \node[below,font=\footnotesize] at (57.5,-20) {$|\Delta|<2$};
 \node[below,font=\footnotesize] at (83,-20) {gap $G_{j+1}$};
\end{tikzpicture}}{The rotation functions and the spectral data (schematic). The extreme rotations $D^-\le D^+$ and the rotation $\vartheta$ of the Dirichlet line decrease strictly in the energy. Their crossings of the level $-2\pi j$ give the edges $\lambda_j^\pm$ of the gap $G_j$ and the Dirichlet value $\mu_j$ (Theorem~\ref{IIC:th:lacunes}). Since $D^+-D^-<2\pi$, consecutive gaps are disjoint.}

Monotonicity also turns the distribution of the rotation at a fixed energy into the distribution of the energy at a fixed rotation. This gives an explicit law for the Dirichlet value in each gap.\par\nopagebreak[3]
\begin{theoreme}[laws]\label{IIC:th:lois}\leavevmode\par\nobreak
\begin{resultitems}
\item[\textup{(i)}] For every real $\lambda$, $\vartheta(\lambda)$ and $\log r_0(1,\lambda)$ are independent, with respective laws $\cN(-2\lambda,2b^2)$ and $\cN(b^2/2,b^2/2)$.
\item[\textup{(ii)}] For every $j$, $\mu_j$ has law $\cN(\pi j,b^2/2)$.
\item[\textup{(iii)}] For every $p<\infty$, $\ \E|\lambda_j^\pm-\pi j|^p+\E\big|\log|\rho_j|\big|^p\le C(p,b)$, uniformly in $j$.
\end{resultitems}
\end{theoreme}
\phantomsection\label{idx:data}We write $t_j=\frac12(\lambda_j^++\lambda_j^-)$ and $\varrho_j=\frac14(\lambda_j^+-\lambda_j^-)^2$ for the center and the squared half-diameter of $G_j$, and $l_j=\log|\rho_j|$. Together with $\mu_j$, these are the data of Part \partref{IV-A}.

\section{Complex energies}
\begin{proof}[Proof of Theorem~\ref{IIC:th:complexe}]
\emph{(i) Bound.} Let $\lambda=\lambda_0+\ii\nu$ with $|\lambda|\le\varrho$, and $M$, $M_0$ the matrices $-\ii\lambda h\sigma_3+\ii bQ[\xi]$ for $\lambda$ and for $\lambda_0$. Then $M=M_0+\nu h\sigma_3$, and by Duhamel's formula $\|e^{\vartheta M}-e^{\vartheta M_0}\|\le\varrho h\,e^{\|M\|+\|M_0\|}$. With Lemma~\ref{IIB:lem:local}(ii), $\E[e^{\vartheta M^*}e^{\vartheta M}]\le(1+Ch)I$ in the sense of Hermitian matrices. Since $X\mapsto Y^*XY$ preserves the order, conditioning successively gives $\E[F_n^*F_n]\le(1+Ch)^{2^n+2}I$, hence $\E\|F_n(x,x';\lambda)\|^2_\HS\le C(\varrho,b)$.

\emph{Convergence at complex energies.} The functions $\lambda\mapsto F_n(x,x';\lambda)$ are entire with values in $L^2(\mu)$ and uniformly bounded on compact subsets of $\C$. Theorem~\ref{IIB:th:approx} gives convergence on $\R$. We explain why this suffices for convergence in norm throughout the plane.

Set $G_n=F_n(x,x';\cdot)-F(x,x';\cdot)$. These entire functions have norm $\le B$ on the disk $|\lambda|\le2\varrho$. For their Taylor coefficients $c_{n,r}$ at $0$, Cauchy's estimate gives $\|c_{n,r}\|\le B(2\varrho)^{-r}$. We claim that each $c_{n,r}$ tends to $0$ as $n\to\infty$. For $r=0$ this is convergence at the origin. For higher orders, approximate $c_{n,r}$ by normalized finite differences along the real axis. The approximation is uniform in $n$ by Cauchy's bound on the derivative of order $r+1$. At fixed step size the differences of order $r$ of $G_n$ tend to zero because $G_n\to0$ on the real axis. Letting the step size tend to zero proves the claim.

On the smaller disk $|\lambda|\le\varrho$ we can now truncate the series. We have $\|G_n(\lambda)\|\le\sum_{r\le r_0}\|c_{n,r}\|\varrho^r+B\,2^{-r_0}\to0$, where we first let $n$ and then the truncation order $r_0$ tend to infinity.

\emph{(ii) Continuity.} The bounds in the proof of Theorem~\ref{IIB:th:structure}(i) hold for complex $\lambda$, $|\lambda|\le\varrho$. Kolmogorov's criterion with three real parameters, with $p>6$, then gives a continuous version on $[0,1]\times\C$. For each rational $x$, this version is almost surely equal to the entire version at every complex rational $\lambda$, and is therefore entire. For arbitrary $x$, it is a locally uniform limit in $\lambda$ of such functions.

\emph{Identities.} The identities $\det F=1$ and $F(x,\lambda)=\sigma_1\overline{F(x,\bar\lambda)}\sigma_1$ hold for $F_n$, hence almost surely at each $(x,\lambda)$ by (i), and then everywhere by continuity. For the system with potential $b\,u_n$, with generator $U=-\ii\lambda\sigma_3+\ii bQ[u_n]$, we have $U^*\sigma_3+\sigma_3U=\ii(\bar\lambda-\lambda)I=2\Im\lambda\,I$, hence $\partial_x(F_n^*\sigma_3F_n)=2\Im\lambda\,F_n^*F_n$ and
\[
 F_n(1,\lambda)^*\sigma_3F_n(1,\lambda)-\sigma_3=2\,\Im\lambda\int_0^1F_n(x,\lambda)^*F_n(x,\lambda)\,dx .
\]
Both sides converge in $L^1(\mu)$, by (i), the uniform bound and dominated convergence in $x$. Hence \eqref{IIC:eq:expansion} holds almost surely at each $\lambda$, then at every $\lambda$ by continuity.

\emph{(iii)} Suppose $\Im\lambda\ne0$ and $T(\lambda)v=\rho v$ with $v\ne0$. Equation~\eqref{IIC:eq:expansion} gives
\[
 (|\rho|^2-1)\,v^*\sigma_3v=2\Im\lambda\int_0^1|F(x,\lambda)v|^2dx\ne0,
\]
since $F(x,\lambda)$ is invertible. Hence $|\rho|\ne1$. The eigenvalues of $T$ are $\rho$ and $1/\rho$, and $\Delta=\rho+1/\rho$ lies in $[-2,2]$ only if $|\rho|=1$.
\end{proof}

\section{The rotation}
\begin{proof}[Proof of Theorem~\ref{IIC:th:rotation}]
For real $\lambda$, $F=\sigma_1\overline F\sigma_1$, so $F(\sigma_1\bar v)=\sigma_1\overline{Fv}$. Thus $F(x,\lambda)$ preserves real vectors. The vector $F(x,\lambda)e_\gamma$ is real and nonzero. Its first coordinate $r_\gamma e^{\ii\psi_\gamma}$ is a continuous nonvanishing function of $(x,\lambda,\gamma)$, and $\psi_\gamma$ is its argument, lifted continuously starting from $\gamma/2$ at $x=0$.

\emph{(i)} The identity $e_{\gamma+2\pi}=-e_\gamma$ implies $\psi_{\gamma+2\pi}=\psi_\gamma+\pi$ and hence the periodicity of $D$. To compute the energy derivative, set $v(\lambda)=T(\lambda)e_\gamma=r(e^{\ii\psi},e^{-\ii\psi})^T$. This vector is analytic in $\lambda$. Expressing it in polar form gives $v^*\sigma_3\,\partial_\lambda v=\bar v_1\partial_\lambda v_1-\bar v_2\partial_\lambda v_2=2\ii r^2\partial_\lambda\psi$. The transfer identity of Theorem~\ref{IIB:th:structure}(iii) gives a second expression, $v^*\sigma_3\partial_\lambda v=e_\gamma^*T^*\sigma_3\partial_\lambda T\,e_\gamma=-\ii\int_0^1|F(x,\lambda)e_\gamma|^2dx$. Equating the two yields the claimed formula since $D=2\psi-\gamma$.

\emph{(ii)} For fixed $x$ and $\lambda$, the map $\gamma\mapsto2\psi_\gamma(x,\lambda)$ lifts the action of $F(x,\lambda)$ on the circle of real directions. This action is a homeomorphism, so the lift is strictly monotone. Its orientation cannot change along the continuous path from the identity. Indeed, the lift equals $\gamma$ at $x=0$ and varies continuously with $x$. In particular $H(\gamma)=\gamma+D(\lambda,\gamma)$ is strictly increasing and $H(\gamma+2\pi)=H(\gamma)+2\pi$.

For $\gamma_1<\gamma_2<\gamma_1+2\pi$ we thus have $H(\gamma_1)<H(\gamma_2)<H(\gamma_1)+2\pi$. Subtracting the initial angles gives $|D(\lambda,\gamma_2)-D(\lambda,\gamma_1)|<2\pi$. Periodicity allows us to take both extrema on a single compact interval. They depend continuously on $\lambda$, and the strict decrease in (i) passes to both extrema by evaluating at an extremizing angle.

\emph{(iii)} By Theorem~\ref{IIA:th:transfert}(iii), $F(x,\lambda+\pi k)=e^{-\ii\pi kx\sigma_3}F(x,\lambda)\circ\theta_k$, for all $x,\lambda$ by continuity. Multiplying a real vector by $e^{-\ii\pi kx\sigma_3}$ subtracts $\pi kx$ from its argument $\psi$. Hence $\psi_\gamma(x,\lambda+\pi k)=\psi_\gamma(x,\lambda)\circ\theta_k-\pi kx$, both sides being continuous and equal at $x=0$.

\emph{(iv)} It suffices to determine the slope along the lattice of energies $\pi k$. By (iii), $\vartheta(\pi k)+2\pi k=\vartheta(0)\circ\theta_k$ has the same law as $\vartheta(0)$. Its second moment is finite by Theorem~\ref{IIC:th:lois}(i), whose proof uses only (i)--(iii). In particular, for every $\epsilon>0$ we have $\sum_k\PP(|\vartheta(0)|>\epsilon|k|)<\infty$. The Borel--Cantelli lemma gives $\vartheta(\pi k)/(\pi k)\to-2$ as $k\to\pm\infty$. Monotonicity of $\vartheta$ now allows us to squeeze between consecutive lattice points, giving $\vartheta(\lambda)/\lambda\to-2$. The same limit holds for the two extremal rotations because $|D^\pm-\vartheta|<2\pi$.
\end{proof}

\section{Gaps and Dirichlet values}
\begin{proof}[Proof of Theorem~\ref{IIC:th:lacunes}]
By Theorem~\ref{IIC:th:rotation}(ii),(iv), each of the three equations has a unique solution.

\emph{Fixed points.} If $D(\lambda,\gamma)=-2\pi j$, then $\psi_\gamma(1,\lambda)=\gamma/2-\pi j$ and $T(\lambda)e_\gamma=(-1)^jr_\gamma e_\gamma$. Conversely, if $T(\lambda)e_\gamma=\rho e_\gamma$ with $\rho$ real, then $e^{\ii\psi_\gamma(1,\lambda)}=\pm e^{\ii\gamma/2}$ and $D(\lambda,\gamma)\in2\pi\Z$.

\emph{(iii)} This is the case $\gamma=0$. Indeed, $e_0$ is an eigenvector of $T(\lambda)$ if and only if $\vartheta(\lambda)\in2\pi\Z$, and the eigenvalue is then real since $T(\lambda)e_0$ is real. Moreover, $\rho_j=(-1)^jr_0(1,\mu_j)$.

\emph{(i)} Since $D^-\le\vartheta\le D^+$ and these functions are decreasing, $D^-(\mu_j)\le-2\pi j=D^-(\lambda_j^-)$ gives $\lambda_j^-\le\mu_j$, and likewise $\mu_j\le\lambda_j^+$. Next, $\vartheta(\lambda_j^+)>D^+(\lambda_j^+)-2\pi=-2\pi(j+1)=\vartheta(\mu_{j+1})$ gives $\lambda_j^+<\mu_{j+1}$. Likewise, $\mu_{j-1}<\lambda_j^-$. To separate consecutive gaps, observe that $D^-(\lambda_j^+)>D^+(\lambda_j^+)-2\pi=-2\pi(j+1)=D^-(\lambda_{j+1}^-)$. Since $D^-$ is strictly decreasing, $\lambda_j^+<\lambda_{j+1}^-$.

\emph{(ii)} By monotonicity, $\lambda\in G_j$ if and only if $D^-(\lambda)\le-2\pi j\le D^+(\lambda)$, that is, if $D(\lambda,\gamma)=-2\pi j$ for some $\gamma$. In this case $T(\lambda)$ has the real eigenvalue $(-1)^jr$, $r>0$, so $(-1)^j\Delta=r+1/r\ge2$. Conversely, let $|\Delta(\lambda)|\ge2$. Then $T$ has a real eigenvalue $\rho$ and an eigenvector $v$. If $\rho\ne\pm1$, $v^*\sigma_3v=(Tv)^*\sigma_3Tv=\rho^2v^*\sigma_3v$ gives $|v_1|=|v_2|$, and $v$ is proportional to some $e_\gamma$. If $\rho=\pm1$, then $T=\pm I$, or else $T\mp I$ is nonzero nilpotent. In the latter case, $T$ commutes with the antilinear involution $v\mapsto\sigma_1\bar v$, which therefore preserves the eigenline, so this line contains a real vector. This vector is proportional to some $e_\gamma$, since its coordinates have the same modulus. In all cases $D(\lambda,\gamma)\in2\pi\Z$ for some $\gamma$, and $\lambda$ lies in a gap.

Let $\lambda$ be interior to $G_j$, so that $D^-(\lambda)<-2\pi j<D^+(\lambda)$. The function $D(\lambda,\cdot)+2\pi j$ changes sign, so it vanishes at two points $\gamma_1,\gamma_2$ distinct modulo $2\pi$, and is not constant. Then $T$ has two independent eigenvectors $e_{\gamma_1},e_{\gamma_2}$, with eigenvalues $(-1)^jr_1$, $(-1)^jr_2$ where $r_1r_2=1$. If $r_1=r_2=1$, then $T=(-1)^jI$ and $D(\lambda,\cdot)$ would be constant. Hence $(-1)^j\Delta>2$. Finally, let $\lambda=\lambda_j^+$. Then $D(\lambda,\cdot)+2\pi j\le0$, with a zero $\gamma_1$. If $(-1)^j\Delta>2$, then $T$ would have a second eigenvector $e_{\gamma_2}$, with eigenvalue $(-1)^j/r_1$ where $r_1\ne1$. Near $\gamma_1$ and $\gamma_2$, the homeomorphism $H$ would be contracting at one and expanding at the other, and $D+2\pi j$ would change sign. Hence $\Delta=2(-1)^j$. The same holds at $\lambda_j^-$. If $\lambda_j^-=\lambda_j^+$, then $D(\lambda,\cdot)\equiv-2\pi j$ and every $e_\gamma$ is an eigenvector, with eigenvalue $(-1)^jr_\gamma$. A $2\times2$ matrix with three pairwise non-collinear eigenvectors is scalar, and $\det T=1$, so $T=(-1)^jI$.

\emph{(iv)} This is Theorem~\ref{IIC:th:rotation}(iii). For example, $D^+(\lambda)=-2\pi(j+k)$ is equivalent to $D^+(\lambda-\pi k)\circ\theta_k=-2\pi j$. For $\rho$, we use $T(\lambda+\pi k)=(-1)^kT(\lambda)\circ\theta_k$.
\end{proof}

\section{Laws}
\begin{lemme}[increments of the angle and logarithmic length]\label{IIC:lem:angle}
For real $|\lambda|\le\varrho$ and $0<h\le1$, let $\delta$ be the principal argument of $e^{2\ii\psi_0(h,\lambda)}$ and put $\ell=\log r_0(h,\lambda)$. Then $X_h=(\delta,\ell)$ satisfies $\|X_h\|_{L^p}\le C_p\sqrt h$ for every finite $p$, and
\[
 \E X_h=h(-2\lambda,b^2/2)+O(h^{3/2}),\qquad
 \operatorname{Cov}(X_h)=h\operatorname{diag}(2b^2,b^2/2)+O(h^{3/2}).
\]
\end{lemme}
\begin{proof}
Write $v=F(h,\lambda)e_0$ and $v_1=1+a$. Since $v_2=\overline{v_1}$, the real and imaginary parts of a single logarithm give both increments. With $\xi=I(\un_{(0,h)})$, a circular complex Gaussian of variance $h$, the transfer series gives
\[
 a=\ii b\,\xi+h(b^2/2-\ii\lambda)+b^2\fJ^0_{2,+}+O_{L^p}(h^{3/2}).
\]
Here $\fJ^0_{2,+}$ is the centered second integral at $\lambda=0$, of order $h$ in every $L^p$. Setting $\lambda=0$ in the first two integrals costs $O_{L^p}(h^{3/2})$, as does the tail of degree at least three.

On $|a|\le1/4$ we have $\ell+\ii\delta/2=\log(1+a)=a-a^2/2+O(|a|^3)$. The exceptional event has probability $O(h^q)$ for every $q$, since $\|a\|_p\le C_p\sqrt h$. There $|\delta|\le\pi$ and $|\ell|\le\log\|F\|\le\|F-I\|$ by the determinant identity. Thus Hölder's inequality and Theorem~\ref{IIB:th:cocycle}(iii) give the same expansion in $L^p$ with error $O(h^{3/2})$. The mean follows from $\E a^2=-b^2\E\xi^2+O(h^{3/2})=O(h^{3/2})$. For the covariance it suffices to retain the linear terms $(2b\operatorname{Re}\xi,-b\operatorname{Im}\xi)$, since the remainder is $O(h)$ in $L^2$.
\end{proof}

\begin{proof}[Proof of Theorem~\ref{IIC:th:lois}]
\emph{(i)} Fix real $\lambda$ and put $h=2^{-n}$, $x_j=jh$. On $(x_{j-1},x_j]$ let $\delta_j$ be the increment of $2\psi_0(\cdot,\lambda)$ reduced to $(-\pi,\pi]$, and $\ell_j$ the increment of $\log r_0(\cdot,\lambda)$. By continuity of the lifted angle, almost surely for all sufficiently large $n$,
\begin{equation}\label{IIC:eq:somme}
 (\vartheta(\lambda),\log r_0(1,\lambda))=\sum_{j=1}^{2^n}(\delta_j,\ell_j).
\end{equation}
Condition on the noise up to $x_{j-1}$. By the cocycle property, the incoming length factors out and the incoming angle $\gamma=2\psi_0(x_{j-1},\lambda)$ can be removed by conjugating the independent transfer $F_j=F(x_j,x_{j-1};\lambda)$ by $R_\gamma=\operatorname{diag}(e^{\ii\gamma/2},e^{-\ii\gamma/2})$. In the Wick series, $R_\gamma^{-1}F_jR_\gamma$ amounts to replacing $g_k$ by $e^{-\ii\gamma}g_k$. Rotation and translation preserve the noise law, so the conditional law of the pair is that of $X_h$. The pairs in each row are therefore independent.

For each fixed nonzero linear functional $u$, Lemma~\ref{IIC:lem:angle} gives $2^n\E|u(X_h-\E X_h)|^4=O(h)$ and a strictly positive limiting variance for the sum. Lyapunov's theorem and the Cramér--Wold device (\cite{Bil95}, Theorems 27.3 and 29.4) give a Gaussian limit with mean $(-2\lambda,b^2/2)$ and covariance $\operatorname{diag}(2b^2,b^2/2)$. By \eqref{IIC:eq:somme} this is the law of the pair on the left. The diagonal covariance gives independence.

\emph{(ii)} Since $\vartheta$ is strictly decreasing, $\{\mu_j>\pi j+a\}=\{\vartheta(\pi j+a)>-2\pi j\}$, of probability $\PP(\cN(0,2b^2)>2a)=\PP(\cN(0,b^2/2)>a)$.

\emph{(iii)} By Theorem~\ref{IIC:th:lacunes}(i), $|\lambda_j^\pm-\pi j|\le\pi+|\mu_{j-1}-\pi(j-1)|+|\mu_{j+1}-\pi(j+1)|$, and we conclude by (ii). For $\rho_j$, by Theorem~\ref{IIC:th:lacunes}(iv) it suffices to treat $j=0$, and $|\log|\rho_0||\le\log\|T(\mu_0)\|$ since $\|T^{-1}\|=\|T\|$. Let $X_k=\sup_{|\lambda-\pi k|\le\pi}\|T(\lambda)\|$. The $X_k$ have the same law, which is integrable (Theorem~\ref{IIA:th:transfert}). On $\{|\mu_0|\le\pi K\}$, $\|T(\mu_0)\|\le\max_{|k|\le K}X_k$. The function $t\mapsto\log^{2p}(e^{2p}+t)$ is concave on $\R_+$, so $\E\log^{2p}(e^{2p}+\max_{|k|\le K}X_k)\le\log^{2p}\big(e^{2p}+(2K+1)\E X_0\big)$. By Cauchy--Schwarz,
\[
 \E\log^p\|T(\mu_0)\|\le\sum_{K\ge1}\log^{p}\big(e^{2p}+(2K+1)\E X_0\big)\,\PP\big(|\mu_0|>\pi(K-1)\big)^{1/2}<\infty,
\]
the tail of $\mu_0$ being Gaussian.
\end{proof}

\begin{remarque}
The law of $\mu_j$ does not depend on the distribution of the gaps: it is a property of the Dirichlet line alone. To first order in $b$, $\vartheta(\lambda)\approx-2\lambda+2b\operatorname{Re}\int_0^1u$, hence $\mu_0\approx b\operatorname{Re}\int_0^1u$, with variance $b^2/2$; the theorem says that this law is exact.
\end{remarque}

\medskip\noindent On any finite window the gaps are separated almost surely. The data are therefore admissible for the harmonic problem of Part~\partref{IV-A} with a finite random constant. To enlarge the window we will also need estimates on this constant. Before deriving them, we turn to a question that can be asked without locating a single gap. How much does the discriminant itself change along a Galerkin trajectory?
\endgroup

\groupetoc{III}{The Galerkin generator and the invariance of the discriminant}
\begingroup
\providecommand{\E}{}\renewcommand{\E}{\mathbb E}
\providecommand{\C}{}\renewcommand{\C}{\mathbb C}
\providecommand{\Z}{}\renewcommand{\Z}{\mathbb Z}
\providecommand{\N}{}\renewcommand{\N}{\mathbb N}
\providecommand{\ii}{}\renewcommand{\ii}{\mathrm i}
\providecommand{\cL}{}\renewcommand{\cL}{\mathcal L}
\providecommand{\cH}{}\renewcommand{\cH}{\mathcal H}
\providecommand{\cP}{}\renewcommand{\cP}{\mathcal P}
\providecommand{\cT}{}\renewcommand{\cT}{\mathcal T}
\providecommand{\NA}{}\renewcommand{\NA}{\mathcal N_A}
\providecommand{\NB}{}\renewcommand{\NB}{\mathcal N_B}
\providecommand{\Sym}{}\renewcommand{\Sym}{\operatorname{Sym}}
\providecommand{\bk}{}\renewcommand{\bk}[1]{\langle#1\rangle}
\debutpartie{III-A}{The Galerkin generator in Fock space}{1}
\noindent The dual estimate of Proposition~\ref{I:prop:dual} tests the error against vectors bounded in the graph norm of $A_m$. In the Wick basis the linear generator is diagonal, with entries determined by the modulation. The cubic term couples different modulations. We estimate these couplings and show that the graph norm still controls the component at large modulation, up to an arbitrarily small power of the cutoff (Theorem~\ref{IIIA:th:apriori}).

\section{The Fock space of the box}\label{IIIA:sec:box}
We fix $m\ge1$ and $q>0$. Let $\Lambda=\{k\in\Z:|k|\le m\}$, $\mu_m$ the law of $(g_k)_{k\in\Lambda}$, independent standard complex Gaussians, and $\cH_m=L^2(\C^\Lambda,\mu_m)$, with inner product $\bk{\phi,\psi}=\E[\bar\phi\psi]$. We write $\cP_m$ for the space of polynomials in the $g_k,\bar g_k$, $k\in\Lambda$.

\subsection{Wick monomials}\label{IIIA:sec:wick}
For a standard complex Gaussian $g$ and $a,b\in\N$, we set
\[
 {:}g^a\bar g^b{:}=\sum_{j=0}^{\min(a,b)}(-1)^j\,j!\binom aj\binom bj\,g^{a-j}\bar g^{b-j} .
\]
For $\alpha,\beta\in\N^\Lambda$, the \emph{Wick monomial} is $w_{\alpha,\beta}=\prod_{k\in\Lambda}{:}g_k^{\alpha_k}\bar g_k^{\beta_k}{:}$. Its \emph{degree} is $d=|\alpha|+|\beta|$, its \emph{bidegree} $(|\alpha|,|\beta|)$, its \emph{charge} $|\alpha|-|\beta|$, and its \emph{modulation}
\[
 \Omega(\alpha,\beta)=\sum_{k\in\Lambda}k^2(\alpha_k-\beta_k).
\]
We write $A_k=\partial/\partial g_k$ and $B_k=\partial/\partial\bar g_k$ on $\cP_m$.
\begin{lemme}[reminder]\label{IIIA:lem:wick}\leavevmode\par\nobreak
\begin{resultitems}
\item[\textup{(i)}] The $w_{\alpha,\beta}$ form an orthogonal basis of $\cH_m$, and $\|w_{\alpha,\beta}\|^2=\alpha!\,\beta!$.
\item[\textup{(ii)}] On Wick monomials, we have $A_kw_{\alpha,\beta}=\alpha_kw_{\alpha-e_k,\beta}$ and $B_kw_{\alpha,\beta}=\beta_kw_{\alpha,\beta-e_k}$. The formal adjoints on $\cP_m$ are $A_k^\dagger w_{\alpha,\beta}=w_{\alpha+e_k,\beta}$ and $B_k^\dagger w_{\alpha,\beta}=w_{\alpha,\beta+e_k}$.
\item[\textup{(iii)}] On $\cP_m$, multiplication by $g_k$ is $A_k^\dagger+B_k$, and multiplication by $\bar g_k$ is $B_k^\dagger+A_k$. We have $[A_k,A_l^\dagger]=[B_k,B_l^\dagger]=\delta_{kl}$, and the other commutators between these operators vanish.
\end{resultitems}
\end{lemme}
\begin{proof}
It suffices to treat one coordinate. Let $G(s,t)=\exp(sg+t\bar g-st)=\sum_{a,b}\frac{s^at^b}{a!\,b!}{:}g^a\bar g^b{:}$. The expansion is that of $e^{sg}e^{t\bar g}e^{-st}$. Since $\E\exp(\lambda g+\mu\bar g)=e^{\lambda\mu}$, we have $\E[G(s,t)\overline{G(s',t')}]=\exp(s\bar s'+t\bar t')$, hence orthogonality and the norms. Polynomials are dense in $L^2$ of a Gaussian. From $\partial_gG=sG$ and $gG=(\partial_s+t)G$ we obtain $\partial_g{:}g^a\bar g^b{:}=a\,{:}g^{a-1}\bar g^b{:}$ and $g\,{:}g^a\bar g^b{:}={:}g^{a+1}\bar g^b{:}+b\,{:}g^a\bar g^{b-1}{:}$. The adjoint of $A$ therefore maps ${:}g^a\bar g^b{:}$ to ${:}g^{a+1}\bar g^b{:}$, by (i), and (iii) follows.
\end{proof}
The \emph{atoms} are the unit vectors $e_{\alpha,\beta}=w_{\alpha,\beta}/\sqrt{\alpha!\,\beta!}$. We write $\Pi_d$ for the orthogonal projection onto the atoms of degree $d$. Its range is finite dimensional. For dyadic $E$, $E=2^i$ with $i\ge0$, we write $Q_E$ for the projection onto the atoms such that $E\le1+|\Omega|<2E$. This is the modulation \emph{shell} $E$. These projections commute with each other. For an atom $z$ and $v\in\cH_m$, we write $v_z=\bk{e_z,v}$ and $v_d=\Pi_dv$.

\subsection{Symmetric tensors}
For $n_+,n_-\in\N$, let $\cT_{n_+,n_-}$ be the space of functions $c:\Lambda^{n_+}\times\Lambda^{n_-}\to\C$, written $c(K;L)$, with the $\ell^2$ norm, and $\cT^{\rm s}_{n_+,n_-}$ the subspace of functions symmetric separately in $K$ and in $L$. We write $\Sym$ for the orthogonal projection onto this subspace. For a list $K=(k_1,\dots,k_{n})$, let $[K]\in\N^\Lambda$ be its occupation vector. We set
\[
 \iota(c)=\frac1{\sqrt{n_+!\,n_-!}}\sum_{K,L}c(K;L)\,w_{[K],[L]} .
\]
\begin{lemme}\label{IIIA:lem:tens}\leavevmode\par\nobreak
\begin{resultitems}
\item[\textup{(i)}] $\iota$ is an isometry of $\cT^{\rm s}_{n_+,n_-}$ onto the space of vectors of bidegree $(n_+,n_-)$, and $\iota(c)=\iota(\Sym c)$ for every $c\in\cT_{n_+,n_-}$. Both modulation and degree can be read directly from the lists. In fact, $\iota$ intertwines $Q_E$ with multiplication by the indicator of $\{E\le1+|\sum_ik_i^2-\sum_jl_j^2|<2E\}$, which commutes with $\Sym$.
\item[\textup{(ii)}] For $c\in\cT^{\rm s}_{n_+,n_-}$ and $p\in\Lambda$: $A_p\,\iota(c)=\sqrt{n_+}\;\iota(c')$ with $c'(K';L)=c(p,K';L)$. For every $c\in\cT_{n_+,n_-}$, symmetric or not, $A_p^\dagger\,\iota(c)=\sqrt{n_++1}\;\iota(\delta_p\otimes c)$, where $(\delta_p\otimes c)(k_0,K;L)=\mathbf 1_{k_0=p}\,c(K;L)$. Likewise for $B_p$, $B_p^\dagger$ and the second list.
\end{resultitems}
\end{lemme}
\begin{proof}
(i) For symmetric $c$, write $c(\alpha;\beta)$ for its common value on the lists with occupations $(\alpha,\beta)$. There are $\frac{n_+!}{\alpha!}\frac{n_-!}{\beta!}$ such lists. Hence
\begin{align*}
 \sum_{K,L}c(K;L)\,w_{[K],[L]}&=\sum_{\alpha,\beta}c(\alpha;\beta)\frac{n_+!\,n_-!}{\alpha!\,\beta!}\,w_{\alpha,\beta},\\
 \|\iota(c)\|^2&=\sum_{\alpha,\beta}|c(\alpha;\beta)|^2\frac{n_+!\,n_-!}{\alpha!\,\beta!}=\sum_{K,L}|c(K;L)|^2,
\end{align*}
by Lemma~\ref{IIIA:lem:wick}(i). The monomial $w_{[K],[L]}$ does not depend on the order of the lists, so that $\iota(c)=\iota(\Sym c)$.

(ii) By Lemma~\ref{IIIA:lem:wick}(ii), $A_pw_{[K],[L]}=\sum_{i:k_i=p}w_{[K\setminus i],[L]}$. By symmetry of $c$,
\[
 \sum_{K,L}c(K;L)\,A_pw_{[K],[L]}=n_+\sum_{K',L}c(p,K';L)\,w_{[K'],[L]},
\]
and $n_+/\sqrt{n_+!}=\sqrt{n_+}/\sqrt{(n_+-1)!}$. For $A_p^\dagger$, without any symmetry assumption,
\[
 \sum_{K,L}c(K;L)\,w_{[p,K],[L]}=\sum_{K_0,L}(\delta_p\otimes c)(K_0;L)\,w_{[K_0],[L]},
\]
and we adjust the normalization.
\end{proof}

\section{The Galerkin generator}
The Galerkin flow of rank $m$ is the flow of the vector field $\dot u_k=\ii k^2u_k+\ii q\,N_k(u)$, $k\in\Lambda$, with
\[
 N_k(u)=\sum_{\substack{a-b+c=k\\a,b,c\in\Lambda}}u_a\bar u_bu_c-2M(u)u_k,\qquad M(u)=\sum_{j\in\Lambda}|u_j|^2 .
\]
By Part \partref{I} (Lemma~\ref{I:lem:flot}), it preserves $\mu_m$, and $U_m(t)\phi=\phi\circ\Phi_m(t)$ is a strongly continuous unitary group on $\cH_m$, with skew-adjoint generator $A_m$.

\subsection{The operators}
We write $\NA=\sum_kA_k^\dagger A_k$ and $\NB=\sum_kB_k^\dagger B_k$. On a vector of bidegree $(n_+,n_-)$ they equal $n_+$ and $n_-$. All indices below lie in $\Lambda$. We set
\[
 T_A=\sum_{a-b+c=p}A_a^\dagger B_b^\dagger A_c^\dagger A_p,\qquad
 V_A=\sum_{a+c=b+p}A_a^\dagger A_c^\dagger A_bA_p,\qquad
 \Xi^\dagger=\sum_aA_a^\dagger B_a^\dagger,
\]
and $T_B$, $V_B$ the operators obtained by exchanging the letters $A$ and $B$. The operator $T_A$ \emph{splits} a holomorphic letter $p$ into three letters $a,c$ (holomorphic) and $b$ (antiholomorphic). The operator $V_A$ \emph{scatters} two holomorphic letters while preserving their sum. We also write
\[
 T'_A=\sum_{\substack{a-b+c=p\\b\notin\{a,c\}}}A_a^\dagger B_b^\dagger A_c^\dagger A_p,\qquad\Delta_A=\sum_pA_p^{\dagger2}B_p^\dagger A_p,
\]
for the \emph{non-resonant} splittings and the \emph{diagonal} splitting.

\begin{theoreme}[Fock form]\label{IIIA:th:fock}\leavevmode\par\nobreak
\begin{resultitems}
\item[\textup{(i)}] We have $\cP_m\subset D(A_m)$, and $A_m$ acts on $\cP_m$ by differentiation along the vector field. On $\cP_m$,
\[
 A_m=A^0+\cL^++\cL^0+\cL^-,\qquad A^0=\ii\sum_kk^2\big(A_k^\dagger A_k-B_k^\dagger B_k\big),
\]
where $A^0$ multiplies each atom by $\ii\Omega$, and
\begin{equation}\label{IIIA:eq:fock}
\begin{aligned}
 \cL^+&=\ii q\big[T_A-T_B-2\,\Xi^\dagger(\NA-\NB)\big]=\ii q\big[(T'_A-\Delta_A)-(T'_B-\Delta_B)\big],\\
 \cL^0&=\ii q\big[(V_A-2\NA^2)-(V_B-2\NB^2)\big],\\
 \cL^-&=-(\cL^+)^*=\ii q\big[T_A^*-T_B^*-2(\NA-\NB)\,\Xi\big].
\end{aligned}
\end{equation}
The operator $\cL^\pm$ changes the degree by $\pm2$, $\cL^0$ preserves it; all of them preserve the charge, and $\cL^0$ the bidegree.
\item[\textup{(ii)}] For $v\in D(A_m)$ and every $d\ge0$,
\begin{equation}\label{IIIA:eq:coef}
 \Pi_dA_mv=\ii\Omega\,v_d+\cL^+v_{d-2}+\cL^0v_d+\cL^-v_{d+2},
\end{equation}
where $\ii\Omega$ denotes multiplication of each coefficient by $\ii\Omega_z$, and where $v_{-2}=v_{-1}=0$.
\end{resultitems}
\end{theoreme}
\begin{proof}
\emph{Domain.} Let $\phi\in\cP_m$, and let $X\phi$ be its derivative along the vector field, which is a polynomial. For every $g$, $\phi(\Phi_m(t)g)-\phi(g)=\int_0^t(X\phi)(\Phi_m(s)g)\,ds$. Hence $(U_m(t)\phi-\phi)/t-X\phi=\frac1t\int_0^t(U_m(s)X\phi-X\phi)\,ds$, which tends to zero in $\cH_m$ by strong continuity. Thus $\phi\in D(A_m)$ and $A_m\phi=X\phi$. Since $A_m$ is skew-adjoint, $\bk{A_m\phi,\psi}=-\bk{\phi,A_m\psi}$ for $\phi,\psi\in\cP_m$.

\emph{Free part.} The vector field is $X=\sum_k(F_kA_k+\overline{F_k}B_k)$ with $F_k=\ii k^2u_k+\ii qN_k$, the functions acting by multiplication. By Lemma~\ref{IIIA:lem:wick}(iii), $\sum_k\ii k^2(u_kA_k-\bar u_kB_k)=\ii\sum_kk^2(A_k^\dagger A_k-B_k^\dagger B_k)$, the terms $B_kA_k$ and $A_kB_k$ cancelling.

\emph{Nonlinear part.} It equals $\ii q(\mathcal A-\tilde{\mathcal A})$ with $\mathcal A=\sum_pN_pA_p$ and $\tilde{\mathcal A}=\sum_p\overline{N_p}B_p$, the image of $\mathcal A$ under the exchange of the letters $A$ and $B$. In the sum defining $N_p$, the terms $b=a$ and $b=c$ each equal $M u_p$, and the term $a=b=c=p$ is counted twice. Hence
\[
 N_p=\sideset{}{'}\sum_{a-b+c=p}u_a\bar u_bu_c-|u_p|^2u_p,
\]
where $\sum'$ runs over $b\notin\{a,c\}$. In $\sum'$, we write $u_a\bar u_bu_c=(A_a^\dagger+B_a)(B_b^\dagger+A_b)(A_c^\dagger+B_c)$. Since $b\notin\{a,c\}$, $A_b$ commutes with $A_a^\dagger$ and $A_c^\dagger$, and $B_b^\dagger$ with $B_a$ and $B_c$. Each term of the expansion can therefore be put in normal order, creations on the left, with no commutator term, and it stays so after right multiplication by $A_p$. The terms with three creations are $\sum'A_a^\dagger B_b^\dagger A_c^\dagger A_p=T'_A$. The terms with two creations are
\[
 \sideset{}{'}\sum\big[A_a^\dagger B_b^\dagger B_cA_p+B_b^\dagger A_c^\dagger B_aA_p+A_a^\dagger A_c^\dagger A_bA_p\big]=2\sideset{}{'}\sum A_a^\dagger B_b^\dagger B_cA_p+\sideset{}{'}\sum A_a^\dagger A_c^\dagger A_bA_p,
\]
by exchanging $a$ and $c$. For the diagonal term, normal ordering gives, the index $p$ being understood,
\[
 (A^\dagger+B)(B^\dagger+A)(A^\dagger+B)=A^{\dagger2}B^\dagger+2A^\dagger B^\dagger B+A^{\dagger2}A+2A^\dagger AB+B^\dagger B^2+AB^2+2A^\dagger+2B .
\]
Multiplied on the right by $A_p$, it contributes $-\Delta_A$ in degree $+2$, and $-\sum_p(2A^\dagger B^\dagger BA+A^{\dagger2}A^2+2A^\dagger A)$ in degree $0$.

\emph{Degree $+2$.} We obtain $\cL^+=\ii q[(T'_A-\Delta_A)-(T'_B-\Delta_B)]$. In $T_A$, the terms $b=a$ and $b=c$ each equal $\Xi^\dagger\NA$, and $a=b=c$ gives $\Delta_A$, counted twice. Hence $T_A=T'_A+2\Xi^\dagger\NA-\Delta_A$, which gives the first form.

\emph{Degree $0$.} The set of $(a,b,c,p)$ with $a-b+c=p$ and $b\notin\{a,c\}$ is invariant under $(a,b,c,p)\mapsto(b,a,p,c)$, since $a\ne p$ is equivalent to $b\ne c$. This change of indices maps $\sum'A_a^\dagger B_b^\dagger B_cA_p$ to its image under the exchange of $A$ and $B$. These two terms therefore cancel in $\mathcal A-\tilde{\mathcal A}$, as do the terms $2A_p^\dagger B_p^\dagger B_pA_p$, which are symmetric. What remains, for the letter $A$, is $\sum'A_a^\dagger A_c^\dagger A_bA_p-\sum_p(A_p^{\dagger2}A_p^2+2A_p^\dagger A_p)$. In $V_A$, the terms $b=a$ and $b=c$ each equal $\sum_{a,p}A_a^\dagger A_p^\dagger A_aA_p=\NA^2-\NA$, and $a=b=c$ gives $\sum_pA_p^{\dagger2}A_p^2$, counted twice. Hence $\sum'A_a^\dagger A_c^\dagger A_bA_p=V_A-2\NA^2+2\NA+\sum_pA_p^{\dagger2}A_p^2$, and what remains is $V_A-2\NA^2$.

\emph{Negative degrees.} The vector field has components of degrees $-4,-2,0,2$ at most. By the antisymmetry of $A_m$ on $\cP_m$, and that of $A^0$, the sum $\cL$ of the non-free components is antisymmetric. One can also check antisymmetry directly. In real coordinates the nonlinear vector field has zero divergence by its Hamiltonian form and is tangent to the mass spheres. Its divergence with respect to the Gaussian density is therefore zero, and integration by parts on polynomials gives the same identity. The component of degree $-4$ is minus the adjoint of the component of degree $+4$, which vanishes. Its component of degree $-2$ is $-(\cL^+)^*$. Since $(\Xi^\dagger(\NA-\NB))^*=(\NA-\NB)\Xi$, we obtain the last line of \eqref{IIIA:eq:fock}.

\emph{(ii).} Let $z$ be an atom of degree $d$. Since $e_z\in\cP_m\subset D(A_m)$ and $A_m$ is skew-adjoint, $\bk{e_z,A_mv}=-\bk{A_me_z,v}$. Now $A_me_z=\ii\Omega_ze_z+\cL e_z$, and $\cL e_z$ is a finite sum of atoms of degrees $d-2,d,d+2$. Hence
\[
 \bk{e_z,A_mv}=\ii\Omega_zv_z-\sum_{d'}\bk{\cL e_z,v_{d'}}=\ii\Omega_zv_z+\sum_{d'}\bk{e_z,\cL v_{d'}},
\]
by the antisymmetry of $\cL$ on $\cP_m$, the $v_{d'}$ being polynomials. We separate the degrees.
\end{proof}

\subsection{Tensor form}
For $c\in\cT_{n_+,n_-}$, define $\hat\tau_Ac\in\cT_{n_++1,n_-+1}$ and $\sigma_Ac\in\cT_{n_+,n_-}$ by
\begin{align*}
 (\hat\tau_Ac)(a,c',K';b,L)&=\varepsilon(a,b,c')\,\mathbf 1_{a-b+c'\in\Lambda}\;c(a-b+c',K';L),\\
 (\sigma_Ac)(a,c',K'';L)&=\sum_{\substack{p,b\in\Lambda\\p+b=a+c'}}c(p,b,K'';L),
\end{align*}
where $\varepsilon(a,b,c')$ equals $1$ if $b\notin\{a,c'\}$, $-1$ if $a=b=c'$, and $0$ otherwise. We define $\hat\tau_B$ and $\sigma_B$ likewise, acting on the second list.
\begin{lemme}\label{IIIA:lem:formes}
For $c\in\cT^{\rm s}_{n_+,n_-}$,
\[
 (T'_A-\Delta_A)\,\iota(c)=n_+\sqrt{(n_++1)(n_-+1)}\;\iota(\hat\tau_Ac),\qquad V_A\,\iota(c)=n_+(n_+-1)\;\iota(\sigma_Ac).
\]
\end{lemme}
\begin{proof}
We apply Lemma~\ref{IIIA:lem:tens}(ii) four times. Symmetry is required only for the annihilations, which act first. The annihilation of $p$ gives $\sqrt{n_+}$, the creations of $c'$, $a$ and $b$ give $\sqrt{n_+}$, $\sqrt{n_++1}$ and $\sqrt{n_-+1}$, and the sum over $(a,b,c')$ with $p=a-b+c'$ gives $\hat\tau_Ac$, before symmetrization. The same argument applies to $V_A$, with the factors $\sqrt{n_+}\sqrt{n_+-1}$ for the annihilations and $\sqrt{n_+-1}\sqrt{n_+}$ for the creations.
\end{proof}

\section{Blocks between modulation shells}
We write $\mathsf d(n)$ for the number of divisors of the integer $n\ge1$. For every $\eta>0$, $\mathsf d(n)\le C_\eta n^\eta$.
\begin{proposition}\label{IIIA:prop:blocs}
For every $\eta>0$, there is $C_\eta$ such that, for all $m\ge1$, $d\ge0$ and dyadic $R,S$,
\begin{align}
 \|Q_S\,\cL^+\Pi_d\|&\le C_\eta\,q\,(d+2)^2\,m^\eta\sqrt S,\label{IIIA:eq:bplus}\\
 \|Q_S\,\cL^0\,\Pi_dQ_R\|&\le12\,q\,(d+1)^2(RS)^{1/4},\label{IIIA:eq:bzero}\\
 \|Q_S\,\cL^-\Pi_{d+2}Q_R\|&\le C_\eta\,q\,(d+2)^2\,m^\eta\sqrt R.\label{IIIA:eq:bmoins}
\end{align}
\end{proposition}
\begin{proof}
The three operators preserve the decomposition into bidegrees, up to a shift. It suffices to bound each block of bidegree $(n_+,n_-)$, with $n_++n_-=d$, by Lemma~\ref{IIIA:lem:formes}. Multiplications by indicators of shells commute with $\Sym$, which has norm one.

\emph{Splitting.} An output $(a,c',K';b,L)$ of $\hat\tau_A$ determines its input $(p,K';L)$, $p=a-b+c'$. Hence
\[
 \|Q_S\hat\tau_Ac\|^2\le\nu_S\,\|c\|^2,
\]
where $\nu_S$ bounds the number of outputs in shell $S$ with $\varepsilon\ne0$ for a prescribed input. The useful variables are the two displacements from the input frequency. Write $a=p+\alpha$, $c'=p+\beta$ and $b=p+\alpha+\beta$. The change from the incoming modulation $\Omega_{\rm e}$ is then $(p+\alpha)^2+(p+\beta)^2-(p+\alpha+\beta)^2-p^2=-2\alpha\beta$.

The restriction $\varepsilon\ne0$ leaves two possibilities, either $\alpha\beta\ne0$ or $\alpha=\beta=0$. Only the latter contributes at zero change of modulation. For the other outputs there are at most $S+2$ integers $\nu=\alpha\beta$ satisfying $S\le1+|\Omega_{\rm e}-2\nu|<2S$. Each nonzero integer in this range has $2\mathsf d(|\nu|)$ representations as $\alpha\beta$, and the cutoff imposes $|\nu|\le4m^2$. Thus $\nu_S\le1+(S+2)\,2C_\eta(4m^2)^\eta$. Restoring the factor $n_+\sqrt{(n_++1)(n_-+1)}$ and adding the contribution of $B$ gives \eqref{IIIA:eq:bplus}, since $(n_++n_-)\sqrt{(n_++1)(n_-+1)}\le(d+2)^2$. We obtain \eqref{IIIA:eq:bmoins} by taking adjoints, using $Q_S\cL^-\Pi_{d+2}Q_R=-(Q_R\cL^+\Pi_dQ_S)^*$.

\emph{Scattering.} The entries of $\sigma_A$ are $0$ or $1$. An output $(a,c',K'';L)$ is connected to an input $(p,b,K'';L)$ precisely when $p+b=a+c'$. Fix the input and write $s=p+b$. Since the sum of the two new indices is prescribed, their difference $\delta=a-c'$ determines both of them. The outgoing modulation is $\Omega_0+\frac12(s^2+\delta^2)$, where $\Omega_0$ accounts for the unchanged letters.

Membership in shell $S$ restricts $\delta^2$ to two intervals of length $2S$. An interval of length $\ell$ contains the squares of at most $2(\sqrt\ell+1)$ integers. Thus a column has at most $4(\sqrt{2S}+1)\le10\sqrt S$ nonzero entries in shell $S$ and, by symmetry, a row has at most $10\sqrt R$ in shell $R$. Schur's test gives $\|Q_S\sigma_AQ_R\|\le10(RS)^{1/4}$. The remaining term $2(\NA^2-\NB^2)$ acts within a single shell and has norm at most $2d^2$ in degree $d$. Combining the two contributions and using $n_+(n_+-1)+n_-(n_--1)\le d^2$ gives \eqref{IIIA:eq:bzero} with constant $10+2$.
\end{proof}

\section{A priori estimate on the graph ball}

We now combine the bounds between modulation shells. The point is to recover decay at high modulation from the graph norm, even though the linear and nonlinear terms in the generator may cancel.\par\nopagebreak[3]
\begin{theoreme}\label{IIIA:th:apriori}
For every $\eta>0$, there is $C_{q,\eta}$ such that, for every $m\ge1$, every $v\in D(A_m)$ with $\|v\|+\|A_mv\|\le1$, every $d\ge0$ and every dyadic $E$,
\begin{equation}\label{IIIA:eq:apriori}
 \|Q_E\Pi_dv\|\le C_{q,\eta}\,m^\eta\,(d+4)^3\,E^{-1/2}.
\end{equation}
\end{theoreme}
The graph norm therefore controls half a power of the free modulation, in each degree. The operator $A_m$ itself is not bounded relative to $\Omega$ uniformly in $m$, because the norm of $\cL^+$ on an atom grows like $m$.
\begin{proof}
The equation for degree $d$ involves degree $d+2$. We will exploit the decay at high modulation to make the coefficient of this higher degree strictly smaller than one. Set $x_d=\sup_E\sqrt E\,\|Q_Ev_d\|$. An atom of degree $d$ satisfies $1+|\Omega|\le(d+1)m^2$. In particular $x_d\le m\sqrt{d+1}$, and the number $n_d$ of nonempty shells in degree $d$ satisfies $n_d\le1+\log_2((d+1)m^2)$. The first bound is crude, but its polynomial dependence on the degree will suffice to terminate the iteration.

\emph{An inequality between neighboring degrees.} For $E\ge2$, the multiplier on the range of $Q_E$ satisfies $|\Omega|\ge E-1\ge E/2$. We can therefore solve \eqref{IIIA:eq:coef} for the degree-$d$ component by dividing by $\ii\Omega$. This gives
\[
 \|Q_Ev_d\|\le\frac2E\Big(\|Q_E\Pi_dA_mv\|+\|Q_E\cL^+v_{d-2}\|+\|Q_E\cL^0v_d\|+\|Q_E\cL^-v_{d+2}\|\Big).
\]
The graph norm bounds the first term in parentheses by $1$. Put $c_1=C_\eta q(d+2)^2m^\eta$ and $c_2=12q(d+1)^2$, choosing $C_\eta$ large enough that $c_2\le c_1$. Creation is controlled directly by \eqref{IIIA:eq:bplus}, which gives $\|Q_E\cL^+v_{d-2}\|\le c_1\sqrt E$. For the degree-preserving term we retain the dependence on the incoming modulation. Combining \eqref{IIIA:eq:bzero} with $\|Q_Rv_d\|\le\min(1,x_d/\sqrt R)$ gives
\[
 \|Q_E\cL^0v_d\|\le c_2E^{1/4}\sum_RR^{1/4}\min\big(1,x_d/\sqrt R\big)\le13\,c_2\,E^{1/4}\sqrt{x_d},
\]
where we split the dyadic sum at $R=x_d^2$. For the last term the weight in \eqref{IIIA:eq:bmoins} just cancels the decay of each incoming shell. We therefore pay for the number of such shells, obtaining $\|Q_E\cL^-v_{d+2}\|\le\sum_Rc_1\sqrt R\,\|Q_Rv_{d+2}\|\le c_1\,n_{d+2}\,x_{d+2}$. Together these bounds give, for $E\ge2$,
\begin{equation}\label{IIIA:eq:base}
 \sqrt E\,\|Q_Ev_d\|\le\sqrt2+2c_1+26\,c_2\,E^{-1/4}\sqrt{x_d}+2c_1n_{d+2}\,E^{-1/2}\,x_{d+2}.
\end{equation}
\emph{Choice of threshold.} We choose $\vartheta=\max(2,(8c_1n_{d+2})^2)$ so that the last term in \eqref{IIIA:eq:base} can be absorbed in an iteration over degrees. Below the threshold, $E<\vartheta$, the unit norm bound gives $\sqrt E\|Q_Ev_d\|\le\sqrt\vartheta\le2+8c_1n_{d+2}$. For $E\ge\vartheta$ the coefficient of $x_{d+2}$ is small enough to bound the last term by $x_{d+2}/4$. Young's inequality bounds the third term by $x_d/4+(26c_2)^2E^{-1/2}\le x_d/4+85\,c_2$. Taking the supremum over both ranges gives
\[
 x_d\le\kappa_d+\tfrac14x_d+\tfrac14x_{d+2},\qquad\kappa_d=2+100\,c_1\,n_{d+2},
\]
and, since $x_d$ is finite, we can transfer the term involving $x_d$ to the left. We obtain $x_d\le\frac43\kappa_d+\frac13x_{d+2}$.

\emph{Iteration in the degree.} After $N$ steps,
\[
 x_d\le\frac43\sum_{i<N}3^{-i}\kappa_{d+2i}+3^{-N}x_{d+2N},
\]
with $3^{-N}x_{d+2N}\le3^{-N}m\sqrt{d+2N+1}\to0$ for each fixed cutoff. Thus the only dependence on the cutoff that survives the iteration is the one in the coefficients
\[
 \kappa_{d+2i}\le2+100\,C_\eta\,q\,(d+2)^2(1+i)^2\,m^\eta\big(1+\log_2\big((d+4)(1+i)m^2\big)\big).
\]
Since $\sum_i3^{-i}(1+i)^2(1+\log_2(1+i))$ converges, we obtain $x_d\le C_\eta(1+q)(d+2)^2m^\eta(1+\log(d+4)+\log(2m))$. Starting with half the desired exponent $\eta$ absorbs the logarithm in $m$, and the extra power of the degree absorbs $\log(d+4)$. This proves \eqref{IIIA:eq:apriori}.
\end{proof}

\begin{remarque}[kernels in position]
Let $f=\sum_kf_ke_k$ and, for an observable $Y$, the symbol $y(f)=\E\,Y(g+f)$. The Wick monomial $w_{\alpha,\beta}$ has symbol $\prod_kf_k^{\alpha_k}\bar f_k^{\beta_k}$. The creations $A_k^\dagger$, $B_k^\dagger$ become multiplications by $f_k$, $\bar f_k$, and the annihilations become derivatives. With $P=\delta/\delta f(x)$ and $N=\delta/\delta\bar f(x)$, the operators of \eqref{IIIA:eq:fock} read, for charge $l$ and degree $d$,
\begin{align*}
 \cL^+/(\ii q)&=\int(f^2\bar fP-\bar f^2fN)\,dx-2l\!\int|f|^2\,dx,\\
 \cL^0/(\ii q)&=\int(f^2P^2-\bar f^2N^2)\,dx-2ld,\\
 \cL^-/(\ii q)&=\int(fP^2N-\bar fN^2P-2lPN)\,dx,
\end{align*}
where each letter is projected onto the box. In Part~\partref{III-B} we use this representation for observables of the full noise. There we must specify how to evaluate products of derivatives at coincident points.
\end{remarque}

\medskip\noindent\textit{The three contributions to the error.} For an observable $Y$ with candidate derivative $G$, Part~\partref{III-B} tests $\bk{v,A_m\rho Y-\rho G}$ on the graph unit ball, with $\rho$ the filter at scale $\sqrt m$. For $\cL^-$ and $\cL^0$, estimates \eqref{IIIA:eq:bzero} and \eqref{IIIA:eq:apriori} control products of derivatives at coincident points. For $\cL^+$ we use \eqref{IIIA:eq:coef} on $v$ at high modulation. A splitting, division by the modulation and a fusion then yield the return operator estimated in Part~\partref{III-B}, \S\ref{IIIB:sec:retour}.
\endgroup

\begingroup
\providecommand{\E}{}\renewcommand{\E}{\mathbb E}
\providecommand{\C}{}\renewcommand{\C}{\mathbb C}
\providecommand{\Z}{}\renewcommand{\Z}{\mathbb Z}
\providecommand{\N}{}\renewcommand{\N}{\mathbb N}
\providecommand{\ii}{}\renewcommand{\ii}{\mathrm i}
\providecommand{\cL}{}\renewcommand{\cL}{\mathcal L}
\providecommand{\cH}{}\renewcommand{\cH}{\mathcal H}
\providecommand{\cT}{}\renewcommand{\cT}{\mathcal T}
\providecommand{\Sym}{}\renewcommand{\Sym}{\operatorname{Sym}}
\providecommand{\bk}{}\renewcommand{\bk}[1]{\langle#1\rangle}
\providecommand{\fu}{}\renewcommand{\fu}{\mathsf f}
\providecommand{\re}{}\renewcommand{\re}{\mathfrak r}
\providecommand{\ka}{}\renewcommand{\ka}{\varkappa}
\providecommand{\un}{}\renewcommand{\un}{\mathbf 1}
\providecommand{\tn}{}\renewcommand{\tn}[1]{|\!|\!|#1|\!|\!|}
\debutpartie{III-B}{A criterion for asymptotic differentiation}{1}
\noindent A formal differentiation of a chaos expansion brings several spatial arguments of a kernel to the same point. An $L^2$ kernel has no prescribed value on such a diagonal. We specify the value by symmetric averaging and give conditions under which the resulting expression represents the derivative along the approximating flows. The graph norm estimate of Part~\partref{III-A} enters when we compare this prescription with Fourier projection.

\section{Setting and statement}\label{IIIB:sec:setting}
\subsection{Fock space of the full noise}\label{IIIB:sec:fullnoise}
Let $\mu$ be the law of $(g_k)_{k\in\Z}$, independent standard complex Gaussians. A \emph{list} of bidegree $(n_+,n_-)$ is an element $z=(K;L)$ of $\Z^{n_+}\times\Z^{n_-}$. We write $z_1,\dots,z_{n_+}$ for its holomorphic letters and $z^-_1,\dots,z^-_{n_-}$ for its antiholomorphic letters. Its \emph{radius} $|z|$ is the largest modulus of its letters, its \emph{modulation} is $\Omega(z)=\sum_iz_i^2-\sum_j(z^-_j)^2$. We write $\cT_{n_+,n_-}$ for the space of functions on lists of bidegree $(n_+,n_-)$, $\ell^2_{n_+,n_-}$ for the square-summable ones, and $\Sym$ for the average over separate permutations of the two lists. As in Part \partref{III-A}, we set for $c\in\ell^2_{n_+,n_-}$
\[
 \iota(c)=\frac1{\sqrt{n_+!\,n_-!}}\sum_zc(z)\,w_{[z]},
\]
where $w_{[z]}$ is the Wick monomial of the occupations of $z$. On symmetric tensors, $\iota$ is an isometry, and $L^2(\mu)$ is the orthogonal sum of the images of the bidegrees. This is Lemma~\ref{IIIA:lem:tens}, extended by density of cylindrical polynomials. Every $Y\in L^2(\mu)$ can therefore be written $Y=\sum\iota(y_{n_+,n_-})$ with symmetric tensors $y_{n_+,n_-}$, its \emph{coefficients}. For a family $c=(c_{n_+,n_-})$ and $d\ge0$ we write
\[
 \|c\|_d=\Big(\sum_{n_++n_-=d}\|c_{n_+,n_-}\|^2\Big)^{1/2},\qquad\tn c=\sum_{d\ge0}(1+d)^8\,\|c\|_d .
\]
We fix $m$, $\Lambda=\{|k|\le m\}$, and write $\un_\Lambda(z)$ for the indicator of the lists with letters in $\Lambda$. The space $\cH_m$ of Part \partref{III-A} is the image under $\iota$ of the tensors supported by these lists. We write $P_m$ for the conditional expectation onto $\cH_m$, $A_m$ for the Galerkin generator on $L^2(\mu)$, $Q_E$ for the shell $\{E\le1+|\Omega|<2E\}$, which acts on tensors by multiplication, and $\Pi_d$ for the projection onto degree $d$.

\subsection{Operations on tensors}
We set $\varepsilon(a,b,c)=1$ if $b\notin\{a,c\}$, $-1$ if $a=b=c$, $0$ otherwise. For positions $i\ne j$ and $k$, the \emph{fusion of type $A$} of a list $z$ is the list
\[
 \fu_{i,j;k}(z)=\big(z_i+z_j-z^-_k,(z_h)_{h\ne i,j}\,;\,(z^-_h)_{h\ne k}\big),
\]
the remaining letters keeping their order. The fusion of type $B$, $\fu^B_{i,j;k}$, likewise fuses the antiholomorphic letters $z^-_i,z^-_j$ and the holomorphic letter $z_k$ into the antiholomorphic letter $z^-_i+z^-_j-z_k$, placed first. The fusion of $(a,c;b)$ into $p=a+c-b$ changes the modulation by
\begin{equation}\label{IIIB:eq:saut}
 p^2-a^2-c^2+b^2=2(b-a)(b-c)\ \text{ (type $A$)},\qquad-2(b-a)(b-c)\ \text{ (type $B$)}.
\end{equation}
For $c\in\cT_{n_+,n_-}$, the \emph{splitting} is
\[
 (\hat\tau_Ac)(z)=\varepsilon(z_1,z^-_1,z_2)\,c\big(\fu_{1,2;1}z\big),\qquad(\hat\tau_Bc)(z)=\varepsilon(z^-_1,z_1,z^-_2)\,c\big(\fu^B_{1,2;1}z\big).
\]
We fix a smooth even function $h$ with values in $[0,1]$, equal to $1$ on $[-1,1]$ and vanishing outside $[-2,2]$. For $R\ge1$, $\rho_R$ is multiplication by $\rho_R(z)=\prod h(\cdot/R)$, the product running over all letters of $z$. The \emph{contacts} of $c\in\ell^2_{n_+,n_-}$ at scale $R$ are
\begin{align*}
 \ka^R_A[c](s,K'';L)&=\sum_{p+b=s}h(p/R)h(b/R)\,c(p,b,K'';L),\\
 \varphi^R_A[c](p,K';L')&=\sum_{a+a'-b=p}\varepsilon(a,b,a')\,h(a/R)h(a'/R)h(b/R)\,c(a,a',K';b,L'),
\end{align*}
and $\ka^R_B$, $\varphi^R_B$ are defined likewise on the antiholomorphic letters. The sums are finite. For $u\in\cT_{n_+-1,n_-}$, the \emph{reinsertion} is $(\re_Au)(a,a',K'';L)=u(a+a',K'';L)$, and $\re_B$ is defined likewise. The function $\re_Au$ depends on $(a,a')$ only through $a+a'$. It is therefore never square summable, unless it vanishes. The same holds for $\hat\tau_Ac$.

\subsection{Hypotheses}
Let $Y\in L^2(\mu)$, with coefficients $y=(y_{n_+,n_-})$, and $s>0$.
\begin{itemize}
\item[\textbf{(R1)}]\phantomsection\label{idx:R} We require $\tn y<\infty$.
\item[\textbf{(R2)}] There exist families $\ka_X=(\ka_{X;n_+,n_-})$ and $\varphi_X=(\varphi_{X;n_+,n_-})$, $X\in\{A,B\}$, with $\tn{\ka_X}+\tn{\varphi_X}<\infty$, and $C_Y<\infty$, such that for every $R\ge1$
\[
 \tn{\ka^R_X[y]-\ka_X}+\tn{\varphi^R_X[y]-\varphi_X}\le C_YR^{-s}.
\]
Here $\ka^R_X[y]$ denotes the family of the $\ka^R_X[y_{n_+,n_-}]$, indexed by the bidegree of $y_{n_+,n_-}$, and likewise for $\varphi$.
\item[\textbf{(R3)}] For every $R\ge1$, writing $\un_{>R}$ for the indicator of the lists of radius $>R$,
\[
 \tn{\un_{>R}\,y}+\tn{\un_{>R}\,\ka_X}+\tn{\un_{>R}\,\varphi_X}\le C_YR^{-s}.
\]
\item[\textbf{(R4)}] Set $N_{a,b}=\sqrt{(a+1)(b+1)}$. For each bidegree $(n_+,n_-)$, write $y=y_{n_+,n_-}$, $y^\flat=y_{n_+-1,n_--1}$ (zero if $n_+n_-=0$), $\ka_X=\ka_{X;n_+,n_-}$, $\varphi_X=\varphi_{X;n_++1,n_-+1}$, and define pointwise
\begin{align*}
 g_{n_+,n_-}={}&\ii\,\Omega\,y
 +\ii q\,N_{n_+-1,n_--1}\Sym\big[(n_+-1)\,\hat\tau_Ay^\flat-(n_--1)\,\hat\tau_By^\flat\big]\\
 &+\ii q\,\Sym\big[n_+(n_+-1)\,\re_A\ka_A-n_-(n_--1)\,\re_B\ka_B\big]-2\ii q\,(n_+^2-n_-^2)\,y\\
 &+\ii q\,N_{n_+,n_-}\Sym\big[n_+\varphi_A-n_-\varphi_B\big].
\end{align*}
We assume that $\sum_{n_\pm}\|g_{n_+,n_-}\|^2<\infty$, and set $G=\sum\iota(g_{n_+,n_-})\in L^2(\mu)$.
\end{itemize}
We also assume, increasing it if necessary, that $C_Y\ge\tn y+\tn{\ka_X}+\tn{\varphi_X}$. Each term of $g(z)$ is defined pointwise. The three lines are the formal actions of the free part and the splitting, of the scattering, and of the fusion. They are the operators $A^0+\cL^+$, $\cL^0$, $\cL^-$ of Part \partref{III-A}, written on $\Z$ instead of the box, the infinite sums of $\cL^0$ and $\cL^-$ being replaced by the limits of (R2). Hypothesis (R4) concerns the sum, because the splitting and the reinsertion are not separately square summable.

\begin{theoreme}[criterion]\label{IIIB:th:critere}
Under hypotheses \textup{(R1)--(R4)}, $G$ is an asymptotic derivative of $Y$: for every $T<\infty$,
\[
 \lim_{m\to\infty}\ \sup_{|t|\le T}\Big\|U_m(t)Y-Y-\int_0^tU_m(s)G\,ds\Big\|_2=0 .
\]
\end{theoreme}
\begin{remarque}\label{IIIB:rem:contact}
By symmetry of $y$, $\varphi^R_A[y](p,K';L')$ is the full contact, the sum over all $a+a'-b=p$, minus $2h(p/R)\sum_ah(a/R)^2y(a,p,K';a,L')$. The hypotheses can therefore be checked separately on these two contacts.
\end{remarque}

\medskip\noindent\textbf{Organization of the proof.} In \S\ref{IIIB:sec:red} the dual criterion reduces Theorem~\ref{IIIB:th:critere} to the bound \eqref{IIIB:eq:but} on the defect $D=D^-+D^0+D^+$ of the filtered observable $\rho Y$. The fusion defect $D^-$ is small in norm (Proposition~\ref{IIIB:prop:moins}). The scattering defect $D^0$ and the splitting defect $D^+$ are small only when paired with a vector of the graph ball (Propositions~\ref{IIIB:prop:zero} and~\ref{IIIB:prop:plus}). For $D^+$ all terms but one are bounded term by term. The exception is the return form \eqref{IIIB:eq:forme}. It requires the cancellation of Proposition~\ref{IIIB:prop:retour}, which is proved in \S\ref{IIIB:sec:retour}.

\section{Reductions}\label{IIIB:sec:red}
\subsection{Scales and reminders}
We set $R=m^{1/2}$, $r=m^{1/64}$, $H=m^{1/16}$ and $\rho=\rho_R$. We assume $m\ge m_0$, where $m_0$ is such that
\begin{equation}\label{IIIB:eq:echelles}
 r\ge8,\qquad r^3\le H,\qquad 64\,H\le R .
\end{equation}
In particular $8r^2\le H$ and $6R<m$. The letters of a list on which $\rho\ne0$ have modulus $\le2R<m$. We fix $\eta=\min(s,1)/400$. The constants $C$ depend on $q$, $s$, $h$, never on $m$, on the degree or on the tensors.

We use the following results of Part \partref{III-A}, for symmetric $c$ of bidegree $(n_+,n_-)$ supported by the lists of $\Lambda$, $d=n_++n_-$ and $N=N_{n_+,n_-}$.
\begin{itemize}
\item[\textbf{(F1)}]\phantomsection\label{idx:F} We have $\cL^+\iota(c)=\ii qN\,\iota\big(\un_\Lambda(n_+\hat\tau_Ac-n_-\hat\tau_Bc)\big)$.
\item[\textbf{(F2)}] We have $\cL^0\iota(c)=\ii q\,\iota\big(n_+(n_+-1)\un_\Lambda\re_A\ka^\infty_A[c]-n_-(n_--1)\un_\Lambda\re_B\ka^\infty_B[c]\big)-2\ii q(n_+^2-n_-^2)\iota(c)$, where $\ka^\infty$ is the contact without truncation.
\item[\textbf{(F3)}] If $c'$ is symmetric of bidegree $(n_++1,n_-+1)$ supported by $\Lambda$, $\cL^-\iota(c')=\ii qN\,\iota\big(\un_\Lambda(n_+\varphi^\infty_A[c']-n_-\varphi^\infty_B[c'])\big)$, where $\varphi^\infty$ is the contact without truncation.
\item[\textbf{(F4)}] For $v\in D(A_m)\cap\cH_m$, we have $\Pi_dA_mv=\ii\Omega v_d+\cL^+v_{d-2}+\cL^0v_d+\cL^-v_{d+2}$.
\item[\textbf{(F5)}] We have the bounds $\|Q_S\cL^+\Pi_d\|\le Cm^\eta(d+2)^2\sqrt S$, $\|Q_S\cL^0\Pi_dQ_{S'}\|\le C(d+1)^2(SS')^{1/4}$, $\|Q_S\cL^-\Pi_{d+2}Q_{S'}\|\le Cm^\eta(d+2)^2\sqrt{S'}$.
\item[\textbf{(F6)}] If $v\in D(A_m)\cap\cH_m$ and $\|v\|+\|A_mv\|\le1$, then $\|Q_Ev_d\|\le Cm^\eta(d+4)^3E^{-1/2}$.
\end{itemize}
(F1), (F2) are Theorem~\ref{IIIA:th:fock} and Lemma~\ref{IIIA:lem:formes}. For (F3), we write $\cL^-=-(\cL^+)^*$. By (F1), for symmetric $c$ and $c'$, $\bk{\iota(c'),\cL^+\iota(c)}=\ii qN\bk{c',n_+\hat\tau_Ac-n_-\hat\tau_Bc}$. Between tensors supported by $\Lambda$, the adjoint of $c\mapsto\un_\Lambda\hat\tau_Ac$ is $c'\mapsto\un_\Lambda\varphi^\infty_A[c']$, since $\varepsilon$ is real. Hence $(\cL^+)^*\iota(c')=-\ii qN\,\iota(\un_\Lambda(n_+\varphi^\infty_A[c']-n_-\varphi^\infty_B[c']))$. The number of nonempty shells in degree $d$ is $n_d\le1+\log_2((d+1)m^2)\le C\log(4m)(1+\log(d+1))$.

\begin{lemme}[counting]\label{IIIB:lem:compt}
Let $\theta$ be a function on lists, $|\theta|\le1$, vanishing outside the lists of $\Lambda$, and $E$ dyadic.
\begin{resultitems}
\item[\textup{(i)}] For $c\in\ell^2_{n_+,n_-}$: $\|Q_E\,\theta\,\hat\tau_Ac\|\le Cm^\eta\sqrt E\,\|c\|$.
\item[\textup{(ii)}] For $u\in\ell^2_{n_+-1,n_-}$: $\|Q_E\,\theta\,\re_Au\|\le4E^{1/4}\|u\|$.
\end{resultitems}
Likewise for type $B$.
\end{lemme}
\begin{proof}
In both cases an output list $z$ determines the input list, $\fu_{1,2;1}z$ or $(z_1+z_2,\dots)$, and the value at $z$ is, up to sign, that of the tensor at the input. The squared norm is therefore at most $\nu\|c\|^2$, where $\nu$ bounds the number of outputs in $\Lambda$ and in the shell $E$ having a given input. (i) If $p$ is the split letter and $a=p+\alpha$, $a'=p+\beta$, $b=p+\alpha+\beta$ its products, then $|p|\le3m$, $|\alpha|,|\beta|\le4m$, and the modulation of the output is that of the input decreased by $2\alpha\beta$, by \eqref{IIIB:eq:saut}. At most $E+2$ integers $\nu'=\alpha\beta$ are suitable, each can be written in $2\mathsf d(|\nu'|)\le C m^{2\eta}$ ways if it is nonzero, and $\varepsilon\ne0$ forces $\alpha=\beta=0$ if $\nu'=0$. (ii) For fixed $a+a'=\sigma$, the output is determined by $\delta=a-a'$, and its modulation is $\frac12(\sigma^2+\delta^2)$ plus that of the other letters. Hence $\delta^2$ must lie in one of two intervals of length $2E$, which leaves at most $4(\sqrt{2E}+1)\le10\sqrt E$ values.
\end{proof}

\subsection{The defect}

The dual criterion requires an approximating observable in the domain of the Galerkin generator. We use the filtered observable for this purpose and separate the error in its derivative according to the change in chaos degree.\par\nopagebreak[3]
\begin{lemme}\label{IIIB:lem:dom}
The vector $\rho Y:=\sum\iota(\rho\,y_{n_+,n_-})$ lies in $D(A_m)\cap\cH_m$, and $\rho Y\to Y$, $\rho G\to G$ in $L^2(\mu)$ as $m\to\infty$. The defect $D:=A_m\rho Y-\rho G$ lies in $\cH_m$ and can be written $D=D^-+D^0+D^+$, where, for each bidegree $(n_+,n_-)$ and with $N=N_{n_+,n_-}$, the components are $\iota$ of the tensors
\begin{align*}
 D^-_{n_+,n_-}&=\ii qN\,\Sym\big[n_+\big(\varphi^\infty_A[\rho y']-\rho\,\varphi_A\big)-n_-\big(\varphi^\infty_B[\rho y']-\rho\,\varphi_B\big)\big],\\
 D^0_{n_+,n_-}&=\ii q\,\Sym\big[n_+(n_+-1)\big(\un_\Lambda\re_A\ka^\infty_A[\rho y]-\rho\,\re_A\ka_A\big)\big]\\
 &\quad-\ii q\,\Sym\big[n_-(n_--1)\big(\un_\Lambda\re_B\ka^\infty_B[\rho y]-\rho\,\re_B\ka_B\big)\big],\\
 D^+_{n_++1,n_-+1}&=\ii qN\,\Sym\big[n_+\big(\un_\Lambda\hat\tau_A\rho y-\rho\,\hat\tau_Ay\big)-n_-\big(\un_\Lambda\hat\tau_B\rho y-\rho\,\hat\tau_By\big)\big].
\end{align*}
Here $y=y_{n_+,n_-}$, $y'=y_{n_++1,n_-+1}$, $\ka_X=\ka_{X;n_+,n_-}$ and $\varphi_X=\varphi_{X;n_++1,n_-+1}$.
\end{lemme}
\begin{proof}
Since $0\le\rho\le1$ and $\rho\to1$ pointwise, $\rho Y\to Y$ and $\rho G\to G$ by dominated convergence on the coefficients. The tensors $\rho y_{n_+,n_-}$ have finite support in the lists of $\Lambda$, so $\Pi_d\rho Y$ is a polynomial of $\cH_m$. By (F5) and $\|\Omega\Pi_d\|\le dm^2$, summing over shells, $\|A_m\Pi_d\|\le C_m(d+2)^3$. By (R1), $\sum_d\|A_m\Pi_d\rho Y\|<\infty$. Since $A_m$ is closed, $\rho Y\in D(A_m)$ and $A_m\rho Y=\sum_dA_m\Pi_d\rho Y$. On polynomials, $A_m=\ii\Omega+\cL^++\cL^0+\cL^-$, and we apply (F1)--(F3) to $\rho y$. In (F3), the fused letter of $\varphi^\infty_X[\rho y']$ has modulus $\le6R<m$, and the indicator $\un_\Lambda$ is superfluous. On the other hand $\rho g$ is $\rho$ times the expression of (R4), term by term, each term being square summable after multiplication by $\rho$, which has finite support in each bidegree. The free part cancels, since $\rho$ commutes with $\Omega$. The same holds for the term $-2\ii q(n_+^2-n_-^2)y$. Finally $\rho$ commutes with $\Sym$.
\end{proof}
By the dual criterion (Proposition~\ref{I:prop:dual}), applied to $Y_m=\rho Y$ and $G_m=\rho G$, Theorem~\ref{IIIB:th:critere} follows from
\begin{equation}\label{IIIB:eq:but}
 \sup\big\{|\bk{v,D}|:\ v\in D(A_m),\ \|v\|+\|A_mv\|\le1\big\}\ \longrightarrow\ 0\qquad(m\to\infty).
\end{equation}
The group $U_m(t)$ acts only on the variables of the box, so it commutes with $P_m$. If $v\in D(A_m)$, then $P_mv\in D(A_m)$, $A_mP_mv=P_mA_mv$, and $\bk{v,D}=\bk{P_mv,D}$ since $D\in\cH_m$. \emph{We may therefore assume $v\in\cH_m$} in \eqref{IIIB:eq:but}, which gives access to (F4) and (F6). We write $v_{n_+,n_-}$ for the coefficients of $v$, symmetric and supported by $\Lambda$. Inner products in degree $d$ are bounded by Cauchy--Schwarz over the bidegrees, which we shall not repeat.

\section{Fusion and scattering defects}
\begin{proposition}\label{IIIB:prop:moins}
We have $\|D^-\|\le CC_Y\,R^{-s}$.
\end{proposition}
\begin{proof}
Fix a bidegree and write $\rho'$ for the product of the $h(\cdot/R)$ over the letters of $(K';L')$. In $\varphi^\infty_A[\rho y'](p,K';L')$, the three fused letters carry their factors $h$, so $\varphi^\infty_A[\rho y']=\rho'\varphi^R_A[y']$. On the other hand $\rho\,\varphi_A=h(p/R)\rho'\varphi_A$. Hence
\[
 \varphi^\infty_A[\rho y']-\rho\,\varphi_A=\rho'\big(\varphi^R_A[y']-\varphi_A\big)+\rho'\big(1-h(p/R)\big)\varphi_A,
\]
of norm at most $\|\varphi^R_A[y']-\varphi_A\|+\|\un_{>R}\varphi_A\|$. Since $\Sym$ is a contraction and $Nn_\pm\le(d+2)^2$, we obtain $\|D^-\|\le\sum_d\|D^-\|_d\le2q\big(\tn{\varphi^R_X[y]-\varphi_X}+\tn{\un_{>R}\varphi_X}\big)$, summed over $X$. We conclude by (R2) and (R3).
\end{proof}

For the degree-preserving term we estimate the pairing with a test vector directly. This gives access to the modulation bound of Part~\partref{III-A} on the side of the test vector.\par\nopagebreak[3]
\begin{proposition}\label{IIIB:prop:zero}
For $v\in D(A_m)\cap\cH_m$ with $\|v\|+\|A_mv\|\le1$: $|\bk{v,D^0}|\le CC_Y\,m^{-\eta}$.
\end{proposition}
\begin{proof}
Fix a bidegree of degree $d$ and type $A$. With $\rho''$ the product of the $h$ over the letters of $(K'';L)$, we have as above $\un_\Lambda\re_A\ka^\infty_A[\rho y]=\un_\Lambda(a,a')\rho''\re_A\ka^R_A[y]$ and $\rho\,\re_A\ka_A=h(a/R)h(a'/R)\rho''\re_A\ka_A$. The difference is $E_1+E_2$ with
\[
 E_1=\theta_1\,\re_A\big(\ka^R_A[y]-\ka_A\big),\qquad E_2=\theta_2\,\re_A\ka_A,\qquad\theta_2=\big(\un_\Lambda(a)\un_\Lambda(a')-h(a/R)h(a'/R)\big)\rho'',
\]
and $\theta_1=\un_\Lambda(a)\un_\Lambda(a')\rho''$. The masks $\theta_1,\theta_2$ have modulus $\le1$ and vanish outside the lists of $\Lambda$. Since $v$ is symmetric, $\bk{v,\Sym E_i}=\bk{v,E_i}$. By (F6) and Lemma~\ref{IIIB:lem:compt}(ii), for every $u$ and every mask $\theta$ of this type,
\begin{equation}\label{IIIB:eq:reins}
 |\bk{v_d,\theta\,\re_Au}|\le\sum_E\|Q_Ev_d\|\,\|Q_E\theta\re_Au\|\le Cm^\eta(d+4)^3\|u\|\sum_{E\in\mathcal E}E^{-1/4},
\end{equation}
where $\mathcal E$ is the set of shells met by the support of $\theta\re_Au$.

\emph{Term $E_1$.} By \eqref{IIIB:eq:reins}, $|\bk{v_d,E_1}|\le Cm^\eta(d+4)^3\|\ka^R_A[y]-\ka_A\|$.

\emph{Term $E_2$.} Write $\ka_A=\ka^{\rm b}+\ka^{\rm h}$, where $\ka^{\rm b}$ is the restriction to the lists of radius $\le r$ if $d\le r$, and $\ka^{\rm b}=0$ if $d>r$. By \eqref{IIIB:eq:reins}, $|\bk{v_d,\theta_2\re_A\ka^{\rm h}}|\le Cm^\eta(d+4)^3\|\ka^{\rm h}\|$. For $\ka^{\rm b}$, if $\theta_2\ne0$, then one of the letters $a,a'$ has modulus $>R$, and $|a+a'|\le r$, so $|a|,|a'|\ge R-r$. The modulation of the list is then at least $2(R-r)^2-dr^2\ge R^2$, by \eqref{IIIB:eq:echelles}. Only the shells $E>R^2/2$ contribute, and \eqref{IIIB:eq:reins} gives $|\bk{v_d,\theta_2\re_A\ka^{\rm b}}|\le Cm^\eta(d+4)^3R^{-1/2}\|\ka_A\|$.

\emph{Sum.} With the factor $n_+(n_+-1)\le d^2$, and likewise for type $B$,
\[
 |\bk{v,D^0}|\le Cm^\eta\sum_d(d+4)^5\Big(\|\ka^R_X[y]-\ka_X\|_d+R^{-1/2}\|\ka_X\|_d+\|\un_{>r}\ka_X\|_d+\un_{d>r}\|\ka_X\|_d\Big).
\]
By (R2), (R3) and $\sum_{d>r}(d+4)^5\|\ka_X\|_d\le Cr^{-3}\tn{\ka_X}$, the whole is at most $CC_Ym^\eta(R^{-s}+R^{-1/2}+r^{-s}+r^{-3})$. Now $r^{-s}=m^{-s/64}$, $r^{-3}=m^{-3/64}$ and $\eta\le\min(s,1)/400$.
\end{proof}

\section{Splitting defect: reduction to the return operator}
A list of small radius admits on the order of $m^2$ splittings in the box with at least one letter beyond $R$. This rules out a direct norm estimate for $D^+$. Instead, we pair $D^+$ with $v$ and use (F4) to express the high-modulation component of $v$ in terms of the other components and $A_mv$.

The coefficient of $\un_\Lambda\hat\tau_A\rho y-\rho\hat\tau_Ay$ at a list $z$, with input $x=\fu_{1,2;1}z$, is
\begin{equation}\label{IIIB:eq:theta}
 \varepsilon(z_1,z^-_1,z_2)\,\theta(z)\,y(x),\qquad\theta(z)=\un_\Lambda(z)\rho(x)-\rho(z).
\end{equation}
The mask $\theta$ has modulus $\le1$, and vanishes outside the lists of $\Lambda$ since $\rho(z)\ne0$ forces a radius $\le2R<m$. The same argument applies to type $B$.

\begin{lemme}[support]\label{IIIB:lem:support}
Let $x$ be a list of radius $\le r$ and degree $\le r$, $p$ one of its letters, and $z$ the list obtained by splitting $p$ into $p+\alpha$, $p+\beta$ and $p+\alpha+\beta$, with $\varepsilon\ne0$. Then $\rho(x)=1$, $|\Omega(x)|\le r^3\le H$ and $\theta(z)=\un_\Lambda(z)(1-\rho(z))$. If $\theta(z)\ne0$, then
\[
 \alpha\beta\ne0,\qquad\max(|\alpha|,|\beta|)\ge R/4,\qquad|\Omega(z)|\ge|\alpha\beta|\ge R/4 .
\]
\end{lemme}
\begin{proof}
If $\theta(z)\ne0$, some letter of $z$ has modulus $>R$. It can only be one of the three new ones, so $\max(|\alpha|,|\beta|)>(R-r)/2\ge R/4$. Then $(\alpha,\beta)\ne(0,0)$, and $\varepsilon\ne0$ forces $\alpha\beta\ne0$, hence $|\alpha\beta|\ge R/4$. By \eqref{IIIB:eq:saut}, $\Omega(z)=\Omega(x)-2\alpha\beta$, and $r^3\le H\le R/64$.
\end{proof}

We set
\[
 M_0(z)=\frac{\un_\Lambda(z)\,(1-\rho(z))}{-\ii\,\Omega(z)}\ \text{ if }|\Omega(z)|\ge R/4,\qquad M_0(z)=0\ \text{ otherwise}.
\]
It is a symmetric function of the list. For a tensor $c$ of bidegree $(n_+,n_-)$, we write $t_c=n_+\hat\tau_Ac-n_-\hat\tau_Bc$.

\begin{proposition}[return]\label{IIIB:prop:retour}
Let $m\ge m_0$, $n_++n_-=d\le r$, and $f,g$ two symmetric tensors of bidegree $(n_+,n_-)$ supported by the lists of $\Lambda$. Assume $f$ is supported by $\{|\Omega|\le H\}$ and $g$ by the lists of radius $\le r$. Then
\[
 \big|\bk{t_f,\,M_0\Sym t_g}\big|\le C\,d^2\,\delta_m\,\|f\|\,\|g\|,\qquad\delta_m=\log^2(4m)\,m^{-3/128}.
\]
\end{proposition}
We postpone the proof of the return estimate to \S\ref{IIIB:sec:retour}. We first show how it controls the splitting defect when the test vector has low modulation.

\begin{proposition}\label{IIIB:prop:plus}
For $v\in D(A_m)\cap\cH_m$ with $\|v\|+\|A_mv\|\le1$: $|\bk{v,D^+}|\le CC_Y\,m^{-\eta}$.
\end{proposition}
\begin{proof}
Fix a bidegree $(n_+,n_-)$ of degree $d$. The defect is then in degree $d+2$. Write $y=y^{\rm b}+y^{\rm h}$, where $y^{\rm b}$ is the restriction of $y$ to lists of radius $\le r$ if $d\le r$, and $y^{\rm b}=0$ otherwise.

\emph{High part.} By \eqref{IIIB:eq:theta}, Lemma~\ref{IIIB:lem:compt}(i) and (F6),
\[
 \big|\bk{v_{d+2},\Sym\theta\,\hat\tau_Ay^{\rm h}}\big|\le\sum_E\|Q_Ev_{d+2}\|\,\|Q_E\theta\hat\tau_Ay^{\rm h}\|\le Cm^{2\eta}(d+6)^3\,n_{d+2}\,\|y^{\rm h}\|.
\]
With the factor $Nn_\pm\le(d+2)^2$, the contribution of $y^{\rm h}$ to $\bk{v,D^+}$ is at most
\[
 Cm^{2\eta}\log(4m)\sum_d(d+6)^6\big(\|\un_{>r}y\|_d+\un_{d>r}\|y\|_d\big)\le CC_Ym^{2\eta}\log(4m)\,(r^{-s}+r^{-2}).
\]
\emph{Low part.} By Lemma~\ref{IIIB:lem:support}, the contribution of $y^{\rm b}$ is $\iota$ of $D^{\rm b}=\ii qN\,\theta\,\Sym t_{y^{\rm b}}$, with $\theta=\un_\Lambda(1-\rho)$, and $D^{\rm b}$ is supported on $\{|\Omega|\ge R/4\}$, hence on the shells $E>R/8$. By Lemma~\ref{IIIB:lem:compt}(i),
\begin{equation}\label{IIIB:eq:Db}
 \|Q_ED^{\rm b}\|\le Cm^\eta(d+2)^2\sqrt E\,\|y\|.
\end{equation}
Set $\tilde D=D^{\rm b}/(-\ii\Omega)=\ii qN\,M_0\Sym t_{y^{\rm b}}$, so that $\|Q_E\tilde D\|\le Cm^\eta(d+2)^2E^{-1/2}\|y\|$. By (F4), $\ii\Omega\,v_{d+2}=\Pi_{d+2}A_mv-\cL^+v_d-\cL^0v_{d+2}-\cL^-v_{d+4}$. Since $\overline{\ii\Omega}=-\ii\Omega$, we get
\[
 \bk{v_{d+2},D^{\rm b}}=\bk{\ii\Omega\,v_{d+2},\tilde D}=\bk{\Pi_{d+2}A_mv,\tilde D}-\bk{\cL^0v_{d+2},\tilde D}-\bk{\cL^-v_{d+4},\tilde D}-\bk{\cL^+v_d,\tilde D}.
\]
We bound the four terms, the sums running over the shells $E>R/8$.
\begin{itemize}
\item For the first term, we have $|\bk{\Pi_{d+2}A_mv,\tilde D}|\le\big(\sum_E\|Q_E\tilde D\|^2\big)^{1/2}\le Cm^\eta(d+2)^2R^{-1/2}\|y\|$.
\item By (F5) and (F6), $\|Q_E\cL^0v_{d+2}\|\le\sum_{S'}C(d+3)^2(ES')^{1/4}\,m^\eta(d+6)^3S'^{-1/2}\le Cm^\eta(d+6)^5E^{1/4}$. Hence $|\bk{\cL^0v_{d+2},\tilde D}|\le Cm^{2\eta}(d+6)^7\|y\|\sum_EE^{-1/4}\le Cm^{2\eta}(d+6)^7R^{-1/4}\|y\|$.
\item Likewise $\|Q_E\cL^-v_{d+4}\|\le\sum_{S'}Cm^\eta(d+4)^2\sqrt{S'}\,m^\eta(d+8)^3S'^{-1/2}\le Cm^{2\eta}(d+8)^5n_{d+4}$, hence $|\bk{\cL^-v_{d+4},\tilde D}|\le Cm^{3\eta}(d+8)^7n_{d+4}R^{-1/2}\|y\|$.
\item Write $v_d=v^{\rm b}+v^{\rm h}$, where $v^{\rm b}$ is the part of $v_d$ supported on $\{|\Omega|\le H\}$. The part $v^{\rm h}$ is supported on the shells $S'>H/2$. By (F5) and (F6),
\begin{align*}
 |\bk{\cL^+v^{\rm h},\tilde D}|&\le\sum_E\sum_{S'>H/2}Cm^\eta(d+2)^2\sqrt E\cdot m^\eta(d+4)^3S'^{-1/2}\cdot\|Q_E\tilde D\|\\
 &\le Cm^{3\eta}(d+4)^7\,n_{d+2}\,H^{-1/2}\,\|y\|.
\end{align*}
For $v^{\rm b}$, with coefficients $f$, we apply (F1), which gives $\cL^+v^{\rm b}=\ii qN\iota(\un_\Lambda t_f)$. Since $M_0$ vanishes outside $\Lambda$ and $M_0\Sym t_{y^{\rm b}}$ is symmetric,
\begin{equation}\label{IIIB:eq:forme}
 \bk{\cL^+v^{\rm b},\tilde D}=q^2N^2\,\bk{t_f,\,M_0\Sym t_{y^{\rm b}}}.
\end{equation}
By Proposition~\ref{IIIB:prop:retour}, and $N^2d^2\le(d+2)^4$, this term is at most $C(d+2)^4\delta_m\|y\|$.
\end{itemize}
\emph{Sum.} All terms are of the form $C(d+8)^8\|y\|_d$ times $m^{3\eta}\log(4m)$ times one of the quantities $R^{-1/4}$, $H^{-1/2}$, $m^{-3/128}\log^2(4m)$, $r^{-s}$, $r^{-2}$. The largest is $m^{-\min(s,1)/64}\log^2(4m)$, and $3\eta<\min(s,1)/128$. We sum over $d$ by (R1).
\end{proof}

\section{The return operator}\label{IIIB:sec:retour}
\subsection{Three sums}

The three sums below distinguish the contributions that can be estimated in absolute value from those for which the signs of the denominators matter. We begin with the absolute estimate.\par\nopagebreak[3]
\begin{lemme}[convolution]\label{IIIB:lem:conv}
For $e\in\Z$ and $\varrho\ge4$,
\[
 \sum_{\substack{\alpha\in\Z\setminus\{0,e\}\\\max(|\alpha|,|e-\alpha|)\ge\varrho}}\frac1{|\alpha|\,|e-\alpha|}\le\frac{C\log(2+|e|)}{\max(|e|,\varrho)} .
\]
\end{lemme}
\begin{proof}
If $|e|<\varrho/2$, both factors have modulus $>\varrho/2$, and the sum is at most $\sum_{|n|>\varrho/2}n^{-2}\le8/\varrho$. Otherwise we use $|e|\le|\alpha|+|e-\alpha|$, that is, $\frac1{|\alpha||e-\alpha|}\le\frac1{|e|}\big(\frac1{|\alpha|}+\frac1{|e-\alpha|}\big)$, for $|\alpha|\le2|e|$, which gives $C\log(2+|e|)/|e|$. For $|\alpha|>2|e|$, we have $|e-\alpha|\ge|\alpha|/2$, and the remainder is at most $2/|e|$. Finally $|e|\ge\max(|e|,\varrho)/2$.
\end{proof}

When one of the two increments is fixed, the leading term in the other is odd. The cost of this cancellation comes from translating the cutoffs and shifting the denominator.\par\nopagebreak[3]
\begin{lemme}[odd sum]\label{IIIB:lem:impaire}
Let $m\ge m_0$, $p,\beta\in\Z$ with $|p|\le r$, $0<|\beta|\le2H$, and $\omega$ real, $|\omega|\le H$. Then
\[
 T:=\sum_{\substack{\alpha\in\Z\\|p+\alpha|\le m,\ |p+\alpha+\beta|\le m}}\frac{1-h\big(\frac{p+\alpha}R\big)h\big(\frac{p+\alpha+\beta}R\big)}{\omega-2\alpha\beta}\qquad\text{satisfies}\qquad|T|\le\frac{C\,(r+H)}{R\,|\beta|},
\]
the terms with vanishing numerator being omitted.
\end{lemme}
\begin{proof}
We first remove the incoming modulation from the denominator. A nonzero summand contains either $p+\alpha$ or $p+\alpha+\beta$ of modulus $>R$. Thus $|\alpha|>R-r-2H\ge R/2$ and $|\omega-2\alpha\beta|\ge|\alpha\beta|$. Replacing $\omega$ by $0$ introduces an error of at most $\sum_{|\alpha|>R/2}H/(2\alpha^2\beta^2)\le4H/(R\beta^2)$. The remaining expression is $-\frac1{2\beta}\sum_\alpha G(\alpha)/\alpha$, where $G(\alpha)$ denotes the numerator multiplied by the indicators of both constraints.

The leading contribution vanishes by parity. Indeed, set $G_0(\alpha)=(1-h(\alpha/R)^2)\un_{|\alpha|\le m}$. This function is even, so $\sum_\alpha G_0(\alpha)/\alpha=0$. Only the displacement of the cutoffs contributes to $G-G_0$. The change in the arguments of $h$ costs at most $\|h'\|_\infty(2r+2H)/R$ and is supported on $R/2\le|\alpha|\le3R$, where $\sum1/|\alpha|\le6$. The change in the indicators has modulus $\le1$ and is supported on $\big||\alpha|-m\big|\le r+2H$. This set contains at most $4(r+2H)+2$ integers, on which $1/|\alpha|\le2/m$. Adding these two errors gives $|\sum_\alpha G(\alpha)/\alpha|\le C(r+H)/R$.
\end{proof}

A full return leaves both increments free. Here we can exploit the symmetry between the two increments and the negative of their sum.\par\nopagebreak[3]
\begin{lemme}[full return]\label{IIIB:lem:diag}
Let $m\ge m_0$, $|p|\le r$ and $|\omega|\le r^3$. Then
\[
 J:=\sum_{\substack{\alpha\beta\ne0\\|p+\alpha|,|p+\beta|,|p+\alpha+\beta|\le m}}\frac{1-h\big(\frac{p+\alpha}R\big)h\big(\frac{p+\beta}R\big)h\big(\frac{p+\alpha+\beta}R\big)}{\omega-2\alpha\beta}\quad\text{satisfies}\quad|J|\le\frac{C\,(r^3+r\log^2(4m))}R .
\]
\end{lemme}
\begin{proof}
As in Lemma~\ref{IIIB:lem:support}, a nonzero term satisfies $\max(|\alpha|,|\beta|)\ge R/4$, hence $|\omega-2\alpha\beta|\ge|\alpha\beta|$. Replacing $\omega$ by $0$ then costs at most $\sum r^3/(2\alpha^2\beta^2)\le Cr^3/R$. What remains is $-\frac12(j(p)-S(p))$ where, for $F$ even with finite support,
\[
 S_F(p)=\sum_{\alpha\beta\ne0}\frac{F(p+\alpha)F(p+\beta)F(p+\alpha+\beta)}{\alpha\beta},\qquad j=S_{\un_\Lambda},\quad S=S_{h(\cdot/R)} .
\]
\emph{Value at $p=0$.} Set $\gamma=-\alpha-\beta$. Since $F$ is even, $S_F(0)$ is the sum of the terms $F(\alpha)F(\beta)F(\gamma)/(\alpha\beta)$ over the triples with zero sum such that $\alpha\beta\ne0$. The triples with three nonzero components form a set invariant under cyclic permutation, as is the weight $F(\alpha)F(\beta)F(\gamma)$, and
\[
 \frac1{\alpha\beta}+\frac1{\beta\gamma}+\frac1{\gamma\alpha}=\frac{\alpha+\beta+\gamma}{\alpha\beta\gamma}=0 .
\]
Their contribution therefore vanishes. What remains is $\gamma=0$, that is, $\beta=-\alpha$, which gives $S_F(0)=-F(0)\sum_{\alpha\ne0}F(\alpha)^2/\alpha^2$. Thus $j(0)-S(0)=-\sum_{0<|\alpha|\le m}(1-h(\alpha/R)^2)/\alpha^2$, of modulus $\le4/R$.

\emph{Translation.} For $F=h(\cdot/R)$, the numerator varies by at most $3\|h'\|_\infty r/R$ between $p$ and $0$, and the terms vanish outside $|\alpha|,|\beta|\le3R$. Hence $|S(p)-S(0)|\le Cr\log^2(4R)/R$. For $F=\un_\Lambda$, the numerators at $p$ and at $0$ differ only if $\alpha$, $\beta$ or $\alpha+\beta$ lies in $B=\{t:m-r<|t|\le m+r\}$, which has at most $4r+2$ points, of modulus $\ge m/2$. The first two cases contribute at most $Cr\log(4m)/m$ each. The third contributes at most $\sum_{t\in B}\sum_{\alpha\ne0,t}\frac1{|\alpha||t-\alpha|}\le Cr\log(4m)/m$ by Lemma~\ref{IIIB:lem:conv}.
\end{proof}
These two sums do not converge absolutely at the right scale. It is the oddness, or the cyclic identity, that makes them small. The common value of $j(0)$ and $S(0)$ is $-2\zeta(2)$ up to $O(1/R)$, but only their difference matters.

\subsection{Reduction to kernels}
Let $G$ be the group of separate permutations of the $n_++1$ holomorphic letters and of the $n_-+1$ antiholomorphic letters. Since $\Sym$ is the average of the permutations,
\[
 \bk{t_f,M_0\Sym t_g}=\frac1{|G|}\sum_{\sigma\in G}\ \sum_{X,X'\in\{A,B\}}\pm\,n_Xn_{X'}\,\bk{\hat\tau_Xf,\,M_0\,(\hat\tau_{X'}g)\circ\sigma},
\]
with $n_A=n_+$, $n_B=n_-$. This is an average. It therefore suffices to bound each term $\bk{\hat\tau_Xf,M_0(\hat\tau_{X'}g)\circ\sigma}$ by $C\delta_m\|f\|\|g\|$, since $\sum n_Xn_{X'}=d^2$. Conjugation, which exchanges the two lists, changes $\Omega$ into $-\Omega$ and $M_0$ into $-M_0$, exchanges $\hat\tau_A$ and $\hat\tau_B$, and preserves the radius and $\Lambda$. We may therefore assume $X'=A$, the bounds below being insensitive to the sign of $M_0$. Since $g$ is symmetric, there are positions $i\ne j$ and $k$, depending on $\sigma$, such that
\[
 (\hat\tau_Ag)\circ\sigma\,(z)=\varepsilon(z_i,z^-_k,z_j)\;g\big(\fu_{i,j;k}z\big).
\]
We write $\fu^X$ for the fusion $\fu_{1,2;1}$ or $\fu^B_{1,2;1}$ according to $X$, and $\varepsilon_X(z)$ for the corresponding sign. Then
\begin{equation}\label{IIIB:eq:noyau}
 \bk{\hat\tau_Xf,M_0(\hat\tau_Ag)\circ\sigma}=\sum_{x,y}\overline{f(y)}\,K(y,x)\,g(x),\qquad K(y,x)=\sum_{\substack{z:\ \fu^Xz=y\\\fu_{i,j;k}z=x}}\varepsilon_X(z)\,\varepsilon(z_i,z^-_k,z_j)\,M_0(z),
\end{equation}
where $x$ runs over the lists of $\Lambda$ of radius $\le r$ and $y$ over those with modulation $|\Omega(y)|\le H$. The sums are finite. By Schur's test,
\begin{equation}\label{IIIB:eq:schur}
 \big|\bk{\hat\tau_Xf,M_0(\hat\tau_Ag)\circ\sigma}\big|\le\|f\|\,\|g\|\,\Big(\sup_x\sum_y|K(y,x)|\Big)^{1/2}\Big(\sup_y\sum_x|K(y,x)|\Big)^{1/2}.
\end{equation}
We call the first factor the \emph{row sum} and the second the \emph{column sum}.

\emph{Parametrization.} Fix $x$ of radius $\le r$, and write $p=x_1$. The lists $z$ with $\fu_{i,j;k}z=x$ are the $z(x;\alpha,\beta)$, $(\alpha,\beta)\in\Z^2$. The letters
\[
 a=p+\alpha\ \text{(position $i$)},\qquad a'=p+\beta\ \text{(position $j$)},\qquad b=p+\alpha+\beta\ \text{(antiholomorphic position $k$)}
\]
are called \emph{new}. The others are the letters $x_2,x_3,\dots$ and $x^-_1,x^-_2,\dots$ in order. These are the \emph{old} letters, of modulus $\le r$. By Lemma~\ref{IIIB:lem:support}, a nonzero term of $K$ satisfies
\begin{equation}\label{IIIB:eq:sup}
 \alpha\beta\ne0,\qquad\max(|\alpha|,|\beta|)\ge R/4,\qquad|M_0(z)|\le\frac1{|\alpha\beta|},\qquad\Omega(z)=\Omega(x)-2\alpha\beta .
\end{equation}
The list $y=\fu^Xz$ fuses three letters of $z$, its \emph{triple}. Set $w=\Omega(y)-\Omega(x)$. On the supports, $|w|\le H+r^3\le2H$. By \eqref{IIIB:eq:saut},
\begin{equation}\label{IIIB:eq:w}
\begin{aligned}
 w&=-2\alpha\beta+2(b_1-a_1)(b_1-a_2)&&\text{if }X=A,\text{ with triple }(a_1,a_2;b_1),\\
 w&=-2\alpha\beta-2(a_1-b_1)(a_1-b_2)&&\text{if }X=B,\text{ with triple }(b_1,b_2;a_1).
\end{aligned}
\end{equation}
We classify the patterns $(X;i,j;k)$ by the new letters of the triple. Exchanging $\alpha$ and $\beta$, and exchanging the first two positions of a list, reduce us to the following cases. We write $k_0,k_1,k_2$ for old holomorphic letters and $l,l_0,l_1,l_2$ for old antiholomorphic letters.

\subsection{Patterns of type \texorpdfstring{$A$}{A}}
\textbf{A1. Triple $(a,a';b)$.} Then $y=x$ for all $(\alpha,\beta)$, the two signs are equal, and $K$ is diagonal. More precisely, $K(x,x)=\ii J$, where $J$ is the sum of Lemma~\ref{IIIB:lem:diag} with $\omega=\Omega(x)$. Both sums in \eqref{IIIB:eq:schur} are at most $C(r^3+r\log^2(4m))/R$.

\textbf{A2. Triple $(a,a';l)$}, where $l=z^-_1$ is old and $b$ remains in $y$. By \eqref{IIIB:eq:w}, $w=2(l-p)(l-p-\alpha-\beta)$, and $y_1=2p+\alpha+\beta-l$. The list $y$ depends only on $e=\alpha+\beta$, and by \eqref{IIIB:eq:sup} and Lemma~\ref{IIIB:lem:conv} with $\varrho=R/4$,
\[
 |K(y,x)|\le\sum_{\alpha+\beta=e}\frac1{|\alpha\beta|}\le\frac{C\log(4m)}{\max(|e|,R/4)} .
\]
\emph{Rows.} If $l=p$, $e$ is free with $|e|\le3m$, and the row sum is at most $C\log^2(4m)$. If $l\ne p$, the constraint $|w|\le2H$ gives $|l-p-e|\le H$, that is, at most $2H+1$ values of $e$, all of modulus $\le2r+H$. The row sum is therefore at most $CH\log(4m)/R$.

\emph{Columns.} Fix $y$, and let $b_y$ be its antiholomorphic letter at the position of $b$. Then $l-p=b_y-y_1$ and $e=b_y-p$, so the list $x$ is determined by $p$. If $b_y=y_1$, then $l=p$, there are at most $2r+1$ values of $p$, and the column sum is at most $Cr\log(4m)/R$. Otherwise $l\ne p$, the constraint reads $|p-y_1|\le H$, and the column sum is at most $CH\log(4m)/R$.

The product of the two sums is at most $C\log^3(4m)(r+H)/R$.

\textbf{A3. Triple $(a,k_0;b)$}, where $k_0=z_2$ is old and $a'$ remains in $y$. By \eqref{IIIB:eq:w}, $w=2\beta(\beta+p-k_0)$ and $y_1=k_0-\beta$. Since $\beta\ne0$, $|w|\le2H$ gives $|\beta+p-k_0|\le H$, hence $|\beta|\le H+2r\le2H$. The list $y$ depends only on $\beta$, and $K(y,x)$ is a sum over $\alpha$. Since $|a'|\le R$, a nonzero term satisfies $|\alpha|>R/2$. Then $b\ne a$ and $b\ne k_0$, both signs equal $1$, and $K(y,x)=\ii T$, where $T$ is the sum of Lemma~\ref{IIIB:lem:impaire} with $\omega=\Omega(x)$. Hence $|K(y,x)|\le C(r+H)/(R|\beta|)$.

\emph{Rows and columns.} For fixed $x$, $y$ is determined by $\beta$. For fixed $y$, $x$ is determined by $\beta$. Indeed, $k_0=y_1+\beta$, and $p$ is the letter of $y$ at the position of $a'$, minus $\beta$. Both sums are at most $\sum_{0<|\beta|\le2H}C(r+H)/(R|\beta|)\le C(r+H)\log(4m)/R$.

\textbf{A4. Triple $(a,k_0;l_0)$}, where $k_0=z_2$ and $l_0=z^-_1$ are old, and $a'$, $b$ remain in $y$. By \eqref{IIIB:eq:w}, $w=-2\alpha(\beta+l_0-k_0)+2(l_0-p)(l_0-k_0)$, hence $|\alpha|\,|\beta+l_0-k_0|\le H+4r^2\le2H$. If $\beta\ne k_0-l_0$, then $|\alpha|\le2H$ and $|\beta|\le2H+2r$, which contradicts \eqref{IIIB:eq:sup}. Hence $\beta=k_0-l_0$, of modulus $\le2r$, and $|\alpha|\ge R/4$. The list $y$ is determined by $\alpha$, since $y_1=p+\alpha+k_0-l_0=b$. The kernel has a single term, $|K(y,x)|\le1/|\alpha|$.

\emph{Rows.} We have $\sum_{R/4\le|\alpha|\le2m}1/|\alpha|\le C\log(4m)$. \emph{Columns.} For fixed $y$, $\alpha$ is the difference between $y_1$ and the letter of $y$ at the position of $a'$. This letter equals $p+k_0-l_0$. The list $x$ is therefore determined by $(p,k_0)$, that is at most $(2r+1)^2$ choices, and the column sum is at most $Cr^2/R$. The product is at most $Cr^2\log(4m)/R$.

\textbf{A5. Triple without a new holomorphic letter.} If the triple is $(k_1,k_2;b)$, set $u=\alpha+\beta$. By \eqref{IIIB:eq:w},
\[
 w=-2\alpha\beta+2(u+p-k_1)(u+p-k_2)\ge2\alpha^2+2\beta^2+2\alpha\beta-8r|u|-8r^2\ge\alpha^2+\beta^2-8r(|\alpha|+|\beta|)-8r^2 .
\]
With $\max(|\alpha|,|\beta|)\ge R/4$ and \eqref{IIIB:eq:echelles}, we get $w>2H$, so the kernel vanishes. If the triple is $(k_1,k_2;l)$, then $|w|\ge2|\alpha\beta|-8r^2\ge R/2-8r^2>2H$, so the kernel vanishes.

\subsection{Patterns of type \texorpdfstring{$B$}{B}}
The triple is $(z^-_1,z^-_2;z_1)$, and the fused letter, $z^-_1+z^-_2-z_1$, is antiholomorphic. Only one antiholomorphic letter is new.

\textbf{B1. Triple $(b,l_0;a)$}, where $l_0$ is old and $a'$ remains in $y$. By \eqref{IIIB:eq:w}, $w=-2\alpha\beta+2\beta(p+\alpha-l_0)=2\beta(p-l_0)$, and the fused letter is $l_0+\beta$. The list $y$ depends only on $\beta$, and $K(y,x)$ is a sum over $\alpha$. We have $a\ne b$, and $a=l_0$ only if $\alpha=l_0-p$.

\emph{Bound on the kernel.} If $|\beta|\le2H$, then, as in A3, a nonzero term satisfies $|\alpha|>R/2$, the signs equal $1$, and $|K(y,x)|\le C(r+H)/(R|\beta|)$ by Lemma~\ref{IIIB:lem:impaire}. If $|\beta|>2H$, then, by \eqref{IIIB:eq:sup}, $|K(y,x)|\le\sum_{0<|\alpha|\le2m}1/|\alpha\beta|\le C\log(4m)/|\beta|$.

\emph{Rows.} If $l_0\ne p$, $|w|\le2H$ gives $|\beta|\le H$, and the row sum is at most $C(r+H)\log(4m)/R$. If $l_0=p$, $\beta$ is free, and the row sum is at most $C(r+H)\log(4m)/R+C\log^2(4m)$.

\emph{Columns.} Fix $y$. Let $c_y$ be its letter at the position of $a'$ and $d_y$ its first antiholomorphic letter. Then $p=c_y-\beta$ and $l_0=d_y-\beta$. Hence $x$ is determined by $\beta$, and $p-l_0=c_y-d_y$ does not depend on $\beta$. If $c_y\ne d_y$, then $|\beta|\le H$ and the column sum is at most $C(r+H)\log(4m)/R$. If $c_y=d_y$, the condition $|p|\le r$ leaves at most $2r+1$ values of $\beta$. Those of modulus $\le2H$ contribute as above, and the others contribute at most $(2r+1)\,C\log(4m)/(2H)$.

The product of the two sums is at most $C\log^3(4m)\big((r+H)/R+r/H\big)$.

\textbf{B2. Triple $(l_1,l_2;a)$}, where $l_1,l_2$ are old, and $a'$, $b$ remain in $y$. By \eqref{IIIB:eq:w}, with $e_0=l_1+l_2-2p$, $w=-2\alpha(\alpha+\beta-e_0)-2(p-l_1)(p-l_2)$, hence $|\alpha|\,|\alpha+\beta-e_0|\le2H$. If $\alpha+\beta\ne e_0$, then $|\alpha|\le2H$ and $|\beta|\le4H+4r$, which contradicts \eqref{IIIB:eq:sup}. Hence $\beta=e_0-\alpha$ with $|e_0|\le4r$, and $|\alpha|,|\beta|\ge R/8$. The list $y$ is determined by $\alpha$, and $|K(y,x)|\le1/|\alpha\beta|\le64/R^2$. The row sum is at most $C\log(4m)/R$ by Lemma~\ref{IIIB:lem:conv}. For fixed $y$, $b=l_1+l_2-p$ and $a'=b-\alpha$ are letters of $y$, so $\alpha$ is determined and $x$ is determined by $(p,l_1)$. The column sum is therefore at most $Cr^2/R^2$.

\textbf{B3. Triple $(b,l_0;k_0)$}, where $l_0$ and $k_0=z_1$ are old, and $a$, $a'$ remain in $y$. By \eqref{IIIB:eq:w}, with $e=k_0-l_0$,
\[
 w=-2\alpha\beta+2(p+\alpha+\beta-k_0)\,e=-2(\alpha-e)(\beta-e)+2e^2+2(p-k_0)e,
\]
hence $|\alpha-e|\,|\beta-e|\le H+8r^2\le2H$. If $\alpha\ne e$ and $\beta\ne e$, both have modulus $\le2H+2r$, which contradicts \eqref{IIIB:eq:sup}. Hence $e\ne0$ and one of the two equals $e$, of modulus $\le2r$. We may assume $\alpha=e$, the other case being symmetric. Then $|\beta|\ge R/4$, the fused letter is $p+\beta=a'$, $y$ is determined by $\beta$, and $|K(y,x)|\le1/|\beta|$. The row sum is at most $C\log(4m)$. For fixed $y$, $a=p+k_0-l_0$ and $a'=p+\beta$ are letters of $y$. Hence $x$ is determined by $(p,k_0)$, and the column sum is at most $Cr^2/R$.

\textbf{B4. Triple $(l_1,l_2;k_0)$ without a new letter.} Here $|w|\ge2|\alpha\beta|-8r^2>2H$, so the kernel vanishes.

\subsection{End of the proof of Proposition~\ref{IIIB:prop:retour}}
Cases A1 to B4 exhaust the patterns. Indeed, a triple of type $A$ contains two, one or none of the letters $a,a'$, and contains $b$ or not. A triple of type $B$ contains $b$ or not, and contains $a$, $a'$ or an old letter. By \eqref{IIIB:eq:schur}, each term is bounded by $\|f\|\|g\|$ times
\[
 C\log^{3/2}(4m)\Big(\sqrt{\frac{r+H}R}+\sqrt{\frac rH}\Big)+\frac{C\,(r^3+r\log^2(4m))}R\le C\log^2(4m)\,m^{-3/128},
\]
since $r/H=m^{-3/64}$, $H/R=m^{-7/16}$ and $r^3/R=m^{-29/64}$.\hfill$\square$

\section{End of the proof of Theorem~\ref{IIIB:th:critere}}
By Propositions~\ref{IIIB:prop:moins}, \ref{IIIB:prop:zero} and~\ref{IIIB:prop:plus}, for every $v\in D(A_m)\cap\cH_m$ with $\|v\|+\|A_mv\|\le1$ and every $m\ge m_0$,
\[
 |\bk{v,D}|\le|\bk{v,D^-}|+|\bk{v,D^0}|+|\bk{v,D^+}|\le CC_Y\,m^{-\eta},\qquad\eta=\min(s,1)/400 .
\]
The reduction in \S\ref{IIIB:sec:red} now yields \eqref{IIIB:eq:but}. This is precisely the estimate required by the dual criterion.\hfill$\square$

\endgroup

\begingroup
\providecommand{\E}{}\renewcommand{\E}{\mathbb E}
\providecommand{\C}{}\renewcommand{\C}{\mathbb C}
\providecommand{\Z}{}\renewcommand{\Z}{\mathbb Z}
\providecommand{\R}{}\renewcommand{\R}{\mathbb R}
\providecommand{\T}{}\renewcommand{\T}{\mathbb T}
\providecommand{\ii}{}\renewcommand{\ii}{\mathrm i}
\providecommand{\Sym}{}\renewcommand{\Sym}{\operatorname{Sym}}
\providecommand{\bk}{}\renewcommand{\bk}[1]{\langle#1\rangle}
\providecommand{\un}{}\renewcommand{\un}{\mathbf 1}
\providecommand{\cK}{}\renewcommand{\cK}{\mathcal K}
\providecommand{\ka}{}\renewcommand{\ka}{\varkappa}
\providecommand{\fu}{}\renewcommand{\fu}{\mathsf f}
\providecommand{\alt}{}\renewcommand{\alt}{\mathrm{alt}}
\providecommand{\tn}{}\renewcommand{\tn}[1]{|\!|\!|#1|\!|\!|}
\debutpartie{III-C}{Asymptotic invariance of the discriminant}{1}
\noindent For a smooth potential the monodromy evolves by conjugation. Taking the trace removes the commutator. We recover this cancellation for white noise by keeping track of the cyclic order of the variables in each coefficient of the discriminant. Theorem~\ref{IIIC:th:inv} is the first application of the criterion of Part~\partref{III-B}.

\section{Statement}
We use the notation of Parts \partref{II-A} and \partref{III-B}. The coupling $q>0$ of the equation is fixed, and
\[
 b=\sqrt{2\pi^2q}\ .
\]
\begin{theoreme}\label{IIIC:th:inv}
For every $\lambda\in\R$, $\Delta(\lambda)$ is asymptotically invariant: for every $T<\infty$,
\[
 \lim_{m\to\infty}\ \sup_{|t|\le T}\big\|U_m(t)\Delta(\lambda)-\Delta(\lambda)\big\|_2=0 .
\]
\end{theoreme}

Taking a countable family of energies supplies the first collection of asymptotically invariant observables for Part~\partref{I}.\par\nopagebreak[3]
\begin{corollaire}
Let $(\lambda_a)_{a\in\mathbb N}$ be a sequence of reals and $I_a=\Delta(\lambda_a)$. The $I_a$ are real, in every $L^p(\mu)$, and asymptotically invariant: the parts of hypotheses \textup{(S)} and \textup{(T)} of Part \partref{I} that concern the $I_a$ hold.
\end{corollaire}
The corollary follows from the theorem and Corollary~\ref{IIA:cor:S}. The theorem follows from Theorem~\ref{IIIB:th:critere}, applied to $Y=\Delta(\lambda)$ and $G=0$, once (R1)--(R4) are checked. This is the object of \S\ref{IIIC:sec:verif}. From now on $\lambda$ is real and fixed, and we write $y_d=y^\lambda_{d,d}$ for the coefficients of $\Delta(\lambda)$, $c_d=e^{b^2/2}b^{2d}$. The constants $C$ depend only on $b$ and on the function $h$.

\section{Circular form of the coefficients}
Let $\T=\R/\Z$, with its distance $|x|$ to $0$. A \emph{configuration} is a point $(s;t)\in\T^{n_+}\times\T^{n_-}$ with distinct coordinates. The $s_i$ are its points of type $s$, and the $t_j$ its points of type $t$. It is \emph{alternating} if $n_+=n_-\ge1$ and the types alternate along the circle. We then write $\ell(s;t)$ for the total length of the arcs that go, in the increasing direction, from a point of type $t$ to the next point. These arcs are called $t\to s$, and the others $s\to t$. For $d\ge1$ set
\[
 \cK_d(s;t)=\un_{\alt}(s;t)\;e^{\ii\lambda(2\ell(s;t)-1)}\qquad\text{on }\T^d\times\T^d .
\]
\begin{proposition}\label{IIIC:prop:cercle}
For $d\ge1$: $y_d=\dfrac{c_d}{d!}\,\widehat{\cK_d}$, $\ \|\cK_d\|^2_{L^2}=\dfrac{2\,(d!)^2}{(2d)!}$, and $y_d(K;L)=y_d(L;K)$.
\end{proposition}
\begin{proof}
By Theorem~\ref{IIA:th:disc}(iii), $y_d=c_d\,d!\,\Sym\hat k$ with $k=e^{-\ii\lambda}k^{1,\lambda}_{2d,+}+e^{\ii\lambda}k^{1,\lambda}_{2d,-}$. The images of the chambers of the two alternating words under the permutations are pairwise disjoint and cover the alternating configurations. Hence $(d!)^2\Sym k=\sum_\sigma k\circ\sigma$ vanishes outside them and equals $k$ there, evaluated at the ordered points $x_1<\dots<x_{2d}$ of $(0,1)$. If $x_1$ has type $t$ (word $w(2d,+)$), the arcs $t\to s$ are the $(x_{2j-1},x_{2j})$ and $k=e^{-\ii\lambda}e^{2\ii\lambda\ell}$. If $x_1$ has type $s$, the arcs $s\to t$ are the $(x_{2j-1},x_{2j})$, of total length $1-\ell$, and $k=e^{\ii\lambda}e^{-2\ii\lambda(1-\ell)}$. In both cases $k=e^{\ii\lambda(2\ell-1)}$. The norm comes from Theorem~\ref{IIA:th:transfert}(i). Finally, the reflection $x\mapsto-x$ composed with the exchange of types preserves alternation and the lengths of the arcs $t\to s$. Hence $\cK_d(s;t)=\cK_d(-t;-s)$, which gives $\widehat{\cK_d}(K;L)=\widehat{\cK_d}(L;K)$.
\end{proof}

Once some arguments of the kernel are fixed, the others must complete an alternating configuration. We estimate the volume available to them.\par\nopagebreak[3]
\begin{lemme}[volumes]\label{IIIC:lem:vol}
Fix $r\ge1$ distinct points of $\T$ with types, and $\alpha,\beta\ge0$. The set of $(s';t')\in\T^\alpha\times\T^\beta$ such that the fixed points and the points of $(s';t')$ form an alternating configuration has volume at most $\alpha!\,\beta!/(\alpha+\beta)!$.
\end{lemme}
\begin{proof}
Cut the circle at a fixed point. The ordered positions of the $\alpha+\beta$ new points describe a simplex of volume $1/(\alpha+\beta)!$. For given positions, alternation starting from the fixed point determines the type of each new point. There remain at most $\alpha!\beta!$ ways to label them.
\end{proof}

\section{Contacts in position space}
Let $\eta_R(x)=\sum_ph(p/R)e^{2\pi\ii px}$ and $\eta^{(2)}_R(x)=\sum_ph(p/R)^2e^{2\pi\ii px}$, real even functions on $\T$ with integral $1$. We write $M_R$ for convolution by $\eta_R$ in one variable. It is the Fourier multiplier $h(p/R)$, of norm $\le1$ on $L^2$.
\begin{lemme}\label{IIIC:lem:eta}
There is $c_h$ such that, for $\eta\in\{\eta_R,\eta^{(2)}_R\}$, $R\ge1$ and $\vartheta\in\{0,\frac12,1\}$: $\int_\T|\eta(x)|\,|x|^\vartheta dx\le c_hR^{-\vartheta}$.
\end{lemme}
\begin{proof}
By the Poisson summation formula, $\eta_R(x)=\sum_{n\in\Z}R\,\check h(R(x+n))$, where $\check h$ is the Fourier transform of $h$, a Schwartz function. Since $|x|\le|x+n|$, the integral is at most $\int_\R R|\check h(Rv)||v|^\vartheta dv=R^{-\vartheta}\int|\check h(v)||v|^\vartheta dv$. The same bound holds for $h^2$.
\end{proof}

We can now read the Fourier cutoffs as averages in the spatial variables. The distinction between the last two averages will matter when three indices meet.\par\nopagebreak[3]
\begin{lemme}\label{IIIC:lem:pos}
Let $k$ be a kernel on $\T^{n_+}\times\T^{n_-}$. Each of the following tensors is that of the Fourier coefficients of the indicated function, the variable $\sigma$ corresponding to the letter $s$ or $p$.
\begin{resultitems}
\item[\textup{(i)}] $\ka^R_A[\hat k](s,K'';L)$: the function $\iint\eta_R(\sigma-s_1)\eta_R(\sigma-s_2)\,k(s_1,s_2,s'';t)\,ds_1ds_2$.
\item[\textup{(ii)}] $\sum_{a+a'-b=p}h(\frac aR)h(\frac{a'}R)h(\frac bR)\,\hat k(a,a',K';b,L')$: the function
\[
 \iiint\eta_R(\sigma-s_1)\,\eta_R(\sigma-s_2)\,\eta_R(\sigma-t_1)\,k(s_1,s_2,s';t_1,t')\,ds_1ds_2dt_1 .
\]
\item[\textup{(iii)}] $h(\frac pR)\sum_ah(\frac aR)^2\,\hat k(a,p,K';a,L')$: the function $M_R^\sigma\iint\eta^{(2)}_R(s_1-t_1)\,k(s_1,\sigma,s';t_1,t')\,ds_1dt_1$.
\end{resultitems}
\end{lemme}
\begin{proof}
Expand the $\eta$ in Fourier series, which are finite, and integrate in $\sigma$. The exponent in $\sigma$ selects $p+b=s$, $a+a'-b=p$, or the coefficient of index $p$. The other integrals give the Fourier coefficients of $k$, with the sign convention of each type of variable.
\end{proof}

\section{The two-letter contact vanishes}

In an alternating configuration the shorter arc between two points of the same type contains a point of the opposite type. The small volume of such configurations gives the following decay.\par\nopagebreak[3]
\begin{proposition}\label{IIIC:prop:deux}
For $d\ge2$ and $X\in\{A,B\}$: $\ \big\|\ka^R_X[y_d]\big\|\le C\,b^{2d}\sqrt{\dfrac{(d-2)!}{d!\,(2d-3)!}}\ R^{-1/2}$.
\end{proposition}
\begin{proof}
By Proposition~\ref{IIIC:prop:cercle} and Lemma~\ref{IIIC:lem:pos}, $\|\ka^R_A[y_d]\|=\frac{c_d}{d!}\|\Gamma\|_{L^2}$ with
\[
 \Gamma(\sigma,s'';t)=\iint\eta_R(a)\,\eta_R(a')\,\cK_d(\sigma+a,\sigma+a',s'';t)\,da\,da' .
\]
If the configuration is alternating, one of the $d$ points $t_j$ lies in the shorter of the two arcs joining $\sigma+a$ to $\sigma+a'$, of length $|a-a'|$. By Lemma~\ref{IIIC:lem:vol}, applied to the three points $\sigma+a$, $\sigma+a'$, $t_j$, and then integrating over $t_j$ and $\sigma$,
\[
 \int\un_\alt(\sigma+a,\sigma+a',s'';t)\,d\sigma\,ds''dt\le d\,|a-a'|\,\frac{(d-2)!\,(d-1)!}{(2d-3)!}=|a-a'|\,\frac{(d-2)!\,d!}{(2d-3)!}.
\]
By Minkowski's inequality and Lemma~\ref{IIIC:lem:eta},
\[
 \|\Gamma\|\le\Big(\frac{(d-2)!\,d!}{(2d-3)!}\Big)^{1/2}\iint|\eta_R(a)\eta_R(a')|\big(|a|^{1/2}+|a'|^{1/2}\big)\,da\,da'\le\frac{2c_h^2}{\sqrt R}\Big(\frac{(d-2)!\,d!}{(2d-3)!}\Big)^{1/2}.
\] For type $B$, the symmetry $y_d(K;L)=y_d(L;K)$ gives $\ka^R_B[y_d](K;s,L'')=\ka^R_A[y_d](s,L'';K)$.
\end{proof}
The reason is simple. In the discriminant, the letters $u$ and $\bar u$ alternate along the circle, and two letters of the same type are never neighbors.

\section{The fusion contact}
\begin{proposition}\label{IIIC:prop:trois}
For $d\ge2$, set $\varphi_{A;d}=\varphi_{B;d}=-\dfrac{2b^2}{3d}\,y_{d-1}$, a symmetric tensor of bidegree $(d-1,d-1)$. Then, for $X\in\{A,B\}$ and $R\ge1$,
\[
 \big\|\varphi^R_X[y_d]-\varphi_{X;d}\big\|\le C\,(1+|\lambda|)\,\frac{b^{2d}}{\sqrt{(2d-4)!}}\ R^{-1/2}.
\]
\end{proposition}
In other words, the regularized average of three letters $u,\bar u,u$ at the same point equals $\frac13$ of the reduced kernel, and that of a pair $u,\bar u$ equals $\frac12$ of it. The combination in the contact is $\frac13-2\cdot\frac12=-\frac23$.
\begin{proof}
\emph{Reduction.} Since $\varepsilon(a,b,a')=1-\un_{b=a}-\un_{b=a'}$ and $y_d$ is symmetric,
\[
 \varphi^R_A[y_d](p,K';L')=\sum_{a+a'-b=p}h(\tfrac aR)h(\tfrac{a'}R)h(\tfrac bR)\,y_d(a,a',K';b,L')-2\,h(\tfrac pR)\sum_ah(\tfrac aR)^2\,y_d(a,p,K';a,L').
\]
By Proposition~\ref{IIIC:prop:cercle} and Lemma~\ref{IIIC:lem:pos}, $\varphi^R_A[y_d]$ is therefore the tensor of Fourier coefficients of $\frac{c_d}{d!}(T_1-2M_RT_2)$, where, for $\omega=(\sigma,s';t')\in\T^{d-1}\times\T^{d-1}$,
\begin{align*}
 T_1(\omega)&=\iiint\eta_R(a)\eta_R(a')\eta_R(c)\,\cK_d(\sigma+a,\sigma+a',s';\sigma+c,t')\,da\,da'dc,\\
 T_2(\omega)&=\iint\eta^{(2)}_R(v)\,\cK_d(s_1,\sigma,s';s_1-v,t')\,ds_1dv .
\end{align*}
The variables $a,a',c,v$ are taken in $(-\frac12,\frac12]$. Since $\frac{c_d}{d!}\widehat{\cK_{d-1}}=\frac{b^2}dy_{d-1}$, it suffices to show
\begin{equation}\label{IIIC:eq:but}
 \big\|T_1-\tfrac13\cK_{d-1}\big\|+\big\|M_RT_2-\tfrac12\cK_{d-1}\big\|\le C(1+|\lambda|)\,\frac{d\,(d-1)!}{\sqrt{(2d-4)!}}\,R^{-1/2},
\end{equation}
the norms being in $L^2(d\omega)$. We write $\mathrm m(\omega)$ for the distance from $\sigma$ to the other points of $\omega$, and $\mathrm{dist}(x,\omega)$ for the distance from $x$ to the points of $\omega$.

\emph{Triple.} Let $\varrho=\max(|a|,|a'|,|c|)$ and $O=\{c\text{ strictly between }a\text{ and }a'\}$. By symmetry of the six orders, $\iiint\eta_R\eta_R\eta_R\un_O=\frac13$. Assume $\varrho<\mathrm m(\omega)$. The three points $\sigma+a,\sigma+a',\sigma+c$ lie in an arc centered at $\sigma$ containing no other point of $\omega$. The sequence of types of the large configuration is therefore that of $\omega$ with the letter $s$ of $\sigma$ replaced by the three letters, in their order. It alternates if and only if $\omega$ is alternating and the three letters read $s,t,s$, that is, on $O$. In that case, the arc $t\to s$ of $\omega$ that ends at $\sigma$ now ends at $\sigma+\min(a,a')$, and the arc from $\sigma+c$ to $\sigma+\max(a,a')$ is added. Consequently $\ell$ changes by at most $3\varrho$. Hence, writing $\zeta=(\sigma+a,\sigma+a',s';\sigma+c,t')$ for the large configuration,
\[
 \big|\cK_d(\zeta)-\un_O\,\cK_{d-1}(\omega)\big|\le6|\lambda|\varrho\,\un_\alt(\omega)+\un_{\mathrm m(\omega)\le\varrho}\big(\un_\alt(\omega)+\un_\alt(\zeta)\big).
\]
We integrate against $|\eta_R\eta_R\eta_R|$ and take the norm in $\omega$ by Minkowski's inequality. On the one hand $\|\un_\alt\|^2=2((d-1)!)^2/(2d-2)!$. On the other hand, if $\mathrm m(\omega)\le\varrho$, one of the $2d-3$ other points of $\omega$ is at distance $\le\varrho$ from $\sigma$. By Lemma~\ref{IIIC:lem:vol}, fixing this point and $\sigma$, or this point and the three points of the triple, we obtain
\[
 \int\un_{\mathrm m(\omega)\le\varrho}\,\un_\alt(\cdot)\,d\omega\le2\varrho\Big[(d-1)\frac{((d-2)!)^2}{(2d-4)!}+(d-2)\frac{(d-3)!\,(d-1)!}{(2d-4)!}\Big]=\frac{4\varrho\,(d-1)!\,(d-2)!}{(2d-4)!}
\]
for each of the two indicators, the second term being absent if $d=2$. With $\varrho^\vartheta\le|a|^\vartheta+|a'|^\vartheta+|c|^\vartheta$ and Lemma~\ref{IIIC:lem:eta},
\[
 \big\|T_1-\tfrac13\cK_{d-1}\big\|\le6|\lambda|\cdot\frac{3c_h^3}R\cdot\frac{\sqrt2\,(d-1)!}{\sqrt{(2d-2)!}}+2\cdot\frac{3c_h^3}{\sqrt R}\cdot\frac{2\,(d-1)!}{\sqrt{(2d-4)!}} .
\]
\emph{Pair.} Assume $0<|v|<\mathrm{dist}(s_1,\omega)$. The points $s_1$ and $s_1-v$ lie in the same arc of $\omega$. If $v>0$, the sequence of types is that of $\omega$ with $t,s$ inserted in that arc. It alternates if and only if $\omega$ is alternating and the arc is of type $s\to t$. In that case $\ell$ increases by $v$, the length of the new arc $t\to s$. If $v<0$, we insert $s,t$. This requires an arc $t\to s$, which loses the segment of length $|v|$, and $\ell$ again increases by $v$. Write $A_+(\omega)$ for the union of the arcs $s\to t$ and $A_-(\omega)$ for that of the arcs $t\to s$, of lengths $1-\ell$ and $\ell$. We thus have
\[
 \cK_d(s_1,\sigma,s';s_1-v,t')=\cK_{d-1}(\omega)\,e^{2\ii\lambda v}\,\un_{s_1\in A_{\operatorname{sgn}v}(\omega)}\qquad\text{if }|v|<\mathrm{dist}(s_1,\omega).
\]
Since $\eta^{(2)}_R$ is even with integral $1$, $\int\eta^{(2)}_R(v)|A_{\operatorname{sgn}v}(\omega)|dv=\frac12$. The set of $s_1$ with $\mathrm{dist}(s_1,\omega)\le|v|$ has measure $\le4(d-1)|v|$. Hence $T_2=\frac12\cK_{d-1}+E'+E''$, with
\begin{align*}
 |E'(\omega)|&\le\un_\alt(\omega)\int|\eta^{(2)}_R(v)|\big(2|\lambda||v|+4(d-1)|v|\big)dv,\\
 E''(\omega)&=\iint_{\mathrm{dist}(s_1,\omega)\le|v|}\eta^{(2)}_R(v)\,\cK_d(s_1,\sigma,s';s_1-v,t')\,ds_1dv .
\end{align*}
For $E''$, by Cauchy--Schwarz in $s_1$ and then Lemma~\ref{IIIC:lem:vol} applied to the points $s_1$, $s_1-v$ and to a point $q$ of $\omega$ close to $s_1$,
\[
 \Big\|\int_{\mathrm{dist}(s_1,\omega)\le|v|}\un_\alt(s_1,\sigma,s';s_1-v,t')\,ds_1\Big\|^2_{L^2(d\omega)}\le4(d-1)|v|\cdot(2d-2)\,2|v|\,\frac{(d-1)!\,(d-2)!}{(2d-3)!}.
\]
By Minkowski in $v$ and Lemma~\ref{IIIC:lem:eta}, $\|E'\|+\|E''\|\le C(1+|\lambda|)\,d\,(d-1)!\,R^{-1}/\sqrt{(2d-3)!}$.

\emph{Filter.} Finally $\|M_RT_2-\frac12\cK_{d-1}\|\le\|T_2-\frac12\cK_{d-1}\|+\frac12\|(1-M_R)\cK_{d-1}\|$, and the last term is at most $\|\un_{|z_1|>R}\widehat{\cK_{d-1}}\|=\frac{(d-1)!}{c_{d-1}}\|\un_{|z_1|>R}\,y_{d-1}\|$. By Theorem~\ref{IIA:th:disc}(iv), it is at most $C(1+|\lambda|)(d-1)!\,d\,R^{-1/2}/\sqrt{(2d-4)!}$. This gives \eqref{IIIC:eq:but}.

\emph{Type $B$.} By the symmetry $y_d(K;L)=y_d(L;K)$, $\varphi^R_B[y_d](K';p,L')=\varphi^R_A[y_d](p,L';K')$, whose limit is $-\frac{2b^2}{3d}y_{d-1}(p,L';K')=-\frac{2b^2}{3d}y_{d-1}(K';p,L')$.
\end{proof}

\section{Isospectrality}
\begin{lemme}[zero curvature]\label{IIIC:lem:courbure}
Let $f$ be smooth on $\T$, $\ \delta f=-\dfrac{\ii}{4\pi^2}f''+\ii q|f|^2f$, $\ U=-\ii\lambda\sigma_3+\ii b\,Q[f]$ and
\[
 V=\frac{\ii}{2\pi^2}\lambda^2\sigma_3-\frac{\ii b}{2\pi^2}\lambda\,Q[f]+\frac b{4\pi^2}\,\sigma_3Q[f']+\frac{\ii q}2|f|^2\sigma_3 .
\]
If $b^2=2\pi^2q$, then $\ \ii b\,Q[\delta f]=V'+[V,U]$.
\end{lemme}
\begin{proof}
We use $\sigma_3Q=-Q\sigma_3$, $[\sigma_3,Q]=2\sigma_3Q$, $Q[f]^2=-|f|^2I$, $[\sigma_3Q[f'],\sigma_3]=-2Q[f']$ and $[\sigma_3Q[f'],Q[f]]=-(|f|^2)'\sigma_3$. We collect the terms of $V'+[V,U]$. The terms in $\lambda^2$ are $\frac{\ii}{2\pi^2}\cdot2\ii b\,\sigma_3Q-\frac{\ii b}{2\pi^2}\cdot2\ii\,\sigma_3Q=0$. Those in $\lambda$ are $-\frac{\ii b}{2\pi^2}Q[f']+\frac b{4\pi^2}\cdot2\ii\,Q[f']=0$. The constant terms are
\[
 \frac b{4\pi^2}\sigma_3Q[f'']+\Big(\frac{\ii q}2-\frac{\ii b^2}{4\pi^2}\Big)(|f|^2)'\sigma_3-qb\,|f|^2\sigma_3Q[f].
\]
The middle term vanishes if $b^2=2\pi^2q$. The other two form $\sigma_3Q[g_0]$ with $g_0=\frac b{4\pi^2}f''-qb|f|^2f$, by real linearity. Finally, $\sigma_3Q[g]=-\ii\,Q[\ii g]$ for every function $g$, and $\ii g_0=-b\,\delta f$. Hence $\sigma_3Q[g_0]=\ii b\,Q[\delta f]$.
\end{proof}

Integrating the zero-curvature identity along the circle leaves only a boundary term. Periodicity makes this term a commutator, so its trace vanishes.\par\nopagebreak[3]
\begin{proposition}\label{IIIC:prop:iso}
If $b^2=2\pi^2q$, then for every trigonometric polynomial $f$ and every $\lambda$, the derivative at $\epsilon=0$ of $\epsilon\mapsto\Delta_{\rm det}(\lambda;f+\epsilon\,\delta f)$ vanishes, where $\Delta_{\rm det}=\operatorname{tr}F_{\rm det}(1,\lambda;\cdot)$.
\end{proposition}
\begin{proof}
Write $F(x,x')$ for the transfer from $x'$ to $x$ of the system with potential $bf$. By variation of constants, the derivative of $F_{\rm det}(1,\lambda;f+\epsilon g)$ at $\epsilon=0$ is $\ii b\int_0^1F(1,x)Q[g](x)F(x,0)\,dx$. For $g=\delta f$, Lemma~\ref{IIIC:lem:courbure} and the relations $\partial_xF(1,x)=-F(1,x)U$, $\partial_xF(x,0)=UF(x,0)$ give
\[
 \ii b\int_0^1F(1,x)Q[\delta f]F(x,0)\,dx=\int_0^1\frac d{dx}\big[F(1,x)V(x)F(x,0)\big]dx=V(1)F(1,0)-F(1,0)V(0),
\]
which has zero trace since $V(1)=V(0)$.
\end{proof}
We write $\tau_A$, $\tau_B$ for the \emph{complete} splittings, defined by $(\tau_Ac)(z)=c(\fu_{1,2;1}z)$ and $(\tau_Bc)(z)=c(\fu^B_{1,2;1}z)$, without the sign $\varepsilon$.
\begin{proposition}[tensor identity]\label{IIIC:prop:tens}
If $b^2=2\pi^2q$, then for every $d\ge1$ and every list $z$ of bidegree $(d,d)$,
\[
 \Omega(z)\,y_d(z)+q\,d\,(d-1)\,\Sym\big[(\hat\tau_A-\hat\tau_B)\,y_{d-1}\big](z)=0 .
\]
\end{proposition}
\begin{proof}
\emph{Series.} For a trigonometric polynomial $f$, set $Y_d(f)=\sum_zy_d(z)f^z$, a finite sum. By Theorem~\ref{IIA:th:transfert}(iv) and Proposition~\ref{IIA:prop:transl}, $e^{b^2/2}\Delta_{\rm det}(\lambda;f)=\sum_dY_d(f)/d!$, and $|Y_d(f)|\le\|y_d\|\,\|f\|^{2d}$ with $\|y_d\|\le2c_d/\sqrt{(2d)!}$. The series can therefore be differentiated term by term along $f+\epsilon g$.

\emph{Derivative.} For $g=\delta f$, the Fourier coefficients are $g_k=\ii k^2f_k+\ii q\sum_{a+a'-b=k}f_af_{a'}\bar f_b$. The derivative of $f^z$ along $g$ is $\sum_ig_{z_i}f^{z\setminus i}+\sum_j\overline{g_{z^-_j}}f^{z\setminus j}$. The linear part of $g$ gives $\ii\Omega(z)f^z$. For the cubic part, the symmetry of $y_d$ makes the $d$ holomorphic letters contribute equally, and $\sum_zy_d(z)\sum_{a+a'-b=z_1}f_af_{a'}\bar f_bf^{z\setminus1}=\sum_{z'}(\tau_Ay_d)(z')f^{z'}$. The same holds for the antiholomorphic letters, with the opposite sign. Hence
\[
 0=\frac d{d\epsilon}\Big|_0e^{b^2/2}\Delta_{\rm det}(\lambda;f+\epsilon\,\delta f)=\sum_{d\ge1}P_d(f),\quad P_d(f)=\sum_z\Big[\frac{\ii\,\Omega\,y_d}{d!}+\frac{\ii q\,(d-1)}{(d-1)!}(\tau_A-\tau_B)y_{d-1}\Big](z)\,f^z,
\]
by Proposition~\ref{IIIC:prop:iso}. Here $P_d$ is homogeneous of bidegree $(d,d)$ in $(f,\bar f)$.

\emph{Identification.} Replacing $f$ by $\theta f$, $\theta>0$, gives $\sum_d\theta^{2d}P_d(f)=0$ for every $\theta$, hence $P_d(f)=0$ for every $d$ and every trigonometric polynomial $f$. A polynomial in the $f_k,\bar f_k$ that vanishes for all complex values of the $f_k$ has zero coefficients. The coefficient of a monomial is the sum of the bracket over the lists with given occupations, that is, up to an integer factor, its symmetrization. Since $\Omega\,y_d$ is symmetric, we obtain the identity with $\tau_A-\tau_B$.

\emph{Signs.} For $c$ symmetric of bidegree $(n,n)$, since $\varepsilon(a,b,a')=1-\un_{b=a}-\un_{b=a'}$,
\begin{align*}
 \hat\tau_Ac(z)&=\tau_Ac(z)-\un_{z^-_1=z_1}\,c(z_2,z_3,\dots;z^-_2,\dots)-\un_{z^-_1=z_2}\,c(z_1,z_3,\dots;z^-_2,\dots),\\
 \hat\tau_Bc(z)&=\tau_Bc(z)-\un_{z_1=z^-_1}\,c(z_2,\dots;z^-_2,z^-_3,\dots)-\un_{z_1=z^-_2}\,c(z_2,\dots;z^-_1,z^-_3,\dots).
\end{align*}
The first corrections are equal. The second ones are exchanged by the simultaneous transposition of $z_1,z_2$ and of $z^-_1,z^-_2$. Hence $\Sym[(\hat\tau_A-\hat\tau_B)c]=\Sym[(\tau_A-\tau_B)c]$.
\end{proof}

\section{Checking the hypotheses and proof of the theorem}\label{IIIC:sec:verif}
The coefficients of $\Delta(\lambda)$ vanish outside the bidegrees $(d,d)$, and so do their contacts. In the norm $\tn\cdot$, the tensor of index $(d,d)$ carries the weight $(1+2d)^8$.

\textbf{(R1).} This is Theorem~\ref{IIA:th:disc}(iii).

\textbf{(R2).} Take $\ka_X=0$ and $\varphi_{X;d,d}=\varphi_{X;d}$ for $d\ge2$, zero otherwise. By Propositions~\ref{IIIC:prop:deux} and~\ref{IIIC:prop:trois},
\[
 \tn{\ka^R_X[y]}+\tn{\varphi^R_X[y]-\varphi_X}\le C(1+|\lambda|)\sum_{d\ge2}(1+2d)^8\frac{b^{2d}}{\sqrt{(2d-4)!}}\ R^{-1/2},
\]
that is (R2) with $s=\frac12$. Moreover $\tn{\varphi_X}\le\frac{2b^2}3\cdot3^8\tn y<\infty$.

\textbf{(R3).} For $y$, this is Theorem~\ref{IIA:th:disc}(iv). For $\ka_X$ there is nothing to prove. For $\varphi_X$, $\tn{\un_{>R}\varphi_X}\le\frac{2b^2}3\cdot3^8\,\tn{\un_{>R}\,y}\le C(1+|\lambda|)R^{-1/2}$.

\textbf{(R4).} We now identify the derivative. Each term in the family $g$ of (R4) vanishes outside the bidegrees $(d,d)$. In bidegree $(d,d)$ we have $N_{d-1,d-1}=d$, $n_+=n_-=d$ and $\ka_X=0$, so
\[
 g_{d,d}=\ii\,\Omega\,y_d+\ii q\,d\,(d-1)\Sym\big[(\hat\tau_A-\hat\tau_B)y_{d-1}\big]+\ii q\,N_{d,d}\,d\,\Sym\big[\varphi_{A;d+1}-\varphi_{B;d+1}\big].
\]
There are two separate cancellations. In the last bracket, $\varphi_{A;d+1}$ and $\varphi_{B;d+1}$ both represent the symmetric tensor $-\frac{2b^2}{3(d+1)}y_d$ on lists of bidegree $(d,d)$. Their difference is zero. The first two terms cancel by the zero-curvature identity of Proposition~\ref{IIIC:prop:tens}, and both vanish when $d=0$. Thus $g=0$ and $G=0$.

Theorem~\ref{IIIB:th:critere} then gives Theorem~\ref{IIIC:th:inv}.\hfill$\square$

\begin{remarque}[role of the Wick order]
Three distinct facts make the proof work. The mass renormalization removes the resonant terms from the splitting; they generate the phase rotation and cancel on $\Delta$, which has charge zero. The fusion contact, which has no classical analogue, has the same limit for both types, by the symmetry of the coefficients under exchange of the two lists. Finally the factor $e^{b^2/2}$ of Part \partref{II-A} has no effect, since the identity is homogeneous.
\end{remarque}

\endgroup

\groupetoc{IV}{Coordinates and frequencies of white noise: hypotheses (S) and (T)}
\begingroup
\providecommand{\C}{}\renewcommand{\C}{\mathbb C}
\providecommand{\R}{}\renewcommand{\R}{\mathbb R}
\providecommand{\Z}{}\renewcommand{\Z}{\mathbb Z}
\providecommand{\Hp}{}\renewcommand{\Hp}{\mathbb H}
\providecommand{\ii}{}\renewcommand{\ii}{\mathrm i}
\providecommand{\bk}{}\renewcommand{\bk}[1]{\langle#1\rangle}
\providecommand{\cB}{}\renewcommand{\cB}{\mathcal B}
\providecommand{\cK}{}\renewcommand{\cK}{\mathcal K}
\providecommand{\vr}{}\renewcommand{\vr}{\varrho}
\providecommand{\nw}{}\renewcommand{\nw}[2]{\|#1\|_{#2}}
\ivlevels
\ivheading{The spectral data in a finite window}
\debutpartie{IV-A}{The harmonic problem on a finite family of gaps}{1}
\noindent The discriminant, whose asymptotic invariance we have just proved, tells us where the gaps lie. To describe the motion we also need a phase in each gap. Even a single such phase depends on the entire sequence of gaps. We first keep only finitely many of them and solve the associated harmonic problem. The point of the estimates below is to control the dependence of the solution on the endpoints as the window grows. We work throughout with deterministic data.

\section{The harmonic system on a finite family of gaps}
\subsection{Data}
For $n\in\Z$, we write $\bk n=1+|n|$. For an integer $L\ge1$, the \emph{window} is $W_L=\{i\in\Z:|i|\le L\}$.

A \emph{gap datum} on a window $W$ is a family $\theta=(t_i,\vr_i)_{i\in W}$ of reals, with $\vr_i\ge0$. We set $r_i=\sqrt{\vr_i}$, $a_i=t_i-r_i$, $b_i=t_i+r_i$ and $G_i=[a_i,b_i]$. This segment is the \emph{gap} of rank $i$, with center $t_i$ and half-width $r_i$. It reduces to a point if $\vr_i=0$. On $G_i$ we set $s_i(x)=\sqrt{(x-a_i)(b_i-x)}$, and for real $y$ outside $]a_i,b_i[$,
\[
 A_i(y)=\sqrt{(y-a_i)(y-b_i)}=\sqrt{(y-t_i)^2-\vr_i}\ .
\]
\begin{definition}\label{IVA:def:adm}
Let $M\ge2$. The datum $\theta$ is \emph{$M$-admissible} if, for every $i\in W$, $|t_i-\pi i|\le M$ and $r_i\le M$, and if $a_{i+1}-b_i\ge1/M$ for all $i,i+1\in W$.
\end{definition}
The gaps are then disjoint and ordered as their indices. We set $\delta=1/(8M)$ and $N_i=\{x\in\R:\operatorname{dist}(x,G_i)\le\delta\}$.

\subsection{The system}
For $i\ne k$ in $W$, $x\in N_i$ and $y\in G_k$, let
\begin{equation}\label{IVA:eq:kappa}
 \kappa_{ik}(x,y)=\frac1{\pi\,A_i(y)\,|y-x|}\ .
\end{equation}
For a family $V=(V_k)_{k\in W}$ of bounded measurable functions, $V_k$ being defined on $G_k$, we set
\begin{equation}\label{IVA:eq:B}
 (\cB V)_i(x)=\sum_{k\in W,\,k\ne i}\int_{G_k}\kappa_{ik}(x,y)\,s_k(y)\,V_k(y)\,dy,\qquad x\in N_i .
\end{equation}
We fix an observed rank $j\in W$. We set $\alpha_j=0$ and $\alpha_i=1/(\pi(j-i))$ for $i\ne j$, then $\sigma_i=\operatorname{sgn}(j-i)$. We define $D^0_j=0$ and, for $i\ne j$ and $x\in N_i$,
\begin{equation}\label{IVA:eq:D0}
 D^0_i(x)=\frac{\sigma_i}\pi\int_0^\pi\!\!\int_0^\infty\frac{dh\,d\vartheta}{A_i(y)\,|y-x|},\qquad y=t_j+r_j\cos\vartheta+\sigma_ih .
\end{equation}
We consider the two systems
\begin{equation}\label{IVA:eq:sys}
 U=1+\cB U,\qquad S=D^0+\cB S,
\end{equation}
imposed for $x\in G_i$, $i\in W$. The right-hand sides then define $U_i$ and $S_i$ on $N_i$. Finally we set $E_i=S_i-\alpha_iU_i$. Theorem~\ref{IVA:th:harm} says what these functions are. The function $s_iU_i$ is the trace on $G_i$ of the Green function at infinity of the complement of the bands, and $s_iS_i$ is that of a harmonic measure, up to an explicit function.

\subsection{Conventions for the constants}
An \emph{admissible weight} is a family $w=(w_i)_{i\in W}$ of positive reals such that
\begin{equation}\label{IVA:eq:poids}
 \sum_{k\in W}\bk{i-k}^{-2}w_k\le C_0\,w_i\qquad(i\in W),
\end{equation}
with a fixed constant $C_0$. Lemma~\ref{IVA:lem:conv} shows that $w_i=1$, $w_i=\bk{i-j}^{-1}$ and $w_i=\bk{i-j}^{-2}$ are admissible, with an absolute constant. For $V=(V_i)$, $V_i$ defined on $N_i$, we write $\nw Vw=\sup_i\sup_{N_i}|V_i|/w_i$.

Throughout this part, $P$ denotes a polynomial in $M$ and $\log(2L)$ with positive coefficients. Its coefficients depend only on $C_0$, on the orders of differentiation and on the number of parameters involved. It may change from line to line. It depends neither on $L$ other than through $\log(2L)$, nor on $j$, nor on the datum.

\subsection{Statements}

We state the estimate first for a general right-hand side. Different choices of the weight then give the decay in the gap index needed for each of the functions in the harmonic problem.\par\nopagebreak[3]
\begin{theoreme}[solution and bounds]\label{IVA:th:res}
Let $\theta$ be an $M$-admissible datum on $W_L$, and $j\in W_L$.
\begin{resultitems}
\item[\textup{(i)}] Let $w$ be an admissible weight and $F=(F_i)$, $F_i$ of class $C^\infty$ on $N_i$, with $\nw{\partial_x^aF}w<\infty$ for every $a$. The system $V=F+\cB V$ on the gaps has a unique bounded solution. Extended to the $N_i$ by the right-hand side, it is of class $C^\infty$ and, for every $a\ge0$,
\[
 \nw{\partial_x^aV}w\le\nw{\partial_x^aF}w+P\,\nw Fw .
\]
\item[\textup{(ii)}] The solutions of \eqref{IVA:eq:sys} satisfy, for every $a\ge0$, every $i\in W_L$ and every $x\in N_i$,
\[
 U_i(x)\ge1,\qquad|\partial_x^aU_i(x)|\le P,\qquad|\partial_x^aS_i(x)|\le\frac P{\bk{i-j}},\qquad|\partial_x^aE_i(x)|\le\frac P{\bk{i-j}^2}.
\]
\end{resultitems}
\end{theoreme}

The second statement concerns data that depend on parameters. Let $O$ be an open subset of $\R^p$ and $n\ge1$. A \emph{datum with common parameters} is a map $s\mapsto\theta(s)=(t_i(s),\vr_i(s))_{i\in W_L}$ of class $C^n$ on $O$, with $M$-admissible values, such that
\begin{equation}\label{IVA:eq:param}
 |\partial_s^\gamma t_i(s)|\le M,\qquad|\partial_s^\gamma\vr_i(s)|\le M\qquad(1\le|\gamma|\le n,\ i\in W_L,\ s\in O).
\end{equation}
The important point is that \emph{all} the gaps may move at the same time.

\begin{theoreme}[derivatives in common parameters]\label{IVA:th:der}
Let $\theta(s)$ be a datum with common parameters. Then $(s,x)\mapsto U_i,S_i,E_i$ are of class $C^n$ in $s$ and $C^\infty$ in $x$ on $\{(s,x):s\in O,\ x\in N_i(\theta(s))\}$, and for $|\gamma|\le n$ and $a\ge0$,
\[
 |\partial_x^a\partial_s^\gamma U_i|\le P,\qquad|\partial_x^a\partial_s^\gamma S_i|\le\frac P{\bk{i-j}},\qquad|\partial_x^a\partial_s^\gamma E_i|\le\frac P{\bk{i-j}^2}.
\]
The derivatives in $s$ are one-sided where some $\vr_i$ vanishes; no lower bound on the $r_i$ is required.
\end{theoreme}
The bound contains no power of $L$, although $2(2L+1)$ data vary. The reason is that the influence of gap $k$ on gap $i$ decays like $\bk{i-k}^{-2}$.

\begin{theoreme}[doubling the window]\label{IVA:th:fen}
Let $\theta(s)$ be a datum with common parameters on $W_{2L}$, and $j\in W_L$. Write $U^L,S^L$ for the solutions for the datum restricted to $W_L$, and $U^{2L},S^{2L}$ for those of the whole datum. For $i\in W_L$, $x\in N_i$, $|\gamma|\le n$ and $a\ge0$,
\begin{align*}
 |\partial_x^a\partial_s^\gamma(U^{2L}_i-U^L_i)|&\le P\sum_{L<|k|\le2L}\bk{i-k}^{-2},\\
 |\partial_x^a\partial_s^\gamma(S^{2L}_i-S^L_i)|&\le P\sum_{L<|k|\le2L}\bk{i-k}^{-2}\bk{k-j}^{-1}.
\end{align*}
\end{theoreme}

Write $E=\R\setminus\bigcup_{i\in W}]a_i,b_i[$ for the union of the \emph{bands}, and $\Omega=\C\setminus E$. Let $H^0$ be the continuous function on $\R$ equal to $0$ to the left of $G_j$, to $\pi$ to the right, and to $\arccos((t_j-x)/r_j)$ on $G_j$, when $r_j>0$.

\begin{theoreme}[harmonic interpretation]\label{IVA:th:harm}
Let $\theta$ be an $M$-admissible datum on $W_L$.
\begin{resultitems}
\item[\textup{(i)}] There is a unique function $g$, continuous on $\C$, harmonic on $\Omega$, vanishing on $E$, such that $g(\bar z)=g(z)$ and $g(z)-|\Im z|$ is bounded. On each gap, $g=s_iU_i$.
\item[\textup{(ii)}] Assume $r_j>0$. There is a unique function $\mathsf h$, continuous on $\C$, bounded, harmonic on $\Omega$, equal to $0$ on the bands to the left of $G_j$ and to $\pi$ on the bands to the right. On each gap, $\mathsf h=H^0+s_iS_i$.
\end{resultitems}
\end{theoreme}
Thus $g$ is the Green function of $\Omega$ with pole at infinity, and $\mathsf h/\pi$ is the harmonic measure, in $\Omega$, of the bands lying to the right of $G_j$.

The last statement concerns the \emph{window coordinates}. We add to the gaps some \emph{Dirichlet data} $(d_i,l_i)_{i\in W}$, with $d_i\in G_i$ and $l_i\in\R$. For a window $W_L$ and the rank $j$, set
\begin{equation}\label{IVA:eq:ABD}
 A^L_j=\frac2\pi\int_{-1}^1\sqrt{1-v^2}\,U^L_j(t_j+r_jv)\,dv,\qquad
 B^L_j=\sum_{i\in W_L}l_i\,\frac{E^L_i(d_i)}{U^L_i(d_i)},\qquad
 D^L_j=\sum_{i\in W_L}\alpha_il_i ,
\end{equation}
\begin{equation}\label{IVA:eq:Z}
 R^L_j=\sqrt{A^L_j}\,\Big(t_j-d_j+\ii\,\frac{l_j}{U^L_j(d_j)}\Big)\,e^{\ii B^L_j},\qquad Z^L_j=R^L_j\,e^{\ii D^L_j}.
\end{equation}
We call $R^L_j$ the \emph{regular factor}. The sum $D^L_j$ is a harmonic sum of the $l_i$. It is not absolutely convergent as $L\to\infty$ if the $l_i$ do not decay, and its study belongs to Part~\partref{IV-K}.

\begin{theoreme}[window coordinates]\label{IVA:th:coord}
Let $s\mapsto(t_i,\vr_i,d_i,l_i)_{i\in W_{2L}}$ be of class $C^n$ on $O$, such that $(t_i,\vr_i)$ is a datum with common parameters, $d_i(s)\in G_i(s)$, and $|\partial_s^\gamma d_i|\le M$ for $1\le|\gamma|\le n$ and $|\partial_s^\gamma l_i|\le M$ for $0\le|\gamma|\le n$. Let $j$ be such that $L\ge2+2|j|$.
\begin{resultitems}
\item[\textup{(i)}] For $|\gamma|\le n$: $|\partial_s^\gamma R^L_j|\le P$ and $|\partial_s^\gamma(R^{2L}_j-R^L_j)|\le P/L$.
\item[\textup{(ii)}] Assume $r_j>0$ and that there are signs $\epsilon_k\in\{\pm1\}$ such that $l_k=\epsilon_k\,s_k(d_k)\,U^L_k(d_k)$ for every $k\in W_L$. Then, with $g$ and $\mathsf h$ from Theorem~\ref{IVA:th:harm},
\[
 |Z^L_j|^2=\vr_jA^L_j=\frac2\pi\int_{G_j}g(x)\,dx,\qquad
 Z^L_j=|Z^L_j|\exp\Big(\ii\sum_{k\in W_L}\epsilon_k\big(\mathsf h(d_k)-\mathsf h(a_k)\big)\Big).
\]
\end{resultitems}
\end{theoreme}
Point (ii) relates $Z^L_j$ to the classical expression of a Birkhoff coordinate for a finite-gap potential. The modulus is the square root of twice the action, and the phase is a sum of abelian integrals taken from the endpoints of the gaps to the Dirichlet points. The condition $|l_k|=g(d_k)$ says that $|l_k|$ is the Floquet exponent at $d_k$.
\section{Three preparatory lemmas}
\subsection{Sums of weights}
\begin{lemme}\label{IVA:lem:conv}\leavevmode\par\nobreak
\begin{resultitems}
\item[\textup{(i)}] For all integers $i,k$: $\sum_{a\in\Z}\bk{i-a}^{-2}\bk{a-k}^{-2}\le24\,\bk{i-k}^{-2}$ and $\sum_{a\in\Z}\bk{i-a}^{-2}\bk{a-k}^{-1}\le12\,\bk{i-k}^{-1}$.
\item[\textup{(ii)}] The weights $1$, $\bk{i-j}^{-1}$ and $\bk{i-j}^{-2}$ satisfy \eqref{IVA:eq:poids} with $C_0=24$. So does, for every family $c_k\ge0$, the weight $w_i=\sum_kc_k\bk{i-k}^{-2}$.
\item[\textup{(iii)}] On a window $W\subset W_{2L}$ containing $j$: $\sum_{k\in W,\,k\ne i}|\alpha_k-\alpha_i|\,\bk{i-k}^{-2}\le C\log(2L)\,\bk{i-j}^{-2}$, with $C$ absolute.
\end{resultitems}
\end{lemme}
\begin{proof}
(i) Let $n=i-k$. Every $a$ satisfies $|i-a|\ge|n|/2$ or $|a-k|\ge|n|/2$, and $1+|n|/2\ge\bk n/2$. In the first case, $\bk{i-a}^{-2}\le4\bk n^{-2}$, and $\sum_a\bk{a-k}^{-2}=\pi^2/3-1<3$. The second case is similar. Hence $2\cdot4\cdot3=24$. For the second sum, the $a$ with $|a-k|\ge|n|/2$ give at most $2\bk n^{-1}\cdot3$. The others give at most $4\bk n^{-2}(1+2\log\bk n)\le6\bk n^{-1}$.

(ii) follows from (i), and from $\sum_k\bk{i-k}^{-2}<3$ for the constant weight. For the last weight, exchange the sums and apply (i).

(iii) If $i=j$, the sum is $\sum_k|\alpha_k|\bk{j-k}^{-2}\le1$. Let $i\ne j$ and $n=i-j$. The term $k=j$ is $|\alpha_i|\bk n^{-2}$. For $k\ne j$ and $|k-i|\le|n|/2$, we have $|j-k|\ge|n|/2$ and $|\alpha_k-\alpha_i|=|k-i|/(\pi|j-k||j-i|)\le2|k-i|/(\pi n^2)$. The sum of $|k-i|\bk{i-k}^{-2}$ over these $k$ is at most $2(1+\log(4L))$. For $|k-i|>|n|/2$, we have $\bk{i-k}^{-2}\le4\bk n^{-2}$. Then $\sum_k|\alpha_k|\le\frac2\pi(1+\log(4L))$, and $|\alpha_i|\sum_{|k-i|>|n|/2}\bk{i-k}^{-2}\le|\alpha_i|\cdot4/\bk n$. Finally $1\le2\log(2L)$.
\end{proof}

\subsection{Inverse of an absorbing transition}

A bound on the total mass of the transition gives a bounded inverse. To keep track of the influence of a distant gap we also need to know how much mass the inverse can carry from one gap to another.\par\nopagebreak[3]
\begin{lemme}\label{IVA:lem:trans}
Let $W=W_L$, measure spaces $G_i$, $i\in W$, and $T$ a positive operator on $\bigoplus_{i\in W}L^\infty(G_i)$. Assume, for some $\rho\in{]0,1[}$ and $K\ge1$:
\begin{resultitems}
\item[\textup{(a)}] the total mass satisfies $T\mathbf 1\le\rho$;
\item[\textup{(b)}] on $G_i$, $T\mathbf 1_{G_i}=0$, and $T\mathbf 1_{G_k}\le K\bk{i-k}^{-2}$ for $k\ne i$.
\end{resultitems}
Then $R=(I-T)^{-1}=\sum_{n\ge0}T^n$ is positive and, with $\lambda_L=1+\log(2+2L)$,
\begin{equation}\label{IVA:eq:trans}
 \sup_{G_i}R\mathbf 1_{G_k}\le5120\,K^2\lambda_L\,(1-\rho)^{-5}\,\bk{i-k}^{-2}\qquad(i,k\in W).
\end{equation}
\end{lemme}
\begin{proof}
The series converges since $\|T\|=\sup T\mathbf 1\le\rho$. Fix $k$ and set $g=R\mathbf 1_{G_k}$, $\Gamma=(1-\rho)^{-1}$, $s(i)=\sup_{G_i}g$. We have $0\le g\le\Gamma$. For an integer $D\ge0$, let $S(D)=\max\{s(i):|i-k|\ge D\}$, zero if the set is empty. The function $S$ is nonincreasing and $S\le\Gamma$.

\emph{Basic inequality.} For $i\ne k$ and $x\in G_i$, $g(x)=(Tg)(x)$. With $p_l(x)=(T\mathbf 1_{G_l})(x)$, positivity gives
\[
 g(x)\le\sum_lp_l(x)\,s(l),\qquad\sum_lp_l(x)\le\rho,\qquad p_l(x)\le K\bk{i-l}^{-2}.
\]
We also use, for real $y\ge1$, $\sum_{|l|>y}\bk l^{-2}\le2/y$.

\setcounter{proofstage}{0}\numberedstep\label{IVA:step:firstbound} \emph{Step~\theproofstage: $S(D)\le A_1/D$, with $A_1=8K(1-\rho)^{-3}$.} Let $\varepsilon_1=(1-\rho)/2$, $D\ge1/\varepsilon_1$ and $|i-k|\ge D$. For the $l$ with $|l-k|\ge(1-\varepsilon_1)D$, we bound $s(l)$ by $S(\lceil(1-\varepsilon_1)D\rceil)$ and the mass by $\rho$. The others satisfy $|l-i|>\varepsilon_1D$. For these we bound $s(l)$ by $\Gamma$ and use the tail. Hence
\[
 S(D)\le\rho\,S(\lceil(1-\varepsilon_1)D\rceil)+2K\Gamma/(\varepsilon_1D).
\]
We argue by induction on $D\ge1$. If $D<1/\varepsilon_1$, then $S(D)\le\Gamma\le\Gamma/(\varepsilon_1D)=2(1-\rho)^{-2}/D\le A_1/D$. If $D\ge1/\varepsilon_1$, then $1\le\lceil(1-\varepsilon_1)D\rceil\le D-1$, and the induction hypothesis gives $S(\lceil(1-\varepsilon_1)D\rceil)\le A_1/((1-\varepsilon_1)D)$. Now $\rho/(1-\varepsilon_1)=2\rho/(1+\rho)\le1-(1-\rho)/2$, and $2K\Gamma/\varepsilon_1=A_1(1-\rho)/2$. Hence $S(D)\le A_1/D$. Since $s(k)\le\Gamma\le A_1$, we have $s(l)\le2A_1\bk{l-k}^{-1}$ for every $l$.

\numberedstep \emph{Step~\theproofstage: $S(D)\le A_2/D^2$.} Let $\varepsilon_2=(1-\rho)/8$, $D\ge1/\varepsilon_2$ and $|i-k|\ge D$. The same splitting, with Step~\ref{IVA:step:firstbound} for the $l$ far from $i$, gives
\[
 S(D)\le\rho\,S(\lceil(1-\varepsilon_2)D\rceil)+2A_1K\sum_{|l-i|>\varepsilon_2D}\bk{i-l}^{-2}\bk{l-k}^{-1}.
\]
The $l$ with $|l-k|\le D/2$ satisfy $|l-i|\ge D/2$. Since $D\le2L$, they contribute at most $(4/D^2)(1+2\log(1+D/2))\le8\lambda_L/D^2$. The others satisfy $\bk{l-k}^{-1}\le2/D$, and the tail gives at most $(2/D)(2/(\varepsilon_2D))$. Hence $S(D)\le\rho\,S(\lceil(1-\varepsilon_2)D\rceil)+B/D^2$, with $B=2A_1K(8\lambda_L+4/\varepsilon_2)\le80A_1K\lambda_L(1-\rho)^{-1}$. Set $A_2=2B/(1-\rho)$. If $D<1/\varepsilon_2$, then $S(D)\le\Gamma\le64(1-\rho)^{-3}/D^2\le A_2/D^2$. If $D\ge1/\varepsilon_2$, we use $(1-\varepsilon_2)^{-2}\le1+3\varepsilon_2$. Then $\rho(1+3\varepsilon_2)\le1-5(1-\rho)/8$ and $B/A_2=(1-\rho)/2$, so that $S(D)\le A_2/D^2$ by induction.

Finally, $A_2\le1280K^2\lambda_L(1-\rho)^{-5}$ and $\bk D^2\le4D^2$ for $D\ge1$. For $i=k$, we have $s(k)\le\Gamma$.
\end{proof}

\subsection{The plane slit along two half-lines}
Let $a<b$, $t=(a+b)/2$, $r=(b-a)/2$, $s(x)=\sqrt{(x-a)(b-x)}$ on $[a,b]$, $A(y)=\sqrt{(y-a)(y-b)}$ outside $]a,b[$, and $\Omega_{a,b}=\C\setminus({]-\infty,a]}\cup{[b,+\infty[})$. We write $\Hp$ for the upper half-plane.
\begin{lemme}\label{IVA:lem:fente}\leavevmode\par\nobreak
\begin{resultitems}
\item[\textup{(i)}] Let $f$ be a bounded function on $\R\setminus{]a,b[}$, continuous outside a finite set. There is a unique function $\mathcal P_{a,b}f$, bounded, harmonic on $\Omega_{a,b}$, symmetric under $z\mapsto\bar z$, which tends to $f(y)$ as $z\to y$ at every point of continuity $y$ of $f$. For $x\in{]a,b[}$,
\begin{equation}\label{IVA:eq:poisson}
 \mathcal P_{a,b}f(x)=\int_{\R\setminus]a,b[}\frac{s(x)}{\pi\,A(y)\,|y-x|}\,f(y)\,dy .
\end{equation}
In particular this kernel has mass one. Moreover $\int_{y\ge b}\frac{s(x)}{\pi A(y)|y-x|}\,dy=\frac1\pi\arccos\frac{t-x}r$.
\item[\textup{(ii)}] There is a function $\Psi_{a,b}$, continuous on $\C$, harmonic on $\Omega_{a,b}$, symmetric, vanishing on the two half-lines, equal to $s$ on $[a,b]$, such that $\Psi_{a,b}-|\Im z|$ is bounded.
\end{resultitems}
\end{lemme}
\begin{proof}
(i) The Möbius map $z\mapsto(z-a)/(b-z)$ sends $\Omega_{a,b}$ onto $\C\setminus{]-\infty,0]}$. Hence $\varphi(z)=\sqrt{(z-a)/(b-z)}$, with the principal root, is a conformal bijection of $\Omega_{a,b}$ onto the half-plane $\{\Re w>0\}$, and $\varphi(\bar z)=\overline{\varphi(z)}$. The two banks of a point $y>b$ are sent to $\pm\ii\tau$ with $\tau=\sqrt{(y-a)/(y-b)}>1$, and those of a point $y<a$ are sent to $\pm\ii\tau$ with $\tau=\sqrt{(a-y)/(b-y)}<1$. The points $a$, $b$, $\infty$ correspond to $\tau=0$, $\tau=\infty$, $\tau=\pm1$. We carry $f$ to an even function $\tilde f$ on the imaginary axis, bounded and continuous outside a finite set. Its Poisson integral in the right half-plane is bounded, harmonic, and tends to $\tilde f$ at the points of continuity. A bounded harmonic function in a half-plane with zero boundary limit outside a finite set vanishes. We set $\mathcal P_{a,b}f$ equal to this integral composed with $\varphi$. It is symmetric since $\tilde f$ is even.

For $x\in{]a,b[}$, $\sigma_0=\varphi(x)=\sqrt{(x-a)/(b-x)}$ is real, and
\[
 \mathcal P_{a,b}f(x)=\frac2\pi\int_0^\infty\frac{\sigma_0}{\sigma_0^2+\tau^2}\,\tilde f(\ii\tau)\,d\tau .
\]
For $y>b$, we have $\sigma_0^2+\tau^2=\frac{(b-a)(y-x)}{(b-x)(y-b)}$ and $|d\tau/dy|=\frac{b-a}{2\tau(y-b)^2}$. The density in $y$ is therefore
\[
 \frac2\pi\,\sigma_0\,\frac{(b-x)(y-b)}{(b-a)(y-x)}\cdot\frac{b-a}{2\tau(y-b)^2}=\frac{\sigma_0(b-x)}{\pi\,(y-x)\,\tau(y-b)}=\frac{s(x)}{\pi\,A(y)\,(y-x)},
\]
since $\sigma_0(b-x)=s(x)$ and $\tau(y-b)=A(y)$. For $y<a$, $\sigma_0^2+\tau^2=\frac{(b-a)(x-y)}{(b-x)(b-y)}$ and $|d\tau/dy|=\frac{b-a}{2\tau(b-y)^2}$, and the same computation gives $s(x)/(\pi A(y)(x-y))$. This proves \eqref{IVA:eq:poisson}. The mass of $\{y\ge b\}$ is that of $\{\tau>1\}$, namely $\frac2\pi\arctan\sigma_0$. If $x=t-r\cos\vartheta$, then $\sigma_0=\tan(\vartheta/2)$, and this mass is $\vartheta/\pi$.

(ii) Let $\psi(z)=\sqrt{(z-a)(z-b)}$ be the holomorphic branch on $\C\setminus[a,b]$ equivalent to $z$ at infinity. It is real on the two half-lines, and equals $\ii s(x)$ on the upper bank of $]a,b[$. We set $\Psi_{a,b}=\Im\psi$ on $\overline{\Hp}$, extended by $\Psi_{a,b}(\bar z)=\Psi_{a,b}(z)$. By the reflection principle, applied to $\psi$, which is purely imaginary on $]a,b[$, the function $z\mapsto-\overline{\psi(\bar z)}$ extends $\psi|_{\Hp}$ holomorphically across $]a,b[$, and its imaginary part is $\Psi_{a,b}$. Hence $\Psi_{a,b}$ is harmonic on $\Omega_{a,b}$. Finally $\psi(z)-z$ is bounded on $\Hp$.
\end{proof}

\section{Solving the system: proof of Theorem \ref{IVA:th:res}}
Let $\theta$ be an $M$-admissible datum on $W=W_L$.
\subsection{Bounds on the kernels}
The bounds on a pair of gaps and the contraction estimate below use only the uniform conditions in Definition~\ref{IVA:def:adm}. We shall also use them in Part~\partref{IV-N} for a family indexed by $\Z$ satisfying these conditions on every window, with the same $M$. In that case all sums in the definitions of $L_0$ and $\cB$ run over the full family.
\begin{lemme}\label{IVA:lem:noyau}
Let $i\ne k$ in $W$, $x\in N_i$ and $y\in G_k$. Then $A_i(y)\ge\operatorname{dist}(y,G_i)\ge1/M$ and $|y-x|\ge7/(8M)$. If $|i-k|\ge4M$, then $\operatorname{dist}(y,G_i)\ge2|i-k|$ and $|y-x|\ge|i-k|$. Consequently, for every $a\ge0$,
\[
 0<\kappa_{ik}(x,y)\le8M^4\bk{i-k}^{-2},\qquad|\partial_x^a\kappa_{ik}(x,y)|\le a!\,(2M)^a\,\kappa_{ik}(x,y).
\]
Moreover $\int_{G_k}s_k=\pi\vr_k/2\le\pi M^2/2$.
\end{lemme}
\begin{proof}
We have $A_i(y)^2=|y-a_i||y-b_i|\ge\operatorname{dist}(y,G_i)^2$, and the separation gives the first two bounds, with $\delta=1/(8M)$. If $|i-k|\ge4M$, then $|t_k-t_i|\ge\pi|i-k|-2M$, hence $\operatorname{dist}(y,G_i)\ge\pi|i-k|-4M\ge2|i-k|$. In that case $\kappa_{ik}\le(2\pi|i-k|^2)^{-1}$. Otherwise $\kappa_{ik}\le8M^2/(7\pi)$ and $\bk{i-k}\le1+4M$. In both cases we obtain $8M^4\bk{i-k}^{-2}$. Finally $|\partial_x^a|y-x|^{-1}|=a!\,|y-x|^{-a-1}$.
\end{proof}

\subsection{The transition between gaps}
Let $\mathcal X$ consist of bounded families $v_i\in L^\infty(G_i)$, with the supremum norm. Let $J$ be multiplication by $s_k$ on each $G_k$, and
\[
 (L_0v)_i(x)=\sum_{k\ne i}\int_{G_k}\kappa_{ik}(x,y)\,v_k(y)\,dy,\qquad x\in N_i .
\]
Then $\cB=L_0J$. We set $T=JL_0$, restricted to the gaps. Thus, for $x\in G_i$,
\[
 (Tv)_i(x)=\sum_{k\ne i}\int_{G_k}\frac{s_i(x)}{\pi A_i(y)|y-x|}\,v_k(y)\,dy .
\]
By Lemma~\ref{IVA:lem:fente}(i), this is the integral of $v$ against the harmonic measure of $\Omega_{a_i,b_i}$ seen from $x$, restricted to the other gaps.
\begin{lemme}\label{IVA:lem:T}
For a finite or complete family the operator $T$ is positive on $\mathcal X$ and $\|T\|\le\rho=1-1/(6M)$. On a finite window it satisfies the hypotheses of Lemma~\ref{IVA:lem:trans} with this $\rho$ and $K=25M^2$. Consequently $R=(I-T)^{-1}$ has blocks bounded by $P\bk{i-k}^{-2}$ on that window.
\end{lemme}
\begin{proof}
The kernel is positive and its diagonal blocks vanish. If $r_i=0$, then $s_i=0$ and $(Tv)_i=0$. Suppose $r_i>0$ and take $x\in{]a_i,b_i[}$. The kernel in \eqref{IVA:eq:poisson} has total mass one. Thus $(T\mathbf 1)(x)$ is one minus the mass assigned to the bands. To obtain a strict contraction it suffices to find a uniform lower bound for the mass of just one band.

Suppose the endpoint nearest $x$ is $b_i$, at distance $d\le r_i$. The other case follows by reflection. The band immediately to the right of $b_i$ has length at least $1/M$. For $y=b_i+v$ with $0<v\le d$ we have $s_i(x)^2=(2r_i-d)d\ge r_id$ and $A_i(y)^2=(2r_i+v)v\le3r_iv$. Hence
\[
 \frac{s_i(x)}{\pi A_i(y)(y-x)}\ge\frac1{\pi\sqrt3}\cdot\frac{\sqrt{d/v}}{d+v}\ge\frac1{2\pi\sqrt3}\cdot\frac1{\sqrt{dv}}.
\]
Integrating over $0<v<\min(d,1/M)$, the mass of this band is at least $\frac1{\pi\sqrt3}\sqrt{\min(d,1/M)/d}\ge\frac1{\pi\sqrt3\,M}\ge\frac1{6M}$, since $d\le M$. This proves the contraction bound. For the block estimate on a finite window, if $|i-k|\ge4M$, Lemma~\ref{IVA:lem:noyau} gives
\[
 (T\mathbf 1_{G_k})(x)\le M\cdot2M/(2\pi|i-k|^2)\le25M^2\bk{i-k}^{-2}.
\]
Otherwise $(T\mathbf 1_{G_k})(x)\le1\le(1+4M)^2\bk{i-k}^{-2}\le25M^2\bk{i-k}^{-2}$. In \eqref{IVA:eq:trans}, all factors are polynomial in $M$ and $\log(2L)$.
\end{proof}

\subsection{Bounded solutions on finite and complete families}\label{IVA:sec:bounded}
For either index set, $R=(I-T)^{-1}$ has norm at most $6M$. The kernel bounds of Lemma~\ref{IVA:lem:noyau} give absolute convergence in $L_0$ even for the complete family. If $F$ is bounded on the $N_i$, put $u=RJF$ and $V=F+L_0u$. Then $JV=JF+Tu=u$, so $V=F+\cB V$. Conversely every bounded solution satisfies $(I-T)JV=JF$, which determines $JV$ and hence $V$ uniquely. For smooth $F$, the same summable bound permits differentiation to every order. Since $\|u\|\le6M^2\|F\|_\infty$, $|G_k|\le2M$ and $\sum_{k\ne i}\bk{i-k}^{-2}<3$, we get
\[
 |\partial_x^a(V_i-F_i)(x)|\le a!(2M)^a\,288M^7\|F\|_\infty,\qquad x\in N_i .
\]

\subsection{Proof of Theorem \ref{IVA:th:res}(i)}
On a finite window we can sharpen this estimate by retaining the individual blocks of $R$ in $V=F+L_0RJF$.

\emph{Bound.} For $y\in G_a$, by Lemma~\ref{IVA:lem:T} and \eqref{IVA:eq:poids},
\[
 |(RJF)_a(y)|\le\sum_{k}P\bk{a-k}^{-2}\,M\,w_k\,\nw Fw\le P\,w_a\,\nw Fw .
\]
For $x\in N_i$, Lemma~\ref{IVA:lem:noyau} then gives
\[
 |(L_0RJF)_i(x)|\le\sum_{a\ne i}2M\cdot8M^4\bk{i-a}^{-2}\,P\,w_a\,\nw Fw\le P\,w_i\,\nw Fw .
\]
Hence $\nw Vw\le P\nw Fw$, on the $N_i$. For the derivatives, we differentiate the right-hand side. This gives
\[
 \partial_x^aV_i(x)=\partial_x^aF_i(x)+\sum_{k\ne i}\int_{G_k}\partial_x^a\kappa_{ik}(x,y)\,s_k(y)V_k(y)\,dy ,
\]
and Lemma~\ref{IVA:lem:noyau} bounds the sum by $a!(2M)^a\cdot8M^4\cdot\frac\pi2M^2\sum_k\bk{i-k}^{-2}w_k\nw Vw\le P\,w_i\nw Fw$.\hfill$\square$

\subsection{The right-hand side $D^0$}
\begin{lemme}\label{IVA:lem:D0}
Let $i\ne j$, $x\in N_i$ and $a\ge0$. Then
\[
 |\partial_x^aD^0_i(x)|\le C_aM^{a+2}\bk{i-j}^{-1},\qquad|\partial_x^a\big(D^0_i(x)-\alpha_i\big)|\le C_aM^{a+3}\bk{i-j}^{-2}.
\]
\end{lemme}
\begin{proof}
Let $\Delta=\operatorname{dist}(G_i,G_j)\ge1/M$. In \eqref{IVA:eq:D0}, $y$ lies on the side of $G_j$ opposite to $G_i$, at distance at least $h$ from $G_j$. Hence $A_i(y)\ge\Delta+h$ and $|y-x|\ge\Delta+h-\delta\ge\frac78(\Delta+h)$. The integrand and its derivatives in $x$ are bounded by $a!(8/7)^{a+1}(\Delta+h)^{-2-a}$, so that $|\partial_x^aD^0_i|\le C_a\Delta^{-1-a}$. If $|i-j|\ge4M$, then $\Delta\ge2|i-j|\ge\bk{i-j}$. Otherwise $\Delta^{-1}\le M\le5M^2\bk{i-j}^{-1}$. This gives the first bound, and the second for $a\ge1$ since $\Delta^{-1-a}\le M^{a-1}\Delta^{-2}$.

It remains to treat $a=0$ in the second. If $|i-j|<8M$, we bound $|D^0_i|+|\alpha_i|\le2M+1$ and $\bk{i-j}\le1+8M$. Let $|i-j|\ge8M$ and $D_h=\pi|i-j|+h$. A direct computation gives $\alpha_i=\frac{\sigma_i}\pi\int_0^\pi\!\int_0^\infty D_h^{-2}\,dh\,d\vartheta$. On the other hand $|y-t_i|=D_h+e$ with $|e|\le3M$, so that $|A_i(y)-D_h|\le4M$ and $||y-x|-D_h|\le5M$, while $D_h\ge25M$. Then $A_i(y)$ and $|y-x|$ lie between $\frac45D_h$ and $\frac65D_h$, and
\[
 \Big|\frac1{A_i(y)|y-x|}-\frac1{D_h^2}\Big|=\frac{|D_h(D_h-A_i)+A_i(D_h-|y-x|)|}{A_i\,|y-x|\,D_h^2}\le\frac{16M}{D_h^3}.
\]
Since $\int_0^\infty D_h^{-3}dh=(2\pi^2|i-j|^2)^{-1}$, we obtain $|D^0_i-\alpha_i|\le M|i-j|^{-2}\le4M\bk{i-j}^{-2}$.
\end{proof}

\subsection{Proof of Theorem \ref{IVA:th:res}(ii)}
For $U$, apply (i) with $F=1$ and $w=1$. Moreover $U=1+L_0RJ\mathbf 1\ge1$ on the $N_i$, by positivity. For $S$, apply (i) with $F=D^0$ and $w_i=\bk{i-j}^{-1}$, thanks to Lemma~\ref{IVA:lem:D0}. For $E=S-\alpha U$, a computation on $N_i$ gives
\begin{equation}\label{IVA:eq:E}
 E_i=F^E_i+(\cB E)_i,\qquad F^E_i(x)=D^0_i(x)-\alpha_i+\sum_{k\ne i}(\alpha_k-\alpha_i)\int_{G_k}\kappa_{ik}(x,y)\,s_k(y)\,U_k(y)\,dy .
\end{equation}
Indeed $S_i-\alpha_iU_i=D^0_i-\alpha_i+\sum_k\int\kappa_{ik}s_k(S_k-\alpha_iU_k)$, and $S_k-\alpha_iU_k=E_k+(\alpha_k-\alpha_i)U_k$. By Lemmas \ref{IVA:lem:D0}, \ref{IVA:lem:noyau} and \ref{IVA:lem:conv}(iii), and the bound on $U$, we have $\nw{\partial_x^aF^E}w\le P$ for the weight $w_i=\bk{i-j}^{-2}$. Apply (i).\hfill$\square$
\section{Derivatives in common parameters: proof of Theorem \ref{IVA:th:der}}
\subsection{The even average}
The weight $s_k(y)\,dy$ depends on $r_k$ through a square root. The following lemma shows that integrals against this weight are nonetheless regular in $\vr_k=r_k^2$, up to $\vr_k=0$.
\begin{lemme}\label{IVA:lem:paire}
Let $I$ be a compact interval, $n\ge0$ and $\varphi\in C^{2n}(I)$. For real $t$ and $\vr\ge0$ such that $[t-r,t+r]\subset I$, where $r=\sqrt\vr$, set
\[
 \Psi_\varphi(t,\vr)=\int_{t-r}^{t+r}\varphi(y)\sqrt{\vr-(y-t)^2}\,dy,\quad
 \Psi^\flat_\varphi(t,\vr)=\frac{\Psi_\varphi(t,\vr)}\vr,\quad
 \Psi^\sharp_\varphi(t,\vr)=\int_0^\pi\varphi(t+r\cos\vartheta)\,d\vartheta ,
\]
with $\Psi^\flat_\varphi(t,0)=\frac\pi2\varphi(t)$. These three functions are of class $C^n$ in $(t,\vr)$, one-sided derivatives at $\vr=0$ included, and for $a+b\le n$,
\[
 |\partial_t^a\partial_\vr^b\Psi^\flat_\varphi|+|\partial_t^a\partial_\vr^b\Psi^\sharp_\varphi|\le4\,\|\varphi^{(a+2b)}\|_\infty,\qquad
 |\partial_t^a\partial_\vr^b\Psi_\varphi|\le4(1+b)(1+\vr)\max_{c\le b}\|\varphi^{(a+2c)}\|_\infty .
\]
\end{lemme}
\begin{proof}
Set $e_\varphi(t,w)=\frac12(\varphi(t+w)+\varphi(t-w))$. By the change of variables $y=t+rv$, then by parity,
\[
 \Psi^\flat_\varphi(t,\vr)=\int_{-1}^1\sqrt{1-v^2}\;e_\varphi(t,rv)\,dv,\qquad
 \Psi^\sharp_\varphi(t,\vr)=\int_{-1}^1e_\varphi(t,rv)\,\frac{dv}{\sqrt{1-v^2}} .
\]
For a continuous function $\psi$, let $\mathsf A_\psi(t,w)=\int_0^1e_\psi(t,\sigma w)\,d\sigma$. If $\varphi\in C^2$, then $\partial_we_\varphi(t,w)=\frac12(\varphi'(t+w)-\varphi'(t-w))=w\,\mathsf A_{\varphi''}(t,w)$. Hence, for $r>0$,
\[
 \partial_\vr\big[e_\varphi(t,rv)\big]=\frac v{2r}\,\partial_we_\varphi(t,rv)=\frac{v^2}2\,\mathsf A_{\varphi''}(t,rv),\qquad
 \partial_\vr\big[\mathsf A_\psi(t,rv)\big]=\int_0^1\frac{\sigma^2v^2}2\,\mathsf A_{\psi''}(t,\sigma rv)\,d\sigma .
\]
By induction on $b$, $\partial_\vr^b[e_\varphi(t,rv)]$ is $v^{2b}$ times the integral of $\varphi^{(2b)}(t+\cdot)$ against a positive measure of mass at most $2^{-b}$, supported in $[-r|v|,r|v|]$, image under $w\mapsto rw$ of a fixed measure. This expression is continuous in $(t,r)$ up to $r=0$, and the derivatives in $t$ fall on $\varphi$. The functions $\Psi^\flat$ and $\Psi^\sharp$ are therefore $C^n$ for $\vr>0$, with derivatives that extend continuously to $\vr=0$. By the mean value theorem, they are then $C^n$ on the closed half-plane. The masses $\int_{-1}^1\sqrt{1-v^2}\,dv=\pi/2$ and $\int_{-1}^1dv/\sqrt{1-v^2}=\pi$ give the first bound. The second follows from $\Psi=\vr\Psi^\flat$ and the Leibniz formula.
\end{proof}
A function of class $C^n$ on a closed half-space extends to a $C^n$ function on the whole space, with norms multiplied by a constant depending only on $n$ (Hestenes reflection extension). The chain rule therefore applies to curves $s\mapsto(t(s),\vr(s))$ of class $C^n$ with values in the closed half-plane. We use it without further comment.

\subsection{Local setting}\label{IVA:sec:local}
Let $\theta(s)$ be a datum with common parameters on $O$. Fix $s_0\in O$ and, for $i\in W$, the fixed neighborhood $\tilde N_i=\{x:\operatorname{dist}(x,G_i(s_0))\le2\delta\}$. By \eqref{IVA:eq:param}, for $s$ in a ball of $O$ centered at $s_0$, $|t_i(s)-t_i(s_0)|\le pM|s-s_0|$ and $|r_i(s)-r_i(s_0)|\le(pM|s-s_0|)^{1/2}$, since $|\sqrt u-\sqrt v|\le\sqrt{|u-v|}$. There is therefore a ball $\mathsf B\subset O$ centered at $s_0$ such that for $s\in\mathsf B$ and every $i$, $G_i(s)$ lies in the $\delta/2$-neighborhood of $G_i(s_0)$. Then, for $s\in\mathsf B$,
\[
 N_i(\theta(s))\subset\tilde N_i,\qquad\operatorname{dist}\big(\tilde N_i,G_k(s)\big)\ge\frac1M-\frac{5\delta}2\ge\frac1{2M}\quad(k\ne i).
\]
For $a\ge0$ and a weight $w$, we write $\nw V{a,w}=\max_{c\le a}\sup_i\sup_{\tilde N_i}|\partial_x^cV_i|/w_i$, for $V=(V_i)$ with $V_i\in C^a(\tilde N_i)$, and $X^\infty$ for the space of $V$ for which all these norms are finite. A family $s\mapsto V(s)\in X^\infty$, $s\in\mathsf B$, is said to be \emph{of class $\mathcal C^N$ with weight $w$} if, for every $a$, it is $N$ times continuously differentiable for the norm $\nw\cdot{a,w}$, with $\nw{\partial_s^\gamma V(s)}{a,w}\le P$ for $|\gamma|\le N$. Here $P$ may depend on $a$.

Let $w',w$ be two weights and $c=(c_{ik})_{i\ne k}$ coefficients such that
\begin{equation}\label{IVA:eq:cik}
 \sum_{k\ne i}|c_{ik}|\,\bk{i-k}^{-2}\,w'_k\le C_0'\,w_i\qquad(i\in W).
\end{equation}
For $s\in\mathsf B$ and $V\in X^\infty$, we set, for $x\in\tilde N_i$,
\begin{equation}\label{IVA:eq:Kc}
 (\cK^c_sV)_i(x)=\sum_{k\ne i}c_{ik}\int_{G_k(s)}\kappa_{ik}(s;x,y)\,s_k(s;y)\,V_k(y)\,dy .
\end{equation}
For $c\equiv1$ and $w'=w$ admissible, this is the operator $\cB$ of the datum $\theta(s)$, restricted to the fixed neighborhoods. We denote it by $\cK_s$.

\begin{lemme}\label{IVA:lem:noyaud}
Let $i\ne k$, $x\in\tilde N_i$ and $y$ at distance at most $\delta/2$ from $G_k(s_0)$. The function $(x,y,t_i,\vr_i)\mapsto\kappa_{ik}=\big(\pi\sqrt{(y-t_i)^2-\vr_i}\,|y-x|\big)^{-1}$ is $C^\infty$ on the domain described by the data $\theta(s)$, $s\in\mathsf B$, up to $\vr_i=0$, and each of its partial derivatives of total order $m$ is bounded by $C_mM^{C_m}\bk{i-k}^{-2}$.
\end{lemme}
\begin{proof}
Set $q=(y-t_i)^2-\vr_i$ and $\mathsf d=\operatorname{dist}(y,G_i(s))\ge1/(2M)$, so that $q\ge\mathsf d^2$ and $|y-t_i|\le\mathsf d+M$. By induction, every derivative of $q^{-1/2}$ in $(y,t_i,\vr_i)$ is a combination, with bounded coefficients, of terms $q^{-1/2-m_1}(y-t_i)^{e}$ with $2m_1-e$ at least equal to the number of differentiations. Such a term is bounded by $\mathsf d^{-1-(2m_1-e)}(1+M/\mathsf d)^e\le C M^{C}\mathsf d^{-1}$. The derivatives of $|y-x|^{-1}$ are bounded likewise by $CM^C|y-x|^{-1}$. We conclude as in Lemma~\ref{IVA:lem:noyau}.
\end{proof}

We next let the data vary inside the integral operator. The key distinction is between derivatives falling on the kernel and derivatives falling on the unknown family.\par\nopagebreak[3]
\begin{lemme}[action on regular families]\label{IVA:lem:action}
Under \eqref{IVA:eq:cik}, let $N\le n$ and $s\mapsto V(s)$ a family of class $\mathcal C^N$ with weight $w'$. Then $s\mapsto\cK^c_sV(s)$ is of class $\mathcal C^N$ with weight $w$. More precisely, for $|\gamma|\le N$ and every $a$,
\begin{equation}\label{IVA:eq:action}
 \nw{\partial_s^\gamma\big(\cK^c_sV(s)\big)}{a,w}\le P\sum_{\gamma'\le\gamma}\nw{\partial_s^{\gamma'}V(s)}{2|\gamma-\gamma'|,w'} .
\end{equation}
In particular, in the term $\gamma'=\gamma$, only the norm $\nw{\partial_s^\gamma V}{0,w'}$ enters: $\partial_s^\gamma(\cK^c_sV(s))=\cK^c_s\partial_s^\gamma V(s)+{}$terms in which $V$ is differentiated strictly fewer than $|\gamma|$ times.
\end{lemme}
\begin{proof}
\emergencystretch=4em The term $(i,k)$ of \eqref{IVA:eq:Kc} reads $c_{ik}\Psi_\varphi(t_k(s),\vr_k(s))$, with
\[
 \varphi(y)=\kappa_{ik}(t_i(s),\vr_i(s);x,y)\,V_k(s)(y).
\]
It depends on $s$ only through the four parameters $t_i,\vr_i,t_k,\vr_k$ and through $V_k(s)$, linearly in the latter. By Lemmas \ref{IVA:lem:paire} and \ref{IVA:lem:noyaud}, the function
\[
 (x,t_i,\vr_i,t_k,\vr_k,\phi)\longmapsto\int_{G_k}\kappa_{ik}(t_i,\vr_i;x,y)\,\sqrt{\vr_k-(y-t_k)^2}\;\phi(y)\,dy
\]
is linear in $\phi$ and of class $C^n$ in the other variables. A derivative of order $b_1$ in $(t_k,\vr_k)$, and of arbitrary orders in $(x,t_i,\vr_i)$, is bounded by $CM^C\bk{i-k}^{-2}\max_{c\le2b_1}\sup|\phi^{(c)}|$. We compose with $s\mapsto(\theta(s),V_k(s))$. By \eqref{IVA:eq:param}, the Faà di Bruno formula gives, for each term $(i,k)$, a sum of a number of terms depending only on $n$ and $p$, each bounded by $CM^C|c_{ik}|\bk{i-k}^{-2}w'_k\,\nw{\partial_s^{\gamma'}V}{2|\gamma-\gamma'|,w'}$. The sum over $k$ is handled by \eqref{IVA:eq:cik}. Continuity of the derivatives follows from the same formulas.
\end{proof}
The number of parameters involved in each term $(i,k)$ is four, whatever $L$. This is why \eqref{IVA:eq:action} contains no power of $L$.

\subsection{Differentiating the solution}

In the equation for the highest derivative, the operator acting on that derivative is the original one. We can therefore use the same inverse at each order.\par\nopagebreak[3]
\begin{proposition}\label{IVA:prop:der}
Let $w$ be an admissible weight and $s\mapsto F(s)$ a family of class $\mathcal C^n$ with weight $w$ on $\mathsf B$. For $s\in\mathsf B$, let $V(s)$ be the solution of $V=F(s)+\cK_sV$, extended to the $\tilde N_i$ by the right-hand side. Then $s\mapsto V(s)$ is of class $\mathcal C^n$ with weight $w$.
\end{proposition}
\begin{proof}
Theorem~\ref{IVA:th:res}(i), whose proof holds on the $\tilde N_i$ with the distances above, gives $\nw{V(s)}{a,w}\le P$ for every $a$, and the bound $\nw{(I-\cK_s)^{-1}Y}{0,w}\le P\nw Y{0,w}$, uniformly in $s\in\mathsf B$.

\emph{Differences.} For $s,s+\eta\in\mathsf B$, subtracting the two equations,
\begin{equation}\label{IVA:eq:diff}
 \big(I-\cK_{s+\eta}\big)\big(V(s+\eta)-V(s)\big)=F(s+\eta)-F(s)+\big(\cK_{s+\eta}-\cK_s\big)V(s).
\end{equation}
Lemma~\ref{IVA:lem:action}, applied to the \emph{constant} family $s'\mapsto V(s)$, shows that $s'\mapsto\cK_{s'}V(s)$ is of class $\mathcal C^n$. Write $\cK'_s[\eta]\,V(s)$ for its differential at $s'=s$ in the direction $\eta$. We have $\nw{\cK'_s[\eta]V}{a,w}\le P|\eta|\nw V{2,w}$, and
\[
 \big(\cK_{s+\eta}-\cK_s\big)V(s)=\cK'_s[\eta]V(s)+o(|\eta|)\quad\text{for }\nw\cdot{0,w}.
\]
The right-hand side of \eqref{IVA:eq:diff} is therefore $Y[\eta]+o(|\eta|)$, with $Y[\eta]=F'(s)[\eta]+\cK'_s[\eta]V(s)$, and $V(s+\eta)-V(s)=O(|\eta|)$.

\emph{Differentiability.} Let $Z=(I-\cK_s)^{-1}Y[\eta]$. Since $Z=Y[\eta]+\cK_sZ$ and $Y[\eta]\in X^\infty$, we have $Z\in X^\infty$ with $\nw Z{2,w}\le P|\eta|$. The resolvent identity and Lemma~\ref{IVA:lem:action} applied to the constant family $Z$ give
\[
 \big[(I-\cK_{s+\eta})^{-1}-(I-\cK_s)^{-1}\big]Y[\eta]=(I-\cK_{s+\eta})^{-1}\big(\cK_{s+\eta}-\cK_s\big)Z=O(|\eta|^2).
\]
Hence $V(s+\eta)-V(s)=(I-\cK_s)^{-1}Y[\eta]+o(|\eta|)$ for $\nw\cdot{0,w}$. Thus $V$ is differentiable for this norm, and
\begin{equation}\label{IVA:eq:dV}
 \partial_{s_l}V=F_l+\cK_s\,\partial_{s_l}V,\qquad F_l=\partial_{s_l}F+\cK'_s[e_l]\,V .
\end{equation}
For the norms of order $a\ge1$, we write $V(s)=F(s)+\cK_sV(s)$ and
\[
 \cK_{s+\eta}V(s+\eta)-\cK_sV(s)=\cK_{s+\eta}\big(V(s+\eta)-V(s)\big)+\big(\cK_{s+\eta}-\cK_s\big)V(s).
\]
The operator $\cK_{s+\eta}$ is bounded from $\nw\cdot{0,w}$ to $\nw\cdot{a,w}$, uniformly, and $(\cK_{s+\eta}-\cK_s)G\to0$ in $\nw\cdot{a,w}$ for fixed continuous $G$, by dominated convergence. Hence $V$ is differentiable for all the norms $\nw\cdot{a,w}$, and \eqref{IVA:eq:dV} holds there. With $\nw{F_l}{a,w}\le P$, Theorem~\ref{IVA:th:res}(i) gives $\nw{\partial_{s_l}V}{a,w}\le P$.

\emph{Induction.} Assume that $V$ is of class $\mathcal C^N$ with weight $w$, with $1\le N<n$, and that for $|\gamma|\le N$,
\[
 \partial_s^\gamma V=F_\gamma+\cK_s\,\partial_s^\gamma V,\qquad F_\gamma=\partial_s^\gamma F+\big[\partial_s^\gamma(\cK_sV(s))-\cK_s\partial_s^\gamma V(s)\big].
\]
By Lemma~\ref{IVA:lem:action}, the bracket involves only derivatives of $V$ of order at most $N-1$. For $|\gamma|=N$, the family $F_\gamma$ is therefore of class $\mathcal C^1$ with weight $w$, again by Lemma~\ref{IVA:lem:action}, applied to the differentiated operators, which are of the same type. The previous argument, applied to the equation for $\partial_s^\gamma V$, shows that $\partial_s^\gamma V$ is of class $\mathcal C^1$, with derivatives bounded by $P$. Continuity of the derivatives of order $n$ follows from the equation they satisfy and the continuity of the right-hand sides.
\end{proof}

\subsection{The right-hand sides and the conclusion}
\begin{lemme}\label{IVA:lem:D0d}
The family $s\mapsto D^0(s)$ is of class $\mathcal C^n$ with weight $\bk{i-j}^{-1}$, and $s\mapsto D^0(s)-\alpha$ is of class $\mathcal C^n$ with weight $\bk{i-j}^{-2}$.
\end{lemme}
\begin{proof}
For $i\ne j$ and real $c$ on the side of $G_i$ where $G_j$ lies, at distance at least $1/(2M)$ from $\tilde N_i$, set
\[
 \Phi_i(c)=\int_0^\infty\frac{dh}{A_i(c+\sigma_ih)\,|c+\sigma_ih-x|} .
\]
By \eqref{IVA:eq:D0}, $D^0_i(x)=\frac{\sigma_i}\pi\Psi^\sharp_{\Phi_i}(t_j,\vr_j)$. As in Lemmas \ref{IVA:lem:noyaud} and \ref{IVA:lem:D0}, every derivative of the integrand in $(c,x,t_i,\vr_i)$ of total order $m\ge1$ is bounded by $C_mM^{C_m}(\Delta+h)^{-3}$, where $\Delta\ge1/(2M)$ is a lower bound for the distance between $c$ and $G_i$. After integration in $h$, these derivatives of $\Phi_i$ are bounded by $CM^C\bk{i-j}^{-2}$, and $\Phi_i$ itself by $CM^C\bk{i-j}^{-1}$. Lemma~\ref{IVA:lem:paire} and the chain rule give the result. Indeed, the derivatives of $D^0-\alpha$ of order at least one are those of $D^0$, and order zero is Lemma~\ref{IVA:lem:D0}.
\end{proof}

\begin{proof}[Proof of Theorem \ref{IVA:th:der}]
Fix $s_0$ and the local setting. For $U$, Proposition~\ref{IVA:prop:der} applies with $F=1$ and $w=1$. For $S$, with $F=D^0$ and $w_i=\bk{i-j}^{-1}$, by Lemma~\ref{IVA:lem:D0d}. For $E$, the right-hand side of \eqref{IVA:eq:E} is $F^E=(D^0-\alpha)+\cK^c_sU$ with $c_{ik}=\alpha_k-\alpha_i$. By Lemma~\ref{IVA:lem:conv}(iii), these coefficients satisfy \eqref{IVA:eq:cik} with $w'=1$, $w_i=\bk{i-j}^{-2}$ and $C_0'=C\log(2L)$. Since $U$ is of class $\mathcal C^n$ with weight $1$, Lemma~\ref{IVA:lem:action} shows that $F^E$ is of class $\mathcal C^n$ with weight $\bk{i-j}^{-2}$, and Proposition~\ref{IVA:prop:der} concludes. The bounds obtained on $\tilde N_i\supset N_i(\theta(s))$ do not depend on $s_0$.
\end{proof}

\section{Doubling the window: proof of Theorem \ref{IVA:th:fen}}
Let $\theta(s)$ be a datum with common parameters on $W_{2L}$ and $j\in W_L$. The kernels $\kappa_{ik}$ and the functions $D^0_i$ depend only on the gaps $i$, $k$ and $j$. They are therefore the same for both windows. Write $\cB^L$ for the operator \eqref{IVA:eq:B} of the window $W_L$. For $i\in W_L$, the equation for $U^{2L}$ reads
\[
 U^{2L}_i=1+(\cB^LU^{2L})_i+\varrho^U_i,\qquad\varrho^U_i(x)=\sum_{L<|k|\le2L}\int_{G_k}\kappa_{ik}(x,y)\,s_k(y)\,U^{2L}_k(y)\,dy .
\]
The difference $\Delta^U=(U^{2L}_i-U^L_i)_{i\in W_L}$ therefore satisfies $\Delta^U=\varrho^U+\cB^L\Delta^U$ on $W_L$. Likewise $\Delta^S=\varrho^S+\cB^L\Delta^S$, where $\varrho^S$ is defined as $\varrho^U$ with $S^{2L}_k$ in place of $U^{2L}_k$.

Set, for $i\in W_L$, $w^U_i=\sum_{L<|k|\le2L}\bk{i-k}^{-2}$ and $w^S_i=\sum_{L<|k|\le2L}\bk{i-k}^{-2}\bk{k-j}^{-1}$. By Lemma~\ref{IVA:lem:conv}(ii), these are admissible weights on $W_L$, with $C_0=24$. Theorem~\ref{IVA:th:der}, applied on $W_{2L}$, says that $U^{2L}$ and $S^{2L}$ are of class $\mathcal C^n$, with weights $1$ and $\bk{k-j}^{-1}$. The operator defining $\varrho^U$ and $\varrho^S$ is of type \eqref{IVA:eq:Kc}, from the indices $L<|k|\le2L$ to the indices $i\in W_L$. Lemma~\ref{IVA:lem:action} applies to it without change, since condition \eqref{IVA:eq:cik} is here the very definition of $w^U$ and $w^S$. Hence $\varrho^U$ and $\varrho^S$ are of class $\mathcal C^n$, with weights $w^U$ and $w^S$. Proposition~\ref{IVA:prop:der} on the window $W_L$ then gives the theorem.\hfill$\square$

\section{Harmonic interpretation: proof of Theorem \ref{IVA:th:harm}}
We write $\Omega_i=\Omega_{a_i,b_i}$, $\mathcal P_i=\mathcal P_{a_i,b_i}$ and $\Psi_i=\Psi_{a_i,b_i}$ for the objects of Lemma~\ref{IVA:lem:fente} attached to an open gap. We write $\mathrm{PI}[f]$ for the Poisson integral, in $\Hp$, of a bounded continuous function $f$ on $\R$.

We give the argument for both $W=W_L$ and $W=\Z$ under the uniform assumptions of \S\ref{IVA:sec:bounded}. The bounded solutions $U,S$ used below exist in both cases by that section, since the estimate for $D^0_i$ in Lemma~\ref{IVA:lem:D0} involves only $G_i$ and $G_j$. The gaps form a locally finite family. In the complete system all integrals over their union converge absolutely by the kernel bounds or by finiteness of the slit harmonic measure.

\subsection{Uniqueness}
Let $d$ be continuous and bounded on $\C$, harmonic on $\Omega$ and zero on $E$. In either half-plane $d$ is the Poisson integral of its trace, so it is symmetric. For each open gap the uniqueness assertion of Lemma~\ref{IVA:lem:fente}(i) gives $d=\mathcal P_i[d|_{\R\setminus]a_i,b_i[}]$ on $\Omega_i$. Since $d$ vanishes on the bands, its restrictions $u_i=d|_{G_i}$ satisfy $u=Tu$. The contraction forces $u=0$, and the Poisson representation gives $d=0$ everywhere. This proves uniqueness in both assertions, since the difference in (i) is bounded as well.

\subsection{Existence and identification of $g$}
Let $g_0$ be the function on $\R$ equal to $s_iU_i$ on each gap and to zero on $E$. It is bounded and continuous, since $U$ is bounded, $r_i\le M$ and $s_i$ vanishes at both endpoints. We set $g=\Im z+\mathrm{PI}[g_0]$ on $\Hp$, $g=g_0$ on $\R$, and $g(\bar z)=g(z)$. This function is continuous on $\C$, harmonic off $\R$, and $g-|\Im z|$ is bounded. It remains to see that it is harmonic near each open gap $]a_i,b_i[$.

Fix $i$ with $r_i>0$ and set $g_i=\Psi_i+\mathcal P_i[g_0|_{\R\setminus]a_i,b_i[}]$. This is a function harmonic on $\Omega_i$, symmetric, continuous on $\C$, equal to $g_0$ on $\R\setminus{]a_i,b_i[}$. For $x\in{]a_i,b_i[}$, by \eqref{IVA:eq:poisson} and the system \eqref{IVA:eq:sys},
\[
 g_i(x)=s_i(x)+\sum_{k\ne i}\int_{G_k}\frac{s_i(x)}{\pi A_i(y)|y-x|}\,s_k(y)U_k(y)\,dy=s_i(x)\big(1+(\cB U)_i(x)\big)=s_i(x)U_i(x)=g_0(x).
\]
Hence $g_i=g_0$ on $\R$. In $\Hp$, the difference $g_i-g$ is harmonic and bounded, since $\Psi_i-\Im z$ is bounded. It is continuous on $\overline\Hp$ and vanishes on $\R$. It therefore vanishes. By symmetry, $g=g_i$ on $\Omega_i$, and $g$ is harmonic near $]a_i,b_i[$. This proves (i).

\subsection{Existence and identification of $\mathsf h$}
Assume $r_j>0$. Let $h_0$ be the function on $\R$ equal to $H^0$ on $E$ and to $H^0+s_iS_i$ on each gap. It is continuous and bounded. We set $\mathsf h=\mathrm{PI}[h_0]$ on $\Hp$, $\mathsf h=h_0$ on $\R$, and $\mathsf h(\bar z)=\mathsf h(z)$.
\begin{lemme}\label{IVA:lem:H0}
Let $i\in W$ with $r_i>0$, $x\in{]a_i,b_i[}$, and $c_i$ the constant value of $H^0$ on $G_i$ if $i\ne j$. Then
\[
 \int_{\R\setminus]a_i,b_i[}\frac{s_i(x)}{\pi A_i(y)|y-x|}\,H^0(y)\,dy=
 \begin{cases}c_i+s_i(x)\,D^0_i(x)&\text{if }i\ne j,\\ H^0(x)&\text{if }i=j.\end{cases}
\]
\end{lemme}
\begin{proof}
If $i=j$, $H^0$ equals $\pi$ on $[b_j,+\infty[$ and $0$ on $]-\infty,a_j]$, and the last assertion of Lemma~\ref{IVA:lem:fente}(i) gives $\arccos((t_j-x)/r_j)=H^0(x)$. Let $i<j$, so that $c_i=0$ and $\sigma_i=1$. For every real $y$, $H^0(y)=\int_0^\pi\mathbf 1\{y\ge t_j+r_j\cos\vartheta\}\,d\vartheta$. By Fubini, the integral equals
\[
 s_i(x)\int_0^\pi\!\!\int_0^\infty\frac{dh\,d\vartheta}{\pi A_i(y)|y-x|},\qquad y=t_j+r_j\cos\vartheta+h,
\]
that is $s_i(x)D^0_i(x)$. If $i>j$, then $c_i=\pi$, the mass of the kernel is one, and $H^0(y)-\pi=-\int_0^\pi\mathbf 1\{y<t_j+r_j\cos\vartheta\}\,d\vartheta$. The same computation, with $y=t_j+r_j\cos\vartheta-h$ and $\sigma_i=-1$, gives $\pi+s_i(x)D^0_i(x)$.
\end{proof}
Fix $i$ with $r_i>0$ and set $\mathsf h_i=\mathcal P_i[h_0|_{\R\setminus]a_i,b_i[}]$. Outside $]a_i,b_i[$, $h_0=H^0+\sum_{k\ne i}\mathbf 1_{G_k}s_kS_k$. For $x\in{]a_i,b_i[}$, Lemma~\ref{IVA:lem:H0} and \eqref{IVA:eq:sys} give, if $i\ne j$,
\[
 \mathsf h_i(x)=c_i+s_i(x)\big(D^0_i(x)+(\cB S)_i(x)\big)=c_i+s_i(x)S_i(x)=h_0(x),
\]
and if $i=j$, $\mathsf h_j(x)=H^0(x)+s_j(x)(\cB S)_j(x)=H^0(x)+s_j(x)S_j(x)=h_0(x)$, since $D^0_j=0$. As for $g$, the difference $\mathsf h_i-\mathsf h$ is harmonic and bounded in $\Hp$, continuous on $\overline\Hp$ and zero on $\R$, hence zero. Thus $\mathsf h$ is harmonic near each open gap, hence on $\Omega$. On the bands, $\mathsf h=H^0$ equals $0$ to the left of $G_j$ and $\pi$ to the right. This proves (ii).\hfill$\square$

\section{Window coordinates: proof of Theorem \ref{IVA:th:coord}}
\subsection{Point (ii)}\label{IVA:sec:phase}
Let $\tau\in[0,\pi]$ be such that $d_j=t_j-r_j\cos\tau$. Then $s_j(d_j)=r_j\sin\tau$. The hypothesis gives $l_j/U_j(d_j)=\epsilon_jr_j\sin\tau$, hence
\[
 t_j-d_j+\ii\,\frac{l_j}{U_j(d_j)}=r_j\,e^{\ii\epsilon_j\tau},\qquad|Z^L_j|^2=\vr_jA^L_j .
\]
Moreover $\frac2\pi\int_{G_j}g=\frac2\pi\int_{G_j}s_jU_j=\frac2\pi\vr_j\int_{-1}^1\sqrt{1-v^2}\,U_j(t_j+r_jv)\,dv=\vr_jA^L_j$. For the phase, Theorem~\ref{IVA:th:harm}(ii) gives $\mathsf h(a_k)=H^0(a_k)$ for every $k$, and
\[
 \mathsf h(d_j)-\mathsf h(a_j)=\tau+s_j(d_j)S_j(d_j),\qquad\mathsf h(d_k)-\mathsf h(a_k)=s_k(d_k)S_k(d_k)\quad(k\ne j),
\]
since $H^0$ is constant on $G_k$ for $k\ne j$. With $\epsilon_ks_k(d_k)=l_k/U_k(d_k)$ and $S_k=E_k+\alpha_kU_k$,
\[
 \sum_{k\in W_L}\epsilon_k\big(\mathsf h(d_k)-\mathsf h(a_k)\big)=\epsilon_j\tau+\sum_{k\in W_L}l_k\frac{S_k(d_k)}{U_k(d_k)}=\epsilon_j\tau+B^L_j+D^L_j .
\]
This is the argument of $Z^L_j$ in \eqref{IVA:eq:Z}. The calculation up to the middle expression in the preceding display is termwise. It applies to the complete family whenever the series of $l_kS_k(d_k)/U_k(d_k)$ converges absolutely.

\subsection{Point (i)}
All the functions below depend on $s$. We write $\partial$ for a derivative $\partial_s^\gamma$, $|\gamma|\le n$.

\emph{Bounds.} We have $A^L_j=\frac2\pi\Psi^\flat_{U_j}(t_j,\vr_j)$. By Theorem~\ref{IVA:th:der}, Lemma~\ref{IVA:lem:paire} and the chain rule, $|\partial A^L_j|\le P$. Since $U_j\ge1$, we have $A^L_j\ge1$, hence $|\partial\sqrt{A^L_j}|\le P$. Theorem~\ref{IVA:th:der} and $|\partial d_i|\le M$ give, by composition, $|\partial[U_i(d_i)]|\le P$ and $|\partial[E_i(d_i)]|\le P\bk{i-j}^{-2}$. With $U_i\ge1$ and $|\partial l_i|\le M$, we obtain
\[
 \Big|\partial\Big[l_i\frac{E_i(d_i)}{U_i(d_i)}\Big]\Big|\le\frac P{\bk{i-j}^2},\qquad|\partial B^L_j|\le3P .
\]
Finally $|t_j-d_j|\le M$ and $|\partial(t_j-d_j)|\le2M$. Hence $|\partial R^L_j|\le P$.

\emph{Differences.} Let $L\ge2+2|j|$. For $|k|>L$, we have $|k-j|\ge|k|/2$, hence $\bk{k-j}^{-1}\le2/L$ and $\sum_{|k|>L}\bk{k-j}^{-2}\le8/L$. By Theorem~\ref{IVA:th:fen}, $U^{2L}_j-U^L_j$ and its derivatives are bounded by $P/L$ on $N_j$. Hence $A^{2L}_j-A^L_j$, $\sqrt{A^{2L}_j}-\sqrt{A^L_j}$ and $1/U^{2L}_j(d_j)-1/U^L_j(d_j)$ are bounded, together with their derivatives, by $P/L$.

For $B$, let $Q_i=E_i/U_i=S_i/U_i-\alpha_i$. For $i\in W_L$,
\[
 Q^{2L}_i-Q^L_i=\frac{S^{2L}_i-S^L_i}{U^{2L}_i}-\frac{S^L_i\,(U^{2L}_i-U^L_i)}{U^L_iU^{2L}_i}.
\]
Write $\tau_i=\sum_{L<|k|\le2L}\bk{i-k}^{-2}\le2/(1+L-|i|)$. By Theorems~\ref{IVA:th:fen} and~\ref{IVA:th:der},
\[
 \big|\partial\big[(Q^{2L}_i-Q^L_i)(d_i)\big]\big|\le P\Big(\frac2L+\frac1{\bk{i-j}}\Big)\tau_i .
\]
We sum over $i\in W_L$, with $|\partial l_i|\le M$. On the one hand $\sum_{|i|\le L}\tau_i\le6(1+\log(2L))$. On the other hand, for $|i|\le3L/4$, we have $\tau_i\le8/L$ and $\sum_i\bk{i-j}^{-1}\le2(1+\log(2L))$. For $|i|>3L/4$, we have $\bk{i-j}^{-1}\le4/L$, since $|j|\le L/2$. The common indices therefore contribute $P/L$ to $B^{2L}_j-B^L_j$. The indices $L<|i|\le2L$ contribute at most $P\sum_{|i|>L}\bk{i-j}^{-2}\le P/L$. Hence $|\partial(B^{2L}_j-B^L_j)|\le P/L$, and then $|\partial(e^{\ii B^{2L}_j}-e^{\ii B^L_j})|\le P/L$.

The regular factor is a product of factors whose derivatives are bounded by $P$ and whose differences between the two windows are bounded, together with their derivatives, by $P/L$. Telescoping the product gives $|\partial(R^{2L}_j-R^L_j)|\le P/L$.\hfill$\square$

\section{From finite windows to random spectral data}
The deterministic estimates separate the large-window limit into two problems. We need moment bounds for the regular factor and cancellation in the harmonic sum $D^L_j=\sum_{|i|\le L}\alpha_il_i$.
\begin{itemize}
\item The moments of the constant $M$ and of the derivatives of the data $(t_i,\vr_i,d_i,l_i)$ in directions of the noise, uniformly in $i$, are obtained in Parts \partref{IV-D} to \partref{IV-H} and \partref{IV-M}. By Theorems \ref{IVA:th:der} to \ref{IVA:th:coord}, the regular factor then converges at rate $L^{-1+\varepsilon}$, together with its derivatives (Part \partref{IV-J}).
\item The convergence to zero of $D^{2L}_j-D^L_j$ and of its derivatives, by decorrelation of the $l_i$ and by the symmetry between the ranks $i$ and $-i$, is proved in Part \partref{IV-K}.
\item The identification of the limit $Z_j$ with the Birkhoff coordinate of regular potentials, and the computation of its asymptotic derivative, are the subject of Parts \partref{IV-N} to \partref{IV-Q}.
\end{itemize}
\endgroup

\begingroup
\providecommand{\ii}{}\renewcommand{\ii}{\mathrm i}
\providecommand{\E}{}\renewcommand{\E}{\mathbb E}
\providecommand{\R}{}\renewcommand{\R}{\mathbb R}
\providecommand{\C}{}\renewcommand{\C}{\mathbb C}
\providecommand{\Z}{}\renewcommand{\Z}{\mathbb Z}
\providecommand{\bX}{}\renewcommand{\bX}{\mathbf X}
\providecommand{\bW}{}\renewcommand{\bW}{\mathbf W}
\providecommand{\bk}{}\renewcommand{\bk}[1]{\langle#1\rangle}
\providecommand{\un}{}\renewcommand{\un}{\mathbf 1}
\providecommand{\tnorm}{}\renewcommand{\tnorm}[1]{|\!|\!|#1|\!|\!|}
\renewcommand{\Im}{\operatorname{Im}}
\renewcommand{\Re}{\operatorname{Re}}
\ivlevels
\debutpartie{IV-B}{The rough path lift of filtered white noise}{1}
\noindent Changing the energy origin translates the Fourier filter. Even when the original cutoff is symmetric, the translated one may give the primitive of the noise a large mean signed area. We isolate this deterministic term before taking the rough path limit. Its effect on the transfer will be a shift of the energy.

\section{Fourier filters and the area correction}\label{idx:area}
We keep the notation of Part \partref{II-A}: Gaussians $(g_n)_{n\in\Z}$ with law $\mu$, $e_n(x)=e^{2\pi\ii nx}$, formal noise $u=\sum g_ne_n$, kernels and integrals $I(k)$. For $\phi\in L^2(0,1)$, seen as a kernel of bidegree $(1,0)$, $I(\phi)=\sum_n\hat\phi(n)g_n$ with $\hat\phi(n)=\int\phi\,e_n$. This is the formal integral $\int\phi u$, and $\E[\overline{I(\phi)}I(\psi)]=\bk{\phi,\psi}=\int\bar\phi\psi$. A kernel of bidegree $(1,1)$ is written $k(x;y)$, the variable $x$ carrying the letter $u$ and $y$ the letter $\bar u$. We set $k^*(x;y)=\overline{k(y;x)}$. The constants $C$, $C_p$ are absolute, or depend only on the index written.

\subsection{Two-level paths}
\begin{definition}
A \emph{two-level path} is a pair $\bX=(X,A)$ of continuous functions on $\{0\le s\le t\le1\}$, with values in $\C$ and in $\R$, vanishing on the diagonal, such that for $s\le r\le t$
\begin{equation}\label{IVB:eq:chen}
 X_{st}=X_{sr}+X_{rt},\qquad A_{st}=A_{sr}+A_{rt}+\tfrac12\Im\big(\overline{X_{sr}}\,X_{rt}\big).
\end{equation}
For $\alpha\in(0,1)$, we set $\|X\|_\alpha=\sup_{s<t}|X_{st}|/|t-s|^\alpha$, $\|A\|_{2\alpha}=\sup_{s<t}|A_{st}|/|t-s|^{2\alpha}$, and
\[
 \tnorm{\bX}_\alpha=\|X\|_\alpha+\|A\|_{2\alpha}^{1/2},\qquad\rho_\alpha(\bX,\tilde\bX)=\|X-\tilde X\|_\alpha+\|A-\tilde A\|_{2\alpha}.
\]
\end{definition}
Identifying $\C$ with $\R^2$, the tensor $\mathbb X_{st}=\frac12X_{st}\otimes X_{st}+A_{st}\,(e_1\otimes e_2-e_2\otimes e_1)$ satisfies the usual Chen relation, and $(X,\mathbb X)$ is a weakly geometric rough path as soon as $\tnorm{\bX}_\alpha<\infty$ with $\alpha>1/3$. A two-level path is thus such a rough path in the plane, described by its increments and its Lévy area $A$. The norms compare, since $|\mathbb X_{st}|\le\frac12|X_{st}|^2+\sqrt2|A_{st}|$.

If $x:[0,1]\to\C$ is continuous and piecewise $C^1$, its \emph{canonical lift} is
\[
 X_{st}=x(t)-x(s),\qquad A_{st}=\tfrac12\Im\int_s^t\overline{X_{sr}}\,dx(r).
\]
It satisfies \eqref{IVB:eq:chen}. For $c\in\R$, the pair $(X,\,A_{st}-c\,(t-s))$ is still a two-level path, since the correction is additive over intervals.

\subsection{Regularized noises}
\textbf{Fourier filters.} A \emph{weight} is a function $w:\Z\to[0,1]$ with finite support. The filtered noise is the trigonometric polynomial $u_w=\sum_nw_ng_ne_n$. We write $(X_w,A_w)$ for the canonical lift of its primitive, and
\begin{equation}\label{IVB:eq:c}
 c(w)=\sum_{n\ne0}\frac{w_n^2}{4\pi n},\qquad\bX^0_w=\big(X_w,\ A_{w;st}-c(w)\,(t-s)\big).
\end{equation}
If $w$ is even, $c(w)=0$. If $w$ is supported in $[-N,N]$, then $|c(w)|\le\frac1{2\pi}(1+\log N)$. For the one-sided window $w=\un_{[1,N]}$, $c(w)$ is of order $\frac1{4\pi}\log N$.

\textbf{Steps.} For $n\ge0$, let $u_n=\sum_j(\xi_j/h)\un_{I_j}$ be the step potential of Part \partref{II-B}, with $h=2^{-n}$, $I_j=((j-1)h,jh]$ and $\xi_j=I(\un_{I_j})$. We write $\bX_n=(X_n,A_n)$ for the canonical lift of its primitive, which is piecewise affine.

\subsection{Statements}
We fix $\alpha=3/8$.
\begin{proposition}[mean area]\label{IVB:prop:moy}
For every weight $w$ and all $s\le t$, with $t'=t-s$,
\[
 \E A_{w;st}=c(w)\,t'+\mu_w(t'),\qquad\mu_w(t')=-\frac12\sum_{n\ne0}w_n^2\,\frac{\sin(2\pi nt')}{(2\pi n)^2},\qquad|\mu_w(t')|\le2\,t'^{\,19/20}.
\]
If $w$ and $\tilde w$ coincide on $[-m,m]$, $m\ge1$, then $|\mu_w-\mu_{\tilde w}|\le1/(4\pi^2m)$; if $w=1$ on $[-m,m]$, then $|\mu_w|\le1/(4\pi^2m)$. For the steps, $\E A_{n;st}=0$.
\end{proposition}
The term $c(w)\,t'$ is therefore the only part of the area that is not bounded uniformly in $w$. It is the one that \eqref{IVB:eq:c} subtracts.
\begin{theoreme}[uniform bounds]\label{IVB:th:unif}
For every $p<\infty$ there is $C_p$ such that, for every weight $w$ and every $n\ge0$,
\[
 \big\|\,\tnorm{\bX^0_w}_\alpha\big\|_{L^p(\mu)}\le C_p,\qquad\big\|\,\tnorm{\bX_n}_\alpha\big\|_{L^p(\mu)}\le C_p .
\]
\end{theoreme}

The uniform bounds leave open whether the two regularizations select the same area. We answer this by comparing their lifts on the probability space of the original noise.\par\nopagebreak[3]
\begin{theoreme}[limit]\label{IVB:th:lim}
There is a random two-level path $\bW=(W,A^W)$, with $\|\tnorm{\bW}_\alpha\|_{L^p}\le C_p$ for every $p<\infty$, such that:
\begin{resultitems}
\item[\textup{(i)}] for all $s\le t$, almost surely, $W_{st}=I(\un_{(s,t)})$ and $A^W_{st}=\frac1{4\ii}\big(I(\tau_{st})-I(\tau_{st}^*)\big)$, where $\tau_{st}(x;y)=\un_{s<y<x<t}$;
\item[\textup{(ii)}] for every $n$, $\big\|\rho_\alpha(\bX_n,\bW)\big\|_{L^p}\le C_p\,2^{-n/20}$;
\item[\textup{(iii)}] if two weights $w$ and $\tilde w$ coincide on $[-m,m]$, $m\ge1$, then $\big\|\rho_\alpha(\bX^0_w,\bX^0_{\tilde w})\big\|_{L^p}\le C_p\,m^{-1/20}$; if $w=1$ on $[-m,m]$, then $\big\|\rho_\alpha(\bX^0_w,\bW)\big\|_{L^p}\le C_p\,m^{-1/20}$.
\end{resultitems}
\end{theoreme}
Thus $W$ is the primitive of white noise, a complex Brownian motion, and $A^W$ its Lévy area. In other words, $\bW$ is the Stratonovich lift. In (iii), no symmetry is required of $w$ outside $[-m,m]$. For the window $[-m,M]$, $c(w)$ is about $\frac1{4\pi}\log(M/m)$. The corrected path converges as $m\to\infty$, whatever $M>m$, whereas the uncorrected area keeps the offset $c(w)\,(t-s)$.

\section{Two-level Kolmogorov criterion}
\begin{lemme}\label{IVB:lem:kolm}
Let $0<\alpha<\beta\le1/2$ and $q\ge2$ with $\beta-\alpha>1/q$. Let $\bX=(X,A)$ be a random two-level path and $A_0>0$ such that, for all $s<t$,
\begin{equation}\label{IVB:eq:hyp}
 \|X_{st}\|_{L^q}\le A_0\,|t-s|^\beta,\qquad\|A_{st}\|_{L^{q/2}}\le A_0^2\,|t-s|^{2\beta}.
\end{equation}
Then $\big\|\,\|X\|_\alpha\big\|_{L^q}\le CA_0$ and $\big\|\,\|A\|_{2\alpha}\big\|_{L^{q/2}}\le CA_0^2$, with $C=C(\alpha,\beta,q)$.

Let $\tilde\bX$ be a second path satisfying \eqref{IVB:eq:hyp}, and $\varepsilon>0$ such that, for all $s<t$,
\begin{equation}\label{IVB:eq:hypd}
 \|X_{st}-\tilde X_{st}\|_{L^q}\le\varepsilon A_0\,|t-s|^\beta,\qquad\|A_{st}-\tilde A_{st}\|_{L^{q/2}}\le\varepsilon A_0^2\,|t-s|^{2\beta}.
\end{equation}
Then $\big\|\,\|X-\tilde X\|_\alpha\big\|_{L^q}\le C\varepsilon A_0$ and $\big\|\,\|A-\tilde A\|_{2\alpha}\big\|_{L^{q/2}}\le C\varepsilon A_0^2$.
\end{lemme}
\begin{proof}
For $l\ge0$, let $K_l=\max|X_J|\,2^{l\alpha}$ and $\mathbb K_l=\max|A_J|\,2^{2l\alpha}$, the maxima running over the $2^l$ dyadic intervals $J$ of length $2^{-l}$. Bounding the maximum by the sum,
\[
 \E K_l^q\le2^l\,A_0^q\,2^{-lq(\beta-\alpha)},\qquad\E\,\mathbb K_l^{q/2}\le2^l\,A_0^q\,2^{-lq(\beta-\alpha)}.
\]
Hence $K=\sum_lK_l$ and $\mathbb K=\sum_l\mathbb K_l$ satisfy $\|K\|_{L^q}\le CA_0$ and $\|\mathbb K\|_{L^{q/2}}\le CA_0^2$, since $\beta-\alpha-1/q>0$.

Let $s<t$ be dyadic, and $l_0$ such that $2^{-l_0-1}\le t-s<2^{-l_0}$. The interval $[s,t]$ is the union of consecutive dyadic intervals $J_1,\dots,J_N$, of lengths at most $t-s$, with at most two intervals of each length $2^{-l}$, $l>l_0$. Hence
\[
 |X_{st}|\le\sum_i|X_{J_i}|\le2\sum_{l>l_0}K_l\,2^{-l\alpha}\le2K\,|t-s|^\alpha .
\]
Iterating \eqref{IVB:eq:chen}, we obtain $A_{st}=\sum_iA_{J_i}+\frac12\sum_{i<i'}\Im\big(\overline{X_{J_i}}X_{J_{i'}}\big)$, hence
\[
 |A_{st}|\le2\sum_{l>l_0}\mathbb K_l\,2^{-2l\alpha}+\tfrac12\Big(\sum_i|X_{J_i}|\Big)^2\le\big(2\mathbb K+2K^2\big)\,|t-s|^{2\alpha}.
\]
These bounds extend to all $s<t$ by continuity. We conclude by Hölder's inequality, since $\|K^2\|_{L^{q/2}}=\|K\|_{L^q}^2$.

For the differences, we form $\Delta K$ and $\Delta\mathbb K$ from $X-\tilde X$ and $A-\tilde A$ in the same way. Then $\|\Delta K\|_{L^q}\le C\varepsilon A_0$, $\|\Delta\mathbb K\|_{L^{q/2}}\le C\varepsilon A_0^2$, and $|X_{st}-\tilde X_{st}|\le2\Delta K|t-s|^\alpha$. The difference of the cross terms reads
\[
 \overline{X_J}X_{J'}-\overline{\tilde X_J}\tilde X_{J'}=\overline{(X_J-\tilde X_J)}\,X_{J'}+\overline{\tilde X_J}\,(X_{J'}-\tilde X_{J'}),
\]
whence $|A_{st}-\tilde A_{st}|\le\big(2\Delta\mathbb K+2\Delta K\,(K+\tilde K)\big)|t-s|^{2\alpha}$, and $\|\Delta K(K+\tilde K)\|_{L^{q/2}}\le\|\Delta K\|_{L^q}\|K+\tilde K\|_{L^q}\le C\varepsilon A_0^2$.
\end{proof}

\section{Increments}
\subsection{Regularizations}
The two families of regularized noises have the same structure. Call \emph{regularization} the datum of bounded piecewise continuous functions $\psi_1,\dots,\psi_J$ and of functions $a_1,\dots,a_J\in L^2(0,1)$ such that the operator
\[
 \Pi\phi=\sum_j\Big(\int\phi\,\psi_j\Big)\,a_j
\]
is a contraction of $L^2(0,1)$. The regularized noise is $u_\Pi=\sum_jI(a_j)\,\psi_j$, so that $\int\phi\,u_\Pi=I(\Pi\phi)$ for every bounded $\phi$. We write $\bar\Pi\phi=\overline{\Pi\bar\phi}$, and $(X,A)$ for the canonical lift of the primitive of $u_\Pi$.
\begin{itemize}
\item \emph{Fourier filter}: $\psi_n=e_n$ and $a_n=w_ne_{-n}$, for $n$ in the support of $w$. Then $I(a_n)=w_ng_n$ and $\widehat{\Pi\phi}(n)=w_n\hat\phi(n)$. This is a contraction, by Parseval's identity. We denote it $\Pi_w$.
\item \emph{Step}: $\psi_j=h^{-1}\un_{I_j}$ and $a_j=\un_{I_j}$. Then $\Pi=P_n$ is the conditional expectation with respect to the dyadic cells of size $2^{-n}$, and $\bar\Pi=\Pi$.
\end{itemize}
\begin{lemme}[chaos of the increments]\label{IVB:lem:chaos}
For a regularization and $s\le t$, $X_{st}=I(\Pi\un_{(s,t)})$ and
\[
 A_{st}=\frac1{4\ii}\big(I(k_{st})-I(k_{st}^*)\big)+\E A_{st},\qquad k_{st}=(\Pi\otimes\bar\Pi)\,\tau_{st},\quad\tau_{st}(x;y)=\un_{s<y<x<t}.
\]
In particular $\|X_{st}\|_{L^2}\le\sqrt{t-s}$ and $\|A_{st}-\E A_{st}\|_{L^2}\le(t-s)/(2\sqrt2)$.
\end{lemme}
\begin{proof}
The first identity is $\int\un_{(s,t)}u_\Pi=I(\Pi\un_{(s,t)})$, and $\|\Pi\un_{(s,t)}\|\le\sqrt{t-s}$. For $\phi,a\in L^2$, the product of two variables of the first chaos is $\overline{I(\phi)}\,I(a)=I(a\otimes\bar\phi)+\bk{\phi,a}$, where $a\otimes\bar\phi$ is the kernel $(x;y)\mapsto a(x)\overline{\phi(y)}$ of bidegree $(1,1)$. This is the identity $g_p\bar g_q={:}g_p\bar g_q{:}+\delta_{pq}$, extended by bilinearity and continuity. Hence
\[
 \int_s^t\overline{X_{sr}}\,u_\Pi(r)\,dr=\sum_j\int_s^t\psi_j(r)\,\overline{I(\Pi\un_{(s,r)})}\,I(a_j)\,dr=I(k)+M_{st},
\]
with $M_{st}$ deterministic and $k(x;y)=\sum_ja_j(x)\int_s^t\psi_j(r)\,\overline{(\Pi\un_{(s,r)})(y)}\,dr$. Let us check that $k=(\Pi\otimes\bar\Pi)\tau_{st}$. For fixed $y'$, $\tau_{st}(\cdot\,;y')=\un_{(y',t)}\un_{y'>s}$, whose image under $\Pi$ is $\sum_ja_j\int_s^t\psi_j(r)\un_{(s,r)}(y')\,dr$. Applying $\bar\Pi$ in the variable $y'$, and since $\un_{(s,r)}$ is real, we obtain $k$. The tensor product of two contractions is a contraction, hence $\|k\|\le\|\tau_{st}\|=(t-s)/\sqrt2$. Finally $\overline{I(k)}=I(k^*)$ (Lemma~\ref{IIA:lem:I}(ii)), so that $A_{st}=\frac12\Im(I(k)+M_{st})=\frac1{4\ii}(I(k)-I(k^*))+\frac12\Im M_{st}$, and $\|I(k)\|=\|k\|$ (Lemma~\ref{IIA:lem:I}(i)).
\end{proof}
\subsection{Deviations}
For two contractions $\Pi$, $\tilde\Pi$ of $L^2(0,1)$, we set
\[
 \varepsilon_1(\Pi,\tilde\Pi)=\sup\big\{\|(\Pi-\tilde\Pi)\un_J\|_{L^2}:\ J\subset[0,1]\text{ an interval}\big\}\le2 .
\]
It satisfies the triangle inequality $\varepsilon_1(\Pi,\tilde\Pi)\le\varepsilon_1(\Pi,\mathrm{Id})+\varepsilon_1(\mathrm{Id},\tilde\Pi)$.
\begin{lemme}[deviations]\label{IVB:lem:ecart}
Let two regularizations have contractions $\Pi$ and $\tilde\Pi$, and $\varepsilon_1=\varepsilon_1(\Pi,\tilde\Pi)$. For $s\le t$,
\[
 \|X_{st}-\tilde X_{st}\|_{L^2}\le\min\big(2\sqrt{t-s},\ \varepsilon_1\big),\qquad\|k_{st}-\tilde k_{st}\|_{L^2}\le\min\big(\sqrt2\,(t-s),\ 2\sqrt{t-s}\ \varepsilon_1\big).
\]
Moreover:
\begin{resultitems}
\item[\textup{(a)}] if $w$ and $\tilde w$ are two functions from $\Z$ to $[0,1]$ that coincide on $[-m,m]$, $m\ge1$, then $\varepsilon_1(\Pi_w,\Pi_{\tilde w})^2\le2/(\pi^2m)$; in particular $\varepsilon_1(\Pi_w,\mathrm{Id})^2\le2/(\pi^2m)$ if $w=1$ on $[-m,m]$;
\item[\textup{(b)}] we have $\varepsilon_1(P_n,\mathrm{Id})^2\le2^{-n-1}$.
\end{resultitems}
\end{lemme}
\begin{proof}
We have $X_{st}-\tilde X_{st}=I((\Pi-\tilde\Pi)\un_{(s,t)})$, of norm $\|(\Pi-\tilde\Pi)\un_{(s,t)}\|$. For the kernels,
\[
 k_{st}-\tilde k_{st}=\big((\Pi-\tilde\Pi)\otimes\bar\Pi\big)\tau_{st}+\big(\tilde\Pi\otimes(\bar\Pi-\bar{\tilde\Pi})\big)\tau_{st}.
\]
Since $1\otimes\bar\Pi$ is a contraction, the first term has norm at most $\|((\Pi-\tilde\Pi)\otimes1)\tau_{st}\|$, whose square is $\int_s^t\|(\Pi-\tilde\Pi)\un_{(y,t)}\|^2dy\le(t-s)\,\varepsilon_1^2$. Likewise the square of the norm of the second is at most $\int_s^t\|(\bar\Pi-\bar{\tilde\Pi})\un_{(s,x)}\|^2dx$, and $\|(\bar\Pi-\bar{\tilde\Pi})\un_{(s,x)}\|=\|(\Pi-\tilde\Pi)\un_{(s,x)}\|$ since the indicator is real. The bound $\sqrt2\,(t-s)$ comes from $\|k_{st}\|,\|\tilde k_{st}\|\le(t-s)/\sqrt2$.

(a) Since $|\hat\un_J(n)|=|\int_Je_n|\le1/(\pi|n|)$,
\[
 \|(\Pi_w-\Pi_{\tilde w})\un_J\|^2=\sum_{|n|>m}(w_n-\tilde w_n)^2\,|\hat\un_J(n)|^2\le\frac2{\pi^2}\sum_{n>m}\frac1{n^2}\le\frac2{\pi^2m}.
\]
(b) The functions $P_n\un_J$ and $\un_J$ coincide outside the cells containing an endpoint of $J$. On such a cell, $P_n\un_J$ is a constant $\vartheta\in[0,1]$, and $\int|\vartheta-\un_J|^2\le h\,\vartheta(1-\vartheta)\le h/4$ if the cell contains a single endpoint. If it contains both, the integral is still $h\vartheta(1-\vartheta)$. The total is at most $h/2$.
\end{proof}

\subsection{Proof of Proposition~\ref{IVB:prop:moy}}
By Lemma~\ref{IVB:lem:chaos} and its proof, $\E A_{st}=\frac12\Im M_{st}$ with $M_{st}=\int_s^t\E\big[\overline{X_{sr}}\,u_\Pi(r)\big]dr$. For a step, the $\psi_j$ and $a_j$ are real, hence $M_{st}$ is real and $\E A_{n;st}=0$. For a weight $w$, the $g_n$ being independent,
\[
 \E\big[\overline{X_{w;sr}}\,u_w(r)\big]=\sum_nw_n^2\ \overline{\int_s^re_n}\ e_n(r)=w_0^2\,(r-s)+\sum_{n\ne0}w_n^2\,\frac{e^{2\pi\ii n(r-s)}-1}{2\pi\ii n}.
\]
Integrating from $s$ to $t$, with $t'=t-s$, we obtain
\[
 M_{st}=\frac{w_0^2\,t'^2}2+\sum_{n\ne0}w_n^2\Big(\frac{e^{2\pi\ii nt'}-1}{(2\pi\ii n)^2}-\frac{t'}{2\pi\ii n}\Big),\qquad\Im M_{st}=\sum_{n\ne0}w_n^2\Big(\frac{t'}{2\pi n}-\frac{\sin(2\pi nt')}{(2\pi n)^2}\Big).
\]
This is the stated formula. Next $|\sin(2\pi nt')|/(2\pi n)^2\le\min\big(t'/(2\pi|n|),\,1/(4\pi^2n^2)\big)$, hence
\[
 |\mu_w(t')|\le\sum_{n\ge1}\min\Big(\frac{t'}{2\pi n},\frac1{4\pi^2n^2}\Big)\le\frac{t'}{2\pi}\Big(1+\log\frac1{t'}\Big)+\frac{t'}{2\pi^2},
\]
cutting the sum at $N=\lfloor1/t'\rfloor$, with $\sum_{n>N}n^{-2}\le1/N\le2t'$. Since $t^{1/20}(1+\log(1/t))\le20\,e^{-19/20}<8$ on $(0,1]$, we obtain $|\mu_w(t')|\le2\,t'^{\,19/20}$. Finally, if $w$ and $\tilde w$ coincide on $[-m,m]$, the difference $\mu_w-\mu_{\tilde w}$ contains only the ranks $|n|>m$, and $\sum_{n>m}1/(4\pi^2n^2)\le1/(4\pi^2m)$. If $w=1$ on $[-m,m]$, the terms $n$ and $-n$ of $\mu_w$ cancel for $|n|\le m$, and the same bound holds for $\mu_w$ itself.\hfill$\square$

\section{Proofs of the theorems}
Throughout the section, $\beta=9/20$, so that $\beta-\alpha=3/40$, and $q\ge16$. By hypercontractivity (Part \partref{II-A}, \eqref{IIA:eq:hyper}), a variable $Y$ of the first chaos satisfies $\|Y\|_{L^q}\le2\sqrt{q-1}\,\|Y\|_{L^2}$, and a variable of the second chaos $\|Y\|_{L^q}\le2(q-1)\|Y\|_{L^2}$.

\begin{proof}[Proof of Theorem~\ref{IVB:th:unif}]
Let $(X,A^0)$ be one of the paths $\bX^0_w$ or $\bX_n$. By Lemma~\ref{IVB:lem:chaos} and Proposition~\ref{IVB:prop:moy}, for $s<t$ and $t'=t-s\le1$,
\[
 \|X_{st}\|_{L^q}\le2\sqrt{q-1}\ t'^{1/2},\qquad\|A^0_{st}\|_{L^{q/2}}\le2(q-1)\frac{t'}{2\sqrt2}+2\,t'^{\,19/20}.
\]
Hypothesis \eqref{IVB:eq:hyp} therefore holds with $A_0=C\sqrt q$, uniformly in $w$ and $n$. Lemma~\ref{IVB:lem:kolm} gives the bounds in $L^q$ and $L^{q/2}$, and $q$ is arbitrarily large.
\end{proof}

For convergence we need the corresponding estimate on a difference of paths. We keep the errors at the two levels separate so that the same estimate applies to both regularizations.\par\nopagebreak[3]
\begin{lemme}\label{IVB:lem:comp}
Let two regularizations be taken among the Fourier filters and the steps, $\bX^0$ and $\tilde\bX^0$ their corrected paths \textup(no correction for a step\textup), $\varepsilon_1=\varepsilon_1(\Pi,\tilde\Pi)$, and $\eta\ge0$ such that $|\E A^0_{st}-\E\tilde A^0_{st}|\le\eta$ for all $s\le t$. Then, for every $p<\infty$,
\[
 \big\|\rho_\alpha(\bX^0,\tilde\bX^0)\big\|_{L^p}\le C_p\,\big(\varepsilon_1^{1/10}+\eta^{1/20}\big).
\]
\end{lemme}
\begin{proof}
Let $t'=t-s$. By Lemma~\ref{IVB:lem:ecart}, $\|X_{st}-\tilde X_{st}\|_{L^2}\le(2\sqrt{t'})^{9/10}\varepsilon_1^{1/10}\le2\,\varepsilon_1^{1/10}t'^{\,9/20}$. The centered part of $A_{st}-\tilde A_{st}$ has $L^2$ norm at most
\[
 \tfrac12\|k_{st}-\tilde k_{st}\|\le\sqrt{t'}\,\min\big(\sqrt{t'},\varepsilon_1\big)\le\varepsilon_1^{1/5}\,t'^{\,9/10}\le2\,\varepsilon_1^{1/10}\,t'^{\,9/10},
\]
since $\varepsilon_1\le2$. By Proposition~\ref{IVB:prop:moy}, the difference of the means is at most $\min(\eta,4t'^{\,19/20})\le4\,\eta^{1/20}t'^{\,9/10}$. With hypercontractivity, \eqref{IVB:eq:hypd} holds with $A_0=C\sqrt q$ and $\varepsilon=C(\varepsilon_1^{1/10}+\eta^{1/20})$. We apply Lemma~\ref{IVB:lem:kolm}.
\end{proof}

\begin{proof}[Proof of Theorem~\ref{IVB:th:lim}]
\emph{Construction of the lift.} By Lemma~\ref{IVB:lem:ecart}(b), $\varepsilon_1(P_n,P_{n+1})\le2^{1-n/2}$, and the mean areas vanish. Lemma~\ref{IVB:lem:comp} therefore gives $\|\rho_\alpha(\bX_n,\bX_{n+1})\|_{L^p}\le C_p2^{-n/20}$. In particular the sum $\sum_n\rho_\alpha(\bX_n,\bX_{n+1})$ is finite both in $L^p$ and almost surely. On this event the paths $X_n$ and areas $A_n$ converge uniformly to continuous limits $W$ and $A^W$. The algebraic relation \eqref{IVB:eq:chen} passes to the limit by uniform convergence, while the triangle inequality gives $\rho_\alpha(\bX_n,\bW)\le\sum_{l\ge n}\rho_\alpha(\bX_l,\bX_{l+1})$. This proves (ii). The moment bound for $\tnorm{\bW}_\alpha$ follows from Theorem~\ref{IVB:th:unif} and the inequality $\tnorm{\bW}_\alpha\le\tnorm{\bX_n}_\alpha+\rho_\alpha(\bX_n,\bW)+\rho_\alpha(\bX_n,\bW)^{1/2}$.

\emph{(i)} We identify the two levels separately. At fixed $s\le t$, strong convergence $P_n\to\mathrm{Id}$ gives $X_{n;st}=I(P_n\un_{(s,t)})\to I(\un_{(s,t)})$ in $L^2$. For the area we use the tensor product convergence $P_n\otimes P_n\to\mathrm{Id}$, again in the strong operator topology on $L^2((0,1)^2)$. Hence $k_{n;st}\to\tau_{st}$, and Lemma~\ref{IVB:lem:chaos} gives $A_{n;st}\to\frac1{4\ii}(I(\tau_{st})-I(\tau_{st}^*))$ in $L^2$. Uniqueness of the limit in probability identifies these limits almost surely with $W_{st}$ and $A^W_{st}$, respectively.

\emph{(iii)} If $w$ and $\tilde w$ coincide on $[-m,m]$, Lemma~\ref{IVB:lem:ecart}(a) gives $\varepsilon_1\le m^{-1/2}$, and Proposition~\ref{IVB:prop:moy} gives $\eta\le1/m$. Lemma~\ref{IVB:lem:comp} concludes. If $w=1$ on $[-m,m]$, we compare $\bX^0_w$ with $\bX_n$. Here $\varepsilon_1(\Pi_w,P_n)\le m^{-1/2}+2^{-n/2}$ and $\eta\le1/m$, hence $\|\rho_\alpha(\bX^0_w,\bX_n)\|_{L^p}\le C_p(m^{-1/20}+2^{-n/20})$. We let $n$ tend to infinity using (ii).
\end{proof}

\medskip\noindent The moment estimates use Gaussian hypercontractivity~\cite{Nel73}, in the form of inequality~\eqref{IIA:eq:hyper}.

\endgroup

\begingroup
\providecommand{\ii}{}\renewcommand{\ii}{\mathrm i}
\providecommand{\E}{}\renewcommand{\E}{\mathbb E}
\providecommand{\PP}{}\renewcommand{\PP}{\mathbb P}
\providecommand{\R}{}\renewcommand{\R}{\mathbb R}
\providecommand{\C}{}\renewcommand{\C}{\mathbb C}
\providecommand{\Z}{}\renewcommand{\Z}{\mathbb Z}
\providecommand{\bX}{}\renewcommand{\bX}{\mathbf X}
\providecommand{\bW}{}\renewcommand{\bW}{\mathbf W}
\providecommand{\hX}{}\renewcommand{\hX}{\hat{\mathbf X}}
\providecommand{\bk}{}\renewcommand{\bk}[1]{\langle#1\rangle}
\providecommand{\un}{}\renewcommand{\un}{\mathbf 1}
\providecommand{\tnorm}{}\renewcommand{\tnorm}[1]{|\!|\!|#1|\!|\!|}
\renewcommand{\Im}{\operatorname{Im}}
\renewcommand{\Re}{\operatorname{Re}}
\ivlevels
\debutpartie{IV-C}{The transfer equation driven by a rough path}{1}
\noindent The matrix equation for the transfer has unbounded vector fields. In polar coordinates the direction evolves autonomously and the logarithm of the length is an additive functional of the direction. This gives bounded vector fields and makes the effect of the area correction explicit. We use the rough path estimates of Friz and Hairer~\cite{FH20}.

\section{The transfer equation in polar coordinates}
We keep the notation of Part \partref{IV-B}: two-level paths $\bX=(X,A)$, norms $\tnorm{\bX}_\alpha$, distances $\rho_\alpha$, weights $w$, filtered noise $u_w$, constant $c(w)$, paths $\bX^0_w$, $\bX_n$ and $\bW$. We fix $\alpha=3/8$, and write $\tnorm{\bX}$, $\rho$ without index. The constants $C_b$ depend only on $b$.

\subsection{Polar coordinates}
For $\psi\in\R$ let $e(\psi)=(e^{\ii\psi},e^{-\ii\psi})^T$. The vectors $r\,e(\psi)$, $r\ge0$, are the real vectors of Part \partref{II-C}. For real $\lambda$, the transfer of a Zakharov--Shabat system preserves them, and its operator norm is attained on them (Lemma~\ref{IVC:lem:norme}). If $\mathsf x:[0,1]\to\C$ is Lipschitz, we write $F^{\mathsf x}(t,\lambda)$ for the transfer of the potential $b\,\dot{\mathsf x}$, that is, $\partial_tF=(-\ii\lambda\sigma_3+\ii b\,Q[\dot{\mathsf x}])F$, $F(0)=I$. Writing $F^{\mathsf x}(t,\lambda)e(\psi_0)=e^{l(t)}e(\psi(t))$ with $\psi$ continuous, $\psi(0)=\psi_0$, we get
\begin{equation}\label{IVC:eq:edo}
 \dot\psi=-\lambda+b\,\Re\big(\dot{\mathsf x}\,e^{-2\ii\psi}\big),\qquad\dot l=-b\,\Im\big(\dot{\mathsf x}\,e^{-2\ii\psi}\big).
\end{equation}
The vector fields of this equation are bounded together with all their derivatives, and do not depend on $l$. This is what allows estimates uniform in the initial condition.

\begin{definition}[polar equation]\label{IVC:def:pol}
Let $\bX=(X,A)$ be a two-level path with $\tnorm{\bX}<\infty$, and $\lambda'\in\R$. A \emph{solution of the polar equation driven by $\bX$ at energy $\lambda'$} is a continuous function $Y=(\psi,l):[0,1]\to\R^2$ such that, for $s\le t$, setting $\zeta_{st}=X_{st}\,e^{-2\ii\psi(s)}$,
\begin{equation}\label{IVC:eq:davie}
\begin{aligned}
 \psi(t)-\psi(s)&=-\lambda'(t-s)+b\,\Re\zeta_{st}+b^2\,\Re\zeta_{st}\,\Im\zeta_{st}+2b^2A_{st}+R^\psi_{st},\\
 l(t)-l(s)&=-b\,\Im\zeta_{st}+b^2\,(\Re\zeta_{st})^2+R^l_{st},
\end{aligned}
\end{equation}
where $\sup\{(|R^\psi_{st}|+|R^l_{st}|)/(t-s):\ 0<t-s\le h\}\to0$ as $h\to0$.
\end{definition}
The area enters only through the term $2b^2A_{st}$ of the angle. Replacing $A_{st}$ by $A_{st}-c\,(t-s)$ therefore amounts exactly to replacing $\lambda'$ by $\lambda'+2b^2c$.

\subsection{Statements}
\begin{theoreme}[existence and uniqueness]\label{IVC:th:ex}
For all $\bX$ with $\tnorm{\bX}<\infty$, $\lambda'\in\R$ and $(\psi_0,l_0)\in\R^2$, the polar equation has a unique solution starting from $(\psi_0,l_0)$. We write $\Phi^{\bX}_{\lambda'}(t;\psi_0)$ for the solution starting from $(\psi_0,0)$. The solution starting from $(\psi_0,l_0)$ is $\Phi^{\bX}_{\lambda'}(t;\psi_0)+(0,l_0)$, and $\Phi^{\bX}_{\lambda'}(t;\psi_0+\pi)=\Phi^{\bX}_{\lambda'}(t;\psi_0)+(\pi,0)$.
\end{theoreme}

On a Lipschitz path we can compare the polar equation directly with the classical transfer. This comparison also tells us how to adjust the energy when we subtract a linear term from the area.\par\nopagebreak[3]
\begin{proposition}[consistency and area translation]\label{IVC:prop:coh}
Let $\mathsf x$ be Lipschitz, $(X,A)$ its canonical lift, $c\in\R$ and $\lambda\in\R$. Then, for all $t$ and $\psi_0$,
\[
 F^{\mathsf x}(t,\lambda)\,e(\psi_0)=e^{l(t)}\,e(\psi(t)),\qquad(\psi,l)=\Phi^{\bX^c}_{\lambda'}(\cdot\,;\psi_0),
\]
where $\bX^c=\big(X,\,A_{st}-c\,(t-s)\big)$ and $\lambda'=\lambda-2b^2c$.
In particular, for a weight $w$, the transfer $F_w(t,\lambda)$ of the potential $b\,u_w$ is given by the polar equation driven by $\bX^0_w$ at energy $\lambda-2b^2c(w)$; and the transfer $F_n(t,\lambda)$ of the step potential $b\,u_n$ by the one driven by $\bX_n$ at energy $\lambda$.
\end{proposition}

The angle contains a deterministic rotation even in the absence of noise. Removing this rotation from the estimate leaves a bound that grows sublinearly in the energy for a fixed driving path.\par\nopagebreak[3]
\begin{theoreme}[a priori bound]\label{IVC:th:borne}
Let $K\ge1$ with $\tnorm{\bX}\le K$, and $(\psi,l)=\Phi^{\bX}_{\lambda'}(\cdot\,;\psi_0)$. For every $t\in[0,1]$,
\[
 \big|\psi(t)-\psi_0+\lambda't\big|+|l(t)|\le C_b\,K\,\big(1+|\lambda'|+K^{8/3}\big)^{5/8}.
\]
\end{theoreme}

We shall compare solutions driven by different regularizations on bounded energy intervals. For this purpose we need a bound on their difference that also allows the initial angle and the energy to vary.\par\nopagebreak[3]
\begin{theoreme}[stability]\label{IVC:th:stab}
Let $\bX$, $\tilde\bX$ with $\tnorm{\bX},\tnorm{\tilde\bX}\le K$, $K\ge1$, energies $|\lambda'|,|\tilde\lambda'|\le\Lambda$, and $Y$, $\tilde Y$ the solutions starting from $(\psi_0,0)$ and $(\tilde\psi_0,0)$. Then
\[
 \sup_{t\le1}|Y(t)-\tilde Y(t)|\le\exp\!\big(C_b(1+\Lambda+K^{8/3})\big)\ \big(|\psi_0-\tilde\psi_0|+|\lambda'-\tilde\lambda'|+\rho(\bX,\tilde\bX)\big).
\]
\end{theoreme}

The step potentials now connect the two constructions. Their transfers converge by Part~\partref{II-B}, while their lifts converge by Part~\partref{IV-B}. Stability identifies the two limits.\par\nopagebreak[3]
\begin{theoreme}[identification]\label{IVC:th:id}
Let $F(t,\lambda)$ be the continuous version of the white-noise transfer (Theorem~\ref{IIB:th:structure}). Almost surely, for all $t\in[0,1]$, $\lambda\in\R$ and $\psi_0\in\R$,
\[
 F(t,\lambda)\,e(\psi_0)=e^{l(t)}\,e(\psi(t)),\qquad(\psi,l)=\Phi^{\bW}_\lambda(\cdot\,;\psi_0).
\]
\end{theoreme}
The transfer of Part \partref{II}, defined by its chaos series, is therefore the solution of the rough equation driven by the Stratonovich lift of white noise.
\begin{corollaire}\label{IVC:cor:conv}\leavevmode\par\nobreak
\begin{resultitems}
\item[\textup{(a)}] For real $\lambda$ and $0\le y\le t\le1$, with $K=1+\tnorm{\bW}$ and $B(K,\lambda)=C_bK(1+|\lambda|+K^{8/3})^{5/8}$,
\[
 \|F(t,\lambda)\|\le e^{B(K,\lambda)},\qquad\|F(t,y;\lambda)\|\le e^{2B(K,\lambda)}.
\]
The same bounds hold for $F_w$, with $K=1+\tnorm{\bX^0_w}$ and $\lambda$ replaced by $\lambda-2b^2c(w)$ in $B$.
\item[\textup{(b)}] For all $\Lambda,p<\infty$ and $\varepsilon>0$ there is $C=C(b,\Lambda,p,\varepsilon)$ such that, for every $m\ge2$ and every weight $w$ equal to $1$ on $[-m,m]$,
\[
 \PP\Big(\sup_{t\le1,\ |\lambda|\le\Lambda}\big\|F_w\big(t,\lambda+2b^2c(w)\big)-F(t,\lambda)\big\|>\varepsilon\Big)\le C\,(\log m)^{-p}.
\]
\end{resultitems}
\end{corollaire}
In (b), no symmetry is required of $w$ outside $[-m,m]$. The transfer of a noise filtered by an asymmetric window converges to that of white noise, provided the energy is read from the origin $2b^2c(w)$ specific to the window. The logarithmic rate comes from the exponential factor of Theorem~\ref{IVC:th:stab}.

\section{Cited results and time extension}
Let $V=\R^d$, $W=\R^e$. A rough path $\hX=(\hat X,\hat{\mathbb X})\in\mathcal C^\beta([0,1],V)$ is a pair satisfying the Chen relation $\hat{\mathbb X}_{st}-\hat{\mathbb X}_{su}-\hat{\mathbb X}_{ut}=\hat X_{su}\otimes\hat X_{ut}$, with $\|\hat X\|_\beta+\|\hat{\mathbb X}\|_{2\beta}<\infty$. We write $\tnorm{\hX}_\beta=\|\hat X\|_\beta+\|\hat{\mathbb X}\|_{2\beta}^{1/2}$ and $\varrho_\beta(\hX,\hat{\tilde{\mathbf X}})=\|\hat X-\hat{\tilde X}\|_\beta+\|\hat{\mathbb X}-\hat{\tilde{\mathbb X}}\|_{2\beta}$ (\cite{FH20}, (2.4) and Definition 2.4). Let $f\in C^3_b(W,L(V,W))$.
\begin{itemize}
\item[\textbf{(FH1)}]\phantomsection\label{idx:FH} \emph{Existence and uniqueness} (\cite{FH20}, Theorem 8.3). For $\beta\in(\frac13,\frac12)$, $\hX\in\mathcal C^\beta$ and $\xi\in W$, the equation $dY=f(Y)\,d\hX$, $Y_0=\xi$, has a unique solution on $[0,1]$.
\item[\textbf{(FH2)}] \emph{Stability} (\cite{FH20}, Theorem 8.5). Let $\frac13<\alpha'<\beta<\frac12$, and $Y$, $\tilde Y$ the solutions driven by $\hX$, $\hat{\tilde{\mathbf X}}$ starting from $\xi$, $\tilde\xi$. If $\tnorm{\hX}_\beta,\tnorm{\hat{\tilde{\mathbf X}}}_\beta\le M$, then $\|Y-\tilde Y\|_{\alpha'}\le C_M\big(|\xi-\tilde\xi|+\varrho_\beta(\hX,\hat{\tilde{\mathbf X}})\big)$, where $C_M$ depends only on $M$, $\alpha'$, $\beta$ and $f$.
\item[\textbf{(FH3)}] \emph{Davie's characterization} (\cite{FH20}, Proposition 8.8). A continuous function $Y$ is the solution of (FH1) if and only if $Y_{st}=f(Y_s)\hat X_{st}+Df(Y_s)f(Y_s)\,\hat{\mathbb X}_{st}+o(|t-s|)$, uniformly.
\end{itemize}
In (FH3), $Df(Y)f(Y)\hat{\mathbb X}=\sum_{i,j}Df_j(Y)f_i(Y)\,\hat{\mathbb X}^{ij}$, where $f_i$ is the vector field associated with the $i$-th coordinate of $V$ and $\hat{\mathbb X}^{ij}$ plays the role of $\int\hat X^i\,d\hat X^j$. The constant $C_M$ of (FH2) does not depend on the initial condition.

\begin{lemme}[time extension]\leavevmode\label{IVC:lem:temps}Let $\bX=(X,A)$ be a two-level path with $\tnorm{\bX}\le M$, and $\beta_0\in[-1,1]$. Let $\hat X_{st}=(\beta_0(t-s),X_{st})\in\R\times\C=\R^3$, and $\hat{\mathbb X}$ the tensor with components
\[
 \hat{\mathbb X}^{00}_{st}=\tfrac12\beta_0^2(t-s)^2,\quad\hat{\mathbb X}^{a0}_{st}=\beta_0\!\int_s^t\!X^a_{sr}\,dr,\quad\hat{\mathbb X}^{0a}_{st}=\beta_0\Big((t-s)X^a_{st}-\!\int_s^t\!X^a_{sr}\,dr\Big),\quad\hat{\mathbb X}^{ab}_{st}=\mathbb X^{ab}_{st},
\]
for $a,b\in\{1,2\}$, where $\mathbb X_{st}=\frac12X_{st}\otimes X_{st}+A_{st}(e_1\otimes e_2-e_2\otimes e_1)$. Then $\hX=(\hat X,\hat{\mathbb X})\in\mathcal C^\alpha([0,1],\R^3)$, $\tnorm{\hX}_\alpha\le3(1+M)$, and for two such pairs,
\[
 \varrho_\alpha(\hX,\hat{\tilde{\mathbf X}})\le6(1+M)\,\big(|\beta_0-\tilde\beta_0|+\rho(\bX,\tilde\bX)\big).
\]
\end{lemme}
\begin{proof}
The Chen relation for the components $ab$ is that of Part \partref{IV-B}. For the others, it is that of Riemann integrals. For instance, $\int_s^tX_{sr}dr-\int_s^uX_{sr}dr-\int_u^tX_{ur}dr=X_{su}(t-u)$. For $t-s\le1$, $|\int_s^tX_{sr}dr|\le\|X\|_\alpha(t-s)^{2\alpha}$, hence $\|\hat{\mathbb X}\|_{2\alpha}\le\frac12+3M+\frac12M^2+\sqrt2M^2$ and $\tnorm{\hX}_\alpha\le1+M+\sqrt{\tfrac12+3M+2M^2}\le3(1+M)$. For the difference, the first level gives $|\beta_0-\tilde\beta_0|+\|X-\tilde X\|_\alpha$, the component $00$ gives at most $|\beta_0-\tilde\beta_0|$, the mixed components give at most $3(M|\beta_0-\tilde\beta_0|+\|X-\tilde X\|_\alpha)$, and $|\mathbb X_{st}-\tilde{\mathbb X}_{st}|\le\frac12|X_{st}-\tilde X_{st}|(|X_{st}|+|\tilde X_{st}|)+\sqrt2|A_{st}-\tilde A_{st}|$.
\end{proof}

\section{The polar equation}
Let $V_1(\psi,l)=b\,(\cos2\psi,\sin2\psi)$, $V_2(\psi,l)=b\,(\sin2\psi,-\cos2\psi)$ and $e_\psi=(1,0)$. With $\dot{\mathsf x}=\dot{\mathsf x}^1+\ii\dot{\mathsf x}^2$, equation \eqref{IVC:eq:edo} reads $\dot Y=-\lambda e_\psi+V_1(Y)\dot{\mathsf x}^1+V_2(Y)\dot{\mathsf x}^2$. For $X\in\C$ and $\zeta=Xe^{-2\ii\psi}$,
\begin{equation}\label{IVC:eq:champs}
\begin{gathered}
 V_1X^1+V_2X^2=b\,(\Re\zeta,-\Im\zeta),\qquad\partial_\psi\big(V_1X^1+V_2X^2\big)=2b\,(\Im\zeta,\Re\zeta),\\
 DV_2V_1-DV_1V_2=(2b^2,0).
\end{gathered}
\end{equation}
\begin{proof}[Proof of Theorem~\ref{IVC:th:ex}]
Let $f=(-\lambda'e_\psi,V_1,V_2)\in C^\infty_b(\R^2,L(\R^3,\R^2))$, and $\hX$ the extension of Lemma~\ref{IVC:lem:temps} with $\beta_0=1$. By (FH1), the equation $dY=f(Y)d\hX$ has a unique solution starting from $(\psi_0,l_0)$. By (FH3), it is the unique continuous function satisfying Davie's expansion. The first term is $-\lambda'(t-s)e_\psi+V_a(Y_s)X^a_{st}$. In the second, the vector field of index $0$ is constant, so the terms $j=0$ vanish. The terms $i=0$, $j=a$ are $-\lambda'\partial_\psi V_a(Y_s)\hat{\mathbb X}^{0a}_{st}=O(|t-s|^{1+\alpha})$. By \eqref{IVC:eq:champs}, there remain
\begin{align*}
 \sum_{a,b}DV_b(Y_s)V_a(Y_s)\,\mathbb X^{ab}_{st}&=\tfrac12\,\partial_\psi\big(V_bX^b_{st}\big)\,\big(V_aX^a_{st}\big)^\psi+A_{st}\,(DV_2V_1-DV_1V_2)\\
 &=b^2\big(\Re\zeta\,\Im\zeta,\ (\Re\zeta)^2\big)+(2b^2A_{st},0),
\end{align*}
where $(\cdot)^\psi$ denotes the first component. Davie's expansion is therefore \eqref{IVC:eq:davie}. The last two identities follow from uniqueness, because the vector fields do not depend on $l$ and are $\pi$-periodic in $\psi$.
\end{proof}
\begin{proof}[Proof of Proposition~\ref{IVC:prop:coh}]
Let $L$ be the Lipschitz constant of $\mathsf x$, and $(\psi,l)$ the solution of \eqref{IVC:eq:edo} starting from $(\psi_0,0)$. For $s<t$ we have $|X_{st}|\le L(t-s)$, $|A_{st}|\le\frac12L^2(t-s)^2$ and $|\psi(r)-\psi(s)|\le(|\lambda|+bL)(r-s)$, hence
\[
 \int_s^t\dot{\mathsf x}(r)\,e^{-2\ii\psi(r)}dr=\zeta_{st}+O\big((t-s)^2\big),\qquad\zeta_{st}=X_{st}\,e^{-2\ii\psi(s)},
\]
the constant depending only on $b$, $L$ and $\lambda$. By \eqref{IVC:eq:edo},
\[
 \psi(t)-\psi(s)=-\lambda(t-s)+b\,\Re\zeta_{st}+O\big((t-s)^2\big),\qquad l(t)-l(s)=-b\,\Im\zeta_{st}+O\big((t-s)^2\big).
\]
For a Lipschitz path, the terms $b^2\Re\zeta_{st}\Im\zeta_{st}$, $b^2(\Re\zeta_{st})^2$ and $2b^2A_{st}$ of \eqref{IVC:eq:davie} are themselves $O((t-s)^2)$. The pair $(\psi,l)$ therefore satisfies \eqref{IVC:eq:davie} for the path $(X,A)$ at energy $\lambda$. For the path $\bX^c$, the area term becomes $2b^2A_{st}-2b^2c\,(t-s)$, and \eqref{IVC:eq:davie} holds at the energy $\lambda'$ such that $\lambda'+2b^2c=\lambda$. We conclude by the uniqueness of Theorem~\ref{IVC:th:ex}. The potentials $u_w$ and $u_n$ are bounded, hence their primitives are Lipschitz.
\end{proof}
For a Lipschitz path, the second-order terms of \eqref{IVC:eq:davie} are therefore negligible, and only the term $-2b^2c\,(t-s)$ matters. This is the meaning of the area translation. These terms become indispensable only in the rough limit, or for estimates uniform in the filter, which see only $\tnorm{\bX^0_w}$ and not the Lipschitz constant.

\section{Bound and stability}\label{IVC:sec:stability}
For $0\le a<a+h\le1$, we write $\bX^{(a,h)}$ for the two-level path $\big(X_{a+h\sigma,a+h\tau},A_{a+h\sigma,a+h\tau}\big)_{0\le\sigma\le\tau\le1}$. We have $\tnorm{\bX^{(a,h)}}\le h^\alpha\tnorm{\bX}$ and $\rho(\bX^{(a,h)},\tilde\bX^{(a,h)})\le h^\alpha\rho(\bX,\tilde\bX)$. If $Y$ is the solution of the polar equation driven by $\bX$ at energy $\lambda'$, then $\tau\mapsto Y(a+h\tau)$ is the solution driven by $\bX^{(a,h)}$ at energy $h\lambda'$. This is immediate from \eqref{IVC:eq:davie}.
\begin{lemme}[one step]\label{IVC:lem:pas}
There is $C_b$ such that, if $\tnorm{\bX},\tnorm{\tilde\bX}\le1$ and $|\lambda'|,|\tilde\lambda'|\le1$, the solutions $Y$, $\tilde Y$ starting from $y$, $\tilde y$ satisfy
\[
 \sup_{t\le1}|Y(t)-\tilde Y(t)|\le C_b\big(|y-\tilde y|+|\lambda'-\tilde\lambda'|+\rho(\bX,\tilde\bX)\big),\qquad\sup_{t\le1}\big|Y(t)-y+\lambda'te_\psi\big|\le C_b\,\tnorm{\bX}.
\]
\end{lemme}
\begin{proof}
Let $f=(e_\psi,V_1,V_2)$, whose $C^3_b$ norms depend only on $b$, and $\hX$, $\hat{\tilde{\mathbf X}}$ the extensions of Lemma~\ref{IVC:lem:temps} with $\beta_0=-\lambda'$ and $\tilde\beta_0=-\tilde\lambda'$. As in the proof of Theorem~\ref{IVC:th:ex}, $Y$ and $\tilde Y$ are the solutions of $dY=f(Y)d\hX$ and of the analogous equation. By Lemma~\ref{IVC:lem:temps}, $\tnorm{\hX}_\alpha\le6$ and $\varrho_\alpha\le12(|\lambda'-\tilde\lambda'|+\rho(\bX,\tilde\bX))$. We apply (FH2) with $\beta=\alpha=3/8$, $\alpha'=11/32$ and $M=6$, and $|Y(t)-\tilde Y(t)|\le|y-\tilde y|+\|Y-\tilde Y\|_{\alpha'}$. For the second bound, we take $\tilde\bX=0$, $\tilde\lambda'=\lambda'$, $\tilde y=y$. The solution is then $\tilde Y(t)=y-\lambda'te_\psi$, and $\rho(\bX,0)=\|X\|_\alpha+\|A\|_{2\alpha}\le2\tnorm{\bX}$.
\end{proof}
\begin{proof}[Proof of Theorem~\ref{IVC:th:borne}]
Let $J=\lceil1+|\lambda'|+K^{8/3}\rceil$, $h=1/J$ and $a_i=ih$. The paths $\bX^{(a_i,h)}$ have norm at most $KJ^{-3/8}\le1$, and the energy $h\lambda'$ has modulus at most $1$. By Lemma~\ref{IVC:lem:pas}, for $a_i\le t\le a_{i+1}$,
\[
 \big|Y(t)-Y(a_i)+\lambda'(t-a_i)e_\psi\big|\le C_bKJ^{-3/8}.
\]
Summing over the pieces, we obtain $|Y(t)-Y(0)+\lambda'te_\psi|\le C_bKJ^{5/8}$, and $J\le2(1+|\lambda'|+K^{8/3})$.
\end{proof}
\begin{proof}[Proof of Theorem~\ref{IVC:th:stab}]
\emergencystretch=4em Let $J=\lceil1+\Lambda+K^{8/3}\rceil$, $h=1/J$, $a_i=ih$, and $d_i=\sup_{a_{i-1}\le t\le a_i}|Y(t)-\tilde Y(t)|$, with $d_0=|\psi_0-\tilde\psi_0|$. Lemma~\ref{IVC:lem:pas} applies on each piece, with energies $h\lambda'$, $h\tilde\lambda'$, and gives $d_{i+1}\le C_b(d_i+\delta)$, where $\delta=|\lambda'-\tilde\lambda'|+\rho(\bX,\tilde\bX)$. With $C_b\ge1$, $d_i\le(2C_b)^i(d_0+\delta)$ by induction, and $(2C_b)^J\le\exp(C_b'(1+\Lambda+K^{8/3}))$.
\end{proof}

\section{Identification and convergence}
\begin{lemme}\label{IVC:lem:norme}
Let $S$ be a $2\times2$ matrix such that $S=\sigma_1\bar S\sigma_1$. Then $S$ preserves real vectors, and $\|S\|=\sup_\psi|S\,e(\psi)|/\sqrt2$. If moreover $\det S=1$, $\|S^{-1}\|=\|S\|$. Finally, for two such matrices, $\|S-\tilde S\|\le\frac1{\sqrt2}\big(|(S-\tilde S)e(0)|+|(S-\tilde S)e(\frac\pi2)|\big)$.
\end{lemme}
\begin{proof}
The map $\mathfrak c:v\mapsto\sigma_1\bar v$ is an isometric antilinear involution commuting with $S$. Its fixed points are the $r\,e(\psi)$, $r\in\R$. Every $v\in\C^2$ can be written $v_1+\ii v_2$ with $v_1,v_2$ fixed, and $\Re\bk{v_1,\ii v_2}=0$. Indeed, for $v_1=(z,\bar z)$ and $v_2=(\omega,\bar\omega)$, $\bk{v_1,v_2}=2\Re(\bar z\omega)$ is real. Hence $|v|^2=|v_1|^2+|v_2|^2$ and $|Sv|^2=|Sv_1|^2+|Sv_2|^2$, which gives the formula for the norm, with $|e(\psi)|=\sqrt2$. For a $2\times2$ matrix of determinant $1$, $S^{-1}$ is conjugate to $S^T$ by a unitary matrix. Finally $e(0)/\sqrt2$ and $e(\frac\pi2)/\sqrt2$ form an orthonormal basis of $\C^2$.
\end{proof}
The transfers $F^{\mathsf x}(t,\lambda)$ and $F(t,\lambda)$, for real $\lambda$, satisfy $S=\sigma_1\bar S\sigma_1$ and $\det S=1$ (Theorem~\ref{IIC:th:complexe}(ii)).
\begin{proof}[Proof of Theorem~\ref{IVC:th:id}]
Fix $t$, $\lambda$ and $\psi_0$. Let $Y_n=\Phi^{\bX_n}_\lambda(\cdot\,;\psi_0)$ and $Y=\Phi^{\bW}_\lambda(\cdot\,;\psi_0)$. By Proposition~\ref{IVC:prop:coh}, $F_n(t,\lambda)e(\psi_0)=e^{l_n(t)}e(\psi_n(t))$. By Theorem~\ref{IVC:th:stab}, with $K_n=1+\tnorm{\bX_n}+\tnorm{\bW}$,
\[
 |Y_n(t)-Y(t)|\le\exp\!\big(C_b(1+|\lambda|+K_n^{8/3})\big)\,\rho(\bX_n,\bW).
\]
By Theorems~\ref{IVB:th:unif} and~\ref{IVB:th:lim} the variables $K_n$ are bounded in $L^p$ and $\rho(\bX_n,\bW)\to0$ in $L^p$. Thus the exponential factor is bounded in probability, which suffices for the right-hand side to tend to $0$ in probability. No exponential moment is needed here.

The same approximants satisfy $F_n(t,\lambda)\to F(t,\lambda)$ in $L^2(\mu)$ by Theorem~\ref{IIB:th:approx}. Uniqueness of limits in probability gives $F(t,\lambda)e(\psi_0)=e^{l(t)}e(\psi(t))$ almost surely at each fixed $(t,\lambda,\psi_0)$. We may impose this identity simultaneously on all rational triples. Both sides are continuous in $(t,\lambda,\psi_0)$. For the transfer this follows from the choice of version, and for the polar solution it follows from Theorem~\ref{IVC:th:stab}, which gives continuity in $(\lambda,\psi_0)$ uniformly in $t$. The identity extends to all triples on the same event.
\end{proof}
\begin{proof}[Proof of Corollary~\ref{IVC:cor:conv}]
\emph{(a)} By Theorem~\ref{IVC:th:id} and Lemma~\ref{IVC:lem:norme}, $\|F(t,\lambda)\|=\sup_{\psi_0}e^{l(t;\psi_0)}$, and Theorem~\ref{IVC:th:borne} gives the first bound. For the second, $F(t,y;\lambda)=F(t,\lambda)F(y,\lambda)^{-1}$ and $\|F(y,\lambda)^{-1}\|=\|F(y,\lambda)\|$. For $F_w$, we use Proposition~\ref{IVC:prop:coh}.

\emph{(b)} Let $K=1+\tnorm{\bX^0_w}+\tnorm{\bW}$. By Proposition~\ref{IVC:prop:coh}, $F_w(t,\lambda+2b^2c(w))e(\psi_0)=e^{l_w}e(\psi_w)$, where $(\psi_w,l_w)$ is driven by $\bX^0_w$ at energy $\lambda$. With Theorem~\ref{IVC:th:id}, Lemma~\ref{IVC:lem:norme} and $|e^{l_w+\ii\psi_w}-e^{l+\ii\psi}|\le e^{\max(l_w,l)}(|l_w-l|+|\psi_w-\psi|)$, Theorems~\ref{IVC:th:borne} and~\ref{IVC:th:stab} give, for $|\lambda|\le\Lambda$,
\[
 \big\|F_w\big(t,\lambda+2b^2c(w)\big)-F(t,\lambda)\big\|\le\exp\!\big(C_b(1+\Lambda+K^{8/3})\big)\,\rho(\bX^0_w,\bW),
\]
since $K(1+\Lambda+K^{8/3})^{5/8}\le1+\Lambda+K^{8/3}$. Let $K_0\ge1$. The probability sought is at most
\[
 \PP(K>K_0)+\PP\Big(\rho(\bX^0_w,\bW)>\varepsilon\,e^{-C_b(1+\Lambda+K_0^{8/3})}\Big)\le C_qK_0^{-q}+\varepsilon^{-1}e^{C_b(1+\Lambda+K_0^{8/3})}\,C\,m^{-1/20},
\]
by Theorems~\ref{IVB:th:unif} and~\ref{IVB:th:lim}(iii). For $m$ large enough, we choose $K_0\ge1$ such that $e^{C_bK_0^{8/3}}=m^{1/40}$. The second term is then at most $C\varepsilon^{-1}e^{C_b(1+\Lambda)}m^{-1/40}$, and the first is at most $C_q'(\log m)^{-3q/8}$. For the other values of $m\ge2$, finitely many, the bound holds after enlarging $C$.
\end{proof}

\medskip\noindent For (FH1)--(FH3) we use Theorems~8.3 and~8.5, Proposition~8.8, equation~(2.4) and Definition~2.4 of Friz and Hairer~\cite{FH20}. The underlying results are due to Lyons~\cite{Lyo98} and Davie~\cite{Dav08}.

\endgroup

\begingroup
\providecommand{\ii}{}\renewcommand{\ii}{\mathrm i}
\providecommand{\E}{}\renewcommand{\E}{\mathbb E}
\providecommand{\PP}{}\renewcommand{\PP}{\mathbb P}
\providecommand{\R}{}\renewcommand{\R}{\mathbb R}
\providecommand{\C}{}\renewcommand{\C}{\mathbb C}
\providecommand{\Z}{}\renewcommand{\Z}{\mathbb Z}
\providecommand{\bX}{}\renewcommand{\bX}{\mathbf X}
\providecommand{\bW}{}\renewcommand{\bW}{\mathbf W}
\providecommand{\cW}{}\renewcommand{\cW}{\mathcal W}
\providecommand{\bk}{}\renewcommand{\bk}[1]{\langle#1\rangle}
\providecommand{\un}{}\renewcommand{\un}{\mathbf 1}
\providecommand{\tnorm}{}\renewcommand{\tnorm}[1]{|\!|\!|#1|\!|\!|}
\renewcommand{\Im}{\operatorname{Im}}
\renewcommand{\Re}{\operatorname{Re}}
\ivlevels
\debutpartie{IV-D}{Moment bounds uniform in the filter and the energy}{1}
\noindent The deterministic bound of Part~\partref{IV-C} grows exponentially in a power of the rough path norm. A direct application of the available moment estimates therefore fails. We use the bound first on a set of fixed positive probability, then control how the transfer changes under a Cameron--Martin translation. Gaussian concentration gives the required moments uniformly over the filters and energy windows.

\section{Uniform bounds on the transfer and its derivatives}
We keep the notation of Parts \partref{IV-B} and \partref{IV-C}: weights $w$, filtered noise $u_w$, constant $c(w)$, corrected path $\bX^0_w$, lift $\bW$ of white noise, $\alpha=3/8$. We write $F_w(x,y;\lambda)$ for the transfer from $y$ to $x$ of the potential $b\,u_w$, for $\lambda\in\C$, and $F(x,y;\lambda)=F(x,\lambda)F(y,\lambda)^{-1}$ for that of white noise, formed with the continuous version on $[0,1]\times\C$ (Theorem~\ref{IIC:th:complexe}(ii)). For brevity, white noise is the case $w\equiv1$, with $F_1=F$, $\bX^0_1=\bW$, $c(1)=0$.

\textbf{Class of filters.} For a weight $w$, let $V(w)=\sum_n|w_{n+1}^2-w_n^2|$ be the total variation of $w^2$. For $V\ge0$, $\cW_V$ is the set of weights with $V(w)\le V$, to which we adjoin $w\equiv1$. The windows $\un_{[a,a']}$ and the weights $n\mapsto\chi((n-a)/m)$, with $\chi$ valued in $[0,1]$, increasing then decreasing, are in $\cW_2$. The class is stable under the translations $\tau_pw=(w_{k+p})_k$.

\textbf{Energy window.} For $\lambda_0\in\R$, let $I(\lambda_0)=[\lambda_0-1,\lambda_0+1]$ and
\[
 S_w(\lambda_0)=\sup\big\{\|F_w(x,y;\lambda)\|:\ \lambda\in I(\lambda_0),\ 0\le y\le x\le1\big\}\ \ge1 .
\]
\textbf{Frame.} For $p\in\Z$, let $D_p(x)=\operatorname{diag}(e^{-\ii\pi px},e^{\ii\pi px})$, unitary, and $\theta_p$ the shift $(\theta_pg)_k=g_{k-p}$, which preserves $\mu$. We set
\begin{equation}\label{IVD:eq:phi}
 \phi_w(p)=\pi p-2b^2c(\tau_pw),\qquad J_0=\pi+\frac{b^2V}{2\pi}.
\end{equation}
\begin{lemme}[corrected frame]\label{IVD:lem:rep}
Let $w\in\cW_V$.
\begin{resultitems}
\item[\textup{(i)}] For all $p\in\Z$, $\lambda\in\C$ and $y\le x$, $\ D_p(x)\,F_w(x,y;\lambda)\,D_p(y)^{-1}=F_{\tau_pw}(x,y;\lambda+\pi p)\circ\theta_{-p}$.
\item[\textup{(ii)}] We have $|\phi_w(p+1)-\phi_w(p)|\le J_0$, and $\phi_w(p)\to\pm\infty$ as $p\to\pm\infty$. For every $\lambda_0\in\R$ there is therefore $p$ such that $0\le\lambda_0+\phi_w(p)\le J_0$; we write $p(w,\lambda_0)$ for the smallest one.
\end{resultitems}
\end{lemme}
For $p=p(w,\lambda_0)$, we set
\[
 \bX^{[p]}=\bX^0_{\tau_pw}\circ\theta_{-p},\qquad K_p=1+\tnorm{\bX^{[p]}},\qquad F^{[p]}_w(x,y;\lambda)=D_p(x)\,F_w(x,y;\lambda)\,D_p(y)^{-1}.
\]
By (i) and Part \partref{IV-C}, $F^{[p]}_w(\cdot,0;\lambda)$ is driven by $\bX^{[p]}$ at the corrected energy $\lambda+\phi_w(p)$, which stays in $[-1,J_0+1]$ as $\lambda$ runs over $I(\lambda_0)$. The law of $\bX^{[p]}$ is that of $\bX^0_{\tau_pw}$, hence $\|K_p\|_{L^q}\le C_q$ for every $q$, uniformly (Theorem~\ref{IVB:th:unif}). At the edge of the frequency window, $c(\tau_pw)$ is of order $\log m$. The rank $p$ is therefore not the one the raw energy would give.

\begin{theoreme}[uniform Gaussian tail]\label{IVD:th:queue}
For all $b>0$ and $V\ge0$ there are $C_*\ge1$ and $c>0$ such that, for all $w\in\cW_V$, $\lambda_0\in\R$ and $z\ge0$,
\[
 \PP\big(\log S_w(\lambda_0)>\log C_*+z\big)\le e^{-cz^2}.
\]
In particular $\E\,S_w(\lambda_0)^q\le C(q,b,V)$ for every $q<\infty$.
\end{theoreme}

To differentiate in the energy we need control off the real axis. The real-energy estimate determines the width of a strip in which the transfer grows by at most a fixed factor.\par\nopagebreak[3]
\begin{theoreme}[complex strip]\label{IVD:th:bande}
Let $w\in\cW_V$, $\lambda_0\in\R$ and $S=S_w(\lambda_0)$. For $\lambda=\lambda_r+\ii\nu$ with $\lambda_r\in I(\lambda_0)$, and $y\le x$,
\[
 \|F_w(x,y;\lambda)\|\le S\,e^{|\nu|S(x-y)}.
\]
In particular $\|F_w(x,y;\lambda)\|\le eS$ if $|\nu|\le1/S$. For real $\lambda$ with $|\lambda-\lambda_0|\le\frac12$ and every $k\ge0$, $\ \|\partial_\lambda^kF_w(x,y;\lambda)\|\le e\,k!\,2^k\,S^{k+1}$.
\end{theoreme}

For the spatial estimate we work in the rotating frame. This removes the rapid oscillation associated with the location of the energy interval.\par\nopagebreak[3]
\begin{theoreme}[regularity in position]\label{IVD:th:holder}
There is $C=C(b,V)$ such that, for $w\in\cW_V$, $\lambda_0\in\R$, $p=p(w,\lambda_0)$, $S=S_w(\lambda_0)$, $\lambda=\lambda_r+\ii\nu$ with $\lambda_r\in I(\lambda_0)$ and $|\nu|\le1/S$, and $0\le y\le x\le1$,
\[
 \big\|F^{[p]}_w(x,y;\lambda)-I\big\|\le C\,S\,K_p\,|x-y|^{3/8}.
\]
\end{theoreme}
By the cocycle property, $F^{[p]}_w(x,y)-F^{[p]}_w(x',y)=(F^{[p]}_w(x,x')-I)F^{[p]}_w(x',y)$. Hence, in the frame $p$, the transfer is Hölder of exponent $3/8$ in each of its positions, with a seminorm at most $C\,e\,S^2K_p$, all of whose moments are bounded uniformly in $w$ and $\lambda_0$. Outside this frame, the carrier $D_p$ oscillates at frequency $p$.

\section{The corrected frame}
\begin{proof}[Proof of Lemma~\ref{IVD:lem:rep}]
\emph{(i)} Let $v$ be a bounded potential and
\[
 G(x)=D_p(x)F[v](x,y;\lambda)D_p(y)^{-1},
\]
where $F[v]$ is the transfer of the potential $bv$. Since $D_p'D_p^{-1}=-\ii\pi p\,\sigma_3$ and $D_pQ[v]D_p^{-1}=Q[e_{-p}v]$, $G$ satisfies $G'=(-\ii(\lambda+\pi p)\sigma_3+\ii b\,Q[e_{-p}v])G$ and $G(y)=I$. It is therefore the transfer of the potential $b\,e_{-p}v$ at energy $\lambda+\pi p$. For $v=u_w$, $e_{-p}u_w=\sum_kw_{k+p}g_{k+p}e_k=u_{\tau_pw}\circ\theta_{-p}$. For white noise, this is the gauge covariance $F(x,\lambda+\pi p)=D_p(x)\,F(x,\lambda)\circ\theta_p$, established for real $\lambda$ (proof of Theorem~\ref{IIC:th:rotation}(iii)). It extends to complex $\lambda$ since both sides are entire in $\lambda$.

\emph{(ii)} By the definition of $c$,
\[
 c(\tau_{p+1}w)-c(\tau_pw)=\sum_{n\ne0}\frac{w_{n+p+1}^2-w_{n+p}^2}{4\pi n},\qquad\big|c(\tau_{p+1}w)-c(\tau_pw)\big|\le\frac{V}{4\pi}.
\]
If $w$ is supported in $[-N,N]$, $\tau_pw$ is supported in $[-N-|p|,N+|p|]$, hence $|c(\tau_pw)|\le\frac1{2\pi}(1+\log(N+|p|))$ and $\phi_w(p)\sim\pi p$. Let $p$ be the smallest integer such that $\phi_w(p)\ge-\lambda_0$. Then $\phi_w(p-1)<-\lambda_0$, hence $0\le\lambda_0+\phi_w(p)\le J_0$. For $w\equiv1$, $\phi_w(p)=\pi p$.
\end{proof}

\section{Gaussian tail bounds}
The comparison of two potentials will be asymmetric. We know a bound for the transfer of the first on an event of positive probability. The following lemma controls the second in terms of that bound and the distance between the potentials. A Cameron--Martin shift then lets us enlarge the event.
\begin{lemme}[perturbation]\label{IVD:lem:gron}
Let $v$ and $\tilde v$ be two bounded potentials, $\lambda\in\C$, and $S$ the supremum of $\|F[v](x,y;\lambda)\|$ over $0\le y\le x\le1$. Then, for $y\le x$,
\[
 \|F[\tilde v](x,y;\lambda)\|\le S\,\exp\!\big(b\,S\,\|v-\tilde v\|_{L^1(y,x)}\big).
\]
\end{lemme}
\begin{proof}
By variation of constants,
\[
 F[\tilde v](x,y)=F[v](x,y)+\ii b\int_y^xF[v](x,s)\,Q[\tilde v-v](s)\,F[\tilde v](s,y)\,ds,
\]
and $\|Q[\zeta]\|=|\zeta|$. Hence $\varphi(x)=\|F[\tilde v](x,y)\|$ satisfies $\varphi(x)\le S+bS\int_y^x|\tilde v-v|\,\varphi$, and we conclude by Gronwall's lemma.
\end{proof}
\textbf{Borell's inequality} (\cite{FH20}, Theorem 11.6, in finite dimension). Let $\gamma$ be the standard Gaussian measure on $\R^d$, $\Phi$ its one-dimensional distribution function, and $A$ a Borel set with $\gamma(A)\ge\frac12$. For every $r\ge0$, the set of points at Euclidean distance greater than $r$ from $A$ has measure at most $1-\Phi(r)\le e^{-r^2/2}$.

\begin{proof}[Proof of Theorem~\ref{IVD:th:queue}, finitely supported weights]
Let $p=p(w,\lambda_0)$. By Lemma~\ref{IVD:lem:rep}(i), $S_w(\lambda_0)$ is the supremum of $\|F_{\tau_pw}(x,y;\lambda+\pi p)\|\circ\theta_{-p}$. By Proposition~\ref{IVC:prop:coh} and Corollary~\ref{IVC:cor:conv}(a), applied to the weight $\tau_pw$, and since $|\lambda+\phi_w(p)|\le J_0+1$ on $I(\lambda_0)$,
\begin{equation}\label{IVD:eq:surA}
 S_w(\lambda_0)\le\exp\!\Big(2C_b\,K_p\,\big(2+J_0+K_p^{8/3}\big)^{5/8}\Big).
\end{equation}
Let $K_0=4\sup_w\E(1+\tnorm{\bX^0_w})$, finite by Theorem~\ref{IVB:th:unif}, and $A=\{K_p\le K_0\}$. By Markov's inequality, $\PP(A)\ge3/4$, whatever $w$, $\lambda_0$. On $A$, \eqref{IVD:eq:surA} gives $S_w(\lambda_0)\le C_*$, with $C_*=\exp(2C_bK_0(2+J_0+K_0^{8/3})^{5/8})$, which depends only on $b$ and $V$.

The variables $S_w(\lambda_0)$ and $K_p$ are functions of the $N$ coefficients $g_n$, $n$ in the support of $w$. The first is continuous, and $A$ is closed, since $\tnorm{\cdot}$ is a supremum of continuous functions. Let $g^0\in A$ and $\eta\in\C^N$. The potential $u_w(g^0+\eta)-u_w(g^0)=u_w(\eta)$ has $L^1$ norm at most $(\sum_nw_n^2|\eta_n|^2)^{1/2}\le|\eta|$. By Lemma~\ref{IVD:lem:gron}, applied at each $\lambda\in I(\lambda_0)$,
\[
 S_w(\lambda_0)(g^0+\eta)\le C_*\exp\big(b\,C_*\,|\eta|\big).
\]
The coordinates $\sqrt2\,\Re g_n$, $\sqrt2\,\Im g_n$ are independent standard Gaussians. In these coordinates, the Euclidean distance is $\sqrt2\,|\eta|$. If $\log S_w(\lambda_0)(g)>\log C_*+z$, then $g$ is at distance greater than $r=\sqrt2\,z/(bC_*)$ from $A$. By Borell's inequality, the probability of this is at most $e^{-r^2/2}=\exp(-z^2/(bC_*)^2)$. Finally $\E S^q\le C_*^q\big(1+\int_0^\infty q\,e^{qz}e^{-cz^2}dz\big)$.
\end{proof}
\begin{proof}[Proof of Theorem~\ref{IVD:th:queue}, white noise]
Let $w_m=\un_{[-m,m]}\in\cW_2$, for which $c(w_m)=0$. By Corollary~\ref{IVC:cor:conv}(b), $\sup_{t,|\lambda|\le\Lambda}\|F_{w_m}(t,\lambda)-F(t,\lambda)\|\to0$ in probability, for every $\Lambda$. For two matrices of determinant $1$, $\|A^{-1}-B^{-1}\|=\|A-B\|$, since $A^{-1}=JA^TJ^{-1}$ with $J$ unitary. Hence $F_{w_m}(x,y;\lambda)=F_{w_m}(x,\lambda)F_{w_m}(y,\lambda)^{-1}$ converges likewise to $F(x,y;\lambda)$, uniformly in $(x,y)$ and in $\lambda\in I(\lambda_0)$, and $S_{w_m}(\lambda_0)\to S_1(\lambda_0)$ in probability. For $\epsilon>0$,
\[
 \PP\big(S_1(\lambda_0)>C_*e^z\big)\le\PP\big(S_{w_m}(\lambda_0)>C_*e^z-\epsilon\big)+\PP\big(|S_{w_m}(\lambda_0)-S_1(\lambda_0)|\ge\epsilon\big).
\]
We let $m$ tend to infinity, then $\epsilon$ to zero. The bound of the previous case, with $V=2$, is continuous in $z$, so it passes to the limit. The constants of the theorem are therefore those of $\max(V,2)$.
\end{proof}

\section{Complex strip}

We compare the transfers at two energies by integrating the difference of the generators. This gives a pathwise estimate even when one of the energies is complex.\par\nopagebreak[3]
\begin{lemme}[variation in energy]\label{IVD:lem:var}
For $w\in\cW_V$, $\lambda,\tilde\lambda\in\C$ and $y\le x$, almost surely,
\[
 F_w(x,y;\lambda)-F_w(x,y;\tilde\lambda)=-\ii(\lambda-\tilde\lambda)\int_y^xF_w(x,s;\tilde\lambda)\,\sigma_3\,F_w(s,y;\lambda)\,ds .
\]
\end{lemme}
\begin{proof}
For a bounded potential the identity follows by variation of constants, since the generators at energies $\lambda$ and $\tilde\lambda$ differ by $-\ii(\lambda-\tilde\lambda)\sigma_3$. We apply it first to the step potentials $b\,u_n$. For fixed $(x,y,s,\lambda,\tilde\lambda)$, Theorem~\ref{IIC:th:complexe}(i) gives $F_n(x,s;\tilde\lambda)\to F(x,s;\tilde\lambda)$ and $F_n(s,y;\lambda)\to F(s,y;\lambda)$ in $L^2(\mu)$.

To pass to the limit in the product, subtract and add the product with only the first factor replaced by its limit. Cauchy--Schwarz gives convergence in $L^1(\mu)$. The second-moment bound in the proof of that theorem is uniform in $n$ and $s$, so dominated convergence gives convergence of the integral in $L^1(\mu)$. We obtain the identity almost surely for each $(x,y,\lambda,\tilde\lambda)$. Taking a countable dense set and using continuity of the chosen versions gives the identity simultaneously for all parameter values.
\end{proof}
\begin{proof}[Proof of Theorem~\ref{IVD:th:bande}]
With $\tilde\lambda=\lambda_r$ and $\lambda=\lambda_r+\ii\nu$, Lemma~\ref{IVD:lem:var} gives, for $\varphi(x)=\|F_w(x,y;\lambda)\|$, $\ \varphi(x)\le S+|\nu|S\int_y^x\varphi$. The first bound then follows from Gronwall's lemma. Let $\lambda$ be real with $|\lambda-\lambda_0|\le\frac12$. The disc of center $\lambda$ and radius $1/(2S)\le\frac12$ consists of energies with real part in $I(\lambda_0)$ and imaginary part at most $1/S$ in modulus, where $\|F_w\|\le eS$. Since $F_w(x,y;\cdot)$ is entire, Cauchy's inequalities give $\|\partial_\lambda^kF_w\|\le k!\,(2S)^k\,eS$.
\end{proof}

\section{Regularity in position}
\begin{lemme}[two points]\label{IVD:lem:deux}
Let $w\in\cW_V$, $\lambda$ real, $p\in\Z$, $\lambda'=\lambda+\phi_w(p)$, and $0\le a<a+h\le1$. For all $\psi_1\in\R$ and $\tau\in[0,1]$,
\[
 F^{[p]}_w(a+h\tau,a;\lambda)\,e(\psi_1)=e^{l(\tau)}\,e(\psi(\tau)),
\]
where $(\psi,l)$ is the solution of the polar equation driven by the restricted and rescaled path $(\bX^{[p]})^{(a,h)}$ at energy $h\lambda'$, starting from $(\psi_1,0)$.
\end{lemme}
\begin{proof}
Let $\Phi=\Phi^{\bX^{[p]}}_{\lambda'}$. By Lemma~\ref{IVD:lem:rep}(i) and Part \partref{IV-C} (Proposition~\ref{IVC:prop:coh} for a weight, Theorem~\ref{IVC:th:id} for white noise, applied after the shift $\theta_{-p}$), $F^{[p]}_w(t,0;\lambda)e(\psi_0)=e^{l_0(t)}e(\psi_0(t))$ with $(\psi_0(\cdot),l_0(\cdot))=\Phi(\cdot\,;\psi_0)$. The map $\psi_0\mapsto\psi_0(a)$ is continuous (Theorem~\ref{IVC:th:stab}) and commutes with the addition of $\pi$. It is therefore surjective. Let $\psi_0$ be such that $\psi_0(a)=\psi_1$. By the cocycle property, $F^{[p]}_w(t,a;\lambda)e(\psi_1)=e^{-l_0(a)}F^{[p]}_w(t,0;\lambda)e(\psi_0)=e^{l_0(t)-l_0(a)}e(\psi_0(t))$. Finally $\tau\mapsto(\psi_0(a+h\tau),\,l_0(a+h\tau)-l_0(a))$ is the stated solution (Part \partref{IV-C}, beginning of \S\ref{IVC:sec:stability}, and Theorem~\ref{IVC:th:ex}).
\end{proof}
\begin{proof}[Proof of Theorem~\ref{IVD:th:holder}]
Let $h=x-y$, $K=K_p$, and first $\lambda$ real in $I(\lambda_0)$, so that $|\lambda'|\le J_0+1$. Let $h_0=\min\big(K^{-8/3},(J_0+1)^{-1}\big)$.

If $h\le h_0$, the path $(\bX^{[p]})^{(y,h)}$ has norm at most $h^{3/8}K\le1$, and $|h\lambda'|\le1$. By Lemma~\ref{IVD:lem:deux} and Lemma~\ref{IVC:lem:pas}, for every $\psi_1$, $\ |l(1)|+|\psi(1)-\psi_1|\le C_bh^{3/8}K+h(J_0+1)$. Hence $|F^{[p]}_w(x,y;\lambda)e(\psi_1)-e(\psi_1)|=\sqrt2\,|e^{l(1)+\ii\psi(1)}-e^{\ii\psi_1}|\le C(b,V)\,K\,h^{3/8}$, and Lemma~\ref{IVC:lem:norme} gives $\|F^{[p]}_w(x,y;\lambda)-I\|\le C(b,V)\,K\,h^{3/8}$.

If $h>h_0$, $\|F^{[p]}_w(x,y;\lambda)-I\|\le1+S\le(1+S)(h/h_0)^{3/8}\le(1+S)\big(K+(J_0+1)^{3/8}\big)h^{3/8}$.

For $\lambda=\lambda_r+\ii\nu$ with $|\nu|\le1/S$, Lemma~\ref{IVD:lem:var}, conjugated by $D_p$ which commutes with $\sigma_3$, and Theorem~\ref{IVD:th:bande} give $\|F^{[p]}_w(x,y;\lambda)-F^{[p]}_w(x,y;\lambda_r)\|\le|\nu|\,h\,S\cdot eS\le eS\,h$. Since $S,K\ge1$, the three bounds are at most $C\,S\,K\,h^{3/8}$.
\end{proof}

\medskip\noindent The concentration inequality used here is Theorem~11.6 of Friz and Hairer~\cite{FH20}, due to Borell~\cite{Bor75} and Sudakov and Tsirelson~\cite{ST74}.

\endgroup

\begingroup
\providecommand{\ii}{}\renewcommand{\ii}{\mathrm i}
\providecommand{\E}{}\renewcommand{\E}{\mathbb E}
\providecommand{\PP}{}\renewcommand{\PP}{\mathbb P}
\providecommand{\R}{}\renewcommand{\R}{\mathbb R}
\providecommand{\C}{}\renewcommand{\C}{\mathbb C}
\providecommand{\Z}{}\renewcommand{\Z}{\mathbb Z}
\providecommand{\bX}{}\renewcommand{\bX}{\mathbf X}
\providecommand{\bW}{}\renewcommand{\bW}{\mathbf W}
\providecommand{\cW}{}\renewcommand{\cW}{\mathcal W}
\providecommand{\bk}{}\renewcommand{\bk}[1]{\langle#1\rangle}
\providecommand{\un}{}\renewcommand{\un}{\mathbf 1}
\providecommand{\tnorm}{}\renewcommand{\tnorm}[1]{|\!|\!|#1|\!|\!|}
\renewcommand{\Im}{\operatorname{Im}}
\renewcommand{\Re}{\operatorname{Re}}
\ivlevels
\debutpartie{IV-E}{Localization and convergence of the spectral data}{1}
\noindent We now locate a gap after translating its rank to the origin and correcting the energy. Monotonicity of the rotation locates the Dirichlet value, and control of the transfer separates the gap from its neighbours. We need separation between adjacent gaps even when the two endpoints of a single gap are arbitrarily close.

\section{Location and separation of the spectral points}
We keep the notation of Parts \partref{IV-B} to \partref{IV-D}: class $\cW_V$ of weights, to which white noise $w\equiv1$ belongs; transfers $F_w(x,y;\lambda)$; translations $\tau_pw$; shifts $\theta_p$; windows $I(\lambda_0)$ and suprema $S_w(\lambda_0)$; $e(\psi)=(e^{\ii\psi},e^{-\ii\psi})^T$. As in Part \partref{II-C}, $e_\gamma=e(\gamma/2)$ and $T_w(\lambda)=F_w(1,0;\lambda)$.

\textbf{Rotation and data.} For real $\lambda$, we write $F_w(x,0;\lambda)e_\gamma=r_\gamma\,e(\psi_\gamma)$, with $\psi_\gamma$ continuous in $(x,\lambda,\gamma)$ and $\psi_\gamma(0,\lambda)=\gamma/2$. The rotation is $D^w(\lambda,\gamma)=2\psi_\gamma(1,\lambda)-\gamma$. We set $\vartheta^w(\lambda)=D^w(\lambda,0)$, $D^{w,+}=\max_\gamma D^w$ and $D^{w,-}=\min_\gamma D^w$. For $i\in\Z$, the data of rank $i$ are defined by
\[
 \vartheta^w(\mu_i^w)=D^{w,+}(\lambda_i^{w,+})=D^{w,-}(\lambda_i^{w,-})=-2\pi i,\qquad T_w(\mu^w_i)\,e_0=\rho^w_i\,e_0,\qquad l^w_i=\log|\rho^w_i| .
\]
For white noise these are the data of Part \partref{II-C}, and the superscript $w$ is omitted. For a finitely supported weight, the potential is bounded, and these definitions make sense by Lemma~\ref{IVE:lem:borne}.

\textbf{Origin and window of rank $i$.} For $w\in\cW_V$ and $i\in\Z$, we set
\[
 o_i=\pi i+2b^2c(\tau_{-i}w),\qquad\bX^{\bk i}=\bX^0_{\tau_{-i}w}\circ\theta_i,\qquad K_i=1+\tnorm{\bX^{\bk i}}.
\]
These are the opposite of $\phi_w(-i)$, the path $\bX^{[-i]}$ and its norm, in the notation of Part \partref{IV-D}. The law of $K_i$ is that of $1+\tnorm{\bX^0_{\tau_{-i}w}}$, and $\|K_i\|_{L^q}\le C_q$. For white noise, $o_i=\pi i$. Let $C_1=C_1(b)$ be the constant of Theorem~\ref{IVE:th:loc}, and
\[
 W_i=\big\{\lambda\in\R:\ |\lambda-o_i|\le C_1K_i^{8/3}+2\big\},\qquad A_i=\sup\big\{\|F_w(x,y;\lambda)\|:\ \lambda\in W_i,\ 0\le y\le x\le1\big\}.
\]
\begin{theoreme}[localization]\label{IVE:th:loc}
There is $C_1=C_1(b)$ such that, for all $w\in\cW_V$ and $i\in\Z$,
\[
 |\mu^w_i-o_i|\le C_1K_i^{8/3},\qquad|\lambda^{w,\pm}_i-o_i|\le C_1K_i^{8/3}.
\]
\end{theoreme}
The gap of rank $i$ and its Dirichlet value therefore lie in $W_i$, with a margin of $2$. The origin $o_i$ deviates from $\pi i$ by a deterministic amount, of order $\log m$ at the edge of a frequency window of size $m$.
\begin{theoreme}[majorant]\label{IVE:th:maj}
For every $q<\infty$, $\ \E A_i^q\le C(q,b,V)$, uniformly in $w\in\cW_V$ and $i\in\Z$.
\end{theoreme}

We can now quantify the strict monotonicity used to label the gaps in Part~\partref{II-C}. The lower bound on the slope will control how far a level crossing can move under a perturbation.\par\nopagebreak[3]
\begin{theoreme}[quantified monotonicity]\label{IVE:th:mono}
For $w\in\cW_V$, $i\in\Z$, $\lambda\in W_i$ and $\gamma\in\R$: $\ A_i^{-1}\le r_\gamma(1,\lambda)\le A_i$, and
\[
 2A_i^{-4}\le-\partial_\lambda D^w(\lambda,\gamma)\le2A_i^4,\qquad A_i^{-2}\le1+\partial_\gamma D^w(\lambda,\gamma)\le A_i^2 .
\]
\end{theoreme}

Applied at the Dirichlet value and at the two edges, these estimates control both the location of the crossing and the separation from the neighbouring gaps.\par\nopagebreak[3]
\begin{corollaire}\label{IVE:cor:donnees}
For $w\in\cW_V$ and $i\in\Z$:
\begin{resultitems}
\item[\textup{(a)}] we have $|l^w_i|\le\log A_i$, and $|\vartheta^w(\lambda)+2\pi i|\ge2A_i^{-4}|\lambda-\mu^w_i|$ for $\lambda\in W_i$;
\item[\textup{(b)}] the neighbouring bands have a width bounded from below: $\lambda^{w,-}_{i+1}-\lambda^{w,+}_i\ge(eA_i^2)^{-1}$ and $\lambda^{w,-}_i-\lambda^{w,+}_{i-1}\ge(eA_i^2)^{-1}$;
\item[\textup{(c)}] for every $q<\infty$, the $L^q$ norms of $\mu^w_i-o_i$, $\lambda^{w,\pm}_i-o_i$, $l^w_i$ and of the inverse width of the two neighbouring bands are at most $C(q,b,V)$.
\end{resultitems}
\end{corollaire}

We have so far allowed the rank to vary. We now fix it and remove the Fourier filter, keeping track of the energy shift caused by the area correction.\par\nopagebreak[3]
\begin{theoreme}[convergence at fixed rank]\label{IVE:th:conv}
Let $i\in\Z$, $V\ge0$, $q<\infty$ and $\epsilon>0$. There is $m_0$ such that, for every $m\ge m_0$ and every weight $w\in\cW_V$ equal to $1$ on $[-m,m]$, with $\delta_w=2b^2c(w)$,
\[
 \big\|\mu^w_i-\delta_w-\mu_i\big\|_{L^q}+\big\|\lambda^{w,\pm}_i-\delta_w-\lambda^\pm_i\big\|_{L^q}+\big\|l^w_i-l_i\big\|_{L^q}\le\epsilon .
\]
Moreover $|c(\tau_{-i}w)-c(w)|\le|i|/(m-|i|)$ for $m>|i|$.
\end{theoreme}
Thus, at fixed rank, the data of the filtered noise converge to those of white noise, uniformly in the shape of the filter outside $[-m,m]$, provided the energies are read from the origin $\delta_w$. For an even filter, $\delta_w=0$.

\section{Bounded potentials}
\begin{lemme}\label{IVE:lem:borne}
Let $v$ be a bounded potential on $[0,1]$, $F[v](x,\lambda)$ the transfer of the potential $bv$ from $0$, and $T=F[v](1,\cdot)$. The following statements of Part \partref{II-C} hold for $F[v]$: Theorem~\ref{IIC:th:rotation}(i),(ii),(iv), on the rotation, and Theorem~\ref{IIC:th:lacunes}(i)--(iii), on the gaps and Dirichlet values. In particular, for real $\lambda$,
\begin{equation}\label{IVE:eq:dlam}
 \partial_\lambda D(\lambda,\gamma)=-\frac1{r_\gamma(1,\lambda)^2}\int_0^1\big|F[v](x,\lambda)\,e_\gamma\big|^2dx .
\end{equation}
\end{lemme}
\begin{proof}
The proofs of Part \partref{II-C} use only three properties of the transfer. \emph{(a)} The matrix $F[v](x,\lambda)$ is continuous in $(x,\lambda)$, entire in $\lambda$, of determinant $1$, and $F[v](x,\lambda)=\sigma_1\overline{F[v](x,\bar\lambda)}\sigma_1$. This is classical for a linear equation with bounded coefficients. \emph{(b)} For real $\lambda$, $\ii\,T^*\sigma_3\,\partial_\lambda T=\int_0^1F[v](x,\lambda)^*F[v](x,\lambda)\,dx$. Indeed, by variation of constants (Lemma~\ref{IVD:lem:var}), $\partial_\lambda T=-\ii\int_0^1T\,F(x)^{-1}\sigma_3F(x)\,dx$, and $F^*\sigma_3F=\sigma_3$ gives $T^*\sigma_3T=\sigma_3$ and $\sigma_3F^{-1}\sigma_3=F^*$. \emph{(c)} We have $\vartheta(\lambda)/\lambda\to-2$ as $\lambda\to\pm\infty$. Indeed, by equation~\eqref{IVC:eq:edo}, $|\psi_\gamma(1,\lambda)-\gamma/2+\lambda|\le b\|v\|_{L^1}$, hence $|D(\lambda,\gamma)+2\lambda|\le2b\|v\|_{L^1}$.
\end{proof}

\section{Localization and majorant}
\begin{lemme}[rotation in the frame]\label{IVE:lem:rot}
Let $w\in\cW_V$, $p\in\Z$, $\lambda$ real and $\gamma\in\R$, and $(\tilde\psi,\tilde l)$ the solution of the polar equation driven by $\bX^0_{\tau_pw}\circ\theta_{-p}$ at energy $\lambda+\pi p-2b^2c(\tau_pw)$, starting from $(\gamma/2,0)$. Then, for every $x$,
\[
 \psi_\gamma(x,\lambda)=\tilde\psi(x)+\pi px,\qquad r_\gamma(x,\lambda)=e^{\tilde l(x)},\qquad D^w(\lambda,\gamma)=2\tilde\psi(1)-\gamma+2\pi p .
\]
\end{lemme}
\begin{proof}
By Lemma~\ref{IVD:lem:rep}(i), $F_w(x,0;\lambda)=D_p(x)^{-1}\,\big[F_{\tau_pw}(x,0;\lambda+\pi p)\circ\theta_{-p}\big]$. By Part \partref{IV-C} (Proposition~\ref{IVC:prop:coh} for a weight, Theorem~\ref{IVC:th:id} for white noise), the bracket maps $e_\gamma$ to $e^{\tilde l(x)}e(\tilde\psi(x))$. Finally $D_p(x)^{-1}e(\psi)=e(\psi+\pi px)$, and the two lifts of the angle are continuous and equal at $x=0$.
\end{proof}
\begin{proof}[Proof of Theorem~\ref{IVE:th:loc}]
Let $\lambda$ be one of the three points. There is $\gamma$ such that $D^w(\lambda,\gamma)=-2\pi i$. We apply Lemma~\ref{IVE:lem:rot} with $p=-i$. The path is $\bX^{\bk i}$, the energy is $\lambda'=\lambda-o_i$, and $\tilde\psi(1)=\gamma/2$. By Theorem~\ref{IVC:th:borne}, with $K=K_i$,
\[
 |\lambda'|=\big|\tilde\psi(1)-\gamma/2+\lambda'\big|\le C_b\,K\,\big(1+|\lambda'|+K^{8/3}\big)^{5/8}.
\]
If $|\lambda'|\ge K^{8/3}$, then $1+|\lambda'|+K^{8/3}\le3|\lambda'|$, hence $|\lambda'|^{3/8}\le3^{5/8}C_bK$ and $|\lambda'|\le(3^{5/8}C_b)^{8/3}K^{8/3}$. The theorem holds with $C_1=\max\big(1,(3^{5/8}C_b)^{8/3}\big)$.
\end{proof}
\begin{proof}[Proof of Theorem~\ref{IVE:th:maj}]
Let $N_i=\lceil\frac12C_1K_i^{8/3}\rceil+1$. The intervals $I(o_i+2k)$, $|k|\le N_i$, cover $W_i$, hence $A_i\le\max_{|k|\le N_i}S_w(o_i+2k)$. The energies $o_i+2k$ are deterministic. By the Cauchy--Schwarz inequality and Theorem~\ref{IVD:th:queue},
\[
 \E A_i^q\le\sum_{k\in\Z}\E\big[S_w(o_i+2k)^q\,\un_{N_i\ge|k|}\big]\le C(2q,b,V)^{1/2}\sum_{k\in\Z}\PP(N_i\ge|k|)^{1/2},
\]
and $\PP(N_i\ge|k|)\le\E N_i^4/k^4$, where $\E N_i^4$ is bounded uniformly by the moments of $K_i$.
\end{proof}

\section{Monotonicity and isolation}
\begin{proof}[Proof of Theorem~\ref{IVE:th:mono}]
Let $\lambda\in W_i$. Since $\det F_w=1$, $\|F_w(x,0;\lambda)^{-1}\|=\|F_w(x,0;\lambda)\|\le A_i$, hence $\sqrt2\,A_i^{-1}\le|F_w(x,0;\lambda)e_\gamma|\le\sqrt2\,A_i$ for every $x$. At $x=1$ this norm equals $\sqrt2\,r_\gamma(1,\lambda)$, hence the bounds on $r_\gamma$. Formula \eqref{IVE:eq:dlam}, valid for a weight by Lemma~\ref{IVE:lem:borne} and for white noise by Theorem~\ref{IIC:th:rotation}(i), gives $2A_i^{-2}/A_i^2\le-\partial_\lambda D^w\le2A_i^2\cdot A_i^2$.

For the derivative in $\gamma$, let $T=T_w(\lambda)$ and $v(\gamma)=Te_\gamma=r\,e(\psi)$, with $r=r_\gamma(1,\lambda)$ and $\psi=\psi_\gamma(1,\lambda)$. On the one hand $v^*\sigma_3\partial_\gamma v=2\ii r^2\partial_\gamma\psi$. On the other hand $\partial_\gamma e_\gamma=\frac\ii2\sigma_3e_\gamma$ and $T^*\sigma_3T=\sigma_3$, hence $v^*\sigma_3\partial_\gamma v=\frac\ii2\,e_\gamma^*\sigma_3\sigma_3e_\gamma=\ii$. Thus $1+\partial_\gamma D^w=2\partial_\gamma\psi=r^{-2}$.
\end{proof}
\begin{proof}[Proof of Corollary~\ref{IVE:cor:donnees}]
\emph{(a)} We have $|\rho^w_i|=r_0(1,\mu^w_i)$ and $\mu^w_i\in W_i$. The lower bound on $|\vartheta^w+2\pi i|$ comes from $\vartheta^w(\mu_i^w)=-2\pi i$ and from $-\partial_\lambda\vartheta^w\ge2A_i^{-4}$ on the interval $W_i$.

\emph{(b)} At the two ends of the band $[\lambda^{w,+}_i,\lambda^{w,-}_{i+1}]$, the trace $\Delta_w=\operatorname{tr}T_w$ equals $2(-1)^i$ and $2(-1)^{i+1}$ (Theorem~\ref{IIC:th:lacunes}(ii), and Lemma~\ref{IVE:lem:borne}). Let $\lambda\in[\lambda^{w,+}_i,\lambda^{w,+}_i+1]$. By Theorem~\ref{IVE:th:loc}, $I(\lambda)\subset W_i$, hence $S_w(\lambda)\le A_i$, and Theorem~\ref{IVD:th:bande} gives $|\Delta_w'(\lambda)|\le2\|\partial_\lambda T_w(\lambda)\|\le4eA_i^2$. If the band has width $\delta\le1$, then $4\le4eA_i^2\,\delta$. The other band is handled in the same way.

\emph{(c)} By Theorems~\ref{IVE:th:loc} and~\ref{IVE:th:maj}, the moments of $K_i$, and $\log A_i\le A_i$.
\end{proof}

\section{Convergence at fixed rank}
\begin{proof}[Proof of Theorem~\ref{IVE:th:conv}]
\emph{Origins.} Let $m>|i|$. We have $c(\tau_{-i}w)-c(w)=\frac1{4\pi}\big(\sum_{k\ne-i}\frac{w_k^2}{k+i}-\sum_{k\ne0}\frac{w_k^2}k\big)$. For $|k|\le m$, where $w_k=1$, the difference of the two sums is $\sum_{j=m-|i|+1}^{m+|i|}\pm\frac1j$, of modulus at most $2|i|/(m-|i|)$. For $|k|>m$, the general term is $-w_k^2\,i/(k(k+i))$, and $\sum_{|k|>m}|i|/(|k|(|k|-|i|))\le2|i|/(m-|i|)$. This gives the last assertion.

\emph{Deviation of the rotations.} Let $G_w(x,\lambda)=F_w(x,0;\lambda+\delta_w)$, whose rotation is $\tilde D^w(\lambda,\gamma)=D^w(\lambda+\delta_w,\gamma)$ and whose data of rank $i$ are $\tilde\mu_i^w=\mu^w_i-\delta_w$, $\tilde\lambda^{w,\pm}_i=\lambda^{w,\pm}_i-\delta_w$ and $l^w_i$. By Lemma~\ref{IVE:lem:rot} with $p=0$, $G_w$ is driven by $\bX^0_w$ at energy $\lambda$, and $F$ by $\bW$ at the same energy. Let $K=1+\tnorm{\bX^0_w}+\tnorm{\bW}$ and $\Lambda\ge1$. By Theorem~\ref{IVC:th:stab}, for $|\lambda|,|\tilde\lambda|\le\Lambda$ and every $\gamma$,
\begin{equation}\label{IVE:eq:eta}
 \big|\tilde D^w(\lambda,\gamma)-D(\tilde\lambda,\gamma)\big|+\big|\log\tilde r^{\,w}_\gamma(1,\lambda)-\log r_\gamma(1,\tilde\lambda)\big|\le E\,\big(\rho(\bX^0_w,\bW)+|\lambda-\tilde\lambda|\big),
\end{equation}
with $E=3\exp\big(C_b(1+\Lambda+K^{8/3})\big)$.

\emph{Stability of the level crossings.} Fix $\varepsilon\in(0,1]$ and let $A_i$ be the white-noise majorant at rank $i$. Suppose $|\mu_i|+|\lambda^\pm_i|+1\le\Lambda$ and $E\,\rho(\bX^0_w,\bW)<2A_i^{-4}\varepsilon$. We compare the rotations at the two ends of the interval of radius $\varepsilon$ about the Dirichlet value. By Theorem~\ref{IVE:th:mono} for white noise we have $\vartheta(\mu_i+\varepsilon)\le-2\pi i-2A_i^{-4}\varepsilon$, so \eqref{IVE:eq:eta} gives $\tilde\vartheta^w(\mu_i+\varepsilon)<-2\pi i$. At the other endpoint we obtain $\tilde\vartheta^w(\mu_i-\varepsilon)>-2\pi i$. Since $\tilde\vartheta^w$ is decreasing, its crossing lies between these two points, giving $|\tilde\mu^w_i-\mu_i|<\varepsilon$.

Taking an extremum over the initial direction does not increase the uniform error. The same argument for $D^\pm$ and $\tilde D^{w,\pm}$ therefore gives $|\tilde\lambda^{w,\pm}_i-\lambda^\pm_i|<\varepsilon$. Finally apply \eqref{IVE:eq:eta} with $\lambda=\tilde\mu^w_i$, $\tilde\lambda=\mu_i$ and $\gamma=0$ to obtain $\ |l^w_i-l_i|\le E\,(\rho(\bX^0_w,\bW)+\varepsilon)\le3E\varepsilon$.

\emph{Uniformity in the filter.} Let $\mathcal B$ be the event defined by $|\mu_i|+|\lambda_i^\pm|+1\le\Lambda$, $A_i\le a_0$ and $K\le K_0$. On $\mathcal B$ the three errors are bounded by $3E_0\varepsilon$, where $E_0=3e^{C_b(1+\Lambda+K_0^{8/3})}$, provided $\rho(\bX^0_w,\bW)<2a_0^{-4}\varepsilon/E_0$. First make $\PP(\mathcal B^c)$ arbitrarily small, uniformly in $w$, by choosing $\Lambda$, $a_0$ and $K_0$ sufficiently large. This follows from Corollary~\ref{IVE:cor:donnees}(c) for white noise, Theorem~\ref{IVE:th:maj} and Theorem~\ref{IVB:th:unif}. With these constants fixed we can choose $\varepsilon$ to make the deterministic error as small as desired. Theorem~\ref{IVB:th:lim}(iii) gives $\PP(\rho(\bX^0_w,\bW)\ge x)\le Cm^{-1/20}/x$. Applying this bound at the resulting fixed positive threshold shows that all three errors converge to $0$ in probability as $m\to\infty$, uniformly in $w$.

\emph{Moments.} By Corollary~\ref{IVE:cor:donnees}(c) and the bound on the origins, the three deviations are bounded in $L^{2q}$, uniformly in $w$ and $m>2|i|$. For a variable $X$, $\E|X|^q\le\varepsilon^q+\|X\|_{L^{2q}}^q\,\PP(|X|>\varepsilon)^{1/2}$, which completes the proof.
\end{proof}

\endgroup

\begingroup
\providecommand{\ii}{}\renewcommand{\ii}{\mathrm i}
\providecommand{\E}{}\renewcommand{\E}{\mathbb E}
\providecommand{\R}{}\renewcommand{\R}{\mathbb R}
\providecommand{\C}{}\renewcommand{\C}{\mathbb C}
\providecommand{\Z}{}\renewcommand{\Z}{\mathbb Z}
\providecommand{\cW}{}\renewcommand{\cW}{\mathcal W}
\providecommand{\fJ}{}\renewcommand{\fJ}{\mathfrak J}
\providecommand{\fM}{}\renewcommand{\fM}{\mathfrak M}
\providecommand{\sT}{}\renewcommand{\sT}{\mathsf T}
\providecommand{\sd}{}\renewcommand{\sd}{\mathsf d}
\providecommand{\bk}{}\renewcommand{\bk}[1]{\langle#1\rangle}
\providecommand{\un}{}\renewcommand{\un}{\mathbf 1}
\renewcommand{\Im}{\operatorname{Im}}
\renewcommand{\Re}{\operatorname{Re}}
\ivlevels
\ivheading{From single gaps to functions of several gaps}
\debutpartie{IV-F}{Derivatives of the spectral data}{1}
\noindent The estimates of Part~\partref{IV-E} locate a gap. To apply the criterion of Part~\partref{III-B} we must also follow its response to a change in the potential. Differentiating a transfer inserts a matrix at a prescribed position. Near gap $i$ we separate the oscillation at frequency $i$ from an envelope that is regular on each region of fixed spatial order. Individual endpoints can become singular when a gap closes. Contour integrals give regular formulas for the center and the squared half-width even in this case.

\section{Setting and statement}
We keep the notation of Parts \partref{IV-D} and \partref{IV-E}: class $\cW_V$; for a weight $w$ and a rank $i$, origin $o_i$, majorants $K_i$ and $A_i$, window $W_i$; transfers $F_w$, and $F^{[p]}_w(x,y;\lambda)=D_p(x)F_w(x,y;\lambda)D_p(y)^{-1}$. For a bounded potential $v$, $F[v](x,y;\lambda)$ is the transfer of the potential $bv$, $T[v]=F[v](1,0;\cdot)$, and the data of rank $i$ of $v$ are $\mu_i[v]$, $\lambda^\pm_i[v]$, $\rho_i[v]$ (Lemma~\ref{IVE:lem:borne}). We write $l_i=\log|\rho_i|$, $t_i=\frac12(\lambda_i^++\lambda_i^-)$ and $\varrho_i=\frac14(\lambda_i^+-\lambda_i^-)^2$.

\subsection{Jets}
A \emph{functional} is a complex-valued function $\Phi$ of bounded potentials. It is \emph{smooth at $v$} if, for all trigonometric polynomials $f_1,\dots,f_n$, the function $t\mapsto\Phi[v+\sum_\nu t_\nu f_\nu]$ is defined and of class $C^\infty$ near $0\in\R^n$. We then set
\[
 D^n\Phi[v](f_1,\dots,f_n)=\partial_{t_1}\cdots\partial_{t_n}\Phi\big[v+\textstyle\sum_\nu t_\nu f_\nu\big]\Big|_{t=0}.
\]
For a sign $\sigma=\pm$, $f^+=f$ and $f^-=\bar f$. A \emph{chamber} of $[0,1]^n$ is the set of $x$ such that $x_{\tau(1)}<\dots<x_{\tau(n)}$, for a permutation $\tau$. We write $|x-x'|=\max_\nu|x_\nu-x'_\nu|$.
\begin{definition}[class $\fJ_i$]\label{IVF:def:J}
Let $i\in\Z$, $n_0\ge0$, $\fM\ge1$ and $v$ a bounded potential. We write $\fJ_i(n_0,\fM;v)$ for the set of functionals $\Phi$ smooth at $v$, with $|\Phi[v]|\le\fM$, such that for every $1\le n\le n_0$ and every $\sigma\in\{\pm\}^n$ there is a measurable function $E_\sigma$ on $[0,1]^n$, the \emph{envelope}, with the following properties.
\begin{resultitems}
\item[\textup{(i)}] We have $|E_\sigma(x)|\le\fM$, and $|E_\sigma(x)-E_\sigma(x')|\le\fM\,|x-x'|^{3/8}$ if $x$ and $x'$ lie in the same chamber;
\item[\textup{(ii)}] for all trigonometric polynomials $f_1,\dots,f_n$,
\[
 D^n\Phi[v](f_1,\dots,f_n)=\sum_\sigma\int_{[0,1]^n}e^{2\pi\ii\,i\sum_\nu\sigma_\nu x_\nu}\,E_\sigma(x)\,\prod_\nu f_\nu^{\sigma_\nu}(x_\nu)\,dx .
\]
\end{resultitems}
\end{definition}
The kernel of the derivative of order $n$ is thus a carrier $e^{2\pi\ii\,i\sum\sigma_\nu x_\nu}$ multiplied by a regular envelope. For a matrix-valued functional, the condition applies entrywise.

\subsection{Statement}
\begin{theoreme}\label{IVF:th:princ}
For every $n_0\ge1$ there are $C=C(n_0,b)$ and $\kappa=\kappa(n_0)$ such that, for every finitely supported weight $w\in\cW_V$, every $i\in\Z$ and every realization, the functionals
\[
 \mu_i-o_i,\qquad l_i,\qquad t_i-o_i,\qquad\varrho_i
\]
belong to $\fJ_i(n_0,\fM_i;u_w)$, with $\fM_i=C\,(A_iK_i)^\kappa$. In particular $\|\fM_i\|_{L^q}\le C(n_0,q,b,V)$ for every $q<\infty$, uniformly in $w$ and $i$.
\end{theoreme}
The derivatives are taken with respect to the potential, after the filter. The directions $f_\nu$ are arbitrary trigonometric polynomials.

\section{Calculus on the class \texorpdfstring{$\fJ_i$}{J(i)}}
The following four lemmas are deterministic. A \emph{holomorphic family} on an open set $U\subset\C$ is a family of functionals $\Phi(\lambda)$, $\lambda\in U$, such that $(\lambda,t)\mapsto\Phi(\lambda)[v+\sum t_\nu f_\nu]$ is of class $C^\infty$ on $U\times\{|t|<\epsilon\}$ and holomorphic in $\lambda$, for all $f_1,\dots,f_n$. The $\partial_\lambda^k\Phi(\lambda)$ are then functionals smooth at $v$.
\begin{lemme}[composition]\label{IVF:lem:comp}
Let $\Phi_1,\dots,\Phi_k\in\fJ_i(n_0,\fM;v)$, $z=(\Phi_j[v])_j\in\C^k$, and $\varphi$ a function of class $C^\infty$ near $z$, whose real partial derivatives of order $\le n_0$ at $z$ have modulus at most $L\ge1$. Then $\varphi(\Phi_1,\dots,\Phi_k)\in\fJ_i(n_0,C_{n_0,k}L\,\fM^{n_0};v)$. In particular the sum, the product and the conjugates of elements of $\fJ_i(n_0,\fM;v)$ lie in $\fJ_i(n_0,C_{n_0}\fM^2;v)$.
\end{lemme}
\begin{proof}
The conjugate $\bar\Phi$ has envelopes $\overline{E_{-\sigma}}$, since the carrier of $\sigma$ is the conjugate of that of $-\sigma$. By the chain rule, $D^n(\varphi\circ\Phi)[v](f_1,\dots,f_n)$ is the sum, over the partitions $\pi$ of $\{1,\dots,n\}$ and over the choice, for each block $B$, of one of the $2k$ functionals $\Phi_j,\bar\Phi_j$, of the product of a partial derivative of order $|\pi|$ of $\varphi$ at $z$ by $\prod_BD^{|B|}\Phi_{(B)}[v](f_B)$. Each position belongs to a single block. Hence the product of the carriers is the carrier of $\sigma$, and the envelope is $\prod_BE^{(B)}_{\sigma_B}(x_B)$. It is bounded by $\fM^{|\pi|}$. If $x,x'$ lie in the same chamber, so do $x_B,x'_B$, hence the product varies by at most $|\pi|\,\fM^{|\pi|}|x-x'|^{3/8}$.
\end{proof}

The spectral parameter at which we evaluate the transfer may itself depend on the potential. We first record the chain rule in a form that keeps track of the kernel bounds.\par\nopagebreak[3]
\begin{lemme}[evaluation]\label{IVF:lem:eval}
Let $\Phi(\lambda)$ be a holomorphic family on $U\ni\lambda_0$, and $\mu$ a functional smooth at $v$, with $\mu[v]=\lambda_0$. If $\partial_\lambda^k\Phi(\lambda_0)\in\fJ_i(n_0,\fM;v)$ for $0\le k\le n_0$ and $\mu-\lambda_0\in\fJ_i(n_0,\fM;v)$, then $\Psi:v'\mapsto\Phi(\mu[v'])[v']$ belongs to $\fJ_i(n_0,C_{n_0}\fM^{n_0+1};v)$.
\end{lemme}
\begin{proof}
For $G(t)=g(m(t),t)$, $\ \partial_{t_1}\cdots\partial_{t_n}G=\sum_{S,\pi}\big(\partial_\lambda^{|\pi|}\partial_{t_S}g\big)(m(t),t)\prod_{B\in\pi}\partial_{t_B}m(t)$, the sum running over the subsets $S$ of $\{1,\dots,n\}$ and the partitions $\pi$ of the complement. We apply it to $g(\lambda,t)=\Phi(\lambda)[v+\sum t_\nu f_\nu]$ and $m(t)=\mu[v+\sum t_\nu f_\nu]$, and conclude as in Lemma~\ref{IVF:lem:comp}.
\end{proof}

At a simple zero the same chain rule can be read in reverse. The only term containing the highest derivative of the root is multiplied by the energy derivative of the defining function.\par\nopagebreak[3]
\begin{lemme}[root]\label{IVF:lem:rac}
Let $\sd(\lambda)$ be a holomorphic family on $U\ni\lambda_0$, with $\sd(\lambda_0)[v]=0$, $|\partial_\lambda\sd(\lambda_0)[v]|\ge1/L$, $L\ge1$, and $\partial_\lambda^k\sd(\lambda_0)\in\fJ_i(n_0,\fM;v)$ for $0\le k\le n_0$. Let $\mu$ be a functional such that $t\mapsto\mu[v+\sum t_\nu f_\nu]$ is continuous at $0$, with $\mu[v]=\lambda_0$ and $\sd(\mu[v'])[v']=0$ for $v'$ of this form. Then $\mu$ is smooth at $v$ and $\mu-\lambda_0\in\fJ_i(n_0,C_{n_0}(L\fM)^{2n_0};v)$.
\end{lemme}
\begin{proof}
By the implicit function theorem, applied to $(\lambda,t)\mapsto\sd(\lambda)[v+\sum t_\nu f_\nu]$, the equation has a unique root close to $\lambda_0$ for small $t$, of class $C^\infty$ in $t$. By continuity this root is $\mu$. Differentiating $\sd(\mu(t);t)=0$ by the formula of the previous proof and isolating the term $S=\emptyset$, $\pi=\{\{1,\dots,n\}\}$,
\[
 D^n\mu=-\frac1{\partial_\lambda\sd}\ \sum_{(S,\pi)}{}^{\!\!\prime}\ \big(\partial_\lambda^{|\pi|}D^{|S|}\sd\big)(f_S)\,\prod_{B\in\pi}D^{|B|}\mu(f_B),
\]
where the blocks of $\pi$ have fewer than $n$ elements. By induction on $n$, the envelopes of $\mu$ at order $n$ are bounded, together with their Hölder constant, by $C_n(L\fM)^{2n-1}$. Indeed, a term is bounded by $L\fM\prod_B(L\fM)^{2|B|-1}$, of exponent $1+2(n-|S|)-|\pi|\le2n-1$.
\end{proof}

For a pair of edges that may coalesce, we shall instead integrate around both zeros. The length of the contour enters the estimate explicitly.\par\nopagebreak[3]
\begin{lemme}[integral]\label{IVF:lem:int}
Let $\Gamma$ be a curve of length $\ell$, $h$ a continuous function on $\Gamma$, of modulus at most $H$, and $\Phi(\lambda)$ a holomorphic family on a neighbourhood of $\Gamma$. If $\Phi(\lambda)\in\fJ_i(n_0,\fM;v)$ for every $\lambda\in\Gamma$, with envelopes continuous in $\lambda$, then $\int_\Gamma\Phi(\lambda)h(\lambda)\,d\lambda\in\fJ_i(n_0,\ell H\fM;v)$.
\end{lemme}
\begin{proof}
We differentiate under the integral. The envelope is $\int_\Gamma E_\sigma(\lambda;x)h(\lambda)\,d\lambda$.
\end{proof}

\section{Jets of the transfer}
From now on we fix a finitely supported weight $w\in\cW_V$, a rank $i$ and a realization. We write $v_0=u_w$, $A=A_i$, $K=K_i$, and $F^{\bk i}=F^{[-i]}_w$ is the transfer in the frame of rank $i$. Let
\[
 \mathcal R=\big\{\lambda\in\C:\ |\Re\lambda-o_i|\le C_1K^{8/3}+1,\ |\Im\lambda|\le1/A\big\}.
\]
\begin{lemme}[frame of rank $i$]\label{IVF:lem:holder}
For $\lambda\in\mathcal R$ and $0\le y\le x\le1$, $\ \|F^{\bk i}(x,y;\lambda)\|\le eA$ and $\|F^{\bk i}(x,y;\lambda)-I\|\le C_b\,A\,K^{8/3}\,|x-y|^{3/8}$.
\end{lemme}
\begin{proof}
Let $\lambda_r=\Re\lambda$. Then $I(\lambda_r)\subset W_i$, hence $S_w(\lambda_r)\le A$, and Theorem~\ref{IVD:th:bande} gives the first bound. For the second, we follow the proof of Theorem~\ref{IVD:th:holder} with $p=-i$. The corrected energy is $\lambda'=\lambda_r-o_i$, and $|\lambda'|\le C_1K^{8/3}+1$ replaces $J_0+1$. With $h=x-y$ and $h_0=\min(K^{-8/3},(1+|\lambda'|)^{-1})$, Lemma~\ref{IVD:lem:deux} and Lemma~\ref{IVC:lem:pas} give $\|F^{\bk i}(x,y;\lambda_r)-I\|\le C_b(Kh^{3/8}+h|\lambda'|)$ if $h\le h_0$. Otherwise this norm is at most $(1+A)(h/h_0)^{3/8}$. Finally $\|F^{\bk i}(x,y;\lambda)-F^{\bk i}(x,y;\lambda_r)\|\le eA\,h$. The three bounds are at most $C_bAK^{8/3}h^{3/8}$.
\end{proof}
Let $\sT(\lambda)[v]=(-1)^i\,T[v](\lambda)$. It is a holomorphic family on $\C$, and $\sT(\lambda)[v_0]=F^{\bk i}(1,0;\lambda)$ since $D_{-i}(1)=(-1)^iI$. We set $B_+=\ii b\,e_{12}$ and $B_-=-\ii b\,e_{21}$.
\begin{proposition}[jets of the transfer]\label{IVF:prop:T}
For $\lambda\in\C$, $n\ge1$ and $x$ in the chamber of $\tau$, the envelopes of $\sT(\lambda)$ at $v_0$ are
\[
 E_\sigma(\lambda;x)=F^{\bk i}(1,x_{\tau(n)};\lambda)\,B_{\sigma_{\tau(n)}}\,F^{\bk i}(x_{\tau(n)},x_{\tau(n-1)};\lambda)\cdots B_{\sigma_{\tau(1)}}\,F^{\bk i}(x_{\tau(1)},0;\lambda).
\]
For $\lambda$ in $\mathcal R'=\{|\Re\lambda-o_i|\le C_1K^{8/3}+\frac12,\ |\Im\lambda|\le\frac1{2A}\}$ and $k\ge0$, the entries of $\partial_\lambda^k\sT(\lambda)$ lie in $\fJ_i(n_0,\fM^T;v_0)$, with $\fM^T=C(n_0,k,b)\,A^{n_0+k+3}K^{8/3}$.
\end{proposition}
\begin{proof}
The transfer is an entire function of $(\lambda,t)$, and Duhamel's formula gives
\[
 D^nT[v_0](f_1,\dots,f_n)=\sum_\tau\int_{\mathrm{Ch}_\tau}F_w(1,x_{\tau(n)})\,\mathsf Q_{\tau(n)}\,F_w(x_{\tau(n)},x_{\tau(n-1)})\cdots\mathsf Q_{\tau(1)}\,F_w(x_{\tau(1)},0)\,dx,
\]
where $\mathrm{Ch}_\tau$ is the chamber of $\tau$,
and $\mathsf Q_\nu=\ii b\,Q[f_\nu(x_\nu)]=f_\nu^+(x_\nu)B_++f_\nu^-(x_\nu)B_-$. We write $F_w(x,y)=D_p(x)^{-1}F^{\bk i}(x,y)D_p(y)$ with $p=-i$. Since $D_p(x)B_\pm D_p(x)^{-1}=e^{\mp2\pi\ii px}B_\pm=e^{\pm2\pi\ii\,ix}B_\pm$ and $(-1)^iD_p(1)^{-1}=I$, we obtain the stated carrier and envelope.

Fix $\lambda\in\mathcal R$. Lemma~\ref{IVF:lem:holder} gives $\|E_\sigma\|\le b^n(eA)^{n+1}$. To compare the products at two points $x,x'$ of the same chamber, we keep the order of the insertions fixed and change one transfer factor at a time. For this purpose extend the transfer by $F^{\bk i}(y,x)=F^{\bk i}(x,y)^{-1}$ for $y<x$. The inverse has the same norm since the determinant is $1$. The cocycle identity now holds for arbitrary triples, and $\|F^{\bk i}(x,x')-I\|\le eA\cdot C_bAK^{8/3}|x-x'|^{3/8}$ in either order of $x$ and $x'$.

The identity $F^{\bk i}(x,y)-F^{\bk i}(x',y)=(F^{\bk i}(x,x')-I)F^{\bk i}(x',y)$ and its counterpart in the second variable bound the cost of each replacement by $2(eA)^2C_bAK^{8/3}|x-x'|^{3/8}$ times the product of the norms of the remaining factors. Summing gives a Hölder constant bounded by $C(n,b)A^{n+3}K^{8/3}$. For $\lambda\in\mathcal R'$ the disk centered at $\lambda$ of radius $1/(2A)$ lies in $\mathcal R$. Applying Cauchy's inequalities to $E_\sigma$ and to its spatial differences introduces the factor $k!\,(2A)^k$ for $\partial_\lambda^k$.
\end{proof}

\section{Dirichlet value and multiplier}
\begin{proposition}\label{IVF:prop:dir}
The functionals $\mu_i-o_i$ and $l_i$ lie in $\fJ_i(n_0,C(AK)^\kappa;v_0)$, with $C=C(n_0,b)$ and $\kappa=\kappa(n_0)$.
\end{proposition}
\begin{proof}
Let $\sd(\lambda)=\sT_{11}+\sT_{12}-\sT_{21}-\sT_{22}$, a holomorphic family. For real $\lambda$ and a bounded potential $v$, $\sT(\lambda)[v]\,e_0=r_0\,e(\psi_0(1,\lambda)+\pi i)$, hence
\[
 \sd(\lambda)[v]=r_0\big(e^{\ii(\psi_0+\pi i)}-e^{-\ii(\psi_0+\pi i)}\big)=2\ii\,r_0(1,\lambda)\,\sin\Big(\frac{\vartheta(\lambda)+2\pi i}2\Big),
\]
where $r_0$, $\psi_0$, $\vartheta$ are those of $v$. Thus $\sd(\mu_i[v])[v]=0$, and at $v_0$, $\ \partial_\lambda\sd(\mu_i)=\ii\,r_0\,\partial_\lambda\vartheta$, of modulus at least $2A^{-5}$ by Theorem~\ref{IVE:th:mono}. The function $t\mapsto\mu_i[v_0+\sum t_\nu f_\nu]$ is continuous, because the rotation is continuous in $(\lambda,t)$ and strictly decreasing in $\lambda$. Since $\mu_i[v_0]\in\mathcal R'$ (Theorem~\ref{IVE:th:loc}), Proposition~\ref{IVF:prop:T} and Lemma~\ref{IVF:lem:rac}, with $L=A^5$, give the statement for $\mu_i-\mu_i[v_0]$, hence for $\mu_i-o_i$, whose value at $v_0$ is at most $C_1K^{8/3}$.
Let $\tilde\rho[v]=(\sT_{11}+\sT_{12})(\mu_i[v])[v]$. It equals $(-1)^i\rho_i[v]=r_0(1,\mu_i)$, real and positive, between $A^{-1}$ and $A$ at $v_0$. By Lemma~\ref{IVF:lem:eval}, $\tilde\rho$ is in the class, and $l_i=\log\tilde\rho$ by Lemma~\ref{IVF:lem:comp}, the derivatives of $\log$ at $\tilde\rho[v_0]$ being at most $(n_0-1)!\,A^{n_0}$.
\end{proof}

\section{Gap edges}
Let $[a,a']=[\lambda^-_i,\lambda^+_i]$ be the gap of rank $i$ of $v_0$, and $P(\lambda)=(\operatorname{tr}\sT(\lambda))^2-4=\Delta_w(\lambda)^2-4$.
\begin{lemme}[lower bound]\label{IVF:lem:min}
For real $\lambda$ at distance at most $\delta_1=\frac\pi4A^{-6}$ from $[a,a']$,
\[
 |P(\lambda)|\ge\frac9{\pi^2}\,A^{-14}\,|\lambda-a|\,|\lambda-a'| .
\]
\end{lemme}
\begin{proof}
Let $M$ be the real matrix of $\sT(\lambda)$ on the plane of real vectors, in the orthonormal basis corresponding to $e(0)/\sqrt2$, $e(\frac\pi2)/\sqrt2$. Then $\det M=1$ and $\operatorname{tr}M=\operatorname{tr}\sT(\lambda)$. Let $\omega$ be the area form, and $q(e)=\omega(e,Me)$. If $M$ has entries $\alpha,\beta,\gamma',\delta$, then $q(e)=\gamma'e_1^2+(\delta-\alpha)e_1e_2-\beta e_2^2$, a quadratic form of determinant $-\gamma'\beta-\frac14(\delta-\alpha)^2=-\frac14P(\lambda)$. For the unit vector $\hat e_\gamma$ of angle $\gamma/2$, $M\hat e_\gamma$ has norm $r_\gamma=r_\gamma(1,\lambda)$ and angle $\psi_\gamma(1,\lambda)+\pi i$, hence
\[
 q(\hat e_\gamma)=r_\gamma\,\sin\frac{g(\gamma)}2,\qquad g(\gamma)=D^w(\lambda,\gamma)+2\pi i .
\]
Let $g_+=\max g=D^{w,+}(\lambda)+2\pi i$ and $g_-=\min g$, attained at $\gamma_+$ and $\gamma_-$. We use Theorem~\ref{IVE:th:mono}, which gives three facts. First, $A^{-1}\le r_\gamma\le A$. Second, the functions $D^{w,\pm}$ decrease, with slopes between $2A^{-4}$ and $2A^4$ in modulus. Third, $H(\gamma)=\gamma+D^w(\lambda,\gamma)$ has derivative at least $A^{-2}$. This last property gives $g_+-g_-\le2\pi(1-A^{-2})$. Indeed $g$ is $2\pi$-periodic, and we may choose $\gamma_+\in(\gamma_-,\gamma_-+2\pi]$. Then $H(\gamma_-+2\pi)-H(\gamma_+)\ge A^{-2}(\gamma_-+2\pi-\gamma_+)$, and the left-hand side equals $g_--g_++(\gamma_-+2\pi-\gamma_+)$, since $H(\gamma)=\gamma+g(\gamma)-2\pi i$. Hence $g_+-g_-\le(1-A^{-2})(\gamma_-+2\pi-\gamma_+)\le2\pi(1-A^{-2})$.

\emph{Inside the gap}, $a\le\lambda\le a'$. Since $D^{w,+}(a')=D^{w,-}(a)=-2\pi i$, we have $g_+\ge2A^{-4}(a'-\lambda)\ge0$ and $g_-\le-2A^{-4}(\lambda-a)\le0$. Hence $\theta_+=g_+/2$ lies in $[A^{-4}(a'-\lambda),\,\pi(1-A^{-2})]$, and $\sin\theta_+\ge\frac2\pi\min(\theta_+,\pi-\theta_+)\ge\frac2\pi A^{-6}(a'-\lambda)$, since $\min(\theta,\pi A^{-2})\ge\theta A^{-2}$ for $\theta\le\pi$. Thus $q(\hat e_{\gamma_+})\ge\frac2\pi A^{-7}(a'-\lambda)$, and likewise $q(\hat e_{\gamma_-})\le-\frac2\pi A^{-7}(\lambda-a)$. A quadratic form on the plane taking these two values on unit vectors has eigenvalues $\nu_1\ge\frac2\pi A^{-7}(a'-\lambda)$ and $\nu_2\le-\frac2\pi A^{-7}(\lambda-a)$, hence $\frac14P=-\nu_1\nu_2\ge\frac4{\pi^2}A^{-14}(\lambda-a)(a'-\lambda)$.

\emph{To the right of the gap}, $a'<\lambda\le a'+\delta_1$. Then $-2A^4\delta_1\le g_+\le-2A^{-4}(\lambda-a')$ and $g_-\le-2A^{-4}(\lambda-a)$, with $g_-\ge g_+-2\pi(1-A^{-2})\ge-2\pi+\frac{3\pi}2A^{-2}$ by the choice of $\delta_1$. For every $\gamma$, $\theta=-g(\gamma)/2$ therefore lies in $[A^{-4}(\lambda-a'),\,\pi-\frac{3\pi}4A^{-2}]$, and $\sin\theta\ge\frac3{2\pi}A^{-6}(\lambda-a')$. Thus the form $q$ is negative definite, with eigenvalues at most $-\frac3{2\pi}A^{-7}(\lambda-a')$. Moreover $q(\hat e_{\gamma_-})\le-\frac3{2\pi}A^{-7}(\lambda-a)$. Hence $-\frac14P=\nu_1\nu_2\ge\frac9{4\pi^2}A^{-14}(\lambda-a')(\lambda-a)$. The case $\lambda<a$ is symmetric.
\end{proof}

We extend the real-axis estimate to a contour whose distance from the gap is fixed by the majorant.\par\nopagebreak[3]
\begin{lemme}[contour]\label{IVF:lem:cont}
Let $\delta_2=c_2A^{-19}$, with $0<c_2\le 5/(544\pi^2)$, and $\Gamma_i$ the boundary of $\{\lambda\in\C:\operatorname{dist}(\lambda,[a,a'])<\delta_2\}$. Then $|P|\ge\frac4{\pi^2}A^{-14}\delta_2^2$ on $\Gamma_i$, and the only zeros of $P$ inside $\Gamma_i$ are $a$ and $a'$, of total multiplicity two.
\end{lemme}
\begin{proof}
We isolate the two prescribed zeros before estimating the discriminant near a gap. The quotient $Q(\lambda)=P(\lambda)/((\lambda-a)(\lambda-a'))$ is entire. Indeed, $a$ and $a'$ are zeros of $P$, and when $a=a'$ the common zero has multiplicity at least two because $P\le0$ on both sides. By Lemma~\ref{IVF:lem:min} and continuity, $|Q|\ge\frac9{\pi^2}A^{-14}$ on $[a,a']$.

We extend this lower bound to a complex neighborhood by first obtaining an upper bound on the derivative. Let $\Omega$ consist of the points within distance $1/(2A)$ of $[a,a']$. This set lies in $\mathcal R$, where $\|\sT\|\le eA$ and hence $|P|\le4e^2A^2+4$. On the boundary of $\Omega$ we have $|\lambda-a|,|\lambda-a'|\ge1/(2A)$, so $|Q|\le136A^4$. By the maximum principle the same bound holds throughout $\Omega$. Cauchy's inequalities then give $|Q'|\le544A^5$ within distance $1/(4A)$ of $[a,a']$.

If $\operatorname{dist}(\lambda,[a,a'])\le\delta_2$, we can compare the quotient with its value at a nearest point of the real interval. The choice of $c_2$ gives $|Q(\lambda)|\ge\frac9{\pi^2}A^{-14}-544A^5\delta_2\ge\frac4{\pi^2}A^{-14}$. Thus $Q$ has no zero in this neighborhood. Restoring the two factors gives $|P|=|Q|\,|\lambda-a|\,|\lambda-a'|\ge\frac4{\pi^2}A^{-14}\delta_2^2$ on $\Gamma_i$.
\end{proof}

The contour encloses both edges even when they coincide. Integrating the logarithmic derivative therefore gives access to their symmetric functions without differentiating either edge separately.\par\nopagebreak[3]
\begin{proposition}\label{IVF:prop:lac}
The functionals $t_i-o_i$ and $\varrho_i$ lie in $\fJ_i(n_0,C(AK)^\kappa;v_0)$, with $C=C(n_0,b)$ and $\kappa=\kappa(n_0)$.
\end{proposition}
\begin{proof}
Let $P(\lambda)[v]=(\operatorname{tr}\sT(\lambda)[v])^2-4$, and $v=v_0+\sum t_\nu f_\nu$. The edges $\lambda_i^\pm[v]$ are continuous in $t$, since $D^\pm$ are continuous and strictly decreasing. For small $t$, $P(\cdot)[v]$ does not vanish on $\Gamma_i$ and has two zeros inside, by Rouché's theorem. These zeros are $\lambda^\pm_i[v]$. By the argument principle, for $k=1,2$,
\[
 s_k[v]:=\frac1{2\pi\ii}\oint_{\Gamma_i}(\lambda-o_i)^k\,\frac{\partial_\lambda P(\lambda)[v]}{P(\lambda)[v]}\,d\lambda=(\lambda_i^-[v]-o_i)^k+(\lambda_i^+[v]-o_i)^k .
\]
The contour $\Gamma_i$ lies in $\mathcal R'$. By Proposition~\ref{IVF:prop:T} and Lemma~\ref{IVF:lem:comp}, for $\lambda\in\Gamma_i$ the functionals $P(\lambda)$ and $\partial_\lambda P(\lambda)$ lie in $\fJ_i(n_0,CA^\kappa K^\kappa;v_0)$, with envelopes continuous in $\lambda$. By Lemma~\ref{IVF:lem:cont}, $|P(\lambda)[v_0]|\ge cA^{-52}$ on $\Gamma_i$, hence $\partial_\lambda P/P$ is in the class, by Lemma~\ref{IVF:lem:comp} applied to the function $\varphi(z_1,z_2)=z_1/z_2$, whose derivatives are polynomial in $A$. The length of $\Gamma_i$ is at most $2(a'-a)+2\pi\delta_2\le4C_1K^{8/3}+7$, and $|\lambda-o_i|\le C_1K^{8/3}+1$ on $\Gamma_i$. Lemma~\ref{IVF:lem:int} gives $s_1,s_2$ in the class. Finally $t_i-o_i=\frac12s_1$ and $\varrho_i=\frac14(2s_2-s_1^2)$.
\end{proof}
Theorem~\ref{IVF:th:princ} combines Propositions~\ref{IVF:prop:dir} and~\ref{IVF:prop:lac}. The moments of $\fM_i$ are bounded by Theorem~\ref{IVE:th:maj} and the moments of $K_i$.

\endgroup

\begingroup
\providecommand{\ii}{}\renewcommand{\ii}{\mathrm i}
\providecommand{\E}{}\renewcommand{\E}{\mathbb E}
\providecommand{\PP}{}\renewcommand{\PP}{\mathbb P}
\providecommand{\R}{}\renewcommand{\R}{\mathbb R}
\providecommand{\C}{}\renewcommand{\C}{\mathbb C}
\providecommand{\Z}{}\renewcommand{\Z}{\mathbb Z}
\providecommand{\cW}{}\renewcommand{\cW}{\mathcal W}
\providecommand{\fJ}{}\renewcommand{\fJ}{\mathfrak J}
\providecommand{\fM}{}\renewcommand{\fM}{\mathfrak M}
\providecommand{\sT}{}\renewcommand{\sT}{\mathsf T}
\providecommand{\sF}{}\renewcommand{\sF}{\mathsf F}
\providecommand{\sd}{}\renewcommand{\sd}{\mathsf d}
\providecommand{\bj}{}\renewcommand{\bj}{\mathbf j}
\providecommand{\bT}{}\renewcommand{\bT}{\mathbf T}
\providecommand{\bP}{}\renewcommand{\bP}{\mathbf P}
\providecommand{\bd}{}\renewcommand{\bd}{\mathbf d}
\providecommand{\bm}{}\renewcommand{\bm}{\mathbf m}
\providecommand{\bs}{}\renewcommand{\bs}{\mathbf s}
\providecommand{\bX}{}\renewcommand{\bX}{\mathbf X}
\providecommand{\bW}{}\renewcommand{\bW}{\mathbf W}
\providecommand{\bk}{}\renewcommand{\bk}[1]{\langle#1\rangle}
\providecommand{\un}{}\renewcommand{\un}{\mathbf 1}
\providecommand{\tn}{}\renewcommand{\tn}[1]{|\!|\!|#1|\!|\!|}
\providecommand{\Rac}{}\renewcommand{\Rac}{\operatorname{Rac}}
\renewcommand{\Im}{\operatorname{Im}}
\renewcommand{\Re}{\operatorname{Re}}
\ivlevels
\debutpartie{IV-G}{Removal of the filter at fixed rank}{1}
\noindent We first remove the filter with the gap index held fixed. The variation formulas of Part~\partref{IV-F} then yield limiting kernels on each region of fixed spatial order. Gaussian integration by parts identifies their expectations with the chaos coefficients of the spectral data. This leaves open how the kernels behave when several arguments coalesce.

\section{From variations to chaos coefficients}
We keep the notation of Parts \partref{IV-D} to \partref{IV-F}: class $\cW_V$, origin $o_i$, majorants $K_i$ and $A_i$, class $\fJ_i(n_0,\fM;v)$, chambers, matrices $B_\pm$. We fix the rank $i\in\Z$. In this part, a \emph{weight} is a finitely supported element of $\cW_V$, and $[0,1]^n_*$ denotes the set of points of $[0,1]^n$ with pairwise distinct coordinates, the union of the chambers. We write $e^+_p=e_p$, $e^-_p=\overline{e_p}$, and $\sigma\cdot x=\sum_\nu\sigma_\nu x_\nu$.

\subsection{Components and kernels}\label{IVG:sec:components}
Let $\Phi$ be a functional smooth at $v$, $n\ge1$ and $\sigma\in\{\pm\}^n$. We set
\[
 D^n_\sigma\Phi[v](f_1,\dots,f_n)=\sum_{\varepsilon\in\{0,1\}^n}\ \prod_{\nu=1}^n\frac{(-\ii\sigma_\nu)^{\varepsilon_\nu}}2\ \,D^n\Phi[v]\big(\ii^{\varepsilon_1}f_1,\dots,\ii^{\varepsilon_n}f_n\big).
\]
This is the component of $D^n\Phi[v]$ that is linear in $f_\nu$ if $\sigma_\nu=+$ and antilinear if $\sigma_\nu=-$. Indeed, for a form $L(f)=\alpha(f)+\beta(\bar f)$, with $\alpha$, $\beta$ linear, we have $\frac12(L(f)-\ii L(\ii f))=\alpha(f)$ and $\frac12(L(f)+\ii L(\ii f))=\beta(\bar f)$. If $\Phi\in\fJ_i(n_0,\fM;v)$, with envelopes $E_\sigma$, we call \emph{kernels} the functions $J_\sigma(x)=e^{2\pi\ii\,i\,\sigma\cdot x}E_\sigma(x)$, and Definition~\ref{IVF:def:J} is equivalent to
\begin{equation}\label{IVG:eq:comp}
 D^n_\sigma\Phi[v](f_1,\dots,f_n)=\int_{[0,1]^n}J_\sigma(x)\prod_\nu f_\nu^{\sigma_\nu}(x_\nu)\,dx\qquad(1\le n\le n_0,\ \sigma\in\{\pm\}^n).
\end{equation}
For $P\in\Z^n$ we write $\hat J_\sigma(P)=\int J_\sigma(x)\prod_\nu e^{\sigma_\nu}_{p_\nu}(x_\nu)\,dx=D^n_\sigma\Phi[v](e_{p_1},\dots,e_{p_n})$. For $\sigma=(+^{a},-^{b})$, made of $a$ signs $+$ followed by $b$ signs $-$, and $x=(s;t)$, this is the Fourier coefficient $\hat J_\sigma(K;L)$ of Part \partref{II-A}.
\begin{lemme}\label{IVG:lem:unic}
Let $\Phi\in\fJ_i(n_0,\fM;v)$.
\begin{resultitems}
\item[\textup{(i)}] Its envelopes are determined on $[0,1]^n_*$.
\item[\textup{(ii)}] For every permutation $\pi$ of $\{1,\dots,n\}$, $E_{\sigma\circ\pi}(x\circ\pi)=E_\sigma(x)$, where $(\sigma\circ\pi)_\nu=\sigma_{\pi(\nu)}$ and $(x\circ\pi)_\nu=x_{\pi(\nu)}$.
\item[\textup{(iii)}] The conjugate $\bar\Phi$ has envelopes $\overline{E_{-\sigma}}$; if $\Phi$ is real, $E_{-\sigma}=\overline{E_\sigma}$.
\end{resultitems}
\end{lemme}
\begin{proof}
(i) By \eqref{IVG:eq:comp}, the Fourier coefficients of $J_\sigma$ are determined, hence $J_\sigma$ is determined almost everywhere. Moreover, $E_\sigma$ is continuous on each chamber, which is open. (ii) Since $D^n\Phi[v]$ is symmetric, $D^n_{\sigma\circ\pi}\Phi[v](f\circ\pi)=D^n_\sigma\Phi[v](f)$. We change variables in \eqref{IVG:eq:comp} and apply (i). (iii) We conjugate \eqref{IVG:eq:comp}.
\end{proof}

\subsection{Centered transfer and data}
For $w\in\cW_V$, white noise included, the \emph{centered transfer of rank $i$} is
\[
 \sF_w(x,y;\nu)=D_{-i}(x)\,F_w(x,y;o_i+\nu)\,D_{-i}(y)^{-1}\qquad(0\le y\le x\le1,\ \nu\in\C).
\]
It is the transfer in the frame of rank $i$, the energy being read from the origin $o_i$ of the filter. For white noise, $o_i=\pi i$ and we write $\sF$. We have $\sF_w(1,0;\nu)=(-1)^i\,T_w(o_i+\nu)$.

The \emph{four data of rank $i$} are $\mu_i-o_i$, $l_i$, $t_i-o_i$ and $\varrho_i$. For a weight $w$, these are functionals of the class $\fJ_i(n_0,\fM_i^w;u_w)$, with $\fM^w_i=C\,(A^w_iK^w_i)^\kappa$ (Theorem~\ref{IVF:th:princ}). We write $\Phi^w$ for the value of one of them at $u_w$, $E^w_\sigma$ for its envelopes and $J^w_\sigma$ for its kernels. For white noise, $\Phi$ denotes the corresponding random variable of Part \partref{II-C}, namely $\mu_i-\pi i$, $l_i$, $t_i-\pi i$ or $\varrho_i$. The superscripts $w$ here distinguish the objects of the filter from those of white noise.

\subsection{Statements}
The \emph{white-noise envelopes} $E_\sigma$ are defined in \S\ref{IVG:sec:blanc}, for every order $n\ge1$. They are the formulas of Part \partref{IV-F}, applied to the centered transfer $\sF$ of white noise. Almost surely, they are defined and continuous on $[0,1]^n_*$. We write $J_\sigma(x)=e^{2\pi\ii\,i\,\sigma\cdot x}E_\sigma(x)$, and $A_i$, $K_i$ for the majorants of white noise.
\begin{theoreme}[limit of the filter]\label{IVG:th:lim}
Let $\Phi$ be one of the four data of rank $i$, and $n_0\ge1$.
\begin{resultitems}
\item[\textup{(i)}] Almost surely, for $1\le n\le n_0$ and every $\sigma$, $|E_\sigma(x)|\le\fM_i$ on $[0,1]^n_*$ and $|E_\sigma(x)-E_\sigma(x')|\le\fM_i\,|x-x'|^{3/8}$ in each chamber, with $\fM_i=C\,(A_iK_i)^\kappa$, where $C=C(n_0,b)$ and $\kappa=\kappa(n_0)$ are the constants of Part \partref{IV-F}. Relations \textup{(ii)} and \textup{(iii)} of Lemma~\ref{IVG:lem:unic} hold for $E_\sigma$.
\item[\textup{(ii)}] Let $V\ge0$, $q<\infty$ and $\epsilon>0$. There is $m_0$ such that, for every $m\ge m_0$, every weight $w\in\cW_V$ equal to $1$ on $[-m,m]$, every $n\le n_0$ and every $\sigma$,
\[
 \big\|\Phi^w-\Phi\big\|_{L^q}+\Big\|\sup_{x\in[0,1]^n_*}\big|E^w_\sigma(x)-E_\sigma(x)\big|\Big\|_{L^q}\le\epsilon .
\]
\end{resultitems}
\end{theoreme}
The convergence is uniform in the positions, including near the boundaries of the chambers. The ordered values, limits of $E_\sigma$ at the boundary of a chamber, therefore converge too. No rate is asserted.

We recall (Part \partref{III-B}, \S\ref{IIIB:sec:fullnoise}) that every $Y\in L^2(\mu)$ can be written $Y=\sum\iota(y_{n_+,n_-})$, with symmetric tensors $y_{n_+,n_-}$, its \emph{coefficients}, and that $y_{n_+,n_-}(z)=\bk{w_{[z]},Y}/\sqrt{n_+!\,n_-!}$ for every list $z$, where $\bk{\phi,\psi}=\E[\bar\phi\psi]$.
\begin{proposition}[coefficients of the filtered noise]\label{IVG:prop:filtre}
Let $w$ be a weight, $n_0\ge1$, and $\Psi$ a functional such that, for every realization, $\Psi\in\fJ_i(n_0,\fM;u_w)$, with $\fM$ measurable and square integrable. Then $Y=\Psi[u_w]$ lies in $L^2(\mu)$, and for every list $z=(K;L)$ of bidegree $(n_+,n_-)$, $1\le n_++n_-\le n_0$, writing $J_\sigma$ for the kernels of $\Psi$ at $u_w$ and $\sigma=(+^{n_+},-^{n_-})$,
\[
 \bk{w_{[z]},Y}=\Big(\prod_jw_{k_j}\prod_jw_{l_j}\Big)\ \E\,\hat J_\sigma(K;L).
\]
\end{proposition}
Each letter of the noise thus brings the weight of the filter, and the kernel is that of the derivative with respect to the potential, after the filter.
\begin{theoreme}[chaos coefficients]\label{IVG:th:chaos}
Let $\Phi$ be one of the four white-noise data of rank $i$, with coefficients $y_{n_+,n_-}$. For $(n_+,n_-)\ne(0,0)$ and $\sigma=(+^{n_+},-^{n_-})$,
\[
 y_{n_+,n_-}(K;L)=\frac{\E\,\hat J_\sigma(K;L)}{\sqrt{n_+!\,n_-!}}\,.
\]
In other words $\iota(y_{n_+,n_-})=I(k_{n_+,n_-})$, with $k_{n_+,n_-}(s;t)=\E\,J_\sigma(s;t)/(n_+!\,n_-!)$.
\end{theoreme}
The chaos kernel of bidegree $(n_+,n_-)$ is therefore the product of the carrier $e^{2\pi\ii\,i(\sum s-\sum t)}$ and a bounded function, Hölder of exponent $3/8$ in each chamber.

\begin{theoreme}[kernels at fixed positions]\label{IVG:th:jets}
Let $\Phi$ be one of the four white-noise data, $n\ge1$, $\sigma\in\{\pm\}^n$ and $x\in[0,1]^n_*$. The variable $J_\sigma(x)$ lies in every $L^q(\mu)$, and its coefficient of bidegree $(a,b)$ is
\[
 c^{\,x}_{a,b}(K;L)=\frac1{\sqrt{a!\,b!}}\ \E\int J_{(\sigma,+^a,-^b)}(x,s;t)\ \prod_{j=1}^ae_{k_j}(s_j)\prod_{j=1}^b\overline{e_{l_j}(t_j)}\ ds\,dt .
\]
\end{theoreme}
Differentiating a datum with respect to the noise reserves positions. The chaos coefficients of the derivative are read off the higher-order kernels, the reserved positions being fixed.

For $R\ge1$, let $\un^{(i)}_{>R}$ be the indicator of the lists one of whose letters $k$ satisfies $|k+i|>R$, and $(d)_k=d(d-1)\cdots(d-k+1)$.
\begin{corollaire}\label{IVG:cor:R}
Let $\Phi$ be one of the four white-noise data, with coefficients $y$. For every $k\ge0$ there is $C_k=C_k(b)$, independent of $i$, such that
\[
 \sum_{d\ge0}(d)_k\,\|y\|_d^2\le C_k,\qquad\sum_{d\ge1}(d-1)_k\,\big\|\un^{(i)}_{>R}\,y\big\|_d^2\le C_k\,R^{-3/4}\quad(R\ge1).
\]
In particular $\tn y\le C(b)$ and $\tn{\un^{(i)}_{>R}\,y}\le C(b)\,R^{-3/8}$: $\Phi$ satisfies hypothesis \textup{(R1)} of Part \partref{III-B}, and the part of \textup{(R3)} bearing on $y$ with $s=3/8$, the radius being counted from the letter $-i$.
\end{corollaire}
The letters of a datum of rank $i$ concentrate around $-i$, which is the effect of the carrier. If the radius is counted from $0$, as in Part \partref{III-B}, we have $\un_{>R}\le\un^{(i)}_{>R-|i|}$, hence $\tn{\un_{>R}\,y}\le C(b)\,(1+|i|)^{3/8}R^{-3/8}$ for every $R\ge1$. The constant of (R3) then grows with the rank.

\section{Jets and operations}\label{IVG:sec:jets}
This section is deterministic. It gives a name to the formulas of Part \partref{IV-F}, so that they can be applied to a transfer that is not that of a bounded potential.
\begin{definition}
A \emph{jet} of order $n_0$ is the datum $\bj$ of a number $j_\emptyset\in\C$, its \emph{value}, and, for $1\le n\le n_0$ and $\sigma\in\{\pm\}^n$, of a function $E_\sigma$ bounded and continuous on $[0,1]^n_*$, its \emph{envelopes}. We set $\|\bj\|=\max(|j_\emptyset|,\sup_{\sigma,x}|E_\sigma(x)|)$. The conjugate jet $\bar\bj$ has value $\overline{j_\emptyset}$ and envelopes $\overline{E_{-\sigma}}$. A functional $\Phi$ smooth at $v$ \emph{has a jet at $v$} if \eqref{IVG:eq:comp} holds with functions $E_\sigma$ bounded and continuous on $[0,1]^n_*$; this jet is $\bj(\Phi;v)=(\Phi[v];(E_\sigma))$, determined as in Lemma~\ref{IVG:lem:unic}. This is the case if $\Phi\in\fJ_i(n_0,\fM;v)$.

A \emph{holomorphic family of jets} on an open set $U\subset\C$ is a family $\bj(\nu)$, $\nu\in U$, such that $j_\emptyset(\nu)$ and the $E_\sigma(\nu;x)$ are continuous on $U\times[0,1]^n_*$, holomorphic in $\nu$, and bounded on $\mathcal K\times[0,1]^n_*$ for every compact $\mathcal K\subset U$. It converges if it converges in the norm $\|\cdot\|$, uniformly on every compact subset of $U$; by Cauchy's inequalities, its derivatives $\partial_\nu^k\bj$ are holomorphic families and converge with it.
\end{definition}
For $S\subset\{1,\dots,n\}$ we write $\sigma_S$ and $x_S$ for the restrictions, with the convention $E_{\sigma_\emptyset}=j_\emptyset$.

\textbf{Composition.} Let $\bj^1,\dots,\bj^k$ be jets, $z=(j^1_\emptyset,\dots,j^k_\emptyset)$, and $\varphi$ of class $C^\infty$ near $z$. The jet $\varphi(\bj^1,\dots,\bj^k)$ has value $\varphi(z)$ and envelopes
\[
 E_\sigma(x)=\sum_\pi\sum_c\,(\partial_c\varphi)(z)\prod_{B\in\pi}E^{c(B)}_{\sigma_B}(x_B),
\]
where $\pi$ runs over the partitions of $\{1,\dots,n\}$ and $c$ over the maps from $\pi$ to $\{1,\dots,k\}\times\{\pm\}$. Here $\partial_c=\prod_B\partial_{c(B)}$, with $\partial_{(j,+)}=\partial_{z_j}$ and $\partial_{(j,-)}=\partial_{\bar z_j}$, and $E^{(j,+)}$, $E^{(j,-)}$ are the envelopes of $\bj^j$ and of $\overline{\bj^j}$.

\textbf{Evaluation.} Let $\bj(\nu)$ be a holomorphic family on $U$, and $\bm$ a jet with value $\nu_0\in U$ and envelopes $M_\sigma$. The jet $\bj(\bm)$ has value $j_\emptyset(\nu_0)$ and envelopes
\begin{equation}\label{IVG:eq:eval}
 E^{\bj(\bm)}_\sigma(x)=\sum_{(S,\pi)}\big(\partial_\nu^{|\pi|}E_{\sigma_S}\big)(\nu_0;x_S)\prod_{B\in\pi}M_{\sigma_B}(x_B),
\end{equation}
where $S$ runs over the subsets of $\{1,\dots,n\}$ and $\pi$ over the partitions of the complement.

\textbf{Root.} Let $\bd(\nu)$ be a holomorphic family on $U$, with envelopes $D_\sigma$, and $\nu_0\in U$ with $d_\emptyset(\nu_0)=0$ and $\partial_\nu d_\emptyset(\nu_0)\ne0$. The jet $\Rac(\bd;\nu_0)$ has value $\nu_0$, and its envelopes $M_\sigma$ are defined by induction on $n$ by
\[
 M_\sigma(x)=-\frac1{\partial_\nu d_\emptyset(\nu_0)}\ \sum_{(S,\pi)}{}^{\!\!\prime}\ \big(\partial_\nu^{|\pi|}D_{\sigma_S}\big)(\nu_0;x_S)\prod_{B\in\pi}M_{\sigma_B}(x_B),
\]
the sum running over the pairs of \eqref{IVG:eq:eval} other than $(\emptyset,\{\{1,\dots,n\}\})$. The blocks of $\pi$ then have fewer than $n$ elements.

\textbf{Integral.} If $\Gamma\subset U$ is a curve of finite length and $h$ a continuous function on $\Gamma$, the jet $\int_\Gamma\bj(\nu)h(\nu)\,d\nu$ is obtained by integrating the value and each envelope.
\begin{lemme}[consistency]\label{IVG:lem:coh}
Let $v$ be a bounded potential.
\begin{resultitems}
\item[\textup{(a)}] If $\Phi_1,\dots,\Phi_k$ have a jet at $v$, then so does $\varphi(\Phi_1,\dots,\Phi_k)$, and it is $\varphi(\bj(\Phi_1;v),\dots,\bj(\Phi_k;v))$.
\item[\textup{(b)}] Let $\Phi(\lambda)$, $\lambda\in U$, be a holomorphic family of functionals whose jets $\bj(\Phi(\lambda);v)$ form a holomorphic family of jets. Then $\partial_\lambda^k\Phi(\lambda)$ has jet $\partial_\lambda^k\,\bj(\Phi(\lambda);v)$. Moreover:
\begin{itemize}
\item[--] if $\mu$ has a jet at $v$, with value $\lambda_0\in U$, then $\Psi:v'\mapsto\Phi(\mu[v'])[v']$ has jet $\bj(\Phi(\cdot);v)\big(\bj(\mu;v)\big)$;
\item[--] if $\Phi(\lambda_0)[v]=0$, $\partial_\lambda\Phi(\lambda_0)[v]\ne0$, and if $\mu$ is a functional such that $t\mapsto\mu[v+\sum t_\nu f_\nu]$ is continuous at $0$, with $\mu[v]=\lambda_0$ and $\Phi(\mu[v'])[v']=0$ for $v'$ of this form, then $\mu$ has jet $\Rac\big(\bj(\Phi(\cdot);v);\lambda_0\big)$;
\item[--] if $\Gamma\subset U$ is a curve of finite length and $h$ a continuous function on $\Gamma$, then $\int_\Gamma\Phi(\lambda)h(\lambda)\,d\lambda$ has jet $\int_\Gamma\bj(\Phi(\lambda);v)\,h(\lambda)\,d\lambda$.
\end{itemize}
\end{resultitems}
\end{lemme}
\begin{proof}
These are Lemmas~\ref{IVF:lem:comp} to~\ref{IVF:lem:int}, without the bounds. Their proofs compute the envelope of the result, and these are the formulas. For (a), it is the chain rule, where the choice of $\Phi_j$ or $\bar\Phi_j$ in each block is the choice of $c$. For the evaluation, it is the formula $\partial_{t_1}\cdots\partial_{t_n}[g(m(t),t)]=\sum_{(S,\pi)}(\partial_\lambda^{|\pi|}\partial_{t_S}g)\prod_B\partial_{t_B}m$. For the root, it is the same formula, isolating the term $(\emptyset,\{\{1,\dots,n\}\})$. For the derivatives in $\lambda$, we differentiate \eqref{IVG:eq:comp} under the integral and apply Lemma~\ref{IVG:lem:unic}(i).
\end{proof}

The formulas express each output jet in terms of the input jets. To remove the filter we need to pass to the limit in these formulas, including when the point of evaluation moves.\par\nopagebreak[3]
\begin{lemme}[continuity]\label{IVG:lem:cont}
The four operations are continuous: if the input jets or families converge, if $\varphi$ is of class $C^\infty$ near the limit of $z$, if the evaluation points $\nu_m$ or the roots $\nu_m$ converge to $\nu_0\in U$, with $\partial_\nu d_\emptyset(\nu_0)\ne0$ for the limit family, and if $h_m\to h$ uniformly on $\Gamma$, then the resulting jets converge to the jet obtained from the limits. For the composition, the convergence is uniform on every compact set of parameters when the inputs are families and $\varphi$ is smooth near the set of limit values.
\end{lemme}
\begin{proof}
If $\bj_m\to\bj$ uniformly on a compact neighbourhood of $\nu_0$ and $\nu_m\to\nu_0$, then, for every $k$, the functions $x\mapsto(\partial_\nu^kE_{m,\sigma})(\nu_m;x)$ converge uniformly to $(\partial_\nu^kE_\sigma)(\nu_0;\cdot)$. Indeed, the derivatives converge uniformly and are uniformly bounded, hence equicontinuous in $\nu$. Each formula is a finite sum of products of bounded functions converging uniformly, with coefficients $\partial_c\varphi(z_m)$ or $1/\partial_\nu d_{m,\emptyset}(\nu_m)$ that converge. For the root, we argue by induction on $n$.
\end{proof}

\section{White-noise envelopes and proof of Theorem~\ref{IVG:th:lim}}\label{IVG:sec:blanc}
\subsection{Convergence of the centered transfer}
\begin{lemme}\label{IVG:lem:centre}
Let $V\ge0$, $\Lambda\ge1$ and $\epsilon,\eta>0$. There is $m_0$ such that, for every $m\ge m_0$ and every $w\in\cW_V$ equal to $1$ on $[-m,m]$,
\[
 \PP\Big(\sup\big\{\|\sF_w(x,y;\nu)-\sF(x,y;\nu)\|:\ 0\le y\le x\le1,\ |\Re\nu|\le\Lambda,\ |\Im\nu|\le\Lambda\big\}>\epsilon\Big)\le\eta,
\]
and $\ \PP\big(|K^w_i-K_i|+|A^w_i-A_i|>\epsilon\big)\le\eta$.
\end{lemme}
\begin{proof}
\emph{Real energies, $y=0$.} By Lemma~\ref{IVD:lem:rep}(i) with $p=-i$, $\ \sF_w(x,y;\nu)=F_{w'}\big(x,y;\nu+2b^2c(w')\big)\circ\theta_i$, where $w'=\tau_{-i}w$ equals $1$ on $[-m',m']$, $m'=m-|i|$. Moreover, $\sF(x,y;\nu)=F(x,y;\nu)\circ\theta_i$. Since $\theta_i$ preserves $\mu$, Corollary~\ref{IVC:cor:conv}(b), applied to $w'$, gives
\[
 \PP\big(\varepsilon_0>\varepsilon\big)\le C(b,\Lambda,\varepsilon)\,(\log m')^{-1},\qquad\varepsilon_0=\sup_{x\le1,\ \nu\in[-\Lambda,\Lambda]}\|\sF_w(x,0;\nu)-\sF(x,0;\nu)\| .
\]
\emph{Two positions.} Let $S=\sup\{\|\sF(x,y;\nu)\|:\ y\le x,\ \nu\in[-\Lambda,\Lambda]\}$, finite almost surely. A matrix $M$ of determinant $1$ has inverse $\varsigma M^T\varsigma^{-1}$, with $\varsigma=e_{12}-e_{21}$, hence $\|M^{-1}-N^{-1}\|=\|M-N\|$. Since $\sF_w(x,y)=\sF_w(x,0)\sF_w(y,0)^{-1}$, the difference $\sF_w(x,y;\nu)-\sF(x,y;\nu)$ has norm at most $\varepsilon_1=(2S+\varepsilon_0)\,\varepsilon_0$ for $\nu\in[-\Lambda,\Lambda]$.

\emph{Complex energies.} Let $\nu=\nu_r+\ii\eta'$ with $|\nu_r|,|\eta'|\le\Lambda$. Lemma~\ref{IVD:lem:var}, conjugated by $D_{-i}$, which commutes with $\sigma_3$, gives for $w$ and for white noise
\[
 \sF_w(x,y;\nu)=\sF_w(x,y;\nu_r)+\eta'\int_y^x\sF_w(x,s;\nu_r)\,\sigma_3\,\sF_w(s,y;\nu)\,ds .
\]
By Gronwall's lemma, $\|\sF_w(x,y;\nu)\|\le S'=(S+\varepsilon_1)\,e^{\Lambda(S+\varepsilon_1)}$. Subtracting the two identities, $\delta(x)=\|\sF_w(x,y;\nu)-\sF(x,y;\nu)\|$ satisfies $\delta(x)\le\varepsilon_1+\Lambda\varepsilon_1S'+\Lambda S\int_y^x\delta$, hence $\delta\le\varepsilon_1(1+\Lambda S')e^{\Lambda S}$. This bound tends to $0$ in probability with $\varepsilon_0$, uniformly in $w$.

\emph{Majorants.} We have $K^w_i=1+\tn{\bX^0_{w'}}\circ\theta_i$ and $K_i=1+\tn{\bW}\circ\theta_i$, hence $|K^w_i-K_i|\le(\rho+\rho^{1/2})\circ\theta_i$ with $\rho=\rho(\bX^0_{w'},\bW)$, and $\|\rho\|_{L^1}\le C\,m'^{-1/20}$ (Theorem~\ref{IVB:th:lim}(iii)). Finally, since $D_{-i}$ is unitary, $A^w_i=g_w\big(C_1(K^w_i)^{8/3}+2\big)$, where $g_w(r)=\sup\{\|\sF_w(x,y;\nu)\|:\ y\le x,\ \nu\in[-r,r]\}$. The same holds for white noise, with a continuous function $g$. The uniform convergence of $g_w$ to $g$ on compact sets and that of $K^w_i$ give that of $A^w_i$.
\end{proof}

\subsection{Definition of the white-noise envelopes}\label{IVG:sec:envelopes}
Let $\bT(\nu)$ be the matrix-valued family of jets with value $\sF(1,0;\nu)$ and whose envelopes are, in the chamber of $\tau$,
\[
 \mathsf E_\sigma(\nu;x)=\sF(1,x_{\tau(n)};\nu)\,B_{\sigma_{\tau(n)}}\,\sF(x_{\tau(n)},x_{\tau(n-1)};\nu)\cdots B_{\sigma_{\tau(1)}}\,\sF(x_{\tau(1)},0;\nu).
\]
It is a holomorphic family of jets on $\C$, entry by entry, since $\sF$ is continuous in $(x,y,\nu)$ and entire in $\nu$. For a weight $w$, we define $\bT_w(\nu)$ in the same way with $\sF_w$. By Proposition~\ref{IVF:prop:T}, it is the jet at $u_w$ of the functional $\sT(o_i+\nu)$.

Let $\nu_0=\mu_i-\pi i$, and $a=\lambda^-_i-\pi i$, $a'=\lambda^+_i-\pi i$ the centered edges of the white-noise gap. We set
\[
 \bd=\bT_{11}+\bT_{12}-\bT_{21}-\bT_{22},\qquad\bP=(\bT_{11}+\bT_{22})^2-4,\qquad\sd=d_\emptyset,\quad P=P_\emptyset .
\]
\begin{lemme}[white noise]\label{IVG:lem:blanc}
Almost surely, with $A=A_i$:
\begin{resultitems}
\item[\textup{(a)}] we have $\sd(\nu_0)=0$, $|\partial_\nu\sd(\nu_0)|\ge2A^{-5}$, and $(\sF_{11}+\sF_{12})(1,0;\nu_0)=(-1)^i\rho_i\in[A^{-1},A]$;
\item[\textup{(b)}] let $\delta_2=c_2A^{-19}$ and $\Gamma$ the boundary of $\{\nu:\operatorname{dist}(\nu,[a,a'])<\delta_2\}$; then $|P|\ge\frac4{\pi^2}A^{-14}\delta_2^2$ on $\Gamma$, and the only zeros of $P$ inside $\Gamma$ are $a$ and $a'$, of total multiplicity two.
\end{resultitems}
\end{lemme}
\begin{proof}
These are, for white noise, the beginning of the proof of Proposition~\ref{IVF:prop:dir} and Lemmas~\ref{IVF:lem:min} and~\ref{IVF:lem:cont}. Their proofs use only the following results: Theorems~\ref{IIC:th:rotation} and~\ref{IIC:th:lacunes} on the rotation, the gaps and the sign of $\rho_i$, Theorems~\ref{IVE:th:loc} and~\ref{IVE:th:mono}, and the bound $\|\sF\|\le eA$ on the region $\mathcal R$, which comes from Theorem~\ref{IVD:th:bande}. All hold for $w\equiv1$.
\end{proof}

A simple Dirichlet zero and a contour enclosing both gap edges now allow us to define the jets directly at white noise.\par\nopagebreak[3]
\begin{definition}[white-noise jets]\label{IVG:def:blanc}
On the event of Lemma~\ref{IVG:lem:blanc}, we set
\[
 \bj^\mu=\Rac(\bd;\nu_0),\qquad\bj^l=\log\big((\bT_{11}+\bT_{12})(\bj^\mu)\big),\qquad\bs_k=\frac1{2\pi\ii}\int_\Gamma\nu^k\,\frac{\partial_\nu\bP(\nu)}{\bP(\nu)}\,d\nu\quad(k=1,2),
\]
and $\bj^t=\frac12\bs_1$, $\bj^\varrho=\frac14(2\bs_2-\bs_1^2)$. Quotients, squares and linear combinations are compositions. The white-noise envelopes are those of these four jets, for $\mu_i-\pi i$, $l_i$, $t_i-\pi i$ and $\varrho_i$ respectively.
\end{definition}
The values of these jets are indeed the data. This holds for $\nu_0$ by definition, and $\log((-1)^i\rho_i)=l_i$. Finally, $(\bs_k)_\emptyset=a^k+a'^k$ by the argument principle, so that $\frac12(a+a')=t_i-\pi i$ and $\frac14(a'-a)^2=\varrho_i$. These formulas involve only the centered transfer of white noise and the three numbers $\nu_0$, $a$, $a'$. The jets are defined at every order, and those of order $n$ do not depend on $n_0\ge n$.

\subsection{The same formulas for a weight}
\begin{lemme}\label{IVG:lem:poids}
Let $w$ be a weight and fix a realization, $\nu^w_0=\mu^w_i-o_i$, $a_w$, $a'_w$ the centered edges of the gap of rank $i$ of $u_w$, and $\bd_w$, $\bP_w$ formed with $\bT_w$. Let $\Gamma$ be a simple closed piecewise $C^1$ curve on which $P_w$ does not vanish, and inside which the zeros of $P_w$ are $a_w$ and $a'_w$, of total multiplicity two. Then the jets at $u_w$ of $\mu_i-o_i$, $l_i$, $t_i-o_i$ and $\varrho_i$ are given by the formulas of Definition~\ref{IVG:def:blanc}, with $\bT_w$, $\nu^w_0$ and $\Gamma$.
\end{lemme}
\begin{proof}
For $\mu_i$ and $l_i$, apply Lemma~\ref{IVG:lem:coh} to the formulas in the proof of Proposition~\ref{IVF:prop:dir}, measuring energy from $o_i$. For the gap edges, the point is that the contour can be chosen independently of a small perturbation of the potential. Indeed, as in Proposition~\ref{IVF:prop:lac}, take $v=u_w+\sum t_\nu f_\nu$ with $t$ small. Then $P(\cdot)[v]$ is nonzero on $\Gamma$ and has two zeros inside by Rouché's theorem. Continuity in $t$ identifies these zeros with the centered edges of $v$. Thus in a neighborhood of $u_w$ the power sum $(\lambda^-_i-o_i)^k+(\lambda^+_i-o_i)^k$ equals $\frac1{2\pi\ii}\int_\Gamma\nu^k\,\partial_\nu P/P$ for any such contour. Lemma~\ref{IVG:lem:coh} now applies.
\end{proof}

\subsection{Proof of Theorem~\ref{IVG:th:lim}}
Let $(w_r)_{r\ge1}$ be a sequence of weights of $\cW_V$, where $w_r$ equals $1$ on $[-m_r,m_r]$ and $m_r\to\infty$. We show that, for each datum, $X_r=|\Phi^{w_r}-\Phi|+\sup_{x}|E^{w_r}_\sigma(x)-E_\sigma(x)|$ tends to $0$ in probability, and assertion (i). Assertion (ii) follows. Indeed, $X_r$ is bounded in $L^{2q}$ by $2\|\fM^{w_r}_i\|_{L^{2q}}+2\|\fM_i\|_{L^{2q}}\le C(n_0,q,b,V)$, hence $\|X_r\|_{L^q}\to0$. If (ii) were false, there would be such a sequence with $\|X_r\|_{L^q}>\epsilon$.

From every subsequence one can extract a subsequence along which the following hold almost surely. First, $\sF_{w_r}\to\sF$ uniformly on every compact subset of $\{y\le x\}\times\C$. Second, $K^{w_r}_i\to K_i$ and $A^{w_r}_i\to A_i$. Third, $\nu^{w_r}_0\to\nu_0$, $a_{w_r}\to a$, $a'_{w_r}\to a'$ and $l^{w_r}_i\to l_i$. This follows from Lemma~\ref{IVG:lem:centre}, and from Theorem~\ref{IVE:th:conv}, where $o_i-\delta_w-\pi i=2b^2(c(\tau_{-i}w)-c(w))\to0$. We fix a realization in this event, within that of Lemma~\ref{IVG:lem:blanc}, and write $r$ for $w_r$.

\emph{Transfer.} We have $\bT_r\to\bT$ as holomorphic families on $\C$. Indeed, the envelopes are products of at most $n_0+1$ centered transfers, bounded and converging uniformly on compact sets of energies.

\emph{Dirichlet value and multiplier.} Hence $\bd_r\to\bd$. Since $\nu^r_0\to\nu_0$ and $\partial_\nu\sd(\nu_0)\ne0$, Lemma~\ref{IVG:lem:cont} gives $\Rac(\bd_r;\nu^r_0)\to\bj^\mu$, then $(\bT_{r,11}+\bT_{r,12})(\Rac(\bd_r;\nu_0^r))\to(\bT_{11}+\bT_{12})(\bj^\mu)$, with value $(-1)^i\rho_i>0$, and the convergence of the logarithms.

\emph{Gap edges.} We have $\bP_r\to\bP$ and $\partial_\nu\bP_r\to\partial_\nu\bP$. By Lemma~\ref{IVG:lem:blanc}(b), $|P|$ is bounded away from zero on $\Gamma$. Thus $P_r$ has no zero on $\Gamma$ for large $r$, and $\partial_\nu\bP_r/\bP_r\to\partial_\nu\bP/\bP$ uniformly on $\Gamma$. By the argument principle the number of zeros of $P_r$ inside $\Gamma$ tends to $2$. Being integer valued, it equals $2$ for all sufficiently large $r$.

The zeros $a_r$ and $a'_r$ of $P_r$, counted twice if they coincide, converge to $a$ and $a'$ in the interior of $\Gamma$. Hence no other zeros occur there. We may use the same white-noise contour $\Gamma$ for all sufficiently large $r$ in Lemma~\ref{IVG:lem:poids} applied to $w_r$. Taking limits in the integrals over $\Gamma$ gives convergence of the jets of the power sums to $\bs_1$ and $\bs_2$.

By Lemma~\ref{IVG:lem:poids}, the jets thus obtained for $w_r$ are those of the four data at $u_{w_r}$. Hence $X_r\to0$ along the subsequence, and therefore in probability along the initial sequence. Finally the inequalities $|E^r_\sigma|\le C(A^r_iK^r_i)^\kappa$, the Hölder inequalities in each chamber and the relations of Lemma~\ref{IVG:lem:unic} pass to the limit.\qed

\section{Chaos coefficients}
\begin{lemme}[integration by parts]\label{IVG:lem:ipp}
Let $\Lambda_0\subset\Z$ be finite, $n\ge0$, and $Y$ a function of class $C^n$ of the $(g_k)_{k\in\Lambda_0}$, all of whose partial derivatives of order at most $n$ are square integrable. For every list $z=(K;L)$ of degree at most $n$, with letters in $\Lambda_0$,
\[
 \bk{w_{[z]},Y}=\E\Big[\prod_j\frac{\partial}{\partial g_{k_j}}\prod_j\frac{\partial}{\partial\bar g_{l_j}}\,Y\Big].
\]
If $z$ has a letter outside $\Lambda_0$, then $\bk{w_{[z]},Y}=0$.
\end{lemme}
\begin{proof}
We write $A_k=\partial/\partial g_k$, $B_k=\partial/\partial\bar g_k$. If $G$ is of class $C^1$ and $(1+|g_k|)G$ and $A_kG$ are integrable, then $\E[A_kG]=\E[\bar g_kG]$. Indeed, the density is $\pi^{-1}e^{-|g_k|^2}$ in the variable $g_k$, and $A_ke^{-|g_k|^2}=-\bar g_ke^{-|g_k|^2}$. We integrate $\chi(g/R)G$ by parts for a cutoff $\chi$, then let $R\to\infty$. Likewise $\E[B_kG]=\E[g_kG]$.

We argue by induction on the degree of $z$. Let $z=(k,K';L)$ and $z'=(K';L)$. By Lemma~\ref{IIIA:lem:wick}, $w_{[z]}=g_kw_{[z']}-B_kw_{[z']}$. Since $\overline{B_kw_{[z']}}=A_k\overline{w_{[z']}}$,
\[
 \bk{w_{[z]},Y}=\E\big[\bar g_k\,\overline{w_{[z']}}\,Y\big]-\E\big[(A_k\overline{w_{[z']}})\,Y\big]=\E\big[\overline{w_{[z']}}\,A_kY\big]=\bk{w_{[z']},A_kY},
\]
by the previous identity for $G=\overline{w_{[z']}}\,Y$. We apply the induction hypothesis to $A_kY$. An antiholomorphic letter is handled in the same way. If a letter of $z$ lies outside $\Lambda_0$, $w_{[z]}$ has a centered factor independent of $Y$ and of the other factors.
\end{proof}
\begin{proof}[Proof of Proposition~\ref{IVG:prop:filtre}]
Let $\Lambda_0$ be the support of $w$. The function $g\mapsto Y(g)=\Psi[u_w(g)]$ depends only on the $g_k$, $k\in\Lambda_0$, and $u_w(g+\sum_k\eta_k\delta_k)=u_w(g)+\sum_k\eta_kw_ke_k$. Since $\Psi$ is smooth at each $u_w(g)$, $Y$ is of class $C^\infty$, and its real partial derivatives of order $n\le n_0$ are values of $D^n\Psi[u_w(g)]$ on functions $w_ke_k$ or $\ii w_ke_k$, of modulus at most $2^n\fM$. The Wirtinger derivatives select the components. Thus $\prod_jA_{k_j}\prod_jB_{l_j}Y=\prod w_{k_j}\prod w_{l_j}\,D^n_\sigma\Psi[u_w](e_{k_1},\dots,e_{l_{n_-}})$, which equals $\prod w\cdot\hat J_\sigma(K;L)$ by \eqref{IVG:eq:comp}. We apply Lemma~\ref{IVG:lem:ipp}. If a letter lies outside $\Lambda_0$, both sides vanish.
\end{proof}
\begin{proof}[Proof of Theorem~\ref{IVG:th:chaos}]
Let $w_m=\un_{[-m,m]}$, which lies in $\cW_2$, and $Y_m=\Phi^{w_m}$. Let $z=(K;L)$ be a list, and $m$ at least its radius. By Proposition~\ref{IVG:prop:filtre} and Theorem~\ref{IVF:th:princ}, $\bk{w_{[z]},Y_m}=\E\,\hat J^{w_m}_\sigma(K;L)$. As $m\to\infty$, $Y_m\to\Phi$ in $L^2$ by Theorem~\ref{IVG:th:lim}, hence the left-hand side tends to $\bk{w_{[z]},\Phi}=\sqrt{n_+!\,n_-!}\;y_{n_+,n_-}(z)$. And $|\hat J^{w_m}_\sigma(z)-\hat J_\sigma(z)|\le\sup_x|E^{w_m}_\sigma-E_\sigma|$, which tends to $0$ in $L^1$. The second form of the statement is the definition $I(k)=\sqrt{n_+!n_-!}\,\iota(\hat k)$ of Part \partref{II-A}, $\E J_\sigma$ being symmetric in $s$ and in $t$ by Theorem~\ref{IVG:th:lim}(i).
\end{proof}
\begin{proof}[Proof of Theorem~\ref{IVG:th:jets}]
We fix $(a,b)$, $\sigma'=(+^a,-^b)$, a list $z'=(K;L)$ of bidegree $(a,b)$, and apply Part \partref{IV-F} at order $n_0=n+a+b$. We write $e_{z'}(s;t)=\prod e_{k_j}(s_j)\prod\overline{e_{l_j}(t_j)}$.

\emph{Fourier coefficients.} Let $P\in\Z^n$, $w$ a weight, $\Phi$ the datum as a functional, and $\Psi_P[v]=D^n_\sigma\Phi[v](e_{p_1},\dots,e_{p_n})$. This functional is smooth at $u_w$, since $(s,t)\mapsto\Phi[v+\sum s_\nu h_\nu+\sum t_\nu f_\nu]$ is smooth, and $D^{a+b}_{\sigma'}\Psi_P[v](h)=D^{n_0}_{(\sigma,\sigma')}\Phi[v](e_P,h)$. As in the proof of Proposition~\ref{IVG:prop:filtre}, Lemma~\ref{IVG:lem:ipp} gives, for $w=w_m$ and $m$ at least the radius of $z'$,
\[
 \bk{w_{[z']},\hat J^{w_m}_\sigma(P)}=\E\int\!\!\int J^{w_m}_{(\sigma,\sigma')}(x,x')\prod_\nu e^{\sigma_\nu}_{p_\nu}(x_\nu)\ e_{z'}(x')\,dx\,dx' .
\]
By Theorem~\ref{IVG:th:lim}, $\hat J^{w_m}_\sigma(P)\to\hat J_\sigma(P)$ in $L^2$ and the right-hand side converges. The identity therefore holds for white noise.

\emph{Fixed positions.} Let $\alpha(x)=\bk{w_{[z']},J_\sigma(x)}$ and $\beta(x)=\E\int J_{(\sigma,\sigma')}(x,x')\,e_{z'}(x')\,dx'$, bounded by $\|w_{[z']}\|_2\|\fM_i\|_2$ and $\E\,\fM_i$. By Fubini's theorem, the previous identity says that $\alpha$ and $\beta$ have the same Fourier coefficients. They are therefore equal almost everywhere. They are continuous on each chamber. For $\alpha$, we have $|J_\sigma(x)-J_\sigma(\tilde x)|\le(1+2\pi|i|n)\,\fM_i\,|x-\tilde x|^{3/8}$ in a chamber. For $\beta$, suppose that $x$ and $\tilde x$ lie in the same chamber. Then $(x,x')$ and $(\tilde x,x')$ lie in the same chamber of $[0,1]^{n_0}$, unless some coordinate of $x'$ lies between $x_\nu$ and $\tilde x_\nu$ for some $\nu$. This happens only on a set of measure at most $n(a+b)|x-\tilde x|$. Hence $|\beta(x)-\beta(\tilde x)|\le C\,\E\fM_i\,|x-\tilde x|^{3/8}$. Thus $\alpha=\beta$ on $[0,1]^n_*$, and $c^{\,x}_{a,b}(z')=\alpha(x)/\sqrt{a!\,b!}$.
\end{proof}
\begin{proof}[Proof of Corollary~\ref{IVG:cor:R}]
\emph{An identity.} Let $a',b'\ge0$, $k'=a'+b'\ge1$, $\sigma'=(+^{a'},-^{b'})$. By Theorem~\ref{IVG:th:jets}, $\E|J_{\sigma'}(x')|^2=\sum_{a,b}\|c^{\,x'}_{a,b}\|^2$ for almost every $x'$. We integrate in $x'$ and apply Parseval's identity to the functions $x'\mapsto c^{\,x'}_{a,b}(K;L)$. Their Fourier coefficients are those of $\E J_{(\sigma',+^a,-^b)}/\sqrt{a!\,b!}$, that is, by the symmetry of the kernels and Theorem~\ref{IVG:th:chaos}, the numbers $\sqrt{(a+a')!\,(b+b')!/(a!\,b!)}\;y_{a+a',b+b'}(K',K;L',L)$. Hence
\begin{equation}\label{IVG:eq:id}
 \E\int|J_{\sigma'}(x')|^2\,dx'=\sum_{A,B}(A)_{a'}(B)_{b'}\,\|y_{A,B}\|^2 .
\end{equation}
\emph{First bound.} Let $k\ge1$. We multiply \eqref{IVG:eq:id} by $\binom k{a'}$ and sum over $a'+b'=k$. Since
\[
 \sum_{a'+b'=k}\binom k{a'}(A)_{a'}(B)_{b'}=(A+B)_k,
\]
we obtain $\sum_d(d)_k\|y\|_d^2\le2^k\,\E\,\fM_i^2$, where $\fM_i$ is the majorant of order $n_0=k$. Moreover, $\E\,\fM_i^2\le C(k,b)$ by Theorem~\ref{IVE:th:maj} and the moments of $K_i$. For $k=0$, the sum is $\|\Phi\|_2^2$, bounded uniformly in $i$ (Theorem~\ref{IIC:th:lois}).

\emph{Second bound.} Assume $a'\ge1$, and write $x'=(x_1,x'')$, where $x_1$ is the first holomorphic position. For $p\in\Z$, let $G(p;x'')=\int_0^1J_{\sigma'}(x_1,x'')e_p(x_1)\,dx_1$. The same computation, where Parseval is not applied in $x_1$, gives
\[
 \E\int\sum_{|p+i|>R}|G(p;x'')|^2\,dx''=\sum_{A,B}(A)_{a'}(B)_{b'}\sum_{z:\ |z_1+i|>R}|y_{A,B}(z)|^2 .
\]
For fixed $x''$, $G(p;x'')$ is the Fourier coefficient of index $p+i$ of $\gamma(x_1)=E_{\sigma'}(x_1,x'')$, up to a phase. The function $\gamma$ is bounded by $\fM_i$ and Hölder of exponent $3/8$, with constant $\fM_i$, between two consecutive coordinates of $x''$. Extended by periodicity, it satisfies $\int_0^1|\gamma(x+\tau)-\gamma(x)|^2dx\le\fM_i^2(\tau^{3/4}+4k'\tau)$ for $0<\tau<1$. Averaging over $\tau\in[0,1/R]$ as in Lemma~\ref{IIA:lem:queue}, we obtain $\sum_{|q|\ge R}|\hat\gamma(q)|^2\le(1+2k')\,\fM_i^2\,R^{-3/4}$. By symmetry of $y_{A,B}$, the sum of $|y_{A,B}(z)|^2$ over the lists one of whose holomorphic letters satisfies $|k+i|>R$ is at most $A$ times the sum over $|z_1+i|>R$, and $(A)_{a'}/A=(A-1)_{a'-1}$. Hence, writing $\un^+_{>R}$ for the indicator of these lists,
\[
 \sum_{A,B}(A-1)_{a'-1}(B)_{b'}\,\big\|\un^+_{>R}\,y_{A,B}\big\|^2\le(1+2k')\,\E\,\fM_i^2\ R^{-3/4}.
\]
We multiply by $\binom k{a'-1}$ and sum over $a'+b'=k+1$, $a'\ge1$. The weight becomes $(A+B-1)_k$. Antiholomorphic letters are handled in the same way, and $\un^{(i)}_{>R}\le\un^+_{>R}+\un^-_{>R}$.

\emph{Norms.} For an integer $d\ge0$, $(1+d)^{18}\le C\sum_{k\le18}(d)_k$, and likewise with $(d-1)_k$ for $d\ge1$. By the Cauchy--Schwarz inequality, $\tn c=\sum_d(1+d)^8\|c\|_d\le\big(\sum_d(1+d)^{-2}\big)^{1/2}\big(\sum_d(1+d)^{18}\|c\|_d^2\big)^{1/2}$. The empty list is not in the support of $\un^{(i)}_{>R}$.
\end{proof}

\endgroup

\begingroup
\providecommand{\ii}{}\renewcommand{\ii}{\mathrm i}
\providecommand{\E}{}\renewcommand{\E}{\mathbb E}
\providecommand{\R}{}\renewcommand{\R}{\mathbb R}
\providecommand{\C}{}\renewcommand{\C}{\mathbb C}
\providecommand{\Z}{}\renewcommand{\Z}{\mathbb Z}
\providecommand{\T}{}\renewcommand{\T}{\mathbb T}
\providecommand{\fM}{}\renewcommand{\fM}{\mathfrak M}
\providecommand{\cJ}{}\renewcommand{\cJ}{\mathcal J}
\providecommand{\cK}{}\renewcommand{\cK}{\mathcal K}
\providecommand{\cT}{}\renewcommand{\cT}{\mathcal T}
\providecommand{\cU}{}\renewcommand{\cU}{\mathcal U}
\providecommand{\cO}{}\renewcommand{\cO}{\mathcal O}
\providecommand{\ka}{}\renewcommand{\ka}{\varkappa}
\providecommand{\bk}{}\renewcommand{\bk}[1]{\langle#1\rangle}
\providecommand{\un}{}\renewcommand{\un}{\mathbf 1}
\providecommand{\tn}{}\renewcommand{\tn}[1]{|\!|\!|#1|\!|\!|}
\ivlevels
\debutpartie{IV-H}{A criterion for contacts of kernels}{1}
\noindent A kernel may have different limits on the two sides of a diagonal. The averages in Part~\partref{III-B} sample both sides, with weights determined by the order of the approaching points. We compute these weights and estimate the error at finite scale. The cost of the estimate grows like $(1+|i|)^{3/8}$ at rank $i$.

\section{Setting and statement}
\subsection{Observables with kernels}
For two lists $z$ and $z'$, we write $w_{[z,z']}$ for the Wick monomial of the list obtained by joining their letters, type by type.
\begin{definition}\label{IVH:def:obs}
Let $n_0\ge1$. An \emph{observable with kernels of order $n_0$} is the datum of a real variable $Y\in L^2(\mu)$, of random functions $J_\sigma$ on $[0,1]^n_*$, for $1\le n\le n_0$ and $\sigma\in\{\pm\}^n$, measurable in the realization and the position, and of two square-integrable variables $\fM,H\ge1$, such that:
\begin{resultitems}[(K1)]
\item[\textup{(K1)}] almost surely, $|Y|\le\fM$, $|J_\sigma|\le\fM$, and $|J_\sigma(x)-J_\sigma(\tilde x)|\le H\,|x-\tilde x|^{3/8}$ in each chamber; moreover $J_{\sigma\circ\pi}(x\circ\pi)=J_\sigma(x)$ for every permutation $\pi$, and $J_{-\sigma}=\overline{J_\sigma}$;
\item[\textup{(K2)}] for every list $z=(K;L)$ of bidegree $(n_+,n_-)$, with $1\le n_++n_-\le n_0$, and every list $z'$,
\[
 \bk{w_{[z']},\hat J_{(+^{n_+},-^{n_-})}(K;L)}=\bk{w_{[z,z']},Y}.
\]
\end{resultitems}
We set $\|Y\|_{\rm ker}=\|\fM+H\|_{L^2(\mu)}$.
\end{definition}
Condition (K2) says that $\hat J_\sigma(K;L)$ is the derivative $\prod\partial_{g_{k_j}}\prod\partial_{\bar g_{l_j}}Y$ in the weak sense. Against a Wick polynomial, differentiating $Y$ amounts to adding the letters of $z$ to the polynomial. For empty $z'$, it gives $\sqrt{n_+!\,n_-!}\;y_{n_+,n_-}(K;L)=\E\,\hat J_\sigma(K;L)$.

\subsection{Data at a fixed rank}
We keep the notation of Part \partref{IV-G}: fixed rank $i$, white-noise datum $\Phi$, with coefficients $y=(y_{A,B})$, kernels $J_\sigma$ on $[0,1]^n_*$, majorant $\fM_i$ of order $n_0$, notation $(\sigma,+^a,-^b)$ for the signs, $e_{(K;L)}(s;t)=\prod e_{k_j}(s_j)\prod\overline{e_{l_j}(t_j)}$. The bidegree of $y$ is written $(A,B)$ and $d=A+B$. The kernels are extended by periodicity in each position. They are thus functions on $\T^n$, $\T=\R/\Z$, and the point $0$ of the circle counts as a cut. A kernel of order $n\le n_0$ satisfies, almost surely,
\begin{equation}\label{IVH:eq:holder}
 |J_\sigma|\le\fM_i,\qquad|J_\sigma(x)-J_\sigma(\tilde x)|\le H_i\,|x-\tilde x|^{3/8}\ \text{ in each chamber},\qquad H_i=4n_0\,(1+|i|)^{3/8}\,\fM_i .
\end{equation}
Indeed $J_\sigma=e^{2\pi\ii\,i\,\sigma\cdot x}E_\sigma$, the envelope satisfies these bounds with $\fM_i$ (Theorem~\ref{IVG:th:lim}), and $|e^{\ii\theta}-e^{\ii\tilde\theta}|\le2^{5/8}|\theta-\tilde\theta|^{3/8}$. The symmetries follow from the kernel construction, and Theorem~\ref{IVG:th:jets} gives (K2) by Fubini's theorem. Thus each datum is an observable in the sense of Definition~\ref{IVH:def:obs}, with majorants $\fM_i,H_i$.

\textbf{Contacts} (Part \partref{III-B}, \S\ref{IIIB:sec:setting}). For a tensor $c$ of bidegree $(A,B)$ and $R\ge1$,
\begin{align*}
 \ka^R_A[c](p,K'';L)&=\sum_{q_1+q_2=p}h(\tfrac{q_1}R)h(\tfrac{q_2}R)\,c(q_1,q_2,K'';L),\\
 \varphi^R_A[c](p,K';L')&=\sum_{q_1+q_2-q'=p}\varepsilon(q_1,q',q_2)\,h(\tfrac{q_1}R)h(\tfrac{q_2}R)h(\tfrac{q'}R)\,c(q_1,q_2,K';q',L'),
\end{align*}
and likewise $\ka^R_B$, $\varphi^R_B$ on the antiholomorphic letters. For symmetric $c$, $\varphi^R_A[c]=\Phi^R[c]-2\Psi^R[c]$ (Remark~\ref{IIIB:rem:contact}), where $\Phi^R$ is the same sum without the factor $\varepsilon$, and
\[
 \Psi^R[c](p,K';L')=h(\tfrac pR)\sum_qh(\tfrac qR)^2\,c(q,p,K';q,L').
\]
We write $\eta_R$, $\eta^{(2)}_R$ for the kernels of Part \partref{III-C}, with Fourier coefficients $h(p/R)$ and $h(p/R)^2$, real, even and of integral $1$, and $M_R$ for convolution by $\eta_R$.

\subsection{Ordered values}
\begin{definition}\label{IVH:def:ord}
Let $\cJ$ be a function on $[0,1]^{g+k}_*$, bounded and Hölder in each chamber, whose first $g$ positions form the \emph{group}. Let $\tau$ be a permutation of $\{1,\dots,g\}$, $x\in(0,1)$, and $x'\in[0,1]^k$ with distinct coordinates different from $x$. The \emph{ordered value} of $\cJ$, the group being merged at $x$ in the order $\tau$, is
\[
 \cJ[\tau](x;x')=\lim_{\epsilon\downarrow0}\ \cJ(x+\epsilon r^\tau;x'),\qquad r^\tau_{\tau(j)}=j .
\]
\end{definition}
For small $\epsilon$, the points $(x+\epsilon r^\tau;x')$ lie in the same chamber, where $\cJ$ is uniformly continuous. Hence the limit exists. The positions of the group are merged at $x$, the position $\tau(1)$ being the leftmost.

For a kernel $J$ with signs $(+,+,\sigma')$, the group being formed by the first two positions, the symmetry of the kernels gives $J[12]=J[21]$. We write $\cK J$ for this value. For a kernel with signs $(+,+,-,\sigma')$, with positions $(s_1,s_2,t_1,x')$, we set
\[
 \cT J(x;x')=\frac16\sum_\tau J[\tau](x;x'),\qquad\cU J(x;x')=\frac12\int_0^1\big(J[s_1t_1]+J[t_1s_1]\big)(z;x,x')\,dz .
\]
In $\cT J$, the group is $(s_1,s_2,t_1)$ and $\tau$ runs over its six orders. In $\cU J$, the group is $(s_1,t_1)$, merged at $z$ in its two orders, and the position $s_2$ is placed at $x$.

\subsection{Statement}
\begin{theoreme}\label{IVH:th:contacts}
Let $Y$ be an observable with kernels of order $n_0\ge22$, with coefficients $y$. Set $N=\|Y\|_{\rm ker}$. Then $Y$ satisfies \textup{(R1)}--\textup{(R3)} of Part~\partref{III-B} with $s=3/8$ and $C_Y=C(h)N$. More precisely, for $X\in\{A,B\}$ the limiting families $\ka_X$ and $\varphi_X$ satisfy the following estimates for every $R\ge1$.
\begin{resultitems}
\item[\textup{(i)}] We have $\tn{\ka^R_X[y]-\ka_X}+\tn{\varphi^R_X[y]-\varphi_X}\le C\,N\,R^{-3/8}$;
\item[\textup{(ii)}] We also have $\tn{\ka_X}+\tn{\varphi_X}\le C\|\fM\|_{L^2}$, and $\ \tn{\un_{>R}\,\ka_X}+\tn{\un_{>R}\,\varphi_X}\le C\,N\,R^{-3/8}$;
\item[\textup{(iii)}] in degrees $A+B\le n_0$, for $A\ge2$, writing $J=J_{(+^A,-^B)}$,
\[
 \ka_{A;A,B}(p,K'';L)=\frac1{\sqrt{A!\,B!}}\ \E\int\cK J(x;s'';t)\ e_p(x)\,e_{(K'';L)}(s'';t)\,dx\,ds''dt,
\]
and, for $A\ge2$ and $B\ge1$,
\[
 \varphi_{A;A,B}(p,K';L')=\frac1{\sqrt{A!\,B!}}\ \E\int\big(\cT J-2\,\cU J\big)(x;s';t')\ e_p(x)\,e_{(K';L')}(s';t')\,dx\,ds'dt' .
\]
The families of type $B$ are deduced by $\ka_{B;A,B}(K;p,L'')=\overline{\ka_{A;B,A}(p,L'';K)}$, and likewise for $\varphi_B$.
\end{resultitems}
\end{theoreme}
For data with kernels of every order, (iii) applies in every bidegree. For complex observables the estimates extend by linearity, with the sum of the two bounds for the real and imaginary parts. The conjugation rule then relates the type $B$ contacts of $Y$ to those of type $A$ for $\overline Y$.
The contact of two letters of the same type is therefore the value of the kernel when the two positions coincide, and it does not depend on the order. The fusion contact involves the three possible places of the antiholomorphic letter among the two holomorphic ones, with equal weights, and the trace of a pair of opposite types, the average of its two orders.
The criterion of Part \partref{III-B} still requires (R4), namely that the formal generator, applied to $y$ with the contacts $\ka_X$, $\varphi_X$, give a square-integrable function $G$, which is then an asymptotic derivative of $Y$. Formulas (iii) are what will make it possible to compute $G$.

\section{Two deterministic lemmas}
\begin{lemme}[contact]\label{IVH:lem:contact}
Let $\cJ$ be a measurable function on $\T^{g+k}$, with $|\cJ|\le M$ and $|\cJ(z)-\cJ(\tilde z)|\le M_H|z-\tilde z|^{3/8}$ in each chamber of $[0,1]^{g+k}$. Let $\nu=\nu_1\otimes\dots\otimes\nu_g$ be a measure on $(-\frac12,\frac12]^g$, where each $\nu_a$ is either $\eta(v)\,dv$ with $\eta\in\{\eta_R,\eta^{(2)}_R\}$, or the Dirac mass at $0$, the latter for at most one index. We set
\[
 C^\nu(x;x')=\int\cJ(x+v;x')\,d\nu(v),\qquad m_\tau=\nu\big\{v:\ v_{\tau(1)}<\dots<v_{\tau(g)}\big\},
\]
where $x+v=(x+v_a)_a$. Then $\sum_\tau m_\tau=1$, and
\[
 \Big\|C^\nu-\sum_\tau m_\tau\,\cJ[\tau]\Big\|_{L^2([0,1]^{1+k})}\le C(g,k,h)\,(M+M_H)\,R^{-3/8}.
\]
Each $\cJ[\tau]$ is bounded by $M$ and Hölder of exponent $3/8$, with constant $M_H$, in each chamber of $[0,1]^{1+k}$. If all the $\nu_a$ are equal, $m_\tau=1/g!$. If one is the Dirac mass and the others are equal, $m_\tau=2^{-(g-1)}/(j!\,(g-1-j)!)$, where $j$ is the number of positions placed by $\tau$ before the exact position.
\end{lemme}
\begin{proof}
Let $v$ have distinct coordinates, of order $\tau$, and $|v|=\max|v_a|$. Say that $(x,x')$ is \emph{good for $v$} if no coordinate of $x'$ and no integer lies in $[x-|v|,x+|v|]$. Then $(x+v;x')$ and $(x+\epsilon r^\tau;x')$, $\epsilon$ small, lie in the same chamber. Indeed, the group is arranged in the order $\tau$, every other position is on the same side of the whole group, and nothing crosses the cut. Hence $|\cJ(x+v;x')-\cJ[\tau](x;x')|\le M_H|v|^{3/8}$. The $(x,x')$ that are not good for $v$ form a set of measure at most $2(k+1)|v|$, where the difference is at most $2M$. Thus
\[
 \big\|\cJ(\cdot+v;\cdot)-\cJ[\tau]\big\|_{L^2}\le M_H|v|^{3/8}+2M\sqrt{2(k+1)|v|}\ .
\]
The $v$ with two equal coordinates have measure zero for $|\nu|$, since at most one factor has an atom. By Minkowski's inequality,
\[
 \Big\|C^\nu-\sum_\tau m_\tau\cJ[\tau]\Big\|_{L^2}\le\int\Big(M_H|v|^{3/8}+2M\sqrt{2(k+1)|v|}\Big)\,d|\nu|(v),
\]
and $|v|^\vartheta\le\sum_a|v_a|^\vartheta$. By Lemma~\ref{IIIC:lem:eta} and Hölder's inequality, $\int|\eta|\,|v|^\vartheta dv\le c_hR^{-\vartheta}$ for $\vartheta\in[0,1]$. This gives the bound, with $C=g\,c_h^g\,(1+2\sqrt{2(k+1)})$.

The properties of $\cJ[\tau]$ pass to the limit. The measure $\nu$ has total mass $1$ and is invariant under permutations of equal factors, so that $m_\tau=1/g!$ if all are equal. If one is the Dirac mass, the others being equal to an even density, the event ``the positions of a given set of $j$ indices are negative, the others positive'' has mass $2^{-(g-1)}$, divided equally among its $j!\,(g-1-j)!$ orders.
\end{proof}

A contact kernel is regular inside each chamber but may jump across its boundary. To estimate its Fourier tail we freeze all but one variable. The chamber boundaries then contribute only finitely many exceptional points.\par\nopagebreak[3]
\begin{lemme}[Fourier tail]\label{IVH:lem:queue}
Let $f$ be a function on $[0,1]$, with $|f|\le M$, and $|f(x)-f(\tilde x)|\le M_H|x-\tilde x|^{3/8}$ when $x$ and $\tilde x$ are not separated by any of $N$ given points. Let $\hat f(p)=\int_0^1f\,e_p$. For $R\ge1$,
\[
 \sum_{|p|\ge R}|\hat f(p)|^2\le\big(M_H^2+2(N+1)M^2\big)\,R^{-3/4}.
\]
\end{lemme}
\begin{proof}
We extend $f$ by periodicity. For $0<\tau<1$, $\int_0^1|f(x+\tau)-f(x)|^2dx\le M_H^2\tau^{3/4}+4(N+1)M^2\tau$, the second term coming from the $x$ such that $[x,x+\tau]$ contains one of the $N$ points or the cut. By Parseval, the left-hand side is $\sum_p|e^{2\pi\ii p\tau}-1|^2|\hat f(p)|^2$. We average over $\tau\in[0,1/R]$ as in Lemma~\ref{IIA:lem:queue}.
\end{proof}

\section{Dictionary}
A \emph{contact operation} is the datum of integers $g_+,g_-\ge0$ and of a finitely supported function $\omega(p;Q;Q')$ on $\Z\times\Z^{g_+}\times\Z^{g_-}$. It acts on a bounded function $f$ of the positions $(s_G;t_G)\in\T^{g_+}\times\T^{g_-}$, and on a tensor $c$ of bidegree $(A,B)$, $A\ge g_+$, $B\ge g_-$, by
\begin{align*}
 (\cO f)(x)&=\sum_p\overline{e_p(x)}\sum_{Q,Q'}\omega(p;Q;Q')\,\hat f(Q;Q'),\\
 (\hat\cO c)(p,K';L')&=\sum_{Q,Q'}\omega(p;Q;Q')\,c(Q,K';Q',L').
\end{align*}
Thus the Fourier coefficient of $\cO f$ at the holomorphic letter $p$ is $\hat\cO\hat f(p)$. By Lemma~\ref{IIIC:lem:pos}, the contacts are of this type (Table~\ref{tab:contacts}).
\begin{center}\small
\tableheading{contacts}{Contact operators in Fourier and position variables}
\begin{tabular}{@{}lll@{}}
\toprule
$\hat\cO$ & $(g_+,g_-)$ & $(\cO f)(x)$\\
\midrule
$\ka^R_A$ & $(2,0)$ & $\iint\eta_R(v_1)\eta_R(v_2)\,f(x+v_1,x+v_2)\,dv$\\
$\Phi^R$ & $(2,1)$ & $\iiint\eta_R(v_1)\eta_R(v_2)\eta_R(v_3)\,f(x+v_1,x+v_2;x+v_3)\,dv$\\
$\Psi^R$ & $(2,1)$ & $M_R^x\iint\eta^{(2)}_R(v)\,f(z+v,x;z)\,dv\,dz$\\
\bottomrule
\end{tabular}
\end{center}
For spectator signs $\sigma'=(+^{a'},-^{b'})$ and $x'\in\T^{a'+b'}$, we write $(\cO J)_{\sigma'}(x;x')$ for the result of $\cO$ applied to the group positions of the kernel $J_{(+^{g_+},-^{g_-},\sigma')}(s_G;t_G;x')$, at fixed $x'$. We write $\cK^R$, $\cT^R$, $\cU^R$ for the operations of the three lines of the table.
\begin{lemme}[dictionary]\label{IVH:lem:dico}
Let $Y$ be an observable with kernels of order $n_0$, with coefficients $y$. Write $J_\emptyset=Y$ and $\sigma'=(+^{a'},-^{b'})$.
\begin{resultitems}
\item[\textup{(a)}] If $1\le a'+b'\le n_0$, for every bounded function $\chi$ of the lists $z_0$ of bidegree $(a',b')$,
\[
 \E\sum_{z_0}\chi(z_0)\,\big|\hat J_{\sigma'}(z_0)\big|^2=\sum_{A,B}(A)_{a'}(B)_{b'}\sum_{z_0,z'}\chi(z_0)\,\big|y_{A,B}(z_0,z')\big|^2 .
\]
\item[\textup{(b)}] Let $\cO$ be a contact operation with $g_++g_-+a'+b'\le n_0$ and $\chi$ a bounded function of the lists $(p,K';L')$ of bidegree $(1+a',b')$. Writing $\widehat{(\cO J)_{\sigma'}}$ for the Fourier coefficients in $(x;x')$,
\[
 \E\sum_{p,K',L'}\chi\,\big|\widehat{(\cO J)_{\sigma'}}(p,K';L')\big|^2=\sum_{A,B}(A)_{g_++a'}\,(B)_{g_-+b'}\sum_z\chi\,\big|(\hat\cO\,y_{A,B})(z)\big|^2,\qquad\chi=\chi(p,K';L'),
\]
where $z=(p,K',K;L',L)$ runs over the lists of bidegree $(A-g_++1,B-g_-)$. For $\chi=1$, the left-hand side is $\E\,\|(\cO J)_{\sigma'}\|^2_{L^2}$.
\end{resultitems}
\end{lemme}
\begin{proof}
Let $z$ be a list of bidegree $(n_+,n_-)$, $n=n_++n_-\le n_0$, and $V=\hat J_\sigma(z)$, with $\sigma=(+^{n_+},-^{n_-})$. Then $|V|\le\fM$. Its coefficient of bidegree $(a,b)$ at $z'$ is $\bk{w_{[z']},V}/\sqrt{a!\,b!}$. By (K2), this is $\bk{w_{[z,z']},Y}/\sqrt{a!\,b!}=\sqrt{A!\,B!/(a!\,b!)}\ y_{A,B}(z,z')$, with $A=n_++a$, $B=n_-+b$. The $L^2(\mu)$ norm of $V$ is that of its coefficients, and $A!/a!=(A)_{n_+}$. This gives (a), after summation over $z=z_0$ with the weight $\chi$. For (b), the variable $\widehat{(\cO J)_{\sigma'}}(p,K';L')$ is the linear combination $\sum_{Q,Q'}\omega(p;Q;Q')\,\hat J(Q,K';Q',L')$, the positions being arranged by type thanks to the symmetry in (K1). Its coefficient at $(K;L)$ is therefore $\sqrt{A!\,B!/(a!\,b!)}\,(\hat\cO y_{A,B})(p,K',K;L',L)$, and we conclude in the same way.
\end{proof}

\section{Proof of Theorem~\ref{IVH:th:contacts}}
\emph{\textup{(R1)}.} By Lemma~\ref{IVH:lem:dico}(a) with $\chi=1$ and Parseval's identity, $\sum_{A,B}(A)_{a'}(B)_{b'}\|y_{A,B}\|^2=\E\|J_{\sigma'}\|^2_{L^2}\le\E\,\fM^2$. Summing over $a'+b'=k$ with the coefficients $\binom k{a'}$, we obtain $\sum_d(d)_k\|y\|_d^2\le2^k\,\E\,\fM^2$ for $1\le k\le18$. For $k=0$, the sum is $\|Y\|_2^2\le\E\,\fM^2$. Hence $\tn y\le C\,\|\fM\|_{L^2}$.

\emph{Tail of $y$.} Let $a'\ge1$ and $\chi$ the indicator of $\{|z_{0,1}|>R\}$, where $z_{0,1}$ is the first holomorphic letter. With the other positions fixed, the function of the first position is bounded by $\fM$ and Hölder with constant $H$ outside $a'+b'-1$ points. By Lemma~\ref{IVH:lem:queue}, the left-hand side of Lemma~\ref{IVH:lem:dico}(a) is at most $C\,\E(\fM+H)^2R^{-3/4}$. We conclude as in the proof of Corollary~\ref{IVG:cor:R}, by the symmetry of $y_{A,B}$ and $(A)_{a'}/A=(A-1)_{a'-1}$, and likewise for the antiholomorphic letters. This gives $\tn{\un_{>R}\,y}\le C\,\|\fM+H\|_{L^2}R^{-3/8}$.

\subsection{Contacts}
We treat type $A$. For type $B$, since $Y$ is real, $y_{B,A}(L;K)=\overline{y_{A,B}(K;L)}$, hence
\[
 \ka^R_B[y_{A,B}](K;p,L'')=\overline{\ka^R_A[y_{B,A}](p,L'';K)},
\]
and likewise for $\varphi^R_B$, so all statements carry over. Fix $0\le k\le19$ spectators with signs $\sigma'=(+^{a'},-^{b'})$, $a'+b'=k$. A contact involves at most three further positions, so $k+3\le n_0$.

\subsection{Estimates in position}
Almost surely, for every $R\ge1$,
\begin{equation}\label{IVH:eq:pos}
 \big\|(\cK^RJ)_{\sigma'}-\cK J\big\|_{L^2}+\big\|(\cT^RJ)_{\sigma'}-\cT J\big\|_{L^2}+\big\|(\cU^RJ)_{\sigma'}-\cU J\big\|_{L^2}\le C\,(\fM+H)\,R^{-3/8},
\end{equation}
the norms being those of $L^2(\T^{1+k})$, and $\cK J$, $\cT J$, $\cU J$ being formed with the kernels of signs $(+,+,\sigma')$ or $(+,+,-,\sigma')$.

For $\cK^R$ and $\cT^R$, this is Lemma~\ref{IVH:lem:contact}, with $g=2$ or $3$, all factors equal to $\eta_R$, and the bounds in (K1). For $\cU^R$, we first apply Lemma~\ref{IVH:lem:contact} to the group $(s_1,t_1)$, with $\nu=\eta^{(2)}_R\otimes\delta_0$ and the $k+1$ other positions $(x,x')$. Writing $\cJ[\cdot]$ for the half-sum of the two ordered values, we obtain
\[
 \Big\|\int C^\nu(z;\cdot)\,dz-\cU J\Big\|_{L^2(dx\,dx')}\le\big\|C^\nu-\cJ[\cdot]\big\|_{L^2(dz\,dx\,dx')}\le C\,(\fM+H)\,R^{-3/8},
\]
where $C^\nu(z;x,x')=\int\eta^{(2)}_R(v)\,J(z+v,x,z,x')\,dv$. The operator $M_R$ has norm at most $1$. It remains to estimate $(M_R^x-1)\,\cU J$. For fixed $z$ and $x'$ the function $x\mapsto\cJ[\cdot](z;x,x')$ is bounded by $\fM$ and Hölder continuous with constant $H$ away from $k+1$ points. The multiplier $1-h(p/R)$ vanishes for $|p|\le R$ and has modulus at most $1$. Thus only the Fourier tail contributes. Lemma~\ref{IVH:lem:queue} gives $\|(M^x_R-1)\,\cJ[\cdot](z;\cdot,x')\|_{L^2(dx)}\le C(\fM+H)R^{-3/8}$, and integration in $z$ and $x'$ finishes the estimate.

\subsection{Limits and rates}\label{IVH:sec:rates}
By Lemma~\ref{IVH:lem:dico}(b) with $\chi=1$, applied to the difference of two operations, and by \eqref{IVH:eq:pos}, for $R'\ge R$,
\[
 \sum_{A,B}(A)_{a'+2}(B)_{b'}\,\big\|\ka^R_A[y_{A,B}]-\ka^{R'}_A[y_{A,B}]\big\|^2=\E\,\big\|(\cK^RJ)_{\sigma'}-(\cK^{R'}J)_{\sigma'}\big\|^2\le C\,\E(\fM+H)^2\,R^{-3/4}.
\]
For $a'=b'=0$, this shows that $\ka^R_A[y_{A,B}]$ converges in $\ell^2$ as $R\to\infty$, for each $(A,B)$ with $A\ge2$. We write $\ka_{A;A,B}$ for its limit. Letting $R'$ tend to infinity, by Fatou's lemma on the left and \eqref{IVH:eq:pos} on the right,
\begin{equation}\label{IVH:eq:taux}
 \sum_{A,B}(A)_{a'+2}(B)_{b'}\,\big\|\ka^R_A[y_{A,B}]-\ka_{A;A,B}\big\|^2\le\E\,\big\|(\cK^RJ)_{\sigma'}-\cK J\big\|^2\le C\,N^2\,R^{-3/4}.
\end{equation}
The same holds for $\Phi^R$ and $\Psi^R$, with the weights $(A)_{a'+2}(B)_{b'+1}$ and limits $\Phi_{A,B}$, $\Psi_{A,B}$. We set $\varphi_{A;A,B}=\Phi_{A,B}-2\Psi_{A,B}$.

\emph{Weights.} By the identity $\sum_{a'+b'=k}\binom k{a'}(\alpha)_{a'}(\beta)_{b'}=(\alpha+\beta)_k$,
\begin{align*}
 \sum_{a'+b'=k}\binom k{a'}(A)_{a'+2}(B)_{b'}&=A(A-1)\,(d-2)_k,\\
 \sum_{a'+b'=k}\binom k{a'}(A)_{a'+2}(B)_{b'+1}&=A(A-1)B\,(d-3)_k .
\end{align*}
Summing \eqref{IVH:eq:taux} with the coefficients $\binom k{a'}$, then over $k\le18$, and since $(1+d)^{18}\le C\sum_{k\le18}(d-2)_k$ for $d\ge2$ and $A(A-1)\ge2$ for $A\ge2$, we obtain $\sum_d(1+d)^{18}\|\ka^R_A[y]-\ka_A\|_d^2\le CN^2R^{-3/4}$. By the Cauchy--Schwarz inequality, $\tn c\le C\big(\sum_d(1+d)^{18}\|c\|_d^2\big)^{1/2}$. This gives (i) for $\ka_A$. The same argument applies to $\varphi_A$, with $d\ge3$ and $A(A-1)B\ge2$.

\emph{Formulas.} Let $(A,B)$ be fixed with $A+B\le n_0$, $A\ge2$, and $\sigma'=(+^{A-2},-^B)$. By (K2) with $z'$ empty and Lemma~\ref{IIIC:lem:pos}, $\sqrt{A!\,B!}\ \ka^R_A[y_{A,B}]$ is the tensor of Fourier coefficients of $\E\,(\cK^RJ)_{\sigma'}$, which converges in $L^2$ to $\E\,\cK J$ by \eqref{IVH:eq:pos}. This is the first formula of (iii), and the second is obtained in the same way.

\subsection{Bounds and tails}
Fix a bounded weight $\chi$. In the identity of Lemma~\ref{IVH:lem:dico}(b), the left-hand side converges by \eqref{IVH:eq:pos} and the right-hand side by \eqref{IVH:eq:taux}. We obtain
\begin{equation}\label{IVH:eq:lim}
 \E\sum_{p,K',L'}\chi\,\big|\widehat{\cK J}(p,K';L')\big|^2=\sum_{A,B}(A)_{a'+2}(B)_{b'}\sum_z\chi(p,K';L')\,\big|\ka_{A;A,B}(z)\big|^2,
\end{equation}
with the same identity for the pairs $\cT J$ and $\Phi_{A,B}$, and $\cU J$ and $\Psi_{A,B}$.

\emph{Bounds.} Taking $\chi=1$ gives $\E\|\cK J\|^2\le\E\,\fM^2$ on the left-hand side. The other two kernels satisfy $\|\cT J\|,\|\cU J\|\le\fM$. Summing with the weights introduced above, we obtain $\tn{\ka_A}+\tn{\varphi_A}\le C\|\fM\|_{L^2}$.

\emph{Fourier tails.} We first estimate the tail in a single spatial argument. By Lemma~\ref{IVH:lem:contact}, the kernels $\cK J$ and $\cT J$ are bounded by $\fM$ and Hölder continuous with constant $H$ in each chamber of $[0,1]^{1+k}$. For fixed $z$ the same bounds hold for the integrand of $\cU J$ away from $z$. If we vary just one of the $1+k$ positions, we encounter at most $k+1$ exceptional points. Thus Lemma~\ref{IVH:lem:queue} bounds the squared Fourier tail by $C(\fM+H)^2R^{-3/4}$ for indices $|q|>R$. For $\cU J$ we first apply Cauchy--Schwarz in $z$.

We next transfer the estimate to the list of Fourier indices. Apply \eqref{IVH:eq:lim} first with $\chi$ equal to the indicator of $\{|p|>R\}$, then, when $a'\ge1$, with the indicator of $\{|K'_1|>R\}$ and, when $b'\ge1$, with that of $\{|L'_1|>R\}$. The limiting tensor $\ka_{A;A,B}(p,K'';L)$ inherits symmetry in $K''$ and $L$ from its approximants. Consequently the sum of squares over lists with at least one entry of $K''$ of modulus $>R$ is bounded by $A-2$ times the sum restricted to $|K''_1|>R$. The corresponding factor is $B$ for the list $L$. Since
\begin{align*}
 (A-2)\,A(A-1)\,(d-3)_k&=\sum_{a'+b'=k+1,\ a'\ge1}\binom k{a'-1}(A)_{a'+2}(B)_{b'},\\
 B\,A(A-1)\,(d-3)_k&=\sum_{a'+b'=k+1,\ b'\ge1}\binom k{a'}(A)_{a'+2}(B)_{b'},
\end{align*}
we obtain, for each of the three types of letters, a weighted sum at most $CN^2R^{-3/4}$, then $\sum_d(1+d)^{18}\|\un_{>R}\,\ka_A\|_d^2\le CN^2R^{-3/4}$ as above. The families $\Phi$ and $\Psi$ are handled likewise, with a factor $B$ and one degree less. This proves (ii).\qed

\endgroup

\begingroup
\providecommand{\ii}{}\renewcommand{\ii}{\mathrm i}
\providecommand{\E}{}\renewcommand{\E}{\mathbb E}
\providecommand{\R}{}\renewcommand{\R}{\mathbb R}
\providecommand{\C}{}\renewcommand{\C}{\mathbb C}
\providecommand{\Z}{}\renewcommand{\Z}{\mathbb Z}
\providecommand{\fM}{}\renewcommand{\fM}{\mathfrak M}
\providecommand{\cD}{}\renewcommand{\cD}{\mathcal D}
\providecommand{\cW}{}\renewcommand{\cW}{\mathcal W}
\providecommand{\cO}{}\renewcommand{\cO}{\mathcal O}
\providecommand{\ka}{}\renewcommand{\ka}{\varkappa}
\providecommand{\bk}{}\renewcommand{\bk}[1]{\langle#1\rangle}
\providecommand{\un}{}\renewcommand{\un}{\mathbf 1}
\providecommand{\tn}{}\renewcommand{\tn}[1]{|\!|\!|#1|\!|\!|}
\ivlevels
\debutpartie{IV-I}{Functions of several spectral data}{1}
\noindent We have verified (R1)--(R3) at a single rank. We now pass to smooth functions of several spectral data. The chain rule distributes the spatial arguments among different factors. We keep track of their relative order so that the resulting contact estimates remain uniform in the averaging scale, with explicit dependence on the size of the spectral window.

\section{Composition across several ranks}
We keep the notation of Parts \partref{IV-G} and \partref{IV-H}: coefficients $y=(y_{A,B})$ of a variable $Y\in L^2(\mu)$, $d=A+B$, chambers, $[0,1]^n_*$, Fourier coefficients $\hat J_\sigma$, contacts $\ka^R_X$, $\varphi^R_X$, norm $\tn\cdot$.

We use Definition~\ref{IVH:def:obs}. The task is to verify (K1) and (K2) for the composite function and to estimate its two majorants.
\subsection{Functions of several ranks}
Let $N\ge1$. For $1\le r\le N$, we are given a rank $i_r\in\Z$ and one of the four data of this rank, namely $\mu_{i_r}-\pi i_r$, $l_{i_r}$, $t_{i_r}-\pi i_r$ or $\varrho_{i_r}$. We write $\Phi_r$ for the white-noise variable, $J^{(r)}_\sigma$ for its kernels, and $\Phi=(\Phi_1,\dots,\Phi_N)$. For $m\ge1$, let $w_m=\un_{[-m,m]}$ and $\Phi^m=(\Phi^m_1,\dots,\Phi^m_N)$ the values of the same data at $u_{w_m}$, the energies being read from the origins $o_{i_r}$ of the filter. We set $i_*=\max_r|i_r|$.

Let $\cD\subset\R^N$ be open, $\phi\in C^\infty(\cD;\R)$, $n_0\ge1$, and
\[
 \Lambda_\phi(z)=\max\Big(1,\ \max_{|\alpha|\le n_0}|\partial^\alpha\phi(z)|\Big),\qquad z\in\cD .
\]
\textbf{Hypothesis (H).} For every $m$ and every realization, $\Phi^m\in\cD$. Almost surely, $\Phi\in\cD$. Moreover, $\bar\Lambda_q=\sup_m\|\Lambda_\phi(\Phi^m)\|_{L^q}$ is finite for every $q<\infty$.
\begin{theoreme}[composition]\label{IVI:th:comp}
Under hypothesis \textup{(H)}, $Y=\phi(\Phi)$ is an observable with kernels of order $n_0$, with kernels
\begin{equation}\label{IVI:eq:JY}
 J^Y_\sigma(x)=\sum_\pi\sum_{c:\pi\to\{1,\dots,N\}}(\partial_c\phi)(\Phi)\prod_{B\in\pi}J^{(c(B))}_{\sigma_B}(x_B),\qquad\partial_c=\prod_{B\in\pi}\partial_{z_{c(B)}},
\end{equation}
where $\pi$ runs over the partitions of $\{1,\dots,n\}$. Its majorants are
\[
 \fM_Y=\mathsf B_{n_0}\,N^{n_0}\,\Lambda_\phi(\Phi)\,\fM_*^{\,n_0},\qquad H_Y=4n_0^2\,(1+i_*)^{3/8}\,\fM_Y,\qquad\fM_*=\max_r\fM_{i_r},
\]
where $\mathsf B_{n_0}$ is the number of partitions of a set with $n_0$ elements and $\fM_i$ the majorant of order $n_0$ of rank $i$. Moreover
\[
 \|Y\|_{\rm ker}\le C(n_0,b)\,N^{n_0+1}\,(1+i_*)^{3/8}\,\bar\Lambda_4 .
\]
\end{theoreme}

The composition estimate is most useful when the number of spectral data grows. We spell out the dependence on their number and on the largest rank, since both will increase with the spectral window.\par\nopagebreak[3]
\begin{corollaire}\label{IVI:cor:plusieurs}\leavevmode\par\nobreak
\begin{resultitems}
\item[\textup{(a)}] Under hypothesis \textup{(H)} with $n_0=22$, $Y=\phi(\Phi)$ satisfies \textup{(R1)}, \textup{(R2)}, \textup{(R3)} with $s=3/8$ and
\[
 C_Y\le C(b,h)\,N^{23}\,(1+i_*)^{3/8}\,\bar\Lambda_4 .
\]
\item[\textup{(b)}] If $\cD=\R^N$ and $|\partial^\alpha\phi(z)|\le L\,(1+|z|)^\varkappa$ for $|\alpha|\le22$, with $L\ge1$ and $\varkappa\ge0$, then \textup{(H)} holds, and $C_Y\le C(\varkappa,b,h)\,L\,N^{24+\varkappa/2}\,(1+i_*)^{3/8}$.
\item[\textup{(c)}] For complex-valued $\phi$, the same statements hold, applied to its real and imaginary parts.
\end{resultitems}
\end{corollaire}
For instance, every polynomial in the data of ranks $|i|\le L$ satisfies (R1)--(R3), with a constant polynomial in $L$. No attempt has been made to reduce the exponents of $N$. Hypothesis (H) is designed for functions that are smooth only on a domain, with derivatives controlled by quantities whose moments are known, for instance the inverse width of the bands (Corollary~\ref{IVE:cor:donnees}).

\section{Composition}
\begin{lemme}\label{IVI:lem:ipp}
Let $\Lambda_0\subset\Z$ be finite, $n\ge1$, and $Y$ a function of class $C^n$ of the $(g_k)_{k\in\Lambda_0}$, whose partial derivatives of order at most $n$ are square integrable. For every list $z=(K;L)$ of degree $n$ with letters in $\Lambda_0$, and every list $z'$,
\[
 \Big\langle w_{[z']},\ \prod_j\frac\partial{\partial g_{k_j}}\prod_j\frac\partial{\partial\bar g_{l_j}}\,Y\Big\rangle=\bk{w_{[z,z']},Y}.
\]
\end{lemme}
\begin{proof}
If $z'$ has a letter outside $\Lambda_0$, both sides vanish. Otherwise, the proof of Lemma~\ref{IVG:lem:ipp} shows that $\bk{g_kP-\partial_{\bar g_k}P,\,G}=\bk{P,\partial_{g_k}G}$ for every polynomial $P$ and every $G$ of class $C^1$ such that $G$ and $\partial_{g_k}G$ are square integrable. Moreover, $g_kw_{[z']}-\partial_{\bar g_k}w_{[z']}=w_{[k,z']}$ by Lemma~\ref{IIIA:lem:wick}. We thus remove the letters of $z$ one at a time.
\end{proof}
\begin{proof}[Proof of Theorem~\ref{IVI:th:comp}]
\emph{Bounds and symmetries.} By Part~\partref{IV-H}, \eqref{IVH:eq:holder}, the kernels $J^{(r)}_\sigma$ are bounded by $\fM_*$ and are Hölder continuous in each chamber with constant $H_*=4n_0(1+i_*)^{3/8}\fM_*$. In \eqref{IVI:eq:JY} each partition $\pi$ contributes $N^{|\pi|}$ terms, each bounded in modulus by $\Lambda_\phi(\Phi)\,\fM_*^{|\pi|}$. Summing over the partitions gives $|J^Y_\sigma|\le\fM_Y$. We also have $|Y|\le\Lambda_\phi(\Phi)\le\fM_Y$.

Suppose that $x$ and $\tilde x$ lie in the same chamber. Then $x_B$ and $\tilde x_B$ retain the same ordering for every block. Varying one factor at a time, we see that the product of $|\pi|$ kernels changes by at most $|\pi|\,H_*\,\fM_*^{|\pi|-1}|x-\tilde x|^{3/8}$. Summing as before gives the Hölder constant $H_Y$. The symmetry of $J^Y$ follows from that of the $J^{(r)}$, since a permutation merely rearranges the sum over partitions. Finally, $J^Y_{-\sigma}=\overline{J^Y_\sigma}$ because $\phi$ and the spectral data are real. This proves (K1).

\emph{The chain rule for filtered noise.} Fix $m$. For every realization, the spectral data depend smoothly on the potential at $u_{w_m}$, and their kernels $J^{(r),m}_\sigma$ are bounded by $\fM^m_{i_r}$ (Theorem~\ref{IVF:th:princ}). Since $\Phi^m\in\cD$, the composition $\phi(\Phi_1,\dots,\Phi_N)$ is also smooth at $u_{w_m}$. The chain rule gives its kernels $J^{Y,m}_\sigma$ by the same formula \eqref{IVI:eq:JY}, now with $\Phi^m$ and $J^{(r),m}$. Indeed, in Lemma~\ref{IVG:lem:coh}(a) we may set the rank $i$ of the carrier equal to $0$, so that the envelope coincides with the kernel. The preceding argument then bounds the filtered kernels by $\fM^m_Y=\mathsf B_{n_0}N^{n_0}\Lambda_\phi(\Phi^m)(\fM^m_*)^{n_0}$.

As in the proof of Proposition~\ref{IVG:prop:filtre}, the map $g\mapsto Y^m(g)=\phi(\Phi^m)$ is of class $C^\infty$ in the variables $g_k$ with $|k|\le m$. Its derivatives of order $n\le n_0$ are bounded by $2^n\fM^m_Y$. More precisely, $\prod\partial_{g_{k_j}}\prod\partial_{\bar g_{l_j}}Y^m=\hat J^{Y,m}_\sigma(K;L)$ whenever all the indices belong to $[-m,m]$. Lemma~\ref{IVI:lem:ipp} therefore gives, for $m$ at least as large as the radius of $z$,
\begin{equation}\label{IVI:eq:K2m}
 \bk{w_{[z']},\hat J^{Y,m}_\sigma(z)}=\bk{w_{[z,z']},Y^m}.
\end{equation}
\emph{Moment estimates.} Since the weights $w_m$ belong to $\cW_2$, Part~\partref{IV-F} gives $\E(\fM^m_*)^q\le\sum_r\E(\fM^m_{i_r})^q\le N\,C(n_0,q,b)$ for every $q$. Hölder's inequality and (H) now yield $\|\fM^m_Y\|_{L^q}\le C(n_0,q,b)\,N^{n_0+1}\,\bar\Lambda_{2q}$ uniformly in $m$.

\emph{Passage to the limit.} By Theorem~\ref{IVG:th:lim}, both $\Phi^m\to\Phi$ and $\sup_x|J^{(r),m}_\sigma-J^{(r)}_\sigma|\to0$ in probability as $m\to\infty$. Almost surely, $\Phi\in\cD$. The continuity of the derivatives of $\phi$ on $\cD$ therefore gives $\partial_c\phi(\Phi^m)\to\partial_c\phi(\Phi)$ and $Y^m\to Y$ in probability. Substituting these limits into the composition formula yields $\sup_x|J^{Y,m}_\sigma-J^Y_\sigma|\to0$ in probability. The uniform $L^4$ bounds from the preceding step upgrade this convergence to convergence in $L^2$. We may thus pass to the limit in \eqref{IVI:eq:K2m} and obtain (K2).

It remains to estimate the limiting kernel norm. Along a subsequence, $\Lambda_\phi(\Phi^m)\to\Lambda_\phi(\Phi)$ almost surely, so Fatou's lemma gives $\|\Lambda_\phi(\Phi)\|_{L^4}\le\bar\Lambda_4$. Combining this with $\|\fM_*^{n_0}\|_{L^4}\le C(n_0,b)N$ yields $\|\fM_Y\|_{L^2}\le C(n_0,b)N^{n_0+1}\bar\Lambda_4$ and hence the asserted bound on $\|Y\|_{\rm ker}$.
\end{proof}
Taking $N=1$ and $\phi(z)=z$ recovers Theorem~\ref{IVG:th:jets} in the form (K2). Each of the four spectral data at a given rank admits kernels of every order, and the argument at any fixed order uses only finitely many derivatives.
\begin{proof}[Proof of Corollary~\ref{IVI:cor:plusieurs}]
Part (a) follows from Theorem~\ref{IVI:th:comp} and Theorem~\ref{IVH:th:contacts}. For part (b), combine the growth condition $\Lambda_\phi(z)\le L\,(1+|z|)^\varkappa$ with $|z|\le\sqrt N\max_r|z_r|$. Corollary~\ref{IVE:cor:donnees}(c) bounds the moments of the filtered data uniformly in the rank and in $m$. Bounding the maximum by the sum of the corresponding powers gives $\E\max_r|\Phi^m_r|^{q}\le N\,C(q,b)$, so that $\bar\Lambda_4\le C(\varkappa,b)\,L\,N^{\varkappa/2+1}$. Part (c) follows from the linearity of the contacts in $y$.
\end{proof}

\endgroup

\begingroup
\providecommand{\ii}{}\renewcommand{\ii}{\mathrm i}
\providecommand{\E}{}\renewcommand{\E}{\mathbb E}
\providecommand{\R}{}\renewcommand{\R}{\mathbb R}
\providecommand{\C}{}\renewcommand{\C}{\mathbb C}
\providecommand{\Z}{}\renewcommand{\Z}{\mathbb Z}
\providecommand{\fM}{}\renewcommand{\fM}{\mathfrak M}
\providecommand{\cD}{}\renewcommand{\cD}{\mathcal D}
\providecommand{\sM}{}\renewcommand{\sM}{\mathsf M}
\providecommand{\sP}{}\renewcommand{\sP}{\mathsf P}
\providecommand{\vr}{}\renewcommand{\vr}{\varrho}
\providecommand{\bk}{}\renewcommand{\bk}[1]{\langle#1\rangle}
\providecommand{\un}{}\renewcommand{\un}{\mathbf 1}
\ivlevels
\ivheading{Removing the window}
\providecommand{\fW}{}\renewcommand{\fW}{\mathfrak W}
\providecommand{\cW}{}\renewcommand{\cW}{\mathcal W}
\providecommand{\cJ}{}\renewcommand{\cJ}{\mathcal J}
\providecommand{\cG}{}\renewcommand{\cG}{\mathcal G}
\providecommand{\sM}{}\renewcommand{\sM}{\mathsf M}
\providecommand{\sP}{}\renewcommand{\sP}{\mathsf P}
\providecommand{\sB}{}\renewcommand{\sB}{\mathsf B}
\providecommand{\sH}{}\renewcommand{\sH}{\mathsf H}
\providecommand{\sO}{}\renewcommand{\sO}{\mathsf O}
\providecommand{\sJ}{}\renewcommand{\sJ}{\mathsf J}
\providecommand{\sC}{}\renewcommand{\sC}{\mathsf C}
\providecommand{\sj}{}\renewcommand{\sj}{\mathsf j}
\providecommand{\sm}{}\renewcommand{\sm}{\mathsf m}
\providecommand{\se}{}\renewcommand{\se}{\mathsf e}
\providecommand{\sd}{}\renewcommand{\sd}{\mathsf d}
\providecommand{\bk}{}\renewcommand{\bk}[1]{\langle#1\rangle}
\providecommand{\un}{}\renewcommand{\un}{\mathbf 1}
\providecommand{\vr}{}\renewcommand{\vr}{\varrho}
\debutpartie{IV-J}{Spectral coordinates on finite windows}{1}
\noindent The composition theorem of Part~\partref{IV-I} applies at any fixed window size. The question is how much we lose when we double the window. For a fixed index $j$, the effect of distant gaps on the phase of $Z_j^L$ is of first order in the reciprocal distance. We extract this contribution as a sum $D_j^L$ and write $Z_j^L=R_j^L e^{\mathrm i D_j^L}$. The factor $R_j^L$ can now be estimated by absolute values. The sum $D_j^L$ requires cancellation.

\section{The regular factor and the phase}
We fix the observed rank $j$, an order $n_0\ge1$, and $L\ge2+2|j|$. We write $W_L=\{|i|\le L\}$. The white-noise data are, for $i\in\Z$: $t_i$, $\vr_i$, $d_i=\mu_i$ and $l_i$ (Part \partref{II-C}), with kernels bounded by the majorant $\fM_i$ of order $n_0$ (Part \partref{IV-G}), with $A_i$ the majorant of the transfer (Part \partref{IV-E}). Almost surely, the gaps $G_i=[t_i-r_i,t_i+r_i]$, $r_i=\sqrt{\vr_i}$, are arranged in order, separated by bands of width at least $(eA_i^2)^{-1}$, and $d_i\in G_i$ (Theorem~\ref{IIC:th:lacunes}; Corollary~\ref{IVE:cor:donnees}). Formulas~\eqref{IVA:eq:D0} and~\eqref{IVA:eq:sys} then define
\[
 R^L_j=\sqrt{A^L_j}\,\Big(t_j-d_j+\ii\,\frac{l_j}{U^L_j(d_j)}\Big)\,e^{\ii B^L_j},\qquad D^L_j=\sum_{i\in W_L}\alpha_il_i,\qquad Z^L_j=R^L_j\,e^{\ii D^L_j},
\]
where $U^L$, $E^L$ solve the harmonic system of the window $W_L$, and $\alpha_i=1/(\pi(j-i))$, $\alpha_j=0$. These are complex random variables. We set
\[
 \sM_L=2+\max_{i\in W_L}\max\big(2^{n_0}\,\fM_i,\ eA_i^2\big),\qquad\sP_L=P\big(2\,\sM_{2L},\log(4L)\big),
\]
where $P$ is a polynomial with nonnegative coefficients, depending only on $n_0$. We take twice the polynomial in the bounds of Part~\partref{IV-A} for $n_0$ parameters, so that each sum of two terms in Theorem~\ref{IVJ:th:fin} below satisfies the stated bound. For every $q<\infty$ and every $\epsilon>0$,
\begin{equation}\label{IVJ:eq:mom}
 \|\sM_L\|_{L^q}+\|\sP_L\|_{L^q}\le C(q,\epsilon,n_0,b)\,L^\epsilon .
\end{equation}
Indeed the moments of $\fM_i$ and $A_i$ are bounded uniformly in $i$, and, for $q'\ge q$,
\[
 \Big\|\max_{i\in W}X_i\Big\|_{L^q}\le\Big(\sum_{i\in W}\E|X_i|^{q'}\Big)^{1/q'}\le|W|^{1/q'}\,\sup_i\|X_i\|_{L^{q'}} .
\]
\begin{theoreme}\label{IVJ:th:obs}
The real and imaginary parts of $R^L_j$ and of $Z^L_j$ are observables with kernels of order $n_0$, with $\|\cdot\|_{\rm ker}\le C(n_0,b)\,L^{n_0+2}$. In particular $R^L_j$ and $Z^L_j$ satisfy hypotheses \textup{(R1)}, \textup{(R2)}, \textup{(R3)} of Part \partref{III-B}, with $s=3/8$ and $C_Y\le C(b,h)\,L^{24}$.
\end{theoreme}
We write $J^{R,L}_\sigma$ and $J^{Z,L}_\sigma$ for the kernels of $R^L_j$ and $Z^L_j$, complex combinations of those of the real and imaginary parts.
\begin{theoreme}[fine bounds]\label{IVJ:th:fin}
Almost surely, for $1\le n\le n_0$, every $\sigma\in\{\pm\}^n$ and every $x\in[0,1]^n_*$,
\[
 |R^L_j|+\big|J^{R,L}_\sigma(x)\big|\le\sP_L,\qquad\big|R^{2L}_j-R^L_j\big|+\big|J^{R,2L}_\sigma(x)-J^{R,L}_\sigma(x)\big|\le\frac{\sP_L}L\,.
\]
Moreover $|J^{Z,L}_\sigma(x)|\le C_{n_0}\,(1+\log L)^{n_0}\,\sM_L^{\,n_0}\,\sP_L^{\,n_0+1}$.
\end{theoreme}
With \eqref{IVJ:eq:mom}, the regular factor and its kernels are therefore bounded in every $L^q$ by $C L^\epsilon$, uniformly in the positions, and their dyadic differences by $C L^{-1+\epsilon}$. Hence the regular factor converges, with its kernels, as $L\to\infty$. The Hölder constants of the kernels, on the other hand, are controlled only by Theorem~\ref{IVJ:th:obs}, polynomially in $L$.

\section{The window coordinates as functions of the data}
\subsection{The function and its domain}\label{IVJ:sec:domain}
Let $N=4(2L+1)$. A point $z\in\R^N$ is written $z=(\tau_i,\vr_i,\delta_i,l_i)_{i\in W_L}$. We associate with it $t_i=\pi i+\tau_i$, $d_i=\pi i+\delta_i$, $r_i=\sqrt{\vr_i}$, $a_i=t_i-r_i$, $b_i=t_i+r_i$ and $G_i=[a_i,b_i]$. Let $\cD_L$ be the set of $z$ such that $\vr_i\ge0$ for all $i$, $a_{i+1}>b_i$ for $i,i+1\in W_L$, and $\operatorname{dist}(d_i,G_i)<1/(16M(z))$, where
\[
 M(z)=2+\max_i\max\Big(|\tau_i|,\ r_i,\ |l_i|,\ \frac1{a_{i+1}-b_i}\Big).
\]
It is a relatively open subset of the closed set $\{\vr_i\ge0\ \forall i\}$. For $z\in\cD_L$, the datum $(t_i,\vr_i)$ is $M(z)$-admissible in the sense of Part \partref{IV-A}, and $d_i$ lies in the neighbourhood $N_i$ of $G_i$ where $U^L_i$ and $E^L_i$ are defined. The formulas above therefore define functions $\phi^R_L(z)=R^L_j$ and $\phi^Z_L(z)=Z^L_j$ on $\cD_L$.
\begin{remarque}\label{IVJ:rem:N}
In Theorem~\ref{IVA:th:coord}(i), the hypothesis $d_i(s)\in G_i(s)$ can be replaced by $d_i(s)\in N_i(\theta(s))$. Its proof uses this hypothesis only to evaluate $U_i$ and $E_i$ at $d_i$, which Theorem~\ref{IVA:th:der} of that part allows on $N_i$, and for the bound $|t_j-d_j|\le M$, which becomes $|t_j-d_j|\le M+\delta$. Moreover the first bound of that theorem, $|\partial_s^\gamma R^L_j|\le P$, uses only the data of the window $W_L$.
\end{remarque}

Allowing the Dirichlet point to move in a neighbourhood of its gap gives room to vary the spectral parameters independently. We use this freedom to estimate the derivatives of the regular factor and the coordinate itself.\par\nopagebreak[3]
\begin{lemme}\label{IVJ:lem:phi}
The functions $\phi^R_L$ and $\phi^Z_L$ are continuous on $\cD_L$, of class $C^\infty$ on its interior $\{z\in\cD_L:\vr_i>0\ \forall i\}$, and their partial derivatives of every order extend continuously to $\cD_L$. For $|\alpha|\le n_0$ and $z\in\cD_L$,
\[
 |\partial^\alpha\phi^R_L(z)|+|\partial^\alpha\phi^Z_L(z)|\le P\big(2M(z),\log(2L)\big),
\]
where $P$ is a polynomial with nonnegative coefficients depending only on $n_0$.
\end{lemme}
\begin{proof}
Let $z_0$ be an interior point, and $c_1,\dots,c_p$ coordinates, $p\le N$. For small $s\in\R^p$, $\theta(s)=z_0+\sum_as_ae_{c_a}$ lies in the interior of $\cD_L$, is $2M(z_0)$-admissible, and satisfies $|l_i(s)|\le2M(z_0)$ and $d_i(s)\in N_i(\theta(s))$. The first derivatives of the data in $s$ are $0$ or $1$, and the higher ones vanish. It is a datum with common parameters of constant $2M(z_0)$. By Theorem~\ref{IVA:th:coord}(i) and Remark~\ref{IVJ:rem:N}, $s\mapsto\phi^R_L(\theta(s))$ is of class $C^n$ for every $n$, with $|\partial_s^\gamma\phi^R_L(\theta(s))|\le P(2M(z_0),\log 2L)$ for $|\gamma|\le n$, the polynomial depending only on $n$ and $p$. With $p=N$, this shows that $\phi^R_L$ is $C^\infty$ on the interior. A derivative $\partial^\alpha$, $|\alpha|\le n_0$, involves only $p\le n_0$ coordinates. It is therefore bounded by $P(2M(z_0),\log2L)$, with a polynomial depending only on $n_0$.

Now let $z_0\in\cD_L$ with some $\vr_i$ equal to zero. The same reasoning applies on the open set of small $s$ such that $\vr_i(s)>0$ for all $i$. The partial derivatives are bounded there at every order, hence uniformly Lipschitz, and they extend continuously to the boundary. Finally, $D^L_j$ is linear in $z$, with first derivatives $|\alpha_i|\le1$, and $\phi^Z_L=\phi^R_L\,e^{\ii D^L_j}$. We conclude by Leibniz's formula, changing $P$ if necessary.
\end{proof}

\subsection{Two complements to the composition theorem}

A closed gap places the squared half-width on the boundary of its domain. We first explain why the chain rule still applies there.\par\nopagebreak[3]
\begin{lemme}\label{IVJ:lem:bord}
Let $\cD$ be a relatively open subset of $\R^{N_1}\times[0,\infty)^{N_2}$, and $\phi$ a continuous function on $\cD$, of class $C^\infty$ on the interior $\cD^\circ$, whose partial derivatives extend continuously to $\cD$. Let $s\mapsto\theta(s)\in\cD$ be of class $C^\infty$ on an open subset of $\R^p$. Then $\phi\circ\theta$ is of class $C^\infty$, and its derivatives are given by the chain rule, written with the extensions of the derivatives of $\phi$.
\end{lemme}
\begin{proof}
Let $\theta_\epsilon$ be obtained by adding $\epsilon>0$ to the last $N_2$ components of $\theta$. Locally, for small $\epsilon$, $\theta_\epsilon$ takes values in $\cD^\circ$, and $\phi\circ\theta_\epsilon$ is $C^\infty$, with derivatives given by the formula. As $\epsilon\to0$, these derivatives converge locally uniformly to the same formula written with the extensions, and $\phi\circ\theta_\epsilon\to\phi\circ\theta$.
\end{proof}

We can now adapt the composition theorem to the coordinates of a finite window. Besides allowing closed gaps, we must account for the choice of origin from which the filtered data are measured.\par\nopagebreak[3]
\begin{lemme}\label{IVJ:lem:ext}
Theorem~\ref{IVI:th:comp} still holds with the following two changes:
\begin{resultitems}
\item[\textup{(a)}] the domain $\cD$ is a relatively open subset of $\R^{N_1}\times[0,\infty)^{N_2}$ and $\phi$ is as in Lemma~\ref{IVJ:lem:bord}, $\Lambda_\phi$ being defined with the extensions;
\item[\textup{(b)}] the values $\Phi^m_r$ of the filter are read from $\pi i_r$ instead of $o_{i_r}$.
\end{resultitems}
\end{lemme}
\begin{proof}
(a) The proof of that theorem uses two properties of $\phi$. The first is the smoothness of the composed functional and the formula for its derivatives, which Lemma~\ref{IVJ:lem:bord} gives along $s\mapsto\Phi[u_{w_m}+\sum s_\nu f_\nu]$. The second is the continuity of its partial derivatives on $\cD$. (b) The two readings differ by the deterministic constant $o_i-\pi i=2b^2c(\tau_{-i}w_m)$, of modulus at most $2b^2|i|/(m-|i|)$ for $m>|i|$ (Theorem~\ref{IVE:th:conv}), since $c(w_m)=0$ for the symmetric window. It tends to $0$, hence $\Phi^m\to\Phi$ in probability in both readings. The kernels do not change. The rest of the proof uses $\Phi^m$ only through hypothesis (H), which we write with the chosen reading.
\end{proof}

\section{Proof of Theorem~\ref{IVJ:th:obs}}\label{IVJ:sec:observables}
We apply Theorem~\ref{IVI:th:comp}, complemented by Lemma~\ref{IVJ:lem:ext}, to the $N=4(2L+1)$ data $\Phi=(t_i-\pi i,\vr_i,d_i-\pi i,l_i)_{i\in W_L}$, to the domain $\cD_L$ and to the real and imaginary parts of $\phi^R_L$ and $\phi^Z_L$. It remains to verify hypothesis (H).

\emph{Domain.} For the weight $w_m$ and every realization, $\Phi^m$ is the family of spectral data of the bounded potential $u_{w_m}$, read from $\pi i$. The gaps are arranged in order, $d_i\in G_i$, and the bands neighbouring the gap of rank $i$ have width at least $(e(A^m_i)^2)^{-1}>0$ (Lemma~\ref{IVE:lem:borne} and Corollary~\ref{IVE:cor:donnees}(b)). Hence $\Phi^m\in\cD_L$. Likewise $\Phi\in\cD_L$ almost surely.

\emph{Moments.} By Lemma~\ref{IVJ:lem:phi}, $\Lambda_\phi(\Phi^m)\le P(2M(\Phi^m),\log2L)$. By Part \partref{IV-E} (Theorem~\ref{IVE:th:loc} and Corollary~\ref{IVE:cor:donnees}), $|t^m_i-o_i|$ and $r^m_i$ are at most $C_1(K^m_i)^{8/3}$, $|l^m_i|\le\log A^m_i$, and the inverse width of the bands is at most $e(A^m_i)^2$. Moreover, $|o_i-\pi i|\le C(b)(1+\log L)$ for every $m$. Indeed, $o_i-\pi i=2b^2c(\tau_{-i}w_m)$, and $c(\tau_{-i}w_m)$ is the sum of the $1/(4\pi n)$ over the $n\ne0$ such that $|n-i|\le m$. This sum has modulus at most $1$ if $m>2L$, where opposite terms cancel, and at most $(1+\log3L)/(2\pi)$ otherwise. The moments of $K^m_i$ and $A^m_i$ being bounded uniformly in $i$ and $m$, we obtain as for \eqref{IVJ:eq:mom} $\ \bar\Lambda_q\le C(q,\epsilon,n_0,b)\,L^\epsilon$.

The theorem therefore gives observables with kernels, with $\|\cdot\|_{\rm ker}\le C\,N^{n_0+1}(1+L)^{3/8}\bar\Lambda_4\le C(n_0,b)\,L^{n_0+2}$. For $n_0=22$, Theorem~\ref{IVH:th:contacts} gives (R1)--(R3).\qed

\section{Uniform estimates under Fourier filtering}
\subsection{Even filters}\label{IVM:sec:filters}
Let $h$ be the cutoff function of Part \partref{III-B}, and $V_h=\int_\R|(h^2)'|$. We write $\fW$ for the set of weights $w=(w_k)_{k\in\Z}$ with values in $[0,1]$, finitely supported, \emph{even} ($w_{-k}=w_k$), and such that $V(w)=\sum_k|w_{k+1}^2-w_k^2|\le V_h$. It is a subset of the class $\cW_{V_h}$ of Part \partref{IV-D}. It contains the weights $k\mapsto h(k/m)$, $m\ge1$, since $h$ is even. We set $\fW^*=\fW\cup\{1\}$, where the weight $w\equiv1$ denotes white noise. For $w\in\fW$, the filtered noise $u_w=\sum_kw_kg_ke_k$ is a trigonometric polynomial, defined for every realization. Throughout this part, the constants $C$ do not depend on the filter $w\in\fW^*$. Figure~\ref{fig:filters} contrasts the filter with the spectral window of Part~\partref{IV-A}.

For $w\in\fW$ and a realization, we write $t^w_i$, $\vr^w_i$, $d^w_i=\mu^w_i$, $l^w_i$ for the spectral data of rank $i$ of $u_w$, $A^w_i$ for the majorant of the transfer (Part \partref{IV-E}) and $\fM^w_i$ for the majorant of order $n_0$ (Theorem~\ref{IVF:th:princ}). The four data are functionals of the class $\mathfrak J_i(n_0,\fM^w_i;u_w)$. Their kernels are the product of the carrier of rank $i$ and an envelope bounded by $\fM^w_i$ and Hölder of exponent $3/8$, with constant $\fM^w_i$, in each chamber. For $w\equiv1$, these are the objects of white noise (Part \partref{IV-G}). For every $q<\infty$,
\begin{equation}\label{IVM:eq:mom}
 \sm_q:=\sup_{w\in\fW^*}\ \sup_{i\in\Z}\ \big\|\fM^w_i+A^w_i\big\|_{L^q}<\infty
\end{equation}
(Parts \partref{IV-D} to \partref{IV-F}). The energies are read from $\pi i$, so the data are $t^w_i-\pi i$, $\vr^w_i$, $d^w_i-\pi i$, $l^w_i$.

\schema{filters}{%
\begin{tikzpicture}[x=1mm,y=1mm,font=\small,>={Stealth[length=1.7mm]}]
 \draw[->,line width=.4pt] (-58,0)--(60,0) node[below]{$k$};
 \draw[densely dashed,line width=.45pt] (-56,12)--(56,12);
 \draw[line width=.7pt] (-56,0)--(-36,0) to[out=0,in=180] (-18,12)--(18,12) to[out=0,in=180] (36,0)--(56,0);
 \foreach \x/\l in {-36/{-2m},-18/{-m},18/{m},36/{2m}} {\draw[line width=.4pt] (\x,-1.2)--(\x,1.2); \node[below] at (\x,-1.5) {$\l$};}
 \node[above,font=\footnotesize] at (0,12.3) {$w_k=h(k/m)$};
 \node[above,font=\footnotesize] at (45,12.3) {$w\equiv1$};
 \node[left,font=\footnotesize] at (-58,12) {$1$};
 \begin{scope}[yshift=-24mm]
 \draw[->,line width=.4pt] (-58,0)--(60,0) node[below]{$\lambda$};
 \foreach \i/\r in {-3/2.1,-2/1.4,-1/2.6,0/1.8,1/2.9,2/1.5,3/2.3} \draw[line width=2.6pt] (9*\i-\r,0)--(9*\i+\r,0);
 \foreach \i/\r in {-6/1.7,-5/2.4,-4/1.6,4/2.2,5/1.5,6/2} \draw[black!38,line width=2.6pt] (9*\i-\r,0)--(9*\i+\r,0);
 \draw[line width=.4pt] (-30.5,-3.2)--(-30.5,-5.2)--(30.5,-5.2)--(30.5,-3.2);
 \node[below,font=\footnotesize] at (0,-5.6) {window $W_L$: gaps of rank $|i|\le L$};
 \node[above,font=\footnotesize] at (9,1.4) {$G_i$};
 \end{scope}
\end{tikzpicture}}{Two truncations (schematic). Above: a filter $w\in\fW$ multiplies the Fourier modes of the potential. The weights $h(\cdot/m)$ equal $1$ on $[-m,m]$ and vanish outside $[-2m,2m]$, and $w\equiv1$ is white noise. Below: the window $W_L$ keeps the gaps of rank $|i|\le L$ of the filtered potential. The constants of this part do not depend on the filter.}

\subsection{Window coordinates of a filtered noise}
Let $\phi^R_L$, $\phi^Z_L$ be the functions of \S\ref{IVJ:sec:domain}, defined on the domain $\mathcal D_L$. For a bounded potential $v$ whose data of ranks $|i|\le L$ form a point of $\mathcal D_L$, we write $R^L_j[v]$, $Z^L_j[v]$ for the values of these functions on these data, and $D^L_j[v]=\sum_{i\in W_L}\alpha_il_i[v]$. Thus $Z^L_j=R^L_j\,e^{\ii D^L_j}$. For $w\in\fW$ we write $R^{L,w}_j=R^L_j[u_w]$, likewise $D^{L,w}_j$, $Z^{L,w}_j$, and $J^{R,L,w}_\sigma$, $J^{D,L,w}_\sigma$, $J^{Z,L,w}_\sigma$ for their kernels at $u_w$. Let
\[
 \omega(i)=b^2\big(1+V_h+\log(1+|i|)\big),\qquad\sM^w_L=2+\omega(L)+\max_{i\in W_L}\max\big(2^{n_0}\fM^w_i,\ e(A^w_i)^2\big).
\]
\begin{theoreme}[window coordinates]\label{IVM:th:fen}
There are a polynomial $P$ with nonnegative coefficients and a constant $C_{n_0}$, depending only on $n_0$, such that, with
\[
 \sP^w_L=P\big(2\sM^w_{2L},\log4L\big),\quad\sB^w_L=C_{n_0}(1+\log L)^{n_0}(\sM^w_L)^{n_0}(\sP^w_L)^{n_0+1},\quad\sH^w_L=C_{n_0}L^{n_0+3/8}(\sM^w_L)^{n_0}\sP^w_L ,
\]
we have, for every $w\in\fW$ and every realization:
\begin{resultitems}
\item[\textup{(i)}] $R^L_j$, $D^L_j$ and $Z^L_j$ are functionals smooth at $u_w$. For $1\le n\le n_0$, they have bounded kernels, continuous on each chamber, invariant under simultaneous permutation of signs and positions; the kernels of $\overline{Z^L_j}$ are $\overline{J^{Z,L,w}_{-\sigma}}$.
\item[\textup{(ii)}] For $1\le n\le n_0$ and $x\in[0,1]^n_*$:
\begin{align*}
 |R^{L,w}_j|+\big|J^{R,L,w}_\sigma(x)\big|&\le\sP^w_L,&\big|J^{D,L,w}_\sigma(x)\big|&\le(1+\log2L)\,\sM^w_L,\\
 |Z^{L,w}_j|+\big|J^{Z,L,w}_\sigma(x)\big|&\le\sB^w_L,&\big|R^{2L,w}_j-R^{L,w}_j\big|+\big|J^{R,2L,w}_\sigma(x)-J^{R,L,w}_\sigma(x)\big|&\le\sP^w_L/L .
\end{align*}
\item[\textup{(iii)}] In each chamber, $|J^{Z,L,w}_\sigma(x)-J^{Z,L,w}_\sigma(\tilde x)|\le\sH^w_L\,|x-\tilde x|^{3/8}$.
\end{resultitems}
For white noise, \textup{(ii)} and \textup{(iii)} hold almost surely for the variables and kernels of Theorem~\ref{IVJ:th:obs}. Moreover:
\begin{resultitems}
\item[\textup{(iv)}] for all $q<\infty$ and $\epsilon>0$, $\ \sup_{w\in\fW^*}\big(\|\sM^w_L\|_{L^q}+\|\sP^w_L\|_{L^q}+\|\sB^w_L\|_{L^q}\big)\le C(q,\epsilon,n_0,b,h)\,L^\epsilon$, and $\sup_{w\in\fW^*}\|\sH^w_L\|_{L^q}\le C(q,n_0,b,h)\,L^{n_0+1}$;
\item[\textup{(v)}] for all $L$, $q<\infty$ and $\epsilon>0$ there is $m_0$ such that, for every $m\ge m_0$ and every $w\in\fW$ equal to $1$ on $[-m,m]$,
\[
 \big\|Z^{L,w}_j-Z^L_j\big\|_{L^q}+\max_{n\le n_0,\ \sigma}\ \Big\|\sup_{x\in[0,1]^n_*}\big|J^{Z,L,w}_\sigma(x)-J^{Z,L}_\sigma(x)\big|\Big\|_{L^q}\le\epsilon .
\]
\end{resultitems}
\end{theoreme}

\begin{lemme}[origins]\label{IVM:lem:orig}
For $w\in\fW$ and $i\in\Z$, the origin $o_i=\pi i+2b^2c(\tau_{-i}w)$ of the filter satisfies $|o_i-\pi i|\le\omega(i)$.
\end{lemme}
\begin{proof}
We may assume $i\ge1$, the case $i\le-1$ being symmetric and $c(w)=0$ by evenness. We have $4\pi\,c(\tau_{-i}w)=\sum_{n\ne0}w_{n-i}^2/n=\sum_{n\ge1}(w_{n-i}^2-w_{n+i}^2)/n$, since $w_{-n-i}=w_{n+i}$. For $n\le2i$, the term has modulus at most $1/n$, and $\sum_{n\le2i}1/n\le1+\log2i$. For $n>2i$, we have $|w_{n-i}^2-w_{n+i}^2|\le\sum_{k=n-i}^{n+i-1}|w_{k+1}^2-w_k^2|$ and $1/n<1/(2i)$. Each $k$ appears for at most $2i$ values of $n$, hence the sum over $n>2i$ is at most $V(w)\le V_h$. Thus $|o_i-\pi i|\le\frac{b^2}{2\pi}(1+V_h+\log2i)\le\omega(i)$.
\end{proof}
\begin{proof}[Proof of Theorem~\ref{IVM:th:fen}]
\emph{Domain.} Let $w\in\fW$ and fix a realization. The gaps of $u_w$ are arranged in order, $d^w_i\in G_i$, and the bands neighbouring the gap of rank $i$ have width at least $(e(A^w_i)^2)^{-1}$ (Lemma~\ref{IVE:lem:borne} and Corollary~\ref{IVE:cor:donnees}(b)). The data read from $o_i$ are bounded by $\fM^w_i$. By Lemma~\ref{IVM:lem:orig}, $|t^w_i-\pi i|$ and $|d^w_i-\pi i|$ are at most $\fM^w_i+\omega(i)$, and $r^w_i\le1+\vr^w_i\le1+\fM^w_i$. The data of ranks $|i|\le L$ therefore form a point $\Phi^w$ of $\mathcal D_L$, with $M(\Phi^w)\le\sM^w_L$.

\emph{\textup{(i)}.} This is the ``filtered noise'' step of the proof of Theorem~\ref{IVI:th:comp}, complemented by Lemma~\ref{IVJ:lem:bord}. All we need here is that $u_w$ is a bounded potential whose data lie in the domain. The kernels are given by formula~\eqref{IVI:eq:JY},
\begin{equation}\label{IVM:eq:comp}
 J^{Y,w}_\sigma(x)=\sum_\pi\sum_{c}(\partial_c\phi)(\Phi^w)\prod_{B\in\pi}J^{(c(B)),w}_{\sigma_B}(x_B),
\end{equation}
where $\phi$ is the real or imaginary part of $\phi^R_L$ or of $\phi^Z_L$, and $J^{(r),w}$ the kernels of the $N=4(2L+1)$ data. The kernels of $D^L_j$ are $\sum_{i\in W_L}\alpha_iJ^{l_i,w}_\sigma$. The symmetry is that of the kernels of the data. The kernels of the conjugate are obtained by conjugating \eqref{IVM:eq:comp}, since the data are real.

\emph{(ii) Values and kernels.} Apply Theorem~\ref{IVA:th:coord}(i) first to the constant family of data on $W_{2L}$. This gives the two bounds for the values of the regular factor and its difference. To obtain the kernel bounds with the same dependence on $L$, we test the derivatives against approximate point masses.

Let $F_K\ge0$ be the Fejér kernel of order $K$, a trigonometric polynomial of integral $1$. Fix $x$ in a chamber of $[0,1]^n$ and $c\in\{1,\ii\}^n$, and set $f_\nu(y)=c_\nu F_K(y-x_\nu)$. For $s\in\R^n$ close to $0$, let $\theta_K(s)=(t_i,\vr_i,d_i,l_i)_{i\in W_{2L}}$ be the family of data of $u_w+\sum_\nu s_\nu f_\nu$. It is of class $C^\infty$ in $s$ (Theorem~\ref{IVF:th:princ}). At $s=0$, its derivatives are
\[
 \partial_s^\gamma(\text{datum of rank }i)=D^{|\gamma|}\Phi_i[u_w](f_{\nu_1},\dots,f_{\nu_{|\gamma|}}),\qquad\text{of modulus at most }2^{|\gamma|}\,\fM^w_i,
\]
since the kernels of the data are bounded by $\fM^w_i$ and $\|f_\nu\|_{L^1}=1$. At $s=0$, the datum is $\sM^w_{2L}$-admissible, its derivatives of order at most $n_0$ and the $|l_i|$ are at most $\sM^w_{2L}$, and $d_i\in G_i$. By continuity, $\theta_K$ is therefore, on a ball centered at $0$, a datum with common parameters of constant $2\sM^w_{2L}$, with $d_i(s)\in G_i(s)$. Theorem~\ref{IVA:th:coord}(i) gives, at $s=0$,
\[
 \big|\partial_{s_1}\cdots\partial_{s_n}\big[R^L_j\circ\theta_K\big]\big|\le\sP^w_L,\qquad\big|\partial_{s_1}\cdots\partial_{s_n}\big[(R^{2L}_j-R^L_j)\circ\theta_K\big]\big|\le\frac{\sP^w_L}L.
\]
Now $\partial_{s_1}\cdots\partial_{s_n}[R^L_j\circ\theta_K](0)=D^nR^L_j[u_w](f_1,\dots,f_n)=\sum_\sigma\int J^{R,L,w}_\sigma(y)\prod_\nu c_\nu^{\sigma_\nu}F_K(y_\nu-x_\nu)\,dy$, with $c^+=c$, $c^-=\bar c$. As $K\to\infty$, this quantity tends to
\[
 T(c)=\sum_\sigma J^{R,L,w}_\sigma(x)\prod_\nu c_\nu^{\sigma_\nu},
\]
by continuity of the kernels in $x$. Hence $|T(c)|\le\sP^w_L$ for every $c\in\{1,\ii\}^n$. Finally, $J^{R,L,w}_\sigma(x)=\sum_{\varepsilon\in\{0,1\}^n}\prod_\nu\frac12(-\ii\sigma_\nu)^{\varepsilon_\nu}\,T(\ii^{\varepsilon_1},\dots,\ii^{\varepsilon_n})$, as in \S\ref{IVG:sec:components} of Part~\partref{IV-G}, so that $|J^{R,L,w}_\sigma(x)|\le\sP^w_L$. The same holds for the difference.

\emph{Kernels of $Z^L_j$.} For the phase $D^L_j$ the kernels are simply $\sum_{i\in W_L}\alpha_iJ^{l_i,w}_\sigma$. Their absolute values are bounded by $\sum_i|\alpha_i|\,\fM^w_i\le(1+\log2L)\,\sM^w_L$. To recover the coordinate write $Z^L_j=\phi(\operatorname{Re}R^L_j,\operatorname{Im}R^L_j,D^L_j)$, where $\phi(\rho_1,\rho_2,\delta)=(\rho_1+\ii\rho_2)e^{\ii\delta}$. Every derivative of the outer function is bounded in modulus by $1+|\rho|$. Applying the composition formula to these three real arguments, gives at most $\mathsf B_n3^n$ terms. Each is bounded by $(1+\sP^w_L)$ times a product of at most $n$ kernels of $R^L_j$ or $D^L_j$. We absorb the factor of two for sums of bounds into $P$ and $C_{n_0}$.

\emph{\textup{(iii)}.} The kernel of a datum of rank $i$ is $e^{2\pi\ii\,i\,\sigma\cdot x}E(x)$, with $|E|\le\fM^w_i$ and $|E(x)-E(\tilde x)|\le\fM^w_i|x-\tilde x|^{3/8}$ in a chamber. Since $|e^{\ii a}-e^{\ii\tilde a}|\le2|a-\tilde a|^{3/8}$, it is Hölder with constant at most $8n_0(1+|i|)^{3/8}\fM^w_i$. In \eqref{IVM:eq:comp}, there are at most $\mathsf B_{n_0}N^{n_0}$ terms. Each is a product of at most $n_0$ kernels, bounded by $\sM^w_L$, and of a derivative of $\phi$, bounded by $P(2M(\Phi^w),\log2L)\le\sP^w_L$ (Lemma~\ref{IVJ:lem:phi}). This gives the constant $\sH^w_L$.

\emph{White noise and Theorem~\ref{IVJ:th:fin}.} Take $w_m=\un_{[-m,m]}$ with $m\ge4L$. In the preceding estimates on $W_{2L}$ we may replace $\omega(2L)$ by the actual maximum of $|o_i-\pi i|$, bounded by $2b^2\cdot2L/(m-2L)$. This tends to zero. The transfer majorants $A^m_i,K^m_i$ converge in probability by Lemma~\ref{IVG:lem:centre}, hence so do $\fM^m_i$. The composition formula gives convergence in probability of the values and of the kernels uniformly in the positions, as in the proof of Theorem~\ref{IVI:th:comp}. Thus the bounds pass to the limit with $\sM_{2L}$ and $\sP_L$. This proves Theorem~\ref{IVJ:th:fin} and, since $\sM^1_L\ge\sM_L$, also (ii) and (iii) for white noise.

\emph{\textup{(iv)}.} By \eqref{IVM:eq:mom} and the maximum inequality at the beginning of this part, $\|\sM^w_L\|_{L^q}\le\omega(L)+C(q,q')\,L^{1/q'}$ for every $q'\ge q$. The other majorants are polynomials in $\sM^w_{2L}$ and $\log L$.

\emph{\textup{(v)}.} Otherwise, there would be $\epsilon>0$ and a sequence $w_r\in\fW$, where $w_r$ equals $1$ on $[-m_r,m_r]$ and $m_r\to\infty$, along which the left-hand side exceeds $\epsilon$. By Theorem~\ref{IVG:th:lim}(ii), the data read from $o_i$ and their envelopes converge in probability, uniformly in the positions, to those of white noise. Moreover, $o_i-\pi i=2b^2c(\tau_{-i}w_r)\to0$ (Theorem~\ref{IVE:th:conv}), since $c(w_r)=0$. Hence $\Phi^{w_r}\to\Phi$ in probability. Since $\Phi\in\mathcal D_L$ almost surely and the derivatives of $\phi$ are continuous on $\mathcal D_L$, both sides of \eqref{IVM:eq:comp} converge in probability, uniformly in $x$, to the white-noise kernels. By (ii) and (iv), these quantities are bounded in $L^{2q}$. The convergence therefore holds in $L^q$, a contradiction.
\end{proof}

\endgroup

\begingroup
\providecommand{\ii}{}\renewcommand{\ii}{\mathrm i}
\providecommand{\E}{}\renewcommand{\E}{\mathbb E}
\providecommand{\R}{}\renewcommand{\R}{\mathbb R}
\providecommand{\C}{}\renewcommand{\C}{\mathbb C}
\providecommand{\Z}{}\renewcommand{\Z}{\mathbb Z}
\providecommand{\T}{}\renewcommand{\T}{\mathbb T}
\providecommand{\fM}{}\renewcommand{\fM}{\mathfrak M}
\providecommand{\fB}{}\renewcommand{\fB}{\mathfrak B}
\providecommand{\cG}{}\renewcommand{\cG}{\mathcal G}
\providecommand{\se}{}\renewcommand{\se}{\mathsf e}
\providecommand{\sm}{}\renewcommand{\sm}{\mathsf m}
\providecommand{\bk}{}\renewcommand{\bk}[1]{\langle#1\rangle}
\providecommand{\un}{}\renewcommand{\un}{\mathbf 1}
\ivlevels
\providecommand{\fW}{}\renewcommand{\fW}{\mathfrak W}
\providecommand{\cW}{}\renewcommand{\cW}{\mathcal W}
\providecommand{\cJ}{}\renewcommand{\cJ}{\mathcal J}
\providecommand{\cG}{}\renewcommand{\cG}{\mathcal G}
\providecommand{\sM}{}\renewcommand{\sM}{\mathsf M}
\providecommand{\sP}{}\renewcommand{\sP}{\mathsf P}
\providecommand{\sB}{}\renewcommand{\sB}{\mathsf B}
\providecommand{\sH}{}\renewcommand{\sH}{\mathsf H}
\providecommand{\sO}{}\renewcommand{\sO}{\mathsf O}
\providecommand{\sJ}{}\renewcommand{\sJ}{\mathsf J}
\providecommand{\sC}{}\renewcommand{\sC}{\mathsf C}
\providecommand{\sj}{}\renewcommand{\sj}{\mathsf j}
\providecommand{\sm}{}\renewcommand{\sm}{\mathsf m}
\providecommand{\se}{}\renewcommand{\se}{\mathsf e}
\providecommand{\sd}{}\renewcommand{\sd}{\mathsf d}
\providecommand{\bk}{}\renewcommand{\bk}[1]{\langle#1\rangle}
\providecommand{\un}{}\renewcommand{\un}{\mathbf 1}
\providecommand{\vr}{}\renewcommand{\vr}{\varrho}
\debutpartie{IV-K}{Cancellation in the harmonic sum}{1}
\noindent The size of $l_i$ alone gives no decay as $|i|$ grows. Under an even filter the law can vary with the rank. To sum the harmonic weights we use decorrelation between distant ranks. For the differentiated sums we also exploit oscillation in the spatial arguments and, when averaging removes that oscillation, a symmetry between $i$ and $-i$. The estimates give both the phase and its derivatives in the limit of large windows.

\section{Dyadic increments of the phase}
Fix $w\in\fW^*$ as in Part~\partref{IV-J}. We suppress $w$ in the notation for the data, the coordinates and their kernels. We fix the observed rank $j$, an order $n_0\ge1$, and keep the notation of Parts \partref{IV-G} to \partref{IV-J}: data $l_i$, kernels $J^{l_i}_\sigma(x)=e^{2\pi\ii\,i\,\sigma\cdot x}E^{(i)}_\sigma(x)$ on $[0,1]^n_*$, majorant $\fM_i$ of order $n_0+1$, kernels $\eta_R$, $\eta^{(2)}_R$, constant $c_h$. For $L\ge2+2|j|$ and $L<L'\le2L$, let
\[
 \fB=\{i\in\Z:\ L<|i|\le L'\},\qquad\delta_\fB=D^{L'}_j-D^L_j=\sum_{i\in\fB}\alpha_i\,l_i,\qquad K^\fB_\sigma(x)=\sum_{i\in\fB}\alpha_i\,J^{l_i}_\sigma(x).
\]
The $K^\fB_\sigma$ are the kernels of $\delta_\fB$. For $i\in\fB$, $|j-i|\ge|i|/2$, hence $|\alpha_i|\le2/(\pi L)$ and $\sum_{i\in\fB}|\alpha_i|\le4/\pi$.

\textbf{Contact averages.} Let $1\le n\le n_0$, $\sigma\in\{\pm\}^n$, and $G\subset\{1,\dots,n\}$ a \emph{group}, of cardinality at most $4$, possibly empty. We write $F$ for its complement and $s_G=\sum_{a\in G}\sigma_a$. Let $R\ge1$ and $\nu=\bigotimes_{a\in G}\nu_a$ a measure on $(-\frac12,\frac12]^G$ of the type of Lemma~\ref{IVH:lem:contact}. Each $\nu_a$ is $\eta(v)\,dv$ with $\eta\in\{\eta_R,\eta^{(2)}_R\}$, or the Dirac mass at $0$, the latter for at most one index. For a function $\mathcal J$ on $\T^n$, we set
\[
 C^\nu\mathcal J(x;x_F)=\int\mathcal J\big((x+v_a)_{a\in G};x_F\big)\,d\nu(v),\qquad x\in\T,\ x_F\in\T^F,
\]
and $C^\nu\mathcal J=\mathcal J$ if $G$ is empty. The $L^p$ norms below are taken over the noise and all spatial positions.

\begin{theoreme}\label{IVK:th:som}
For all $n_0\ge1$ and $p\in[2,\infty)$ there is $C=C(n_0,p,b,h)$ such that, for all $w\in\fW^*$, $j$, $L\ge2+2|j|$, $L<L'\le2L$, $1\le n\le n_0$, $\sigma$, $G$, $R\ge1$ and $\nu$ as above,
\[
 \big\|\delta_\fB\big\|_{L^p}+\big\|C^\nu K^\fB_\sigma\big\|_{L^p}\le C\,(1+|j|)\,L^{-1/(5p)} .
\]
\end{theoreme}
The bound is uniform in $R$ and in the choice of the group. For empty $G$, it says that the kernels of the slice tend to zero on average over the positions. They do not tend to zero uniformly in the positions.
\begin{corollaire}\label{IVK:cor:Z}
For white noise, let $L_k=2^k(2+2|j|)$. The sequences $D^{L_k}_j$, $R^{L_k}_j$ and $Z^{L_k}_j$ converge in every $L^p(\mu)$, to limits written $D_j$, $R_j$ and $Z_j=R_j\,e^{\ii D_j}$, and for $p\in[2,\infty)$
\[
 \big\|D_j-D^{L_k}_j\big\|_{L^p}\le C\,(1+|j|)\,L_k^{-1/(5p)},\qquad\big\|Z_j-Z^{L_k}_j\big\|_{L^p}\le C\,(1+|j|)\,L_k^{-1/(10p)} .
\]
\end{corollaire}
This is the definition of the coordinate $Z_j$ of white noise. Its identification with the Birkhoff coordinate of regular potentials belongs to the connection with the smooth theory.

\section{Ordered values}
Let $\cJ$ be a function on $[0,1]^n_*$, uniformly continuous on each chamber, $G\subset\{1,\dots,n\}$ a \emph{group} of $g$ positions and $F$ its complement. For an order $\tau$ of the group, $x\in(0,1)$ and $x_F$ with distinct coordinates different from $x$, the \emph{ordered value} is
\[
 \cJ[\tau](x;x_F)=\lim_{\epsilon\downarrow0}\cJ\big((x+\epsilon\,r^\tau_a)_{a\in G};x_F\big),
\]
where $r^\tau_a$ is the place of $a$ in the order $\tau$ (Definition~\ref{IVH:def:ord}). For a kernel $J_\sigma$ invariant under simultaneous permutation of signs and positions, it depends only on the \emph{word} $\varepsilon_1\cdots\varepsilon_g\in\{\pm\}^g$ formed by the signs of the positions of the group, read from the largest position to the smallest. We write it $J\bk{\varepsilon_1\cdots\varepsilon_g}(x;x_F)$, the signs $\sigma_F$ of the other positions being understood.
\begin{theoreme}[ordered values]\label{IVM:th:ord}
Let $w\in\fW^*$, and $J_\sigma$ the kernels of one of the following functionals: one of the four data of a rank; $R^L_j$, $D^L_j$ or $Z^L_j$. Almost surely, and for every realization if $w\in\fW$, for all $x$ and $x_F$ as above:
\begin{resultitems}
\item[\textup{(a)}] for three positions, we have $J\bk{{-}{+}{+}}-2\,J\bk{{+}{-}{+}}+J\bk{{+}{+}{-}}=-2b^2\,J_{(+,\sigma_F)}(x;x_F)$, and likewise $J\bk{{+}{-}{-}}-2\,J\bk{{-}{+}{-}}+J\bk{{-}{-}{+}}=-2b^2\,J_{(-,\sigma_F)}(x;x_F)$;
\item[\textup{(b)}] for four positions, we have $J\bk{{+}{-}{-}{+}}=J\bk{{-}{+}{+}{-}}$.
\end{resultitems}
In particular, if the group is \emph{neutral}, of two or four positions with as many signs $+$ as signs $-$, then $J\bk{\varepsilon_1\cdots\varepsilon_g}=J\bk{(-\varepsilon_g)\cdots(-\varepsilon_1)}$: the ordered value is unchanged when the word is reversed and the signs exchanged.
\end{theoreme}
In \textup{(a)}, the right-hand side is a kernel of order $n-2$, one of whose positions is $x$. The last assertion follows from \textup{(b)}. Among the six neutral words of length four, only ${+}{-}{-}{+}$ and ${-}{+}{+}{-}$ are not fixed by this operation, and it exchanges them. The two neutral words of length two are fixed.

\section{Kernels with letters and ordered values}
This section is deterministic. A realization is fixed, and $F(x,y;\lambda)$ denotes the transfer of $u_w$, $w\in\fW$, or that of white noise, continuous in $(x,y,\lambda)$ and entire in $\lambda$. We write $B=B_+=\ii b\,e_{12}$, $C=B_-=-\ii b\,e_{21}$, so that
\begin{equation}\label{IVM:eq:sl2}
 [B,C]=b^2\sigma_3,\qquad[\sigma_3,B]=2B,\qquad[\sigma_3,C]=-2C .
\end{equation}
For $X\in M_2(\C)$ we set $X^*=\sigma_1\bar X\sigma_1$, where $\bar X$ is the conjugate matrix and $\sigma_1=e_{12}+e_{21}$. The map $X\mapsto X^*$ is antilinear, satisfies $[X,Y]^*=[X^*,Y^*]$, and exchanges $B$ and $C$.
\subsection{Definitions}
\begin{definition}\label{IVM:def:lettres}
A \emph{kernel with letters} of order $n_0$ is the datum $\sj$ of a number $\sj_\emptyset$, its value, and, for $1\le n\le n_0$, of a function $\sj(x;X)$ of $x\in[0,1]^n_*$ and $X=(X_1,\dots,X_n)\in M_2(\C)^n$, linear in each letter $X_a$, invariant under simultaneous permutation of positions and letters, and uniformly continuous in $x$ on each chamber, for fixed letters; it therefore extends continuously to the closure of each chamber. Its conjugate $\bar\sj$ has value $\overline{\sj_\emptyset}$ and functions $\overline{\sj(x;X^*)}$. A \emph{holomorphic family} $\sj(\nu)$, $\nu\in U$, is a family of kernels with letters, holomorphic in $\nu$, the uniform continuity being locally uniform in $\nu$.

Let $1\le g\le n$, $x\in(0,1)$, and $x'\in[0,1]^{n-g}_*$ with coordinates different from $x$. The \emph{ordered value} of the word $X_1\cdots X_g$ is
\[
 \sj\bk{X_1\cdots X_g}(x;x';X')=\lim_{\epsilon\downarrow0}\ \sj\big(x+g\epsilon,\,x+(g-1)\epsilon,\dots,x+\epsilon,\,x'\,;\,X_1,\dots,X_g,X'\big) ;
\]
the letter $X_1$ occupies the largest position. By uniform continuity, the limit exists, and it is the same along every sequence of positions of the group arranged in this order and tending to $x$. The kernel $\sj$ is \emph{consistent} if, for all words $W_1$, $W_2$, all letters $X$, $Y$, and all $(x;x';X')$,
\begin{equation}\label{IVM:eq:coh}
 \sj\bk{W_1\,X\,Y\,W_2}-\sj\bk{W_1\,Y\,X\,W_2}=\sj\bk{W_1\,[X,Y]\,W_2},
\end{equation}
where, on the right, the matrix $[X,Y]$ is a single letter, and the kernel is of order $n-1$.
\end{definition}
The four operations of Part \partref{IV-G} (\S\ref{IVG:sec:jets}) carry over to kernels with letters, replacing everywhere the signs $\sigma_S$ of a subset $S$ of the positions by the letters $X_S$. The first is the composition $\varphi(\sj^1,\dots,\sj^k)$, with functions
\[
 \sum_\pi\sum_c(\partial_c\varphi)(z)\prod_{B\in\pi}\sj^{c(B)}(x_B;X_B),\qquad\sj^{(r,+)}=\sj^r,\quad\sj^{(r,-)}=\overline{\sj^r}\,,
\]
or, for a function $\varphi$ of real variables, the same formula with $c:\pi\to\{1,\dots,k\}$ and the real partial derivatives, as in \eqref{IVM:eq:comp}. The second is the evaluation $\sj(\sm)$ of a holomorphic family at a kernel $\sm$ with value $\nu_0$, with functions $\sum_{(S,\pi)}(\partial_\nu^{|\pi|}\sj)(\nu_0)(x_S;X_S)\prod_{B\in\pi}\sm(x_B;X_B)$. The third is the root $\operatorname{Rac}(\sd;\nu_0)$, defined by the induction
\[
 \sm(x;X)=-\frac1{\partial_\nu\sd_\emptyset(\nu_0)}\ \sum_{(S,\pi)}{}^{\!\!\prime}\ (\partial_\nu^{|\pi|}\sd)(\nu_0)(x_S;X_S)\prod_{B\in\pi}\sm(x_B;X_B),
\]
the sum excluding the pair $(\emptyset,\{\{1,\dots,n\}\})$. The fourth is the integral $\int_\Gamma\sj(\nu)h(\nu)\,d\nu$. The results are kernels with letters. Indeed, multilinearity, symmetry and uniform continuity pass to finite sums of products and, by Cauchy's inequalities, to the derivatives in $\nu$ of a holomorphic family.

\textbf{The transfer.} For $\lambda\in\C$, let $\sj^T(\lambda)$ be the matrix-valued kernel with letters with value $F(1,0;\lambda)$ and functions, in the chamber where $x_{\tau(1)}<\dots<x_{\tau(n)}$,
\[
 \sj^T(\lambda)(x;X)=F(1,x_{\tau(n)};\lambda)\,X_{\tau(n)}\,F(x_{\tau(n)},x_{\tau(n-1)};\lambda)\cdots X_{\tau(1)}\,F(x_{\tau(1)},0;\lambda).
\]
It is a holomorphic family on $\C$, entry by entry. For the letters $X_a=B_{\sigma_a}$ and $\lambda=o_i+\nu$, $(-1)^i\,\sj^T(\lambda)(x;X)$ is the product of the carrier $e^{2\pi\ii\,i\,\sigma\cdot x}$ and the envelope $\mathsf E_\sigma(\nu;x)$ of the jet $\mathbf T(\nu)$ of Part \partref{IV-G} (\S\ref{IVG:sec:envelopes}). Indeed, $D_{-i}(x)B_\pm D_{-i}(x)^{-1}=e^{\pm2\pi\ii\,i\,x}B_\pm$, and $D_{-i}(1)=(-1)^i$.

\textbf{The data.} For one of the four data of rank $i$, we write $\sj^\Phi$ for the kernel with letters obtained by applying to the family $\nu\mapsto(-1)^i\sj^T(o_i+\nu)$ the operations of Definition~\ref{IVG:def:blanc}, namely root, evaluation, logarithm, integral over the contour, and combinations. For white noise, this makes sense on the event of Lemma~\ref{IVG:lem:blanc} of that part. For $w\in\fW$, it makes sense for every realization, with a contour as in Lemma~\ref{IVG:lem:poids}. In each term of these formulas, the positions are divided into blocks, and the product of the carriers of the blocks is the total carrier. Hence, for the letters $X_a=B_{\sigma_a}$,
\begin{equation}\label{IVM:eq:lettres}
 \sj^\Phi(x;B_{\sigma_1},\dots,B_{\sigma_n})=J^\Phi_\sigma(x),
\end{equation}
the kernel of the datum. For a function $\phi$ of $N$ real data $\Phi_1,\dots,\Phi_N$, of arbitrary ranks, we write likewise $\sj^Y$, $Y=\phi(\Phi)$, for the composition of the $\sj^{\Phi_r}$. By \eqref{IVM:eq:comp} and \eqref{IVM:eq:lettres}, $\sj^Y(x;B_\sigma)=J^Y_\sigma(x)$.

\subsection{Consistency}
\begin{lemme}\label{IVM:lem:T}
Each entry of $\sj^T(\lambda)$ is consistent.
\end{lemme}
\begin{proof}
When the positions of the group tend to $x$ in the order of the word, the transfers between two positions of the group tend to the identity, by continuity of $F$. The ordered value of $X_1\cdots X_g$ is therefore of the form $M_>\,X_1X_2\cdots X_g\,M_<$, where $M_>$ and $M_<$ are the products of transfers and spectator letters located after and before $x$. It is obtained by placing at $x$ the single letter $X_1\cdots X_g$, a product of matrices, and by using $XY-YX=[X,Y]$.
\end{proof}

To carry this identity from the transfer matrix to the spectral data we must see how exchanging two adjacent letters interacts with the chain rule.\par\nopagebreak[3]
\begin{lemme}[stability]\label{IVM:lem:stab}
Consistency is preserved by conjugation, differentiation in $\nu$ of a holomorphic family, the integral, composition, evaluation and the root.
\end{lemme}
\begin{proof}
\emph{Conjugation, differentiation, integral.} The ordered value of $\bar\sj$ is $\overline{\sj\bk{X_1^*\cdots X_g^*}}$, and $[X^*,Y^*]=[X,Y]^*$. For a holomorphic family, the limit defining the ordered value is locally uniform in $\nu$. It therefore commutes with $\partial_\nu$ and with the integral over $\Gamma$, and \eqref{IVM:eq:coh} is linear in $\sj$.

\emph{Composition.} Let $a$ and $a'$ be the two positions of the group carrying $X$ and $Y$ in the word $W_1XYW_2$. They are adjacent in the order of the group. The ordered value of the composition is the sum, over the pairs $(\pi,c)$, of the products of the ordered values of the factors, each block carrying the subword of its letters. We split the partitions into two classes.

If $a$ and $a'$ are in different blocks, let $(\pi',c')$ be the pair obtained by exchanging $a$ and $a'$. No other position of the group lies between $a$ and $a'$. Hence, in each block, the subword of $(\pi,c)$ for $W_1XYW_2$ is that of $(\pi',c')$ for $W_1YXW_2$. The contributions of this class to the two terms on the left of \eqref{IVM:eq:coh} are therefore equal, and cancel.

If $a$ and $a'$ are in the same block $B_0$, the factors of the other blocks are the same for both words, and the difference of the factors of $B_0$ is, by consistency of $\sj^{c(B_0)}$, its ordered value for the subword where $[X,Y]$ replaces $XY$. Now the partitions of this class correspond bijectively to the partitions of the set of the $n-1$ positions where $a$ and $a'$ are merged, and the number of blocks is preserved. The sum over this class is therefore the ordered value of the composition for the word $W_1[X,Y]W_2$.

\emph{Evaluation.} The proof is the same, the ``blocks'' being $S$ and the blocks of $\pi$. We use the consistency of $\partial_\nu^{|\pi|}\sj(\nu_0)$ if $a,a'\in S$, and that of $\sm$ otherwise. The number $|\pi|$ is preserved by the bijection.

\emph{Root.} We argue by induction on the order $n$ of the kernel on the left of \eqref{IVM:eq:coh}. We apply the same reasoning to the induction formula. The excluded pair $(\emptyset,\{\{1,\dots,n\}\})$ is in the second class, and corresponds under the bijection to the excluded pair of order $n-1$. If $a,a'\in S$, we use the consistency of $\partial_\nu^{|\pi|}\sd(\nu_0)$. If they are in a block $B_0$ of $\pi$, this block has fewer than $n$ elements, since the excluded pair is set aside, and we use the induction hypothesis. The sum over the second class is then the induction formula at order $n-1$, for the word $W_1[X,Y]W_2$.
\end{proof}

Each spectral datum is obtained from the transfer by a finite succession of these operations. The same exchange rule thus applies to functions of several data.\par\nopagebreak[3]
\begin{corollaire}\label{IVM:cor:coh}
The kernels with letters $\sj^\Phi$ of the four data of each rank, and $\sj^Y$ for every function $Y=\phi(\Phi_1,\dots,\Phi_N)$ of real data, are consistent.
\end{corollaire}
\begin{proof}
This follows from Lemmas~\ref{IVM:lem:T} and~\ref{IVM:lem:stab}, because the formulas of Definition~\ref{IVG:def:blanc} use only linear combinations, compositions, derivatives in $\nu$, a root, an evaluation and integrals.
\end{proof}
\begin{proof}[Proof of Theorem~\ref{IVM:th:ord}]
Let $\sj$ be the kernel with letters of the functional, consistent by Corollary~\ref{IVM:cor:coh}. For $R^L_j$, $Z^L_j$, we apply it to the real and imaginary parts, and for $D^L_j$ to a linear combination. By \eqref{IVM:eq:lettres} and continuity on the chambers, $J\bk{\varepsilon_1\cdots\varepsilon_g}=\sj\bk{B_{\varepsilon_1}\cdots B_{\varepsilon_g}}$, the spectator letters being the $B_{\sigma_a}$, $a\in F$. We write $\bk{\cdot}$ for $\sj\bk{\cdot}$.

(a) By \eqref{IVM:eq:coh} and \eqref{IVM:eq:sl2}, $\bk{CBB}-\bk{BCB}=\bk{[C,B]B}=-b^2\bk{\sigma_3B}$ and $\bk{BCB}-\bk{BBC}=\bk{B[C,B]}=-b^2\bk{B\sigma_3}$. Hence
\[
 \bk{CBB}-2\bk{BCB}+\bk{BBC}=-b^2\big(\bk{\sigma_3B}-\bk{B\sigma_3}\big)=-b^2\bk{[\sigma_3,B]}=-2b^2\bk{B},
\]
and $\bk B$ is the value of the kernel of order $n-2$ one of whose positions, of sign $+$, is at $x$. The second case is obtained by exchanging $B$ and $C$. Indeed, $[B,C]=b^2\sigma_3$ and $[\sigma_3,C]=-2C$ give $\bk{BCC}-2\bk{CBC}+\bk{CCB}=b^2\bk{[\sigma_3,C]}=-2b^2\bk C$.

(b) By \eqref{IVM:eq:coh}, $\bk{BCCB}=\bk{BCBC}-\bk{BC[B,C]}$ and $\bk{CBBC}=\bk{BCBC}-\bk{[B,C]BC}$, hence
\begin{align*}
 \bk{BCCB}-\bk{CBBC}&=b^2\big(\bk{\sigma_3BC}-\bk{BC\sigma_3}\big)=b^2\big(\bk{[\sigma_3,B]C}+\bk{B[\sigma_3,C]}\big)\\
 &=b^2\big(2\bk{BC}-2\bk{BC}\big)=0 .
\end{align*}
For the last assertion, reversing a word while exchanging the signs fixes ${+}{-}$, ${-}{+}$, ${+}{+}{-}{-}$, ${-}{-}{+}{+}$, ${+}{-}{+}{-}$, ${-}{+}{-}{+}$, and exchanges ${+}{-}{-}{+}$ and ${-}{+}{+}{-}$.
\end{proof}

\section{Symmetry and localization}
We take $\sm_q$ from \eqref{IVM:eq:mom}, at order $n_0+1$. We write $E^{(i)}_\sigma$ for the envelopes of $l_i$, and $\se^{(i)}_\sigma(x)=\E\,E^{(i)}_\sigma(x)$. Thus $|\se^{(i)}_\sigma|\le\sm_1$ and $|\se^{(i)}_\sigma(x)-\se^{(i)}_\sigma(\tilde x)|\le\sm_1|x-\tilde x|^{3/8}$ in each chamber.

For white noise the law is independent of the rank. Indeed, $l_i=l_0\circ\theta_i$ by Theorem~\ref{IIC:th:lacunes}(iv). The centered transfer and gap data are obtained by the same shift, so Definition~\ref{IVG:def:blanc} gives $E^{(i)}_\sigma=E^{(0)}_\sigma\circ\theta_i$. The shift preserves $\mu$, so the bounds on the expected envelopes in this case hold with $\E\,\fM_0$ in place of $\sm_1$. For an even filter we retain the following symmetry.
\begin{lemme}[symmetry of opposite ranks]\label{IVM:lem:sym}
For all $i$, $n\ge1$ and $\sigma\in\{\pm\}^n$: $\ \E\,l_{-i}=\E\,l_i$ and $\ \se^{(-i)}_\sigma=(-1)^n\,\se^{(i)}_{-\sigma}$.
\end{lemme}
\begin{proof}
Let $v$ be a bounded potential and $\tilde v=-\bar v$. Since $\sigma_1Q[v]\sigma_1=Q[\tilde v]$ and $\sigma_1\sigma_3\sigma_1=-\sigma_3$, the transfers satisfy $F[\tilde v](x,-\lambda)=\sigma_1F[v](x,\lambda)\sigma_1$. The matrix $\sigma_1$ fixes $e_0$ and maps $e(\psi)$ to $e(-\psi)$. Hence the rotation of $\tilde v$ at $-\lambda$ is the opposite of that of $v$ at $\lambda$, so that $\mu_{-i}[\tilde v]=-\mu_i[v]$, with the same multiplier, and
\[
 l_{-i}[\tilde v]=l_i[v].
\]
Differentiating in the directions $f_\nu$, which become $-\overline{f_\nu}$, gives $J^{l_{-i}}_\sigma[v](x)=(-1)^nJ^{l_i}_{-\sigma}[\tilde v](x)$. For $v=u_w$, $w\in\fW$, we have $-\overline{u_w}=\sum_kw_k\,(-\overline{g_{-k}})\,e_k$, since $w$ is even. This is the filtered noise of the realization $(-\overline{g_{-k}})_k$, which has the same law. We take expectations. Both kernels have the carrier $e^{-2\pi\ii\,i\,\sigma\cdot x}$. For white noise, we pass to the limit along $w_m=\un_{[-m,m]}$, by Theorem~\ref{IVG:th:lim}.
\end{proof}

For $D\ge1$, let $\cG_{i,D}$ be the $\sigma$-algebra generated by the $g_k$, $|k+i|\le D$. These are the modes near $-i$, around which the carrier concentrates the letters of $l_i$.
\begin{lemme}[localization in modes]\label{IVK:lem:loc}
Let $0\le n\le n_0$, $\sigma\in\{\pm\}^n$, $x\in[0,1]^n_*$, and $X=J^{l_i}_\sigma(x)$, or $X=l_i$ if $n=0$. Then
\[
 \big\|X-\E[X\mid\cG_{i,D}]\big\|_{L^2}^2\le2\,(3+2n)\ \sm_2^2\ D^{-3/4}.
\]
\end{lemme}
\begin{proof}
Let $c=(c_{a,b})$ be the coefficients of $X$. The conditional expectation given $\cG_{i,D}$ has as coefficients those of $X$ restricted to the lists all of whose letters $k$ satisfy $|k+i|\le D$. Indeed, a Wick monomial having a letter outside this set has zero conditional expectation. Hence $\|X-\E[X\mid\cG_{i,D}]\|^2$ is the sum of the $|c_{a,b}(z)|^2$ over the lists having a \emph{distant} letter, $|k+i|>D$. By symmetry of the $c_{a,b}$, it is at most
\[
 \sum_{|k+i|>D}\Big(\sum_{a,b}a\sum_{z'}|c_{a,b}(k,z')|^2+\sum_{a,b}b\sum_{z'}|c_{a,b}(z';k)|^2\Big),
\]
where $k$ occupies the first holomorphic place, then the first antiholomorphic place. For white noise we use Theorem~\ref{IVG:th:jets}. For $w\in\fW$ the same calculation with Proposition~\ref{IVG:prop:filtre} of that part gives, for a list $z'$ of bidegree $(a,b)$ with $\sigma'=(+^a,-^b)$ and $J=J^{l_i}$,
\[
 \bk{w_{[z']},J_\sigma(x)}=\Big(\prod w\Big)(z')\ \E\int J_{(\sigma,\sigma')}(x,x')\,e_{z'}(x')\,dx'\qquad(x\in[0,1]^n_*).
\]
Indeed, Fourier differentiation contributes one weight per letter, and the passage to fixed positions uses only the envelope bounds. Thus in either case $\sqrt a\,c_{a,b}(k,\cdot)$ is the tensor of coefficients of bidegree $(a-1,b)$ of $w_kV_k$, where $V_k=\int J^{l_i}_{(\sigma,+)}(x,y)e_k(y)\,dy$. The first inner sum is $w_k^2\E|V_k|^2\le\E|V_k|^2$. Now $V_k$ is, up to a phase, the Fourier coefficient of index $k+i$ of $y\mapsto E^{(i)}_{(\sigma,+)}(x,y)$, a function bounded by $\fM_i$ and Hölder with constant $\fM_i$ away from the $n$ coordinates of $x$. By Lemma~\ref{IVH:lem:queue}, $\sum_{|k+i|>D}|V_k|^2\le(3+2n)\,\fM_i^2\,D^{-3/4}$. The same holds for the antiholomorphic letters, and $\E\,\fM_i^2\le\sm_2^2$.
\end{proof}

\section{Proof of Theorem~\ref{IVK:th:som}}
Separate the fluctuation of each kernel from its mean by writing $J^{l_i}_\sigma(x)=X_i(x)+m_i(x)$, where $m_i(x)=\E\,J^{l_i}_\sigma(x)=e^{2\pi\ii\,i\,\sigma\cdot x}\,\se^{(i)}_\sigma(x)$ and $X_i$ is centered. For $n=0$ this reads $l_i=X_i+\E\,l_i$. We treat the two contributions differently. For the fluctuations we localize in Fourier space, whereas the means retain the spatial oscillations of the kernels. The constants $C$ below depend only on $n_0$, $p$, $b$ and $h$.

\subsection{Decorrelation of the centered kernels}\label{IVK:sec:decorrelation}
Fix $x$. For a localization radius $D\ge1$, set $\tilde X_i=\E[X_i(x)\mid\cG_{i,D}]$. Conditional expectation preserves centering. More importantly, $\tilde X_i$ and $\tilde X_{i'}$ depend on disjoint sets of Fourier modes whenever $|i-i'|>2D$. Their covariance then vanishes, so only a strip about the diagonal contributes to the second moment,
\[
 \Big\|\sum_{i\in\fB}\alpha_i\tilde X_i\Big\|_{L^2}^2=\sum_{\substack{i,i'\in\fB\\|i-i'|\le2D}}\alpha_i\alpha_{i'}\,\E\big[\tilde X_i\overline{\tilde X_{i'}}\big]\le4L\,(4D+1)\,\frac4{\pi^2L^2}\ 4\,\sm_2^2\le C\,\frac DL\,.
\]
Enlarging the strip reduces the error of localization. Indeed, Lemma~\ref{IVK:lem:loc} gives $\sum_{i\in\fB}|\alpha_i|\,\|X_i-\tilde X_i\|_{L^2}\le C\,D^{-3/8}$. The two errors in $L^2$ are therefore of orders $(D/L)^{1/2}$ and $D^{-3/8}$. Balancing them leads to $D=\lceil L^{4/7}\rceil$ and yields
\[
 \sup_x\ \Big\|\sum_{i\in\fB}\alpha_iX_i(x)\Big\|_{L^2(\mu)}\le C\,L^{-3/14}.
\]
The triangle inequality gives a uniform bound in $L^{2p}(\mu)$, namely $\sum|\alpha_i|\cdot2\sm_{2p}\le C$. Interpolating with the preceding second-moment estimate, we take $\frac1p=\frac\vartheta2+\frac{1-\vartheta}{2p}$ and thus $\vartheta=\frac1{p-1}$. We obtain the bound $C\,L^{-3/(14(p-1))}\le C\,L^{-1/(5p)}$ in $L^p(\mu)$, uniformly in $x$. For $n=0$ this controls the centered part of $\delta_\fB$. For $n\ge1$ we still have to average over the contact positions. Minkowski's inequality gives
\[
 \Big\|C^\nu\Big[\sum_{i\in\fB}\alpha_iX_i\Big]\Big\|_{L^p}\le|\nu|\ \sup_x\Big\|\sum_{i\in\fB}\alpha_iX_i(x)\Big\|_{L^p(\mu)}\le c_h^4\,C\,L^{-1/(5p)} .
\]

\subsection{Averages: two tools}
\begin{lemme}\label{IVK:lem:osc}
Let $\psi$ be a function on $\T$, with $|\psi|\le M$, and $|\psi(y)-\psi(\tilde y)|\le M_H|y-\tilde y|^{3/8}$ when $y$ and $\tilde y$ are separated neither by any of $N$ given points nor by the cut. For every integer $q\ne0$, $\ \big|\int_\T\psi(y)\,e^{2\pi\ii qy}\,dy\big|\le\big(M_H+(N+1)M\big)\,|q|^{-3/8}$.
\end{lemme}
\begin{proof}
Let $h_0=1/(2q)$. The change $y\mapsto y+h_0$ changes the sign of the exponential, hence $2\int\psi\,e^{2\pi\ii qy}=\int(\psi(y)-\psi(y+h_0))\,e^{2\pi\ii qy}\,dy$, of modulus at most $M_H|h_0|^{3/8}+2M(N+1)|h_0|$.
\end{proof}

In a contact integral the same translation also moves the averaging kernel. The cost of this second change depends on the scale of the average.\par\nopagebreak[3]
\begin{lemme}\label{IVK:lem:eta}
For $\eta\in\{\eta_R,\eta^{(2)}_R\}$ and $R\ge1$: $\|\eta\|_\infty\le5R$, and $\int_\T|\eta(v+h_0)-\eta(v)|\,dv\le c'_h\,R\,|h_0|$.
\end{lemme}
\begin{proof}
The function $\eta_R=\sum_ph(p/R)e_p$ has at most $4R+1$ nonzero terms, of modulus at most $1$. By the Poisson formula (Lemma~\ref{IIIC:lem:eta}), $\eta_R(v)=\sum_nR\,\check h(R(v+n))$, hence the integral is at most $\int_\R R\,|\check h(R(v+h_0))-\check h(Rv)|\,dv\le R\,|h_0|\,\|\check h'\|_{L^1}$. The same bound holds for $h^2$.
\end{proof}

\subsection{Averages with a carrier}\label{IVK:sec:carrier}
The average of $C^\nu K^\fB_\sigma$ is $\sum_{i\in\fB}\alpha_iM_i$, with
\[
 M_i(x;x_F)=e^{2\pi\ii\,i\,(s_Gx+\sigma_F\cdot x_F)}\,G_i(x;x_F),\qquad G_i(x;x_F)=\int e^{2\pi\ii\,i\,\sigma_G\cdot v}\ \se^{(i)}_\sigma\big((x+v_a)_{a\in G};x_F\big)\,d\nu(v),
\]
and $|G_i|\le c_h^4\,\sm_1$. Assume that $F$ is nonempty or $s_G\ne0$. This is the case if $G$ is empty. Let $y$ be the variable $x$ if $s_G\ne0$, and otherwise a position $x_{\nu_0}$, $\nu_0\in F$. Let $s$ be its coefficient in the phase, a nonzero integer. For $i\ne k$ in $\fB$,
\[
 \bk{M_k,M_i}_{L^2}=\iint d\nu(v)\,d\bar\nu(v')\ e^{2\pi\ii\,(i\,\sigma_G\cdot v-k\,\sigma_G\cdot v')}\int e^{2\pi\ii(i-k)\,s\,y}\ \psi\ \,dy\,(\cdots),
\]
where $\psi=\se^{(i)}_\sigma(\dots v\dots)\,\overline{\se^{(k)}_\sigma(\dots v'\dots)}$ and where $(\cdots)$ denotes the integral in the other positions, with a phase not depending on $y$. With $v$, $v'$ and the other positions fixed, $\psi$ is a function of $y$ bounded by $\sm_1^2$, Hölder with constant $2\sm_1^2$ as long as no coordinate crosses another one or the cut, which excludes at most $8n+8$ values of $y$. By Lemma~\ref{IVK:lem:osc}, the integral in $y$ is at most $C\,\sm_1^2\,|i-k|^{-3/8}$. Hence
\[
 \Big\|\sum_{i\in\fB}\alpha_iM_i\Big\|_{L^2}^2\le C\,\sm_1^2\sum_{i,k\in\fB}|\alpha_i\alpha_k|\,\bk{i-k}^{-3/8}\le C\,\sm_1^2\,\frac{4L}{L^2}\,L^{5/8}=C\,\sm_1^2\,L^{-3/8}.
\]
Since $|\sum\alpha_iM_i|\le C\sm_1$, $\ \|\sum\alpha_iM_i\|_{L^p}\le C\,L^{-3/(8p)}$.

\subsection{Neutral averages: compensation of opposite ranks}\label{IVK:sec:neutral}
There remains the case where $F$ is empty and $s_G=0$. Then $n=g\in\{2,4\}$, and the mean of $C^\nu K^\fB_\sigma$ is $\sum_{i\in\fB}\alpha_iG_i$, with
\[
 G_i(x)=\int e^{2\pi\ii\,i\,\sigma\cdot v}\ \se^{(i)}_\sigma(x+v)\,d\nu(v),\qquad x+v=(x+v_a)_a .
\]
\emph{First gain.} Let $\kappa^\tau_i=\int_{\{v_{\tau(1)}<\dots<v_{\tau(g)}\}}e^{2\pi\ii\,i\,\sigma\cdot v}\,d\nu(v)$ and $\hat G_i=\sum_\tau\kappa^\tau_i\,\se^{(i)}_\sigma[\tau]$. As in the proof of Lemma~\ref{IVH:lem:contact}, applied to the function $\se^{(i)}_\sigma$ and to the measure $e^{2\pi\ii\,i\,\sigma\cdot v}d\nu$, of total variation at most $c_h^4$,
\[
 \big\|G_i-\hat G_i\big\|_{L^2(dx)}\le C\,\sm_1\,R^{-3/8},\qquad|\hat G_i|\le c_h^4\,\sm_1 .
\]
Let us show that $\hat G_{-i}=\hat G_i$. Let $\bar\tau$ be the reverse order of $\tau$. First $\kappa^\tau_{-i}=\kappa^{\bar\tau}_i$, by the change $v\mapsto-v$, which preserves each $\nu_a$ and reverses the order. Next $\se^{(-i)}_\sigma[\tau]=\se^{(i)}_{-\sigma}[\tau]$, by Lemma~\ref{IVM:lem:sym}, $n$ being even. Finally, $\se^{(i)}_{-\sigma}[\tau]=\se^{(i)}_\sigma[\bar\tau]$. Indeed, the word of the left-hand side is $(-\sigma_{\tau(g)})\cdots(-\sigma_{\tau(1)})$, that of the right-hand side is $\sigma_{\tau(1)}\cdots\sigma_{\tau(g)}$, and they are deduced from each other by reversing and exchanging the signs. The two kernels are deduced from each other by a permutation of the positions. Since the group is neutral, the carrier equals $1$ at the merged positions, and Theorem~\ref{IVM:th:ord} gives the equality for the envelopes of each realization, hence for their expectations. Thus $\hat G_{-i}=\sum_\tau\kappa^{\bar\tau}_i\,\se^{(i)}_\sigma[\bar\tau]=\hat G_i$. The set $\fB$ is symmetric, and $|\alpha_i+\alpha_{-i}|=|2j/(\pi(j^2-i^2))|\le|j|/i^2$ for $|i|\ge2|j|$. Hence
\[
 \Big|\sum_{i\in\fB}\alpha_i\hat G_i\Big|=\Big|\sum_{L<i\le L'}(\alpha_i+\alpha_{-i})\,\hat G_i\Big|\le c_h^4\,\sm_1\,\frac{|j|}L,\qquad\Big\|\sum_{i\in\fB}\alpha_iG_i\Big\|_{L^2(dx)}\le C\,\sm_1\Big(R^{-3/8}+\frac{|j|}L\Big).
\]
\emph{Second gain.} At least one of the factors of $\nu$, say $\nu_a$, is of the form $\eta(v)\,dv$. We translate $v_a$ by $h_0=\sigma_a/(2i)$, which changes the sign of the exponential. Using Lemmas~\ref{IVK:lem:osc} and~\ref{IVK:lem:eta}, together with the Hölder bound for $v_a\mapsto\se^{(i)}_\sigma(x+v)$ away from $g$ points, we obtain
\[
 |G_i(x)|\le\frac{c_h^3}2\Big(\sm_1c'_hR\,|h_0|+\sm_1c_h|h_0|^{3/8}+2\sm_1\cdot5R\cdot g\,|h_0|\Big)\le C\,\sm_1\Big(\frac R{|i|}+|i|^{-3/8}\Big).
\]
\emph{Conclusion.} If $R\le\sqrt L$, the second gain gives $C\,L^{-3/8}$. Otherwise the first gives $C(1+|j|)L^{-3/16}$. In $L^p$, by the uniform bound $|\sum\alpha_iG_i|\le C$, we obtain $C(1+|j|)L^{-3/(8p)}$. For $n=0$, the mean of $\delta_\fB$ is $\sum_{L<i\le L'}(\alpha_i+\alpha_{-i})\,\E\,l_i$ by Lemma~\ref{IVM:lem:sym}, of modulus at most $\sm_1|j|/L$. Together with the fluctuation bound and the carrier estimate, this proves Theorem~\ref{IVK:th:som}.\qed

\section{Proof of Corollary~\ref{IVK:cor:Z}}
By Theorem~\ref{IVK:th:som} with $L'=2L$, $\|D^{L_{k+1}}_j-D^{L_k}_j\|_{L^p}\le C(1+|j|)L_k^{-1/(5p)}$. The right-hand side is summable along dyadic windows. Thus $D^{L_k}_j$ converges in $L^p$, and summing the geometric tail gives the stated remainder. For the regular factor, Theorem~\ref{IVJ:th:fin} gives $\|R^{L_{k+1}}_j-R^{L_k}_j\|_{L^p}\le\|\mathsf P_{L_k}\|_{L^p}/L_k\le C\,L_k^{-1/2}$. Hence $R^{L_k}_j$ converges with $\|R_j-R^{L_k}_j\|_{L^p}\le C\,L_k^{-1/2}$ and $\|R_j\|_{L^{2p}}\le C$. We combine the two limits using the Lipschitz bound for the exponential on the imaginary axis,
\[
 \big|Z_j-Z^{L_k}_j\big|\le\big|R_j-R^{L_k}_j\big|+|R_j|\,\big|D_j-D^{L_k}_j\big|,
\]
and the Cauchy--Schwarz inequality gives $\|Z_j-Z^{L_k}_j\|_{L^p}\le C\,L_k^{-1/2}+C\,(1+|j|)\,L_k^{-1/(10p)}$.\qed

\endgroup

\begingroup
\providecommand{\ii}{}\renewcommand{\ii}{\mathrm i}
\providecommand{\E}{}\renewcommand{\E}{\mathbb E}
\providecommand{\R}{}\renewcommand{\R}{\mathbb R}
\providecommand{\C}{}\renewcommand{\C}{\mathbb C}
\providecommand{\Z}{}\renewcommand{\Z}{\mathbb Z}
\providecommand{\T}{}\renewcommand{\T}{\mathbb T}
\providecommand{\fM}{}\renewcommand{\fM}{\mathfrak M}
\providecommand{\fB}{}\renewcommand{\fB}{\mathfrak B}
\providecommand{\cN}{}\renewcommand{\cN}{\mathcal N}
\providecommand{\cO}{}\renewcommand{\cO}{\mathcal O}
\providecommand{\cK}{}\renewcommand{\cK}{\mathcal K}
\providecommand{\cT}{}\renewcommand{\cT}{\mathcal T}
\providecommand{\cU}{}\renewcommand{\cU}{\mathcal U}
\providecommand{\sM}{}\renewcommand{\sM}{\mathsf M}
\providecommand{\sP}{}\renewcommand{\sP}{\mathsf P}
\providecommand{\sB}{}\renewcommand{\sB}{\mathsf B}
\providecommand{\ka}{}\renewcommand{\ka}{\varkappa}
\providecommand{\bk}{}\renewcommand{\bk}[1]{\langle#1\rangle}
\providecommand{\un}{}\renewcommand{\un}{\mathbf 1}
\providecommand{\tn}{}\renewcommand{\tn}[1]{|\!|\!|#1|\!|\!|}
\ivlevels
\providecommand{\fW}{}\renewcommand{\fW}{\mathfrak W}
\providecommand{\cW}{}\renewcommand{\cW}{\mathcal W}
\providecommand{\cJ}{}\renewcommand{\cJ}{\mathcal J}
\providecommand{\cG}{}\renewcommand{\cG}{\mathcal G}
\providecommand{\sM}{}\renewcommand{\sM}{\mathsf M}
\providecommand{\sP}{}\renewcommand{\sP}{\mathsf P}
\providecommand{\sB}{}\renewcommand{\sB}{\mathsf B}
\providecommand{\sH}{}\renewcommand{\sH}{\mathsf H}
\providecommand{\sO}{}\renewcommand{\sO}{\mathsf O}
\providecommand{\sJ}{}\renewcommand{\sJ}{\mathsf J}
\providecommand{\sC}{}\renewcommand{\sC}{\mathsf C}
\providecommand{\sj}{}\renewcommand{\sj}{\mathsf j}
\providecommand{\sm}{}\renewcommand{\sm}{\mathsf m}
\providecommand{\se}{}\renewcommand{\se}{\mathsf e}
\providecommand{\sd}{}\renewcommand{\sd}{\mathsf d}
\providecommand{\bk}{}\renewcommand{\bk}[1]{\langle#1\rangle}
\providecommand{\un}{}\renewcommand{\un}{\mathbf 1}
\providecommand{\vr}{}\renewcommand{\vr}{\varrho}
\debutpartie{IV-L}{Regularity of the limiting coordinates and conditions (R1)--(R3)}{1}
\noindent To control $Z_j$ we balance two estimates. The regularity bounds for $Z_j^L$ grow with $L$, whereas the increments $Z_j^{2L}-Z_j^L$ are small uniformly in the contact scale. We choose the window as a function of that scale. To use the cancellation from Part~\partref{IV-K}, we first express the criterion in norms that average over the spatial arguments.

\section{Statement}
We keep the notation of Parts \partref{IV-H} to \partref{IV-K}. The rank $j$ is fixed, $L_k=2^k(2+2|j|)$, and $Z_j=\lim_kZ^{L_k}_j$ in every $L^p(\mu)$.
\begin{theoreme}\label{IVL:th:Z}
The variable $Z_j$ satisfies hypotheses \textup{(R1)}, \textup{(R2)} and \textup{(R3)} of Part \partref{III-B}, with
\[
 s=\frac1{2688}\,,\qquad C_Y\le C(b,h)\,(1+|j|)^{25}.
\]
Its limit contacts $\ka_X$, $\varphi_X$ are the limits, in the norm $\tn\cdot$, of those of $Z^{L_k}_j$, given by Theorem~\ref{IVH:th:contacts}(iii).
\end{theoreme}
The choice of $s$ balances the constant $L^{24}$ and the decay $L^{-1/21}$. The criterion only requires $s>0$.

\section{The criterion in \texorpdfstring{$L^2$}{L2} norm}
A \emph{complex observable with kernels} is a variable $Y=Y_1+\ii Y_2$, where $Y_1$, $Y_2$ are observables with kernels in the sense of Part \partref{IV-H}. Its kernels are $J^Y_\sigma=J^{Y_1}_\sigma+\ii J^{Y_2}_\sigma$, and those of $\bar Y$ are $\overline{J^Y_{-\sigma}}$. Condition (K2) and Lemma~\ref{IVH:lem:dico}, which are linear in $Y$, hold for $Y$. We write $\cK^R$, $\cT^R$, $\cU^R$ for the contact operations of Part \partref{IV-H}, $\sigma'=(+^{a'},-^{b'})$ for the signs of the spectators, and set, for $Y$ of order $22$,
\begin{align*}
 \cN_0(Y)&=\|Y\|_{L^2}+\max_{1\le a'+b'\le18}\big\|J^Y_{\sigma'}\big\|_{L^2},\\
 \cN_c(Y)&=\sup_{R\ge1}\ \max_{\cO\in\{\cK^R,\cT^R,\cU^R\}}\ \max_{a'+b'\le18}\ \max_{Y'\in\{Y,\bar Y\}}\big\|(\cO J^{Y'})_{\sigma'}\big\|_{L^2},
\end{align*}
the $L^2$ norms taken over the noise and all spatial positions.

We distinguish the estimates on a kernel from those on its averages near the diagonals. For the averages, the essential point is uniformity in the contact scale.\par\nopagebreak[3]
\begin{lemme}\label{IVL:lem:L2}
Let $Y$ be a complex observable with kernels of order $22$, with coefficients $y$. Then $\tn y\le C\,\cN_0(Y)$ and, for every $R\ge1$ and $X\in\{A,B\}$, $\ \tn{\ka^R_X[y]}+\tn{\varphi^R_X[y]}\le C\,\cN_c(Y)$, where $C$ is an absolute constant.
\end{lemme}
\begin{proof}
By Lemma~\ref{IVH:lem:dico}(a) with $\chi=1$, $\sum_{A,B}(A)_{a'}(B)_{b'}\|y_{A,B}\|^2=\E\|J^Y_{\sigma'}\|^2_{L^2}$. Summing over $a'+b'=k$ with the coefficients $\binom k{a'}$, we obtain $\sum_d(d)_k\|y\|_d^2\le2^k\cN_0(Y)^2$ for $k\le18$. This gives the first bound, as in the proof of Theorem~\ref{IVH:th:contacts}. By Lemma~\ref{IVH:lem:dico}(b),
\[\sum_{A,B}(A)_{a'+2}(B)_{b'}\|\ka^R_A[y_{A,B}]\|^2=\E\|(\cK^RJ^Y)_{\sigma'}\|^2_{L^2},\]
and likewise for $\Phi^R$ and $\Psi^R$ with the weights $(A)_{a'+2}(B)_{b'+1}$. The grouping of weights of Part \partref{IV-H} (\S\ref{IVH:sec:rates}) gives the bound for the contacts of type $A$. Those of type $B$ are, up to conjugation and exchange of letters, the contacts of type $A$ of the coefficients of $\bar Y$.
\end{proof}
This lemma requires no bound uniform in the positions, which is what makes it applicable to the differences $Z^{2L}_j-Z^L_j$.

\section{The differences}
Take the groups and measures of Part~\partref{IV-K}, allowing the empty group. We first estimate the differences uniformly in the filter.
\begin{theoreme}[differences]\label{IVM:th:diff}
Let $\Delta^w_L=Z^{2L,w}_j-Z^{L,w}_j$, with kernels $J^{\Delta,L,w}_\sigma=J^{Z,2L,w}_\sigma-J^{Z,L,w}_\sigma$. For every $n_0\ge1$ there is $C=C(n_0,b,h)$ such that, for all $w\in\fW^*$, $j$, $L\ge2+2|j|$, $n\le n_0$, $\sigma$, $G$, $R\ge1$ and $\nu$ of scale $R$,
\[
 \big\|\Delta^w_L\big\|_{L^2}+\big\|C^\nu J^{\Delta,L,w}_\sigma\big\|_{L^2}\le C\,(1+|j|)\,L^{-1/21}.
\]
\end{theoreme}
\begin{proof}
Fix $w\in\fW^*$ and suppress the superscript $w$ in the expansion. Write $\fB=\{L<|i|\le2L\}$, $\delta=D^{2L}_j-D^L_j=\sum_{i\in\fB}\alpha_il_i$, with kernels $K^\fB_\sigma$, and
\[
 \Delta_L=Z^{2L}_j-Z^L_j=\rho\,e^{\ii D^{2L}_j}+Z^L_j\,\big(e^{\ii\delta}-1\big),\qquad\rho=R^{2L}_j-R^L_j .
\]
For white noise the five factors are smooth functions of the data on $W_{2L}$ satisfying (H), so their kernels obey the composition formula \eqref{IVI:eq:JY}. At $u_w$ for $w\in\fW$ we use Lemma~\ref{IVG:lem:coh}. In either case
\begin{equation}\label{IVL:eq:regles}
 J^{UU'}_\sigma(x)=\sum_{S\subset\{1,\dots,n\}}J^U_{\sigma_S}(x_S)\,J^{U'}_{\sigma_{S^c}}(x_{S^c}),\qquad J^{\psi(U)}_\sigma(x)=\sum_\pi\psi^{(|\pi|)}(U)\prod_{B\in\pi}J^U_{\sigma_B}(x_B),
\end{equation}
with the convention $J^U_{\sigma_\emptyset}=U$, the second formula for real $U$.

Theorem~\ref{IVM:th:fen}(ii) and (iv) of Part~\partref{IV-J} bound $\rho$ and its kernels by $\sP^w_L/L$, the kernels of $D^{2L}_j$ and $\delta$ by $(1+\log4L)\sM^w_{2L}$, and $Z^L_j$ and its kernels by $\sB^w_L$. The majorants $\sP^w_L$, $(1+\log4L)\sM^w_{2L}$ and $\sB^w_L$ have moments of every finite order bounded by $C_\epsilon L^\epsilon$ uniformly in $w$.

We expand the kernels of $\Delta_L$ by \eqref{IVL:eq:regles}. With $\psi(t)=e^{\ii t}$, a kernel of $\Delta_L$ of order $n\le n_0$ is a sum of at most $C_{n_0}$ terms of one of the two forms
\begin{align*}
 \text{(I)}\quad&J^\rho_{\sigma_S}(x_S)\ \ii^{|\pi|}e^{\ii D^{2L}_j}\prod_{B\in\pi}J^{D^{2L}_j}_{\sigma_B}(x_B),&&\pi\text{ a partition of }S^c,\\
 \text{(II)}\quad&J^{Z^L_j}_{\sigma_S}(x_S)\ \Big[\ii^{|\pi|}e^{\ii\delta}\prod_{B\in\pi}K^\fB_{\sigma_B}(x_B)\ \text{ or }\ (e^{\ii\delta}-1)\ \text{if }S^c=\emptyset\Big],&&\pi\text{ a partition of }S^c .
\end{align*}

\emph{Factorization of contact averages.} Consider a product $\cJ(x)=\prod_qf_q(x_{S_q})$ in which the sets $S_q$ partition $\{1,\dots,n\}$. To retain the cancellation in one factor we must be able to average it separately. This is possible because $\nu$ is a product measure and each displacement $v_a$ enters only the factor indexed by the block containing $a$. Fubini's theorem gives $C^\nu\cJ(x;x_F)=\prod_qC^{\nu_q}f_q(x;x_{F\cap S_q})$, where $\nu_q=\bigotimes_{a\in G\cap S_q}\nu_a$. Suppose that every factor except $f_{q_0}$ is bounded in absolute value by the corresponding $\beta_q$. Then
\[
 \big\|C^\nu\cJ\big\|_{L^2(\mathrm{positions})}\le c_h^4\ \prod_{q\ne q_0}\beta_q\ \big\|C^{\nu_{q_0}}f_{q_0}\big\|_{L^2(\mathrm{positions})},
\]
since $|C^{\nu_q}f_q|\le c_h^{|G\cap S_q|}\beta_q$. The key point is that each restricted measure $\nu_q$ still has scale $R$ and involves at most four positions.

The terms (I) are bounded in modulus by $c_h^4\,(\sP^w_L/L)\,((1+\log4L)\sM^w_{2L})^{n_0}$, with $L^2$ norm at most $C\,L^{-1+\epsilon}$. For the terms (II) containing a kernel $K^{\fB}_{\sigma_{B_0}}$ of $\delta$, the Cauchy--Schwarz inequality on the realization and Theorem~\ref{IVK:th:som} with $p=4$ and $L'=2L$ give $C\,L^\epsilon(1+|j|)\,L^{-1/20}$, uniformly in $R$, in $\nu$ and in $w$. For those containing the factor $e^{\ii\delta}-1$, of modulus at most $|\delta|$, we use $\|\delta\|_{L^4}\le C(1+|j|)L^{-1/20}$. Finally $|\Delta^w_L|\le|\rho|+|Z^L_j|\,|\delta|$. With $\epsilon=1/420$, we obtain $L^{-1/21}$.
\end{proof}

We return to white noise and take $L=L_k$.
\begin{proposition}\label{IVL:prop:diff}
The real and imaginary parts of $\Delta_L$ are observables with kernels of order $22$, and
\[
 \cN_0(\Delta_L)+\cN_c(\Delta_L)\le C(b,h)\,(1+|j|)\,L^{-1/21}.
\]
\end{proposition}
\begin{proof}
The first assertion follows from Theorem~\ref{IVJ:th:obs}. Apply Theorem~\ref{IVM:th:diff} with $w=1$ and $n_0=21$. The empty group gives the bound for $\cN_0$. For $\cK^R$ and $\cT^R$ take respectively two and three factors $\eta_R(v)\,dv$. For $\cU^R$ take the pair $(s_1,t_1)=(z+v,z)$ with measure $\eta_R^{(2)}(v)\,dv\otimes\delta_0$, leaving $s_2$ free. Integration in $z$ and application of $M_R$ in $s_2$ are contractions in $L^2$. The bounds also hold for the conjugate, by reversing all signs. This gives the estimate for $\cN_c$.
\end{proof}

\section{Proof of Theorem~\ref{IVL:th:Z}}
Let $y^{(k)}$ be the coefficients of $Z^{L_k}_j$, $y^{\Delta,k}$ those of $\Delta_{L_k}$, and $y$ those of $Z_j$. By Theorem~\ref{IVJ:th:obs}, $Z^{L_k}_j$ satisfies (R1)--(R3) with $s=3/8$ and a constant $C\,L_k^{24}$. We write $\ka^{(k)}_X$, $\varphi^{(k)}_X$ for its limit contacts. By Lemma~\ref{IVL:lem:L2} and Proposition~\ref{IVL:prop:diff}, with $\varepsilon_k=C(1+|j|)L_k^{-1/21}$,
\begin{equation}\label{IVL:eq:eps}
 \tn{y^{\Delta,k}}+\sup_{R\ge1}\Big(\tn{\ka^R_X[y^{\Delta,k}]}+\tn{\varphi^R_X[y^{\Delta,k}]}\Big)\le\varepsilon_k,\qquad\sum_{k'\ge k}\varepsilon_{k'}\le C\,\varepsilon_k .
\end{equation}
\emph{\textup{(R1)}.} The increment estimate makes the series of coefficient differences absolutely convergent in the norm $\tn\cdot$. Its sum is identified by the convergence $Z^{L_k}_j\to Z_j$ in $L^2$. In particular $y=y^{(k)}+\sum_{k'\ge k}y^{\Delta,k'}$, and hence $\tn y\le\tn{y^{(0)}}+C\varepsilon_0\le C\,L_0^{24}$.

\emph{Construction of the limiting contacts.} At a fixed smoothing scale linearity gives $\ka^R_X[y^{(k+1)}]-\ka^R_X[y^{(k)}]=\ka^R_X[y^{\Delta,k}]$. As $R\to\infty$, the left-hand side converges to $\ka^{(k+1)}_X-\ka^{(k)}_X$ in the norm $\tn\cdot$. Since the bound in \eqref{IVL:eq:eps} is uniform in the smoothing scale, it passes to this limit and gives $\tn{\ka^{(k+1)}_X-\ka^{(k)}_X}\le\varepsilon_k$. Thus $\ka^{(k)}_X$ is Cauchy. Denoting its limit by $\ka_X$ and summing the tail gives $\tn{\ka_X-\ka^{(k)}_X}\le C\varepsilon_k$. The same argument applies to $\varphi_X$. In particular $\tn{\ka_X}+\tn{\varphi_X}\le C\,L_0^{24}$.

\emph{\textup{(R2)}.} To identify these limits as contacts of the full coordinate, introduce a finite window on both sides of the comparison. The error inside the window decays with the smoothing scale, while the two tails are small uniformly in that scale. More precisely, for every $k$ and every $R\ge1$,
\[
 \tn{\ka^R_X[y]-\ka_X}\le\tn{\ka^R_X[y^{(k)}]-\ka^{(k)}_X}+\sum_{k'\ge k}\tn{\ka^R_X[y^{\Delta,k'}]}+\tn{\ka^{(k)}_X-\ka_X}\le C\,L_k^{24}\,R^{-3/8}+C\,\varepsilon_k .
\]
\emph{\textup{(R3)}.} Splitting the Fourier tail at the same window gives $\tn{\un_{>R}\,y}\le\tn{\un_{>R}\,y^{(k)}}+\tn{y-y^{(k)}}\le C\,L_k^{24}R^{-3/8}+C\varepsilon_k$. For the contact we have $\tn{\un_{>R}\,\ka_X}\le\tn{\un_{>R}\,\ka^{(k)}_X}+\tn{\ka_X-\ka^{(k)}_X}$, with the same upper bound.

\emph{Choice of window.} We can now choose $k$. If $R^{1/128}\ge L_0$, take $k$ maximal subject to $L_k\le R^{1/128}$. The first error then satisfies $L_k^{24}R^{-3/8}\le R^{-3/16}$, while maximality gives $\varepsilon_k\le C(1+|j|)\,(R^{1/128}/2)^{-1/21}\le C(1+|j|)R^{-s}$, where $s=\frac1{128\cdot21}$. If the proposed window is smaller than the initial one, take $k=0$. We still have $L_0^{24}R^{-3/8}\le L_0^{24}R^{-s}$ and $\varepsilon_0\le C(1+|j|)L_0^{-1/21}\le C(1+|j|)R^{-s}$ because $R^{1/128}<L_0$. In either case all three errors are bounded by $C(b,h)(1+|j|)^{25}R^{-s}$.\qed

\endgroup

\begingroup
\providecommand{\ii}{}\renewcommand{\ii}{\mathrm i}
\providecommand{\E}{}\renewcommand{\E}{\mathbb E}
\providecommand{\R}{}\renewcommand{\R}{\mathbb R}
\providecommand{\C}{}\renewcommand{\C}{\mathbb C}
\providecommand{\Z}{}\renewcommand{\Z}{\mathbb Z}
\providecommand{\T}{}\renewcommand{\T}{\mathbb T}
\providecommand{\fM}{}\renewcommand{\fM}{\mathfrak M}
\providecommand{\fB}{}\renewcommand{\fB}{\mathfrak B}
\providecommand{\fW}{}\renewcommand{\fW}{\mathfrak W}
\providecommand{\cW}{}\renewcommand{\cW}{\mathcal W}
\providecommand{\cJ}{}\renewcommand{\cJ}{\mathcal J}
\providecommand{\cG}{}\renewcommand{\cG}{\mathcal G}
\providecommand{\sM}{}\renewcommand{\sM}{\mathsf M}
\providecommand{\sP}{}\renewcommand{\sP}{\mathsf P}
\providecommand{\sB}{}\renewcommand{\sB}{\mathsf B}
\providecommand{\sH}{}\renewcommand{\sH}{\mathsf H}
\providecommand{\sO}{}\renewcommand{\sO}{\mathsf O}
\providecommand{\sJ}{}\renewcommand{\sJ}{\mathsf J}
\providecommand{\sC}{}\renewcommand{\sC}{\mathsf C}
\providecommand{\sj}{}\renewcommand{\sj}{\mathsf j}
\providecommand{\sm}{}\renewcommand{\sm}{\mathsf m}
\providecommand{\se}{}\renewcommand{\se}{\mathsf e}
\providecommand{\sd}{}\renewcommand{\sd}{\mathsf d}
\providecommand{\bk}{}\renewcommand{\bk}[1]{\langle#1\rangle}
\providecommand{\un}{}\renewcommand{\un}{\mathbf 1}
\providecommand{\vr}{}\renewcommand{\vr}{\varrho}
\ivlevels
\debutpartie{IV-M}{Ordered kernel limits for up to four positions}{1}
\noindent The generator criterion smooths every argument in a contact. Differentiating a coordinate along the smooth equation keeps one of them fixed. To compare the two operations we retain the spatial order until the last averaging step. Groups of up to four positions occur. The only discrepancy that survives in the generator comes from groups of three.

\section{Ordered limits under Fourier filtering}
We keep the notation of Parts \partref{IV-D} to \partref{IV-L}. The observed rank $j$ and an order $n_0\ge1$ are fixed. We take $L\ge2+2|j|$, $W_L=\{|i|\le L\}$, $\alpha_i=1/(\pi(j-i))$ for $i\ne j$, $\alpha_j=0$.

The even filters $\fW^*$ and window coordinates are those of Part~\partref{IV-J}. For the ordered values $J_\sigma[\tau]$ and contact averages $C^\nu J$ we use the conventions of Part~\partref{IV-K}. We shall need the mass that each order receives under the averaging measure.
\subsection{Contact averages}
Let $1\le n\le n_0$, $\sigma\in\{\pm\}^n$, and $G$ a group of at most \emph{four} positions, possibly empty, with complement $F$; $s_G=\sum_{a\in G}\sigma_a$. Let $R\ge1$ and $\nu=\bigotimes_{a\in G}\nu_a$, where each $\nu_a$ is $\eta(v)\,dv$ with $\eta\in\{\eta_R,\eta^{(2)}_R\}$, or the Dirac mass at $0$, the latter for at most one index. We say that $\nu$ has \emph{scale $R$}, and is \emph{pure} if its factors other than the Dirac mass are equal. As in Part \partref{IV-K},
\[
 C^\nu\cJ(x;x_F)=\int\cJ\big((x+v_a)_{a\in G};x_F\big)\,d\nu(v),\qquad m_\tau(\nu)=\nu\big\{v:\ v_{\tau(1)}<\dots<v_{\tau(g)}\big\}.
\]
By Lemma~\ref{IVH:lem:contact}, $\sum_\tau m_\tau=1$. If $\nu$ is pure, $m_\tau$ equals $1/g!$ if there is no Dirac mass, and $2^{-(g-1)}/(k!\,(g-1-k)!)$ otherwise, where $k$ is the number of positions placed by $\tau$ before the exact position. The weights of a pure measure therefore depend only on its \emph{type}, that is, on the group and the index of the Dirac mass, if any. The total variation of $\nu$ is at most $c_h^4$, with the constant $c_h\ge1$ of Part \partref{III-C}. The $L^p$ norms are taken over the noise and all spatial positions.

We now hold the window fixed. As the contact scale tends to zero, each ordering of the colliding points contributes its own boundary value. The estimate below separates the error in this averaging from the error in removing the Fourier filter.\par\nopagebreak[3]
\begin{theoreme}[limit of the filter at fixed window]\label{IVM:th:lim}
Let $n\le n_0$, $\sigma$, $G$ nonempty and a type of pure measure. For $w\in\fW$ and $\nu$ pure of this type and of scale $R$,
\[
 \Big\|C^\nu J^{Z,L,w}_\sigma-\sum_\tau m_\tau\,J^{Z,L,w}_\sigma[\tau]\Big\|_{L^2}\le C(n_0,b,h)\,L^{n_0+1}\,R^{-3/8}.
\]
Moreover, for every $\epsilon>0$ there is $m_0$ such that $\big\|J^{Z,L,w}_\sigma[\tau]-J^{Z,L}_\sigma[\tau]\big\|_{L^2}\le\epsilon$ for every $\tau$ and every $w\in\fW$ equal to $1$ on $[-m,m]$, $m\ge m_0$.
\end{theoreme}

The two estimates serve different purposes. We first choose a window large enough to control the sum of all subsequent dyadic differences, uniformly in the filter and the averaging scale. Within this window we can then resolve the ordered contacts.\par\nopagebreak[3]
\begin{corollaire}[complete coordinate]\label{IVM:cor:Z}
Let $L_k=2^k(2+2|j|)$ and $\varepsilon_k=(1+|j|)\,L_k^{-1/21}$.
\begin{resultitems}
\item[\textup{(i)}] For every $w\in\fW^*$, $Z^{L_k,w}_j$ converges in every $L^p(\mu)$ to a limit $Z^w_j$, and $\|Z^w_j-Z^{L_k,w}_j\|_{L^2}\le C\varepsilon_k$. For all $n\le n_0$, $\sigma$, $G$ and $\nu$ of scale $R$, the sequence $C^\nu J^{Z,L_k,w}_\sigma$ converges in $L^2$ to a limit written $\sC^\nu_\sigma[w]$, with $\|\sC^\nu_\sigma[w]-C^\nu J^{Z,L_k,w}_\sigma\|_{L^2}\le C\varepsilon_k$; for empty $G$ we write it $\sJ^{Z,w}_\sigma$. The constants depend neither on $w$ nor on $R$. For every list $z=(K;L)$ of bidegree $(n_+,n_-)$, $1\le n_++n_-\le n_0$, and $\sigma=(+^{n_+},-^{n_-})$,
\[
 \bk{w_{[z]},Z^w_j}=\Big(\prod_aw_{k_a}\prod_aw_{l_a}\Big)\ \E\,\widehat{\sJ^{Z,w}_\sigma}(K;L).
\]
\item[\textup{(ii)}] For $\sigma$, $G$ nonempty and a type of pure measure, the sequence $\sum_\tau m_\tau J^{Z,L_k}_\sigma[\tau]$, formed with the white-noise kernels, converges in $L^2$; we write $\sO_\sigma$ for its limit. If $w_r\in\fW$ equals $1$ on $[-m_r,m_r]$, if $\nu_r$ is pure of this type and of scale $R_r$, and if $m_r,R_r\to\infty$, then
\[
 Z^{w_r}_j\to Z_j\ \text{ in every }L^p,\qquad\sJ^{Z,w_r}_\sigma\to\sJ^Z_\sigma\quad\text{and}\quad\sC^{\nu_r}_\sigma[w_r]\to\sO_\sigma\ \text{ in }L^2,
\]
where $\sJ^Z_\sigma=\sJ^{Z,1}_\sigma$ is the limit of the white-noise kernels.
\item[\textup{(iii)}] The limits $\sO$ satisfy, almost everywhere:
\begin{itemize}
\item[--] for two positions, $\sO_\sigma$ depends neither on the place of the Dirac mass nor on its presence;
\item[--] for three positions with signs $(+,+,-)$, writing $\sO^{\circ}$, $\sO^{+}$, $\sO^{-}$ for the limits without Dirac mass, with the Dirac mass on a position of sign $+$, and on the position of sign $-$,
\[
 2\,\sO^{+}-\sO^{-}=\sO^{\circ}-\frac{b^2}3\,\sJ^Z_{(+,\sigma_F)}\,;
\]
for the signs $(-,-,+)$, the same relation holds with the roles of the two signs exchanged, with $\sJ^Z_{(-,\sigma_F)}$;
\item[--] for four positions with signs $(+,+,-,-)$, $\ \sO^{+}=\sO^{-}$.
\end{itemize}
\end{resultitems}
\end{corollaire}
In (iii), the kernel $\sJ^Z_{(+,\sigma_F)}$ is a function of $(x;x_F)$, like the $\sO$. The contacts of the criterion of Part \partref{III-B} have no Dirac mass, whereas integration by parts on a filtered noise will produce contacts with a Dirac mass. Point (iii) says how the latter reduce to the former.

\section{Passage to the limit and comparison of the two prescriptions}
\begin{proof}[Proof of Theorem~\ref{IVM:th:lim}]
For a realization, Lemma~\ref{IVH:lem:contact} applies to $\cJ=J^{Z,L,w}_\sigma$, with $M=\sB^w_L$ and $M_H=\sH^w_L$ by Theorem~\ref{IVM:th:fen}(ii) and (iii) of Part~\partref{IV-J}. It gives
\[
 \Big\|C^\nu J^{Z,L,w}_\sigma-\sum_\tau m_\tau J^{Z,L,w}_\sigma[\tau]\Big\|_{L^2(\mathrm{positions})}\le C\,(\sB^w_L+\sH^w_L)\,R^{-3/8}.
\]
We take the $L^2(\mu)$ norm and apply Theorem~\ref{IVM:th:fen}(iv). For the second assertion, $|J^{Z,L,w}_\sigma[\tau]-J^{Z,L}_\sigma[\tau]|\le\sup_x|J^{Z,L,w}_\sigma(x)-J^{Z,L}_\sigma(x)|$, since the ordered values are limits of values. We conclude by Theorem~\ref{IVM:th:fen}(v).
\end{proof}
\begin{proof}[Proof of Corollary~\ref{IVM:cor:Z}]
(i) Theorem~\ref{IVM:th:diff} bounds the $L^2$ norm of $C^\nu J^{Z,L_{k+1},w}_\sigma-C^\nu J^{Z,L_k,w}_\sigma$ by $C\varepsilon_k$. Since $\sum_{k'\ge k}\varepsilon_{k'}\le C\varepsilon_k$, the sequence converges in $L^2$ with the stated remainder. The same argument applies to $Z^{L_k,w}_j$. For convergence in $L^p$ we follow the proof of Corollary~\ref{IVK:cor:Z}, using Theorem~\ref{IVK:th:som} of that part and Theorem~\ref{IVM:th:fen}.

We next identify the coefficients of the limit. By Theorem~\ref{IVM:th:fen}(i)--(iv), the functional $Z^{L_k}_j$ at $u_w$ satisfies the hypotheses of Proposition~\ref{IVG:prop:filtre} with carrier of rank $0$ and majorant $\sB^w_{L_k}+\sH^w_{L_k}$. Thus $\bk{w_{[z]},Z^{L_k,w}_j}=\prod w\cdot\E\,\hat J^{Z,L_k,w}_\sigma(K;L)$. Both sides converge as $k\to\infty$. On the right this follows from $\|\hat J(K;L)\|_{L^2(\mu)}\le\|J\|_{L^2}$. For white noise the resulting identity is (K2) of Part~\partref{IV-I} with $z'$ empty.

(ii) We remove the filter first at fixed window index $k$. By Theorem~\ref{IVM:th:lim} we have $\|C^{\nu_r}J^{Z,L_k,w_r}_\sigma-\sum_\tau m_\tau J^{Z,L_k}_\sigma[\tau]\|_{L^2}\to0$ as $r\to\infty$, since $\sum_\tau|m_\tau|\le c_h^4$. The increment estimate of Theorem~\ref{IVM:th:diff} applies to $w_r$ with a constant independent of the filter. Passing to the limit in $r$ therefore gives
\[
 \Big\|\sum_\tau m_\tau\big(J^{Z,L_{k+1}}_\sigma[\tau]-J^{Z,L_k}_\sigma[\tau]\big)\Big\|_{L^2}\le C\,\varepsilon_k .
\]
Summing these bounds shows that the sequence converges to a limit $\sO_\sigma$ whose distance from the finite-window value is at most $C\varepsilon_k$ at index $k$. To compare this limit with the filtered coordinate, insert the same finite window in both terms. This gives
\[
 \big\|\sC^{\nu_r}_\sigma[w_r]-\sO_\sigma\big\|_{L^2}\le2C\varepsilon_k+\Big\|C^{\nu_r}J^{Z,L_k,w_r}_\sigma-\sum_\tau m_\tau J^{Z,L_k}_\sigma[\tau]\Big\|_{L^2},
\]
whose upper limit in $r$ is at most $2C\varepsilon_k$ for every $k$. We can now let the window grow. Replacing Theorem~\ref{IVM:th:lim} by Theorem~\ref{IVM:th:fen}(v) gives, by the same argument, $\sJ^{Z,w_r}_\sigma\to\sJ^Z_\sigma$ in $L^2$ and $Z^{w_r}_j\to Z_j$ in $L^2$. The uniform moment bounds of (i) upgrade the latter convergence to every finite $L^p$.

(iii) It remains to compare the weights of the spatial orders. We apply Theorem~\ref{IVM:th:ord} to the white-noise kernels $J=J^{Z,L_k}_\sigma$ for each $k$ and pass to the limit in $L^2$. With two positions, either order has weight $m_\tau=\frac12$ under all three prescriptions.

\emph{Three positions.} For signs $(+,+,-)$ let $V_p$ denote the value when the position carrying $-$ is the $p$ smallest. Recall that we read a word from the largest position to the smallest. Thus $V_1=J\bk{{+}{+}{-}}$, $V_2=J\bk{{+}{-}{+}}$ and $V_3=J\bk{{-}{+}{+}}$. Summing the weights $m_\tau$ over permutations that give the same word, we obtain three expressions for $\sum_\tau m_\tau J[\tau]$. Without a Dirac mass the average is $\frac13(V_1+V_2+V_3)$. Fixing a position of sign $+$ gives $\frac38V_1+\frac14V_2+\frac38V_3$, while fixing the position of sign $-$ gives $\frac14V_1+\frac12V_2+\frac14V_3$. In the combination occurring in the generator the symmetric part drops out, leaving a second difference,
\[
 2\Big(\tfrac38V_1+\tfrac14V_2+\tfrac38V_3\Big)-\Big(\tfrac14V_1+\tfrac12V_2+\tfrac14V_3\Big)-\tfrac13(V_1+V_2+V_3)=\tfrac16\big(V_1-2V_2+V_3\big)=-\frac{b^2}3\,J_{(+,\sigma_F)}
\]
by Theorem~\ref{IVM:th:ord}(a).

\emph{Four positions.} Take the signs $(+,+,-,-)$. The fixed position has rank $p$ with weight $\pi_p$, where $(\pi_1,\dots,\pi_4)=\frac18(1,3,3,1)$. Conditional on this rank, the remaining three letters occur in a uniformly random order. For a word with $+$ signs in positions $p_1,p_2$, fixing a $+$ therefore gives weight $\frac13(\pi_{p_1}+\pi_{p_2})$, while fixing a $-$ gives $\frac13(1-\pi_{p_1}-\pi_{p_2})$. Both weights are $\frac16$ except for two words. For ${+}{-}{-}{+}$ the respective weights are $\frac1{12}$ and $\frac14$. For ${-}{+}{+}{-}$ they are $\frac14$ and $\frac1{12}$. Hence the difference of the two averages is $\frac16\big(J\bk{{-}{+}{+}{-}}-J\bk{{+}{-}{-}{+}}\big)=0$ by Theorem~\ref{IVM:th:ord}(b).
\end{proof}

\endgroup

\begingroup
\providecommand{\C}{}\renewcommand{\C}{\mathbb C}
\providecommand{\R}{}\renewcommand{\R}{\mathbb R}
\providecommand{\Z}{}\renewcommand{\Z}{\mathbb Z}
\providecommand{\Hp}{}\renewcommand{\Hp}{\mathbb H}
\providecommand{\ii}{}\renewcommand{\ii}{\mathrm i}
\providecommand{\bk}{}\renewcommand{\bk}[1]{\langle#1\rangle}
\providecommand{\cB}{}\renewcommand{\cB}{\mathcal B}
\providecommand{\cT}{}\renewcommand{\cT}{\mathcal T}
\providecommand{\cX}{}\renewcommand{\cX}{\mathcal X}
\providecommand{\vr}{}\renewcommand{\vr}{\varrho}
\providecommand{\hh}{}\renewcommand{\hh}{\mathsf h}
\providecommand{\sP}{}\renewcommand{\sP}{\mathsf P}
\providecommand{\rc}{}\renewcommand{\rc}{\sqrt[c]{\Delta^2-4}}
\providecommand{\GK}{}\renewcommand{\GK}{\cite{GK14}}
\renewcommand{\Im}{\operatorname{Im}}
\renewcommand{\Re}{\operatorname{Re}}
\ivlevels
\ivheading{The rotation law and the frequency correction}
\debutpartie{IV-N}{Identification with Birkhoff coordinates for smooth potentials}{1}
\noindent We now have the ordered kernels needed to compute the derivative of $Z_j$. To recognize that derivative as a rotation we first identify the coordinate itself on smooth potentials. We take a $C^1$ potential and let the spectral window grow. The decay of the gap data now permits a direct comparison with the full harmonic system. We identify the limit as $(x_j-\mathrm i y_j)/\sqrt2$ in the coordinates of Grébert and Kappeler~\GK\ and prove convergence of all derivatives on spaces of trigonometric polynomials of fixed degree. Section~\ref{IVN:ss:gk} specifies the results used in this identification.

\section{The full harmonic system for regular potentials}
\subsection{Regular potentials and their data}\label{IVN:sec:regular}
A \emph{regular potential} is a function $v:\R\to\C$ of class $C^1$ and period $1$. For $N\ge0$, we write $\cT_N$ for the real space, of dimension $2(2N+1)$, of trigonometric polynomials $v=\sum_{|k|\le N}c_ke_k$, $c_k\in\C$, where $e_k(x)=e^{2\pi\ii kx}$.

Let $v$ be a regular potential. We write $F(x,y;\lambda)$ for the transfer of the potential $bv$, that is, $\partial_xF=(-\ii\lambda\sigma_3+\ii b\,Q[v])F$, $F(y,y;\lambda)=I$, with $Q[\zeta]=\big(\begin{smallmatrix}0&\zeta\\-\bar\zeta&0\end{smallmatrix}\big)$. We set $T(\lambda)=F(1,0;\lambda)$ and $\Delta=\operatorname{tr}T$. The potential being bounded, Lemma~\ref{IVE:lem:borne} applies: the rotation $D(\lambda,\gamma)$ and the data $\lambda^\pm_i$, $\mu_i$, $\rho_i$, $l_i=\log|\rho_i|$, $i\in\Z$, are defined as in Part \partref{II-C}, and Theorems~\ref{IIC:th:rotation}(i),(ii),(iv) and~\ref{IIC:th:lacunes}(i)--(iii) of that part hold. We shall use the following facts. First, $\lambda^-_i\le\mu_i\le\lambda^+_i<\lambda^-_{i+1}$. Second, $\{x\in\R:|\Delta(x)|\ge2\}$ is the union of the $[\lambda^-_i,\lambda^+_i]$, and $(-1)^i\Delta\ge2$ on $[\lambda^-_i,\lambda^+_i]$, with equality exactly at the endpoints. Finally, $T(\mu_i)e_0=\rho_ie_0$, where $e_0=(1,1)^T$ and $(-1)^i\rho_i>0$, and the $\mu_i$ are the only reals where $e_0$ is an eigenvector of $T$.

The \emph{data of $v$} are the family $(t_i,\vr_i,d_i,l_i)_{i\in\Z}$ with
\[
 t_i=\tfrac12(\lambda^+_i+\lambda^-_i),\qquad\vr_i=r_i^2,\quad r_i=\tfrac12(\lambda^+_i-\lambda^-_i),\qquad d_i=\mu_i .
\]
We use the notation of Part \partref{IV-A}: $a_i=\lambda^-_i$, $b_i=\lambda^+_i$, $G_i=[a_i,b_i]$, $s_i$, $A_i$, $N_i$, $\kappa_{ik}$, $D^0_i$, $\alpha_i$, $H^0$, $\bk n=1+|n|$, $W_L=\{|i|\le L\}$. Restricted to a window $W_L$ containing the observed rank $j$, the data of $v$ define the solutions $U^L,S^L$ of the window systems and the coordinates $R^L_j$, $Z^L_j$ of Part \partref{IV-A}. We set
\begin{align*}
 \beta_v&=b\|v\|_{L^1(0,1)},&M_v&=2+e^{\beta_v},\\
 K_v&=b\big(2\|v\|_\infty+\|v'\|_{L^1}+2b\|v\|_{L^2}^2\big),&C_v&=K_v+\beta_v(1+2\beta_v).
\end{align*}
\begin{proposition}[data of a regular potential]\label{IVN:pr:donnees}
Let $v$ be a regular potential. For every $i\in\Z$:
\begin{resultitems}
\item[\textup{(i)}] we have $|\lambda^\pm_i-\pi i|\le\beta_v$, $|\mu_i-\pi i|\le\beta_v$, $|l_i|\le\beta_v$ and $a_{i+1}-b_i\ge2e^{-\beta_v}$; in particular the data of $v$ are $M_v$-admissible on every window;
\item[\textup{(ii)}] we also have $|\lambda^\pm_i-\pi i|\le C_v/\bk i$, $|\mu_i-\pi i|\le C_v/\bk i$ and $|l_i|\le C_v/\bk i$; hence $r_i\le C_v/\bk i$ and $|t_i-\pi i|\le C_v/\bk i$.
\end{resultitems}
\end{proposition}

\subsection{The complete system}
We write $E=\R\setminus\bigcup_{i\in\Z}{]a_i,b_i[}$ for the union of the bands and $\Omega=\C\setminus E$. The operator $\cB$ of Part \partref{IV-A} is now taken with all the gaps,
\[
 (\cB V)_i(x)=\sum_{k\in\Z,\,k\ne i}\int_{G_k}\kappa_{ik}(x,y)\,s_k(y)\,V_k(y)\,dy,\qquad x\in N_i,
\]
and we write $\cB^L$ for that of the window $W_L$. A family $V=(V_i)_{i\in\Z}$ is called \emph{bounded} if $\sup_i\sup_{N_i}|V_i|<\infty$.

In what follows, $\sP$ denotes a polynomial with nonnegative coefficients in $M_v$, $C_v$, $\bk j$ and, when a window $W_L$ is involved, $\log(2L)$. Its coefficients depend only on the orders of differentiation, and it may change from one line to the next.

\begin{theoreme}[complete system]\label{IVN:th:complet}
Let $v$ be a regular potential, $M=M_v$, and $j\in\Z$.
\begin{resultitems}
\item[\textup{(i)}] Let $g(z)$ be the logarithm of the spectral radius of $T(z)$. The function $g$ is continuous on $\C$, harmonic on $\Omega$, zero on $E$, symmetric under $z\mapsto\bar z$, and $g(z)-|\Im z|$ is bounded; it is the only function with these properties. The system $U=1+\cB U$ has a unique bounded solution; it satisfies $1\le U_i\le49M^6$ on $N_i$ and $g=s_iU_i$ on $G_i$. In particular $|l_i|=g(d_i)=s_i(d_i)\,U_i(d_i)$.
\item[\textup{(ii)}] The system $S=D^0+\cB S$ has a unique bounded solution, and $|\partial_x^aS_i|\le\sP/\bk{i-j}$ on $N_i$, for every $a\ge0$. If $r_j>0$, there is a unique function $\hh=\hh_j$, continuous and bounded on $\C$, harmonic on $\Omega$, equal to $0$ on the bands to the left of $G_j$ and to $\pi$ on the bands to the right; on each gap, $\hh=H^0+s_iS_i$.
\item[\textup{(iii)}] For $L\ge\max(1,|j|)$, $i\in W_L$, $x\in N_i$ and $a\ge0$:
\[
 |\partial_x^a(U_i-U^L_i)(x)|\le\frac{\sP}{L^2},\qquad|\partial_x^a(S_i-S^L_i)(x)|\le\frac{\sP}{L^2}.
\]
\end{resultitems}
\end{theoreme}
Thus $g$ is the Green function of $\Omega$ with pole at infinity, and $\hh_j/\pi$ the harmonic measure of the bands lying to the right of $G_j$. The construction in Part~\partref{IV-A} applies to the full family by Proposition~\ref{IVN:pr:donnees}. We now identify the Green function spectrally and quantify the error of restricting the system to a window.

\subsection{The limit of the window coordinates}
\begin{theoreme}[limit]\label{IVN:th:limite}
Let $v$ be a regular potential and $j\in\Z$. Let $U,S$ be the solutions of Theorem~\ref{IVN:th:complet}, and $A_j=\frac2\pi\int_{-1}^1\sqrt{1-\xi^2}\,U_j(t_j+r_j\xi)\,d\xi$.
\begin{resultitems}
\item[\textup{(i)}] The limit $Z_j(v)=\lim_{L\to\infty}Z^L_j(v)$ exists, and for $L\ge2+2|j|$: $\ |Z^L_j(v)-Z_j(v)|\le\sP/L$.
\item[\textup{(ii)}] The series $\sum_{i\in\Z}l_i\,S_i(d_i)/U_i(d_i)$ converges absolutely, and
\[
 Z_j(v)=\sqrt{A_j}\,\Big(t_j-d_j+\ii\,\frac{l_j}{U_j(d_j)}\Big)\exp\Big(\ii\sum_{i\in\Z}l_i\,\frac{S_i(d_i)}{U_i(d_i)}\Big).
\]
\item[\textup{(iii)}] We have $|Z_j(v)|^2=\vr_jA_j=\frac2\pi\int_{G_j}g(x)\,dx$; hence $Z_j(v)=0$ if and only if $r_j=0$. If $r_j>0$, let $\epsilon_k$ be the sign of $l_k$, chosen arbitrarily if $l_k=0$. Then
\[
 Z_j(v)=|Z_j(v)|\exp\Big(\ii\sum_{k\in\Z}\epsilon_k\big(\hh_j(d_k)-\hh_j(a_k)\big)\Big),
\]
the series being absolutely convergent.
\end{resultitems}
\end{theoreme}

\subsection{Identification with the Birkhoff coordinates}\label{IVN:ss:gk}
We write \GK\ for the book of B.~Grébert and T.~Kappeler, \emph{The defocusing NLS equation and its normal form}, EMS Series of Lectures in Mathematics, 2014. To a potential $\varphi=(\varphi_1,\varphi_2)\in L^2([0,1],\C)^2$, \GK\ associates the operator $L(\varphi)=\big(\begin{smallmatrix}\ii&0\\0&-\ii\end{smallmatrix}\big)\frac{d}{dx}+\big(\begin{smallmatrix}0&\varphi_1\\\varphi_2&0\end{smallmatrix}\big)$ and the fundamental solution $M(x,\lambda)$ of $LM=\lambda M$, $M(0)=I$. The potential is \emph{of real type} if $\varphi_2=\bar\varphi_1$. For a potential of real type, \GK\ defines actions $I_n\ge0$, angles $\theta_n$ modulo $2\pi$ when the gap of rank $n$ is open, and real coordinates $x_n,y_n$, $n\in\Z$. The definitions are recalled in \S\ref{IVN:s:ident}.

\begin{theoreme}[identification]\label{IVN:th:ident}
Let $v$ be a regular potential and $\varphi=(bv,b\bar v)$. For every $j\in\Z$,
\[
 I_j(\varphi)=|Z_j(v)|^2,\qquad Z_j(v)=\frac{x_j(\varphi)-\ii\,y_j(\varphi)}{\sqrt2},
\]
and, if $r_j>0$, $\ \arg Z_j(v)=-\theta_j(\varphi)$ modulo $2\pi$.
\end{theoreme}
Thus $Z_j=\sqrt{I_j}\,e^{-\ii\theta_j}$. By Theorem 16.6 of \GK, $Z_j$ is therefore the restriction to regular potentials of a real-analytic function on the space of square-integrable potentials of real type. Table~\ref{tab:smooth} gives the statements of \GK\ used in this part, and where they are used.
\begin{center}\small
\tableheading{smooth}{Results of Grébert and Kappeler used in Part \partref{IV-N}}
\begin{tabular}{@{}>{\raggedright}p{56mm}>{\raggedright}p{66mm}>{\raggedright\arraybackslash}p{30mm}@{}}\toprule
statement of \GK&content used&use\\\midrule
Th.~2.4, Prop.~5.3, Prop.~6.7&$\mu_n,\lambda^\pm_n=n\pi+\ell^2_n$, $\delta(\mu_n)=\ell^2_n$, locally uniformly on $L^2_c$&Lemma~\ref{IVN:lem:conc}, Th.~\ref{IVN:th:der}\\
Lemma 6.6, Lemma 6.8, Lemma 7.2&$\Delta^2-4=\delta^2$ at $\mu_n$; product for $\Delta^2-4$; order of the eigenvalues&Lemmas \ref{IVN:lem:conc}, \ref{IVN:lem:signes}\\
(12.4), (12.5), Lemmas 12.7 and 12.9&roots $w_n$ and $\rc$, analyticity&\S\ref{IVN:s:ident}\\
Lemmas 4.2, 12.1, 12.2, 12.4, Prop.~7.5&isolating neighbourhoods; analyticity of $\tau_n$, $\gamma_n^2$, $\mu_n$ on a complex neighbourhood, with locally uniform asymptotics&Th.~\ref{IVN:th:der}\\
Th.~14.1&functions $\psi_n$, their roots, normalization (14.2)&Prop.~\ref{IVN:pr:W}\\
(13.1), (15.1), \S16&definitions of $I_n$, $\theta_n$, $x_n$, $y_n$&Th.~\ref{IVN:th:ident}\\\bottomrule
\end{tabular}
\end{center}

\subsection{Derivatives on trigonometric polynomials}
We identify $\cT_N$ with $\R^p$, $p=2(2N+1)$, through the real and imaginary parts of the coefficients, and write $\partial^\gamma$ for the derivatives in these coordinates. The data $t_i,\vr_i,d_i,l_i$ and the coordinates $Z^L_j$ are functions of $v\in\cT_N$.
\begin{theoreme}[derivatives]\leavevmode\label{IVN:th:der}Let $N\ge0$, $n\ge1$ and $v_0\in\cT_N$. There are an open neighbourhood $O$ of $v_0$ in $\cT_N$ and a constant $M\ge2$ such that:
\begin{resultitems}
\item[\textup{(i)}] on $O$, the data are of class $C^\infty$ and $M$-admissible on every window, and for $|\gamma|\le n$,
\[
 \sup_{i\in\Z}\Big(|\partial^\gamma(t_i-\pi i)|+|\partial^\gamma\vr_i|+|\partial^\gamma(d_i-\pi i)|+|\partial^\gamma l_i|\Big)\le M,\qquad\sum_{i\in\Z}|\partial^\gamma l_i|^2\le M^2 ;
\]
\item[\textup{(ii)}] for every $j\in\Z$, the function $Z_j$ is of class $C^n$ on $O$, and for $|\gamma|\le n$, $L_0\ge2+2|j|$ and $L=2^kL_0$, $k\ge0$,
\[
 \sup_O\big|\partial^\gamma\big(Z^L_j-Z_j\big)\big|\le\frac{P(M,\log2L)}{\sqrt L},
\]
where $P$ is a polynomial whose coefficients depend only on $n$ and $N$.
\end{resultitems}
In particular $Z_j$ is of class $C^\infty$ on $\cT_N$, and its derivatives are the limits of those of the $Z^{2^kL_0}_j$, locally uniformly.
\end{theoreme}
Point (i) says that, near $v_0$, the data form a ``datum with common parameters'' in the sense of Part \partref{IV-A}, with a constant independent of the window. The rate $L^{-1/2}$ comes from the harmonic sum $\sum_i\alpha_il_i$, estimated here only through the square summability of the $\partial^\gamma l_i$. It is of no importance for what follows.

\section{Data of a regular potential: proof of Proposition \ref{IVN:pr:donnees}}
For real $\lambda$ and $\gamma\in\R$, we write $F(x,0;\lambda)e_\gamma=e^{l_\gamma(x)}e(\psi_\gamma(x))$, with $\psi_\gamma(0)=\gamma/2$ and $l_\gamma(0)=0$. Then $D(\lambda,\gamma)=2\psi_\gamma(1)-\gamma$. Equation~\eqref{IVC:eq:edo} reads
\begin{equation}\label{IVN:eq:pol}
 \psi_\gamma'=-\lambda+b\,\Re\big(v\,e^{-2\ii\psi_\gamma}\big),\qquad l_\gamma'=-b\,\Im\big(v\,e^{-2\ii\psi_\gamma}\big).
\end{equation}
Each of the three points $\lambda\in\{\lambda^+_i,\lambda^-_i,\mu_i\}$ satisfies $D(\lambda,\gamma)=-2\pi i$ for a suitable $\gamma$, with $\gamma=0$ for $\mu_i$. Moreover, $l_i=l_0(1)$ at energy $\mu_i$, since $T(\mu_i)e_0=\rho_ie_0$.

\emph{(i)} By \eqref{IVN:eq:pol}, $|\psi_\gamma(1)-\gamma/2+\lambda|\le\beta_v$ and $|l_\gamma(1)|\le\beta_v$. Hence $|D(\lambda,\gamma)+2\lambda|\le2\beta_v$, which gives $|\lambda-\pi i|\le\beta_v$ at the three points, and $|l_i|\le\beta_v$. For the band, we use two facts. First, for real $\lambda$, $\|F(x,y;\lambda)\|\le\exp(b\int_y^x|v|)$, since $-\ii\lambda\sigma_3$ is skew-hermitian and $\|\ii bQ[v]\|=b|v|$. Next $\partial_\lambda T=-\ii\int_0^1F(1,x;\lambda)\,\sigma_3\,F(x,0;\lambda)\,dx$, by variation of constants. Hence $|\Delta'(\lambda)|\le2\|\partial_\lambda T(\lambda)\|\le2e^{\beta_v}$. Now $\Delta(b_i)=2(-1)^i$ and $\Delta(a_{i+1})=-2(-1)^i$, so that $4\le2e^{\beta_v}(a_{i+1}-b_i)$. Finally, $|t_i-\pi i|\le\beta_v\le M_v$, $r_i\le\beta_v\le M_v$ and $2e^{-\beta_v}\ge1/M_v$. The data are therefore $M_v$-admissible.

\emph{(ii)} Let $\lambda\ne0$ be real and $\phi(x)=\psi_\gamma(x)+\lambda x$, so that $|\phi'|\le b|v|$. Set $c=\int_0^1v\,e^{-2\ii\psi_\gamma}dx=\int_0^1\big(v\,e^{-2\ii\phi}\big)e^{2\ii\lambda x}dx$. An integration by parts gives
\[
 c=\frac1{2\ii\lambda}\Big[v\,e^{-2\ii\phi}e^{2\ii\lambda x}\Big]_0^1-\frac1{2\ii\lambda}\int_0^1\big(v'-2\ii\phi'v\big)e^{-2\ii\phi}e^{2\ii\lambda x}dx,\qquad|c|\le\frac{K_v}{2b|\lambda|}.
\]
By \eqref{IVN:eq:pol}, $\psi_\gamma(1)-\gamma/2+\lambda=b\,\Re c$ and $l_\gamma(1)=-b\,\Im c$. Hence $|D(\lambda,\gamma)+2\lambda|\le K_v/|\lambda|$ and $|l_\gamma(1)|\le K_v/(2|\lambda|)$.

Let $\lambda$ be one of the three points of rank $i$, and $q$ one of the quantities $|\lambda-\pi i|$, or $|l_i|$ if $\lambda=\mu_i$. We have $q\le\beta_v$ and $q\le K_v/(2|\lambda|)$. If $i=0$, $q\le\beta_v=\beta_v/\bk0$. If $i\ne0$ and $|\lambda|\ge\pi|i|/2$, then $q\le K_v/(\pi|i|)\le K_v/\bk i$, since $\bk i\le2|i|$. If $i\ne0$ and $|\lambda|<\pi|i|/2$, then $\pi|i|/2<|\lambda-\pi i|\le\beta_v$, hence $\bk i\le2|i|<2\beta_v$ and $q\le\beta_v\le2\beta_v^2/\bk i$. In all cases $q\le C_v/\bk i$.\hfill$\square$

\section{The complete system: proof of Theorem \ref{IVN:th:complet}}
Let $v$ be a regular potential and $M=M_v$. Proposition~\ref{IVN:pr:donnees} gives $M$-admissibility on every window. We can therefore use the construction for the complete family in Part~\partref{IV-A}.

\subsection{The Floquet exponent}
\begin{lemme}\label{IVN:lem:floquet}
Let $\beta=b\|v\|_\infty$ and $y_0=4(1+\beta^2)$. The function $g$ of Theorem~\ref{IVN:th:complet} is continuous on $\C$, symmetric, zero on $E$, positive and harmonic on $\Omega$, and
\[
 -(y_0+\log4)\le g(z)-|\Im z|\le\beta_v\qquad(z\in\C).
\]
On a gap, $g=\operatorname{arccosh}(|\Delta|/2)$, and $g(d_i)=|l_i|$.
\end{lemme}
\begin{proof}
The matrix $T(z)$ is entire in $z$, of determinant $1$, and $T(\bar z)=\sigma_1\overline{T(z)}\sigma_1$ (proof of Lemma~\ref{IVE:lem:borne}). Its eigenvalues are $\rho^{\pm1}$, roots of $\rho^2-\Delta(z)\rho+1=0$, and $g=|\log|\rho||$. Hence $g$ is continuous and symmetric.

\emph{The locus of unit-modulus multipliers.} Put $A=-\ii z\sigma_3+\ii bQ[v]$. The matrix $Q$ is skew-Hermitian and anticommutes with $\sigma_3$. Thus $A^*\sigma_3+\sigma_3A=2\,\Im z$. Integrating the corresponding identity along the transfer gives $T^*\sigma_3T-\sigma_3=2\,\Im z\int_0^1F(x,0;z)^*F(x,0;z)\,dx$. If $T\xi=\rho\xi$ with $|\rho|=1$ and $\xi\ne0$, evaluating this equality on the eigenvector gives $0=2\,\Im z\int_0^1|F\xi|^2$. The integral is strictly positive, so $z$ is real.

Conversely, for real $z$ the characteristic equation places both multipliers on the unit circle exactly when $|\Delta(z)|\le2$, or equivalently $z\in E$. Thus $g=0$ on $E$ and $g>0$ on $\Omega$. Throughout $\Omega$ the two multipliers have distinct moduli. They are therefore simple, and the one of larger modulus is locally holomorphic. Its logarithmic modulus $g$ is harmonic. On a gap the multipliers are real and their sum is $\Delta$, giving $g=\operatorname{arccosh}(|\Delta|/2)$. At $\mu_i$ they are $\rho_i$ and $1/\rho_i$, so $g(d_i)=|l_i|$.

\emph{Upper bound.} The hermitian part of $A$ has norm at most $|\Im z|+b|v|$, hence $\|T(z)\|\le e^{|\Im z|+\beta_v}$, and $g\le|\Im z|+\beta_v$.

\emph{Lower bound.} By symmetry we assume $y=\Im z\ge0$. If $y\le y_0$, then $g\ge0\ge y-y_0$. Let $y\ge y_0$ and $\hat G(x)=e^{\ii zx}F(x,0;z)$, with columns $(p,q)^T$ and $(\tilde p,\tilde q)^T$. They satisfy $p'=\ii bv\,q$, $q'=2\ii z\,q-\ii b\bar v\,p$, and likewise for $(\tilde p,\tilde q)$, with $p(0)=\tilde q(0)=1$ and $q(0)=\tilde p(0)=0$. Since $|e^{2\ii z(x-s)}|=e^{-2y(x-s)}$,
\begin{align*}
 q(x)&=-\ii b\!\int_0^x\!e^{2\ii z(x-s)}\,\bar v(s)\,p(s)\,ds,&\sup|q|&\le\frac\beta{2y}\sup|p|,\\
 \sup|p|&\le1+\frac{\beta^2}{2y}\sup|p|\le2,&|p(1)-1|&\le\frac{\beta^2}y .
\end{align*}
Likewise $\tilde q(x)=e^{2\ii zx}-\ii b\int_0^xe^{2\ii z(x-s)}\bar v\,\tilde p\,ds$ and $\tilde p=\ii b\int_0^xv\,\tilde q$ give $\sup|\tilde p|\le\frac\beta{2y}(1+\beta\sup|\tilde p|)$, so that $\sup|\tilde p|\le\beta/y$, then $|\tilde q(1)|\le e^{-2y}+\beta^2/(2y^2)$. Since $e^{\ii z}\Delta(z)=p(1)+\tilde q(1)$ and $y\ge y_0$,
\[
 |e^{\ii z}\Delta(z)-1|\le\frac{\beta^2}y+e^{-2y}+\frac{\beta^2}{2y^2}\le\frac14+\frac1{100}+\frac1{32}\le\frac12 .
\]
Hence $|\Delta(z)|\ge e^y/2$. Finally $|\Delta|\le|\rho|+|\rho|^{-1}\le2e^g$, so that $g\ge y-\log4$.
\end{proof}

\subsection{Proof of Theorem \ref{IVN:th:complet}(i)}
By Lemma~\ref{IVN:lem:floquet} the logarithm of the spectral radius has the properties that characterize $g$ in the proof of Theorem~\ref{IVA:th:harm}(i). The complete family satisfies the uniform bounds there with $M=M_v$. Thus $g=s_kU_k$ on each gap, where $U$ is the unique bounded solution of $U=1+\cB U$. In particular
\[
 U_i(x)=1+\sum_{k\ne i}\int_{G_k}\kappa_{ik}(x,y)\,g(y)\,dy .
\]
On $\R$, $0\le g\le\beta_v\le M$, hence $1\le U_i\le1+8M^4\cdot3\cdot2M\cdot M\le49M^6$. Finally $|l_i|=g(d_i)$ by Lemma~\ref{IVN:lem:floquet}.\hfill$\square$

\subsection{Proof of Theorem \ref{IVN:th:complet}(ii)}
By Lemma~\ref{IVA:lem:D0}, $|\partial_x^aD^0_i|\le C_aM^{a+2}\bk{i-j}^{-1}$. The construction in \S\ref{IVA:sec:bounded} of Part~\partref{IV-A} gives the unique bounded solution $S$ of $S=D^0+\cB S$, with $\|S\|_\infty\le\sP$.

\emph{Decay.} By Proposition~\ref{IVN:pr:donnees}(ii), $\int_{G_k}s_k|S_k|\le\frac\pi2\vr_k\|S\|_\infty\le\sP\,\bk k^{-2}$. For $x\in N_i$, differentiating the right-hand side,
\[
 |\partial_x^aS_i(x)|\le\frac{C_aM^{a+2}}{\bk{i-j}}+a!\,(2M)^a\,8M^4\sum_{k\ne i}\bk{i-k}^{-2}\,\sP\,\bk k^{-2}\le\frac{C_aM^{a+2}}{\bk{i-j}}+\frac{\sP}{\bk i^2},
\]
by Lemma~\ref{IVA:lem:conv}(i). Since $\bk{i-j}\le\bk i\bk j$, we have $\bk i^{-2}\le\bk j\,\bk{i-j}^{-1}$, hence the stated bound.

For $r_j>0$, the Poisson extension constructed in the proof of Theorem~\ref{IVA:th:harm}(ii) now gives the unique $\hh$ with the stated boundary values and trace $H^0+s_iS_i$ on $G_i$.\hfill$\square$

\subsection{Proof of Theorem \ref{IVN:th:complet}(iii)}
Let $L\ge\max(1,|j|)$. For $i\in W_L$, the equation for $U$ reads $U_i=1+(\cB^LU)_i+\varrho^U_i$, with
\[
 \varrho^U_i(x)=\sum_{|k|>L}\int_{G_k}\kappa_{ik}(x,y)\,s_k(y)\,U_k(y)\,dy ,
\]
and $U^L=1+\cB^LU^L$. The difference $(U_i-U^L_i)_{i\in W_L}$ is therefore the bounded solution of $V=\varrho^U+\cB^LV$ on $W_L$. The same holds for $S$, with $\varrho^S$ defined by $S_k$ instead of $U_k$. Let $w_i=\sum_{|k|>L}\bk k^{-2}\bk{i-k}^{-2}$, $i\in W_L$. It is an admissible weight in the sense of Part \partref{IV-A}, with $C_0=24$ (Lemma~\ref{IVA:lem:conv}(ii) of that part). By Proposition~\ref{IVN:pr:donnees}(ii) and points (i) and (ii), $\int_{G_k}s_k(|U_k|+|S_k|)\le\sP\,\bk k^{-2}$. With Lemma~\ref{IVA:lem:noyau}, $|\partial_x^a\varrho^U_i|+|\partial_x^a\varrho^S_i|\le\sP\,w_i$ on $N_i$. Theorem~\ref{IVA:th:res}(i), applied on $W_L$ to the data of $v$, which are $M$-admissible there, then gives
\[
 |\partial_x^a(U_i-U^L_i)|+|\partial_x^a(S_i-S^L_i)|\le\sP\,w_i\qquad(i\in W_L,\ x\in N_i).
\]
Finally $\bk k>L$ for $|k|>L$, hence $w_i\le L^{-2}\sum_n\bk n^{-2}\le3/L^2$.\hfill$\square$

\section{Limit of the window coordinates: proof of Theorem \ref{IVN:th:limite}}
Let $L\ge2+2|j|$. Since $E^L_i=S^L_i-\alpha_iU^L_i$, the definition of Part \partref{IV-A} reads
\[
 Z^L_j=\sqrt{A^L_j}\;c^L\,e^{\ii\Phi^L},\qquad c^L=t_j-d_j+\ii\,\frac{l_j}{U^L_j(d_j)},\qquad\Phi^L=\sum_{i\in W_L}l_i\,\frac{S^L_i(d_i)}{U^L_i(d_i)} .
\]
Let $A_j$, $c$ and $\Phi$ be the same quantities for the complete system, the sum running over $i\in\Z$.

\emph{Convergence of the series.} By Proposition~\ref{IVN:pr:donnees}(ii) and Theorem~\ref{IVN:th:complet}, $|l_i|\le C_v/\bk i$, $U_i\ge1$ and $|S_i|\le\sP/\bk{i-j}$. The general term of $\Phi$ is therefore bounded by $\sP\,\bk i^{-1}\bk{i-j}^{-1}$, which is summable.

\emph{Rate.} By Theorem~\ref{IVN:th:complet}(iii), $|A^L_j-A_j|\le\sup_{G_j}|U^L_j-U_j|\le\sP/L^2$ and $|c^L-c|\le|l_j|\,|U^L_j-U_j|(d_j)\le\sP/L^2$. Since $U,U^L\ge1$,
\[
 \Big|\frac{S^L_i}{U^L_i}-\frac{S_i}{U_i}\Big|\le|S^L_i-S_i|+|S_i|\,|U^L_i-U_i|\le\frac{\sP}{L^2}\qquad(i\in W_L).
\]
Hence
\[
 |\Phi^L-\Phi|\le\frac{\sP}{L^2}\sum_{|i|\le L}\frac{C_v}{\bk i}+\sum_{|i|>L}\frac{\sP}{\bk i\bk{i-j}}\le\frac{\sP}L ,
\]
since $\bk{i-j}\ge\bk i/2$ for $|i|>L\ge2|j|$, and $\sum_{|i|>L}\bk i^{-2}\le2/L$. The factors $\sqrt{A_j}\le7M^3$ and $|c|\le2M$ are bounded, and likewise for the window by Theorem~\ref{IVA:th:res}(ii). Hence $|Z^L_j-Z_j|\le\sP/L$ with $Z_j=\sqrt{A_j}\,c\,e^{\ii\Phi}$. This proves (i) and (ii).
\emph{Modulus and phase.} By Theorem~\ref{IVN:th:complet}(i), $l_k=\epsilon_k\,s_k(d_k)\,U_k(d_k)$ for every $k$. Let $\tau\in[0,\pi]$ be such that $d_j=t_j-r_j\cos\tau$. Then $s_j(d_j)=r_j\sin\tau$ and $c=r_je^{\ii\epsilon_j\tau}$. Hence $|Z_j|^2=\vr_jA_j$, and $\frac2\pi\int_{G_j}g=\frac2\pi\int_{G_j}s_jU_j=\vr_jA_j$ by the change of variable $x=t_j+r_j\xi$. Since $A_j\ge1$, $Z_j=0$ if and only if $r_j=0$. Assume $r_j>0$. Apply the termwise phase calculation of \S\ref{IVA:sec:phase} of Part~\partref{IV-A} with the complete $U,S$ and the trace of $\hh$ from Theorem~\ref{IVN:th:complet}(ii). Absolute convergence of $\Phi$ justifies the summation and gives
\[
 \sum_{k\in\Z}\epsilon_k\big(\hh(d_k)-\hh(a_k)\big)=\epsilon_j\tau+\Phi ,
\]
which is the argument of $c\,e^{\ii\Phi}$. If $l_k=0$, the term of rank $k$ vanishes, unless $k=j$ and $d_j=b_j$. In that case it equals $\epsilon_j\pi$, and $e^{\ii\epsilon_j\pi}$ does not depend on $\epsilon_j$. This proves (iii).\hfill$\square$

\section{Identification: proof of Theorem \ref{IVN:th:ident}}\label{IVN:s:ident}
\subsection{Notation and conventions in \GK}\label{IVN:sec:conventions}
Let $v$ be regular and $\varphi=(bv,b\bar v)$. The equation $L(\varphi)M=\lambda M$ reads $M'=\big(-\ii\lambda\sigma_3+\ii\big(\begin{smallmatrix}0&\varphi_1\\-\varphi_2&0\end{smallmatrix}\big)\big)M$. This is the equation of the transfer, and $M(x,\lambda)=F(x,0;\lambda)$. In particular $M(1,\lambda)=T(\lambda)$, whose entries are written $\grave m_1,\dots,\grave m_4$ in \GK, and the discriminant $\Delta=\grave m_1+\grave m_4$ is the same. We recall the objects of \GK\ for a potential of real type, with $\pi_m=m\pi$ if $m\ne0$ and $\pi_0=1$.
\begin{itemize}
\item[(G1)]\phantomsection\label{idx:G} The zeros of $\Delta^2-4$, counted with multiplicity, form a sequence $\dots<\lambda^-_n\le\lambda^+_n<\lambda^-_{n+1}\le\dots$ with $\lambda^\pm_n=n\pi+\ell^2_n$ (Proposition~6.7 and \S7), and $\Delta^2(\lambda)-4=-4\prod_{m}(\lambda^+_m-\lambda)(\lambda^-_m-\lambda)/\pi_m^2$ (Lemma 6.8). We write $\tau_n=(\lambda^+_n+\lambda^-_n)/2$ and $\gamma_n=\lambda^+_n-\lambda^-_n$.
\item[(G2)] The Dirichlet eigenvalues $\mu_n$ are the $\lambda$ such that $\grave m_1+\grave m_2=\grave m_3+\grave m_4$. They are real and simple, and $\lambda^-_n\le\mu_n\le\lambda^+_n$ (Lemma 7.2). With $\delta=\grave m_2+\grave m_3$, we have $\Delta^2(\mu_n)-4=\delta^2(\mu_n)$ (Lemma 6.6).
\item[(G3)] The \emph{standard root} $w_n$ is the analytic function on $\C\setminus[\lambda^-_n,\lambda^+_n]$ such that $w_n^2=(\lambda^+_n-\lambda)(\lambda^-_n-\lambda)$ and $w_n(\lambda)=(\tau_n-\lambda)\sqrt[+]{1-\gamma_n^2/4(\tau_n-\lambda)^2}$, where $\sqrt[+]{\ }$ is the principal determination (12.4). The \emph{canonical root} is $\rc(\lambda)=2\ii\prod_{m}w_m(\lambda)/\pi_m$ (12.5). It is analytic and zero-free outside the gaps, and its square is $\Delta^2-4$ (Lemmas 12.7 and 12.9).
\item[(G4)] We have $I_n=\frac1\pi\int_{\Gamma_n}\lambda\,\dot\Delta(\lambda)/\rc(\lambda)\,d\lambda$, where $\Gamma_n$ is a loop traversed counterclockwise around the gap of rank $n$, in a disc $U_n$ not meeting the other gaps (13.1).
\item[(G5)] For each $n$, there is an entire function $\psi_n(\lambda)=-\frac2{\pi_n}\prod_{k\ne n}(\sigma^n_k-\lambda)/\pi_k$, with $\sigma^n_k\in[\lambda^-_k,\lambda^+_k]$, such that $\frac1{2\pi}\int_{\Gamma_m}\psi_n(\lambda)/\rc(\lambda)\,d\lambda=\delta_{mn}$ for every $m$ (Theorem~14.1).
\item[(G6)] For $m\ne n$, $\beta^n_m=\int_{\lambda^-_m}^{\mu_m}\psi_n(\lambda)/\sqrt[*]{\Delta^2(\lambda)-4}\,d\lambda$, along a path in $U_m$ meeting the gap only at its endpoints. The sign of the root along the path is the one giving $\sqrt[*]{\Delta^2(\mu_m)-4}=\delta(\mu_m)$ at the final point (15.1). If $\gamma_n>0$, $\eta_n$ is defined likewise with $m=n$, modulo $2\pi$, and $\theta_n=\eta_n+\sum_{m\ne n}\beta^n_m$. Finally $x_n+\ii y_n=\sqrt{2I_n}\,e^{\ii\theta_n}$ if $\gamma_n>0$, and $x_n=y_n=0$ if $\gamma_n=0$ (\S16).
\end{itemize}
\begin{lemme}[concordance]\label{IVN:lem:conc}
The quantities $\lambda^\pm_n$, $\mu_n$ of \GK\ are those of \S\ref{IVN:sec:regular}. Moreover $\delta(\mu_n)=\rho_n-1/\rho_n=(-1)^n\,2\sinh l_n$.
\end{lemme}
\begin{proof}
By the product formula of (G1), for real $\lambda$, $\Delta^2(\lambda)-4\ge0$ if and only if $\lambda$ lies in one of the intervals $[\lambda^-_n,\lambda^+_n]$ of \GK. These intervals are therefore the components of $\{x\in\R:|\Delta(x)|\ge2\}$, as are the $G_i$ of \S\ref{IVN:sec:regular}. Both numberings are increasing, so they differ by a translation of the indices. The centers are $n\pi+o(1)$ in both cases, by (G1) and Proposition~\ref{IVN:pr:donnees}(ii). Hence the translation is zero. The condition of (G2) says that $e_0=(1,1)^T$ is an eigenvector of $T(\mu_n)$, with eigenvalue $\grave m_1+\grave m_2$. By \S\ref{IVN:sec:regular}, the only real of $G_n$ with this property is $\mu_n$ in the sense of \S\ref{IVN:sec:regular}, and the eigenvalue is $\rho_n$. Then $2\rho_n=\grave m_1+\grave m_2+\grave m_3+\grave m_4=\Delta(\mu_n)+\delta(\mu_n)$ and $\Delta(\mu_n)=\rho_n+1/\rho_n$, so that $\delta(\mu_n)=\rho_n-1/\rho_n$. Finally, $\rho_n=(-1)^ne^{l_n}$.
\end{proof}

Having matched the spectral points in the two conventions, we still have to match the signs of the square roots. These signs determine which boundary value enters the phase integral.\par\nopagebreak[3]
\begin{lemme}[signs of the roots]\label{IVN:lem:signes}
For real $\lambda$ outside $G_k$, $w_k(\lambda)$ is real, with the sign of $t_k-\lambda$, and $|w_k(\lambda)|=A_k(\lambda)$. For $x\in{]a_n,b_n[}$: $\ w_n(x\pm\ii0)=\mp\ii\,s_n(x)$ and
\[
 \rc(x\pm\ii0)=\pm(-1)^n\sqrt{\Delta^2(x)-4}\ .
\]
\end{lemme}
\begin{proof}
The formula of (G3) defines an analytic function on $\C\setminus G_k$, since $1-\gamma_k^2/4(\tau_k-\lambda)^2$ is real and nonpositive only if $\lambda\in G_k$. It therefore equals $w_k$ there. For real $\lambda$ outside $G_k$, the root is positive, hence the sign. Let $x\in{]a_n,b_n[}$, $x\ne\tau_n$, and $\lambda=x+\ii\varepsilon$, $\varepsilon\downarrow0$. The quantity $1-\gamma_n^2/4(\tau_n-\lambda)^2$ tends to a negative real, with an imaginary part of the sign of $-(\tau_n-x)$. Its principal root tends to $-\ii\operatorname{sgn}(\tau_n-x)\sqrt{\gamma_n^2/4(\tau_n-x)^2-1}$, hence $w_n(x+\ii0)=-\ii\,s_n(x)$. Likewise $w_n(x-\ii0)=+\ii\,s_n(x)$, and these formulas hold at $x=\tau_n$ by continuity. Then
\[
 \rc(x+\ii0)=2\,\frac{s_n(x)}{\pi_n}\prod_{k\ne n}\frac{w_k(x)}{\pi_k}.
\]
The $w_k(x)$ are positive for $k>n$, negative for $k<n$, and $\pi_k$ has the sign of $k$, positive for $k=0$. If $n>0$, the negative factors of the product are those of rank $0\le k<n$. If $n=0$, there are none. If $n<0$, they are those of rank $n<k<0$, and $1/\pi_n<0$. In all cases the sign is $(-1)^n$. Since the square equals $\Delta^2(x)-4>0$, we get the formula. The opposite sign on the other side comes from $w_n$.
\end{proof}

\subsection{The function $\psi_j/\sqrt[c]{\Delta^2-4}$ and the harmonic measure}
Fix $j$ with $r_j>0$, and write $\sigma_k=\sigma^j_k$. By (G3) and (G5), on $\C\setminus\bigcup_kG_k$,
\begin{equation}\label{IVN:eq:f}
 f(\lambda):=\frac{\psi_j(\lambda)}{\rc(\lambda)}=\frac{\ii}{w_j(\lambda)}\prod_{k\ne j}q_k(\lambda),\qquad q_k(\lambda)=\frac{\sigma_k-\lambda}{w_k(\lambda)} ,
\end{equation}
a quotient of two convergent products. If $r_k=0$, then $\sigma_k=t_k$ and $q_k\equiv1$.
\begin{lemme}\label{IVN:lem:produit}
Let $M=M_v$ and $\Gamma=23M^2C_v$. There is $C_f$, depending only on $M$, $C_v$ and $r_j$, such that:
\begin{resultitems}
\item[\textup{(a)}] for $\lambda\notin G_k$: $|q_k(\lambda)|^2\le1+2r_k/\operatorname{dist}(\lambda,G_k)$;
\item[\textup{(b)}] for $\lambda=x+\ii y$ outside the gaps, and $m$ an index minimizing $\operatorname{dist}(x,G_k)$: $\prod_{k\ne j,m}|q_k(\lambda)|\le e^\Gamma$, and $\operatorname{dist}(x,G_k)\ge\bk{k-m}/(10M^2)$ for $k\ne m$;
\item[\textup{(c)}] for $y>0$: $|f(x+\ii y)|\le C_f(1+y^{-1/2})$; if moreover $y\ge1$ and $|\lambda-t_j|\ge2M$: $|f(\lambda)|\le C_f/|\lambda-t_j|$.
\end{resultitems}
\end{lemme}
\begin{proof}
(a) We have $|w_k(\lambda)|^2=|\lambda-a_k|\,|\lambda-b_k|$, and $|\sigma_k-\lambda|\le\max(|\lambda-a_k|,|\lambda-b_k|)$ since $\sigma_k\in G_k$. Hence $|q_k|^2$ is at most the ratio of the larger to the smaller of $|\lambda-a_k|$, $|\lambda-b_k|$. These two numbers differ by at most $2r_k$, and the smaller is at least $\operatorname{dist}(\lambda,G_k)$.

(b) Two distinct gaps are at distance at least $1/M$, hence $\operatorname{dist}(x,G_k)\ge1/(2M)$ for $k\ne m$. There is $k_0$ with $|x-\pi k_0|\le\pi/2$, so that $\operatorname{dist}(x,G_m)\le\pi/2+M$ and $|x-\pi m|\le\pi/2+3M$. Then $\operatorname{dist}(x,G_k)\ge\pi|k-m|-\pi/2-5M\ge|k-m|$ as soon as $|k-m|\ge4M$. If $0<|k-m|<4M$, we use $1/(2M)\ge\bk{k-m}/(10M^2)$. By (a), $\prod_{k\ne j,m}|q_k|\le\exp\big(\sum_{k\ne m}r_k/\operatorname{dist}(x,G_k)\big)$, and by Proposition~\ref{IVN:pr:donnees}(ii) the exponent is at most $10M^2C_v\sum_k\bk k^{-1}\bk{k-m}^{-1}\le10M^2C_v\sum_k\bk k^{-2}\le\Gamma$, by the Cauchy--Schwarz inequality and $\sum_k\bk k^{-2}=\pi^2/3-1$.

(c) If $m\ne j$, then $|w_j(\lambda)|\ge\operatorname{dist}(x,G_j)\ge1/(10M^2)$ and $|q_m|\le1+(2M/y)^{1/2}$ by (a), hence $|f|\le10M^2e^\Gamma(1+(2M/y)^{1/2})$. If $m=j$, then $|w_j(\lambda)|^2=|\lambda-a_j||\lambda-b_j|\ge y\,r_j$, hence $|f|\le e^\Gamma(r_jy)^{-1/2}$. Finally, if $y\ge1$ and $|\lambda-t_j|\ge2M$, then $|q_m|\le(1+2M)^{1/2}$ by (a) and $|w_j(\lambda)|\ge|\lambda-t_j|-r_j\ge|\lambda-t_j|/2$, hence $|f(\lambda)|\le2e^\Gamma(1+2M)^{1/2}/|\lambda-t_j|$.
\end{proof}

We can now integrate the differential up to the boundary. The real part of its primitive will identify the harmonic function that enters the coordinate.\par\nopagebreak[3]
\begin{proposition}\label{IVN:pr:W}
Let $j$ with $r_j>0$. The function $\Phi_j(\lambda)=\int_{t_j+\ii}^\lambda f$, defined on $\Hp$, extends continuously to $\overline\Hp$, and there is a constant $c_-$ such that
\[
 \hh_j=c_--\Re\Phi_j\quad\text{on }\overline\Hp .
\]
In particular, for $x\in G_m$: $\ \hh_j(x)-\hh_j(a_m)=-\int_{a_m}^xf(t+\ii0)\,dt$, and $f(t+\ii0)$ is real on the open gaps.
\end{proposition}
\begin{proof}
\emph{Extension and growth.} By Lemma~\ref{IVN:lem:produit}(c), $|\Phi_j(x+\ii y)-\Phi_j(x+\ii y')|\le C_f(y+2\sqrt y)$ for $0<y'<y\le1$. Hence $\Phi_j(x+\ii y)$ converges uniformly in $x$ as $y\downarrow0$, and the limit is continuous. Integrating $f$ along the horizontal line $\Im\lambda=1$ and then along a vertical one, the same lemma gives $|\Phi_j(\lambda)|\le C(1+\log(2+|\lambda|))$ on $\overline\Hp$.

\emph{Boundary values.} On an open band or an open gap, $f$ has a limit $f(t+\ii0)$, locally uniform, and $\Phi_j(x')-\Phi_j(x)=\int_x^{x'}f(t+\ii0)\,dt$. The singularities at the endpoints of the gaps are integrable, and the formula holds up to the endpoints by continuity. We use Lemma~\ref{IVN:lem:signes}. On a band, all the $w_k$ are real, hence $f(t+\ii0)\in\ii\R$. On an open gap $G_m$, $m\ne j$, the factors $\ii/w_j$ and $q_m=\ii(\sigma_m-t)/s_m(t)$ are purely imaginary and the others real, hence $f(t+\ii0)\in\R$. On $G_j$, $f(t+\ii0)=-s_j(t)^{-1}\prod_{k\ne j}q_k(t)$ is real. On an open gap, only $w_m$ changes sign from one side to the other, hence $f(t-\ii0)=-f(t+\ii0)$. Bringing the loop $\Gamma_m$ onto the two sides, the normalization of (G5) becomes
\[
 \int_{G_m}f(t+\ii0)\,dt=-\pi\,\delta_{mj}.
\]
Thus $\Re\Phi_j$ is constant on each band, takes the same value on the two bands bordering a gap of rank $m\ne j$, and decreases by $\pi$ across $G_j$. Let $c_-$ be its value on the bands to the left of $G_j$, and $W=c_--\Re\Phi_j$ on $\overline\Hp$, extended by $W(\bar z)=W(z)$. Then $W$ equals $0$ on the bands to the left of $G_j$ and $\pi$ to the right.

\emph{$W$ is bounded on $\R$.} On $G_m$, $m\ne j$, points (a), (b) of Lemma~\ref{IVN:lem:produit} give $|f(t+\ii0)|\le10M^2e^\Gamma|\sigma_m-t|/s_m(t)$, with integral at most $10M^2e^\Gamma\cdot2r_m\pi$. On $G_j$, $|f(t+\ii0)|\le e^\Gamma/s_j(t)$, with integral $\pi e^\Gamma$.

\emph{$W$ is bounded.} Let $D=W-\mathrm{PI}[W|_\R]$ on $\overline\Hp$. It is harmonic in $\Hp$, continuous on $\overline\Hp$, zero on $\R$, and $|D(z)|\le C(1+\log(2+|z|))$. Extended by $D(\bar z)=-D(z)$, it is harmonic on $\C$ by the reflection principle. The gradient estimate $|\nabla D(z_0)|\le\frac2R\sup_{|z-z_0|\le R}|D|$, with $R\to\infty$, gives $\nabla D=0$, hence $D=0$. Thus $W=\mathrm{PI}[W|_\R]$ is bounded.

\emph{$W$ is harmonic on $\Omega$.} On an open gap, $f(t+\ii0)$ is real, hence $\Im\Phi_j$ is constant there. By the Schwarz reflection principle, $\Phi_j$ extends holomorphically across the gap, and the real part of the extension is symmetric. Hence $W$ is harmonic near each open gap.

The function $W$ is therefore continuous and bounded on $\C$, harmonic on $\Omega$, with the values of $\hh_j$ on the bands. By the uniqueness of Theorem~\ref{IVN:th:complet}(ii), $W=\hh_j$.
\end{proof}

\subsection{Proof of Theorem \ref{IVN:th:ident}}
\emph{Action.} If $r_j=0$, then $w_j=\tau_j-\lambda$, the canonical root has a simple zero at $\tau_j$ and $\dot\Delta(\tau_j)=0$. The integrand of (G4) is then analytic in $U_j$, hence $I_j=0=|Z_j|^2$, and $x_j=y_j=0$ by (G6). Let $r_j>0$. On the gap, $g=\operatorname{arccosh}((-1)^j\Delta/2)$ (Lemma~\ref{IVN:lem:floquet}), hence $g'=(-1)^j\dot\Delta/\sqrt{\Delta^2-4}$ on $]a_j,b_j[$, and by Lemma~\ref{IVN:lem:signes}, $\dot\Delta/\rc(x\pm\ii0)=\pm g'(x)$. We bring $\Gamma_j$ onto the two sides. The lower side is traversed from $a_j$ to $b_j$, the upper side in the opposite direction. Hence
\[
 I_j=\frac1\pi\Big(\int_{a_j}^{b_j}x\,(-g'(x))\,dx-\int_{a_j}^{b_j}x\,g'(x)\,dx\Big)=-\frac2\pi\int_{a_j}^{b_j}x\,g'(x)\,dx=\frac2\pi\int_{G_j}g\,dx ,
\]
since $g(a_j)=g(b_j)=0$. By Theorem~\ref{IVN:th:limite}(iii), $I_j=|Z_j|^2$.

\emph{Angle.} Let $r_j>0$, and $m$ with $a_m<\mu_m<b_m$, so that $l_m\ne0$. We take in (G6) a path in $\Hp\cup\{a_m,\mu_m\}$. On this path, $\sqrt[*]{\Delta^2-4}$ and $\rc$ are two continuous square roots of $\Delta^2-4$, which does not vanish there. They therefore differ by a constant sign. At the final point, $\rc(\mu_m+\ii0)=(-1)^m\sqrt{\Delta^2(\mu_m)-4}=(-1)^m\,2\sinh|l_m|$ by Lemma~\ref{IVN:lem:signes}, and $\delta(\mu_m)=(-1)^m\,2\sinh l_m$ by Lemma~\ref{IVN:lem:conc}. The sign is therefore $\epsilon_m=\operatorname{sgn}l_m$, and by Proposition~\ref{IVN:pr:W},
\[
 \int_{\lambda^-_m}^{\mu_m}\frac{\psi_j(\lambda)}{\sqrt[*]{\Delta^2(\lambda)-4}}\,d\lambda=\epsilon_m\big(\Phi_j(\mu_m)-\Phi_j(a_m)\big)=\epsilon_m\!\int_{a_m}^{\mu_m}\!f(t+\ii0)\,dt=-\epsilon_m\big(\hh_j(d_m)-\hh_j(a_m)\big).
\]
If $\mu_m\in\{a_m,b_m\}$ and $m\ne j$, both sides vanish, since $\int_{G_m}f(t+\ii0)\,dt=0$. If $m=j$ and $\mu_j\in\{a_j,b_j\}$, they equal $0$ or $\pm\pi$ depending on the endpoint, and coincide modulo $2\pi$. Summing over $m$, (G6) and Theorem~\ref{IVN:th:limite}(iii) give
\[
 \theta_j=\eta_j+\sum_{m\ne j}\beta^j_m=-\sum_{m\in\Z}\epsilon_m\big(\hh_j(d_m)-\hh_j(a_m)\big)=-\arg Z_j\pmod{2\pi}.
\]
Finally $x_j+\ii y_j=\sqrt{2I_j}\,e^{\ii\theta_j}$, hence $(x_j-\ii y_j)/\sqrt2=\sqrt{I_j}\,e^{-\ii\theta_j}=Z_j$.\hfill$\square$

\section{Derivatives: proof of Theorem \ref{IVN:th:der}}
\subsection{Point (i)}
For $\zeta=(\zeta'_k,\zeta''_k)_{|k|\le N}\in\C^p$, set $\varphi(\zeta)=\big(b\sum_k(\zeta'_k+\ii\zeta''_k)e_k,\ b\sum_k(\zeta'_k-\ii\zeta''_k)e_{-k}\big)$. This map is complex linear, and $\varphi(s)=(bv_s,b\bar v_s)$ for real $s$, where $v_s\in\cT_N$ is the polynomial with coordinates $s$. Let $s_0$ be the point of $v_0$.

By Lemmas 12.1 and 12.2 of \GK, there are a neighbourhood $V$ of $\varphi(s_0)$ in $L^2_c$ and pairwise disjoint discs $U_n$ such that, for every potential in $V$, $U_n$ contains the two periodic eigenvalues $\lambda^\pm_n$ and the Dirichlet eigenvalue $\mu_n$, and no other. On $V$, the functions $\tau_n$ and $\gamma_n^2$ are analytic (Lemma 12.4), $\mu_n$ is analytic since it is simple (Proposition~7.5), and so is $\delta(\mu_n)$ by composition, $\delta$ being analytic in $(\lambda,\varphi)$ (Lemma 4.2). Shrinking $V$ if necessary, there is $C$ such that, on $V$,
\[
 \sum_n|\tau_n-n\pi|^2+\sum_n|\gamma_n^2|+\sum_n|\mu_n-n\pi|^2+\sum_n|\delta(\mu_n)|^2\le C :
\]
these are the locally uniform asymptotics of Lemma 12.4 and Proposition 5.3, and, for the last term, Theorem 2.4 applied at the points $\mu_n=n\pi+\ell^2_n$.

Let $r>0$ be such that $\varphi(\zeta)\in V$ as soon as $|\zeta-s_0|_\infty\le2r$, and $O=\{s\in\R^p:|s-s_0|_\infty<r\}$. For a function $h$ analytic and bounded on the polydisc of radius $2r$, Cauchy's formula on the polydiscs of radius $r$ centered at $s\in O$ gives $|\partial^\gamma h(s)|\le\gamma!\,r^{-|\gamma|}\sup|h|$. For a sequence $(h_n)$, the same formula and Minkowski's inequality give $\big(\sum_n|\partial^\gamma h_n(s)|^2\big)^{1/2}\le\gamma!\,r^{-|\gamma|}\sup_\zeta\big(\sum_n|h_n(\zeta)|^2\big)^{1/2}$. By Lemma~\ref{IVN:lem:conc}, for real $s$, $t_n=\tau_n$, $\vr_n=\gamma_n^2/4$, $d_n=\mu_n$ and $l_n=\operatorname{arcsinh}\big((-1)^n\delta(\mu_n)/2\big)$. We therefore obtain, on $O$ and for $|\gamma|\le n$, a bound on $\sum_n|\partial^\gamma(t_n-n\pi)|^2$, on $\sum_n|\partial^\gamma\vr_n|$, on $\sum_n|\partial^\gamma(d_n-n\pi)|^2$ and on $\sum_n|\partial^\gamma\delta(\mu_n)|^2$. The function $\operatorname{arcsinh}$ has bounded derivatives on $\R$. By the chain rule, $\partial^\gamma l_n$ is a sum of products of derivatives of $\delta(\mu_n)$, each bounded uniformly in $n$, and each product contains at least one. Hence $\sum_n|\partial^\gamma l_n|^2$ is bounded on $O$. Finally, $M_v$ is bounded on $O$. We take for $M$ the maximum of all these bounds.\hfill$\square$

\subsection{Point (ii)}
Let $j\in\Z$, $L_0\ge2+2|j|$ and $L=2^kL_0$. By (i), the family $s\mapsto(t_i,\vr_i,d_i,l_i)_{i\in W_{2L}}$ satisfies on $O$ the hypotheses of Theorem~\ref{IVA:th:coord}, with the constant $M$, whatever $L$. This theorem gives, for $|\gamma|\le n$,
\[
 |\partial^\gamma R^L_j|\le P(M,\log2L),\qquad|\partial^\gamma(R^{2L}_j-R^L_j)|\le\frac{P(M,\log2L)}L .
\]
The series of differences along $L=2^kL_0$ converges. Hence the sequence $R^{2^kL_0}_j$ converges in $C^n(O)$ to a function $R_j$, with $|\partial^\gamma(R_j-R^L_j)|\le P(M,\log2L)/L$. For the harmonic sum $D^L_j=\sum_{i\in W_L}\alpha_il_i$, we have $\sum_{i\ne j}\alpha_i^2=1/3$, and $\sum_{|i|>L}\alpha_i^2\le1/L$ since $|\alpha_i|\le2/(\pi|i|)$ for $|i|>L\ge2|j|$. By the Cauchy--Schwarz inequality and (i),
\[
 |\partial^\gamma D^L_j|\le M,\qquad\Big|\partial^\gamma\Big(\sum_{i\in\Z}\alpha_il_i-D^L_j\Big)\Big|\le\frac M{\sqrt L}.
\]
Hence $D^L_j$ converges in $C^n(O)$ to $D_j=\sum_i\alpha_il_i$. Since $Z^L_j=R^L_je^{\ii D^L_j}$, the sequence $Z^{2^kL_0}_j$ converges in $C^n(O)$ to $R_je^{\ii D_j}$, at the stated rate. Its pointwise limit is $Z_j$, by Theorem~\ref{IVN:th:limite}(i). Hence $Z_j=R_je^{\ii D_j}$ is of class $C^n$ on $O$, and $\partial^\gamma Z_j$ is the limit of the $\partial^\gamma Z^L_j$.\hfill$\square$

\endgroup

\begingroup
\providecommand{\C}{}\renewcommand{\C}{\mathbb C}
\providecommand{\R}{}\renewcommand{\R}{\mathbb R}
\providecommand{\Z}{}\renewcommand{\Z}{\mathbb Z}
\providecommand{\Hp}{}\renewcommand{\Hp}{\mathbb H}
\providecommand{\ii}{}\renewcommand{\ii}{\mathrm i}
\providecommand{\bk}{}\renewcommand{\bk}[1]{\langle#1\rangle}
\providecommand{\cT}{}\renewcommand{\cT}{\mathcal T}
\providecommand{\vr}{}\renewcommand{\vr}{\varrho}
\providecommand{\hh}{}\renewcommand{\hh}{\mathsf h}
\providecommand{\sP}{}\renewcommand{\sP}{\mathsf P}
\providecommand{\fm}{}\renewcommand{\fm}{\mathfrak m}
\providecommand{\rc}{}\renewcommand{\rc}{\sqrt[c]{\Delta^2-4}}
\providecommand{\GK}{}\renewcommand{\GK}{\cite{GK14}}
\providecommand{\HN}{}\renewcommand{\HN}{H_{\mathrm{NLS}}}
\renewcommand{\Im}{\operatorname{Im}}
\renewcommand{\Re}{\operatorname{Re}}
\ivlevels
\debutpartie{IV-O}{The smooth rotation law and the renormalized frequencies}{1}
\noindent The smooth rotation law involves a frequency and a mass term that would both diverge in the white-noise limit. We combine them gap by gap before estimating the resulting series. This gives a window approximation whose error can be controlled from the spectral data alone. Section~\ref{IVO:ss:gk} details the sign convention, the proofs cited for Theorems~9.5 and~20.2 of \GK, and the mode of convergence needed in Theorem~13.6.

\section{The renormalized frequency on smooth potentials}
We keep the notation of Part \partref{IV-N}: regular potentials $v$, data $(t_i,\vr_i,d_i,l_i)_{i\in\Z}$, constants $\beta_v$, $M=M_v$, $C_v$, complete system $U$, $S$, functions $g$ and $\hh_j$, spaces $\cT_N$, polynomials $\sP$ in $M_v$, $C_v$, $\bk j$ and $\log(2L)$. We set $E_l=S_l-\alpha_lU_l$, as in Part \partref{IV-A}.

\subsection{The frequency}
\begin{definition}\label{IVO:def:freq}
Let $j\in\Z$. For the complete system of a regular potential, we set, for $l\in\Z$,
\[
 T_{j,l}=\delta_{lj}\int_{G_j}s_j\,U_j^2\,dx+\int_{G_l}s_l\,U_l^2\,\big(s_l^2\,E_l'-(x-t_l)\,E_l\big)\,dx,\qquad
 \Lambda_j=j^2-\frac1{\pi^3}\sum_{l\in\Z}T_{j,l}.
\]
For a gap datum on a window $W_L$ containing $j$, we define $T^L_{j,l}$, $l\in W_L$, and $\Lambda^L_j$ by the same formulas, with the solutions $U^L$, $S^L$, $E^L$ of the window and the sum over $l\in W_L$.
\end{definition}
These quantities depend only on the gaps $(t_i,\vr_i)$. Neither the Dirichlet values nor the $l_i$ appear. The \emph{spectral mass} of a regular potential is
\[
 \fm=\frac2\pi\int_\R g(x)\,dx=\frac2\pi\sum_{l\in\Z}\int_{G_l}s_l\,U_l\,dx .
\]
\begin{theoreme}[frequency of a regular potential]\label{IVO:th:freq}
Let $v$ be a regular potential and $j\in\Z$.
\begin{resultitems}
\item[\textup{(i)}] One may replace $E_l$ by $S_l$ in the definition of $T_{j,l}$ and of $T^L_{j,l}$ without changing their value. If $r_j>0$, then $T_{j,l}=\int_{G_l}g^2\,d\hh_j$.
\item[\textup{(ii)}] We have $|T_{j,l}|\le\sP\,\bk l^{-3}$, and for $L\ge\max(1,|j|)$: $\ |\Lambda^L_j(v)-\Lambda_j(v)|\le\sP/L^2$.
\item[\textup{(iii)}] Assume $r_j>0$. The series $\omega_j=\frac4\pi\sum_{l\in\Z}\int_{G_l}x^2\,d\hh_j(x)$ converges absolutely, and
\[
 \omega_j=4t_j^2+2\vr_j-\frac8\pi\sum_{l\in\Z}\int_{G_l}x\,s_l\,S_l\,dx,\qquad\omega_j-4\,\fm=4\pi^2\,\Lambda_j .
\]
\end{resultitems}
\end{theoreme}
The last identity is the point of this part that matters for white noise. On the left, $\omega_j$ and $\fm$ each diverge as the potential becomes rough. On the right, the terms $T_{j,l}$ are of order $\bk{l-j}^{-2}$ for every admissible datum (Theorem~\ref{IVO:th:fen}). Thus the renormalization by the mass is done gap by gap.

\subsection{The rotation}\label{IVO:ss:gk}
For $v\in\cT_N$, the vector field of the cubic equation renormalized by the mass is
\[
 X(v)=\ii\Big(-\frac{v''}{4\pi^2}+q\big(|v|^2-2\|v\|_{L^2}^2\big)v\Big)\in\cT_{3N}.
\]
By Theorem~\ref{IVN:th:der}, $Z_j$ is of class $C^\infty$ on each $\cT_{N'}$. For $v,h\in\cT_{N'}$ we write $dZ_j(v)[h]$ for its derivative at $v$ in the direction $h$, which does not depend on $N'$. We write $\HN=\int_0^1(\varphi_1'\varphi_2'+\varphi_1^2\varphi_2^2)\,dx$ for the Hamiltonian of \GK. Its vector field at $\varphi=(bv,b\bar v)$ corresponds to the direction $X_{\rm GK}(v)=\ii v''-2\ii b^2|v|^2v$.
\begin{theoreme}[rotation]\label{IVO:th:rot}
Let $v\in\cT_N$ and $j\in\Z$.
\begin{resultitems}
\item[\textup{(i)}] We have $\fm=b^2\|v\|_{L^2}^2$.
\item[\textup{(ii)}] For the phase rotation, we have $dZ_j(v)[\ii v]=\ii\,Z_j(v)$.
\item[\textup{(iii)}] If $r_j>0$, $\ dZ_j(v)[X_{\rm GK}(v)]=-\ii\,\omega_j\,Z_j(v)$. If $r_j=0$, $\ dZ_j(v)[X_{\rm GK}(v)]=0$.
\item[\textup{(iv)}] For the renormalized flow, we have $dZ_j(v)[X(v)]=\ii\,\Lambda_j(v)\,Z_j(v)$.
\end{resultitems}
\end{theoreme}
Point (iv) follows from the other three and from Theorem~\ref{IVO:th:freq}(iii). Indeed, $X(v)=-\frac1{4\pi^2}X_{\rm GK}(v)-2q\|v\|^2_{L^2}\,\ii v$ since $b^2=2\pi^2q$, hence, if $r_j>0$,
\[
 dZ_j(v)[X(v)]=\ii\,\frac{\omega_j-8\pi^2q\|v\|_{L^2}^2}{4\pi^2}\,Z_j(v)=\ii\,\frac{\omega_j-4\fm}{4\pi^2}\,Z_j(v)=\ii\,\Lambda_j(v)\,Z_j(v).
\]
If $r_j=0$, both sides of (iv) vanish, since $Z_j(v)=0$.

\textbf{Statements of \GK\ used.} We write $\partial F=(\partial_1F,\partial_2F)$ for the gradient of a functional, so that $dF(\varphi)[h]=\int_0^1(\partial_1F\,h_1+\partial_2F\,h_2)\,dx$, and $\{F,G\}=-\ii\int_0^1(\partial_1F\,\partial_2G-\partial_2F\,\partial_1G)\,dx$ for the bracket of \GK. The other notation is that of \S\ref{IVN:sec:conventions} of Part~\partref{IV-N}.
\begin{itemize}
\item[(K1)]\phantomsection\label{idx:K} The functions $x_n,y_n$ are real analytic on $L^2_r$, and $\{x_m,x_n\}=0$, $\{x_m,y_n\}=-\delta_{mn}$, $\{y_m,y_n\}=0$ (Theorem~16.6 and 18.8). The set $Z_n$ of potentials of real type whose gap of rank $n$ is closed is closed with empty interior (Proposition~7.10).
\item[(K2)] The map $\Omega:\varphi\mapsto(x_n,y_n)_n$ is a real-analytic diffeomorphism of $L^2_r$ onto $\ell^2_r$, and its differential is an isomorphism at every point (Theorem~19.1 and 19.4). Its restriction to $H^2_r$ is a real-analytic diffeomorphism of $H^2_r$ onto $h^2_r$, the space of sequences such that $\sum_n\bk n^4(x_n^2+y_n^2)<\infty$ (Theorem~20.2, with $m=2$).
\item[(K3)] For all $\lambda,\mu\in\C$, $\{\Delta_\lambda,\Delta_\mu\}=0$ (Lemma 8.3). On $L^2_r\setminus Z_n$, for every $\lambda\in\C$, $2\{\Delta_\lambda,\theta_n\}=\psi_n(\lambda)$ (Lemma 18.2), $\{\theta_n,I_m\}=\delta_{mn}$ and $\{I_m,I_n\}=0$ (Proposition~18.1 and 18.3).
\item[(K4)] We have $\sum_nI_n=\int_0^1\varphi_1\varphi_2\,dx$, the series converging locally uniformly on a complex neighbourhood of $L^2_r$ in $L^2_c$ (Theorem~13.4 and its proof).
\item[(K5)] The functions $J_{3,n}=\frac1\pi\int_{\Gamma_n}\lambda^3\dot\Delta(\lambda)/\rc(\lambda)\,d\lambda$ are analytic on a complex neighbourhood of $L^2_r$, and $\frac43\sum_nJ_{3,n}=\HN$ on a complex neighbourhood of $H^2_r$ in $H^2_c$, where the partial sums $\frac43\sum_{|n|\le M}J_{3,n}$ are locally bounded and converge (Theorem~13.6 and its proof).
\end{itemize}
\emph{Sources for the smooth theory.} We specify the results underlying three uses of \GK.
\begin{itemize}
\item Theorem 20.2, used in (K2), follows according to \GK\ from results of Djakov--Mityagin \cite{DM06} and Kappeler--Serier--Topalov \cite{KST09}. A proof, for every real $s\ge1$, is given by Kappeler, Schaad and Topalov \cite[Corollary 1.1(ii)]{KSchT16}.
\item For (K5), the statement of Theorem 13.6 gives the identity ``on a complex neighbourhood of $H^2_r$''. The locally uniform convergence is established in the proof from the property $(n^2\gamma_n)_n\in\ell^2$ for potentials in $H^2_c$, for which \GK\ refers to \cite{DM06}, \cite{GG93} and \cite{KST09}. This is Theorem 4.1 of \cite{KST09}, proved for every complex pair $(\varphi_1,\varphi_2)$ in a Sobolev space with submultiplicative weight, here $H^2_c$, with a threshold that is locally uniform in $\varphi$ (Corollary 4.1). See also \cite[Theorem 22]{DM05}. \cite[p.~2087]{KST09} points out a gap in the proof of Lemma 36 of \cite{DM06} and gives a complete proof.
\item Theorem 9.5: the potentials of real type with only finitely many open gaps are of class $C^\infty$ and dense in every $H^m_r$. It is used in the proofs of Theorems 13.4 and 13.6, Lemma 17.3 and Proposition 18.7 of \GK, hence for (K1), (K2), (K4) and (K5). The regularity follows from \cite[Theorem 11]{DM05}, which treats the self-adjoint case, that is, the real type, and from \cite[Theorem 8.1(i) and Remark 9.1]{KST09}. The density is Theorem 1.1 of Grébert--Kappeler \cite{GK03}. For every $\delta$-weight $w$, $\delta>0$, in particular $w(k)=(1+|k|)^m$ with $m>0$, every potential in $H^w\times H^w$ is a limit of potentials with only finitely many open gaps, of real type if it is of real type. Density in $L^2_r$ follows as in Remark 1.3 of \cite{GK03}, since $H^1_r$ is dense in $L^2_r$.
\end{itemize}
The overview of \GK\ gives the equations $\dot x_n=\omega_ny_n$, $\dot y_n=-\omega_nx_n$, corresponding to $\{x_n,y_n\}=+1$. The bracket in Theorem~18.8 gives the opposite sign. We use only (K1)--(K5) and derive the sign of the rotation below.

\subsection{Window frequencies}
We return to the setting of Part \partref{IV-A}. A \emph{datum with common parameters} is a map
\[s\mapsto(t_i(s),\vr_i(s))_{i\in W_{2L}}\]
of class $C^n$ on an open set $O$ of $\R^p$, with $M$-admissible values, whose derivatives of order $1$ to $n$ are bounded by $M$. We write $P$ for a polynomial in $M$ and $\log(2L)$, as in that part.
\begin{theoreme}[window frequencies]\label{IVO:th:fen}
Let $s\mapsto(t_i,\vr_i)_{i\in W_{2L}}$ be a datum with common parameters, and $j$ such that $L\ge2+2|j|$. For $|\gamma|\le n$:
\[
 |\partial_s^\gamma T^L_{j,l}|\le\frac P{\bk{l-j}^2}\quad(l\in W_L),\qquad|\partial_s^\gamma(\Lambda^L_j-j^2)|\le P,\qquad|\partial_s^\gamma(\Lambda^{2L}_j-\Lambda^L_j)|\le\frac PL .
\]
\end{theoreme}

On a fixed space of trigonometric polynomials we can apply the window estimates to derivatives in the Fourier coefficients. This gives smooth dependence of the limiting frequency on the potential.\par\nopagebreak[3]
\begin{corollaire}\label{IVO:cor:TN}
For every $j$, the function $v\mapsto\Lambda_j(v)$ is of class $C^\infty$ on $\cT_N$. With $O$ and $M$ as in Theorem~\ref{IVN:th:der}, for $|\gamma|\le n$, $L_0\ge2+2|j|$ and $L=2^kL_0$: $\ \sup_O|\partial^\gamma(\Lambda^L_j-\Lambda_j)|\le P(M,\log2L)/L$.
\end{corollaire}
For white or filtered noise, Theorem~\ref{IVO:th:fen} reduces the existence of the limit frequency to the moments of the admissibility constant, which are already controlled. Unlike the phase of $Z^L_j$, the frequency contains no harmonic sum, which is the meaning of point (i) of Theorem~\ref{IVO:th:freq}.

\section{The two forms of \texorpdfstring{$T_{j,l}$}{T(j,l)}: proof of Theorem \ref{IVO:th:freq}(i),(ii)}
\emph{(i)} Let $g_l=s_lU_l$ on $G_l$, for the complete system or for a window. Since $s_ls_l'=-(x-t_l)$, we have $s_l\,g_l'=s_l^2U_l'-(x-t_l)U_l$, hence
\[
 \int_{G_l}s_l\,U_l^2\,\big(s_l^2\,U_l'-(x-t_l)\,U_l\big)\,dx=\int_{a_l}^{b_l}g_l^2\,g_l'\,dx=\Big[\frac{g_l^3}3\Big]_{a_l}^{b_l}=0 ,
\]
since $g_l^3=s_l^3U_l^3$ is of class $C^1$ on $G_l$ and vanishes at the endpoints. Since $S_l=E_l+\alpha_lU_l$, the term in $\alpha_l$ does not contribute. Hence $E_l$ may be replaced by $S_l$. Assume $r_j>0$, for the complete system. On $G_l$, $g=s_lU_l$ and $\hh_j=H^0+s_lS_l$ (Theorem~\ref{IVN:th:complet}). For $l\ne j$, $H^0$ is constant on $G_l$, and $s_l(s_lS_l)'=s_l^2S_l'-(x-t_l)S_l$, hence $\int_{G_l}g^2\,d\hh_j=\int_{G_l}s_lU_l^2(s_l^2S_l'-(x-t_l)S_l)\,dx=T_{j,l}$. For $l=j$ one adds $\int_{G_j}g^2\,dH^0$. Now $H^0=\arccos((t_j-x)/r_j)$ has derivative $1/s_j$, and $\int_{G_j}g^2\,dH^0=\int_{G_j}s_jU_j^2\,dx$.

\emph{(ii)} We use the form in $S$. By Part \partref{IV-N} (Proposition~\ref{IVN:pr:donnees} and Theorem~\ref{IVN:th:complet}), $\vr_l\le C_v^2\bk l^{-2}$, $U_l\le49M^6$ and $|S_l|+|S_l'|\le\sP$. Since $\int_{G_l}s_l=\frac\pi2\vr_l$ and $s_l\le r_l$,
\[
 |T_{j,l}|\le\tfrac\pi2\,\vr_l\,(49M^6)^2\Big(\delta_{lj}+\vr_l\sup_{G_l}|S_l'|+r_l\sup_{G_l}|S_l|\Big)\le\sP\,\bk l^{-3},
\]
the term $l=j$ being absorbed by a power of $\bk j$.
Let $L\ge\max(1,|j|)$ and $l\in W_L$. By Theorem~\ref{IVN:th:complet}(iii), $U^L_l-U_l$, $S^L_l-S_l$ and their first derivatives are bounded by $\sP/L^2$ on $G_l$. By Theorem~\ref{IVA:th:res}(ii), $U^L_l$, $S^L_l$ and $(S^L_l)'$ are bounded by $\sP$. Hence $|T^L_{j,l}-T_{j,l}|\le\sP\,\vr_l/L^2\le\sP\,\bk l^{-2}L^{-2}$. Summing, we obtain $\sum_{l\in W_L}|T^L_{j,l}-T_{j,l}|\le\sP/L^2$ and $\sum_{|l|>L}|T_{j,l}|\le\sP/L^2$.\hfill$\square$

\section{The unrenormalized form: proof of Theorem \ref{IVO:th:freq}(iii)}
Let $v$ be regular and $j$ with $r_j>0$. In this section, $C$ denotes a constant depending on $v$ and $j$, and $R_k=\pi(k+\frac12)$.
\subsection{Distances to the gaps}
\begin{lemme}\label{IVO:lem:dist}
Let $k_0=\lceil32C_v/\pi\rceil+|j|+1$. For $k\ge k_0$, every $l\in\Z$, every $t\in G_l$ and every $\lambda\in\C$ of modulus $R_k$: $\ |\lambda-t|\ge\frac\pi8\bk{|l|-k}$. Moreover the gaps contained in $]-R_k,R_k[$ are those of rank $|l|\le k$, and $\pm R_k$ lie in bands.
\end{lemme}
\begin{proof}
By Proposition~\ref{IVN:pr:donnees}(ii), $|t-\pi l|\le2C_v/\bk l$. On the other hand $|R_k-\pi|l||=\pi|k+\frac12-|l||\ge\frac\pi4\bk{|l|-k}$. If $\bk l\ge16C_v/\pi$, then $2C_v/\bk l\le\pi/8\le\frac\pi8\bk{|l|-k}$. Otherwise, $\bk{|l|-k}\ge k-16C_v/\pi\ge16C_v/\pi$, hence $2C_v\le\frac\pi8\bk{|l|-k}$. In both cases $|R_k-|t||\ge\frac\pi8\bk{|l|-k}$, and $|\lambda-t|\ge||\lambda|-|t||$. The last assertion follows, since $|t|<R_k$ if $|l|\le k$ and $|t|>R_k$ otherwise.
\end{proof}
{\rightskip=0pt plus 1.4em\relax We shall also use $\sum_l\bk l^{-2}\bk{|l|-k}^{-1}\le24/\bk k$ and $\sum_l\bk l^{-2}\bk{|l|-k}^{-2}\le48/\bk k^2$ (Lemma~\ref{IVA:lem:conv}(i)).\par}

\subsection{The quasi-momentum}
For $z\in\Hp$, we set
\[
 p(z)=z+\frac1\pi\int_\R\frac{g(t)}{t-z}\,dt .
\]
The integral converges since $g$ is bounded, zero on the bands, and $\int_{G_l}g\le\sP\,\bk l^{-2}$.
\begin{lemme}\label{IVO:lem:p}\leavevmode\par\nobreak
\begin{resultitems}
\item[\textup{(a)}] The function $p$ is holomorphic on $\Hp$, $\Im p=g$, and $e^{-\ii p(z)}$ is the eigenvalue of modulus $>1$ of $T(z)$. In particular $\Delta=2\cos p$.
\item[\textup{(b)}] $p$ extends continuously to $\overline\Hp$. On the bands, $p$ is real and nondecreasing. On the gap $G_m$, $\Re p=\pi m$; hence $p=\pi m+\ii g$ on $G_m$.
\item[\textup{(c)}] For $k\ge k_0$ and $\lambda\in\overline\Hp$ of modulus $R_k$: $|p(\lambda)-\lambda|\le C/R_k$. For fixed $\vartheta\in{]0,\pi[}$ and $\lambda=Re^{\ii\vartheta}$, $R\to\infty$: $\ \lambda\,(p(\lambda)-\lambda)\to-\fm/2$.
\end{resultitems}
\end{lemme}
\begin{proof}
(a) We have $\Im p(z)=y+\frac1\pi\int g(t)\,y\,|t-z|^{-2}dt=y+\mathrm{PI}[g|_\R](z)$, with $y=\Im z$. Now $g-y$ is harmonic and bounded in $\Hp$, continuous on $\overline\Hp$ (Lemma~\ref{IVN:lem:floquet}). It is therefore the Poisson integral of its boundary value, and $\Im p=g$. Let $\rho_+(z)$ be the eigenvalue of modulus $>1$ of $T(z)$, $z\in\Hp$. It is holomorphic and zero-free on $\Hp$, which is simply connected. Let $\ell$ be a determination of $\log\rho_+$. Then $\Re\ell=g=\Re(-\ii p)$, hence $\ell+\ii p$ is a purely imaginary constant $\ii\kappa$, and $e^{\ii z}\rho_+(z)=e^{\ii\kappa}e^{-\ii(p(z)-z)}$. As $z=\ii y$, $y\to+\infty$, $p(z)-z\to0$ by dominated convergence. On the other hand $e^{\ii z}\Delta(z)\to1$ (proof of Lemma~\ref{IVN:lem:floquet}), and $\rho_+=\Delta-\rho_+^{-1}$ with $|e^{\ii z}\rho_+^{-1}|\le e^{-y}$, hence $e^{\ii z}\rho_+(z)\to1$. Hence $e^{\ii\kappa}=1$.

(b) The function $\rho_+$ extends continuously to $\overline\Hp$. Indeed, near a real $x$ where $|\Delta(x)|\ne2$, the two roots of $\rho^2-\Delta\rho+1$ are distinct holomorphic functions, and $\rho_+$ is one of them on the part of the neighbourhood lying in $\Hp$, which is connected. If $|\Delta(x)|=2$, both roots tend to $\Delta(x)/2$. Since $\rho_+$ does not vanish, $p$ extends continuously. On a band, $|\rho_+|=1$ and $p$ is real. At the points where $|\Delta|<2$, $p$ is analytic and $p'=\partial_x\Re p=\partial_y\Im p\ge0$, since $\Im p=g$ is positive in $\Hp$ and zero on the band. By continuity, $p$ is nondecreasing on each band. On $G_m$, $\rho_+$ is real, with the sign of $\Delta$, which is $(-1)^m$. Hence $\Re p=\pi n_m$ with $n_m$ an integer of the parity of $m$. On the band $[b_m,a_{m+1}]$, $p$ increases from $\pi n_m$ to $\pi n_{m+1}$, and $|\Delta|=|2\cos p|<2$ in the interior, so $p$ takes no value that is a multiple of $\pi$ there. Hence $n_{m+1}=n_m+1$. Thus $n_m-m$ does not depend on $m$. For $k\ge k_0$, $R_k$ lies in the band $[b_k,a_{k+1}]$ by Lemma~\ref{IVO:lem:dist}, hence $\pi n_k\le p(R_k)\le\pi(n_k+1)$. With (c), $|p(R_k)-\pi(k+\frac12)|<\pi/2$ for $k$ large enough, so that $n_k=k$.

(c) By Lemma~\ref{IVO:lem:dist} and $\int_{G_l}g\le\sP\,\bk l^{-2}$,
\[
 |p(\lambda)-\lambda|\le\frac1\pi\sum_l\frac{\sP\,\bk l^{-2}}{\frac\pi8\bk{|l|-k}}\le\frac C{\bk k};
\]
the formula for $p$ still holds at $\lambda=\pm R_k$, by continuity. Along a ray, $|t-\lambda|\ge|\lambda|\sin\vartheta$ for every real $t$, hence $\lambda(p(\lambda)-\lambda)=\frac1\pi\int g(t)\,\lambda\,(t-\lambda)^{-1}dt$ tends to $-\frac1\pi\int g=-\fm/2$, by dominated convergence. This first bound uses only the continuity of $p$ from (b). It may therefore serve in the proof of (b).
\end{proof}

\subsection{The conjugate derivative of the harmonic measure}
Let $h_0=\hh_j|_\R$ and $\varrho_0=h_0-\pi\mathbf 1_{[t_j,\infty[}$. This function is bounded, zero on the bands, and $\int_{G_l}|\varrho_0|\le\sP\,\bk l^{-2}$, since $\varrho_0=s_lS_l$ on $G_l$ for $l\ne j$ (Theorem~\ref{IVN:th:complet}). For $z\in\Hp$ we set, with the principal determination of the logarithm,
\[
 \Phi(z)=-\ii\log(z-t_j)-\frac\ii\pi\int_\R\frac{\varrho_0(t)}{z-t}\,dt,\qquad f=\Phi' .
\]
\begin{lemme}\label{IVO:lem:f}\leavevmode\par\nobreak
\begin{resultitems}
\item[\textup{(a)}] On $\Hp$, $\Re\Phi=\pi-\hh_j$, and $f=-\partial_x\hh_j+\ii\,\partial_y\hh_j$.
\item[\textup{(b)}] The function $f$ extends continuously to $\overline\Hp$ minus the endpoints of the open gaps. On the bands, $f\in\ii\R$. On the open gaps, $f$ is real and $\hh_j'=-f$. Near an endpoint $a$ of an open gap, $|f(z)|\le C_a|z-a|^{-1/2}$.
\item[\textup{(c)}] For $k\ge k_0$ and $\lambda\in\overline\Hp$ of modulus $R_k$: $\ |\lambda f(\lambda)+\ii|\le C/R_k$.
\item[\textup{(d)}] With the notation of Part \partref{IV-N}, $f=\psi_j/\rc$ on $\Hp$.
\end{resultitems}
\end{lemme}
\begin{proof}
(a) We have $\Re(-\ii\log(z-t_j))=\arg(z-t_j)$, and $\Re(-\ii/(z-t))=-y/|z-t|^2$. Hence $\Re\Phi=\arg(z-t_j)-\mathrm{PI}[\varrho_0]$. On the other hand $\hh_j=\mathrm{PI}[h_0]=\mathrm{PI}[\pi\mathbf 1_{[t_j,\infty[}]+\mathrm{PI}[\varrho_0]$, and $\mathrm{PI}[\pi\mathbf 1_{[t_j,\infty[}]=\pi-\arg(z-t_j)$. The formula for $f$ is that of the derivative of a holomorphic function with real part $\pi-\hh_j$.

(b) Near an interior point of $E$, $\hh_j$ is constant on $\R$. By reflection, $\Phi$ extends analytically, and $\partial_x\hh_j=0$ on $\R$. Near a point of an open gap, $\hh_j$ is harmonic and symmetric, hence $\Phi$ extends and $\partial_y\hh_j=0$ on $\R$. Let $a=a_l$ be the left endpoint of an open gap. The other case is symmetric. Let $c$ be the value of $\hh_j$ on the band to the left of $a$ and $\delta'=\min(1/(2M),r_l)$. In the disc of center $a$ and radius $\delta'$, minus the segment $]a-\delta',a]$, $\hh_j$ is harmonic. Set $z=a+\zeta^2$, $\Re\zeta>0$. The function $u(\zeta)=\hh_j(a+\zeta^2)-c$ is harmonic in the half-disc $\{|\zeta|<\sqrt{\delta'},\ \Re\zeta>0\}$, continuous up to the boundary and zero on the diameter. By odd reflection it is harmonic in the disc, hence has bounded gradient on the disc of half the radius. Since $|d\zeta/dz|=\frac12|z-a|^{-1/2}$, we get the bound.

(c) Differentiating, we obtain $f(z)=-\ii/(z-t_j)+\frac\ii\pi\int\varrho_0(t)\,(z-t)^{-2}dt$. By Lemma~\ref{IVO:lem:dist}, the integral is bounded by $\sum_l\sP\,\bk l^{-2}\bk{|l|-k}^{-2}\le C/\bk k^2$, and $|1/(\lambda-t_j)-1/\lambda|\le C/R_k^2$. These bounds pass to the limit at the points $\pm R_k$.

(d) By Proposition~\ref{IVN:pr:W}, the primitive $\Phi_j$ of $\psi_j/\rc$ satisfies $\Re\Phi_j=c_--\hh_j$ on $\Hp$. Hence $\Phi-\Phi_j$ is holomorphic with constant real part, and is therefore constant.
\end{proof}

\subsection{The identity}
\begin{proposition}\label{IVO:pr:etoile}
If $r_j>0$, the following series converge absolutely, and
\[
 \sum_{m\in\Z}\int_{G_m}\big(x^2+g(x)^2\big)\,d\hh_j(x)=\pi^3j^2+\pi\,\fm .
\]
\end{proposition}
\begin{proof}
\emph{Convergence.} For $m\ne j$, $\hh_j-H^0=s_mS_m$ vanishes at the endpoints of $G_m$, hence $\int_{G_m}x^2\,d\hh_j=-2\int_{G_m}x\,s_mS_m\,dx$, bounded by $\sP\,\bk m\cdot\bk m^{-2}\bk{m-j}^{-1}$. The term in $g^2$ is $T_{j,m}$, bounded by $\sP\,\bk m^{-3}$.

\emph{Contour.} Let $Q(\lambda)=\lambda^2-p(\lambda)^2$, holomorphic on $\Hp$ and continuous on $\overline\Hp$ (Lemma~\ref{IVO:lem:p}). Let $k\ge k_0$. The function $Qf$ is holomorphic in the half-disc $\{|\lambda|<R_k,\ \Im\lambda>0\}$, continuous up to the boundary except at finitely many real points, where it is $O(|\lambda-a|^{-1/2})$ (Lemma~\ref{IVO:lem:f}). Cauchy's theorem therefore gives
\begin{equation}\label{IVO:eq:cauchy}
 \int_{-R_k}^{R_k}Q(x)f(x)\,dx+\int_{\mathcal A_k}Q(\lambda)f(\lambda)\,d\lambda=0 ,
\end{equation}
where $\mathcal A_k$ is the half-circle of radius $R_k$, traversed from $R_k$ to $-R_k$. See Figure~\ref{fig:contour}.

\schema{contour}{%
\begin{tikzpicture}[x=1mm,y=1mm,font=\small,>={Stealth[length=1.7mm]}]
 \draw[black!40,line width=.3pt] (-56,0)--(56,0);
 \draw[line width=.55pt] (-45,0)--(45,0);
 \draw[line width=.55pt] (45,0) arc (0:180:45);
 \draw[line width=.55pt,->] (45,0) arc (0:62:45);
 \draw[line width=.55pt,->] (45,0) arc (0:124:45);
 \draw[line width=.55pt,->] (-45,0)--(-29,0);
 \draw[line width=.55pt,->] (4,0)--(7.6,0);
 \foreach \c/\r in {-36/2.4,-24/1.5,-12/2.9,0/2,12/3.3,24/1.8,36/2.6} \fill (\c-\r,-.75) rectangle (\c+\r,.75);
 \foreach \c/\r in {-51/1.6,51/2.2} \fill[black!40] (\c-\r,-.75) rectangle (\c+\r,.75);
 \node[below left] at (-45,-1) {$-R_k$}; \node[below right] at (45,-1) {$R_k$};
 \node[below] at (-36,-1.3) {$G_{-k}$}; \node[below] at (0,-1.3) {$G_0$}; \node[below] at (36,-1.3) {$G_k$};
 \node at (31,38.5) {$\mathcal A_k$};
 \node at (0,19) {$Qf$ holomorphic};
\end{tikzpicture}}{The contour in \eqref{IVO:eq:cauchy} (schematic). The gaps of rank $|m|\le k$ lie in $]-R_k,R_k[$. On the real axis, $\Re(Qf)$ vanishes on the bands, and on an open gap $G_m$ it equals $-(x^2-\pi^2m^2+g^2)\,\hh_j'$. The half-circle $\mathcal A_k$ contributes $\pi\fm$ in the limit.}

\emph{Real axis.} On a band, $p$ is real, hence so is $Q$, and $f\in\ii\R$. Thus the real part of $Qf$ vanishes. On an open gap $G_m$, $p=\pi m+\ii g$, hence $\Re Q=x^2-\pi^2m^2+g^2$, while $f=-\hh_j'$ is real. Since $\int_{G_m}d\hh_j=\pi\delta_{mj}$, and the gaps in $]-R_k,R_k[$ are those of rank $|m|\le k$,
\[
 \Re\int_{-R_k}^{R_k}Q(x)f(x)\,dx=-\sum_{|m|\le k}\int_{G_m}\big(x^2+g^2\big)\,d\hh_j+\pi^3j^2 .
\]
\emph{Half-circle.} With $\lambda=R_ke^{\ii\vartheta}$, the integral equals $\ii\int_0^\pi Q(\lambda)\,\lambda f(\lambda)\,d\vartheta$. By Lemmas \ref{IVO:lem:p}(c) and \ref{IVO:lem:f}(c), $|Q|=|p-\lambda|\,|p+\lambda|\le C$ and $|\lambda f|\le C$ on $\mathcal A_k$. For fixed $\vartheta\in{]0,\pi[}$, $Q=-\lambda(p-\lambda)\,(2+(p-\lambda)/\lambda)\to\fm$ and $\lambda f\to-\ii$. By dominated convergence, the integral over $\mathcal A_k$ tends to $\ii\cdot\pi\cdot(-\ii\fm)=\pi\fm$. Taking the real part of \eqref{IVO:eq:cauchy} and letting $k$ tend to infinity, we obtain the identity.
\end{proof}

\subsection{Proof of Theorem \ref{IVO:th:freq}(iii)}
The absolute convergence of $\omega_j$ is in the previous proof. For $m\ne j$, $\int_{G_m}x^2\,d\hh_j=-2\int_{G_m}x\,s_mS_m\,dx$. For $m=j$ one adds $\int_{G_j}x^2\,dH^0$. With $x=t_j-r_j\cos\vartheta$ and $H^0=\vartheta$, it equals $\int_0^\pi(t_j-r_j\cos\vartheta)^2d\vartheta=\pi t_j^2+\frac\pi2\vr_j$. This gives the formula for $\omega_j$. By Proposition~\ref{IVO:pr:etoile} and Theorem~\ref{IVO:th:freq}(i),
\[
 \omega_j-4\fm=\frac4\pi\Big(\pi^3j^2+\pi\fm-\sum_m\int_{G_m}g^2\,d\hh_j\Big)-4\fm=4\pi^2j^2-\frac4\pi\sum_mT_{j,m}=4\pi^2\Lambda_j .
\]
\hfill$\square$

\section{Rotation: proof of Theorem \ref{IVO:th:rot}}
Let $v\in\cT_N$ and $\varphi=(bv,b\bar v)$. The map $h\mapsto(bh,b\bar h)$ is $\R$-linear from $\cT_{N'}$ to $L^2_r$, and $Z_j(v)=(x_j-\ii y_j)(\varphi)/\sqrt2$ (Theorem~\ref{IVN:th:ident}). Hence
\begin{equation}\label{IVO:eq:dZ}
 dZ_j(v)[h]=\tfrac1{\sqrt2}\,\big(dx_j(\varphi)-\ii\,dy_j(\varphi)\big)\big[(bh,b\bar h)\big].
\end{equation}
For a functional $G$ differentiable at $\varphi$, with gradient in $L^2_c$, we set $X_G(\varphi)=(-\ii\,\partial_2G,\ \ii\,\partial_1G)$. For every $F$ differentiable on $L^2$ near $\varphi$,
\begin{equation}\label{IVO:eq:anti}
 dF(\varphi)[X_G(\varphi)]=\{F,G\}(\varphi)=-\,dG(\varphi)[X_F(\varphi)] ,
\end{equation}
by a simple reading of the definitions. We have $\partial\HN=(-\varphi_2''+2\varphi_1\varphi_2^2,\ -\varphi_1''+2\varphi_1^2\varphi_2)$, hence $X_{\HN}(\varphi)=(bX_{\rm GK}(v),b\overline{X_{\rm GK}(v)})$. Likewise, for $H_1=\int_0^1\varphi_1\varphi_2$, $X_{H_1}(\varphi)=(-\ii\varphi_1,\ii\varphi_2)$ corresponds to the direction $-\ii v$.

\subsection{The mass and the charge}
\emph{(i)} By Theorem~\ref{IVN:th:ident}, $I_l(\varphi)=|Z_l(v)|^2=\frac2\pi\int_{G_l}g$. Hence $\fm=\sum_lI_l(\varphi)=\int_0^1\varphi_1\varphi_2=b^2\|v\|_{L^2}^2$, by (K4).

\emph{(ii)} Let $F\in\{x_j,y_j\}$ and $G_M=\sum_{|m|\le M}I_m$. By (K4), $G_M$ converges to $H_1$ uniformly on a complex neighbourhood of $\varphi$ in $L^2_c$. By Cauchy's inequalities, $dG_M(\varphi)[h]\to dH_1(\varphi)[h]$ for every $h\in L^2_c$. With \eqref{IVO:eq:anti},
\[
 dF(\varphi)[X_{H_1}(\varphi)]=-dH_1(\varphi)[X_F(\varphi)]=-\lim_MdG_M(\varphi)[X_F(\varphi)]=\lim_M\{F,G_M\}(\varphi).
\]
First suppose $r_j>0$. In a neighborhood of $\varphi$ we can write $x_j=\sqrt{2I_j}\cos\theta_j$ and $y_j=\sqrt{2I_j}\sin\theta_j$ using a local real analytic branch of $\theta_j=\arg(x_j+\ii y_j)$. For $M\ge|j|$, (K3) gives $\{I_j,G_M\}=0$ and $\{\theta_j,G_M\}=1$. Thus the action is fixed and the angle increases at unit speed. Differentiating the two polar identities yields $\{x_j,G_M\}=-y_j$ and $\{y_j,G_M\}=x_j$. In the complex coordinate used here this reads $(dx_j-\ii\,dy_j)[X_{H_1}]=-y_j-\ii x_j=-\ii(x_j-\ii y_j)$. By \eqref{IVO:eq:dZ} we obtain $dZ_j(v)[-\ii v]=-\ii Z_j(v)$.

If $r_j=0$ the angle is undefined, but the Cartesian identities extend by continuity. Indeed, $\{x_j,G_M\}+y_j$ and $\{y_j,G_M\}-x_j$ are continuous on $L^2_r$ and vanish off $Z_j$. By (K1) they vanish everywhere, which gives the same conclusion at a closed gap.

\subsection{The vector field of $\HN$}
\begin{lemme}\label{IVO:lem:reg}
If $\varphi\in H^2_r$, then $X_{x_n}(\varphi)$ and $X_{y_n}(\varphi)$ lie in $H^2_r$, for every $n$.
\end{lemme}
\begin{proof}
For $F$ real on $L^2_r$, $dF(\varphi)[h]$ is real for every direction $h=(h_1,\bar h_1)$, which forces $\partial_2F=\overline{\partial_1F}$. Hence $X_F(\varphi)$ is of real type. By \eqref{IVO:eq:anti} and (K1), $dx_m(\varphi)[X_{y_n}(\varphi)]=\{x_m,y_n\}=-\delta_{mn}$ and $dy_m(\varphi)[X_{y_n}(\varphi)]=0$. Thus the image of $X_{y_n}(\varphi)$ under $d\Omega(\varphi)$ is the opposite of the basis vector $e^x_n$. Likewise the image of $X_{x_n}(\varphi)$ is $e^y_n$. By (K2), $d\Omega(\varphi)$ is injective on $L^2_r$, and its restriction to $H^2_r$ is an isomorphism onto $h^2_r$, which contains $e^x_n$ and $e^y_n$. The preimages therefore lie in $H^2_r$.
\end{proof}

We compute the contribution of a single contour to the angular velocity. Expressing the resulting bracket in terms of harmonic measure will allow us to sum over the gaps.\par\nopagebreak[3]
\begin{lemme}\label{IVO:lem:grad}
On a complex neighbourhood of $L^2_r$, $\partial J_{3,m}=-\frac3\pi\int_{\Gamma_m}\lambda^2\,\partial\Delta(\lambda)/\rc(\lambda)\,d\lambda$. Consequently, on $L^2_r\setminus Z_j$, $\{I_j,J_{3,m}\}=0$ and
\[
 \{\theta_j,J_{3,m}\}=\frac3{2\pi}\int_{\Gamma_m}\lambda^2\,\frac{\psi_j(\lambda)}{\rc(\lambda)}\,d\lambda ;
\]
at $\varphi=(bv,b\bar v)$, with $v$ regular and $r_j>0$, this quantity equals $\frac3\pi\int_{G_m}x^2\,d\hh_j(x)$.
\end{lemme}
\begin{proof}
The canonical root is analytic in $(\lambda,\varphi)$ near $\Gamma_m$, zero-free, with square $\Delta^2-4$. Hence $\partial\,\rc=\Delta\,\partial\Delta/\rc$ and $\frac d{d\lambda}\rc=\Delta\dot\Delta/\rc$, whence
\[
 \partial\Big(\frac{\dot\Delta}{\rc}\Big)=\frac{\partial\dot\Delta}{\rc}-\frac{\Delta\,\dot\Delta\,\partial\Delta}{(\rc)^3}=\frac d{d\lambda}\Big(\frac{\partial\Delta}{\rc}\Big).
\]
We differentiate under the integral and integrate by parts on the loop. This is the computation of Theorem 13.1 of \GK, which likewise gives $\partial I_n=-\frac1\pi\int_{\Gamma_n}\partial\Delta/\rc\,d\lambda$. Then $\{I_j,J_{3,m}\}$ is a double integral of $\{\Delta_\lambda,\Delta_\mu\}=0$, and, by (K3),
\[
 \{\theta_j,J_{3,m}\}=-\frac3\pi\int_{\Gamma_m}\lambda^2\,\frac{\{\theta_j,\Delta_\lambda\}}{\rc(\lambda)}\,d\lambda=\frac3{2\pi}\int_{\Gamma_m}\lambda^2\,\frac{\psi_j(\lambda)}{\rc(\lambda)}\,d\lambda .
\]
Let $v$ be regular with $r_j>0$. If the gap $G_m$ is closed, the integrand is analytic inside the loop, and both quantities vanish. Otherwise we bring $\Gamma_m$ onto the two sides, as in Part \partref{IV-N}. The function $f=\psi_j/\rc$ changes sign from one side to the other, and $f(x+\ii0)\,dx=-d\hh_j$ on $G_m$ (Lemma~\ref{IVO:lem:f}). Hence the integral over $\Gamma_m$ equals $-2\int_{G_m}x^2f(x+\ii0)\,dx=2\int_{G_m}x^2\,d\hh_j$.
\end{proof}
\begin{proof}[Proof of Theorem~\ref{IVO:th:rot}(iii)]
Let $F\in\{x_j,y_j\}$ and $G_M=\frac43\sum_{|m|\le M}J_{3,m}$. By Lemma~\ref{IVO:lem:reg}, $X_F(\varphi)\in H^2_r$. By (K5), the $G_M$ are bounded on a complex neighbourhood of $\varphi$ in $H^2_c$ and converge there to $\HN$. For $h\in H^2_c$, the functions $z\mapsto G_M(\varphi+zh)$ are therefore analytic and uniformly bounded on a disc, and converge at each point. By Vitali's theorem, their derivatives at $0$ converge, that is, $dG_M(\varphi)[h]\to d\HN(\varphi)[h]$. As for the charge, \eqref{IVO:eq:anti} gives
\[
 dF(\varphi)[X_{\HN}(\varphi)]=-d\HN(\varphi)[X_F(\varphi)]=\lim_M\{F,G_M\}(\varphi).
\]
If $r_j>0$, Lemma~\ref{IVO:lem:grad} gives $\{I_j,G_M\}=0$ and $\{\theta_j,G_M\}=\frac4\pi\sum_{|m|\le M}\int_{G_m}x^2\,d\hh_j$, which tends to $\omega_j$. Hence $dx_j[X_{\HN}]=-\omega_jy_j$, $dy_j[X_{\HN}]=\omega_jx_j$, and $(dx_j-\ii\,dy_j)[X_{\HN}]=-\ii\omega_j(x_j-\ii y_j)$. With \eqref{IVO:eq:dZ}, $dZ_j(v)[X_{\rm GK}(v)]=-\ii\omega_jZ_j(v)$. Suppose that $r_j=0$. For fixed $M$, $\{x_j,G_M\}$ is continuous on $L^2_r$, and equals $-y_j\{\theta_j,G_M\}$ outside $Z_j$, where $\{\theta_j,G_M\}=\frac2\pi\sum_{|m|\le M}\int_{\Gamma_m}\lambda^2\psi_j/\rc\,d\lambda$ is bounded near $\varphi$, the $\psi_j$ and the canonical root being analytic on a complex neighbourhood of $\varphi$. Since $y_j(\varphi)=0$ and $Z_j$ has empty interior, $\{x_j,G_M\}(\varphi)=0$. The same holds for $y_j$.
\end{proof}

\section{Window frequencies: proof of Theorem \ref{IVO:th:fen} and Corollary \ref{IVO:cor:TN}}
We return to the local setting of \S\ref{IVA:sec:local} of Part~\partref{IV-A}, and write $\partial$ for a derivative $\partial_s^\gamma$, $|\gamma|\le n$. For $l\in W_L$, let
\[
 \phi_l(x)=U^L_l(x)^2\Big(\big(\vr_l-(x-t_l)^2\big)\,\partial_xE^L_l(x)-(x-t_l)\,E^L_l(x)\Big),\qquad\phi^0=(U^L_j)^2 .
\]
With the function $\Psi_\varphi(t,\vr)=\int\varphi(y)\sqrt{\vr-(y-t)^2}\,dy$ of Lemma~\ref{IVA:lem:paire},\[T^L_{j,l}=\delta_{lj}\Psi_{\phi^0}(t_j,\vr_j)+\Psi_{\phi_l}(t_l,\vr_l).\]

\emph{Bounds.} By Theorem~\ref{IVA:th:der}, $U^L_l$ and $E^L_l$ are of class $C^n$ in $s$ and $C^\infty$ in $x$, with $|\partial_x^a\partial U^L_l|\le P$ and $|\partial_x^a\partial E^L_l|\le P\bk{l-j}^{-2}$. Since $|x-t_l|\le2M$, $\vr_l\le M^2$ and the derivatives of $t_l$, $\vr_l$ are bounded by $M$, we have $|\partial_x^a\partial\phi_l|\le P\bk{l-j}^{-2}$ and $|\partial_x^a\partial\phi^0|\le P$. The function $\Psi_\varphi(t,\vr)$ is linear in $\varphi$ and of class $C^n$ in $(t,\vr)$, with derivatives bounded by $P$ times the norms of the derivatives of $\varphi$ (Lemma~\ref{IVA:lem:paire}). By the composition rule, as in the proof of Lemma~\ref{IVA:lem:action} of that part,
\[
 |\partial T^L_{j,l}|\le\frac P{\bk{l-j}^2}\qquad(l\in W_L).
\]
Summing over $l$, we obtain $|\partial(\Lambda^L_j-j^2)|\le P$.

\emph{Doubling.} Let $\tau_l=\sum_{L<|k|\le2L}\bk{l-k}^{-2}$. By Theorem~\ref{IVA:th:fen}, for $l\in W_L$, $|\partial_x^a\partial(U^{2L}_l-U^L_l)|\le P\tau_l$ and $|\partial_x^a\partial(S^{2L}_l-S^L_l)|\le P\tau_l\cdot2/L$, since $\bk{k-j}^{-1}\le2/L$ for $|k|>L\ge2|j|$. Since $E=S-\alpha_lU$,
\[
 |\partial_x^a\partial(E^{2L}_l-E^L_l)|\le P\,\tau_l\Big(\frac2L+\frac1{\bk{l-j}}\Big).
\]
The difference $\phi^{2L}_l-\phi^L_l$ is the sum of a term in $(U^{2L}_l)^2-(U^L_l)^2$, bounded with its derivatives by $P\tau_l\bk{l-j}^{-2}$, and of a term in $E^{2L}_l-E^L_l$. By linearity of $\Psi$ in $\varphi$,
\[
 |\partial(T^{2L}_{j,l}-T^L_{j,l})|\le P\,\tau_l\Big(\frac2L+\frac1{\bk{l-j}}\Big)\qquad(l\in W_L),
\]
the additional term $l=j$ being bounded by $P\tau_j\le P/L$. As in the proof of Theorem~\ref{IVA:th:coord}(i), $\sum_{|l|\le L}\tau_l\le6(1+\log2L)$ and $\sum_{|l|\le L}\tau_l\bk{l-j}^{-1}\le P/L$. The indices $L<|l|\le2L$ contribute $\sum_{|l|>L}P\bk{l-j}^{-2}\le P/L$. Hence $|\partial(\Lambda^{2L}_j-\Lambda^L_j)|\le P/L$.\hfill$\square$

\emph{Proof of Corollary~\ref{IVO:cor:TN}.} On the open set $O$ of Theorem~\ref{IVN:th:der}, the data of a potential of $\cT_N$ form a datum with common parameters of constant $M$, for every window. By Theorem~\ref{IVO:th:fen}, the sequence $\Lambda^{2^kL_0}_j$ converges in $C^n(O)$, with $|\partial^\gamma(\Lambda^L_j-\lim)|\le P/L$. Its pointwise limit is $\Lambda_j$ by Theorem~\ref{IVO:th:freq}(ii).\hfill$\square$

\medskip\noindent We have derived the rotation law for the full vector field at a smooth potential. Even for a trigonometric polynomial, projecting the cubic term back onto the active modes changes the vector field. The next step is to quantify the effect of this projection in the limit.

\endgroup

\begingroup
\providecommand{\C}{}\renewcommand{\C}{\mathbb C}
\providecommand{\R}{}\renewcommand{\R}{\mathbb R}
\providecommand{\Z}{}\renewcommand{\Z}{\mathbb Z}
\providecommand{\E}{}\renewcommand{\E}{\mathbb E}
\providecommand{\ii}{}\renewcommand{\ii}{\mathrm i}
\providecommand{\bk}{}\renewcommand{\bk}[1]{\langle#1\rangle}
\providecommand{\bbk}{}\renewcommand{\bbk}[1]{\langle\!\langle#1\rangle\!\rangle}
\providecommand{\cT}{}\renewcommand{\cT}{\mathcal T}
\providecommand{\cA}{}\renewcommand{\cA}{\mathcal A}
\providecommand{\cD}{}\renewcommand{\cD}{\mathcal D}
\providecommand{\fW}{}\renewcommand{\fW}{\mathfrak W}
\providecommand{\sJ}{}\renewcommand{\sJ}{\mathsf J}
\providecommand{\sC}{}\renewcommand{\sC}{\mathsf C}
\providecommand{\sO}{}\renewcommand{\sO}{\mathsf O}
\providecommand{\hN}{}\renewcommand{\hN}{\hat N}
\providecommand{\hP}{}\renewcommand{\hP}{\hat P}
\providecommand{\bfb}{}\renewcommand{\bfb}{\bar f}
\providecommand{\ka}{}\renewcommand{\ka}{\varkappa}
\ivlevels
\debutpartie{IV-P}{The frequency correction and condition (R4)}{1}
\noindent We can now differentiate the same coordinate in two ways. The smooth rotation law gives its derivative on a filtered potential, while the criterion of Part~\partref{III-B} prescribes a symmetric average. Gaussian integration by parts puts both expressions in terms of the ordered kernels of Part~\partref{IV-M}. Their difference acts by a scalar on each charge sector. We first compute this scalar, leaving convergence of the frequencies to Part~\partref{IV-Q}.

\medskip\noindent\textbf{Organization.} Section~1 states three results: the identity for a fixed filter (Theorem~\ref{IVP:th:id}), its limit as the filter is removed (Theorem~\ref{IVP:th:lim}), and the criterion (R4) for $Z_j$ (Theorem~\ref{IVP:th:R4}). They are proved in \S\ref{IVP:sec:id}, \S\ref{IVP:sec:lim} and \S\ref{IVP:sec:R4}, respectively. Section~\ref{IVP:sec:contacts} relates the contact averages of Part~\partref{III-B}, which are indexed by lists, to the ordered kernels of Part~\partref{IV-M}, which are indexed by positions. The shift of the frequency first appears in Theorem~\ref{IVP:th:lim}(iii).

\section{Comparison of the two contact prescriptions}
\subsection{Lists, functionals, operators}
A \emph{list} $\zeta=(K;L)$ of bidegree $(n_+,n_-)$ has holomorphic letters $\zeta_1,\dots,\zeta_{n_+}$ and antiholomorphic letters $\zeta^-_1,\dots,\zeta^-_{n_-}$, all in $\Z$. We write $|\zeta|=n_++n_-$ for its degree, $l(\zeta)=n_+-n_-$ for its charge, $\Omega(\zeta)=\sum_i\zeta_i^2-\sum_k(\zeta^-_k)^2$ for its modulation, $K^{(i)}$ for the list $K$ with its $i$-th letter removed, and likewise $K^{(i,i')}$, $L^{(k)}$, $L^{(k,k')}$. The functions of lists considered are symmetric in the letters of each type. We write $T(a,K;b,L)$ for the value of $T$ on the list obtained by adding the holomorphic letter $a$ and the antiholomorphic letter $b$.

A \emph{smooth functional} is a complex-valued function $\Phi$ on the space of trigonometric polynomials, of class $C^\infty$ on each $\cT_N$. We write $v=\sum_kv_ke_k$, and $\cD_\zeta\Phi$ for the derivative of $\Phi$ with respect to the coefficients $v_k$, $k\in K$, and $\overline{v_l}$, $l\in L$. It is the component $D^n_\sigma\Phi[v](e_{k_1},\dots;e_{l_1},\dots)$ of Part \partref{IV-G}, with $\sigma=(+^{n_+},-^{n_-})$. For $v\in\cT_N$ the vector field of Part \partref{IV-O} is
\[
 X(v)=\ii\Big(-\frac{v''}{4\pi^2}+q\big(|v|^2-2\|v\|_{L^2}^2\big)v\Big),\qquad d\Phi[X](v)=d\Phi(v)[X(v)] ,
\]
and $v\mapsto d\Phi[X](v)$ is again a smooth functional.

A \emph{weight} $w=(w_k)_{k\in\Z}$ is here a finitely supported sequence with values in $[0,1]$, and $u_w=\sum_kw_kg_ke_k$ is the filtered noise. We say that $\Phi$ is \emph{of order $n$ for $w$} if $\cD_\zeta\Phi(u_w)\in L^p(\mu)$ for every list of degree $|\zeta|\le n$, with some $p>1$. We then set
\[
 T^w_\Phi(\zeta)=\E\,\cD_\zeta\Phi(u_w)\qquad(|\zeta|\le n).
\]

\subsection{The identity for a fixed filter}
In the Gaussian integration by parts below, each contracted letter contributes a covariance factor $w_b^2$ at some frequency $b$. There are at most three such factors because the vector field is cubic. We group the terms according to this number, retaining the signs of the holomorphic and antiholomorphic contributions separately.

For a function of lists $T$ and a list $\zeta=(K;L)$, of charge $l$, we set $s_{ik}=\zeta_i-\zeta^-_k$ and
\begin{align*}
 (\cA^0T)(\zeta)={}&\sum_{i\ne i'}\sum_kT\big(\zeta_i+\zeta_{i'}-\zeta^-_k,K^{(i,i')};L^{(k)}\big)-\sum_{k\ne k'}\sum_iT\big(K^{(i)};\zeta^-_k+\zeta^-_{k'}-\zeta_i,L^{(k,k')}\big)\\
 &-2l\sum_{(i,k):\,\zeta_i=\zeta^-_k}T\big(K^{(i)};L^{(k)}\big),\\
 (\cA^1_wT)(\zeta)={}&\sum_{i\ne i'}\sum_bw_b^2\,T\big(b,\zeta_i+\zeta_{i'}-b,K^{(i,i')};L\big)-\sum_{k\ne k'}\sum_bw_b^2\,T\big(K;b,\zeta^-_k+\zeta^-_{k'}-b,L^{(k,k')}\big)\\
 &+2\sum_{i,k}\sum_cw_c^2\Big[T\big(c+s_{ik},K^{(i)};c,L^{(k)}\big)-T\big(c,K^{(i)};c-s_{ik},L^{(k)}\big)\Big]\\
 &-2l\Big(\sum_iw_{\zeta_i}^2+\sum_kw_{\zeta^-_k}^2\Big)T(\zeta),\displaybreak[1]\\
 (\cA^2_wT)(\zeta)={}&\sum_i\sum_{b,c}w_b^2w_c^2\Big[2\,T\big(b,\zeta_i+c-b,K^{(i)};c,L\big)-T\big(b,c,K^{(i)};b+c-\zeta_i,L\big)\Big]\\
 &-\sum_k\sum_{b,c}w_b^2w_c^2\Big[2\,T\big(c,K;b,\zeta^-_k+c-b,L^{(k)}\big)-T\big(b+c-\zeta^-_k,K;b,c,L^{(k)}\big)\Big]\\
 &-2l\sum_jw_j^4\,T(j,K;j,L),\\
 (\cA^3_wT)(\zeta)={}&\sum_{a,b,c}w_a^2w_b^2w_c^2\Big[T\big(b,a+c-b,K;a,c,L\big)-T\big(a,c,K;b,a+c-b,L\big)\Big].
\end{align*}
The sums over $i,i'$ and over $k,k'$ run over the positions of the letters of $\zeta$. The sums over $a,b,c,j$ run over $\Z$ and are finite, the weight being finitely supported. The superscript of $\cA$ is the number of factors $w^2$, that is, of contracted letters.
\begin{theoreme}[identity for a fixed filter]\label{IVP:th:id}
Let $w$ be a weight, $\zeta$ a list, and $\Phi$ a smooth functional of order $|\zeta|+4$ for $w$. Then $d\Phi[X]$ is of order $|\zeta|$ for $w$, and, with $T=T^w_\Phi$,
\[
 \E\,\cD_\zeta\big(d\Phi[X]\big)(u_w)=\ii\,\Omega(\zeta)\,T(\zeta)+\ii q\,\big(\cA^0T+\cA^1_wT+\cA^2_wT+\cA^3_wT\big)(\zeta).
\]
\end{theoreme}
This is Gaussian integration by parts in finite dimension. The divergent constants $\sum_aw_a^2$ produced by the cube and by the mass cancel exactly. In each term, the letter coming from the derivative of $\Phi$ along the vector field carries no weight, because its position is the one where the vector field is evaluated.

\subsection{Limits for the coordinate $Z_j$}
We fix $j$, and take as filters $w_m=(h(k/m))_{k\in\Z}$, $m\ge1$, where $h$ is the cutoff of Part \partref{III-B}. The weight $w_m$ equals $1$ on $[-m,m]$ and belongs to the class $\fW$ of Part \partref{IV-J}. We write $Z^{w}_j=Z_j(u_w)$. By Theorem~\ref{IVN:th:limite}, it is also the limit of the $Z^{L_k}_j[u_w]$, hence the variable $Z^w_j$ of Part \partref{IV-M}. We write $y=(y_{n_+,n_-})$ for the coefficients of the white-noise coordinate $Z_j$, $\ka_X$, $\varphi_X$ for its limit contacts (Part \partref{IV-L}), and $g_{n_+,n_-}$ for the function defined pointwise in hypothesis (R4) of Part \partref{III-B}:
\begin{align*}
 g_{n_+,n_-}={}&\ii\,\Omega\,y
 +\ii q\,N_{n_+-1,n_--1}\operatorname{Sym}\big[(n_+-1)\,\hat\tau_Ay^\flat-(n_--1)\,\hat\tau_By^\flat\big]\\
 &+\ii q\,\operatorname{Sym}\big[n_+(n_+-1)\,\mathrm{re}_A\ka_A-n_-(n_--1)\,\mathrm{re}_B\ka_B\big]-2\ii q\,(n_+^2-n_-^2)\,y\\
 &+\ii q\,N_{n_+,n_-}\operatorname{Sym}\big[n_+\varphi_A-n_-\varphi_B\big].
\end{align*}
Finally let $T^m=T^{w_m}_{Z_j}$ and $T^\infty(\zeta)=\bk{w_{[\zeta]},Z_j}=\sqrt{n_+!\,n_-!}\;y_{n_+,n_-}(\zeta)$.

We can now compare the two prescriptions coefficient by coefficient. The number of contractions determines which ordered limits from Part~\partref{IV-M} enter the comparison.\par\nopagebreak[3]
\begin{theoreme}[limit of the filter]\label{IVP:th:lim}
Let $z$ be a list of bidegree $(n_+,n_-)$, of charge $l$. As $m\to\infty$:
\begin{resultitems}
\item[\textup{(i)}] we have $T^m(z)\to T^\infty(z)$; moreover $T^m(z)=0$ and $T^\infty(z)=0$ if $l\ne1$;
\item[\textup{(ii)}] we also have $(\cA^3_{w_m}T^m)(z)\to0$;
\item[\textup{(iii)}] finally, $\displaystyle\ii\,\Omega(z)\,T^m(z)+\ii q\sum_{r=0}^3\big(\cA^r_{w_m}T^m\big)(z)\ \longrightarrow\ \sqrt{n_+!\,n_-!}\;g_{n_+,n_-}(z)-\ii\,\frac{qb^2}3\,l\;T^\infty(z)$.
\end{resultitems}
\end{theoreme}
The term $-\ii\frac{qb^2}3\,l\,T^\infty$ is the discrepancy between two contact prescriptions for a group of three letters. In the identity for a fixed filter, one letter occupies the exact position of the vector field, whereas in the criterion the three letters are smoothed. The discrepancy is given by Corollary~\ref{IVM:cor:Z}(iii). The four-letter term $\cA^3$, which the criterion does not contain, vanishes by the same corollary.

\subsection{The criterion (R4)}
We write $\Lambda_j(v)$ for the frequency of Part \partref{IV-O} (Definition~\ref{IVO:def:freq}), a function of the gaps of $v$.

\phantomsection\label{idx:Fhyp}\textbf{Hypothesis (F).} The sequence $\Lambda_j(u_{w_m})$ converges in $L^8(\mu)$. We write $\Lambda^\infty_j$ for its limit.

There is one final step from the coefficient identity to a rotation law. Since the coordinate has charge one, the discrepancy acts on all its nonzero coefficients by the same scalar. We can thus absorb it into a single shift of the frequency.\par\nopagebreak[3]
\begin{theoreme}[criterion (R4) for $Z_j$]\label{IVP:th:R4}
Under hypothesis \textup{(F)}, set
\[
 \Lambda_j=\Lambda^\infty_j+\frac{2\pi^2q^2}3 .
\]
Then $\sum_{n_\pm}\|g_{n_+,n_-}\|^2<\infty$ and $\sum\iota(g_{n_+,n_-})=\ii\,\Lambda_jZ_j$: the variable $Z_j$ satisfies hypothesis \textup{(R4)} of Part \partref{III-B}, with $G=\ii\Lambda_jZ_j$. Consequently $\ii\Lambda_jZ_j$ is an asymptotic derivative of $Z_j$.
\end{theoreme}
The last assertion follows from Theorem~\ref{IIIB:th:critere}, hypotheses (R1) to (R3) being Theorem~\ref{IVL:th:Z}. We have $qb^2/3=2\pi^2q^2/3$ since $b^2=2\pi^2q$. The additive constant of the frequency is the product of $q/3$ and the bracket $[B,[B,C]]=-2b^2B$ of the matrices of the Lax system.

\section{Proof of the identity for a fixed filter}\label{IVP:sec:id}
\subsection{Computation rules}

At a fixed filter the random potential depends on finitely many Gaussian variables. Integration by parts converts each Wick coefficient into an expectation of derivatives, making the positions at which the cubic vector field acts explicit.\par\nopagebreak[3]
\begin{lemme}[integration by parts]\label{IVP:lem:ipp}
Let $F$ be a function of class $C^1$ of finitely many variables $g_k$, such that $F$ and its first partial derivatives lie in $L^p(\mu)$, $p>1$. Then $\E[g_aF]=\E[\partial_{\bar g_a}F]$ and $\E[\overline{g_a}F]=\E[\partial_{g_a}F]$. If $F$ is of class $C^n$ with derivatives of order at most $n$ in $L^p(\mu)$, then $\bk{w_{[\zeta]},F}=\E\big[\prod_i\partial_{g_{\zeta_i}}\prod_k\partial_{\overline{g_{\zeta^-_k}}}F\big]$ for every list of degree $n$.
\end{lemme}
\begin{proof}
For compactly supported $F$, this is the formula of Part \partref{IV-G} (Lemma~\ref{IVG:lem:ipp}). Let $\chi$ be smooth and compactly supported, equal to $1$ near $0$, and $F_R=\chi(g/R)F$. Then $g_aF_R\to g_aF$ in $L^1$, since $g_a\in L^{p'}$, and $\partial_{\bar g_a}F_R=\chi(g/R)\partial_{\bar g_a}F+R^{-1}(\partial_{\bar g_a}\chi)(g/R)F\to\partial_{\bar g_a}F$ in $L^1$. The second assertion follows by removing the letters one at a time, through $w_{[k,\zeta']}=g_kw_{[\zeta']}-\partial_{\bar g_k}w_{[\zeta']}$ (Lemma~\ref{IIIA:lem:wick}) and its conjugate, as in Lemma~\ref{IVI:lem:ipp}.
\end{proof}
On functions of lists, we define four families of operators, for $a\in\Z$:
\begin{align*}
 (f_aT)(\zeta)&=\sum_{i:\,\zeta_i=a}T\big(K^{(i)};L\big),&(\bfb_aT)(\zeta)&=\sum_{k:\,\zeta^-_k=a}T\big(K;L^{(k)}\big),\\
 (P_aT)(\zeta)&=T(a,K;L),&(N_aT)(\zeta)&=T(K;a,L).
\end{align*}
Thus $f_a$, $\bfb_a$ remove a letter equal to $a$, in all possible ways, and $P_a$, $N_a$ add one. We set $\hP_a=w_a^2P_a$ and $\hN_a=w_a^2N_a$. These operators commute pairwise, except
\begin{equation}\label{IVP:eq:comm}
 P_af_b=f_bP_a+\delta_{ab},\qquad N_a\bfb_b=\bfb_bN_a+\delta_{ab} :
\end{equation}
indeed $(P_af_bT)(\zeta)=(f_bT)(a,K;L)$, and the removed letter may be the added letter $a$.
\begin{lemme}[rules]\label{IVP:lem:regles}
Let $\Psi$ be a smooth functional of order $n+1$ for $w$, and $a\in\Z$. The functionals $v_a\Psi$, $\overline{v_a}\Psi$, $\cD_{(a;)}\Psi$ and $\cD_{(;a)}\Psi$ are of order $n$ for $w$, and on lists of degree at most $n$,
\[
 T^w_{v_a\Psi}=(f_a+\hN_a)\,T^w_\Psi,\qquad T^w_{\overline{v_a}\Psi}=(\bfb_a+\hP_a)\,T^w_\Psi,\qquad T^w_{\cD_{(a;)}\Psi}=P_a\,T^w_\Psi,\qquad T^w_{\cD_{(;a)}\Psi}=N_a\,T^w_\Psi .
\]
\end{lemme}
\begin{proof}
The last two are the definition. By the Leibniz formula, $\cD_\zeta(v_a\Psi)=v_a\,\cD_\zeta\Psi+\sum_{i:\zeta_i=a}\cD_{(K^{(i)};L)}\Psi$, since the derivative of $v_a$ with respect to $v_k$ is $\delta_{ak}$, and with respect to $\overline{v_k}$ is zero. At $u_w$, $v_a=w_ag_a$ and $\partial_{\bar g_a}[G(u_w)]=w_a(\cD_{(;a)}G)(u_w)$ for every smooth functional $G$. Lemma~\ref{IVP:lem:ipp}, applied to $F=(\cD_\zeta\Psi)(u_w)$, gives $\E[v_a\cD_\zeta\Psi(u_w)]=w_a^2\,\E[\cD_{(K;a,L)}\Psi(u_w)]$. If $w_a=0$, both sides vanish. This is the first rule, and the second is its conjugate. The integrability comes from the fact that the $v_a$ have all their moments.
\end{proof}
\subsection{Proof of Theorem \ref{IVP:th:id}}
Let $X_k$ be the coefficient of $e_k$ in $X(v)$. Then
\[
 d\Phi[X]=\sum_k\big(X_k\,\cD_{(k;)}\Phi+\overline{X_k}\,\cD_{(;k)}\Phi\big),\qquad X_k=\ii k^2v_k+\ii q\Big(\sum_{a+c-b=k}v_av_c\overline{v_b}-2\sum_jv_j\overline{v_j}\,v_k\Big).
\]
At $u_w$ only the $v_a$ in the support of $w$ are nonzero, and the sums are finite. By Lemma~\ref{IVP:lem:regles}, applied at most four times, $d\Phi[X]$ is of order $|\zeta|$ and, with $T=T^w_\Phi$, $\ \E\,\cD_\zeta(d\Phi[X])(u_w)=(\mathfrak XT)(\zeta)$, where
\begin{align*}
 \mathfrak X={}&\ii\sum_kk^2\big[(f_k+\hN_k)P_k-(\bfb_k+\hP_k)N_k\big]\\
 &+\ii q\sum_{a,b,c}\big[(f_a+\hN_a)(f_c+\hN_c)(\bfb_b+\hP_b)P_{a+c-b}-(\bfb_a+\hP_a)(\bfb_c+\hP_c)(f_b+\hN_b)N_{a+c-b}\big]\\
 &-2\ii q\sum_j(f_j+\hN_j)(\bfb_j+\hP_j)\ \mathfrak Q,\qquad\mathfrak Q=\sum_k\big[(f_k+\hN_k)P_k-(\bfb_k+\hP_k)N_k\big].
\end{align*}
\emph{Free part and charge.} We have $(f_kP_kT)(\zeta)=\#\{i:\zeta_i=k\}\,T(\zeta)$ and $\hN_kP_k=\hP_kN_k$. Hence the first line is multiplication by $\ii\Omega(\zeta)$, and $\mathfrak QT=l\,T$. The four terms of the product $(f_j+\hN_j)(\bfb_j+\hP_j)$ preserve the charge. The third line therefore equals $-2\ii q\,l(\zeta)\sum_j(f_j+\hN_j)(\bfb_j+\hP_j)T$.

\emph{Ordering.} We place the removals to the left of the additions, by \eqref{IVP:eq:comm}. In the first product, only $\hN_a$ and $\hN_c$ fail to commute with $\bfb_b$. This gives
\begin{align*}
 (f_a+\hN_a)(f_c+\hN_c)\,\bfb_b={}&f_af_c\bfb_b+f_a\bfb_b\hN_c+f_c\bfb_b\hN_a+\bfb_b\hN_a\hN_c\\
 &+w_c^2\delta_{bc}\,(f_a+\hN_a)+w_a^2\delta_{ab}\,(f_c+\hN_c).
\end{align*}
Multiplied by $P_{a+c-b}$ and summed, the terms of the second line give $2\varsigma\sum_a(f_a+\hN_a)P_a$, with $\varsigma=\sum_aw_a^2$. The second product likewise gives $2\varsigma\sum_a(\bfb_a+\hP_a)N_a$, and the difference is $2\varsigma\,\mathfrak Q=2\varsigma\,l$. In the mass term, $\hN_j\bfb_j=\bfb_j\hN_j+w_j^2$ gives $-2l\,\varsigma$. These constants cancel. There remains, all products being ordered,
\begin{align*}
 \mathfrak X-\ii\Omega={}&\ii q\sum_{a,b,c}\Big[\big(f_af_c\bfb_b+2f_a\bfb_b\hN_c+\bfb_b\hN_a\hN_c+f_af_c\hP_b+2f_a\hN_c\hP_b+\hN_a\hN_c\hP_b\big)P_{a+c-b}\\
 &\qquad-\big(\bfb_a\bfb_cf_b+2\bfb_af_b\hP_c+f_b\hP_a\hP_c+\bfb_a\bfb_c\hN_b+2\bfb_a\hP_c\hN_b+\hP_a\hP_c\hN_b\big)N_{a+c-b}\Big]\\
 &-2\ii q\,l\sum_j\big(f_j\bfb_j+f_j\hP_j+\bfb_j\hN_j+\hN_j\hP_j\big),
\end{align*}
where we have used the symmetry in $(a,c)$. We group by the number of weighted factors and evaluate at $\zeta$. An ordered product first removes letters of $\zeta$, then adds some. For instance $\sum_{a,b,c}(f_af_c\bfb_bP_{a+c-b}T)(\zeta)=\sum_{i\ne i'}\sum_kT(\zeta_i+\zeta_{i'}-\zeta^-_k,K^{(i,i')};L^{(k)})$, and $\sum_j(f_j\hP_jT)(\zeta)=\sum_iw_{\zeta_i}^2T(\zeta)$. The terms without weight give $\cA^0$, those with one, two and three weights give $\cA^1_w$, $\cA^2_w$ and $\cA^3_w$.\hfill$\square$

\section{Contacts: from lists to positions}\label{IVP:sec:contacts}
\subsection{Coefficients of a contact average}
We use the notation of Part \partref{IV-M}: kernels $J_\sigma$ on $[0,1]^n_*$, extended by periodicity; group $G$ of positions, with complement $F$; measure $\nu=\bigotimes_{a\in G}\nu_a$, where each $\nu_a$ is $\eta_R(v)\,dv$, $\eta^{(2)}_R(v)\,dv$ or the Dirac mass, the latter for at most one index; $C^\nu J(x;x_F)=\int J((x+v_a)_{a\in G};x_F)\,d\nu(v)$. We write $\hat\nu_a(p)$ for the Fourier coefficient of $\nu_a$, which is $h(p/R)$, $h(p/R)^2$ or $1$. For a function $C$ of $(x;x_F)$, with signs $\sigma_F$ at the positions of $F$, we set
\[
 \hat C(s;P_F)=\int C(x;x_F)\,e_s(x)\prod_{\nu\in F}e^{\sigma_\nu}_{p_\nu}(x_\nu)\,dx\,dx_F,\qquad\bbk C(s;P_F)=\E\,\hat C(s;P_F),
\]
with $e^+_p=e_p$, $e^-_p=\overline{e_p}$ as in Part \partref{IV-G}.
\begin{lemme}\label{IVP:lem:dico}
Let $J\in L^2([0,1]^n)$. For all $s\in\Z$ and $P_F$,
\[
 \widehat{C^\nu J}(s;P_F)=\sum_{P_G:\ \sum_{a\in G}\sigma_ap_a=s}\ \prod_{a\in G}\hat\nu_a(p_a)\ \hat J_\sigma(P_G,P_F),
\]
and the sum is finite.
\end{lemme}
\begin{proof}
The densities $\eta_R$, $\eta^{(2)}_R$ are real, even trigonometric polynomials. Hence $\eta(v)=\sum_p\hat\nu_a(p)\,e^{\sigma_a}_p(v)$, a finite sum. We have $e^{\sigma_a}_p(v)=e^{\sigma_a}_p(x+v)\,\overline{e^{\sigma_a}_p(x)}$. By the change of variables $y_a=x+v_a$, the factors with density contribute $\prod\hat\nu_a(p_a)\,e^{\sigma_a}_{p_a}(y_a)$, multiplied by $\overline{e_{s'}(x)}$, where $s'$ is the sum of the $\sigma_ap_a$ over these factors. If there is no Dirac mass, the integral in $x$ of $e_s\overline{e_{s'}}$ imposes $s'=s$. If there is one, at the position $a_0$, then $y_{a_0}=x$ and $e_s(x)\overline{e_{s'}(x)}=e^{\sigma_{a_0}}_{p}(x)$ with $\sigma_{a_0}p=s-s'$. In both cases we obtain the stated Fourier coefficients of $J$.
\end{proof}
\subsection{The objects of Part \partref{IV-M}}
Choose $n_0$ four units larger than the degree of the list under consideration. For $w\in\fW$ or $w\equiv1$, Corollary~\ref{IVM:cor:Z} gives the limits $\sJ^{Z,w}_\sigma$ of $J^{Z,L_k,w}_\sigma$ in $L^2$ over the noise and the spatial variables, as well as the limits $\sC^\nu_\sigma[w]$ of the contact averages. For white noise we abbreviate $\sJ^{Z,1}_\sigma$ to $\sJ^Z_\sigma$. The same corollary gives a limit $\sO_\sigma$ for each group and each pure measure. By symmetry this limit depends only on the signs in the group, the remaining signs $\sigma_F$ and the position of the Dirac mass, if present. We write
\[
 \sO^{\gamma}_\circ,\qquad\sO^{\gamma}_+,\qquad\sO^{\gamma}_-
\]
for the limits for a group of signs $\gamma\in\{{+}{+},{-}{-},{+}{-},{+}{+}{-},{-}{-}{+},{+}{+}{-}{-}\}$, without Dirac mass, with the Dirac mass on a position of sign $+$, or on a position of sign $-$. The signs $\sigma_F$ are understood, the positions of sign $+$ being placed before the others.
\begin{lemme}\label{IVP:lem:obj}
Let $w\in\fW$, or $w\equiv1$.
\begin{resultitems}
\item[\textup{(a)}] For $w\in\fW$ and $|\zeta|\le n_0$: almost surely $\cD_\zeta Z_j(u_w)=\widehat{\sJ^{Z,w}_\sigma}(\zeta)$, where $\sigma=(+^{n_+},-^{n_-})$; this variable lies in $L^2(\mu)$. Hence $Z_j$ is of order $n_0$ for $w$, and $T^w_{Z_j}(\zeta)=\E\,\widehat{\sJ^{Z,w}_\sigma}(\zeta)$. We write $T^w$ for this last quantity, for $w\in\fW$ as for $w\equiv1$; then $T^1=T^\infty$.
\item[\textup{(b)}] For every measure $\nu$ as above, the letters being arranged by type,
\[
 \bbk{\sC^\nu_\sigma[w]}(s;P_F)=\sum_{P_G:\ \sum_{a\in G}\sigma_ap_a=s}\ \prod_{a\in G}\hat\nu_a(p_a)\ T^w(P_G,P_F).
\]
\item[\textup{(c)}] Let $\nu_m$ be a pure measure of scale $m$ and of fixed type, with limit $\sO$. Then $T^{w_m}(\zeta)\to T^\infty(\zeta)$ and $\bbk{\sC^{\nu_m}_\sigma[w_m]}(s;P_F)\to\bbk\sO(s;P_F)$. Moreover, for every pure measure $\nu_R$ of this type and of scale $R$, formed with white noise, $\bbk{\sC^{\nu_R}_\sigma[1]}(s;P_F)\to\bbk\sO(s;P_F)$ as $R\to\infty$.
\end{resultitems}
\end{lemme}
\begin{proof}
(a) By Theorem~\ref{IVM:th:fen}(i), $Z^{L_k}_j$ is a functional smooth at $u_w$, with kernels $J^{Z,L_k,w}_\sigma$, so that $\cD_\zeta Z^{L_k}_j(u_w)=\hat J^{Z,L_k,w}_\sigma(\zeta)$. As $k\to\infty$, the left-hand side tends to $\cD_\zeta Z_j(u_w)$ for every realization, by Theorem~\ref{IVN:th:der} applied on a space $\cT_N$ containing $u_w$ and the $e_p$ involved. The right-hand side tends to $\widehat{\sJ^{Z,w}_\sigma}(\zeta)$ in $L^2(\mu)$, since a Fourier coefficient is bounded by the $L^2$ norm in the positions. For white noise, $T^1(\zeta)=\bk{w_{[\zeta]},Z_j}$ by Corollary~\ref{IVM:cor:Z}(i).

(b) Lemma~\ref{IVP:lem:dico} applies to $J^{Z,L_k,w}_\sigma$ for each realization. We take expectations and let $k$ tend to infinity. Both sides converge, the sum being finite.

(c) The first two limits come from Corollary~\ref{IVM:cor:Z}(ii), since $|\bbk C(s;P_F)|\le\|C\|_{L^2}$. That corollary holds for all sequences $m_r,R_r\to\infty$. For every $\epsilon>0$ there is therefore $A$ such that, for $m,R\ge A$,
\[ \big|\bbk{\sC^{\nu_R}_\sigma[w_m]}(s;P_F)-\bbk\sO(s;P_F)\big|\le\epsilon . \]
For fixed $R$, by (b), $\bbk{\sC^{\nu_R}_\sigma[w_m]}(s;P_F)$ is a finite combination of values of $T^{w_m}$, with coefficients independent of $m$. It tends to $\bbk{\sC^{\nu_R}_\sigma[1]}(s;P_F)$ as $m\to\infty$. This gives the last assertion.
\end{proof}
\subsection{The contacts of the criterion}
By Corollary~\ref{IVM:cor:Z}(iii), for a group of two positions, $\sO^\gamma_\circ=\sO^\gamma_+=\sO^\gamma_-$. We write $\sO^\gamma$ for this limit. For a list $\zeta=(K;L)$ we set
\begin{align*}
 \ka^{+}(s;K'';L)&=\bbk{\sO^{{+}{+}}}(s;K'',L),&\ka^{-}(s;K;L'')&=\bbk{\sO^{{-}{-}}}(-s;K,L''),\\
 \tau^{+}(p;K';L')&=\bbk{\sO^{{+}{+}{-}}_\circ}(p;K',L'),&\tau^{-}(p;K';L')&=\bbk{\sO^{{-}{-}{+}}_\circ}(-p;K',L'),\\
 \varpi_0(K;L)&=\bbk{\sO^{{+}{-}}}(0;K,L).
\end{align*}
\begin{lemme}\label{IVP:lem:R4}
Let $z=(K;L)$ be of bidegree $(n_+,n_-)$ and charge $l$. Then
\begin{align*}
 \sqrt{n_+!\,n_-!}\;g_{n_+,n_-}(z)={}&\ii\,\Omega(z)\,T^\infty(z)+\ii q\,(\cA^0T^\infty)(z)\\
 &+\ii q\Big[\sum_{i\ne i'}\ka^+\big(z_i+z_{i'};K^{(i,i')};L\big)-\sum_{k\ne k'}\ka^-\big(z^-_k+z^-_{k'};K;L^{(k,k')}\big)\Big]\\
 &-2\ii q\,l\,(n_++n_-)\,T^\infty(z)\\
 &+\ii q\Big[\sum_i\tau^+\big(z_i;K^{(i)};L\big)-\sum_k\tau^-\big(z^-_k;K;L^{(k)}\big)-2l\,\varpi_0(K;L)\Big].
\end{align*}
\end{lemme}
\begin{proof}
We multiply each term of $g_{n_+,n_-}(z)$ by $\sqrt{n_+!\,n_-!}$, and use $T^\infty=\sqrt{A!\,B!}\,y_{A,B}$ in each bidegree.

\emph{Splitting.} Since $N_{n_+-1,n_--1}=\sqrt{n_+n_-}$, the factor in front of $\hat\tau_AT^\infty$ is $n_+n_-(n_+-1)$, and $\operatorname{Sym}$ is the average over the $n_+(n_+-1)n_-$ ordered choices of two holomorphic letters and one antiholomorphic letter. The term of type $A$ therefore equals $\ii q\sum_{i\ne i'}\sum_k\varepsilon(z_i,z^-_k,z_{i'})\,T^\infty(z_i+z_{i'}-z^-_k,K^{(i,i')};L^{(k)})$. Let $Q=\sum_{(i,k):z_i=z^-_k}T^\infty(K^{(i)};L^{(k)})$. If $z^-_k=z_i$, the merged list is $(K^{(i)};L^{(k)})$, and there are $n_+-1$ choices of $i'$. The same holds if $z^-_k=z_{i'}$. The triples where $z^-_k=z_i=z_{i'}$ are counted in both cases. The sum without the factor $\varepsilon$ therefore exceeds the sum with this factor by $2(n_+-1)Q$. Indeed, the triples where $z^-_k$ equals exactly one of the two letters count there for $1$ instead of $0$, and those where it equals both count for $1$ instead of $-1$. The same holds for type $B$, with $2(n_--1)Q$. Since $2(n_+-1)-2(n_--1)=2l$, the splitting of (R4) is $\ii q\,(\cA^0T^\infty)(z)$.

\emph{Two-letter contacts.} We have $\sqrt{n_+!\,n_-!}\,\ka^R_A[y](s,K'';L)=\sum_{p+b=s}h(\frac pR)h(\frac bR)\,T^\infty(p,b,K'';L)$. By Lemma~\ref{IVP:lem:obj}(b) this is $\bbk{\sC^{\nu_R}_\sigma[1]}(s;K'',L)$ for the group ${+}{+}$ and $\nu_R=\eta_R\otimes\eta_R$. By Lemma~\ref{IVP:lem:obj}(c) its limit is $\ka^+(s;K'';L)$. Hence $\sqrt{n_+!\,n_-!}\,\ka_A=\ka^+$. Since $\operatorname{Sym}[n_+(n_+-1)\mathrm{re}_A\ka_A](z)=\sum_{i\ne i'}\ka_A(z_i+z_{i'},K^{(i,i')};L)$, we get the first sum. The same argument applies to type $B$, where $\sum_a\sigma_ap_a=-s$. The term $-2\ii q(n_+^2-n_-^2)y$ gives $-2l(n_++n_-)T^\infty$.

\emph{Fusion.} We have $N_{n_+,n_-}/\sqrt{(n_++1)!\,(n_-+1)!}=1/\sqrt{n_+!\,n_-!}$. The term of type $A$ is therefore $\ii q\sum_i\lim_R\varphi^R_A[T^\infty](z_i,K^{(i)};L)$, and $\varphi^R_A=\Phi^R-2\Psi^R$ by Remark~\ref{IIIB:rem:contact}, with
\begin{align*}
 \Phi^R[T^\infty](p,K';L')&=\sum_{a+a'-b=p}h(\tfrac aR)\,h(\tfrac{a'}R)\,h(\tfrac bR)\ T^\infty(a,a',K';b,L'),\\
 \Psi^R[T^\infty](p,K';L')&=h(\tfrac pR)\sum_ah(\tfrac aR)^2\ T^\infty(a,p,K';a,L').
\end{align*}
The complete contact $\Phi^R[T^\infty](p,K';L')$ is $\bbk{\sC^{\nu_R}_\sigma[1]}(p;K',L')$ for the group ${+}{+}{-}$ and $\nu_R=\eta_R^{\otimes3}$. Its limit is $\tau^+(p;K';L')$. The trace $\Psi^R[T^\infty](p,K';L')$ is $h(\frac pR)$ times $\bbk{\sC^{\nu_R}_\sigma[1]}(0;(p,K'),L')$ for the group ${+}{-}$ and $\nu_R=\eta_R\otimes\eta_R$. Its limit is $\varpi_0((p,K');L')$. For $p=z_i$ and $K'=K^{(i)}$, this is $\varpi_0(K;L)$. The sum over $i$ gives $\sum_i\tau^+(z_i;K^{(i)};L)-2n_+\varpi_0(K;L)$. Type $B$ likewise gives $\sum_k\tau^-(z^-_k;K;L^{(k)})-2n_-\varpi_0(K;L)$.
\end{proof}

\section{Removing the filter in the generator identity}\label{IVP:sec:lim}
We prove Theorem~\ref{IVP:th:lim} by examining the four terms in the finite sum over contractions. The number of contracted letters determines how many spatial positions meet. We keep track of the position held fixed in each average, since this is the only information lost in the symmetric prescription.
Let $z=(K;L)$, $n_0=|z|+4$, $w=w_m$ with $m$ at least the largest modulus of the letters of $z$, and $T^m=T^{w_m}$.

\emph{(i) Restriction to charge one.} The coefficient convergence follows from Lemma~\ref{IVP:lem:obj}(c). For a trigonometric polynomial, Theorem~\ref{IVO:th:rot}(ii) gives $\sum_k(v_k\cD_{(k;)}-\overline{v_k}\cD_{(;k)})Z_j=Z_j$. Applying $\E\,\cD_\zeta$ to this identity and using Lemma~\ref{IVP:lem:regles} yields $\mathfrak QT^m=T^m$. But the charge operator acts diagonally, with $\mathfrak QT^m=l\,T^m$. Thus $T^m(\zeta)=0$ whenever $l(\zeta)\ne1$. This restriction persists in the limit.

\emph{No contractions.} For $\cA^0$ we need only the values of $T^m$ on a finite set of lists independent of $m$. Coefficientwise convergence therefore gives $(\cA^0T^m)(z)\to(\cA^0T^\infty)(z)$.

\emph{One contraction.} In $\cA^1$ there are two types of contact. For equal signs, Lemma~\ref{IVP:lem:obj}(b) identifies $\sum_bw_b^2T^m(b,s-b,K^{(i,i')};L)$ with $\bbk{\sC^\nu_\sigma[w_m]}(s;K^{(i,i')},L)$ for the group ${+}{+}$ and the pure measure $\nu=\eta^{(2)}_m\otimes\delta_0$. Its limit is $\ka^+(s;K^{(i,i')};L)$. The group ${-}{-}$ is treated in the same way.

For opposite signs the two sums $\sum_cw_c^2T^m(c+s,K^{(i)};c,L^{(k)})$ and $\sum_cw_c^2T^m(c,K^{(i)};c-s,L^{(k)})$ are Fourier coefficients at $s$ of averages over the group ${+}{-}$. The first fixes the position of sign $+$, the second the position of sign $-$. The limits $\bbk{\sO^{{+}{-}}_+}$ and $\bbk{\sO^{{+}{-}}_-}$ are evaluated at the same point and agree by the two-position identity. Thus the mixed difference vanishes in the limit. Finally, $w_{z_i}=w_{z^-_k}=1$, so the last term is exactly $-2l(n_++n_-)T^m(z)$.

\emph{Two contractions.} This is where the two prescriptions differ. In the first sum of $\cA^2$, the expression $\sum_{b,c}w_b^2w_c^2T^m(b,z_i+c-b,K^{(i)};c,L)$ is the coefficient at $s=z_i$ of the contact average for ${+}{+}{-}$ with a position of sign $+$ held fixed. The expression $\sum_{b,c}w_b^2w_c^2T^m(b,c,K^{(i)};b+c-z_i,L)$ fixes the unique position of sign $-$ instead. Lemma~\ref{IVP:lem:obj}(c) identifies the limits, and Corollary~\ref{IVM:cor:Z}(iii) gives their combination,
\[
 2\,\bbk{\sO^{{+}{+}{-}}_+}-\bbk{\sO^{{+}{+}{-}}_-}=\bbk{\sO^{{+}{+}{-}}_\circ}-\frac{b^2}3\,\bbk{\sJ^Z_{(+,\sigma_F)}}\qquad\text{at }(z_i;K^{(i)},L),
\]
where $\bbk{\sJ^Z_{(+,\sigma_F)}}(z_i;K^{(i)},L)=T^\infty(z)$. The correction is the same at every holomorphic position. Summing over these positions gives the limit $\sum_i\tau^+(z_i;K^{(i)};L)-\frac{b^2}3n_+T^\infty(z)$. For the second sum the group is ${-}{-}{+}$ and the Fourier index is $s=-z^-_k$. Its limit is $\sum_k\tau^-(z^-_k;K;L^{(k)})-\frac{b^2}3n_-T^\infty(z)$. The two sums enter with opposite signs, so the correction counts the charge.

It remains to evaluate $\sum_jw_j^4T^m(j,K;j,L)$. This is the coefficient at $s=0$ of the contact average for ${+}{-}$ with $\nu=\eta^{(2)}_m\otimes\eta^{(2)}_m$ and hence tends to $\varpi_0(K;L)$. Collecting the three contributions gives
\[
 (\cA^2_{w_m}T^m)(z)\ \longrightarrow\ \sum_i\tau^+\big(z_i;K^{(i)};L\big)-\sum_k\tau^-\big(z^-_k;K;L^{(k)}\big)-2l\,\varpi_0(K;L)-\frac{b^2}3\,l\,T^\infty(z).
\]
\emph{Three contractions.} In $\cA^3$ both sums are coefficients at $s=0$ of averages over ${+}{+}{-}{-}$. One fixes a position of sign $+$, the other a position of sign $-$. The four-position identity of Corollary~\ref{IVM:cor:Z}(iii) gives equality of the two limits $\bbk{\sO^{{+}{+}{-}{-}}_+}$ and $\bbk{\sO^{{+}{+}{-}{-}}_-}$. This proves (ii).

\emph{(iii)} Adding the four limits and comparing with Lemma~\ref{IVP:lem:R4} leaves precisely the charge term from the three-position contact.\hfill$\square$

\section{The criterion (R4): proof of Theorem \ref{IVP:th:R4}}\label{IVP:sec:R4}
We evaluate a single Wick coefficient in two ways. Fix a list $z$ of bidegree $(n_+,n_-)$ and take $m$ at least as large as the largest absolute value of its entries. Then $w_m$ equals $1$ on every entry of $z$. Put $G^m=dZ_j[X](u_{w_m})$. By Lemma~\ref{IVP:lem:obj}(a), $Z_j$ is of order $|z|+4$ for $w_m$. The map $g\mapsto G^m$ is $C^\infty$ in finitely many variables. Each differentiation with respect to the $g_k$ acts on $dZ_j[X]$ through the corresponding $v_k$ and contributes a weight. All these weights equal one for our fixed list. Gaussian integration by parts and the finite-filter identity (Lemma~\ref{IVP:lem:ipp} and Theorem~\ref{IVP:th:id}) thus give
\[
 \bk{w_{[z]},G^m}=\E\,\cD_z\big(dZ_j[X]\big)(u_{w_m})=\ii\,\Omega(z)\,T^m(z)+\ii q\sum_{r=0}^3\big(\cA^r_{w_m}T^m\big)(z).
\]
Theorem~\ref{IVP:th:lim}(iii) gives the limit of the right-hand side as $\sqrt{n_+!\,n_-!}\,g_{n_+,n_-}(z)-\ii\frac{qb^2}3\,l(z)\,T^\infty(z)$.

For the left-hand side we use the smooth rotation law. Theorem~\ref{IVO:th:rot}(iv) gives $G^m=\ii\,\Lambda_j(u_{w_m})\,Z^{w_m}_j$. By (F) and Corollary~\ref{IVM:cor:Z}(ii), $\Lambda_j(u_{w_m})\to\Lambda^\infty_j$ in $L^8$ and $Z^{w_m}_j\to Z_j$ in every finite $L^p$. Hölder's inequality gives $G^m\to\ii\Lambda^\infty_jZ_j$ in $L^2$ and therefore $\bk{w_{[z]},G^m}\to\bk{w_{[z]},\ii\Lambda^\infty_jZ_j}$. Equating the two limits yields
\[
 \sqrt{n_+!\,n_-!}\;g_{n_+,n_-}(z)=\bk{w_{[z]},\ii\Lambda^\infty_jZ_j}+\ii\,\frac{qb^2}3\,l(z)\,\bk{w_{[z]},Z_j}.
\]
Theorem~\ref{IVP:th:lim}(i) gives $\bk{w_{[z]},Z_j}=0$ whenever $l(z)\ne1$. We may therefore replace $l(z)$ by $1$ in the correction term. Recalling that $qb^2/3=2\pi^2q^2/3$, we obtain
\[
 g_{n_+,n_-}(z)=\frac{\bk{w_{[z]},\ii\Lambda_jZ_j}}{\sqrt{n_+!\,n_-!}}\qquad\text{for every list }z .
\]
This identifies every $g_{n_+,n_-}$ as a coefficient of $\ii\Lambda_jZ_j$. The latter belongs to $L^2(\mu)$ by Hölder's inequality, since $\Lambda_j\in L^8$ and $Z_j\in L^4$. This proves (R4).\hfill$\square$

\endgroup

\begingroup
\providecommand{\C}{}\renewcommand{\C}{\mathbb C}
\providecommand{\R}{}\renewcommand{\R}{\mathbb R}
\providecommand{\Z}{}\renewcommand{\Z}{\mathbb Z}
\providecommand{\N}{}\renewcommand{\N}{\mathbb N}
\providecommand{\Q}{}\renewcommand{\Q}{\mathbb Q}
\providecommand{\E}{}\renewcommand{\E}{\mathbb E}
\providecommand{\PP}{}\renewcommand{\PP}{\mathbb P}
\providecommand{\ii}{}\renewcommand{\ii}{\mathrm i}
\providecommand{\bk}{}\renewcommand{\bk}[1]{\langle#1\rangle}
\providecommand{\cD}{}\renewcommand{\cD}{\mathcal D}
\providecommand{\cT}{}\renewcommand{\cT}{\mathcal T}
\providecommand{\cW}{}\renewcommand{\cW}{\mathcal W}
\providecommand{\fW}{}\renewcommand{\fW}{\mathfrak W}
\providecommand{\fM}{}\renewcommand{\fM}{\mathfrak M}
\providecommand{\sM}{}\renewcommand{\sM}{\mathsf M}
\providecommand{\sP}{}\renewcommand{\sP}{\mathsf P}
\providecommand{\vr}{}\renewcommand{\vr}{\varrho}
\providecommand{\fa}{}\renewcommand{\fa}{\mathfrak a}
\providecommand{\fb}{}\renewcommand{\fb}{\mathfrak b}
\providecommand{\ft}{}\renewcommand{\ft}{\mathfrak t}
\providecommand{\un}{}\renewcommand{\un}{\mathbf 1}
\ivlevels
\debutpartie{IV-Q}{Gap labels, limiting frequencies and hypotheses (S) and (T)}{1}
\noindent Knowing the discriminant locates the gaps, but a translation of the integer labels would change the formula for a given frequency. We recover the origin of the labeling by averaging the recentered gap locations. The ergodic theorem thus turns a geometrical indexing into a measurable function of the discriminant. Together with convergence of the window frequencies, this yields (S) and (T) in Theorem~\ref{IVQ:th:ST}.

\section{Frequencies and the labeling of the gaps}
We keep the notation of Parts \partref{IV-A}, \partref{IV-J}, \partref{IV-N} and \partref{IV-O}. The rank $j\in\Z$ is fixed, and we set $L_0=2+2|j|$ and $L_k=2^kL_0$. For $w\in\fW$ (even finitely supported weights of Part \partref{IV-J}), $u_w$ is a trigonometric polynomial, hence a regular potential, and we write $\Lambda_j(u_w)$ for its frequency (Definition~\ref{IVO:def:freq}). The spectral data of $u_w$ and of white noise are those of Part \partref{IV-E}. For $u_w$, they are also those of Part \partref{IV-N}. We fix the order $n_0=1$ in the majorants $\fM^w_i$ of Part \partref{IV-F}, and set, as in Part \partref{IV-J},
\[
 \omega(i)=b^2\big(1+V_h+\log(1+|i|)\big),\qquad\sM^w_L=2+\omega(L)+\max_{i\in W_L}\max\big(2\fM^w_i,\ e(A^w_i)^2\big),\qquad w\in\fW^* .
\]
For all $q<\infty$ and $\epsilon>0$, $\sup_{w\in\fW^*}\|\sM^w_L\|_{L^q}\le C(q,\epsilon,b,h)\,L^\epsilon$ (Theorem~\ref{IVM:th:fen}(iv)).

\subsection{Window frequencies as functions of the gaps}
Let $L\ge L_0$ and $N'=4L+1$. A point $z\in\R^{2N'}$ is written $z=(\tau_i,\vr_i)_{i\in W_{2L}}$. We associate with it $t_i=\pi i+\tau_i$, $r_i=\sqrt{\vr_i}$ if $\vr_i\ge0$, $a_i=t_i-r_i$ and $b_i=t_i+r_i$. Let $\cD^\Lambda_L$ be the set of $z$ such that $\vr_i\ge0$ for all $i$ and $a_{i+1}>b_i$ for $i,i+1\in W_{2L}$, and
\[
 M(z)=2+\max_{i\in W_{2L}}\max\Big(|\tau_i|,\ r_i,\ \frac1{a_{i+1}-b_i}\Big),
\]
the last term being omitted for $i=2L$. It is a relatively open subset of the closed set $\{\vr_i\ge0\ \forall i\}$, and the datum $(t_i,\vr_i)_{i\in W_{2L}}$ of a point $z\in\cD^\Lambda_L$ is $M(z)$-admissible in the sense of Part \partref{IV-A}. We write $\phi_L(z)$ and $\phi_{2L}(z)$ for the window frequencies $\Lambda^L_j$ and $\Lambda^{2L}_j$ of this datum (Definition~\ref{IVO:def:freq}), the first depending only on the indices $i\in W_L$. We extend them by $0$ outside $\cD^\Lambda_L$.
\begin{lemme}[window frequency]\label{IVQ:lem:phi}
The functions $\phi_L$ and $\phi_{2L}$ are continuous on $\cD^\Lambda_L$, and Borel on $\R^{2N'}$. There is a polynomial $P$ with nonnegative coefficients, independent of $L$, $j$ and $z$, such that for every $z\in\cD^\Lambda_L$
\[
 |\phi_L(z)-j^2|\le P\big(M(z),\log2L\big),\qquad|\phi_{2L}(z)-\phi_L(z)|\le\frac{P\big(M(z),\log2L\big)}L .
\]
\end{lemme}

\subsection{Frequencies of the filtered noise and of white noise}
For $w\in\fW^*$ and $L\ge L_0$, let $z^w_L$ be the point $(t^w_i-\pi i,\vr^w_i)_{i\in W_{2L}}$ formed by the data of ranks $|i|\le2L$, and $\Lambda^{L,w}_j=\phi_L(z^w_L)$. For white noise we omit the superscript $w$.
\begin{theoreme}[limit frequencies]\label{IVQ:th:F}\leavevmode\par\nobreak
\begin{resultitems}
\item[\textup{(i)}] For $w\in\fW$ and every realization, $z^w_L\in\cD^\Lambda_L$ with $M(z^w_L)\le\sM^w_{2L}$, and $\Lambda^{L_k,w}_j\to\Lambda_j(u_w)$ as $k\to\infty$. Almost surely, $z_L\in\cD^\Lambda_L$ with $M(z_L)\le\sM^1_{2L}$ for every $L$, and $\Lambda^{L_k}_j$ converges; we write $\Lambda^\infty_j$ for its limit, and set $\Lambda_j(u_1)=\Lambda^\infty_j$.
\item[\textup{(ii)}] For all $q<\infty$ and $\epsilon>0$ there is $C=C(q,\epsilon,j,b,h)$ such that, for every $w\in\fW^*$ and every $k\ge0$,
\[
 \big\|\Lambda_j(u_w)-\Lambda^{L_k,w}_j\big\|_{L^q}\le C\,L_k^{-1+\epsilon},\qquad\big\|\Lambda_j(u_w)\big\|_{L^q}\le C .
\]
\item[\textup{(iii)}] Let $w_r\in\fW$ be equal to $1$ on $[-m_r,m_r]$, with $m_r\to\infty$. Then $\Lambda_j(u_{w_r})\to\Lambda^\infty_j$ in $L^q$ for every $q<\infty$.
\end{resultitems}
\end{theoreme}

The convergence just proved supplies the frequency limit required in Part~\partref{IV-P}. We can therefore identify the angular velocity seen by the Galerkin flow.\par\nopagebreak[3]
\begin{corollaire}\label{IVQ:cor:F}
Hypothesis \textup{(F)} of Part \partref{IV-P} holds. The real function
\[
 \Lambda_j=\Lambda^\infty_j+\frac{2\pi^2q^2}3
\]
lies in $L^p(\mu)$ for every $p<\infty$, and $\ii\Lambda_jZ_j$ is an asymptotic derivative of $Z_j$.
\end{corollaire}
Indeed, (F) is the case $w_r=(h(k/r))_{k\in\Z}$ of (iii), with $q=8$. The last assertion is then Theorem~\ref{IVP:th:R4}. As for notation, $\Lambda_j(u_w)$, and $\Lambda^\infty_j=\Lambda_j(u_1)$ for white noise, are spectral frequencies, whereas $\Lambda_j$, without argument, is the frequency of the Galerkin flow. It differs from $\Lambda^\infty_j$ by the constant $2\pi^2q^2/3$, common to all $j$, which comes from the Galerkin truncation (Part \partref{IV-P}). Here $q$ is the coupling constant.

\subsection{Numbering of the gaps}
We write $X=(\Delta(\lambda))_{\lambda\in\Q}$ for the family of values of the discriminant of white noise at rational energies, a random variable with values in $\R^\Q$, equipped with the product $\sigma$-algebra.
\begin{theoreme}[numbering]\label{IVQ:th:num}
For every $i\in\Z$ there are Borel functions $F^t_i$ and $F^\vr_i$ on $\R^\Q$ such that, almost surely, $t_i=F^t_i(X)$ and $\vr_i=F^\vr_i(X)$. For every $j$, there is a Borel function $F^\Lambda_j$ such that $\Lambda^\infty_j=F^\Lambda_j(X)$ almost surely.
\end{theoreme}
The difficulty is the index. The values of $\Delta$ on $\R$ determine the gaps as sets, but the index of a gap is defined by the rotation (Part \partref{II-C}), which is not a function of $\Delta$. It is recovered by the ergodic theorem. The sequence $t_i-\pi i$ is stationary, and its Birkhoff average says by how much to shift an arbitrary numbering.
\begin{lemme}[functions of the discriminant]\label{IVQ:lem:loi}
Let $(\lambda_a)_{a\in\N}$ be a sequence of reals and $F$ a Borel function on $\R^\N$ such that $I=F\big((\Delta(\lambda_a))_a\big)$ lies in $L^2(\mu)$. Then $I$ is asymptotically invariant.
\end{lemme}

The numbering theorem makes this observation applicable to a gap with a prescribed index. The frequency is then obtained by passing to the limit in functions of finitely many labelled gaps.\par\nopagebreak[3]
\begin{corollaire}\label{IVQ:cor:inv}
For all $i,j\in\Z$, the variables $t_i$, $\vr_i$, $\Lambda^\infty_j$ and $\Lambda_j$ are asymptotically invariant.
\end{corollaire}

\subsection{Hypotheses (S) and (T)}

We have identified the derivative of each coordinate and proved that its frequency is asymptotically invariant. These are precisely the two ingredients needed for the rotation argument of Part~\partref{I}.\par\nopagebreak[3]
\begin{theoreme}\label{IVQ:th:ST}
Let $(I_a)_{a\in\N}$ be an enumeration of the family formed by the $\Delta(\lambda)$, $\lambda\in\Q$, the $t_i$ and the $\vr_i$, $i\in\Z$. Let $Z_j$ be the coordinate of white noise (Corollary~\ref{IVM:cor:Z}(i)) and $\Lambda_j$ the frequency of Corollary~\ref{IVQ:cor:F}, $j\in\Z$. This family satisfies hypotheses \textup{(S)} and \textup{(T)} of Part \partref{I}.
\end{theoreme}

\section{Window frequency: proof of Lemma \ref{IVQ:lem:phi}}
\emph{Bounds.} Let $z\in\cD^\Lambda_L$. The family constantly equal to the datum $(t_i,\vr_i)_{i\in W_{2L}}$ of $z$, on $O=\R$, is a datum with common parameters of constant $M(z)$. Indeed, it is $M(z)$-admissible and its derivatives vanish. Theorem~\ref{IVO:th:fen}, with $\gamma=0$, gives the two bounds, with the polynomial of that statement.

\emph{Continuity.} Let $z^0\in\cD^\Lambda_L$, $M_0=M(z^0)$, $r^0_i=\sqrt{\vr^0_i}$ and $\delta_0=1/(8M_0)$. For $s=(\sigma,\rho)\in\R^{N'}\times\R^{N'}$ with $\|s\|_\infty<\delta_0$, set
\[
 t_i(s)=t^0_i+\sigma_i,\qquad\vr_i(s)=(r^0_i+\rho_i)^2\qquad(i\in W_{2L}).
\]
Then $r_i(s)=|r^0_i+\rho_i|\le M_0+\delta_0$, $|t_i(s)-\pi i|\le M_0+\delta_0$, and $a_{i+1}(s)-b_i(s)\ge a^0_{i+1}-b^0_i-4\delta_0\ge1/(2M_0)$. The first derivatives of $t_i$ are $0$ or $1$, and those of $\vr_i$ have modulus at most $2(M_0+\delta_0)$. The second derivatives of $\vr_i$ are $0$ or $2$, and the following ones vanish. On the ball $\{\|s\|_\infty<\delta_0\}$, $s\mapsto\theta(s)$ is therefore a datum with common parameters of constant $3M_0$, for every order $n$. The derivatives are one-sided where some $\vr_i(s)$ vanishes, and no lower bound on the $r_i$ is required (Theorem~\ref{IVA:th:der}). By Theorem~\ref{IVO:th:fen} with $n=1$, $s\mapsto\Lambda^L_j(\theta(s))$ and $s\mapsto\Lambda^{2L}_j(\theta(s))$ are of class $C^1$, with first derivatives bounded by $P(3M_0,\log2L)$. They are therefore Lipschitz on the ball. Now let $z\in\cD^\Lambda_L$ be close to $z^0$, and $s(z)$ defined by $\sigma_i=\tau_i-\tau^0_i$, $\rho_i=\sqrt{\vr_i}-r^0_i$. The map $z\mapsto s(z)$ is continuous on $\cD^\Lambda_L$, since the square root is continuous on $[0,\infty)$, and $s(z^0)=0$. For $z$ close enough, $\|s(z)\|_\infty<\delta_0$ and $\theta(s(z))$ is the datum of $z$. Hence $\phi_L(z)=\Lambda^L_j(\theta(s(z)))\to\phi_L(z^0)$ as $z\to z^0$ in $\cD^\Lambda_L$, and likewise for $\phi_{2L}$.

\emph{Measurability.} The set $\cD^\Lambda_L$ is the intersection of a closed set and an open set, hence Borel, and a function continuous on a Borel set, extended by $0$, is Borel.\hfill$\square$

The square root serves to make the set of parameters open. At $\vr_i=0$, the parametrization $\vr_i=(r^0_i+\rho_i)^2$ remains admissible for $\rho_i$ of both signs.

\section{Limit frequencies: proof of Theorem \ref{IVQ:th:F}}
\emph{(i) Domain.} Let $w\in\fW$ and fix a realization. As in the ``domain'' step of the proof of Theorem~\ref{IVM:th:fen}, the gaps of $u_w$ are arranged in order, the band to the right of the gap of rank $i$ has width at least $(e(A^w_i)^2)^{-1}$ (Corollary~\ref{IVE:cor:donnees}(b)), the data read from the origin $o_i$ are bounded by $\fM^w_i$, and $|o_i-\pi i|\le\omega(i)$ (Lemma~\ref{IVM:lem:orig}). Hence $|t^w_i-\pi i|\le\fM^w_i+\omega(i)$, $r^w_i\le1+\vr^w_i\le2\fM^w_i$ (since $\fM^w_i\ge1$), and $z^w_L\in\cD^\Lambda_L$ with $M(z^w_L)\le\sM^w_{2L}$. For white noise, $o_i=\pi i$ and the same facts hold almost surely (Part \partref{IV-J}, \S\ref{IVJ:sec:observables}, ``domain'' step; Theorem~\ref{IVG:th:lim}). Thus, almost surely, for every $L$, $z_L\in\cD^\Lambda_L$ and $M(z_L)\le\sM^1_{2L}$.

\emph{(i) Convergence.} For $w\in\fW$, $u_w$ is regular and $L_k\ge\max(1,|j|)$: by Theorem~\ref{IVO:th:freq}(ii), $|\Lambda^{L_k,w}_j-\Lambda_j(u_w)|\le\sP/L_k^2$, where $\sP$ depends on the realization but not on $k$. For white noise, set $\delta_k=\Lambda^{L_{k+1}}_j-\Lambda^{L_k}_j=\phi_{2L_k}(z_{L_k})-\phi_{L_k}(z_{L_k})$, since $\phi_{L_{k+1}}(z_{L_{k+1}})$ depends only on the indices of $W_{L_{k+1}}=W_{2L_k}$. By Lemma~\ref{IVQ:lem:phi} and the domain,
\[
 |\delta_k|\le\frac{P\big(\sM^1_{2L_k},\log2L_k\big)}{L_k}.
\]
The polynomial $P$ has fixed degree. By Minkowski's inequality and the moment bound on $\sM^w_L$ applied with $\epsilon/\deg P$, $\|P(\sM^w_{2L},\log2L)\|_{L^q}\le C(q,\epsilon,b,h)\,L^\epsilon$ for every $w\in\fW^*$. Hence $\|\delta_k\|_{L^1}\le C\,L_k^{-1+\epsilon}$, and $\E\sum_k|\delta_k|<\infty$. The series $\sum_k\delta_k$ therefore converges absolutely almost surely, and $\Lambda^{L_k}_j$ converges almost surely.

\emph{(ii)} Let $w\in\fW^*$ and $\delta^w_k=\Lambda^{L_{k+1},w}_j-\Lambda^{L_k,w}_j$. The same computation gives $\|\delta^w_k\|_{L^q}\le C(q,\epsilon)\,L_k^{-1+\epsilon}$, uniformly in $w$. By (i), $\Lambda_j(u_w)-\Lambda^{L_k,w}_j=\sum_{k'\ge k}\delta^w_{k'}$ almost surely, and by Fatou's lemma
\[
 \big\|\Lambda_j(u_w)-\Lambda^{L_k,w}_j\big\|_{L^q}\le\sum_{k'\ge k}C\,L_{k'}^{-1+\epsilon}\le\frac{C}{1-2^{-1+\epsilon}}\,L_k^{-1+\epsilon}
\]
for $\epsilon<1$. Finally, $|\Lambda^{L_0,w}_j|\le j^2+P(\sM^w_{2L_0},\log2L_0)$ by Lemma~\ref{IVQ:lem:phi}, which gives the second bound.

\emph{(iii)} Fix $k$ and $L=L_k$. By Theorem~\ref{IVE:th:conv}, applied to the weights $w_r\in\cW_{V_h}$, and since $c(w_r)=0$ for an even weight, $\lambda^{w_r,\pm}_i\to\lambda^\pm_i$ in every $L^q$, for each $i\in W_{2L}$. Hence $t^{w_r}_i\to t_i$ in every $L^q$. Moreover, $\vr^{w_r}_i-\vr_i=\frac14(\ell_r-\ell)(\ell_r+\ell)$ with $\ell_r=\lambda^{w_r,+}_i-\lambda^{w_r,-}_i$, $\ell=\lambda^+_i-\lambda^-_i$, bounded in every $L^q$ uniformly in $r$ (Corollary~\ref{IVE:cor:donnees}(c), and $|o_i-\pi i|\le\omega(i)$). Hence $\vr^{w_r}_i\to\vr_i$ in every $L^q$. Thus $z^{w_r}_L\to z_L$ in probability. The points $z^{w_r}_L$ lie in $\cD^\Lambda_L$ for every realization, $z_L$ almost surely, and $\phi_L$ is continuous on $\cD^\Lambda_L$. From every subsequence one can extract a subsequence along which $z^{w_r}_L\to z_L$ almost surely, and therefore $\phi_L(z^{w_r}_L)\to\phi_L(z_L)$ almost surely. Thus $\Lambda^{L,w_r}_j\to\Lambda^L_j$ in probability. By Lemma~\ref{IVQ:lem:phi}, $|\Lambda^{L,w_r}_j|\le j^2+P(\sM^{w_r}_{2L},\log2L)$, bounded in $L^{2q}$ uniformly in $r$. The convergence therefore holds in $L^q$. With (ii),
\[
 \limsup_{r\to\infty}\big\|\Lambda_j(u_{w_r})-\Lambda^\infty_j\big\|_{L^q}\le2C\,L_k^{-1+\epsilon}+\limsup_{r\to\infty}\big\|\Lambda^{L_k,w_r}_j-\Lambda^{L_k}_j\big\|_{L^q}=2C\,L_k^{-1+\epsilon},
\]
and we let $k$ tend to infinity.\hfill$\square$

\emph{Proof of Corollary~\ref{IVQ:cor:F}.} The weights $w_m=(h(k/m))_k$ lie in $\fW$ and equal $1$ on $[-m,m]$. Assertion (iii) with $q=8$ is hypothesis (F). The $\Lambda^L_j$ are real, hence so are $\Lambda^\infty_j$ and $\Lambda_j$, and $\Lambda_j\in L^p$ for every $p<\infty$ by (ii). Theorem~\ref{IVP:th:R4} gives the last assertion.\hfill$\square$

\section{Numbering of the gaps: proof of Theorem \ref{IVQ:th:num}}
\subsection{Measurable reading of the components}
\begin{definition}\label{IVQ:def:lac}
A continuous function $f:\R\to\R$ is \emph{gapped} if there are reals $a_k\le b_k$, $k\in\Z$, with $b_k<a_{k+1}$ for every $k$, $a_k\to\pm\infty$ as $k\to\pm\infty$, and $\{\lambda\in\R:|f(\lambda)|\ge2\}=\bigcup_k[a_k,b_k]$.
\end{definition}
The segments $G_k=[a_k,b_k]$ are then the connected components of $\{|f|\ge2\}$, separated by the nonempty open \emph{bands} $]b_k,a_{k+1}[$, on which $|f|<2$. Two families that work differ by a translation of the indices. For real $r$, we set $\kappa(r)=\min\{k:b_k\ge r\}$. The differences $\kappa(r')-\kappa(r)$ do not depend on the numbering.

For $x=(x_q)_{q\in\Q}\in\R^\Q$ and $r\in\Q$, we set, with $\inf\emptyset=+\infty$ and $\sup\emptyset=-\infty$,
\begin{align*}
 \zeta_r(x)&=\inf\Big\{c\in\Q\cap[r,\infty):\ \sup_{q\in\Q\cap[r,c]}|x_q|\ge2\Big\},\\
 \alpha_r(x)&=\sup\big\{q\in\Q:\ q<\zeta_r(x),\ |x_q|<2\big\},\qquad\beta_r(x)=\inf\big\{q\in\Q:\ q>\zeta_r(x),\ |x_q|<2\big\},
\end{align*}
and, for rationals $r<r'$, $N_{r,r'}(x)\in\N\cup\{\infty\}$, the number of distinct values of the family $(\beta_q(x))_{q\in\Q\cap[r,r']}$.
\begin{lemme}[reading]\label{IVQ:lem:lect}
The functions $\zeta_r$, $\alpha_r$, $\beta_r$ and $N_{r,r'}$ are Borel on $\R^\Q$. If $x=(f(q))_{q\in\Q}$ with $f$ gapped, then, for rationals $r<r'$,
\[
 [\alpha_r(x),\beta_r(x)]=G_{\kappa(r)},\qquad N_{r,r'}(x)=\kappa(r')-\kappa(r)+1 .
\]
\end{lemme}
\begin{proof}
\emph{Measurability.} Each of the first three functions is an infimum or a supremum of a countable family of Borel functions. For instance, $\zeta_r=\inf_{c}\big(c\,\un_{A_c}+\infty\,\un_{A_c^c}\big)$, where $A_c=\{\sup_{q\in\Q\cap[r,c]}|x_q|\ge2\}$ is Borel. For $\beta_r$, the set $\{q>\zeta_r(x),\ |x_q|<2\}$ is Borel in $x$ for each $q$, since $\zeta_r$ is. Finally $N_{r,r'}$ is the supremum, over the finite subsets $\Phi$ of $\Q\cap[r,r']$, of the number of distinct values of $(\beta_q)_{q\in\Phi}$, which is Borel.

\emph{Values.} Let $f$ be gapped, $k=\kappa(r)$, and $z=\max(r,a_k)$, the smallest point of $\{|f|\ge2\}\cap[r,\infty)$. It lies in $G_k$. For rational $c\ge r$, $\sup_{q\in\Q\cap[r,c]}|f(q)|=\max_{[r,c]}|f|$ by continuity, and this maximum is at least $2$ if and only if $c\ge z$. Hence $\zeta_r(x)=z$. The points of $[a_k,z[$ lie in $G_k$, and the band $]b_{k-1},a_k[$ is a nonempty open set where $|f|<2$, adherent to $a_k$. Hence $\alpha_r(x)=a_k$. Likewise, the points of $]z,b_k]$ lie in $G_k$ and the band $]b_k,a_{k+1}[$ is adherent to $b_k$, so that $\beta_r(x)=b_k$. This proves the first equality, and shows that $\beta_q(x)=b_{\kappa(q)}$ for every rational $q$.

\emph{Counting.} The function $\kappa$ is nondecreasing. As $q$ runs over $\Q\cap[r,r']$, $\kappa(q)$ takes values between $\kappa(r)$ and $\kappa(r')$, and these two values. It takes all of them. To see this, let $\kappa(r)<k<\kappa(r')$. Then $b_{k-1}\ge b_{\kappa(r)}\ge r$, and $b_{k-1}<r'$ since $k-1<\kappa(r')$. The band $]b_{k-1},a_k[$ therefore meets $]b_{k-1},r'[$ in a nonempty open interval of $[r,r']$, which contains a rational $q$, and $\kappa(q)=k$. Since $k\mapsto b_k$ is injective, the number of distinct values of the $\beta_q=b_{\kappa(q)}$ is $\kappa(r')-\kappa(r)+1$.
\end{proof}
We fix an enumeration $(q_\ell)_{\ell\ge1}$ of $\Q$. For $x\in\R^\Q$ and $r\in\Q$, let $K_r(x)=N_{0,r}(x)-1$ if $r>0$, $K_0=0$, and $K_r(x)=1-N_{r,0}(x)$ if $r<0$. For $n\in\Z$, let $\ell_n(x)$ be the smallest $\ell$ such that $K_{q_\ell}(x)=n$, and
\[
 \fa_n(x)=\alpha_{q_{\ell_n(x)}}(x),\qquad\fb_n(x)=\beta_{q_{\ell_n(x)}}(x),\qquad c_n(x)=\tfrac12\big(\fa_n(x)+\fb_n(x)\big),
\]
these quantities being $0$ if $\ell_n$ does not exist or if the bounds are infinite. They are Borel.
\begin{lemme}\label{IVQ:lem:rel}
If $x=(f(q))_q$ with $f$ gapped, then $[\fa_n(x),\fb_n(x)]=G_{\kappa(0)+n}$ for every $n\in\Z$.
\end{lemme}
\begin{proof}
By Lemma~\ref{IVQ:lem:lect}, $K_r(x)=\kappa(r)-\kappa(0)$ for every rational $r$. It suffices to see that, for every $n$, there is a rational $q$ with $\kappa(q)=\kappa(0)+n$. Then $\ell_n$ exists, and $[\fa_n,\fb_n]=G_{\kappa(q_{\ell_n})}=G_{\kappa(0)+n}$. For $n=0$, $q=0$ works. Let $k=\kappa(0)+n$ with $n\ne0$. Every rational $q$ in the band $]b_{k-1},a_k[$ satisfies $\kappa(q)=k$, and this band is a nonempty open set.
\end{proof}

\subsection{The absolute index}
\begin{lemme}[ergodicity]\label{IVQ:lem:erg}
The shift $\theta_1$, $(\theta_1g)_k=g_{k-1}$, preserves $\mu$ and is ergodic: every Borel set $A$ such that $\theta_1^{-1}A=A$ has measure $0$ or $1$.
\end{lemme}
\begin{proof}
The law $\mu$ is a product of identical laws, hence invariant. Let $A$ be invariant and $\epsilon>0$. There is a Borel set $B$ depending only on the coordinates $g_k$, $|k|\le K$, with $\mu(A\triangle B)\le\epsilon$. For $n>2K$, $\theta_n^{-1}B$ depends only on the coordinates $|k-n|\le K$, hence is independent of $B$, and $\mu(B\cap\theta_n^{-1}B)=\mu(B)^2$. Since $\theta_n^{-1}A=A$ and $\theta_n$ preserves $\mu$, $\mu(A)=\mu(A\cap\theta_n^{-1}A)$, which differs from $\mu(B\cap\theta_n^{-1}B)$ by at most $2\epsilon$. Hence $|\mu(A)-\mu(A)^2|\le4\epsilon$, for every $\epsilon$.
\end{proof}
First fix the event on which we compare the two constructions of the discriminant. We impose Theorems~\ref{IIC:th:complexe}(ii), \ref{IIC:th:rotation} and~\ref{IIC:th:lacunes} for the continuous version of the transfer. We also require $\operatorname{tr}F(1,\lambda)$ to agree at every rational $\lambda$ with the discriminant $\Delta(\lambda)$ of Part~\partref{II-A}. These are versions of the same random variable for each $\lambda$, and $\Q$ is countable. The resulting event has probability one.

On this event $\lambda\mapsto\Delta(\lambda)$ is continuous and real on $\R$, since $F(x,\lambda)=\sigma_1\overline{F(x,\lambda)}\sigma_1$ for real $\lambda$. We check that it is gapped with endpoints $a_k=\lambda^-_k$ and $b_k=\lambda^+_k$. Theorem~\ref{IIC:th:lacunes}(ii) gives $\{|\Delta|\ge2\}=\bigcup_kG_k$. By Theorem~\ref{IIC:th:lacunes}(i) the intervals $G_k$ are disjoint and ordered, so $\lambda^+_k<\lambda^-_{k+1}$. Moreover $\lambda^\pm_k\to\pm\infty$ as $k\to\pm\infty$ because $D^\pm$ are decreasing bijections of $\R$ onto $\R$ by Theorem~\ref{IIC:th:rotation}(iv). The random integer $k_0=\kappa(0)=\min\{k:\lambda^+_k\ge0\}$ measures the offset between the two numberings.
\begin{lemme}[index by the average]\label{IVQ:lem:moy}
Let $\ft=\E\,t_0$. Almost surely,
\[
 \lim_{n_*\to\infty}\frac1{n_*}\sum_{n=1}^{n_*}\big(c_n(X)-\pi n\big)=\pi k_0+\ft .
\]
\end{lemme}
\begin{proof}
Put $Y_i=t_i-\pi i$. By Theorem~\ref{IIC:th:lacunes}(iv) we have $Y_i=Y_0\circ\theta_i=Y_0\circ\theta_1^i$ almost surely, and Theorem~\ref{IIC:th:lois}(iii) gives $Y_0\in L^1$. Birkhoff's ergodic theorem and Lemma~\ref{IVQ:lem:erg} yield $S_{n_*}=\frac1{n_*}\sum_{i=1}^{n_*}Y_i\to\ft$ almost surely. Taking the difference of two successive partial sums also gives $Y_{n_*}/n_*=S_{n_*}-\frac{n_*-1}{n_*}S_{n_*-1}\to0$.

The offset is random, so we need this convergence on a common event for all integer shifts. For fixed $p\in\Z$ the difference $\frac1{n_*}\sum_{n=1}^{n_*}Y_{p+n}-S_{n_*}$ contains at most $2|p|$ boundary terms $\pm Y_i/n_*$, with $i\in\{-|p|+1,\dots,|p|\}\cup\{n_*-|p|+1,\dots,n_*+|p|\}$. Each tends to $0$ almost surely by the preceding observation. Intersecting the resulting events over the integers gives $\frac1{n_*}\sum_{n=1}^{n_*}Y_{p+n}\to\ft$ simultaneously for all $p\in\Z$.

On $\{k_0=p\}$, Lemma~\ref{IVQ:lem:rel} gives $c_n(X)=t_{p+n}$, so $c_n(X)-\pi n=Y_{p+n}+\pi p$. We can now use the convergence for this particular shift. The average tends to $\ft+\pi p$.
\end{proof}
\begin{proof}[Proof of Theorem~\ref{IVQ:th:num}]
We turn the limiting average into a Borel rule for labeling the gaps. Define $\ell(x)=\limsup_{n_*}\frac1{n_*}\sum_{n=1}^{n_*}(c_n(x)-\pi n)$, a Borel function with values in $[-\infty,\infty]$. When $\ell(x)$ is finite, let $F^k(x)$ be the nearest integer to $(\ell(x)-\ft)/\pi$, choosing the smaller integer in a tie. Otherwise we assign the value $0$. Lemma~\ref{IVQ:lem:moy} gives $k_0=F^k(X)$ almost surely. By Lemma~\ref{IVQ:lem:rel} we have $G_i=[\fa_{i-k_0}(X),\fb_{i-k_0}(X)]$. It follows that the functions
\[
 F^t_i(x)=\sum_{p\in\Z}\un_{\{F^k(x)=p\}}\,c_{i-p}(x),\qquad F^\vr_i(x)=\sum_{p\in\Z}\un_{\{F^k(x)=p\}}\,\tfrac14\big(\fb_{i-p}(x)-\fa_{i-p}(x)\big)^2
\]
recover the centers and squared half-widths. Both are Borel since precisely one indicator in each sum equals one.

The same construction recovers the limiting frequency. By Theorem~\ref{IVQ:th:F}(i), $\Lambda^\infty_j=\lim_k\phi_{L_k}\big((t_i-\pi i,\vr_i)_{i\in W_{2L_k}}\big)$ almost surely. Each $\phi_{L_k}$ is Borel by Lemma~\ref{IVQ:lem:phi}. We can therefore take $F^\Lambda_j(x)=\limsup_k\phi_{L_k}\big((F^t_i(x)-\pi i,F^\vr_i(x))_{i\in W_{2L_k}}\big)$, assigning the value $0$ wherever the limsup is infinite.
\end{proof}
The value of $\ft$ plays no role. All that matters is that it is a deterministic constant. Only the invariance of $\mu$ under the shifts and the equivariance of the gaps (Theorem~\ref{IIC:th:lacunes}(iv)) have been used. We have used neither the parity of the rank, readable from the sign of $\Delta$ on a gap, nor a symmetry of the law.

\section{Asymptotic invariance and assembly}
\begin{proof}[Proof of Lemma~\ref{IVQ:lem:loi}]
Let $X'=(\Delta(\lambda_a))_a$, with law $\nu$ on $\R^\N$, and $\Phi_m(t)$ the Galerkin flow of Part \partref{I}. Since $\Phi_m(t)$ preserves $\mu$ (Lemma~\ref{I:lem:flot}), $X'\circ\Phi_m(t)$ has law $\nu$, and $U_m(t)I=I\circ\Phi_m(t)=F(X'\circ\Phi_m(t))$, with $X'\circ\Phi_m(t)=(U_m(t)\Delta(\lambda_a))_a$. Let $\epsilon>0$. As in the proof of Lemma~\ref{I:lem:approx} (martingale convergence, then density in $L^2$ of a law on a Euclidean space), there are $a_\epsilon$ and a bounded Lipschitz function $F_\epsilon$ of the coordinates $a\le a_\epsilon$, with constant $C_\epsilon$ for the norm $\sum_{a\le a_\epsilon}|x_a|$, such that $\|F-F_\epsilon\|_{L^2(\nu)}\le\epsilon$. Then, for $|t|\le T$,
\[
 \|U_m(t)I-I\|_2\le2\epsilon+\big\|F_\epsilon(X'\circ\Phi_m(t))-F_\epsilon(X')\big\|_2\le2\epsilon+C_\epsilon\sum_{a\le a_\epsilon}\big\|U_m(t)\Delta(\lambda_a)-\Delta(\lambda_a)\big\|_2 ,
\]
and the sum tends to zero uniformly in $|t|\le T$ by Theorem~\ref{IIIC:th:inv}.
\end{proof}
\begin{proof}[Proof of Corollary~\ref{IVQ:cor:inv}]
We enumerate $\Q$ and apply Lemma~\ref{IVQ:lem:loi} to the functions $F^t_i$, $F^\vr_i$, $F^\Lambda_j$ of Theorem~\ref{IVQ:th:num}. The corresponding variables lie in $L^2$. Indeed, $|t_i-\pi i|$ and $\vr_i^{1/2}$ are bounded by $\max_\pm|\lambda^\pm_i-\pi i|$, which has all its moments (Theorem~\ref{IIC:th:lois}(iii)), and $\Lambda^\infty_j\in L^2$ by Theorem~\ref{IVQ:th:F}(ii). Finally $\Lambda_j$ differs from $\Lambda^\infty_j$ by a constant, and $U_m(t)$ fixes the constants.
\end{proof}

\begin{proof}[Proof of Theorem~\ref{IVQ:th:ST}]
\emph{(S).} The $I_a$ are real and measurable. The $\Delta(\lambda)$ lie in every $L^p$ (Corollary~\ref{IIA:cor:S}), and so do the $t_i$, $\vr_i$ (proof of Corollary~\ref{IVQ:cor:inv}). The coordinate $Z_j$ lies in every $L^p$ (Corollary~\ref{IVM:cor:Z}(i), for $w\equiv1$). The frequency $\Lambda_j$ is real and lies in every $L^q$ (Corollary~\ref{IVQ:cor:F}). All therefore lie in $L^8$.

\emph{(T).} The $\Delta(\lambda)$, $\lambda\in\Q$, are asymptotically invariant by Theorem~\ref{IIIC:th:inv}, and the $t_i$, $\vr_i$ and $\Lambda_j$ by Corollary~\ref{IVQ:cor:inv}. For each $j$, $\ii\Lambda_jZ_j$ is an asymptotic derivative of $Z_j$ by Corollary~\ref{IVQ:cor:F}.
\end{proof}
To identify the derivative of $Z_j$, we used the regularity estimates of Part~\partref{IV-L}, the comparison in Theorems~\ref{IVP:th:id} and~\ref{IVP:th:lim}, the smooth rotation law of Theorem~\ref{IVO:th:rot} and the frequency limit in Theorem~\ref{IVQ:th:F}. The dependence on the smooth spectral theory of~\cite{GK14} enters through the rotation law (Part~\partref{IV-O}, \S\ref{IVO:ss:gk}).

\medskip\noindent This establishes (S) and (T). To apply the comparison argument in Part~\partref{I} we must still know that the invariants and the rotating coordinates together determine every Fourier mode. This is the inverse problem addressed in Part~\partref{V}.

\endgroup

\hypersetup{bookmarksdepth=1}
\groupetoc{V}{Recovery of the noise from its spectral data: hypothesis (C)}
\begingroup
\debutpartie{V-A}{The two inverse problems}{1}
\noindent Suppose we are given the values of the discriminant at rational energies and the sequence of complex numbers $Z_j$. Can we read off the Fourier coefficient $g_k$? For the approximation argument of Part~\partref{I} it suffices to know that $g_k$ is a measurable function of these data, up to a null set. Theorem~\ref{VF:th:C} proves this by showing that on a common Borel set of full measure no two realizations have the same data.

\medskip\noindent\textbf{If the divisor were known.}
The rational values determine the entire discriminant. Part~\partref{IV-Q} also recovers the integer labels of the gaps. Within each gap, however, one still needs the position of the Dirichlet point and the choice of one of the two reciprocal multipliers there. Together these choices form the signed divisor. Part~\partref{V-B} shows that almost surely each Dirichlet point lies strictly inside its gap, where the two multipliers are distinct. Corollary~\ref{VC:cor:recup} then shows that the discriminant and the signed divisor determine the potential. For this step the complex coordinates play no role.

\medskip\noindent\textbf{What the coordinates tell us.}
We must now supply the missing divisor. The key distinction is between the information in the products $Z_j\overline{Z_{j+1}}$ and that in a single nonzero coordinate. By relation (H0) in Part~\partref{V-D} (Theorem~\ref{VD:th:H0}), the products determine periods only modulo $2\pi$. This is just enough to make the exponential in Part~\partref{V-E} single-valued. Its zeros and poles record the difference between two candidate divisors. The form of this function leaves only a possible rotation of the potential to consider.

\medskip\noindent\textbf{Fixing the rotation.}
It is here that the two inverse problems meet. Part~\partref{V-F} applies the recovery theorem of Part~\partref{V-C} to a rotated realization. The angle depends on the pair being compared, which explains the care taken in Part~\partref{V-C} to work on a rotation-invariant set. A version of $Z_0$ equivariant under all rotations then fixes the angle. Table~\ref{tab:inverse} lists the results used in this order of proof.
\begin{center}\small
\tableheading{inverse}{Steps in the reconstruction of white noise}
\begin{tabular}{@{}l>{\raggedright}p{78mm}>{\raggedright\arraybackslash}p{52mm}@{}}
\toprule
Part & Result & Cited tools\\
\midrule
\partref{V-B} & Laws at fixed energy; small ball for $c$; open gaps, interior $\mu_k$, simple endpoints & central limit theorem\\
\partref{V-C} & Equivariant version; canonical system; the noise is determined by $\Delta$ and the signed divisor & de Branges, in the form of Eckhardt--Kostenko--Teschl, Thm.~2.2; \emph{ibid.}, Cor.~3.2--3.3; Hadamard; Stieltjes\\
\partref{V-D} & Relation (H0) between phases and divisor & Brownian Dirichlet problem\\
\partref{V-E} & Function with prescribed divisor; Liouville principle: $f=e_0+2bn$ & Green (Ransford); Cartwright, Poisson, Phragmén--Lindelöf (Levin, Koosis)\\
\partref{V-F} & Rotation; injectivity; (C) & Lusin--Souslin\\
\bottomrule
\end{tabular}
\end{center}
\smallskip\noindent\textbf{Spectral results.} We use de Branges' inverse theorem~\cite{dB61} in the form of Eckhardt, Kostenko and Teschl~\cite[Theorem~2.2 and Corollaries~3.2 and~3.3]{EKT18}. See also Winkler~\cite{Win95} and, for the Hilbert space formulation, \cite[Theorems~35, 40 and~42]{dB68}. The passage to white noise uses Parts~\partref{IV-M}, \partref{IV-N}, \partref{IV-O} and \partref{IV-Q}. Lemma~\ref{VF:lem:equi}(i) relies on Theorem~\ref{IVO:th:rot}(ii), where \S\ref{IVO:ss:gk} details the use of \cite[Theorems~9.5 and~20.2]{GK14}.
\endgroup

\begingroup
\providecommand{\E}{}\renewcommand{\E}{\mathbb E}
\providecommand{\PP}{}\renewcommand{\PP}{\mathbb P}
\providecommand{\C}{}\renewcommand{\C}{\mathbb C}
\providecommand{\Z}{}\renewcommand{\Z}{\mathbb Z}
\providecommand{\R}{}\renewcommand{\R}{\mathbb R}
\providecommand{\ii}{}\renewcommand{\ii}{\mathrm i}
\providecommand{\un}{}\renewcommand{\un}{\mathbf 1}
\providecommand{\fJ}{}\renewcommand{\fJ}{\mathfrak J}
\providecommand{\cN}{}\renewcommand{\cN}{\mathcal N}
\providecommand{\HS}{}\renewcommand{\HS}{\mathrm{HS}}
\providecommand{\dist}{}\renewcommand{\dist}{\operatorname{dist}}
\renewcommand{\Im}{\operatorname{Im}}
\renewcommand{\Re}{\operatorname{Re}}
\debutpartie{V-B}{Gaussian laws at fixed energy and opening of the gaps}{1}
\noindent At a fixed real energy, the angle and logarithmic length of the transferred Dirichlet vector are independent Gaussians. The energy at which the vector returns to the Dirichlet line is itself random. We use a small-ball estimate to exclude a simultaneous return of the length to one. In particular, almost surely every gap is open and every Dirichlet value lies in its interior.

\section{The Dirichlet divisor at random energy}
We use the notation of Part \partref{II-C}. For $\lambda\in\C$, we write the vector $T(\lambda)e_0$, $e_0=(1,1)^T$, in the real basis $e_0$, $e'_0=(\ii,-\ii)^T$:
\[
 T(\lambda)e_0=a(\lambda)\,e_0+c(\lambda)\,e'_0,\qquad a=\tfrac12\big((Te_0)_1+(Te_0)_2\big),\quad c=\tfrac1{2\ii}\big((Te_0)_1-(Te_0)_2\big).
\]
These are entire functions (Theorem~\ref{IIC:th:complexe}(ii)). For real $s$, we write $\vartheta(s)=D(s,0)=2\psi_0(1,s)$ and $r(s)=r_0(1,s)$. Thus $T(s)e_0=r(s)\big(e^{\ii\vartheta(s)/2},e^{-\ii\vartheta(s)/2}\big)^T$, and
\begin{equation}\label{VB:eq:ac}
 a(s)=r(s)\cos\tfrac{\vartheta(s)}2,\qquad c(s)=r(s)\sin\tfrac{\vartheta(s)}2\qquad(s\in\R).
\end{equation}

By Theorem~\ref{IIC:th:lois}(i), $\vartheta(s)$ and $\log r(s)$ are independent. In particular the law of $\log r(s)$ gives $\E r(s)^2=e^{2b^2}$, in agreement with $\E\|T(s)\|^2_\HS=2e^{2b^2}$ (Theorem~\ref{IIB:th:cocycle}(iii)).

\begin{corollaire}[small ball]\label{VB:cor:pb}
There is $C_b$ such that, for every real $s$ and every $t>0$,
\[
 \PP\big(|c(s)|\le t\big)\le C_b\,t,\qquad\PP\big(|a(s)|\le t\big)\le C_b\,t .
\]
For every $p<\infty$, $\ \E\big|\log|c(s)|\big|^p+\E\big|\log|a(s)|\big|^p\le C(p,b)$, uniformly in real $s$.
\end{corollaire}

The preceding estimates concern a prescribed energy. The Dirichlet values are random, so ruling out a coincidence at one fixed energy would leave open the possibility of a closed gap. We now address all ranks simultaneously.\par\nopagebreak[3]
\begin{theoreme}[divisor and gaps]\label{VB:th:div}
Almost surely:
\begin{resultitems}
\item[\textup{(i)}] $a$ and $c$ are real on $\R$, and $a(\bar\lambda)=\overline{a(\lambda)}$, $c(\bar\lambda)=\overline{c(\lambda)}$; the zeros of $c$ are exactly the $\mu_j$, $j\in\Z$, and they are simple; $a(\mu_j)=\rho_j$;
\item[\textup{(ii)}] for every $j$, $l_j=\log|\rho_j|\ne0$ and $(-1)^j\Delta(\mu_j)=2\cosh l_j>2$; thus $\lambda_j^-<\mu_j<\lambda_j^+$: all gaps are open and each Dirichlet value is interior to its gap;
\item[\textup{(iii)}] the zeros of $\Delta^2-4$ are exactly the $\lambda_j^\pm$, $j\in\Z$, and they are simple;
\item[\textup{(iv)}] for every $k\in\Z$ and $\lambda\in\C$, $a(\lambda+\pi k)=(-1)^ka(\lambda)\circ\theta_k$ and $c(\lambda+\pi k)=(-1)^kc(\lambda)\circ\theta_k$.
\end{resultitems}
\end{theoreme}
We write $\sigma_j=\operatorname{sign}l_j\in\{-1,1\}$ for the \emph{sheet} of $\mu_j$. By (ii), $|l_j|=\operatorname{arccosh}\big(|\Delta(\mu_j)|/2\big)$ is a function of $\Delta$ and of $\mu_j$. The \emph{signed divisor} $(\mu_j,\sigma_j)_{j\in\Z}$ and the discriminant therefore determine all the data $(t_j,\varrho_j,\mu_j,l_j)$ of Part \partref{II-C}.

\section{Small ball: proof of Corollary \ref{VB:cor:pb}}
\begin{lemme}\label{VB:lem:reseau}
Let $X$ have law $\cN(m,2b^2)$, $m\in\R$. For $0\le v\le\pi$, $\ \PP\big(\dist(X,2\pi\Z)\le v\big)\le K_bv$, with $K_b=\frac{3}{b\sqrt\pi}+\frac2\pi$.
\end{lemme}
\begin{proof}
Let $\phi$ be the density of $X$ and $J_k=[2\pi k-\pi,2\pi k+\pi[$. The probability is at most $2v\sum_k\sup_{J_k}\phi$. The density $\phi$ is unimodal. For every index $k$ outside the three intervals closest to the mode, $\sup_{J_k}\phi\le\frac1{2\pi}\int_{J_{k'}}\phi$, where $J_{k'}$ is the interval adjacent to $J_k$ on the side of the mode. Each $J_{k'}$ is used at most once. Hence $\sum_k\sup_{J_k}\phi\le3\|\phi\|_\infty+\frac1{\pi}$, and $\|\phi\|_\infty=(2b\sqrt\pi)^{-1}$.
\end{proof}
\begin{proof}[Proof of the corollary]
For $|y-\pi k|\le\pi/2$, $|\sin y|\ge\frac2\pi|y-\pi k|$. Hence $|\sin(\vartheta/2)|\le u$ implies $\dist(\vartheta,2\pi\Z)\le\pi u$. By \eqref{VB:eq:ac}, the independence of Theorem~\ref{IIC:th:lois}(i) and Lemma~\ref{VB:lem:reseau},
\[
 \PP(|c(s)|\le t)=\E\Big[\PP\big(|\sin\tfrac\vartheta2|\le\tfrac t{r}\,\big|\,r\big)\Big]\le\pi K_b\,t\,\E\big[r(s)^{-1}\big]=\pi K_b\,e^{-b^2/4}\,t ,
\]
the bound being trivial when $t/r>1$ since $\pi K_b\ge1$. For $a$, we replace $\vartheta$ by $\vartheta-\pi$, which follows $\cN(-2s-\pi,2b^2)$. For the moments, $\log|c(s)|\le\log r(s)$ bounds the positive part, and $\PP(\log|c(s)|\le-y)\le C_be^{-y}$ bounds the negative part. The same argument applies to $a$.
\end{proof}

\section{Proof of Theorem \ref{VB:th:div}}
We work on the event of probability one of Theorems~\ref{IIC:th:complexe}--\ref{IIC:th:lacunes} and of Theorem~\ref{IIB:th:structure}.

\emph{(i) Location and simplicity of the Dirichlet zeros.} Theorem~\ref{IIC:th:complexe}(ii) gives $T(\lambda)=\sigma_1\overline{T(\bar\lambda)}\sigma_1$. Since $\sigma_1e_0=e_0$, this implies $(Te_0)_1(\lambda)=\overline{(Te_0)_2(\bar\lambda)}$, which gives the asserted symmetries of $a$ and $c$ and shows that both are real on $\R$.

At a real energy $s$, formula \eqref{VB:eq:ac} gives $c(s)=0$ precisely when $\vartheta(s)\in2\pi\Z$. Equivalently, $s=\mu_j$ for some $j$. At that energy $a(\mu_j)=r(\mu_j)(-1)^j=\rho_j$ by Theorem~\ref{IIC:th:lacunes}(iii). Theorem~\ref{IIC:th:rotation}(i) gives $\vartheta'<0$. Differentiating the formula for $c$ at the zero, we find that the term involving $r'$ vanishes, leaving $c'(\mu_j)=\frac12r(\mu_j)\cos(\pi j)\,\vartheta'(\mu_j)\ne0$. Thus every real zero is simple.

To exclude nonreal zeros, suppose $\lambda$ is nonreal and $c(\lambda)=0$. Then $T(\lambda)e_0=a(\lambda)e_0$. Applying identity~\eqref{IIC:eq:expansion} to $e_0$ gives
\[
 \big(|a(\lambda)|^2-1\big)\,e_0^*\sigma_3e_0=2\,\Im\lambda\int_0^1|F(x,\lambda)e_0|^2dx .
\]
The left-hand side vanishes since $e_0^*\sigma_3e_0=0$, whereas the right-hand side does not. This is a contradiction.

\emph{(ii)} The function $s\mapsto\log r(s)=\log|T(s)e_0|-\frac12\log2$ is of class $C^1$ on $\R$, since $T(\cdot)e_0$ is entire and does not vanish on $\R$. The same holds for $\vartheta$ (Theorem~\ref{IIC:th:rotation}(i)). Fix $K\ge1$ and $\Lambda>0$, and let $\Omega_\Lambda$ be the event $\sup_{|s|\le K+1}\big(|\vartheta'(s)|+|(\log r)'(s)|\big)\le\Lambda$. Let $E_K$ be the event that there is $s\in[-K,K]$ such that $\vartheta(s)\in2\pi\Z$ and $\log r(s)=0$. For $0<\eta\le1$, let $s_i=i\eta$, $|i|\le K/\eta+1$. On $\Omega_\Lambda\cap E_K$, some point $s_i$ satisfies $|s-s_i|\le\eta$, hence $\dist(\vartheta(s_i),2\pi\Z)\le\Lambda\eta$ and $|\log r(s_i)|\le\Lambda\eta$. By Theorem~\ref{IIC:th:lois}(i), Lemma~\ref{VB:lem:reseau} and the bound $(b\sqrt\pi)^{-1}$ on the density of $\cN(b^2/2,b^2/2)$,
\[
 \PP(\Omega_\Lambda\cap E_K)\le\Big(\frac{2K}\eta+3\Big)\,K_b\Lambda\eta\cdot\frac{2\Lambda\eta}{b\sqrt\pi}\xrightarrow[\eta\to0]{}0
\]
as soon as $\Lambda\eta\le\pi$. Since $\Omega_\Lambda$ increases to an almost sure event as $\Lambda\to\infty$, $\PP(E_K)=0$ for every $K$. Now $\vartheta(\mu_j)=-2\pi j$ and $\log r(\mu_j)=l_j$. Hence, almost surely, $l_j\ne0$ for every $j$. The eigenvalues of $T(\mu_j)$ are $\rho_j$ and $1/\rho_j$, so that $(-1)^j\Delta(\mu_j)=|\rho_j|+|\rho_j|^{-1}=2\cosh l_j>2$. By Theorem~\ref{IIC:th:lacunes}(ii), $(-1)^j\Delta=2$ at the endpoints of $G_j$. Hence $\mu_j$ is interior to $G_j$.

\emph{(iii)} By Theorem~\ref{IIC:th:complexe}(iii), the zeros of $\Delta^2-4$ are real. By Theorem~\ref{IIC:th:lacunes}(ii), they are the $\lambda_j^\pm$. Let $\lambda_0=\lambda_j^+$ (the case of $\lambda_j^-$ is identical) and $\varepsilon=(-1)^j$, so that $\Delta(\lambda_0)=2\varepsilon$.

\emph{We claim that $T(\lambda_0)\ne\varepsilon I$.} Otherwise $D(\lambda_0,\gamma)\in2\pi\Z$ for every $\gamma$, hence $D(\lambda_0,\cdot)$, being continuous, is constant, equal to $D^+(\lambda_0)=-2\pi j$. Then $D^-(\lambda_0)=-2\pi j$, and the uniqueness of the solution of $D^-(\lambda)=-2\pi j$ gives $\lambda_j^-=\lambda_0=\lambda_j^+$, which (ii) excludes.

\emph{The monodromy at a band edge.} We determine the form of $T(\lambda_0)$. The double eigenvalue $\varepsilon$ gives $T(\lambda_0)=\varepsilon(I+N)$ with $N\ne0$ and $N^2=0$. In dimension two the image and kernel of $N$ must therefore coincide in a single line. Since $\lambda_0$ is real, $T(\lambda_0)$ commutes with the antilinear involution $v\mapsto\sigma_1\bar v$. The line is invariant under this involution and contains a fixed vector $u\ne0$. In particular $|u_1|=|u_2|$ and $u^*\sigma_3u=0$.

Write $N=uw^*$ for some $w\ne0$. Then $N^*\sigma_3N=w\,(u^*\sigma_3u)\,w^*=0$. Because $T(\lambda_0)\in SU(1,1)$, expanding $(I+N)^*\sigma_3(I+N)=\sigma_3$ leaves only the linear terms, which satisfy $\sigma_3N+N^*\sigma_3=0$. Thus $\sigma_3N$ is a skew-Hermitian matrix of rank one. We may write $\sigma_3N=\ii\kappa\,zz^*$ with $\kappa$ real and nonzero and $|z|=1$.

\emph{Simplicity of the edge.} By Theorem~\ref{IIB:th:structure}(iii), $\Delta'(\lambda_0)=-\ii\int_0^1\operatorname{tr}\big(T\,F^{-1}\sigma_3F\big)\,dx$, where $F=F(x,\lambda_0)$ and $T=T(\lambda_0)$. Since $F\in SU(1,1)$, we have $\sigma_3F=F^{-*}\sigma_3$ and hence $F^{-1}\sigma_3F=(F^*F)^{-1}\sigma_3$. The identity part of the monodromy drops out of the trace because $\operatorname{tr}\big((F^*F)^{-1}\sigma_3\big)=\operatorname{tr}\big(F^{-1}\sigma_3F\big)=0$. The rank-one part gives
\[
 \Delta'(\lambda_0)=-\ii\varepsilon\int_0^1\operatorname{tr}\big((F^*F)^{-1}\sigma_3N\big)\,dx=\varepsilon\kappa\int_0^1z^*\big(F(x,\lambda_0)^*F(x,\lambda_0)\big)^{-1}z\,dx\ne0 .
\]
Hence $(\Delta^2-4)'(\lambda_0)=4\varepsilon\Delta'(\lambda_0)\ne0$.

\emph{(iv)} By Theorem~\ref{IIC:th:rotation}(iii) (and its proof), $F(x,\lambda+\pi k)=e^{-\ii\pi kx\sigma_3}F(x,\lambda)\circ\theta_k$. At $x=1$, $e^{-\ii\pi k\sigma_3}=(-1)^kI$. This holds for every $\lambda\in\C$ by continuity and analyticity.\hfill$\square$

\endgroup

\begingroup
\providecommand{\E}{}\renewcommand{\E}{\mathbb E}
\providecommand{\PP}{}\renewcommand{\PP}{\mathbb P}
\providecommand{\C}{}\renewcommand{\C}{\mathbb C}
\providecommand{\Z}{}\renewcommand{\Z}{\mathbb Z}
\providecommand{\R}{}\renewcommand{\R}{\mathbb R}
\providecommand{\Q}{}\renewcommand{\Q}{\mathbb Q}
\providecommand{\ii}{}\renewcommand{\ii}{\mathrm i}
\providecommand{\un}{}\renewcommand{\un}{\mathbf 1}
\providecommand{\fJ}{}\renewcommand{\fJ}{\mathfrak J}
\providecommand{\cF}{}\renewcommand{\cF}{\mathcal F}
\providecommand{\cD}{}\renewcommand{\cD}{\mathcal D}
\providecommand{\Hp}{}\renewcommand{\Hp}{\C_+}
\providecommand{\HS}{}\renewcommand{\HS}{\mathrm{HS}}
\providecommand{\Hc}{}\renewcommand{\Hc}{\check H}
\providecommand{\Uc}{}\renewcommand{\Uc}{\check U}
\providecommand{\Fn}{}\renewcommand{\Fn}{F^\natural}
\providecommand{\rdec}{}\renewcommand{\rdec}{\rho_{\rm d}}
\renewcommand{\Im}{\operatorname{Im}}
\renewcommand{\Re}{\operatorname{Re}}
\debutpartie{V-C}{The canonical system and recovery of the potential}{1}
\noindent We first assume that the Dirichlet values and their multipliers are known in addition to the discriminant. They determine the Weyl function of a canonical system. The inverse theorem of de Branges then determines its Hamiltonian. To recover the noise itself we must reconstruct a rotation lost in passing to this Hamiltonian. We do so by dyadic sums on a set of full measure invariant under constant phase rotations.

\section{The inverse problem for the signed divisor}
We use the notation of Parts \partref{I}, \partref{II-A}, \partref{II-B}, \partref{II-C} and \partref{V-B}. The generic point of $\Omega=\C^\Z$ is $g=(g_k)$. The noise is $u=\sum_kg_ke_k$, and $I(f)=\sum_kg_k\int_0^1fe_k$ for $f\in L^2(0,1)$. For $\alpha\in\R$, the rotation $\varrho_\alpha g=e^{\ii\alpha}g$ preserves $\mu$. We set
\[
 R_\alpha=\operatorname{diag}(e^{\ii\alpha/2},e^{-\ii\alpha/2}),\qquad P=\begin{pmatrix}1&\ii\\1&-\ii\end{pmatrix},\qquad J=\begin{pmatrix}0&-1\\1&0\end{pmatrix}.
\]
The columns of $P$ are $e_0$ and $e'_0$. For a matrix $A$, we write $A_r=P^{-1}AP$ for its coefficients in the real basis. Every real $2\times2$ matrix $M$ can be written uniquely as
\begin{equation}\label{VC:eq:decomp}
 M=\tau(M)\,I+\alpha(M)\,J+\Sigma(\Psi(M)),\qquad \Sigma(\beta)=\begin{pmatrix}-\Im\beta&\Re\beta\\\Re\beta&\Im\beta\end{pmatrix},
\end{equation}
with $\tau(M),\alpha(M)\in\R$ and $\Psi(M)\in\C$, where $\tau(M)=\frac12(M_{11}+M_{22})$, $\alpha(M)=\frac12(M_{21}-M_{12})$, $\Psi(M)=\frac12(M_{12}+M_{21})+\frac\ii2(M_{22}-M_{11})$.

\begin{theoreme}[equivariant version]\label{VC:th:version}
There exist a Borel set $\Omega_F\subset\Omega$, of measure $1$, invariant under all rotations $\varrho_\alpha$, and a map $g\mapsto\Fn(\cdot,\cdot)(g)$ defined on $\Omega_F$, such that:
\begin{resultitems}
\item[\textup{(i)}] for each $(x,\lambda)$, $\Fn(x,\lambda)=F(x,\lambda)$ almost surely;
\item[\textup{(ii)}] for $g\in\Omega_F$, $(x,\lambda)\mapsto\Fn(x,\lambda)(g)$ is continuous on $[0,1]\times\C$ and entire in $\lambda$, and satisfies properties (P1)--(P4) of §\ref{VC:s:version};
\item[\textup{(iii)}] for $g\in\Omega_F$ and $\alpha\in\R$, $\Fn(x,\lambda)(\varrho_\alpha g)=R_\alpha\,\Fn(x,\lambda)(g)\,R_\alpha^{-1}$.
\end{resultitems}
\end{theoreme}
From now on we write $F$ for $\Fn$ on $\Omega_F$. Then $T$, $\Delta$, $a$, $c$ are defined at every point of $\Omega_F$. We write $T_r=\begin{pmatrix}a&\tilde b\\c&d\end{pmatrix}$. Thus $a$ and $c$ are the functions of Part \partref{V-B}. For real $\lambda$, $T_r$ is real.

\begin{theoreme}[canonical system]\label{VC:th:canon}
Let $g\in\Omega_F$, $G(x)=F_r(x,0)$ and $H(x)=G(x)^TG(x)$, $x\in[0,1]$.
\begin{resultitems}
\item[\textup{(i)}] $G$ is real, continuous, with determinant $1$; $H$ is continuous, symmetric positive definite, $\det H=1$, $\operatorname{tr}H\ge2$ and $H(0)=I$.
\item[\textup{(ii)}] The matrix $U(x,\lambda)=G(x)^{-1}F_r(x,\lambda)$ is of class $C^1$ in $x$ and satisfies $JU'=\lambda HU$, $U(0,\lambda)=I$.
\item[\textup{(iii)}] We have $\|T(\lambda)\|\le\|G(1)\|\exp\big(|\lambda|\int_0^1\|H\|\big)$: $T$ is of exponential type.
\item[\textup{(iv)}] Under rotations, we have $H(\varrho_\alpha g)=e^{\alpha J/2}H(g)e^{-\alpha J/2}$.
\end{resultitems}
For $x=k+y$, $k\in\mathbb N$, $y\in[0,1[$, we set $F(x,\lambda)=F(y,\lambda)T(\lambda)^k$, and we define $G$, $H$, $U$ on $[0,\infty[$ by the same formulas. Then $H$ is continuous on $[0,\infty[$ and $JU'=\lambda HU$ on $[0,\infty[$.
\end{theoreme}
We set $\Hc=J^THJ$ and $\Uc=J^TUJ$. Then $J\Uc'=\lambda\Hc\Uc$, $\Uc(0)=I$, and $\Hc$ has the properties (i) of $H$. Following \cite[§2]{EKT18}, the \emph{Weyl function} of a Hamiltonian $\Hc$ on $[0,\infty[$ with $\int_0^\infty\operatorname{tr}\Hc=\infty$ is the unique $N(\lambda)$, $\Im\lambda\ne0$, such that $\Uc(\cdot,\lambda)(1,N(\lambda))^T\in L^2([0,\infty[;\Hc)$. It is a Herglotz function.

\begin{theoreme}[Weyl function]\label{VC:th:weyl}
Let $g\in\Omega_F$.
\begin{resultitems}
\item[\textup{(i)}] The zeros of $c$ are real and simple; at a zero $s$ of $c$, $a(s)d(s)=1$.
\item[\textup{(ii)}] For $\Im\lambda>0$, $T(\lambda)$ has a single eigenvalue $\rdec(\lambda)$ of modulus $<1$, which depends only on $\Delta(\lambda)$, and the Weyl function of $\Hc$ is
\[
 N(\lambda)=\frac{d(\lambda)-\rdec(\lambda)}{c(\lambda)} .
\]
\item[\textup{(iii)}] As $z\to\infty$ in every closed sector of $\Hp$, $N(z)\to\ii$.
\item[\textup{(iv)}] The measure $\nu$ of the Herglotz representation of $N$ satisfies $\nu([0,t[)=t/\pi+o(t)$ and $\nu([-t,0[)=t/\pi+o(t)$ as $t\to+\infty$.
\end{resultitems}
\end{theoreme}

We turn to the inverse question. The data in the next theorem consist of the discriminant together with the value of the Dirichlet multiplier at each Dirichlet point.\par\nopagebreak[3]
\begin{theoreme}[recovery]\label{VC:th:recup}
There is a Borel set $\Omega_0\subset\Omega_F$, of measure $1$ and invariant under all rotations $\varrho_\alpha$, such that: if $g,g'\in\Omega_0$ have the same discriminant and
\[
 \{(s,a_g(s)):s\in\R,\ c_g(s)=0\}=\{(s,a_{g'}(s)):s\in\R,\ c_{g'}(s)=0\},
\]
then $g=g'$.
\end{theoreme}

At a Dirichlet point the discriminant determines two reciprocal multipliers. The sign recorded in the divisor tells us which one to take.\par\nopagebreak[3]
\begin{corollaire}\label{VC:cor:recup}
Almost surely, $g$ is determined by $\Delta$ and the signed divisor $(\mu_j,\sigma_j)_{j\in\Z}$ of Part \partref{V-B}: if $g$ and $g'$ belong to $\Omega_0$ and to the event of probability one of Theorem~\ref{VB:th:div}, and have the same discriminant and the same signed divisor, then $g=g'$.
\end{corollaire}
\begin{proof}
By Theorem~\ref{VB:th:div}(i)--(ii), the zeros of $c$ are the $\mu_j$, and $a(\mu_j)=\rho_j=(-1)^je^{\sigma_j|l_j|}$ with $|l_j|=\operatorname{arccosh}(|\Delta(\mu_j)|/2)$. The two sets of pairs therefore coincide, and Theorem~\ref{VC:th:recup} applies.
\end{proof}

\section{Computations in the real basis}\label{VC:s:base}
\begin{lemme}\label{VC:lem:base}\leavevmode\par\nobreak
\begin{resultitems}
\item[\textup{(i)}] If $A=\sigma_1\bar A\sigma_1$, then $A_r$ is real.
\item[\textup{(ii)}] For $z,\beta\in\C$: $\operatorname{diag}(z,\bar z)_r=\Re z\,I+\Im z\,J$, $\ \big(\ii(\beta e_{12}-\bar\beta e_{21})\big)_r=\Sigma(\beta)$, $\ (-\ii\sigma_3)_r=-J$, $\ (R_\alpha)_r=e^{\alpha J/2}$.
\item[\textup{(iii)}] For real $B$ with determinant $1$, $B^{-1}J=JB^T$; and for $\vartheta\in\R$, $\tau$ and $\alpha$ are invariant under $M\mapsto e^{\vartheta J}Me^{-\vartheta J}$, while $\Psi(e^{\vartheta J}Me^{-\vartheta J})=e^{2\ii\vartheta}\Psi(M)$.
\end{resultitems}
\end{lemme}
\begin{proof}
(i) We have $\bar P=\sigma_1P$, hence $\overline{A_r}=P^{-1}\sigma_1\bar A\sigma_1P=A_r$. (ii) This is a direct computation, with $P^{-1}=\frac12\big(\begin{smallmatrix}1&1\\-\ii&\ii\end{smallmatrix}\big)$. The last formula is the first with $z=e^{\ii\alpha/2}$. (iii) Recall that $BJB^T=(\det B)J$. The matrices $I$ and $J$ commute with $e^{\vartheta J}$. By (ii), $e^{\vartheta J}\Sigma(\beta)e^{-\vartheta J}=(R_{2\vartheta}\,\ii(\beta e_{12}-\bar\beta e_{21})R_{2\vartheta}^{-1})_r=\Sigma(e^{2\ii\vartheta}\beta)$.
\end{proof}

\section{The equivariant version}\label{VC:s:version}
We denote by (P1)--(P4) the following properties of a continuous function $(x,\lambda)\mapsto F(x,\lambda)$ on $[0,1]\times\C$, entire in $\lambda$, with $F(0,\lambda)=I$, $T=F(1,\cdot)$, $G=F_r(\cdot,0)$:
\begin{itemize}
\item[(P1)]\phantomsection\label{idx:P} we have $\det F=1$ and $F(x,\lambda)=\sigma_1\overline{F(x,\bar\lambda)}\sigma_1$ everywhere; $F(x,\lambda)\in SU(1,1)$ for real $\lambda$;
\item[(P2)] for every $\lambda\in\C$, $T(\lambda)^*\sigma_3T(\lambda)-\sigma_3=2\,\Im\lambda\int_0^1F(x,\lambda)^*F(x,\lambda)\,dx$;
\item[(P3)] for every real $\lambda$, $\ii\,T(\lambda)^*\sigma_3\,\partial_\lambda T(\lambda)=\int_0^1F(x,\lambda)^*F(x,\lambda)\,dx$;
\item[(P4)] for all $x\in[0,1]$ and $\lambda\in\C$, $G(x)^{-1}F_r(x,\lambda)=I-\lambda\int_0^xJ\,G(y)^TF_r(y,\lambda)\,dy$.
\end{itemize}
These properties are preserved by $F\mapsto R_\alpha FR_\alpha^{-1}$. Indeed, $R_\alpha$ is unitary, commutes with $\sigma_3$, and $\sigma_1\bar R_\alpha\sigma_1=R_\alpha$. For (P4), we use Lemma~\ref{VC:lem:base}(ii)--(iii), since $J$ commutes with $e^{\alpha J/2}$.

\begin{lemme}[canonical identity]\label{VC:lem:P4}
For each $x\in[0,1]$ and $\lambda\in\C$, (P4) holds almost surely for the continuous version $F$ of Part \partref{II-C}.
\end{lemme}
\begin{proof}
Let $F_n$ be the transfer matrix of the step potential $b\,u_n$ (Part \partref{II-B}, §\ref{IIB:sec:cocycle}) and $G_n=F_{n,r}(\cdot,0)$. On each piece, $\partial_xF_n=(-\ii\lambda\sigma_3+\ii bQ_n)F_n$ and $\partial_xG_n=(\ii bQ_n)_rG_n$, where $Q_n$ is constant. Hence $\partial_x(G_n^{-1}F_{n,r})=G_n^{-1}(-\ii\lambda\sigma_3)_rF_{n,r}=-\lambda G_n^{-1}JF_{n,r}=-\lambda JG_n^TF_{n,r}$, by Lemma~\ref{VC:lem:base}, and (P4) holds for $F_n$. By Theorem~\ref{IIC:th:complexe}(i) and its proof, $F_n(y,\lambda)\to F(y,\lambda)$ and $F_n(y,0)\to F(y,0)$ in $L^2(\mu)$ for each $y$, with $\E\|F_n(y,\lambda)\|^2\le C(\lambda,b)$ uniformly in $n$ and $y$. The same holds for $G_n^{-1}=(\sigma_3F_n(\cdot,0)^*\sigma_3)_r$. The products $G_n^{-1}F_{n,r}$ and $G_n^TF_{n,r}$ therefore converge in $L^1(\mu)$ for each $y$, and the integral in $y$ converges in $L^1(\mu)$ by dominated convergence. This proves (P4) for $F$.
\end{proof}

\begin{proof}[Proof of Theorem~\ref{VC:th:version}]
\emph{Steps.} Let $\Omega'$ be the set of $g$ for which all the series $\xi_j=\sum_kg_k\int_{I_j}e_k$ (summed over $|k|\le K$, $K\to\infty$), for all dyadic intervals $I_j$, converge. It is a Borel set of measure $1$, invariant under $\varrho_\alpha$, and $\xi_j(\varrho_\alpha g)=e^{\ii\alpha}\xi_j(g)$ on $\Omega'$. Since $R_\alpha Q[\xi]R_\alpha^{-1}=Q[e^{\ii\alpha}\xi]$ and $R_\alpha$ commutes with $\sigma_3$, we have exactly, on $\Omega'$, $F_n(x,\lambda)(\varrho_\alpha g)=R_\alpha F_n(x,\lambda)(g)R_\alpha^{-1}$.

\emph{Subsequence.} Let $\cD=(\Q\cap[0,1])\times(\Q+\ii\Q)$, enumerated as $(q_i)_{i\ge1}$. By Theorem~\ref{IIC:th:complexe}(i), we choose $n_1<n_2<\cdots$ such that $\|F_{n_k}(q_i)-F(q_i)\|_2\le4^{-k}$ for $i\le k$. By Borel--Cantelli, almost surely $F_{n_k}(q)\to F(q)$ for every $q\in\cD$, where $F$ is the continuous version of Part \partref{II-C}.

\emph{Definition.} Let $\Omega_F$ be the set of $g\in\Omega'$ such that: (a) for every $q\in\cD$, $\lim_kF_{n_k}(q)(g)$ exists; (b) $q\mapsto\lim_kF_{n_k}(q)(g)$ extends to a function $\Fn(g)$ continuous on $[0,1]\times\C$ and entire in $\lambda$ for every $x$; (c) $\Fn(g)$ satisfies (P1)--(P4). Each condition reduces to a countable family of Borel conditions. For (b), this is done through uniform continuity on $\cD\cap K$ for rational compact sets $K$ and the Cauchy formula on rational circles for rational $x$, holomorphy passing to the other $x$ by locally uniform limits. For (c), it follows by continuity, restricting $x$ and $\lambda$ to $\cD$. By Theorem~\ref{IIC:th:complexe}(ii), Theorem~\ref{IIB:th:structure}(iii) and Lemma~\ref{VC:lem:P4}, the continuous version $F$ satisfies (P1)--(P4) almost surely and coincides on $\cD$ with the limits. Hence $\mu(\Omega_F)=1$ and $\Fn=F$ almost surely, which is (i).

\emph{Invariance.} If $g\in\Omega_F$, the limits at $\varrho_\alpha g$ exist and equal $R_\alpha(\lim_kF_{n_k}(q)(g))R_\alpha^{-1}$. The extension is $R_\alpha\Fn(g)R_\alpha^{-1}$, which is continuous and entire, and it satisfies (P1)--(P4) by the remark preceding Lemma~\ref{VC:lem:P4}. Hence $\varrho_\alpha g\in\Omega_F$ and (iii) holds.
\end{proof}

\section{Canonical system: proof of Theorem \ref{VC:th:canon}}
(i) By (P1) and Lemma~\ref{VC:lem:base}(i), $G$ is real, and $\det G=1$. A symmetric positive definite matrix with determinant $1$ has eigenvalues $\kappa,\kappa^{-1}$, so that $\operatorname{tr}H\ge2$. Finally $F(0,\cdot)=I$.

(ii) By (P4), $U$ is of class $C^1$ in $x$ and $U'=-\lambda JG^TF_r=-\lambda JG^TG\,U=-\lambda JHU$. Since $J^{-1}=-J$, this is $JU'=\lambda HU$.

(iii) By Grönwall's lemma, $\|U(1,\lambda)\|\le\exp(|\lambda|\int_0^1\|H\|)$, and $T_r(\lambda)=G(1)U(1,\lambda)$. Moreover, $\|T\|=\|T_r\|$ since $P/\sqrt2$ is unitary.

(iv) By Theorem~\ref{VC:th:version}(iii) and Lemma~\ref{VC:lem:base}(ii), $G(\varrho_\alpha g)=e^{\alpha J/2}G(g)e^{-\alpha J/2}$.

\emph{Extension.} Let $B=T_r(0)^k$. For $x=k+y$, we have $G(x)=G(y)B$, $H(x)=B^TH(y)B$ and $U(x)=B^{-1}U(y)T_r(\lambda)^k$. By Lemma~\ref{VC:lem:base}(iii),\[U'(x)=-\lambda B^{-1}JH(y)U(y)T_r^k=-\lambda JB^TH(y)B\,B^{-1}U(y)T_r^k=-\lambda JH(x)U(x).\] At the integers, $G$ and $U$ are continuous since $F(1,\lambda)=T(\lambda)$.\hfill$\square$
\section{Weyl function: proof of Theorem \ref{VC:th:weyl}}
(i) Let $\lambda$ be nonreal with $c(\lambda)=0$, so that $T(\lambda)e_0=a(\lambda)e_0$. By (P2) applied to $e_0$, $(|a|^2-1)e_0^*\sigma_3e_0=2\Im\lambda\int_0^1|F(x,\lambda)e_0|^2dx$. The left-hand side vanishes and the right-hand side does not. Let $s$ be real with $c(s)=0$. Then $T(s)e_0=a(s)e_0$, $a(s)$ is real, and $\partial_\lambda T(s)e_0=a'(s)e_0+c'(s)e'_0$. By (P3),
\[
 \int_0^1|F(x,s)e_0|^2dx=\ii\,a(s)\,e_0^*\sigma_3\big(a'(s)e_0+c'(s)e'_0\big)=\ii a(s)c'(s)\cdot2\ii=-2a(s)c'(s),
\]
since $e_0^*\sigma_3e_0=0$ and $e_0^*\sigma_3e'_0=2\ii$. Hence $c'(s)\ne0$. Finally $\det T_r=ad-\tilde bc=1$.

(ii) For $\Im\lambda>0$, (P2) shows, as in the proof of Theorem~\ref{IIC:th:complexe}(iii), that the eigenvalues $\rho$ and $1/\rho$ of $T(\lambda)$ do not have modulus $1$. Exactly one has modulus $<1$, and it is a root of $\rho^2-\Delta\rho+1$. Since $c(\lambda)\ne0$, $T_r-\rdec I$ has rank $1$ and its kernel is spanned by $v=(-N,1)^T$, $N=(d-\rdec)/c$. By Theorem~\ref{VC:th:canon}, $\Uc(x)(1,N)^T=J^TU(x)v$, and
\[
 \big(J^TU v\big)^*\Hc\big(J^TUv\big)=(Uv)^*H(Uv)=|G\,Uv|^2=|F_r(x,\lambda)v|^2 .
\]
For $x=k+y$, $F_r(x,\lambda)v=\rdec^kF_r(y,\lambda)v$. The integral over $[0,\infty[$ therefore equals $(1-|\rdec|^2)^{-1}\int_0^1|F_r(y,\lambda)v|^2dy<\infty$. The Hamiltonian $\Hc$ is continuous and $\operatorname{tr}\Hc\ge2$, hence $\int_0^\infty\operatorname{tr}\Hc=\infty$. The function $N$ is its Weyl function.

(iii) Since $\Hc$ is continuous and $\Hc(0)=I$, $\eta(x)=\int_0^x\operatorname{tr}\Hc=2x+o(x)$ and $\eta(x)^{-1}\int_0^x\Hc\to\frac12I$ as $x\to0$. This is hypothesis (3.3) of \cite[Corollary 3.2]{EKT18}, with $a_0=c_0=\frac12$, $b_0=0$, $h_0=(a_0c_0-b_0^2)^{1/2}=\frac12$. This corollary gives $N(z)\to\zeta_0=(\ii h_0-b_0)/c_0=\ii$ in every closed sector of $\Hp$.

(iv) Under the same hypothesis, \cite[Corollary 3.3]{EKT18} gives, for the spectral function $\rho$ of $N$ (normalized by $\rho(0)=0$, left-continuous), $\rho(t)=\frac1\pi\frac{h_0}{c_0}t+o(t)=t/\pi+o(t)$ as $t\to\pm\infty$. For $t>0$, $\rho(t)=\nu([0,t[)$ and $\rho(-t)=-\nu([-t,0[)$.\hfill$\square$

\section{Two lemmas}
\begin{lemme}\label{VC:lem:mesures}
Let $N_1,N_2$ be Herglotz functions on $\Hp$, with measures $\nu_1,\nu_2$. Assume $N_2=C^{-1}e^{-\beta\lambda}(N_1+h)$ on $\Hp$, with $C\in\R^*$, $\beta\in\R$ and $h$ entire and real on $\R$, and $\nu_1\ne0$. Then $C>0$ and $\nu_2=C^{-1}e^{-\beta t}\nu_1$.
\end{lemme}
\begin{proof}
By the Stieltjes inversion formula (\cite{Tes14}, §3.4), $\frac1\pi\Im N_i(x+\ii\varepsilon)\,dx\to\nu_i$ vaguely as $\varepsilon\downarrow0$. We have
\[
 \Im N_2(x+\ii\varepsilon)=C^{-1}e^{-\beta x}\big[\cos(\beta\varepsilon)\Im(N_1+h)-\sin(\beta\varepsilon)\Re(N_1+h)\big](x+\ii\varepsilon).
\]
Let $\varphi$ be continuous with support in $K=[-R,R]$. The term $\cos(\beta\varepsilon)\Im N_1$ gives $\int\varphi e^{-\beta t}d\nu_1$ in the limit. Moreover, $\Im h(x+\ii\varepsilon)\to0$ uniformly on $K$, and $\sin(\beta\varepsilon)\Re h=O(\varepsilon)$. It remains to see that $\varepsilon\int_K|N_1(x+\ii\varepsilon)|dx\to0$. Write $N_1(\lambda)=A+B\lambda+\int\big(\frac1{t-\lambda}-\frac t{1+t^2}\big)d\nu_1(t)$. Let $x\in K$, $\lambda=x+\ii\varepsilon$, $0<\varepsilon\le1$. If $|t|\ge2R+1$, the integrand is bounded by $C_R(1+t^2)^{-1}$. If $|t|<2R+1$, it is bounded by $C_R(1+|t-\lambda|^{-1})$, and $\int_K|t-x-\ii\varepsilon|^{-1}dx\le2\log\big((9R+3)/\varepsilon\big)$. Hence $\int_K|N_1(x+\ii\varepsilon)|dx\le C'_R\big(1+\log(1/\varepsilon)\big)$, and $\varepsilon\int_K|N_1|\to0$. Thus $\nu_2=C^{-1}e^{-\beta t}\nu_1$. Since $\nu_1\ne0$ and $\nu_2\ge0$, we have $C>0$.
\end{proof}

The inverse theorem uses a Hamiltonian of trace one, whereas our spatial variable is fixed by the determinant. The change of variable must therefore be reversible if we are to recover the noise in its original parametrization.\par\nopagebreak[3]
\begin{lemme}[reparametrization]\label{VC:lem:repar}
Let $\Hc$ be continuous on $[0,\infty[$, symmetric positive definite, with determinant $1$. Let $\eta(x)=\int_0^x\operatorname{tr}\Hc$, $x(\cdot)$ the inverse bijection of $[0,\infty[$ onto $[0,\infty[$, and $\tilde H(\xi)=\Hc(x(\xi))/\operatorname{tr}\Hc(x(\xi))$. Then $\tilde H$ is trace-normalized and has the same Weyl function as $\Hc$. Moreover $x(\xi)=\int_0^\xi(\det\tilde H)^{1/2}$ and $\Hc(x(\xi))=(\det\tilde H(\xi))^{-1/2}\tilde H(\xi)$.
\end{lemme}
\begin{proof}
The function $\eta$ is $C^1$ with derivative $\ge2$, hence a bijection. The function $\tilde U(\xi)=\Uc(x(\xi))$ satisfies $J\tilde U'=x'(\xi)J\Uc'=\lambda\tilde H\tilde U$, and $\int_0^\infty(\tilde Uw)^*\tilde H(\tilde Uw)\,d\xi=\int_0^\infty(\Uc w)^*\Hc(\Uc w)\,dx$ by change of variables. Hence the $L^2$ conditions coincide. Finally $\det\tilde H=(\operatorname{tr}\Hc)^{-2}$ and $x'(\xi)=1/\operatorname{tr}\Hc(x(\xi))$.
\end{proof}

\section{The noise from \texorpdfstring{$H$}{H}}

Recovering the Hamiltonian still leaves the orthogonal factor in the polar decomposition undetermined. We recover that factor from the small spatial increments of the positive factor.\par\nopagebreak[3]
\begin{proposition}\label{VC:prop:bruit}
There is a Borel set $\Omega_0\subset\Omega_F$, of measure $1$ and invariant under all rotations, such that: if $g,g'\in\Omega_0$ and $H_g=H_{g'}$ on $[0,1]$, then $g=g'$.
\end{proposition}
Fix $g\in\Omega_F$. The polar decomposition $G(x)=O(x)S(x)$, $S=H^{1/2}$, $O(x)\in SO(2)$, is continuous in $x$, with $O(0)=I$. Hence $O(x)=e^{\phi(x)J}$ with $\phi$ continuous and $\phi(0)=0$. For $n\ge1$, $h=2^{-n}$, $x_j=jh$, set
\[
 K_j=S(x_j)S(x_{j-1})^{-1},\qquad M_j=G(x_j)G(x_{j-1})^{-1},\qquad\chi_j=\arg\big(\tau(K_j)+\ii\,\alpha(K_j)\big)\in\,]-\pi,\pi],
\]
($\chi_j=0$ if $K_j$ has neither scalar nor antisymmetric part), and $\Phi_n(H)(x)=-\sum_{j\le x2^n}\chi_j$ for $x$ dyadic of order $\le n$. Thus $\Phi_n(H)$ depends only on $H$.

\begin{lemme}[increments at zero energy]\label{VC:lem:acc}
For fixed $n$, the variables $\alpha(M_j)$, $1\le j\le2^n$, are independent and centered, and for every $p<\infty$,
\[
 \|\alpha(M_j)\|_p\le C_ph,\qquad\|\Psi(M_j)-b\,\xi_j\|_2\le Ch^{3/2},\qquad\|\Psi(M_j)\|_p\le C_p\sqrt h .
\]
\end{lemme}
\begin{proof}
Almost surely, $M_j=F_r(x_j,x_{j-1};0)$ (Theorem~\ref{IIB:th:structure}), and these matrices are independent (Theorem~\ref{IIB:th:cocycle}(i)). As in the proof of Theorem~\ref{IIC:th:lois}, the translation of the noise that brings $I_j$ to $]0,h]$ maps the pair $(F(x_j,x_{j-1};0),\xi_j)$ to $(F(h,0),\xi)$, $\xi=I(\un_{]0,h]})$. By Definition~\ref{IIA:def:transfer}, with $E(h)=I$ at $\lambda=0$ and $\overline{\fJ_{n,+}}=\fJ_{n,-}$ for real $\lambda$ (Theorem~\ref{IIA:th:transfert}(iii) and its proof),
\[
 F(h,0)=e^{b^2h/2}\Big[\operatorname{diag}(Z,\bar Z)+\ii\big(\Xi\,e_{12}-\bar\Xi\,e_{21}\big)\Big],\qquad Z=\sum_{d\ge0}b^{2d}\fJ_{2d,+},\quad\Xi=\sum_{d\ge0}b^{2d+1}\fJ_{2d+1,+},
\]
the $\fJ$ being taken at $(h,0)$, with $\fJ_{1,+}(h,0)=\xi$. By Lemma~\ref{VC:lem:base}(ii), $F_r(h,0)=e^{b^2h/2}\big[\Re Z\,I+\Im Z\,J+\Sigma(\Xi)\big]$. Hence $\alpha=e^{b^2h/2}\Im Z$ and $\Psi=e^{b^2h/2}\Xi$. The $\fJ_{n,+}$, $n\ge1$, are centered, orthogonal, with norm $\sqrt{h^n/n!}$ (Theorem~\ref{IIA:th:transfert}(i)). With hypercontractivity (Part \partref{II-A}, §\ref{IIA:sec:integrals}), $\|\Im Z\|_p\le\sum_{d\ge1}b^{2d}2(p-1)^dh^d/\sqrt{(2d)!}\le C_ph$. Likewise $\Psi-b\xi=(e^{b^2h/2}-1)b\xi+e^{b^2h/2}\sum_{d\ge1}b^{2d+1}\fJ_{2d+1,+}$ is $O(h^{3/2})$ in $L^2$, and $\|\Psi\|_p\le C_p\sqrt h$.
\end{proof}

We use the local expansion twice. Summing the angular increments recovers the missing rotation. Once the rotation is known, the first-order increments of the transfer recover the Fourier coefficients of the noise.\par\nopagebreak[3]
\begin{lemme}[angle and noise]\label{VC:lem:angle}
For every dyadic $x$, $\Phi_n(H)(x)\to\phi(x)$ in probability. For every $k\in\Z$, $\frac1b\sum_{j=1}^{2^n}\Psi(M_j)\,\overline{e_k(x_j)}\to g_k$ in probability.
\end{lemme}
\begin{proof}
\emph{Rotation equation.} Set $\Delta\phi_j=\phi(x_j)-\phi(x_{j-1})$. Then $M_j=e^{\phi(x_j)J}K_je^{-\phi(x_{j-1})J}$, hence $e^{-\phi(x_{j-1})J}M_je^{\phi(x_{j-1})J}=e^{\Delta\phi_jJ}K_j$. By Lemma~\ref{VC:lem:base}(iii), $\alpha$ is invariant under conjugation by a rotation, and $\alpha(JK)=\tau(K)$. Hence
\[
 \alpha(M_j)=\cos\Delta\phi_j\,\alpha(K_j)+\sin\Delta\phi_j\,\tau(K_j)=r_j\sin(\Delta\phi_j+\chi_j),\qquad r_j=|\tau(K_j)+\ii\alpha(K_j)| .
\]
As $n\to\infty$, the uniform continuity of $\phi$ and of $S$ on $[0,1]$ gives $\max_j|\Delta\phi_j|\to0$ and $\max_j\|K_j-I\|\to0$, hence $\max_j|\chi_j|\to0$ and $\max_j|r_j-1|\to0$, for each realization. For $n\ge n_0(g)$, $|\Delta\phi_j+\chi_j|<\pi/2$, $r_j\ge\frac12$, and $\Delta\phi_j=-\chi_j+\arcsin(\alpha(M_j)/r_j)$. Since $|\arcsin y-y|\le|y|^3$ for $|y|\le1$,
\[
 \Big|\phi(x)-\Phi_n(H)(x)-\sum_{j\le x2^n}\alpha(M_j)\Big|\le\max_j\big|r_j^{-1}-1\big|\sum_j|\alpha(M_j)|+8\sum_j|\alpha(M_j)|^3 .
\]
By Lemma~\ref{VC:lem:acc}, $\E|\sum_{j\le x2^n}\alpha(M_j)|^2\le2^nC h^2\to0$, $\E\sum_j|\alpha(M_j)|\le C$, $\E\sum_j|\alpha(M_j)|^3\le C2^nh^3\to0$, and $\max_j|r_j^{-1}-1|\to0$ everywhere. This gives convergence in probability.

\emph{Noise.} By Lemma~\ref{VC:lem:acc}, $\E\big|\sum_j(\Psi(M_j)-b\xi_j)\overline{e_k(x_j)}\big|\le C2^nh^{3/2}\to0$. Next, $\sum_j\xi_j\overline{e_k(x_j)}-g_k=I(f_n)$, with $f_n=\overline{e_k(x_j)}-\overline{e_k}$ on $I_j$. Indeed, $g_k=I(\overline{e_k})$. Since $|f_n|\le2\pi|k|h$, $\E|I(f_n)|^2=\|f_n\|^2_{L^2}\to0$.
\end{proof}

\begin{proof}[Proof of Proposition~\ref{VC:prop:bruit}]
By Lemma~\ref{VC:lem:angle} and a diagonal argument, there are $n_1<n_2<\cdots$ such that, almost surely, $\Phi_{n_l}(H)(x)\to\phi(x)$ for every dyadic $x$ and $\frac1b\sum_j\Psi(M^{(n_l)}_j)\overline{e_k(x_j)}\to g_k$ for every $k$, the superscript $(n_l)$ indicating the level. Let $\Omega_0$ be the set of $g\in\Omega_F$ where both convergences take place. It is Borel and of measure $1$.

\emph{Invariance.} By Theorem~\ref{VC:th:canon}(iv), $G(\varrho_\alpha g)=e^{\alpha J/2}G(g)e^{-\alpha J/2}$, hence $S$, $K_j$, $M_j$ are conjugated by $e^{\alpha J/2}$, and $O(\varrho_\alpha g)=e^{\alpha J/2}O(g)e^{-\alpha J/2}=O(g)$. Therefore $\phi(\varrho_\alpha g)=\phi(g)$. By Lemma~\ref{VC:lem:base}(iii), $\chi_j$ is invariant and $\Psi(M_j(\varrho_\alpha g))=e^{\ii\alpha}\Psi(M_j(g))$. Moreover, $(\varrho_\alpha g)_k=e^{\ii\alpha}g_k$. Both convergences therefore hold at $\varrho_\alpha g$ if and only if they hold at $g$.

\emph{Conclusion.} Let $g,g'\in\Omega_0$ with $H_g=H_{g'}$ on $[0,1]$. Then $\phi_g$ and $\phi_{g'}$ coincide at the dyadic points, as limits of $\Phi_{n_l}(H_g)=\Phi_{n_l}(H_{g'})$, hence everywhere by continuity. Thus $G_g=e^{\phi J}H^{1/2}=G_{g'}$, the $M^{(n)}_j$ coincide, and $g_k=g'_k$ for every $k$, as limits of the same sequences.
\end{proof}

\section{Proof of Theorem \ref{VC:th:recup}}
Let $\Omega_0$ be the set constructed in Proposition~\ref{VC:prop:bruit}. Take $g,g'\in\Omega_0$ satisfying the hypotheses, and use primes for objects associated with $g'$. We first determine the ambiguity left by the zeros of the monodromy entries. The growth of the spectral measures will then fix the normalization.

\emph{The coefficient $c$.} By Theorem~\ref{VC:th:canon}(iii), $c$ and $c'$ are entire functions of order at most $1$. Neither vanishes identically. Their zeros coincide and are simple by Theorem~\ref{VC:th:weyl}(i). Hadamard factorization (\cite{Boa54}, Chapter~2) consequently gives $c'=Ce^{\beta\lambda}c$ with $C,\beta\in\C$. Since $c$ and $c'$ are real on $\R$, their quotient and its logarithmic derivative are real there, so $C\in\R^*$ and $\beta\in\R$.

\emph{The coefficient $d$.} At each zero $s$ of $c$, Theorem~\ref{VC:th:weyl}(i) gives $d(s)=1/a(s)$. The hypothesis $a(s)=a'(s)$ therefore forces $d'-d$ to vanish at every zero of $c$. Simplicity of the zeros now implies that $h=(d'-d)/c$ is entire. It is real on $\R$.

\emph{Determination of the Weyl function.} The common discriminant $\Delta=\Delta'$ fixes the decaying multiplier, so $\rdec=\rdec'$. By Theorem~\ref{VC:th:weyl}(ii),
\[
 N'=\frac{d+ch-\rdec}{Ce^{\beta\lambda}c}=C^{-1}e^{-\beta\lambda}\,(N+h)\qquad\text{on }\Hp.
\]
By Theorem~\ref{VC:th:weyl}(iv) we have $\nu\ne0$. Lemma~\ref{VC:lem:mesures} thus gives $C>0$ and $\nu'=C^{-1}e^{-\beta t}\nu$. An exponential weight in this relation would force the wrong growth on one of the two half-lines. Indeed, if $\beta>0$, then for large $t$ we have $\nu([-2t,-t[)\ge t/(2\pi)$ by Theorem~\ref{VC:th:weyl}(iv). It follows that $\nu'([-2t,-t[)\ge C^{-1}e^{\beta t}t/(2\pi)$, contradicting $\nu'([-2t,0[)=O(t)$. The case $\beta<0$ is excluded in the same way on $[t,2t[$. Thus $\beta=0$. We now have $\nu'([0,t[)=C^{-1}\nu([0,t[)$, and comparison of the leading asymptotics gives $C=1$.

At this stage $N'=N+h$ and $\nu'=\nu$. By the Herglotz representation the only remaining freedom is an affine function, $N'-N=A+B\lambda$ on $\Hp$ with $A,B$ real. Theorem~\ref{VC:th:weyl}(iii) gives $N'(\ii y)-N(\ii y)\to0$ as $y\to\infty$. Hence $A=B=0$ and finally $N'=N$.

\emph{Recovery of the parametrization.} By Lemma~\ref{VC:lem:repar} the normalized Hamiltonians $\tilde H$ and $\tilde H'$ associated with $\Hc$ and $\Hc'$ have the same Weyl function. We apply the inverse theorem of de Branges in the form of Theorem~2.2 of \cite{EKT18} (due to \cite{dB61}, see also \cite{Win95} and \cite[Theorems 35, 40 and 42]{dB68}). It gives $\tilde H=\tilde H'$ almost everywhere on $[0,\infty[$.

To return to the original spatial variable we use Lemma~\ref{VC:lem:repar} again. First $x(\xi)=x'(\xi)$ for every $\xi$, and then $\Hc(x(\xi))=\Hc'(x(\xi))$ for almost every $\xi$. Since $\xi\mapsto x(\xi)$ is a $C^1$ diffeomorphism, $\Hc=\Hc'$ almost everywhere. Continuity extends the equality to every point. We conclude that $H=J\Hc J^T=H'$, and Proposition~\ref{VC:prop:bruit} recovers the noise, giving $g=g'$.\hfill$\square$

\medskip\noindent This proves uniqueness given the signed divisor. To deduce uniqueness from the coordinates, we must still recover the divisor from their phases.

\endgroup

\begingroup
\providecommand{\E}{}\renewcommand{\E}{\mathbb E}
\providecommand{\PP}{}\renewcommand{\PP}{\mathbb P}
\providecommand{\C}{}\renewcommand{\C}{\mathbb C}
\providecommand{\Z}{}\renewcommand{\Z}{\mathbb Z}
\providecommand{\R}{}\renewcommand{\R}{\mathbb R}
\providecommand{\ii}{}\renewcommand{\ii}{\mathrm i}
\providecommand{\un}{}\renewcommand{\un}{\mathbf 1}
\providecommand{\cU}{}\renewcommand{\cU}{\mathcal U}
\providecommand{\fW}{}\renewcommand{\fW}{\mathfrak W}
\providecommand{\sM}{}\renewcommand{\sM}{\mathsf M}
\providecommand{\hh}{}\renewcommand{\hh}{\mathsf h}
\providecommand{\bk}{}\renewcommand{\bk}[1]{\langle#1\rangle}
\providecommand{\vr}{}\renewcommand{\vr}{\varrho}
\renewcommand{\Im}{\operatorname{Im}}
\renewcommand{\Re}{\operatorname{Re}}
\debutpartie{V-D}{Harmonic measure and differences of spectral phases}{1}
\noindent Taking the difference of two consecutive phases eliminates the arbitrary common phase of the potential. We express the result through the harmonic measure of the band separating the two gaps. Formula (H0) is the link between the coordinates and the signed Dirichlet divisor.

\section{Statement}
We use the notation of Parts \partref{II-C}, \partref{IV-A}, \partref{IV-M}, \partref{IV-N} and \partref{V-B}. For a closed set $F\subset\R$ containing a nontrivial interval, $D=\C\setminus F$ and $z\in\C$, we write $\omega_D(z,\cdot)$ for the law of the exit point from $D$ of planar Brownian motion started at $z$. It is a probability on $F$ (Lemma~\ref{VD:lem:mh}), and $\omega_D(z,\cdot)=\delta_z$ if $z\in F$. This is the \emph{harmonic measure} of $D$.

For white noise, almost surely all gaps $G_k=[\lambda^-_k,\lambda^+_k]$ are open and $\mu_k$ is interior to $G_k$ (Theorem~\ref{VB:th:div}). We write $a_k=\lambda^-_k$, $b_k=\lambda^+_k$, $r_k=\frac12(b_k-a_k)$, $E=\R\setminus\bigcup_k\,]a_k,b_k[$ for the spectrum, $\cU=\C\setminus E$, $\omega=\omega_\cU$, and $B_j=[b_j,a_{j+1}]$ for the band between gaps $j$ and $j+1$. Finally $\sigma_k=\operatorname{sign}l_k$, and $\theta_j$ denotes an argument of $Z_j$.

\begin{theoreme}[relation (H0)]\label{VD:th:H0}
Almost surely, for every $j\in\Z$:
\begin{resultitems}
\item[\textup{(i)}] we have $\sum_{k\in\Z}\omega(\mu_k,B_j)<\infty$; moreover, for every $\epsilon>0$, $\E\sum_k\omega(\mu_k,B_j)\le C(\epsilon,b,h)\,\bk j^\epsilon$;
\item[\textup{(ii)}] the moduli satisfy $|Z_j|^2\ge\vr_j=r_j^2>0$;
\item[\textup{(iii)}] for consecutive indices, we have $Z_j\,\overline{Z_{j+1}}=-|Z_jZ_{j+1}|\exp\big(\ii\pi\sum_k\sigma_k\,\omega(\mu_k,B_j)\big)$, that is
\[
 \theta_j-\theta_{j+1}\equiv\pi+\pi\sum_{k\in\Z}\sigma_k\,\omega(\mu_k,B_j)\pmod{2\pi}.
\]
\end{resultitems}
\end{theoreme}
The right-hand side of (iii) is a function of the spectrum $E$ and of the signed divisor $(\mu_k,\sigma_k)_k$ alone.

\section{Harmonic measure}
\begin{lemme}\label{VD:lem:mh}
Let $F\subset\R$ be closed and contain a nontrivial interval, $D=\C\setminus F$, and $\tau$ the exit time from $D$.
\begin{resultitems}
\item[\textup{(i)}] For every $z$, $\tau<\infty$ almost surely.
\item[\textup{(ii)}] If $\varphi$ is bounded and continuous on $\C$, and harmonic on $D$, then $\varphi(z)=\int_F\varphi\,d\omega_D(z,\cdot)$ for every $z\in\C$.
\item[\textup{(iii)}] If $F\subset F'\subset\R$, $F'$ closed, $A\subset F$ Borel and $z\in\C\setminus F'$, then $\omega_{\C\setminus F'}(z,A)\le\omega_D(z,A)$.
\item[\textup{(iv)}] Under the hypotheses of (iii), $\omega_D(z,A)\le\omega_{\C\setminus F'}(z,A)+\omega_{\C\setminus F'}(z,F'\setminus F)$.
\end{resultitems}
\end{lemme}
\begin{proof}
(i) Planar Brownian motion almost surely hits every nontrivial segment, by neighbourhood recurrence and scale invariance (\cite{MP10}, Chapter 3). (ii) This is the probabilistic solution of the Dirichlet problem (\cite{MP10}, Chapter 3). Indeed, $\varphi(B_{t\wedge\tau})$ is a bounded martingale, and $\varphi(B_\tau)$ is its limit by continuity. (iii) Let $\tau'\le\tau$ be the exit time from $D'=\C\setminus F'\subset D$. If $B_{\tau'}\in A\subset F$, then $B_{\tau'}\notin D$, hence $\tau=\tau'$ and $B_\tau\in A$. (iv) By (i), $\omega_D(z,F)=\omega_{D'}(z,F')=1$. By (iii) applied to $F\setminus A$, $\omega_D(z,A)=1-\omega_D(z,F\setminus A)\le1-\omega_{D'}(z,F\setminus A)=\omega_{D'}(z,A)+\omega_{D'}(z,F'\setminus F)$.
\end{proof}

\section{Window domains}
Let $\theta=(t_i,\vr_i)_{i\in W_{L+1}}$ be an $M$-admissible datum in the sense of Part \partref{IV-A}, $L\ge1$. For the window $W_L$, we write $E_L=\R\setminus\bigcup_{|i|\le L}]a_i,b_i[$, $U_L=\C\setminus E_L$, $\omega_L=\omega_{U_L}$, and
\[
 O_L=\,]-\infty,a_{-L}-M^{-1}]\cup[b_L+M^{-1},+\infty[\,\subset E_L .
\]
For $j$ with $j,j+1\in W_L$, $B_j=[b_j,a_{j+1}]$. In this section, $P$ denotes a polynomial in $M$ and $\log(2L)$ with absolute positive coefficients, which may change from line to line.

\begin{lemme}[window bounds]\label{VD:lem:fen}
Let $j$ be such that $j,j+1\in W_L$ and $r_j,r_{j+1}>0$. For $k\in W_L$ and $x\in G_k$:
\begin{resultitems}
\item[\textup{(a)}] if $k\notin\{j,j+1\}$, $\ \omega_L(x,B_j)\le P(M,\log2L)\,s_k(x)\,\bk{k-j}^{-2}$;
\item[\textup{(b)}] if $|k|<L$, $\ \omega_L(x,O_L)\le P(2M,\log2L)\,s_k(x)\big(\bk{k-L}^{-1}+\bk{k+L}^{-1}\big)$;
\item[\textup{(c)}] the function $(\theta,x)\mapsto\omega_L(x,B_j)$ is continuous on the set of pairs formed by an $M$-admissible datum on $W_L$ with $r_jr_{j+1}>0$, for some $M$, and a point $x$ interior to $G_k$.
\end{resultitems}
\end{lemme}
\begin{proof}
Write $\hh^{(j)}$ for the function of Theorem~\ref{IVA:th:harm}(ii) for the observed rank $j$, and $S^{(j)},E^{(j)}$ for the corresponding solutions. The function $U$ does not depend on $j$. The function $\hh^{(j)}-\hh^{(j+1)}$ is continuous, bounded, harmonic on $U_L$, equal to $\pi$ on $B_j$ and to $0$ on the other bands. By Lemma~\ref{VD:lem:mh}(ii), it is $\pi\,\omega_L(\cdot,B_j)$.

(a) On $G_k$, $k\notin\{j,j+1\}$, the functions $H^0$ of ranks $j$ and $j+1$ coincide ($0$ if $k<j$, $\pi$ if $k>j+1$). With $S_k=E_k+\alpha_kU_k$,
\[
 \pi\,\omega_L(x,B_j)=s_k(x)\Big(E^{(j)}_k(x)-E^{(j+1)}_k(x)+\frac{U_k(x)}{\pi(j-k)(j+1-k)}\Big).
\]
By Theorem~\ref{IVA:th:res}(ii), $|E^{(j)}_k|\le P\bk{k-j}^{-2}$, $|E^{(j+1)}_k|\le P\bk{k-j-1}^{-2}\le4P\bk{k-j}^{-2}$ and $|U_k|\le P$. For $n=k-j\notin\{0,1\}$ we have
\[
 \frac{|(j-k)(j+1-k)|}{\bk{k-j}^2}
 =\frac{|n(n-1)|}{(1+|n|)^2}\ge\frac29 .
\]
Indeed, for $n\ge2$ the factors $n/(n+1)$ and $(n-1)/(n+1)$ are increasing, and their product at $n=2$ is $2/9$. For $n\le-1$ the ratio is $|n|/(1+|n|)\ge1/2$. Absorbing $9/(2\pi)$ into $P$ proves (a).

(b) Let $\tilde\theta$ be the datum obtained by replacing $\vr_{\pm L}$ with $\max(\vr_{\pm L},(4M)^{-2})$. The gaps of rank $\pm L$ widen by at most $(4M)^{-1}$ on each side. Hence $\tilde\theta$ is $2M$-admissible on $W_L$, with $r_{\pm L}>0$, and $\tilde E_L\subset E_L$, $O_L\subset\tilde E_L$. By Lemma~\ref{VD:lem:mh}(iii), $\omega_L(x,O_L)\le\tilde\omega_L(x,O_L)\le\tilde\omega_L(x,[\tilde b_L,\infty[)+\tilde\omega_L(x,]-\infty,\tilde a_{-L}])$. As above, these two harmonic measures equal $\tilde\hh^{(L)}/\pi$ and $1-\tilde\hh^{(-L)}/\pi$. On $G_k$, $|k|<L$, they equal $s_k\tilde S^{(L)}_k/\pi$ and $-s_k\tilde S^{(-L)}_k/\pi$, and Theorem~\ref{IVA:th:res}(ii) bounds them by $P(2M,\log2L)\,s_k\bk{k\mp L}^{-1}$.

(c) By the computation of (a), and on $G_j$ and $G_{j+1}$ by the same formula with the functions $H^0$, $\omega_L(x,B_j)$ is expressed through $s_k(x)$, $\arccos((t_j-x)/r_j)$ or $\arccos((t_{j+1}-x)/r_{j+1})$, and the values at $x$ of the solutions $S^{(j)}_k$, $S^{(j+1)}_k$. These solutions depend continuously on $(\theta,x)$. This is Theorem~\ref{IVA:th:der}, applied as in the proof of Lemma~\ref{IVQ:lem:phi}, with the parametrization $\vr_i=(r^0_i+\rho_i)^2$.
\end{proof}

Passing from the finite window to the full spectrum opens further gaps outside the window. We bound the change in harmonic measure by the contribution from its two ends.\par\nopagebreak[3]
\begin{lemme}[bracketing]\label{VD:lem:enc}
Let $E=\R\setminus\bigcup_{i\in\Z}]a_i,b_i[$, the gaps $G_i=[a_i,b_i]$ being ordered by their indices and disjoint, and $\cU=\C\setminus E$. Assume that the datum of ranks $|i|\le L+1$ is $M$-admissible and that $r_j,r_{j+1}>0$. For $|k|<L$ and $x\in G_k$:
\[
 \omega_L(x,B_j)\le\omega_\cU(x,B_j)\le\omega_L(x,B_j)+P(2M,\log2L)\,s_k(x)\big(\bk{k-L}^{-1}+\bk{k+L}^{-1}\big).
\]
In particular, if $k\notin\{j,j+1\}$ and $2|k|+2\le L$, $\ \omega_\cU(x,B_j)\le P(2M,\log2L)\,s_k(x)\big(\bk{k-j}^{-2}+4L^{-1}\big)$.
\end{lemme}
\begin{proof}
We apply Lemma~\ref{VD:lem:mh}(iii),(iv) with $F=E\subset F'=E_L$ and $A=B_j$. We have $F'\setminus F=\bigcup_{|i|>L}]a_i,b_i[$, contained in $O_L$ since $a_{L+1}\ge b_L+M^{-1}$ and $b_{-L-1}\le a_{-L}-M^{-1}$. We conclude by Lemma~\ref{VD:lem:fen}(b), then (a). If $2|k|+2\le L$, $\bk{k\mp L}\ge L/2$.
\end{proof}

\section{Regular potentials}
\begin{proposition}\label{VD:prop:reg}
Let $v$ be a regular potential with spectrum $E_v$, and $j$ such that $r_j,r_{j+1}>0$. With $\omega_v=\omega_{\C\setminus E_v}$, $B_j=[b_j,a_{j+1}]$ and $\epsilon_k$ the sign of $l_k$ (arbitrary if $l_k=0$), the series $\sum_k\epsilon_k\big(\omega_v(d_k,B_j)-\un_{B_j}(a_k)\big)$ converges absolutely, and
\[
 Z_j(v)\,\overline{Z_{j+1}(v)}=|Z_j(v)Z_{j+1}(v)|\,\exp\Big(\ii\pi\sum_k\epsilon_k\big(\omega_v(d_k,B_j)-\un_{B_j}(a_k)\big)\Big),\qquad|Z_j(v)|^2\ge\vr_j .
\]
\end{proposition}
\begin{proof}
Let $\hh_j,\hh_{j+1}$ be the functions of Theorem~\ref{IVN:th:limite}(ii). Their difference is continuous, bounded, harmonic on $\C\setminus E_v$, equal to $\pi$ on $B_j$ and to $0$ on the other bands. By Lemma~\ref{VD:lem:mh}(ii), $\hh_j-\hh_{j+1}=\pi\,\omega_v(\cdot,B_j)$ on $\C$, including at a point of $E_v$, where $\omega_v(z,\cdot)=\delta_z$. By Theorem~\ref{IVN:th:ident}(iii), applied to ranks $j$ and $j+1$, the series $\sum_k\epsilon_k(\hh_j(d_k)-\hh_j(a_k))$ and $\sum_k\epsilon_k(\hh_{j+1}(d_k)-\hh_{j+1}(a_k))$ converge absolutely and give the arguments of $Z_j(v)$ and $Z_{j+1}(v)$. Their difference is the series of the statement, multiplied by $\pi$. Finally $|Z_j(v)|^2=\vr_jA_j$ with $A_j=\frac2\pi\int_{-1}^1\sqrt{1-\xi^2}\,U_j\ge1$, since $U_j\ge1$ (Theorems~\ref{IVN:th:limite}(i) and~\ref{IVN:th:ident}(iii)).
\end{proof}

\section{Proof of Theorem \ref{VD:th:H0}}\label{VD:sec:proof}
\emph{Setting.} Let $h$ be the cutoff function of Part \partref{III-B} and $w_m=h(\cdot/m)\in\fW$ (Part \partref{IV-J}, §\ref{IVM:sec:filters}). The weight $w_m$ equals $1$ on $[-cm,cm]$ for a constant $c>0$. We write $u_m=u_{w_m}$, and its data carry a superscript $m$. The weight $w\equiv1$ denotes white noise. For $w\in\fW^*$, the gap datum of $u_w$ on $W_{2L}$ is $\sM^w_{2L}$-admissible, for every realization if $w\in\fW$ and almost surely if $w\equiv1$ (proof of Theorem~\ref{IVQ:th:F}(i), where $\sM^w_L$ is defined with $n_0=1$). Moreover, for all $q<\infty$, $\epsilon>0$, $\sup_{w\in\fW^*}\|\sM^w_L\|_{L^q}\le C(q,\epsilon,b,h)L^\epsilon$ (Theorem~\ref{IVM:th:fen}(iv)). By Corollary~\ref{IVE:cor:donnees}(c), $\sup_{w,k}\|r^w_k\|_{L^q}<\infty$.

\setcounter{proofstage}{0}\numberedstep \emph{Step~\theproofstage: uniform tails.} Fix $j$ and $\epsilon\in]0,\frac14[$. For $k\notin\{j,j+1\}$, let $L_k=2\bk{k-j}^2+2|j|+4$. Then $2|k|+2\le L_k$, $j,j+1\in W_{L_k}$ and $4/L_k\le2\bk{k-j}^{-2}$. Let $\Omega^w_j=\{r^w_j\,r^w_{j+1}>0\}$. By Lemma~\ref{VD:lem:enc}, on $\Omega^w_j$,
\[
 \omega_w(\mu^w_k,B^w_j)\le3\,P\big(2\sM^w_{2L_k},\log2L_k\big)\,r^w_k\,\bk{k-j}^{-2},
\]
where $\omega_w$ is the harmonic measure of the complement of the spectrum of $u_w$. By the Cauchy--Schwarz inequality and the moment bounds, the expectation of the right-hand side is at most $C\,L_k^{\epsilon}\bk{k-j}^{-2}\le C\bk j^{\epsilon}\bk{k-j}^{-2+2\epsilon}$, uniformly in $w\in\fW^*$. Hence
\begin{equation}\label{VD:eq:queue}
 \sup_{w\in\fW^*}\E\Big[\un_{\Omega^w_j}\sum_{|k|>K,\ k\notin\{j,j+1\}}\omega_w(\mu^w_k,B^w_j)\Big]\xrightarrow[K\to\infty]{}0 .
\end{equation}
For white noise, $\Omega^1_j$ is almost sure. With $\omega(\mu_j,B_j),\omega(\mu_{j+1},B_j)\le1$, this gives (i).

\numberedstep\label{VD:step:termwise} \emph{Step~\theproofstage: termwise convergence.} Fix $k$. Let us show that, as $m\to\infty$, $\un_{\Omega^m_j}\,\omega_m(\mu^m_k,B^m_j)\to\omega(\mu_k,B_j)$ in probability. Let $L\ge2|k|+2|j|+4$. By Lemma~\ref{VD:lem:enc}, for $w\in\fW^*$, on $\Omega^w_j$,
\[
 \big|\omega_w(\mu^w_k,B^w_j)-\omega^w_L(\mu^w_k,B^w_j)\big|\le4L^{-1}P\big(2\sM^w_{2L},\log2L\big)\,r^w_k=:\delta^w_L,
\]
where $\omega^w_L$ denotes harmonic measure in the window domain associated with $u_w$ and $\sup_w\E\delta^w_L\le CL^{-1+\epsilon}$. This bound is uniform in the filter, so we can first fix the window. By Theorem~\ref{IVE:th:conv} for the even weights $w_m$, and as in the proof of Theorem~\ref{IVQ:th:F}(iii), the finite family $(t^m_i,\vr^m_i)_{i\in W_{2L}}$ and the point $\mu^m_k$ converge in probability to the corresponding white-noise data.

The limiting configuration is almost surely a continuity point for the harmonic measure in question. Indeed, Part~\partref{V-B} gives $r_jr_{j+1}>0$ and places $\mu_k$ in the interior of $G_k$. Moreover $\PP(\Omega^m_j)\to1$ since $\vr^m_j\to\vr_j>0$ in probability. Lemma~\ref{VD:lem:fen}(c) now gives $\un_{\Omega^m_j}\omega^m_L(\mu^m_k,B^m_j)\to\omega_L(\mu_k,B_j)$ in probability. To remove the window, fix $\eta>0$ and write
\[
 \limsup_{m\to\infty}\PP\big(\un_{\Omega^m_j}|\omega_m(\mu^m_k,B^m_j)-\omega(\mu_k,B_j)|>\eta\big)\le\frac{2}{\eta/3}\,CL^{-1+\epsilon},
\]
and $L$ is arbitrary. Likewise $\epsilon^m_k=\operatorname{sign}l^m_k\to\sigma_k$ in probability, since $l^m_k\to l_k$ (Theorem~\ref{IVE:th:conv}) and $l_k\ne0$ almost surely (Part \partref{V-B}). Finally, on $\Omega^m_j$, $\un_{B^m_j}(a^m_k)=\un_{\{k=j+1\}}$, the gaps being ordered and $a^m_j<b^m_j$.

\numberedstep \emph{Step~\theproofstage: conclusion.} On $\Omega^m_j$ set
\[
 \Sigma_m=\sum_k\epsilon^m_k\big(\omega_m(\mu^m_k,B^m_j)-\un_{B^m_j}(a^m_k)\big),\qquad
 \Sigma=\sum_k\sigma_k\omega(\mu_k,B_j)-\sigma_{j+1}.
\]
By Step~\ref{VD:step:termwise} and \eqref{VD:eq:queue}, $\un_{\Omega^m_j}\Sigma_m\to\Sigma$ in probability. By Corollary~\ref{IVM:cor:Z}(ii), $Z_j(u_m)\to Z_j$ and $Z_{j+1}(u_m)\to Z_{j+1}$ in $L^2$. Here $Z_j(u_m)$ is the limit of the window coordinates of $u_m$, which is the coordinate of Theorem~\ref{IVN:th:ident}, the filtered noise being a trigonometric polynomial. By Proposition~\ref{VD:prop:reg}, on $\Omega^m_j$,
\[
 Z_j(u_m)\overline{Z_{j+1}(u_m)}=|Z_j(u_m)Z_{j+1}(u_m)|\,e^{\ii\pi\Sigma_m},\qquad|Z_j(u_m)|^2\ge\vr^m_j .
\]
Along a subsequence where all these convergences take place almost surely, and $\un_{\Omega^m_j}\to1$, we obtain $Z_j\overline{Z_{j+1}}=|Z_jZ_{j+1}|e^{\ii\pi\Sigma}$ and $|Z_j|^2\ge\vr_j$. Since $e^{-\ii\pi\sigma_{j+1}}=-1$, this is (iii), and (ii) follows with Part \partref{V-B}. The set of indices $j$ is countable.\hfill$\square$

\endgroup

\begingroup
\providecommand{\E}{}\renewcommand{\E}{\mathbb E}
\providecommand{\PP}{}\renewcommand{\PP}{\mathbb P}
\providecommand{\C}{}\renewcommand{\C}{\mathbb C}
\providecommand{\Z}{}\renewcommand{\Z}{\mathbb Z}
\providecommand{\R}{}\renewcommand{\R}{\mathbb R}
\providecommand{\ii}{}\renewcommand{\ii}{\mathrm i}
\providecommand{\un}{}\renewcommand{\un}{\mathbf 1}
\providecommand{\cU}{}\renewcommand{\cU}{\mathcal U}
\providecommand{\cG}{}\renewcommand{\cG}{\mathcal G}
\providecommand{\sM}{}\renewcommand{\sM}{\mathsf M}
\providecommand{\bk}{}\renewcommand{\bk}[1]{\langle#1\rangle}
\providecommand{\Hp}{}\renewcommand{\Hp}{\C_+}
\providecommand{\rd}{}\renewcommand{\rd}{\rho_{\rm d}}
\providecommand{\ri}{}\renewcommand{\ri}{\rho_{\rm c}}
\providecommand{\nd}{}\renewcommand{\nd}{n_{\rm d}}
\providecommand{\nc}{}\renewcommand{\nc}{n_{\rm c}}
\providecommand{\fd}{}\renewcommand{\fd}{f_{\rm d}}
\providecommand{\fc}{}\renewcommand{\fc}{f_{\rm c}}
\renewcommand{\Im}{\operatorname{Im}}
\renewcommand{\Re}{\operatorname{Re}}
\debutpartie{V-E}{The prescribed divisor and a Liouville principle}{1}
\noindent Suppose that two potentials have the same discriminant and the same coordinates. By (H0) the contributions of their divisors to each period agree modulo the period of the exponential. We can therefore construct a single-valued meromorphic function on their common spectral surface. A Liouville argument reduces it to an affine function of a Weyl--Floquet function.

\section{Statement}
We use the notation of Parts \partref{V-B}, \partref{V-C} and \partref{V-D}. For a realization $g$ in the good set defined in §\ref{VE:s:bon}, we write $E$ for the spectrum, $G_k=[a_k,b_k]$ for the gaps, all open, $B_k=[b_k,a_{k+1}]$ for the bands, $\cU=\C\setminus E$, $\omega$ for the harmonic measure of $\cU$, $T_r=\big(\begin{smallmatrix}a&\tilde b\\c&d\end{smallmatrix}\big)$ for the monodromy in the real basis, and $(\mu_k,\sigma_k)$ for the signed divisor. We write $\rd$ for the eigenvalue of $T$ that is analytic on $\cU$ and of modulus $<1$ off $\R$, $\ri=1/\rd$, $w=\ri-\rd$, and
\[
 \nd=\frac{\rd-d}{c},\qquad\nc=\frac{\ri-d}{c}.
\]
The points of the Riemann surface of $w$ above $\cU$ are the pairs $(\lambda,\epsilon)$, $\epsilon\in\{{\rm d},{\rm c}\}$. We attach the sheet ${\rm d}$ to the sign $\sigma=-1$ and the sheet ${\rm c}$ to $\sigma=+1$, and we write $\epsilon(\sigma)$ for this sheet. The \emph{divisor} of $g$ is $D=\{(\mu_k,\epsilon(\sigma_k)):k\in\Z\}$.

\begin{theoreme}\label{VE:th:E}
There is a Borel set $\Omega_E$, of measure $1$, contained in the set $\Omega_0$ of Part \partref{V-C}, such that: if $g,g'\in\Omega_E$ have the same discriminant and $Z_j(g)=Z_j(g')$ for every $j$, then they have the same gaps, numbered in the same way, and there exist functions $\fd,\fc$ meromorphic on $\cU$ and reals $(e_0,b)\ne(0,0)$ such that:
\begin{resultitems}
\item[\textup{(i)}] for $\epsilon\in\{{\rm d},{\rm c}\}$ and $\lambda\in\cU$, the order of $f_\epsilon$ at $\lambda$ is the number of $k$ such that $(\mu'_k,\epsilon(\sigma'_k))=(\lambda,\epsilon)$, minus the number of $k$ such that $(\mu_k,\epsilon(\sigma_k))=(\lambda,\epsilon)$;
\item[\textup{(ii)}] on $\cU$, $\fd=e_0+2b\,\nd$ and $\fc=e_0+2b\,\nc$, $\nd,\nc$ being the functions of $g$.
\end{resultitems}
\end{theoreme}

\medskip\noindent\textbf{Organization of the proof.} Section~\ref{VE:sec:mono} collects the properties of the multipliers and of the Weyl--Floquet functions $\nd$, $\nc$. Section~\ref{VE:sec:green} estimates the sum over the divisor of the Green functions $\gamma(\cdot,\mu_k)$ (Proposition~\ref{VE:prop:green}), and \S\ref{VE:s:bon} fixes the set $\Omega_E$. In \S\ref{VE:sec:construction} we construct the function $f$ with the divisor prescribed in (i). Section~\ref{VE:sec:ent} forms two combinations $\beta$ and $e$ of $\fd$ and $\fc$ that extend to entire functions (Lemma~\ref{VE:lem:ent}). The Liouville principle of \S\ref{VE:sec:liou} shows that both are constant, which gives (ii).

\section{Monodromy: multipliers, Weyl--Floquet functions, coefficient \texorpdfstring{$c$}{c}}\label{VE:sec:mono}
In this section, $g\in\Omega_0$ also belongs to the event of probability one of Theorem~\ref{VB:th:div}.
\begin{lemme}[multipliers]\label{VE:lem:mult}\leavevmode\par\nobreak
\begin{resultitems}
\item[\textup{(i)}] $\rd$ is analytic on $\cU$, $\rd(\bar\lambda)=\overline{\rd(\lambda)}$, $|\rd|<1$ on $\cU$; on a band, $\rd(x-\ii0)=\ri(x+\ii0)$, hence $w(x-\ii0)=-w(x+\ii0)$ and $\nd(x-\ii0)=\nc(x+\ii0)$.
\item[\textup{(ii)}] We have $|\ri(\lambda)|\ge e^{|\Im\lambda|}$, hence $|w(\lambda)|\ge2\sinh|\Im\lambda|$.
\item[\textup{(iii)}] The function $w^2=\Delta^2-4$ has simple zeros at the endpoints of the bands, and does not vanish elsewhere.
\end{resultitems}
\end{lemme}
\begin{proof}
(i) On $\cU$, $\Delta^2\ne4$ (Theorems~\ref{IIC:th:complexe}(iii) and~\ref{IIC:th:lacunes}(ii)), hence the two roots of $\rho^2-\Delta\rho+1$ are distinct and locally analytic. Neither has modulus $1$ on $\cU$, and $\cU$ is connected, so the choice can be made globally. The symmetry comes from $\Delta(\bar\lambda)=\overline{\Delta(\lambda)}$. On a band, $|\Delta|<2$. The roots are therefore conjugate and of modulus $1$, and $\rd(x-\ii0)=\overline{\rd(x+\ii0)}=\ri(x+\ii0)$.

(ii) Let $\Im\lambda>0$, $v$ an eigenvector of $T_r(\lambda)$ for $\ri$, $\varphi(x)=U(x,\lambda)v$ and $q(x)=\varphi^*(-\ii J)\varphi$, with $U$ from Theorem~\ref{VC:th:canon}. From $JU'=\lambda HU$ we obtain $q'=2\Im\lambda\,\varphi^*H\varphi$. Write $H=S^2$, $S$ symmetric positive definite with determinant $1$. Since $S^{-1}JS^{-1}=J$, we get $|q|=|(S\varphi)^*(-\ii J)(S\varphi)|\le|S\varphi|^2=\varphi^*H\varphi$. Moreover $G^{-T}JG^{-1}=J$, hence $q(x)=(F_r(x)v)^*(-\ii J)(F_r(x)v)$ and $q(1)=|\ri|^2q(0)$. Finally, $q(0)>0$. Indeed, by (P2), $(|\ri|^2-1)\,q(0)=\Im\lambda\int_0^1|F(x,\lambda)Pv|^2dx>0$, since $P^*\sigma_3P=2(-\ii J)$, so that $(Pv)^*\sigma_3(Pv)=2q(0)$. Then $q$ stays positive and $q'\ge2\Im\lambda\,q$, so that $|\ri|^2\ge e^{2\Im\lambda}$. The case $\Im\lambda<0$ follows by symmetry.

(iii) This is Theorem~\ref{VB:th:div}(iii) and point (i).
\end{proof}

At a Dirichlet point, the two Floquet branches play different roles. Which of the two Weyl functions has a pole there depends on the sign carried by the divisor.\par\nopagebreak[3]
\begin{lemme}[Weyl--Floquet functions]\label{VE:lem:WF}\leavevmode\par\nobreak
\begin{resultitems}
\item[\textup{(i)}] $\nd$ and $\nc$ are meromorphic on $\cU$, and $\nd-\nc=-w/c$. At a zero $\mu_k$ of $c$, $\nd$ has a simple pole if $\sigma_k=-1$ and is regular if $\sigma_k=+1$; the reverse holds for $\nc$. They have no other pole. Moreover $\nd=-N$, where $N$ is the Weyl function of Part \partref{V-C}.
\item[\textup{(ii)}] As $y\to+\infty$, $\nd(\ii y)\to-\ii$, $\nc(\ii y)\to\ii$, and $c(\ii y)/w(\ii y)\to1/(2\ii)$. As $y\to-\infty$, the limits are conjugate.
\end{resultitems}
\end{lemme}
\begin{proof}
(i) $c$ vanishes only at the $\mu_k$, simply (Theorem~\ref{VB:th:div}). At $\mu_k$, $ad=1$ and $a(\mu_k)=\rho_k=(-1)^ke^{l_k}$, hence $d(\mu_k)=(-1)^ke^{-l_k}$, while $\rd(\mu_k)=(-1)^ke^{-|l_k|}$ and $\ri(\mu_k)=(-1)^ke^{|l_k|}$. Thus $\rd-d$ vanishes at $\mu_k$ if and only if $l_k>0$, and $\ri-d$ if and only if $l_k<0$. The relation $\nd=-N$ is Theorem~\ref{VC:th:weyl}(ii).

(ii) By Theorem~\ref{VC:th:weyl}(iii), $\nd(\ii y)=-N(\ii y)\to-\ii$. Extend the noise periodically to all of $\R$ by $F(x-k,\lambda)=F(x,\lambda)T(\lambda)^{-k}$, and define $G,H,U$ as in Part \partref{V-C}. Then $H$ is continuous on $\R$, $H(0)=I$, and $JU'=\lambda HU$ on $\R$. Set $H^\flat(x)=H(-x)$ and $V(x)=U(-x,\lambda)$ for $x\ge0$. Then $JV'=(-\lambda)H^\flat V$, $V(0)=I$. The vector $V(x)u$ lies in $L^2([0,\infty[;H^\flat)$ if and only if $\int_{-\infty}^0|F_r(y,\lambda)u|^2dy<\infty$, that is, if $u$ is an eigenvector of $T_r$ for $\ri$. This vector is proportional to $(\nc,1)^T$. The Weyl function $m^\flat$ of $H^\flat$ therefore satisfies $m^\flat(-\lambda)=1/\nc(\lambda)$. Since $H^\flat$ is continuous and $H^\flat(0)=I$, Corollary 3.2 of Eckhardt--Kostenko--Teschl \cite{EKT18} gives $m^\flat(z)\to\ii$ in the sectors of $\Hp$, as in the proof of Theorem~\ref{VC:th:weyl}(iii). With $m^\flat(\bar z)=\overline{m^\flat(z)}$, we get $m^\flat(-\ii y)\to-\ii$, hence $\nc(\ii y)\to\ii$. Finally $c/w=-1/(\nd-\nc)\to-1/(-2\ii)=1/(2\ii)$.
\end{proof}

The behaviour on the imaginary axis fixes the normalization at infinity. To control growth elsewhere we express the logarithm of the modulus of $c$ in terms of its values on the real axis.\par\nopagebreak[3]
\begin{lemme}[Cartwright representation]\label{VE:lem:cart}
Assume $\int_\R\log^+|c(t)|\,(1+t^2)^{-1}dt<\infty$. There is $\sigma_c\ge0$ such that, for $x\in\R$ and $y\ne0$,
\[
 \log|c(x+\ii y)|=\sigma_c|y|+\frac{|y|}\pi\int_\R\frac{\log|c(t)|}{(t-x)^2+y^2}\,dt,
\]
the integral being absolutely convergent.
\end{lemme}
\begin{proof}
The function $c$ is entire of exponential type (Theorem~\ref{VC:th:canon}(iii)), real on $\R$, with all its zeros real. A function of exponential type such that $\int\log^+|c|/(1+t^2)<\infty$ belongs to the Cartwright class, $\int|\log|c||/(1+t^2)<\infty$, and the formula of the statement is its representation in the upper half-plane, with no Blaschke factor since the zeros are real (\cite{Lev96}, Lectures 16 and 17). The lower half-plane follows by $c(\bar\lambda)=\overline{c(\lambda)}$.
\end{proof}

\section{Green function}\label{VE:sec:green}
We use the Green function $\gamma(z,\zeta)$ of the domain $\cU$ of the Riemann sphere, whose boundary $E\cup\{\infty\}$ is not polar (\cite{Ran95}, §4.4). For $\zeta\in\cU$, $\gamma(\cdot,\zeta)$ is positive, harmonic on $\cU\setminus\{\zeta\}$, and bounded outside every neighbourhood of $\zeta$. Moreover, $\gamma(z,\zeta)+\log|z-\zeta|$ is harmonic near $\zeta$, $\gamma(z,\zeta)\to0$ as $z$ tends to a point of $E$, all points of $E$ being regular (\cite{Ran95}, Theorem 4.2.2), and $\gamma(z,\zeta)=\gamma(\zeta,z)$. We extend $\gamma(\cdot,\zeta)$ by $0$ on $E$. We shall use the extended maximum principle (\cite{Ran95}, Theorem 3.6.9), which states that a bounded harmonic function on a domain, with zero limit at every boundary point except a polar set, vanishes.

\begin{lemme}[comparisons]\label{VE:lem:comp}\leavevmode\par\nobreak
\begin{resultitems}
\item[\textup{(i)}] If $I=[p-\ell,p+\ell]\subset E$, then, for $z,\zeta\in\cU$,
\[
 \gamma(z,\zeta)\le\log\frac{2\,(2|z-p|/\ell+1)\,(2|\zeta-p|/\ell+1)\,\ell}{|z-\zeta|}.
\]
\item[\textup{(ii)}] Let $Q$ be a closed disc containing $\zeta$, $\tau$ the exit time from $\cU$ and $\varsigma$ the hitting time of $Q$. For $x\in\cU\setminus Q$, $\gamma(x,\zeta)=\E_x\big[\gamma(B_\varsigma,\zeta);\varsigma<\tau\big]\le\sup_{\partial Q}\gamma(\cdot,\zeta)\ \PP_x(\varsigma<\tau)$.
\end{resultitems}
\end{lemme}
\begin{proof}
(i) Since $\cU\subset\C\setminus I$, $\gamma\le\gamma_{\C\setminus I}$ (\cite{Ran95}, Corollary 4.4.5). By a similarity we reduce to $I=[-1,1]$. Let $\psi(\zeta)=\zeta+\sqrt{\zeta^2-1}$, which maps $\C\setminus[-1,1]$ onto $\{|s|>1\}$. Then $\gamma_{\C\setminus[-1,1]}(z,\zeta)=\log\big(|\psi(z)\overline{\psi(\zeta)}-1|/|\psi(z)-\psi(\zeta)|\big)$. We have $|\psi(\zeta)|\le2|\zeta|+1$, and, with $J(s)=\frac12(s+s^{-1})$, $J(s)-J(t)=\frac12(s-t)(1-(st)^{-1})$, so that $|z-\zeta|\le|\psi(z)-\psi(\zeta)|$.
(ii) The function $x\mapsto\E_x[\gamma(B_\varsigma,\zeta);\varsigma<\tau]$ is harmonic and bounded on $\cU\setminus Q$, with limit $\gamma(\cdot,\zeta)$ on $\partial Q$ and $0$ on $E$. The same holds for $\gamma(\cdot,\zeta)$. We conclude by the extended maximum principle, $\{\infty\}$ being polar.
\end{proof}

To relate the Green function to the phase increments of Part~\partref{V-D}, we integrate its normal derivative around a single band.\par\nopagebreak[3]
\begin{lemme}[reciprocity]\label{VE:lem:recip}
Let $\Gamma$ be a smooth Jordan curve in $\cU$, surrounding $B_j$ and no other point of $E$, positively oriented, and $\nu$ the outward normal. For $\zeta\in\cU$ outside the domain bounded by $\Gamma$,
\[
 \frac1{2\pi}\oint_\Gamma\partial_\nu\gamma(\cdot,\zeta)\,ds=\omega(\zeta,B_j).
\]
\end{lemme}
\begin{proof}
For $\zeta\in\cU$, let $\Pi(\zeta)=\frac1{2\pi}\oint_{\Gamma_\zeta}\partial_\nu\gamma(\cdot,\zeta)\,ds$, where $\Gamma_\zeta$ surrounds $B_j$ but not $\zeta$. Since the form $\partial_\nu\gamma\,ds={*d\gamma}$ is closed on $\cU\setminus\{\zeta\}$, $\Pi$ does not depend on the choice of $\Gamma_\zeta$. Locally one can fix $\Gamma_\zeta$, and $\Pi$ is harmonic, since $\gamma(z,\zeta)$ is harmonic in $\zeta$ and its derivatives in $z$ are uniformly controlled on $\Gamma_\zeta$. If $\Gamma'$ surrounds $B_j$ and $\zeta$, Stokes' formula and $\partial_r\gamma(\cdot,\zeta)\sim-1/r$ near $\zeta$ give $\Pi(\zeta)=1+\frac1{2\pi}\oint_{\Gamma'}\partial_\nu\gamma(\cdot,\zeta)\,ds$. When $\zeta$ tends to a point of $E\setminus B_j$, $\gamma(\cdot,\zeta)\to0$ uniformly near a fixed curve $\Gamma$, hence with its derivatives, and $\Pi(\zeta)\to0$. When $\zeta$ tends to an interior point of $B_j$, the second expression gives $\Pi(\zeta)\to1$. Finally $\Pi$ is bounded, $\gamma(\cdot,\zeta)$ being bounded outside a neighbourhood of $\zeta$ uniformly in $\zeta$ by symmetry. The difference $\Pi-\omega(\cdot,B_j)$ is bounded harmonic on $\cU$, with zero limit at the boundary except at the two endpoints of $B_j$ and at $\infty$. It therefore vanishes.
\end{proof}

The reciprocity formula concerns one pole at a time. Before summing over the divisor we need an integrability estimate that accounts for poles in arbitrarily distant gaps.\par\nopagebreak[3]
\begin{proposition}[Green sums]\label{VE:prop:green}
For white noise, set $\Phi(t)=\sum_k\gamma(t,\mu_k)$ for $t\in\R$. Then $\E\int_0^\pi\Phi(t)\,dt<\infty$. Moreover, almost surely, the series $\cG_0=\sum_k\gamma(\cdot,\mu_k)$ converges locally uniformly on $\cU\setminus\{\mu_k\}$, and $\cG_0(x+\ii y)=\frac{|y|}\pi\int_\R\Phi(t)\,\frac{dt}{(t-x)^2+y^2}$ for $y\ne0$.
\end{proposition}
\begin{proof}
\emph{Stationarity.} By Theorem~\ref{IIC:th:lacunes}(iv), the spectrum and the $\mu_k$ of $\theta_mg$ are those of $g$ translated by $-\pi m$, with a shift of indices. Hence $\gamma(t,\mu_k)(g)=\gamma(t-\pi k,\mu_0)(\theta_kg)$, and, since $\theta_k$ preserves $\mu$,
\[
 \E\int_0^\pi\Phi\,dt=\sum_k\E\int_0^\pi\gamma(t-\pi k,\mu_0)\,dt=\E\int_\R\gamma(t,\mu_0)\,dt=\E\sum_m\int_{G_m}\gamma(x,\mu_0)\,dx .
\]
\emph{Local constants.} For $m\in\Z$, let $L_m=2\bk m^2+6$ and $M$ the admissibility constant of the datum of ranks $|i|\le2L_m$, at most $\sM_{2L_m}$ (proof of Theorem~\ref{IVQ:th:F}(i)). Let $Q_0$ be the closed disc with center $t_0$ and radius $\rho_0=r_0+(2M)^{-1}$. It contains $G_0$, meets $\R$ in $[a_0-(2M)^{-1},b_0+(2M)^{-1}]$, and meets no other gap. Let $I_+=[b_0,b_0+M^{-1}]\subset B_0$ and $I_-=[a_0-M^{-1},a_0]\subset B_{-1}$.

\emph{Bound on $\partial Q_0$.} For $z\in\partial Q_0$, $|z-\mu_0|\ge(2M)^{-1}$. Lemma~\ref{VE:lem:comp}(i) with $I=I_+$, $\ell=(2M)^{-1}$, gives $K_0:=\sup_{\partial Q_0}\gamma(\cdot,\mu_0)\le\log\big(2(8M\rho_0+5)(8Mr_0+5)\big)\le C+4\log M$.

\emph{Lower bound.} Let $p_0=\inf_{z\in\partial Q_0}\omega(z,B_{-1}\cup B_0)$. By Lemma~\ref{VD:lem:mh}(iii), $\omega(z,I_+)$ is at least the harmonic measure of $I_+$ in the half-plane containing $z$. If $|\Im z|\ge\delta=(2M)^{-1}$, the latter is at least $\frac{2\delta}\pi|\Im z|\big/\big((|z-b_0|+2\delta)^2+|\Im z|^2\big)\ge c\,M^{-4}$, since $|z-b_0|\le2M+2$. If $|\Im z|<\delta$, $z$ is at distance at most $\delta$ from a point of $I_+$ or of $I_-$ (the circle $\partial Q_0$ cuts $\R$ at the midpoints of these intervals), and the harmonic measure of the corresponding interval is at least $\frac1\pi\arctan1=\frac14$. Hence $p_0\ge cM^{-4}$.

\emph{Distant gaps.} Let $x\in G_m$, $m\ne0$, so that $x\notin Q_0$. By Lemma~\ref{VE:lem:comp}(ii) and the strong Markov property, $\omega(x,B_{-1}\cup B_0)\ge p_0\,\PP_x(\varsigma<\tau)$, so that $\gamma(x,\mu_0)\le K_0p_0^{-1}\big(\omega(x,B_{-1})+\omega(x,B_0)\big)$. If $|m|\ge2$, Lemma~\ref{VD:lem:enc}, with $L=L_m$, gives $\omega(x,B_j)\le P(2M,\log2L_m)\,s_m(x)\,6\bk m^{-2}$ for $j\in\{-1,0\}$. If $|m|=1$, we bound these measures by $1$.

\emph{Central gap.} For $x\in G_0$, Lemma~\ref{VE:lem:comp}(i) with $I=I_+$ gives $\gamma(x,\mu_0)\le\log(2(8Mr_0+5)^2)+\log^+\big((2M|x-\mu_0|)^{-1}\big)$, so that $\int_{G_0}\gamma(x,\mu_0)dx\le2r_0\log(2(8Mr_0+5)^2)+M^{-1}$.

\emph{Sum.} The bounds obtained are polynomials in $M\le\sM_{2L_m}$, $\log L_m$ and $r_m$. By the moment bounds of Part \partref{IV-J} (Theorem~\ref{IVM:th:fen}(iv)) and of Part \partref{IV-E} (Corollary~\ref{IVE:cor:donnees}(c)), and Hölder's inequality, $\E\int_{G_m}\gamma(x,\mu_0)dx\le C_\epsilon L_m^\epsilon\bk m^{-2}\le C\bk m^{-2+2\epsilon}$ for $|m|\ge2$, and these expectations are finite for $|m|\le1$. The series converges for $\epsilon<\frac12$.

\emph{Convergence.} Almost surely, $\int_\R\Phi\,(1+t^2)^{-1}dt<\infty$. Indeed, by stationarity and the ergodic theorem (\S\ref{VE:s:bon}), the integrals of $\Phi$ over $[\pi k,\pi(k+1)]$ have bounded Cesàro means. On $\Hp$, each $\gamma(\cdot,\mu_k)$ is positive, harmonic, continuous up to $\R\setminus\{\mu_k\}$, with an integrable logarithmic singularity at $\mu_k$, and bounded at infinity. It is therefore the Poisson integral of its trace on $\R$, the boundary measure having no atom at $\mu_k$ and no linear term. By monotone convergence, $\sum_k\gamma(\cdot,\mu_k)$ is the Poisson integral of $\Phi$, finite on $\Hp$, and likewise on the lower half-plane. A series of positive harmonic functions on the connected domain $\cU\setminus\{\mu_k\}$, finite at one point, converges locally uniformly (Harnack).
\end{proof}
\section{The good set}\label{VE:s:bon}
Let $\Phi$ be as above, $X_1=\int_0^\pi\Phi$, $X_2=\sup\{\log^+\|T(\lambda)\|:0\le\Re\lambda\le\pi,\ |\Im\lambda|\le6\}$ and $X_3=\int_0^\pi|\log|c(t)||\,dt$. They are integrable, $X_1$ by Proposition~\ref{VE:prop:green}, $X_2$ by Theorem~\ref{IIA:th:transfert}(ii), and $X_3$ by Corollary~\ref{VB:cor:pb}. By stationarity (Theorems~\ref{IIC:th:rotation}(iii) and~\ref{IIC:th:lacunes}(iv); Theorem~\ref{VB:th:div}(iv)), their analogues on $[\pi k,\pi(k+1)]$ are $X_i\circ\theta_k$. The shift $\theta_1$ is ergodic (Lemma~\ref{IVQ:lem:erg}).

We write $\Omega_E$ for the set of $g$ such that: $g\in\Omega_0$ (Part \partref{V-C}); $g$ belongs to the events of probability one of Theorems~\ref{VB:th:div}, \ref{VD:th:H0} and~\ref{IVQ:th:num}; $\int\Phi(1+t^2)^{-1}<\infty$; and, for $i=1,2,3$, $\frac1n\sum_{k=0}^{n-1}X_i\circ\theta_{\pm k}$ converges to $\E X_i$. By Birkhoff's theorem, $\mu(\Omega_E)=1$. For $g\in\Omega_E$ and $i=1,2,3$,
\begin{equation}\label{VE:eq:erg}
 \sup_{n\ge1}\frac1{2n+1}\sum_{|k|\le n}X_i(\theta_kg)<\infty,\qquad X_i(\theta_kg)=o(|k|)\quad(|k|\to\infty).
\end{equation}
For a nonnegative locally integrable function $\phi$ on $\R$, we write $A(\phi)=\sup_{T\ge1}\frac1{2T}\int_{-T}^T\phi$. If $A(\phi)<\infty$ and $\int_{x-1}^{x+1}\phi=o(|x|)$, a dyadic decomposition gives, for $y\ge1$,
\begin{equation}\label{VE:eq:pois}
 \frac y\pi\int_\R\frac{\phi(t)\,dt}{(t-x)^2+y^2}\le C\,A(\phi)\Big(1+\frac{|x|}y\Big),\qquad A\Big(\frac1\pi\int_\R\frac{\phi(t)\,dt}{(t-\cdot)^2+1}\Big)\le C\,A(\phi).
\end{equation}

\section{Construction of \texorpdfstring{$f$}{f}}\label{VE:sec:construction}
Let $g,g'\in\Omega_E$ be as in Theorem~\ref{VE:th:E}. Since the discriminant is common, so is the spectrum. By Theorem~\ref{IVQ:th:num}, the numbering of the gaps, a Borel function of the discriminant, is common too. Objects attached to $g'$ carry a prime, while $\rd,\ri,w$ are common. Set
\[
 U=\tfrac12\log|c'/c|-\tfrac12\sum_k\sigma_k\gamma(\cdot,\mu_k)+\tfrac12\sum_k\sigma'_k\gamma(\cdot,\mu'_k),\qquad\cG=\tfrac12\sum_k\big(\gamma(\cdot,\mu_k)+\gamma(\cdot,\mu'_k)\big).
\]
By Proposition~\ref{VE:prop:green}, applied to $g$ and to $g'$, these series converge locally uniformly on $\cU'=\cU\setminus\{\mu_k,\mu'_k\}$, and $|U-\frac12\log|c'/c||\le\cG$.

\emph{Periods.} By relation (H0) for $g$ and $g'$ (Theorem~\ref{VD:th:H0}(iii)) and $\arg Z_j=\arg Z'_j$, for every $j$,
\begin{equation}\label{VE:eq:H0}
 \sum_k\sigma_k\,\omega(\mu_k,B_j)-\sum_k\sigma'_k\,\omega(\mu'_k,B_j)\in2\Z .
\end{equation}
Let $\Gamma_j$ be a curve as in Lemma~\ref{VE:lem:recip}, avoiding the $\mu_k,\mu'_k$. The function $c'/c$ is holomorphic and does not vanish on the domain bounded by $\Gamma_j$, hence $\oint_{\Gamma_j}{*d}\log|c'/c|=0$. By the uniform convergence of the derivatives on $\Gamma_j$, Lemma~\ref{VE:lem:recip} and \eqref{VE:eq:H0},
\[
 \oint_{\Gamma_j}{*dU}=-\pi\Big(\sum_k\sigma_k\omega(\mu_k,B_j)-\sum_k\sigma'_k\omega(\mu'_k,B_j)\Big)\in2\pi\Z .
\]
Near a point $\lambda_0\in\{\mu_k,\mu'_k\}$, $U+m\log|\lambda-\lambda_0|$ is harmonic, with
\[
 m=\tfrac12\#\{k:\mu_k=\lambda_0\}(1-\sigma_k)-\tfrac12\#\{k:\mu'_k=\lambda_0\}(1-\sigma'_k)\in\Z,
\]
the zeros of $c,c'$ being simple. The period of ${*dU}$ around $\lambda_0$ is $-2\pi m$. A loop in $\cU'$ is homologous to a finite combination of these elementary loops. There is therefore a harmonic conjugate $V$ of $U$, defined modulo $2\pi$, and $\fd=e^{U+\ii V}$ is holomorphic on $\cU'$, meromorphic on $\cU$, of order $-m$ at $\lambda_0$. Since $U(\bar\lambda)=U(\lambda)$, $\overline{\fd(\bar\lambda)}$ has the same modulus as $\fd$, hence equals it up to a constant of modulus $1$. After multiplying $\fd$ by a constant of modulus $1$, we have $\fd(\bar\lambda)=\overline{\fd(\lambda)}$. We set $\fc=(c'/c)/\fd$.

\emph{Divisor.} The order $-m$ of $\fd$ at $\lambda_0$ is indeed that of statement (i), since $1-\sigma=2$ exactly for the sheet ${\rm d}$. For $\fc$, the order of $c'/c$ at $\lambda_0$ is $\#\{\mu'_k=\lambda_0\}-\#\{\mu_k=\lambda_0\}$, and $\frac12(1+\sigma)=1-\frac12(1-\sigma)$ gives the statement for the sheet ${\rm c}$.

\emph{Gluing.} The function $U_0=U-\frac12\log|c'/c|$ is, on each half-plane, the Poisson integral of its trace on $\R$, which vanishes on $E$ (Proposition~\ref{VE:prop:green}). It is therefore continuous up to the bands, zero on them, and extends across the interior of a band by odd reflection. Thus $\fd$ has boundary values that are continuous on the interior of the bands, from each side, and $|\fd(x\pm\ii0)|^2=|c'/c|(x)$. On the band $B_j\subset\,]\mu_j,\mu_{j+1}[$, $c$ and $c'$ have the sign of $(-1)^{j+1}$ (relation~\eqref{VB:eq:ac}), hence $c'/c>0$, and
\begin{equation}\label{VE:eq:recol}
 \fc(x+\ii0)=\frac{c'/c}{\fd(x+\ii0)}=\overline{\fd(x+\ii0)}=\fd(x-\ii0)\qquad(x\in B_j).
\end{equation}

\begin{lemme}[endpoints of the bands]\label{VE:lem:bord}
Let $\Phi$ be the function of Proposition~\ref{VE:prop:green} and $\lambda_*$ an endpoint of a band. After restricting $\Omega_E$ to a set of full measure, the following holds for every $g\in\Omega_E$ and every such $\lambda_*$. The function $\Phi$ is bounded near $\lambda_*$ and tends to zero there. Consequently $\sum_k\gamma(\lambda,\mu_k)\to0$ as $\lambda\to\lambda_*$, and the same holds for $\cG$ whenever $g,g'\in\Omega_E$.
\end{lemme}
\begin{proof}
Let $G_m$ be the gap of which $\lambda_*$ is an endpoint, and $x\in G_m$. For $|k-m|\le1$, $\gamma(x,\mu_k)\to0$ as $x\to\lambda_*$, since $\lambda_*\in E$ is regular and $\mu_k\ne\lambda_*$. For $|k-m|\ge2$, the proof of Proposition~\ref{VE:prop:green}, carried out around gap $k$ instead of gap $0$, with Lemma~\ref{VD:lem:enc} for $j\in\{k-1,k\}$ and $L=2\bk{k-m}^2+2|k|+2|m|+6$, gives $\gamma(x,\mu_k)\le K'_{k}\,s_m(x)\,\bk{k-m}^{-2}$, where $K'_k$ is a polynomial in $\sM_{2L}$, $\log L$ and $r_k$. Hence $\E K'_k\le C_m\bk{k-m}^{2\epsilon}$ and $\E\sum_kK'_k\bk{k-m}^{-2}<\infty$. After restricting $\Omega_E$ by an event of probability one, the sum is finite for every $m$. Thus $\sum_{|k-m|\ge2}\gamma(x,\mu_k)\le C_m\,s_m(x)\to0$. On the bands, $\Phi=0$. Hence $\Phi$ is continuous at $\lambda_*$, with value $0$, and bounded nearby. On each half-plane, $\sum_k\gamma(\cdot,\mu_k)$ is the Poisson integral of $\Phi$, which therefore tends to $\Phi(\lambda_*)=0$.
\end{proof}
We retain this restriction of $\Omega_E$ throughout the rest of the proof and in Part~\partref{V-F}.

\section{Two entire functions}\label{VE:sec:ent}
Set, on $\cU'$,
\[
 \beta=\frac{c\,(\fc-\fd)}{2w},\qquad e=\fd-2\beta\,\nd .
\]
\begin{lemme}\label{VE:lem:ent}
$\beta$ and $e$ extend to entire functions, real on $\R$, and $e=\fc-2\beta\,\nc$ on $\cU'$. Moreover, on $\cU'$,
\[
 |\fd|,\ |\fc|\le|c'/c|^{1/2}e^{\cG},\qquad|\beta|\le\frac{|cc'|^{1/2}}{|w|}\,e^{\cG}.
\]
\end{lemme}
\begin{proof}
The identity $e=\fc-2\beta\nc$ comes from $\nd-\nc=-w/c$. The bounds come from $|U-\frac12\log|c'/c||\le\cG$ and $|\fd\fc|=|c'/c|$.

\emph{Points of the divisor.} At $\mu_k$, one of the functions $\fd,\fc$ has at most a simple pole and $c$ a simple zero. Hence $\beta$ is bounded. At $\mu'_k$, $\fd$ and $\fc$ are regular, their orders there being nonnegative (§\ref{VE:sec:construction}), and so are $\nd,\nc$ if $\mu'_k$ is not a $\mu_m$. We turn to $e$. If $\epsilon(\sigma_k)={\rm c}$, then $\fd$ and $\nd$ are regular at $\mu_k$, hence so is $e=\fd-2\beta\nd$. If $\epsilon(\sigma_k)={\rm d}$, we use $e=\fc-2\beta\nc$.

\emph{Bands.} By Lemma~\ref{VE:lem:mult}(i) and \eqref{VE:eq:recol}, $\beta(x-\ii0)=\frac{c(\fd-\fc)(x+\ii0)}{-2w(x+\ii0)}=\beta(x+\ii0)$ and $e(x-\ii0)=\fc(x+\ii0)-2\beta\nc(x+\ii0)=e(x+\ii0)$ in the interior of the bands. A function continuous across a segment and holomorphic on both sides is holomorphic there.

\emph{Endpoints of the bands.} The zeros of $c$, $c'$ lie in the interiors of the gaps. Thus $c,c',\nd$ are bounded near each endpoint $\lambda_*$. By Lemma~\ref{VE:lem:bord}, $\cG\to0$ there, while $|w|\ge C|\lambda-\lambda_*|^{1/2}$ by Lemma~\ref{VE:lem:mult}(iii). Hence $\beta,e=O(|\lambda-\lambda_*|^{-1/2})$, and the singularity is removable.

Finally, $\fd$ is real on the gaps, by symmetry and continuity, and so are $w$, $c$, $\nd$. Hence $\beta$ and $e$ are real on $\R$.
\end{proof}

\section{Growth estimates and a Liouville principle}\label{VE:sec:liou}
We need to show that two entire functions arising from the divisor are constant. The information available on the imaginary axis and on the two horizontal lines at height $\pm1$ is of a different nature. The following lemma combines these estimates.
\begin{lemme}[Liouville]\label{VE:lem:liou}
Let $\phi$ be entire of exponential type. Assume that\[\limsup_{y\to\pm\infty}\frac{\log|\phi(\ii y)|}{|y|}\le0,\] and that $A_\pm=A\big(\log^+|\phi(\cdot\pm\ii)|\big)<\infty$. Then $\phi$ is constant.
\end{lemme}
\begin{proof}
If $\phi\equiv0$, there is nothing to prove. Otherwise, let $\psi(t)=\log^+|\phi(t+\ii)|$. By dyadic decomposition, $\int\psi(1+t^2)^{-1}<\infty$. The function $z\mapsto\phi(z+\ii)$, of exponential type in $\Hp$, therefore satisfies (\cite{Koo88}, Chapter III; \cite{Lev96}, Lecture 16)
\[
 \log|\phi(x+\ii+\ii y)|\le\sigma y+\frac y\pi\int_\R\frac{\psi(t)\,dt}{(t-x)^2+y^2},\qquad\sigma=\limsup_{y\to\infty}\frac{\log|\phi(\ii y)|}y\le0 .
\]
Since $\sigma\le0$, the first inequality \eqref{VE:eq:pois}, whose proof here uses only $A(\psi)<\infty$ (one takes $y\ge|x|$), bounds $|\phi|$ by $e^{2CA_+}$ on $\{\Im z\ge|\Re z|+1\}$. The same holds on $\{\Im z\le-|\Re z|-1\}$. The sectors $\{|\arg(z+1)|<\pi/4\}$ and $\{|\arg(1-z)|<\pi/4\}$, of opening $\pi/2$, have their sides in these regions or in the segment $[-\ii,\ii]$ and its compact neighbourhoods. Thus $\phi$ is bounded on their boundary and of exponential type, hence bounded by the Phragmén--Lindelöf principle (\cite{Lev96}, Lecture 6). The four regions cover $\C$. Hence $\phi$ is bounded, and therefore constant.
\end{proof}

To apply this principle we still have to verify exponential type. Our bounds involve a denominator that may vanish, so we first remove its effect on the growth estimate.\par\nopagebreak[3]
\begin{lemme}[exponential type]\label{VE:lem:type}
Let $\phi$ be entire. Assume that, outside a closed set of measure zero, $\log|\phi|\le\psi_+-\kappa\log|h|$, where $\kappa>0$, $h$ is entire of exponential type with $\log|h(\lambda)|\ge-C(1+|\lambda|)$ for $|\Im\lambda|\ge5$, and $\psi_+\ge0$ satisfies $\int_{D(\lambda,4)}\psi_+\le C(1+|\lambda|)$ for every $\lambda\in\C$. Then $\phi$ is of exponential type.
\end{lemme}
\begin{proof}
Let $\lambda_0\in\C$, and $\lambda_1=\lambda_0\pm5\ii$, the sign being that of $\Im\lambda_0$ (or $+$), so that $|\Im\lambda_1|\ge5$ and $D(\lambda_0,4)\subset D(\lambda_1,9)$. By subharmonicity of $\log|\phi|$ and of $\log|h|$,
\[
 16\pi\log|\phi(\lambda_0)|\le\int_{D(\lambda_0,4)}\psi_++\kappa\int_{D(\lambda_1,9)}(-\log|h|)+\kappa\int_{D(\lambda_1,9)}\log^+|h|,
\]
since $\int_D(-\log|h|)\le\int_{D'}(-\log|h|)+\int_{D'\setminus D}\log^+|h|$ for $D\subset D'$. The first term is $O(1+|\lambda_0|)$. The second is at most $-81\pi\kappa\log|h(\lambda_1)|\le C(1+|\lambda_0|)$. The third is $O(1+|\lambda_0|)$, since $h$ is of exponential type.
\end{proof}

\begin{proof}[Proof of Theorem~\ref{VE:th:E}]
Let $g,g'\in\Omega_E$ be as in the statement, and $f$ the function constructed in §\ref{VE:sec:construction}, which gives (i). Write $\Phi,\Phi'$ for the functions of Proposition~\ref{VE:prop:green} for $g$ and $g'$, and $\bar\Phi=\frac12(\Phi+\Phi')$. Thus $\cG(x+\ii y)=\frac{|y|}\pi\int\bar\Phi(t)\,dt/((t-x)^2+y^2)$ for $y\ne0$. By \eqref{VE:eq:erg}, $A(\bar\Phi)<\infty$ and $\int_{x-1}^{x+1}\bar\Phi=o(|x|)$. The same holds for $\phi_c=|\log|c||+|\log|c'||$ on $\R$, and for $\sup_{|s|\le6}\log^+\|T(t+\ii s)\|$, with the prime. The following estimates hold for $g$ and $g'$.
\begin{itemize}
\item[(a)] By \eqref{VE:eq:pois}, $\cG(x+\ii y)\le C(1+|x|)$ for $|y|\ge1$, $A(\cG(\cdot\pm\ii))<\infty$, and $\cG(\ii y)$ is bounded.
\item[(b)] By Lemma~\ref{VE:lem:cart} and \eqref{VE:eq:pois}, $\log|c(x+\ii y)|\ge-C(1+|x|)$ for $|y|\ge1$, and $A(\log^-|c(\cdot\pm\ii)|)<\infty$.
\item[(c)] We have $\log^+\|T(\lambda)\|\le C(1+|\lambda|)$ (Theorem~\ref{VC:th:canon}(iii)), and $A(\log^+\|T(\cdot\pm\ii)\|)<\infty$.
\item[(d)] For $\lambda\in\C$, $\int_{D(\lambda,4)}\cG\le C(1+|\lambda|)$. If $|\Im\lambda|\ge5$, this comes from (a). Otherwise $D(\lambda,4)\subset D(x,9)$, $x=\Re\lambda$, and $\int_{D(x,9)}\cG\le C\int\bar\Phi(t)(1+(t-x)^2)^{-1}dt\le C(1+|x|)$, since $\int_{D(x,9)}\frac{|y|\,dx'\,dy}{\pi((t-x')^2+y^2)}\le C(1+(t-x)^2)^{-1}$, and by \eqref{VE:eq:erg}.
\end{itemize}

\emph{Constancy of $\beta$.} We verify the three hypotheses of the Liouville lemma in turn. First, Lemma~\ref{VE:lem:ent} gives $\log|\beta|\le\frac12\log^+|c|+\frac12\log^+|c'|+\cG-\frac12\log|\Delta^2-4|$ away from the bands and the divisor. We apply Lemma~\ref{VE:lem:type} with $h=\Delta^2-4$ and $\kappa=\frac12$. Its lower bound holds because $\log|h|=2\log|w|\ge2\log(2\sinh5)$ whenever $|\Im\lambda|\ge5$, by Lemma~\ref{VE:lem:mult}(ii). Together with (a), (c) and (d), this shows that $\beta$ is of exponential type.

On the imaginary axis, Lemma~\ref{VE:lem:WF}(ii) gives $|cc'|^{1/2}/|w|\to\frac12$, while $\cG(\ii y)$ stays bounded. Thus $|\beta(\ii y)|$ remains bounded as $y\to\pm\infty$. Finally, on the two lines $\Im\lambda=\pm1$ we have $|w|\ge2\sinh1$, so (a) and (c) give $A(\log^+|\beta(\cdot\pm\ii)|)<\infty$. Lemma~\ref{VE:lem:liou} implies that $\beta$ is a real constant $b$.

\emph{Constancy of $e$.} We now know the coefficient of the Weyl--Floquet function. It remains to show that the difference $e=\fd-2b\,\nd$ on $\cU'$ is constant. The bounds $|\nd|\le(1+\|T\|)/|c|$ and $|\fd|\le|c'|^{1/2}|c|^{-1/2}e^{\cG}$ give
\[
 \log|e|\le C+\log(1+\|T\|)+\tfrac12\log^+|c'|+\log^+|c|+\cG-\log|c|,
\]
since $\max(-\frac12\log|c|,-\log|c|)\le\log^+|c|-\log|c|$. By (a)--(d), Lemma~\ref{VE:lem:type} applies with $h=c$ and $\kappa=1$, so $e$ is of exponential type.

To control the imaginary axis, note that $|c'/c|(\ii y)\to1$ by Lemma~\ref{VE:lem:WF}(ii). Since $\cG(\ii y)$ stays bounded, so does $\fd(\ii y)$. Together with $\nd(\ii y)\to\mp\ii$ this bounds $|e(\ii y)|$ as $y\to\pm\infty$. On the horizontal lines $\Im\lambda=\pm1$ the preceding logarithmic estimate and (a)--(c) give $A(\log^+|e(\cdot\pm\ii)|)<\infty$. Lemma~\ref{VE:lem:liou} now shows that $e$ is a real constant $e_0$.

Thus $\fd=e_0+2b\nd$ on the first sheet. Lemma~\ref{VE:lem:ent} gives $\fc=e_0+2b\nc$ on the second sheet with the same two constants. Finally $(e_0,b)\ne(0,0)$ since $\fd=e^{U+\ii V}$ is nonzero on $\cU'$.
\end{proof}

\endgroup

\begingroup
\providecommand{\E}{}\renewcommand{\E}{\mathbb E}
\providecommand{\PP}{}\renewcommand{\PP}{\mathbb P}
\providecommand{\C}{}\renewcommand{\C}{\mathbb C}
\providecommand{\Z}{}\renewcommand{\Z}{\mathbb Z}
\providecommand{\R}{}\renewcommand{\R}{\mathbb R}
\providecommand{\Q}{}\renewcommand{\Q}{\mathbb Q}
\providecommand{\N}{}\renewcommand{\N}{\mathbb N}
\providecommand{\F}{}\renewcommand{\F}{\mathcal F}
\providecommand{\ii}{}\renewcommand{\ii}{\mathrm i}
\providecommand{\cU}{}\renewcommand{\cU}{\mathcal U}
\providecommand{\cG}{}\renewcommand{\cG}{\mathcal G}
\providecommand{\cS}{}\renewcommand{\cS}{\mathcal S}
\providecommand{\sM}{}\renewcommand{\sM}{\mathsf M}
\providecommand{\bk}{}\renewcommand{\bk}[1]{\langle#1\rangle}
\providecommand{\vr}{}\renewcommand{\vr}{\varrho}
\providecommand{\rd}{}\renewcommand{\rd}{\rho_{\rm d}}
\providecommand{\ri}{}\renewcommand{\ri}{\rho_{\rm c}}
\providecommand{\nd}{}\renewcommand{\nd}{n_{\rm d}}
\providecommand{\nc}{}\renewcommand{\nc}{n_{\rm c}}
\providecommand{\fd}{}\renewcommand{\fd}{f_{\rm d}}
\providecommand{\fc}{}\renewcommand{\fc}{f_{\rm c}}
\renewcommand{\Im}{\operatorname{Im}}
\renewcommand{\Re}{\operatorname{Re}}
\debutpartie{V-F}{Equivariance and measurable reconstruction}{1}
\noindent If the affine function of Part~\partref{V-E} is constant, the two divisors coincide. Otherwise we shall see that they differ by a rotation of the potential. A single nonzero coordinate determines the angle, which may depend on both potentials. We therefore use the rotation-invariant set of Part~\partref{V-C} and choose a version of that coordinate equivariant under all rotations at once. The Lusin--Souslin theorem then gives a measurable inverse.

\section{Statement}
Let $(I_a)_{a\in\N}$ enumerate the discriminant values $\Delta(\lambda)$, $\lambda\in\mathbb Q$, and the gap data $t_i,\vr_i$, $i\in\Z$, as in Theorem~\ref{IVQ:th:ST}. Write
\[
  \mathcal F_{I,Z}=\sigma(I_a,Z_j\colon a\in\N,\,j\in\Z),\qquad
  \cS=\{I_a:a\in\N\}\cup\{Z_j,\Lambda_j:j\in\Z\}.
\]
\begin{theoreme}[completeness]\label{VF:th:C}
For every $k\in\Z$, $g_k$ agrees $\mu$-almost surely with a $\mathcal F_{I,Z}$-measurable function. Thus hypothesis \textup{(C)} of Part~\partref{I} holds.
\end{theoreme}

Completeness is the last hypothesis needed for convergence at deterministic times. The spectral part of the proof thus has the following consequence for the original Fourier modes.\par\nopagebreak[3]
\begin{corollaire}
Hypotheses \textup{(S)}, \textup{(T)} and \textup{(C)} hold for $\cS$. Theorems~\ref{I:th:conv} and~\ref{I:th:flot} apply: the Galerkin approximations $u^m_k(t)$ converge in $L^2$, uniformly on bounded time intervals, to a limit flow $\Phi(t)$ which preserves white-noise measure and acts as a rotation in the coordinates $Z_j$.
\end{corollaire}
Hypothesis (E), which gives the convergence of trajectories (Theorem~\ref{I:th:traj} and Theorem~\ref{I:th:flot}(iv)), is established in Part \partref{VI} (Corollary~\ref{VID:cor:E}).

\section{Equivariance of the zeroth coordinate}
\begin{lemme}[equivariance]\label{VF:lem:equi}\leavevmode\par\nobreak
\begin{resultitems}
\item[\textup{(i)}] For every $\alpha\in\R$, $Z_0(e^{\ii\alpha}g)=e^{\ii\alpha}Z_0(g)$ almost surely.
\item[\textup{(ii)}] Let $I$ be the set of $g$ such that $\int_0^{2\pi}|Z_0(e^{\ii\beta}g)|\,d\beta<\infty$, and $Z^*_0(g)=\frac1{2\pi}\int_0^{2\pi}e^{-\ii\beta}Z_0(e^{\ii\beta}g)\,d\beta$ on $I$, $Z^*_0=0$ elsewhere. Then $I$ is a Borel set of measure $1$, invariant under rotations; $Z^*_0(e^{\ii\alpha}g)=e^{\ii\alpha}Z^*_0(g)$ for every $g\in I$ and every $\alpha$; and $Z^*_0=Z_0$ almost surely.
\end{resultitems}
\end{lemme}
\begin{proof}
(i) Let $w_m$ be the filters of Part \partref{V-D} (§\ref{VD:sec:proof}) and $u_m=u_{w_m}(g)$, a trigonometric polynomial. Then $u_{w_m}(e^{\ii\alpha}g)=e^{\ii\alpha}u_m$. By Theorem~\ref{IVO:th:rot}(ii), $\frac d{d\alpha}Z_0(e^{\ii\alpha}v)=dZ_0(e^{\ii\alpha}v)[\ii e^{\ii\alpha}v]=\ii Z_0(e^{\ii\alpha}v)$ for $v$ a trigonometric polynomial, hence $Z_0(e^{\ii\alpha}v)=e^{\ii\alpha}Z_0(v)$. By Corollary~\ref{IVM:cor:Z}(ii), $Z_0(u_m)\to Z_0$ in $L^2$. Since the rotation preserves $\mu$, $Z_0(u_{w_m}(e^{\ii\alpha}\cdot))\to Z_0(e^{\ii\alpha}\cdot)$ in $L^2$. This proves (i).

(ii) The map $(g,\beta)\mapsto Z_0(e^{\ii\beta}g)$ is Borel, and $\E\int_0^{2\pi}|Z_0(e^{\ii\beta}g)|\,d\beta=2\pi\E|Z_0|<\infty$. Hence $I$ is Borel of measure $1$, and it is invariant since the integral over a period does not change under translation of $\beta$. For $g\in I$, the change of variables $\beta\mapsto\beta-\alpha$ gives the equivariance. By (i) and Fubini, for almost every $g$, $Z_0(e^{\ii\beta}g)=e^{\ii\beta}Z_0(g)$ for almost every $\beta$, and then $Z^*_0(g)=Z_0(g)$.
\end{proof}

\section{Poles of the Weyl--Floquet functions}
In this section, $h\in\Omega_0$ (Part \partref{V-C}), and we assume that $h$ has the same discriminant as a realization $g\in\Omega_E$. We take up the notation $E$, $\cU$, $\rd$, $\ri$ of Part \partref{V-E}, and we write $a^h,c^h,d^h$ for the coefficients of $T_r(h)$ and $n^h_\epsilon=(\rho_\epsilon-d^h)/c^h$, $\epsilon\in\{{\rm d},{\rm c}\}$.
\begin{lemme}\label{VF:lem:poles}
The zeros of $c^h$ are real, simple, and contained in $\{|\Delta|\ge2\}$. If $s\in\cU$ is a zero of $c^h$, then $a^h(s)\in\{\rd(s),\ri(s)\}$, these two values are distinct, and $n^h_\epsilon$ has a simple pole at $s$ if and only if $a^h(s)=\rho_\epsilon(s)$. The functions $n^h_\epsilon$ have no other pole in $\cU$.
\end{lemme}
\begin{proof}
By Theorem~\ref{VC:th:weyl}(i), the zeros of $c^h$ are real and simple, and $a^hd^h=1$ at such a zero $s$. Then $T(s)e_0=a^h(s)e_0$ with $a^h(s)$ real, hence $\Delta(s)=a^h(s)+1/a^h(s)$ and $|\Delta(s)|\ge2$. If $s\in\cU$, $|\Delta(s)|>2$, the roots $\rd(s)\ne\ri(s)$ of $\rho^2-\Delta\rho+1$ are $a^h(s)$ and $d^h(s)=1/a^h(s)$, and $\rho_\epsilon-d^h$ vanishes at $s$ only if $\rho_\epsilon(s)=d^h(s)$.
\end{proof}
Thus, if the zeros of $c^h$ lie in $\cU$, the set of pairs $\{(s,a^h(s)):c^h(s)=0\}$ can be read off the poles, since it is $\{(s,\rho_\epsilon(s)):n^h_\epsilon\text{ has a pole at }s\}$.

\section{Proof of Theorem \ref{VF:th:C}}
We now have a version of one coordinate that transforms correctly under every constant phase rotation. We first use it to prove injectivity on a Borel set of full measure and then pass from injectivity to measurability of the inverse.

Replace $Z_0$ by $Z^*_0$ in $\cS$ and denote the resulting family by $\cS^*$. Write $\Omega^*$ for the set of all $g\in\Omega_E\cap I$ on which $Z^*_0(g)=Z_0(g)$. This is a Borel set of measure $1$.

\emph{Injectivity.} Suppose that $g,g'\in\Omega^*$ satisfy $\cS^*(g)=\cS^*(g')$. Their discriminants agree on $\Q$, hence everywhere by continuity and analyticity. Their coordinates $Z_j$ agree for $j\ne0$, and $Z_0(g)=Z^*_0(g)=Z^*_0(g')=Z_0(g')$. We may therefore apply Theorem~\ref{VE:th:E} to obtain the pair $(e_0,b)\ne(0,0)$ and the meromorphic function $f$.

\emph{The constant case.} If $b=0$, then $\fd=\fc=e_0\ne0$ has neither zeros nor poles. By assertion (i) of the theorem, at every $\lambda\in\cU$ and on each sheet $\epsilon$ the two lists $(\mu_k,\epsilon(\sigma_k))$ and $(\mu'_k,\epsilon(\sigma'_k))$ contain $(\lambda,\epsilon)$ with the same multiplicity. But $\mu_k$ and $\mu'_k$ lie in the same gap $G_k$, which contains exactly one point of each divisor. Hence $\mu'_k=\mu_k$ and $\sigma'_k=\sigma_k$ for all $k$. Corollary~\ref{VC:cor:recup} gives $g=g'$.

\emph{The nonconstant case.} Suppose $b\ne0$. We seek a rotation of the first potential whose signed divisor agrees with that of the second. Set $r=(e_0^2+4b^2)^{1/2}$ and choose $a\in\R$ with $\cos a=e_0/r$ and $\sin a=2b/r\ne0$. Put $\alpha=2a$ and $h=e^{\ii\alpha}g$. We have $h\in\Omega_0$ by rotation invariance of the set in Theorem~\ref{VC:th:recup}.

By Theorem~\ref{VC:th:version}(iii) and Lemma~\ref{VC:lem:base}(ii), $T_r(h)=e^{aJ}T_r(g)e^{-aJ}$. On $\cU$ the two monodromies have the same distinct eigenvalues $\rd\ne\ri$. Wherever $n_\epsilon$ is finite, $(n_\epsilon,1)^T$ is an eigenvector of $T_r(g)$ for $\rho_\epsilon$. Consequently $e^{aJ}(n_\epsilon,1)^T=(n_\epsilon\cos a-\sin a,\ n_\epsilon\sin a+\cos a)^T$ is an eigenvector of $T_r(h)$. Taking the ratio of its components gives
\[
 n^h_\epsilon=\frac{n_\epsilon\cos a-\sin a}{n_\epsilon\sin a+\cos a}\qquad\text{on }\cU,
\]
as an identity of meromorphic functions. At a pole of $n_\epsilon$ the transformed function $n^h_\epsilon$ takes the finite value $\cot a$. The numerator and denominator cannot vanish together, so the poles of $n^h_\epsilon$ in $\cU$ are exactly the zeros of $n_\epsilon\sin a+\cos a=f_\epsilon/r$.

By Theorem~\ref{VE:th:E}, $f_\epsilon=e_0+2bn_\epsilon$ has a pole at every point of $D$ on sheet $\epsilon$ because $b\ne0$. Thus no point of the original divisor can cancel a zero in the prescribed divisor difference. By assertion (i) of the theorem the zeros are simple and occur precisely at the points $\mu'_k$ with $\epsilon(\sigma'_k)=\epsilon$.

\emph{Exclusion of band endpoints.} The pole calculation takes place off the spectrum. To use it for the full divisor we must show that every zero of $c^h$ belongs to $\cU$. By Lemma~\ref{VF:lem:poles} any zero $s\notin\cU$ would have to be a band endpoint $\lambda_*$ with $a^h(s)=d^h(s)=\pm1$. Near $\lambda_*$ we have $\rd-d^h=\frac12(a^h-d^h-w)$. Here $a^h-d^h$ is analytic and vanishes at $\lambda_*$, while $|w|\ge C|\lambda-\lambda_*|^{1/2}$ by Lemma~\ref{VE:lem:mult}(iii). Thus the square-root term dominates the analytic one. Since $c^h(\lambda)=O(|\lambda-\lambda_*|)$, we obtain $|n^h_{\rm d}|\to\infty$. The fractional linear identity then forces $\fd=r(\cos a+\nd\sin a)\to0$ as $\lambda\to\lambda_*$ within $\cU$.

This is impossible. Indeed, $|\fd|\ge|c'/c|^{1/2}e^{-\cG}$, and the right-hand side stays bounded away from zero because $c,c'$ are nonzero at $\lambda_*$ and $\cG\to0$ by Lemma~\ref{VE:lem:bord}.

We can now apply Lemma~\ref{VF:lem:poles} to both $h$ and $g'$. The pole calculation gives
\[
 \{(s,a^h(s)):c^h(s)=0\}=\{(\mu'_k,\rho_{\epsilon(\sigma'_k)}(\mu'_k)):k\in\Z\}=\{(s,a'(s)):c'(s)=0\}.
\]
\emph{Determination of the rotation.} By Theorem~\ref{VC:th:recup} we have $g'=h=e^{\ii\alpha}g$. Lemma~\ref{VF:lem:equi}(ii) now gives $Z_0(g')=Z^*_0(e^{\ii\alpha}g)=e^{\ii\alpha}Z^*_0(g)=e^{\ii\alpha}Z_0(g)$. But $Z_0(g')=Z_0(g)$, and $|Z_0(g)|\ge r_0>0$ by Theorem~\ref{VD:th:H0}(ii). Dividing by this nonzero coordinate yields $e^{\ii\alpha}=1$. This contradicts $\sin(\alpha/2)=\sin a\ne0$, ruling out the nonconstant case.

\emph{Measurability of the inverse.} Since $\Omega=\C^\Z$ is Polish and $\cS^*$ consists of countably many Borel functions, the associated map $\Omega\to\R^\N$ is Borel. We have proved injectivity on the Borel set $\Omega^*$. By the Lusin--Souslin theorem (\cite{Kec95}, Theorem~15.1 and Corollary~15.2), the image $\cS^*(\Omega^*)$ is Borel and so is the inverse $\Psi:\cS^*(\Omega^*)\to\Omega^*$. Extend $\Psi$ by the zero configuration outside this image. For $g\in\Omega^*$ we then have $g_k=\pi_k\circ\Psi\circ\cS^*(g)$. Thus $g_k$ agrees on $\Omega^*$ with a $\sigma(\cS^*)$-measurable function. Finally $Z^*_0=Z_0$ almost surely, so every $\sigma(\cS^*)$-measurable function has a $\sigma(\cS)$-measurable version.

The frequencies carry no additional information. Indeed, set $X=(\Delta(\lambda))_{\lambda\in\mathbb Q}$. By Theorem~\ref{IVQ:th:num} and Corollary~\ref{IVQ:cor:F},
\[
  \Lambda_j=F^\Lambda_j(X)+\frac{2\pi^2q^2}{3}
  \qquad \mu\text{-almost surely},
\]
where $F^\Lambda_j$ is Borel. Each component of $X$ is one of the $I_a$. Since there are only countably many indices $j$, all frequencies can be replaced simultaneously by these $\mathcal F_{I,Z}$-measurable versions on one event of full measure. Thus $\sigma(\cS)$ and $\mathcal F_{I,Z}$ agree modulo $\mu$-null sets, and we obtain the required version of $g_k$.\hfill$\square$

\medskip\noindent\textbf{From the inverse to the flow.}
We can now return to the comparison in Part~\partref{I}. The approximation of $g_k$ there can be chosen once for the whole time interval, since the maps acting on it are unitary. This gives convergence in mean square uniformly over deterministic times. To pass to the supremum along each trajectory we still have to control what happens between the points of a time grid. This last question takes us back to the Galerkin equation.
\endgroup

\groupetoc{VI}{Equicontinuity: hypothesis (E)}
\begingroup
\providecommand{\E}{}\renewcommand{\E}{\mathbb E}
\providecommand{\C}{}\renewcommand{\C}{\mathbb C}
\providecommand{\R}{}\renewcommand{\R}{\mathbb R}
\providecommand{\Z}{}\renewcommand{\Z}{\mathbb Z}
\providecommand{\ii}{}\renewcommand{\ii}{\mathrm i}
\providecommand{\nn}{}\renewcommand{\nn}[1]{\|#1\|}
\providecommand{\abs}{}\renewcommand{\abs}[1]{\lvert#1\rvert}
\providecommand{\cD}{}\renewcommand{\cD}{\mathcal D}
\debutpartie{VI-A}{Reduction to a high-frequency tail estimate}{1}
\noindent We return to the Fourier modes. To control a short increment we divide the drift at an intermediate frequency $K$. Stationarity bounds the low modes directly. For the remaining modes we need a bound on the time integral that improves as $K$ grows, uniformly in the Galerkin cutoff. We first show precisely how such a bound implies (E).

\section{The profile and the high-frequency tail}
We use the notation of Part \partref{I}: $g=(g_k)_{k\in\Z}$ follows the white-noise law $\mu$, $u^m_k(t)=(\Phi_m(t)g)_k$ is mode $k$ of the solution of the Galerkin system of rank $m$ (equation~\eqref{I:eq:gal}), and $q>0$ is the coupling. Recall that $u^m_k(t)=g_k$ for $\abs k>m$.

\subsection{The profile and the truncated drift}
The \emph{profile} is $v^m_k(t)=e^{-\ii k^2t}u^m_k(t)$. For $K\ge0$ and $\abs k\le K$, set
\[
 \cD_K(k)=\big\{(a,b)\in\Z^2:\ ab\ne0,\ \abs{k-a},\ \abs{k-b},\ \abs{k-a-b}\le K\big\},
\]
and, for $s\in\R$ and $z\in\C^{\Z}$,
\begin{equation}\label{VIA:eq:derive}
 B^K_k(s,z)=\ii q\Big[\sum_{(a,b)\in\cD_K(k)}e^{-2\ii abs}\,z_{k-a}\,\overline{z_{k-a-b}}\,z_{k-b}-\abs{z_k}^2z_k\Big].
\end{equation}
\begin{lemme}\label{VIA:lem:profil}
For $\abs k\le m$, $\dot v^m_k(t)=B^m_k(t,v^m(t))$.
\end{lemme}
\begin{proof}
In the proof of Theorem~\ref{IIIA:th:fock}, the Galerkin nonlinearity is written as $N^m_k(u)=\sum'u_{k_1}\overline{u_{k_2}}u_{k_3}-\abs{u_k}^2u_k$, the sum running over $k_1-k_2+k_3=k$, $\abs{k_i}\le m$, $k_2\notin\{k_1,k_3\}$. With $k_1=k-a$, $k_3=k-b$, $k_2=k-a-b$, the condition $k_2\notin\{k_1,k_3\}$ reads $ab\ne0$. By equation~\eqref{I:eq:galk}, $\dot v_k=e^{-\ii k^2t}(\dot u_k-\ii k^2u_k)=\ii q\,e^{-\ii k^2t}N^m_k(u)$, and $u_j=e^{\ii j^2t}v_j$. The phase of a monomial is $e^{\ii t[(k-a)^2-(k-a-b)^2+(k-b)^2-k^2]}=e^{-2\ii abt}$, and that of the diagonal term is $1$.
\end{proof}
For $K\le m$ and $\abs k\le K$, we write
\[
 I^{m,K}_k(t)=\int_0^t\big[B^m_k(s,v^m(s))-B^K_k(s,v^m(s))\big]\,ds
\]
for the integrated nonlinearity of the interactions involving at least one frequency of modulus greater than $K$. The diagonal term cancels.

\subsection{The two statements}
\begin{theoreme}[tail estimate]\label{VIA:th:queue}
There is $\gamma\in(0,1]$ with the following property. For all $p\in[2,\infty)$ and $T<\infty$, there exist $K_0\ge1$ and $C$, depending on $p$, $T$ and $q$, such that
\[
 \sup_{0\le t\le T}\nn{I^{m,K}_k(t)}_{L^p}\le C\,K^{-\gamma}\qquad\text{for all }K\ge K_0,\ m\ge K,\ \abs k\le\sqrt K .
\]
\end{theoreme}
This theorem is proved in Parts \partref{VI-B} to \partref{VI-D}, with $\gamma=1/5$ (Proposition~\ref{VID:prop:queue}).

\begin{theoreme}[equicontinuity]\label{VIA:th:E}
Assume Theorem~\ref{VIA:th:queue}, and let $\theta=\gamma/(1+\gamma)$. For all $k\in\Z$ and $T<\infty$, there is $C$ such that, for every $m\ge0$ and every $a\in(0,1]$,
\[
 \E\sup_{\substack{s,t\in[-T,T]\\\abs{t-s}\le a}}\big|u^m_k(t)-u^m_k(s)\big|^2\le C\,a^{\theta}.
\]
In particular hypothesis \textup{(E)} of Part \partref{I} holds. With $\gamma=1/5$, $\theta=1/6$.
\end{theoreme}

\section{Three lemmas}
\begin{lemme}[stationarity]\label{VIA:lem:stat}
Let $m\ge0$.
\begin{resultitems}
\item[\textup{(i)}] For every $s\in\R$, the family $v^m(s)=(v^m_j(s))_{j\in\Z}$ has law $\mu$.
\item[\textup{(ii)}] For all $k$ and $T$, the processes $(u^m_k(t+T))_{t\in[-T,T]}$ and $(u^m_k(t))_{t\in[-T,T]}$ have the same law.
\item[\textup{(iii)}] The paths $t\mapsto u^m_k(t)$ and $t\mapsto v^m_k(t)$ are continuous.
\end{resultitems}
\end{lemme}
\begin{proof}
(i) By Lemma~\ref{I:lem:flot}(ii), $\Phi_m(s)g$ has law $\mu$. We pass to the profile by multiplying each coordinate $j$ by $e^{-\ii j^2s}$, which preserves the law of a family of independent standard complex Gaussians.

(ii) By the flow property, $u^m_k(t+T)(g)=(\Phi_m(t)\Phi_m(T)g)_k=u^m_k(t)(\Phi_m(T)g)$. The process on the left is therefore the one on the right composed with $\Phi_m(T)$, which preserves $\mu$.

(iii) These are solutions of a system of ordinary differential equations (Lemma~\ref{I:lem:flot}(i)).
\end{proof}

Stationarity reduces the estimate of the drift at any given time to a Gaussian moment calculation. We retain the dependence on the cutoff in order to choose it later as a function of the time increment.\par\nopagebreak[3]
\begin{lemme}[truncated drift]\label{VIA:lem:derive}
For $p\ge2$, $0\le K\le m$, $\abs k\le K$ and $s\in\R$,
\[
 \nn{B^K_k(s,v^m(s))}_{L^p}\le6\,q\,(p-1)^{3/2}(K+1).
\]
\end{lemme}
\begin{proof}
By Lemma~\ref{VIA:lem:stat}(i), $B^K_k(s,v^m(s))$ has the law of $B^K_k(s,g)$. Write $S$ for the sum in \eqref{VIA:eq:derive} evaluated at $z=g$. In each monomial, the antiholomorphic letter $k-a-b$ differs from the two holomorphic letters $k-a$ and $k-b$, since $ab\ne0$. Each monomial is therefore a Wick monomial of degree three (Part \partref{III-A}, \S\ref{IIIA:sec:wick}), namely $w_{\alpha,\beta}$ with $\abs\alpha=2$, $\abs\beta=1$ and $\alpha_j\beta_j=0$ for every $j$. It depends only on the unordered pair $\{a,b\}$, like the phase $e^{-2\ii abs}$. Grouping the pairs $(a,b)$ and $(b,a)$, we obtain a sum of pairwise distinct Wick monomials, with coefficients of modulus $2$ if $a\ne b$ and $1$ if $a=b$, and with squared norms $\alpha!\beta!$ equal to $1$ and $2$ respectively (Lemma~\ref{IIIA:lem:wick}(i)). By orthogonality, $\E\abs S^2=2\,\#\cD_K(k)\le2(2K+1)^2$, since $a$ and $b$ each take at most $2K+1$ values. Next $\abs{g_k}^2g_k={:}g_k^2\bar g_k{:}+2g_k$, with norms $\sqrt2$ and $2$.

A complex Wick monomial of degree $d$ belongs to the real Wiener chaos of order $d$ of the real and imaginary parts of the $g_j$. By Gaussian hypercontractivity \cite[Theorem 5.10]{Jan97}, a variable $F$ in this chaos satisfies $\nn F_{L^p}\le(p-1)^{d/2}\nn F_{L^2}$. Hence
\[
 \nn{B^K_k(s,g)}_{L^p}\le q\Big[(p-1)^{3/2}\big(\sqrt2(2K+1)+\sqrt2\big)+2(p-1)^{1/2}\Big]\le6\,q\,(p-1)^{3/2}(K+1).\qedhere
\]
\end{proof}

Once the drift and its tail have been balanced, we shall have a moment estimate for each pair of times. The next lemma records the loss in passing to a supremum over all such pairs.\par\nopagebreak[3]
\begin{lemme}[quantitative Kolmogorov criterion]\label{VIA:lem:kolmo}
Let $L>0$, $p\ge1$, $\beta>0$, $c\ge0$, and $X$ a complex-valued process with continuous paths on $[0,L]$ such that $\E\abs{X_t-X_s}^p\le c\abs{t-s}^{1+\beta}$ for all $s,t\in[0,L]$. Then, for every $a\in(0,L]$,
\[
 \E\sup_{\substack{s,t\in[0,L]\\\abs{t-s}\le a}}\abs{X_t-X_s}^p\le C_{p,\beta}\,c\,L\,a^\beta,\qquad C_{p,\beta}=2^{p+\beta}\big(1-2^{-\beta/p}\big)^{-p}.
\]
\end{lemme}
\begin{proof}
\emph{Case $L=1$.} Let $D_j=\{i2^{-j}:0\le i\le2^j\}$ and $K_j=\max_{i<2^j}\abs{X_{(i+1)2^{-j}}-X_{i2^{-j}}}$. Then $\E K_j^p\le\sum_i\E\abs{X_{(i+1)2^{-j}}-X_{i2^{-j}}}^p\le c\,2^{-j\beta}$. Let $n\ge0$ and $s\le t$ in $D=\bigcup_jD_j$ with $t-s\le2^{-n}$. Let $x$ and $y$ be the largest points of $D_n$ less than or equal to $s$ and to $t$. Then $y-x\in\{0,2^{-n}\}$. The finite binary expansion of $s-x$ connects $x$ to $s$ by consecutive steps of $D_j$, $j>n$, at most one per level. Hence $\abs{X_s-X_x}\le\sum_{j>n}K_j$, and likewise for $t$. Thus $\abs{X_t-X_s}\le K_n+2\sum_{j>n}K_j\le2\sum_{j\ge n}K_j$. By continuity, this bound holds for all $s,t\in[0,1]$ with $\abs{t-s}\le2^{-n}$, since such pairs are limits of pairs of points of $D$ satisfying the same constraint. By Minkowski's inequality,
\[
 \Big\|\sup_{\abs{t-s}\le2^{-n}}\abs{X_t-X_s}\Big\|_{L^p}\le2\sum_{j\ge n}c^{1/p}2^{-j\beta/p}=\frac{2\,c^{1/p}2^{-n\beta/p}}{1-2^{-\beta/p}} .
\]
For $a\in(0,1]$, choose $n$ such that $2^{-n-1}<a\le2^{-n}$. Then $2^{-n\beta}\le2^\beta a^\beta$.

\emph{General case.} The process $Y_r=X_{Lr}$, $r\in[0,1]$, satisfies the hypothesis with constant $cL^{1+\beta}$. We apply the first case to $Y$ and to $a/L$.
\end{proof}

\section{Proof of Theorem~\ref{VIA:th:E}}

On a short time interval the truncated drift contributes a factor proportional to the length of the interval. We choose the cutoff so that this gain balances the error from the tail.\par\nopagebreak[3]
\begin{proposition}[increments of the profile]\label{VIA:prop:accr}
Assume Theorem~\ref{VIA:th:queue}. Let $p\ge2$, $T<\infty$, $k\in\Z$ and $\theta=\gamma/(1+\gamma)$. There is $C$, depending on $p$, $T$, $k$ and $q$, such that for every $m\ge0$ and all $s,t\in[0,T]$,
\[
 \nn{v^m_k(t)-v^m_k(s)}_{L^p}\le C\abs{t-s}^\theta .
\]
\end{proposition}
\begin{proof}
Write $h=\abs{t-s}$. We first dispose of the inactive modes. For $\abs k>m$ we have $v^m_k(t)=e^{-\ii k^2t}g_k$, so hypercontractivity in the first chaos gives $\nn{v^m_k(t)-v^m_k(s)}_{L^p}\le k^2h\,\nn{g_k}_{L^p}\le k^2T^{1-\theta}(p-1)^{1/2}h^\theta$.

Suppose now that $\abs k\le m$. Let $K_0$ and $C_1$ be the constants in Theorem~\ref{VIA:th:queue} for the given $p$ and $T$. Set $K_1=\max(K_0,k^2,1)$, $h_0=K_1^{-(1+\gamma)}$ and $c_p=6q(p-1)^{3/2}$. The choice of $h_0$ ensures that on short intervals we can apply the tail estimate at a cutoff adapted to the length of the interval.

{\rightskip=0pt plus 1.4em\relax \emph{Long intervals.} When $h\ge h_0$ it suffices to bound the two endpoints separately. Lemma~\ref{VIA:lem:stat}(i) and hypercontractivity in the first chaos give $\nn{v^m_k(t)-v^m_k(s)}_{L^p}\le2\nn{g_k}_{L^p}\le2(p-1)^{1/2}\le2(p-1)^{1/2}h_0^{-\theta}h^\theta$.\par}

\emph{Short intervals.} Suppose $h<h_0$. The claim is immediate if $h=0$. For $h>0$ we balance the cost $hK$ of the low frequencies against the bound $K^{-\gamma}$ for the integrated tail by taking $K=\lceil h^{-1/(1+\gamma)}\rceil$. Since $K\ge h_0^{-1/(1+\gamma)}=K_1$, we have both $K\ge K_0$ and $\abs k\le\sqrt K\le K$. Rounding up gives $K\le2h^{-1/(1+\gamma)}$ and leaves $K^{-\gamma}\le h^{\gamma/(1+\gamma)}=h^\theta$.

If $m\ge K$, split the drift at this intermediate cutoff. Lemma~\ref{VIA:lem:profil} gives
\[
 v^m_k(t)-v^m_k(s)=\int_s^tB^K_k(r,v^m(r))\,dr+I^{m,K}_k(t)-I^{m,K}_k(s).
\]
Each integrand is pathwise continuous in $r$, so these are ordinary Riemann integrals. Minkowski's inequality and Lemma~\ref{VIA:lem:derive} bound the $L^p$ norm of the first term by $c_ph(K+1)\le2c_phK\le4c_ph^{1-1/(1+\gamma)}=4c_ph^\theta$. The two endpoint contributions from the tail cost at most $2C_1K^{-\gamma}\le2C_1h^\theta$ by Theorem~\ref{VIA:th:queue}.

When $\abs k\le m<K$ the intermediate cutoff already includes all active modes. There is no tail, and Lemmas~\ref{VIA:lem:profil} and~\ref{VIA:lem:derive} with $K$ replaced by $m$ give $\nn{v^m_k(t)-v^m_k(s)}_{L^p}\le c_ph(m+1)\le c_phK\le2c_ph^\theta$.
\end{proof}

\begin{proof}[Proof of Theorem~\ref{VIA:th:E}]
Fix $k$ and $T$. To control the supremum of the increments we lose one power of the time scale in Kolmogorov's estimate. Choose $p=\lceil2/\theta\rceil$ so that $p\theta\ge2$ and write $\beta=p\theta-1\ge1$.

\emph{Restoring the linear phase.} For $s,t\in[0,2T]$ we split the increment of $u$ into the variation of the profile and that of the phase, writing $u^m_k(t)-u^m_k(s)=e^{\ii k^2t}(v^m_k(t)-v^m_k(s))+(e^{\ii k^2t}-e^{\ii k^2s})v^m_k(s)$. Proposition~\ref{VIA:prop:accr} on $[0,2T]$ controls the first term, and Lemma~\ref{VIA:lem:stat}(i) controls the second. Thus
\[
 \nn{u^m_k(t)-u^m_k(s)}_{L^p}\le C\abs{t-s}^\theta+k^2\abs{t-s}(p-1)^{1/2}\le C'\abs{t-s}^\theta,
\]
with $C'=C+k^2(2T)^{1-\theta}(p-1)^{1/2}$. Hence $\E\abs{u^m_k(t)-u^m_k(s)}^p\le C'^p\abs{t-s}^{1+\beta}$, uniformly in $m$.

\emph{The modulus of continuity.} Lemma~\ref{VIA:lem:stat}(iii) allows us to apply Lemma~\ref{VIA:lem:kolmo} on $[0,2T]$. For $a\in(0,2T]$ we obtain
\[
 \E\sup_{\substack{s,t\in[0,2T]\\\abs{t-s}\le a}}\abs{u^m_k(t)-u^m_k(s)}^p\le C_{p,\beta}\,C'^p\,2T\,a^\beta .
\]
Stationarity in Lemma~\ref{VIA:lem:stat}(ii) leaves the left-hand side unchanged when $s,t$ range over $[-T,T]$. For $2T<a\le1$ the supremum already includes every pair at $a=2T$.

\emph{Passage to the second moment.} Hölder's inequality bounds the second moment of the supremum by $(C_{p,\beta}C'^p2T)^{2/p}\min(a,2T)^{2\beta/p}$. Our choice $p\ge2/\theta$ ensures $2\beta/p=2\theta-2/p\ge\theta$. Since $\min(a,2T)\le a\le1$, it follows that $\min(a,2T)^{2\beta/p}\le a^\theta$. The constant is independent of $m$, so (E) follows by letting $a\to0$ in the bound $Ca^\theta\to0$.
\end{proof}

This establishes the implication needed in Part~\partref{I}. The only remaining input for convergence of the paths is the tail estimate.\par\nopagebreak[3]
\begin{corollaire}\label{VIA:cor:final}
Assume Theorem~\ref{VIA:th:queue}. Then the conclusions of Theorem~\ref{I:th:traj} and of Theorem~\ref{I:th:flot}\textup{(iv)} hold for the family of Theorem~\ref{IVQ:th:ST}: for all $k$ and $T$, $u^m_k$ converges in $L^2(\Omega;C([-T,T]))$ to a continuous version of $u_k$, and the integral equation \eqref{I:eq:int} holds almost surely for every $t$.
\end{corollaire}
\begin{proof}
Hypotheses (S) and (T) are established by Theorem~\ref{IVQ:th:ST}, hypothesis (C) by Part \partref{V-F}, and (E) by Theorem~\ref{VIA:th:E}.
\end{proof}

\section{The tail estimate}
\subsection{The gain from time integration}
At fixed $K$ the $L^2$ norm of the integrand in $I^{m,K}_k$ grows linearly with $m$. Indeed, the calculation in Lemma~\ref{VIA:lem:derive} gives
\[
 \big\|B^m_k(s,v^m(s))-B^K_k(s,v^m(s))\big\|_{L^2}
 = q\sqrt{2\,\#(\cD_m(k)\setminus\cD_K(k))}.
\]
 Yet each term in the difference has modulation $\abs{ab}\ge K/4$ when $\abs k\le\sqrt K$ and $K\ge4$. Integrating the phase $e^{-2\ii abs}$ once gives a boundary term of norm $O(K^{-1/2})$, uniformly in $m$.

It remains to estimate the integral in which the derivative falls on the profiles. The three blocks of Theorem~\ref{IIIA:th:fock} describe what can happen. Creation and redistribution produce polynomials whose modulations can again be small. Merging produces signed harmonic sums. This last contribution requires cancellation between terms from different modulation ranges.

\subsection{Organization of the proof}
Part~\partref{VI-B} uses divisor bounds in short intervals to control transitions between modulation bands. Part~\partref{VI-C} keeps the sign of the intervening phase on returns to low modulation. Part~\partref{VI-D} combines these estimates by descending induction and applies the result to the cubic drift.

The proof gives a finite but very large threshold $K_0$. We have made no attempt to optimize $\gamma=1/5$. For comparison, the first Picard iterate has increments of order $(h\log(1/h))^{1/2}$, suggesting a possible exponent $\theta$ near $1/2$.
\endgroup

\begingroup
\providecommand{\E}{}\renewcommand{\E}{\mathbb E}
\providecommand{\Z}{}\renewcommand{\Z}{\mathbb Z}
\providecommand{\R}{}\renewcommand{\R}{\mathbb R}
\providecommand{\C}{}\renewcommand{\C}{\mathbb C}
\providecommand{\ii}{}\renewcommand{\ii}{\mathrm i}
\providecommand{\ind}{}\renewcommand{\ind}{\mathbf 1}
\providecommand{\cX}{}\renewcommand{\cX}{\mathcal X}
\providecommand{\cH}{}\renewcommand{\cH}{\mathcal H}
\providecommand{\cL}{}\renewcommand{\cL}{\mathcal L}
\providecommand{\cJ}{}\renewcommand{\cJ}{\mathcal J}
\providecommand{\cE}{}\renewcommand{\cE}{\mathcal E}
\providecommand{\cT}{}\renewcommand{\cT}{\mathcal T}
\providecommand{\bj}{}\renewcommand{\bj}{\mathbf j}
\providecommand{\bm}{}\renewcommand{\bm}{\mathbf m}
\providecommand{\bB}{}\renewcommand{\bB}{\mathbf B}
\providecommand{\Sym}{}\renewcommand{\Sym}{\mathrm{Sym}}
\providecommand{\NA}{}\renewcommand{\NA}{\mathsf N_A}
\providecommand{\NB}{}\renewcommand{\NB}{\mathsf N_B}
\providecommand{\nn}{}\renewcommand{\nn}[1]{\|#1\|}
\providecommand{\abs}{}\renewcommand{\abs}[1]{\lvert#1\rvert}
\renewcommand{\lg}{\ell}
\debutpartie{VI-B}{Oscillatory polynomials and integration along the flow}{1}
\noindent Integrating the cubic drift by parts in time produces new oscillatory polynomials when the derivative falls on the profiles. We organize these polynomials by degree, frequency and modulation. In this representation one integration by parts becomes an identity between blocks of the generator, and we can estimate transitions between modulation bands.

\section{Tensors with numbered positions}\label{VIB:sec:tens}
We fix the rank $m\ge1$ of the truncation and $\Lambda=[-m,m]\cap\Z$. The notation is that of Part \partref{III-A}, \S\ref{IIIA:sec:box}.
\subsection{States, modulation, norms}
For odd $d=2p+1$, a \emph{state} of degree $d$ is an element
\[
 \bj=(x_1,\dots,x_{p+1};y_1,\dots,y_p)\in\cX_d=\Lambda^{p+1}\times\Lambda^p .
\]
Its $d$ \emph{positions} are numbered. Position $i$ carries the frequency $j_i$ and the sign $\sigma_i=+1$ for the $x$, $-1$ for the $y$. We set
\[
 n(\bj)=\sum_i\sigma_ij_i,\qquad h(\bj)=\tfrac12\Big(n(\bj)^2-\sum_i\sigma_ij_i^2\Big)\in\Z,\qquad F(\bj)=\max_i\abs{j_i} .
\]
We call $n$ the \emph{frequency}, $h$ the \emph{modulation} and $F$ the \emph{size} of the state. If $F(\bj)\le S$, then $\abs n\le dS$ and
\begin{equation}\label{VIB:eq:hmax}
 \abs{h(\bj)}\le\tfrac12(d^2S^2+dS^2)\le d^2S^2 .
\end{equation}
The group $\mathfrak S_d=\mathfrak S_{p+1}\times\mathfrak S_p$ acts on $\cX_d$ by permuting the positions of the same sign. We write $R_\pi$ for the unitary operator of $\ell^2(\cX_d)$ associated with $\pi$, and $\Sym=\abs{\mathfrak S_d}^{-1}\sum_\pi R_\pi$. The space $\cH_d$ is the range of $\Sym$, equipped with
\[
 \nn f_{\cH_d}^2=(p+1)!\,p!\,\nn f_{\ell^2(\cX_d)}^2 .
\]
For $\bj\in\cX_d$, we write $Z_\bj=w_{[x],[y]}$ for the Wick monomial (Part \partref{III-A}, \S\ref{IIIA:sec:wick}) of the letters $g_{x_1},\dots,g_{x_{p+1}}$ and $\bar g_{y_1},\dots,\bar g_{y_p}$, and for $f\in\ell^2(\cX_d)$,
\[
 P(f)=\sum_{\bj}f(\bj)\,Z_\bj .
\]
\begin{lemme}[dictionary]\label{VIB:lem:dico}
For $f\in\cH_d$, $P(f)=\sqrt{(p+1)!\,p!}\;\iota(f)$, where $\iota$ is the isometry of Lemma~\ref{IIIA:lem:tens}, with $(n_+,n_-)=(p+1,p)$. Thus $P$ is an isometry from $\cH_d$ onto the vectors of bidegree $(p+1,p)$ of $\cH_m$, and $P(f)=P(\Sym f)$ for every $f$.
\end{lemme}
\begin{proof}
This is the definition of $\iota$, and its invariance under $\Sym$ (Lemma~\ref{IIIA:lem:tens}(i)).
\end{proof}
A \emph{multiplier} is the multiplication by a function of the state. It is \emph{symmetric} if this function is invariant under $\mathfrak S_d$. The functions $n$, $h$, $F$ are symmetric, and we use, for $S,A\ge1$ and $I\subset[0,\infty)$,
\[
 Q_S=\ind_{F\le S},\qquad\Pi_I=\ind_{\abs h\in I},\qquad G_A=\frac{\ind_{\abs h\ge A}}h,\qquad V_I=\frac{\ind_{\abs h\in I}}{\sqrt{\abs h}}\ \ (I\subset[1,\infty)) .
\]
We write $\Pi_{<\beta}$, $\Pi_{\ge A}$ for $I=[0,\beta)$, $[A,\infty)$, $G_{[A,A')}=G_A-G_{A'}$ and $\Pi_X=\Pi_{[X,2X)}$.

\subsection{Creation}
Let $\bj\in\cX_d$, $i$ a position with sign $\sigma$, $J=j_i$. A pair $(a,b)\in\Z^2$ is an \emph{admissible transfer} if $ab\ne0$ or $a=b=0$, and if $J-a$, $J-b$, $J-a-b\in\Lambda$. We write $\cT_i(\bj)$ for the set of admissible transfers. The state $\bj[i;a,b]\in\cX_{d+2}$ is obtained by placing $J-a$ at position $i$, $J-b$ at a new position $e_1$ with sign $\sigma$ (the last one of this sign), and $J-a-b$ at a new position $e_2$ with sign $-\sigma$ (the last one of this sign). Since $(J-a)^2+(J-b)^2-(J-a-b)^2=J^2-2ab$,
\begin{equation}\label{VIB:eq:mod}
 n(\bj[i;a,b])=n(\bj),\qquad h(\bj[i;a,b])=h(\bj)+\sigma ab .
\end{equation}
A state $\bm\in\cX_{d+2}$ can be written in at most one way as $\bm=\bj[i;a,b]$, since necessarily $J=m_i+m_{e_1}-m_{e_2}$, $a=J-m_i$, $b=J-m_{e_1}$. The operator $T_i:\ell^2(\cX_d)\to\ell^2(\cX_{d+2})$ is defined by
\[
 (T_if)(\bj[i;a,b])=\ii\sigma_i\,c_{ab}\,f(\bj),\qquad c_{ab}=1\ \text{if }ab\ne0,\quad c_{00}=-1,
\]
for $(a,b)\in\cT_i(\bj)$, and $(T_if)(\bm)=0$ if $\bm$ is not of this form. The \emph{upward block} is $U=\Sym\circ\sum_{i=1}^dT_i:\cH_d\to\cH_{d+2}$, and $U^*$ is its adjoint for the norms of $\cH_d$ and $\cH_{d+2}$. Since each row of $T_i$ has at most one nonzero coefficient, of modulus one, we have, for all multipliers $\Gamma$ on $\cX_{d+2}$ and $\Theta$ on $\cX_d$,
\begin{equation}\label{VIB:eq:star}
 \nn{\Gamma T_i\Theta}_{\ell^2\to\ell^2}^2=\sup_{\bj}\ \abs{\Theta(\bj)}^2\sum_{(a,b)\in\cT_i(\bj)}\abs{\Gamma(\bj[i;a,b])}^2 .
\end{equation}
Let $\tau(k)$ be the number of positive divisors of $\abs k$ for $k\ne0$, $\tau_*(k)=\tau(k)$ and $\tau_*(0)=1$. By \eqref{VIB:eq:mod}, the number of admissible transfers leading to a given modulation $\mathsf m$ is at most $2\tau_*(\mathsf m-h(\bj))$. Indeed, the equation $ab=k$ has $2\tau(k)$ integer solutions if $k\ne0$, and $\mathsf m=h$ forces $a=b=0$.

\subsection{Pair change}
For two distinct positions $k,k'$ with the same sign $\sigma$ and $a\in\Lambda$ such that $c=j_k+j_{k'}-a\in\Lambda$, let $\bj\langle k,k';a\rangle$ be the state obtained by placing $a$ at $k$ and $c$ at $k'$. The pair operator is
\[
 (T^{\rm p}_{k,k'}f)(\bj')=\sum_{\bj\langle k,k';a\rangle=\bj'}\ii\sigma\,c^{\rm p}\,f(\bj),\qquad c^{\rm p}=\begin{cases}1&a\notin\{j_k,j_{k'}\},\\-1&a=j_k=j_{k'},\\0&\text{otherwise,}\end{cases}
\]
and the \emph{horizontal block} is $H=-2\ii+\Sym\sum_{(k,k')}T^{\rm p}_{k,k'}$ on $\cH_d$, the sum running over the $2p^2\le d^2/2$ ordered pairs of distinct positions with the same sign. With $s=j_k+j_{k'}$ and $t=2a-s$,
\begin{equation}\label{VIB:eq:modH}
 h(\bj\langle k,k';a\rangle)=h(\bj)+\sigma\big(a(s-a)-j_kj_{k'}\big)=c_0-\tfrac\sigma4t^2,
\end{equation}
where $c_0$ does not depend on $a$. Indeed, $\sum_i\sigma_ij_i^2$ changes by $\sigma(a^2+(s-a)^2-j_k^2-j_{k'}^2)=-2\sigma(a(s-a)-j_kj_{k'})$. For fixed $\bj'$, the preimages are parametrized by $x=j_k$, and $h(\bj)$ has the form $c'_0-\frac\sigma4(2x-s)^2$.

\subsection{The Galerkin drift on the coefficients}
\begin{proposition}[form of the blocks]\label{VIB:prop:forme}
Let $\cL^+,\cL^0,\cL^-$ be the operators of Theorem~\ref{IIIA:th:fock}. For $f\in\cH_d$ and $f'\in\cH_{d+2}$,
\[
 \cL^+P(f)=q\,P(Uf),\qquad\cL^0P(f)=q\,P(Hf),\qquad\cL^-P(f')=-q\,P(U^*f').
\]
\end{proposition}
\begin{proof}
\emph{Creation.} By Lemma~\ref{IIIA:lem:formes} and Lemma~\ref{VIB:lem:dico}, $(T'_A-\Delta_A)P(f)=\sqrt{(p+1)!\,p!}\,(p+1)\sqrt{(p+2)(p+1)}\,\iota(\hat\tau_Af)=(p+1)P(\hat\tau_Af)$, and likewise $(T'_B-\Delta_B)P(f)=p\,P(\hat\tau_Bf)$. Let $i$ be a holomorphic position. By symmetry of $f$, $\Sym T_if=\Sym T_1f$. For an admissible transfer $(a,b)$, set $a'=J-a$, $c'=J-b$, $b'=J-a-b$. Then $a'-b'+c'=J$, and the symbol $\varepsilon(a',b',c')$ of $\hat\tau_A$ equals $1$ if $b'\notin\{a',c'\}$, that is, $ab\ne0$, equals $-1$ if $a'=b'=c'$, that is, $a=b=0$, and equals $0$ otherwise. This is $c_{ab}$. The condition $a',b',c'\in\Lambda$ is admissibility. Thus $T_1f$ and $\ii\hat\tau_Af$ differ only in the place of the created letters, and $\Sym T_1f=\ii\Sym\hat\tau_Af$. Summing over the $p+1$ holomorphic positions and the $p$ antiholomorphic positions, with sign $-1$, we obtain $P(Uf)=\ii[(p+1)P(\hat\tau_Af)-p\,P(\hat\tau_Bf)]$. Since $\cL^+=\ii q[(T'_A-\Delta_A)-(T'_B-\Delta_B)]$, $\cL^+P(f)=qP(Uf)$.

\emph{Merging.} For $g\in\cH_d$, by the antisymmetry of $\cL$ on polynomials (proof of Theorem~\ref{IIIA:th:fock}) and Lemma~\ref{VIB:lem:dico}, $\langle P(g),\cL^-P(f')\rangle=-\langle\cL^+P(g),P(f')\rangle=-q\langle Ug,f'\rangle_{\cH_{d+2}}=-q\langle g,U^*f'\rangle_{\cH_d}$. Since $\cL^-P(f')$ has bidegree $(p+1,p)$, it is $-qP(U^*f')$.

\emph{Pair change.} The proof of Theorem~\ref{IIIA:th:fock} establishes $V_A-2\NA^2=\sum'A_a^\dagger A_c^\dagger A_bA_{p'}-\sum_{p'}A_{p'}^{\dagger2}A_{p'}^2-2\NA$, where $\sum'$ runs over $a+c=b+p'$ and $b\notin\{a,c\}$. By Lemma~\ref{IIIA:lem:formes}, $V_AP(f)=(p+1)p\,P(\sigma_Af)$, where $(\sigma_Af)(a,c,\dots)=\sum_{x+y=a+c}f(x,y,\dots)$. For symmetric $f$, the terms $(x,y)=(a,c)$ and $(x,y)=(c,a)$ of this sum together equal $2f(a,c,\dots)$ if $a\ne c$ and $f(a,a,\dots)$ if $a=c$. Hence
\[
 (V_A-2\NA^2)P(f)=P\Big((p+1)p\big[\textstyle\sum_{x\notin\{a,c\}}f(x,a+c-x,\dots)-\ind_{a=c}f(a,a,\dots)\big]-2(p+1)f\Big),
\]
the bracket being read at the first two holomorphic positions of the output state. The bracket is the coefficient of $-\ii\,T^{\rm p}_{1,2}f$ at this state. Indeed, the condition $x\notin\{a,c\}$ is equivalent to $a\notin\{x,y\}$, and the case $a=c=x=y$ is the diagonal change, with symbol $-1$. By symmetry of $f$, each of the $(p+1)p$ ordered pairs of holomorphic positions gives the same contribution after symmetrization. The antiholomorphic letters are treated likewise, with sign $\sigma=-1$. Finally $-2\ii q\big((p+1)-p\big)=-2\ii q$. We obtain $\cL^0P(f)=\ii q[(V_A-2\NA^2)-(V_B-2\NB^2)]P(f)=qP(Hf)$.
\end{proof}

\subsection{Reduction to numbered positions}
\begin{lemme}\label{VIB:lem:red}
Let $\Theta,\Theta'$ be real symmetric multipliers on $\cX_d$ and $\Gamma$ a real symmetric multiplier on $\cX_{d+2}$. Then
\begin{align}
 \nn{\Gamma U\Theta}_{\cH_d\to\cH_{d+2}}=\nn{\Theta U^*\Gamma}_{\cH_{d+2}\to\cH_d}&\le\frac{(d+3)^2}2\max_i\nn{\Gamma T_i\Theta}_{\ell^2\to\ell^2},\label{VIB:eq:red1}\\
 \nn{\Theta'U^*\Gamma U\Theta}_{\cH_d\to\cH_d}&\le\frac{(d+3)^4}4\max_{i,i',\pi}\nn{\Theta'T_{i'}^*\Gamma R_\pi T_i\Theta}_{\ell^2\to\ell^2},\label{VIB:eq:red2}\\
 \nn{\Gamma H\Theta}_{\cH_d\to\cH_d}&\le2\sup\abs{\Gamma\Theta}+\frac{d^2}2\max_{k,k'}\nn{\Gamma T^{\rm p}_{k,k'}\Theta}_{\ell^2\to\ell^2}\ \ (\Gamma\text{ on }\cX_d),\label{VIB:eq:redH}
\end{align}
where $i,i'$ range over the positions of $\cX_d$, $\pi$ ranges over $\mathfrak S_{d+2}$, and $T_{i'}^*$ is the adjoint in $\ell^2$.
\end{lemme}
\begin{proof}
Set $w_d=(p+1)!\,p!$, so that $w_{d+2}/w_d=(p+2)(p+1)\le(d+3)^2/4$. For $f\in\cH_d$, since $\Sym$ is a contraction commuting with $\Gamma$,
\[
 \nn{\Gamma U\Theta f}_{\cH_{d+2}}=\sqrt{w_{d+2}}\,\Big\|\Sym\sum_i\Gamma T_i\Theta f\Big\|_{\ell^2}\le\sqrt{\frac{w_{d+2}}{w_d}}\;d\,\max_i\nn{\Gamma T_i\Theta}\,\nn f_{\cH_d},
\]
whence \eqref{VIB:eq:red1}, the equality being that of the norms of an operator and of its adjoint. For $g\in\cH_{d+2}$ and $f\in\cH_d$, $\langle Uf,g\rangle_{\cH_{d+2}}=w_{d+2}\langle f,\sum_iT_i^*g\rangle_{\ell^2}$, hence $U^*g=(w_{d+2}/w_d)\Sym\sum_{i'}T_{i'}^*g$, and on $\cH_d$
\[
 \Theta'U^*\Gamma U\Theta=\frac{w_{d+2}}{w_d}\ \Sym\ \frac1{\abs{\mathfrak S_{d+2}}}\sum_\pi\sum_{i,i'}\Theta'T_{i'}^*\Gamma R_\pi T_i\Theta .
\]
The norms of $\cH_d$ and of $\ell^2$ are proportional on $\cH_d$. The average over $\pi$ is bounded by the maximum, and there are $d^2$ pairs $(i,i')$. This gives \eqref{VIB:eq:red2}. For \eqref{VIB:eq:redH}, the term $-2\ii$ contributes $2\sup\abs{\Gamma\Theta}$, and there are at most $d^2/2$ pairs $(k,k')$.
\end{proof}
\section{Polynomials with phases and primitive along the flow}\label{VIB:sec:prim}
\subsection{Definitions}
A \emph{polynomial with phases} of degree at most $w$ ($w$ odd) is a family $g=(g_d)$, $d$ odd, $d\le w$, with $g_d\in\cH_d$. We set $\nn g^2=\sum_d\nn{g_d}_{\cH_d}^2$, and associate with it the function
\[
 g(s,z)=\sum_{d\le w}\sum_{\bj\in\cX_d}g_d(\bj)\,e^{-2\ii h(\bj)s}\,Z_\bj(z),\qquad s\in\R,\ z\in\C^\Lambda,
\]
where $Z_\bj(z)$ is the Wick monomial evaluated at $z$. The multipliers and the blocks act degree by degree on the coefficients. We set
\[
 (\bB g)_d=q\big(Ug_{d-2}+Hg_d-U^*g_{d+2}\big),
\]
a polynomial with phases of degree at most $w+2$. Let $v^m(s)$ be the profile of Part \partref{VI-A}, restricted to the modes of $\Lambda$, and, for fixed $p\in[2,\infty)$ and $T<\infty$,
\[
 \cJ(g)=\sup_{0\le t\le T}\Big\|\int_0^tg(s,v^m(s))\,ds\Big\|_{L^p}.
\]

\begin{lemme}[derivative along the flow]\label{VIB:lem:derflot}
For every polynomial with phases $g$, the function $s\mapsto g(s,v^m(s))$ is of class $C^1$, and
\[
 \frac d{ds}\,g(s,v^m(s))=(\partial_sg)(s,v^m(s))+(\bB g)(s,v^m(s)),
\]
where $\partial_sg$ is the polynomial with phases with coefficients $-2\ii h\,g_d$.
\end{lemme}
\begin{proof}
Write $R_s$ for the multiplication of coordinate $k$ by $e^{\ii k^2s}$. A Wick monomial satisfies $Z_\bj(R_sz)=e^{\ii\Omega(\bj)s}Z_\bj(z)$, $\Omega(\bj)=\sum_i\sigma_ij_i^2$, since Wick ordering commutes with the rotations of each coordinate. Since $-2h=\Omega-n^2$, we have $g(s,z)=\sum_ne^{-\ii n^2s}F_n(R_sz)$, where $F_n=\sum_dP(g_d\ind_{n(\cdot)=n})$ is a time-independent polynomial. Now $R_sv^m(s)=u^m(s)$, the Galerkin solution. By the chain rule along trajectories, $\frac d{ds}F_n(u^m(s))=(A_mF_n)(u^m(s))$, where $A_m=A^0+\cL^++\cL^0+\cL^-$ acts on polynomials by differentiation along the vector field (Theorem~\ref{IIIA:th:fock}(i)). By Proposition~\ref{VIB:prop:forme}, $\cL F_n$ has coefficients $(\bB g)$ restricted to frequency $n$, which the three blocks preserve. Moreover, $A^0$ multiplies the coefficient of a state by $\ii\Omega$. Hence
\[
 \frac d{ds}\Big(e^{-\ii n^2s}F_n(u^m(s))\Big)=e^{-\ii n^2s}\Big[P\big((\ii\Omega-\ii n^2)g\big)+P(\bB g)\Big]_n(u^m(s)),
\]
and $\ii\Omega-\ii n^2=-2\ii h$. We return to $v^m(s)=R_{-s}u^m(s)$ by the same rotation identity.
\end{proof}

The differentiation formula produces polynomials of increasing degree. To integrate them along the flow we must keep track of the cost, in moments, of each increase in degree.\par\nopagebreak[3]
\begin{lemme}[moments]\label{VIB:lem:mom}
For a polynomial with phases $g$ of degree at most $w$, $p\ge2$ and $s\in\R$,
\[
 \nn{g(s,v^m(s))}_{L^p}\le\sqrt{\tfrac{w+1}2}\,(p-1)^{w/2}\,\nn g .
\]
\end{lemme}
\begin{proof}
By Lemma~\ref{VIA:lem:stat}(i), $v^m(s)$ has the law of $(g_k)_{k\in\Lambda}$. The component of degree $d$ is $P(e_sg_d)$, where $e_s$ multiplies the coefficient of $\bj$ by $e^{-2\ii h(\bj)s}$, a symmetric multiplier of modulus one. Its $L^2$ norm is therefore $\nn{g_d}$ (Lemma~\ref{VIB:lem:dico}). It belongs to the chaos of order $d$, and Gaussian hypercontractivity \cite[Theorem 5.10]{Jan97} bounds its $L^p$ norm by $(p-1)^{d/2}\nn{g_d}$. There are at most $(w+1)/2$ odd degrees, and we conclude by Cauchy--Schwarz.
\end{proof}
Only the exponential dependence on the chaos order will matter. A bound $K_p^d$ in place of $(p-1)^{d/2}$, with $K_p\ge1$ independent of $d$ and $m$, gives the same argument with $C_0=2\max(1,T)K_p$ below. In Part~\partref{VI-D}, a rise of two in the degree then costs a fixed factor in the geometric series of Lemma~\ref{VID:lem:bande}.

\begin{proposition}[trivial bound and primitive]\label{VIB:prop:prim}
Let $C_0=2\max(1,T)(p-1)^{1/2}$. For every polynomial with phases $g$ of degree at most $w$,
\begin{equation}\label{VIB:eq:triv}
 \cJ(g)\le C_0^{w+1}\nn g .
\end{equation}
If moreover $g$ is supported by $h\ne0$ and $f=g/(-2\ii h)$, then for $0\le t\le T$
\begin{equation}\label{VIB:eq:prim}
 \int_0^tg(s,v^m(s))\,ds=\cE_t(f)-\int_0^t(\bB f)(s,v^m(s))\,ds,\qquad\cE_t(f)=f(t,v^m(t))-f(0,v^m(0)),
\end{equation}
and $\sup_{0\le t\le T}\nn{\cE_t(f)}_{L^p}\le C_0^{w+1}\nn f$.
\end{proposition}
\begin{proof}
By the integral Minkowski inequality and Lemma~\ref{VIB:lem:mom}, $\cJ(g)\le T\sqrt{(w+1)/2}\,(p-1)^{w/2}\nn g$, and $T\sqrt{(w+1)/2}\,(p-1)^{w/2}\le\max(1,T)2^{w+1}(p-1)^{(w+1)/2}\le C_0^{w+1}$. Since $\partial_sf=g$, Lemma~\ref{VIB:lem:derflot} gives \eqref{VIB:eq:prim} by integration. Finally $\nn{\cE_t(f)}_{L^p}\le2\sqrt{(w+1)/2}\,(p-1)^{w/2}\nn f\le C_0^{w+1}\nn f$.
\end{proof}
The polynomial $\bB f$ has degree at most $w+2$ and its states have the frequency of those of $f$. The blocks do not depend on $q$. The coupling enters only through the factor $q$ of $\bB$.

\section{Arithmetic lemmas}\label{VIB:sec:arith}
We write $D(x)=\sum_{1\le k\le x}\tau(k)$, $H_n=\sum_{k\le n}1/k\le1+\log n$ and $\lg(x)=1+\log x$.
\begin{lemme}\label{VIB:lem:div}
For every real $x\ge1$,
\[
 D(x)\le x(1+\log x),\qquad\sum_{k\le x}\frac{\tau(k)}k\le(1+\log x)^2,\qquad\sum_{k\ge x}\frac{\tau(k)}{k^2}\le\frac{2(2+\log x)}x .
\]
For every $\rho>0$ there is $C_\rho$ such that $\tau(k)\le C_\rho k^\rho$ for $k\ge1$.
\end{lemme}
\begin{proof}
We have $D(x)=\sum_{u\le x}\lfloor x/u\rfloor\le xH_{\lfloor x\rfloor}$, and $\sum_{k\le x}\tau(k)/k\le(\sum_{u\le x}1/u)^2$. Next $k^{-2}=\int_k^\infty2y^{-3}dy$ gives $\sum_{k\ge x}\tau(k)k^{-2}\le\int_x^\infty2y^{-3}D(y)\,dy\le2\int_x^\infty(1+\log y)y^{-2}dy=2(2+\log x)/x$. The last assertion is classical \cite[\S18.1]{HW08}.
\end{proof}

The interval in which the product of two frequency increments must lie can be short compared with its distance from the origin. We need a bound that reflects its length even in this regime.\par\nopagebreak[3]
\begin{lemme}[short intervals]\label{VIB:lem:court}
Let $X\ge1$ be real, $C_1\ge1$ an integer, $\lambda\ge1$ and $I\subset[-X^{C_1},X^{C_1}]$ an interval of length at most $\lambda X$. Then, with $K_1=2^{2C_1}$,
\[
 \sum_{k\in I\cap\Z}\tau_*(k)\le2^{C_1}(\lambda+1)X(1+\log X)^{K_1}+1 .
\]
\end{lemme}
\begin{proof}
Fix $k\ne0$ in $I$. We separate its prime factors according to whether they exceed $X$. There are at most $C_1$ large factors, counted with multiplicity, so their product has at most $2^{C_1}$ divisors.

Arrange the remaining factors in any fixed order. Group successive factors into packets of product at most $X$, starting a new packet precisely when the next multiplication would take the current product above $X$. This rule ensures that the product of any two adjacent packets exceeds $X$. Pairing consecutive packets, we see that their number $t$ satisfies $X^{\lfloor t/2\rfloor}<\abs k\le X^{C_1}$ whenever $t\ge2$. Thus $t\le2C_1$. Denote the packet products by $u_1,\dots,u_t$. Submultiplicativity of $\tau$ gives
\[
 \tau(k)\le2^{C_1}\prod_{l\le t}\tau(u_l)\le2^{C_1}\max_l\tau(u_l)^{2C_1}\le2^{C_1}\sum_{u\mid k,\ u\le X}\tau(u)^{2C_1}.
\]
Each $u\le X$ has at most $\lambda X/u+1\le(\lambda+1)X/u$ multiples in $I$. It remains to see that $\sum_{u\le X}\tau(u)^{2C_1}/u\le(1+\log X)^{K_1}$. Let $d_K(u)$ be the number of ways of writing $u$ as an ordered product of $K$ positive integers. With $Q=2C_1$, the functions $\tau^Q$ and $d_{2^Q}$ are multiplicative. On a prime power $\varpi^e$, $\tau^Q$ counts the $Q$-tuples $(e_1,\dots,e_Q)$ with $0\le e_\nu\le e$. The map sending such a $Q$-tuple to the family of subsets $\{\nu:e_\nu\ge l\}$, $1\le l\le e$, is injective, with values in the multisets of size $e$ of subsets of $\{1,\dots,Q\}$, which $d_{2^Q}(\varpi^e)$ counts. Hence $\tau^Q\le d_{2^Q}$, and $\sum_{u\le X}d_K(u)/u\le(\sum_{v\le X}1/v)^K$. The term $+1$ corresponds to $k=0$.
\end{proof}

When the sum of the increments is prescribed, the relevant estimate takes the form of a one-dimensional convolution.\par\nopagebreak[3]
\begin{lemme}[harmonic convolution]\label{VIB:lem:conv}
For every integer $\gamma\ne0$, $\displaystyle\sum_{a\in\Z\setminus\{0,\gamma\}}\frac1{\abs{a(\gamma-a)}}\le\frac{4(1+\log\abs\gamma)}{\abs\gamma}$.
\end{lemme}
\begin{proof}
For $\gamma>0$, $\frac1{a(\gamma-a)}=\frac1\gamma(\frac1a+\frac1{\gamma-a})$ gives $2H_{\gamma-1}/\gamma$ on $0<a<\gamma$, and a telescoping sum equal to $H_\gamma/\gamma$ on each of the half-lines $a<0$ and $a>\gamma$.
\end{proof}

With a single harmonic denominator, taking absolute values would introduce a logarithm of the outer cutoff. Pairing opposite integers leaves only the imbalance at the ends of the interval.\par\nopagebreak[3]
\begin{lemme}[signed harmonic sum]\label{VIB:lem:signe}
Let $e_1,e_2\in\Z$ with $\abs{e_1},\abs{e_2}\le\varrho$, $N\ge0$ and $t\ge1$. Then
\[
 \Big|\sum_{\substack{a\in\Z:\ \abs{a-e_1}\le N,\ \abs{a-e_2}\le N\\ \abs a\ge t}}\frac1a\Big|\le2+2\log(1+3\varrho).
\]
\end{lemme}
\begin{proof}
If $N<2\varrho$, all terms satisfy $1\le\abs a<3\varrho$ and the sum of the moduli is at most $2H_{\lfloor3\varrho\rfloor}$. If $N\ge2\varrho$, the domain is $\{-Q\le a\le P,\ \abs a\ge t\}$ with $P,Q\in[N-\varrho,N+\varrho]$. The terms in $\pm a$ cancel for $\abs a\le\min(P,Q)$. At most $2\varrho$ terms remain, of modulus at most $1/(N-\varrho+1)\le1/(\varrho+1)$.
\end{proof}

A different count arises when the free index enters the modulation quadratically. We estimate the size of each sublevel set uniformly in the constant term.\par\nopagebreak[3]
\begin{lemme}[quadratic sublevel set]\label{VIB:lem:quad}
For $c\in\mathbb R$ and $Y\ge1$, the set of $t\in\Z$ such that $\abs{c\pm t^2/4}<Y$ has at most $8\sqrt Y$ elements. For $\beta\ge1$,
\[
 \sum_{t\in\Z:\ \abs{c\pm t^2/4}\ge\beta}\frac1{\abs{c\pm t^2/4}}\le\frac{39}{\sqrt\beta}.
\]
\end{lemme}
\begin{proof}
The condition forces $t^2$ to lie in an interval of length $8Y$, hence $\abs t$ in an interval of length at most $\sqrt{8Y}$. There are at most $2(\sqrt{8Y}+1)\le8\sqrt Y$ integers. For the sum, we split into slices $2^l\beta\le\abs{\cdot}<2^{l+1}\beta$, $l\ge0$. Slice $l$ contributes at most $8\sqrt{2^{l+1}\beta}/(2^l\beta)$, and $8\sqrt2\sum_l2^{-l/2}\le39$.
\end{proof}

\section{Elementary transitions}\label{VIB:sec:trans}
The constants $C$ are absolute, and $C_\rho$ depends on $\rho>0$. All bounds are uniform in $m$.
\begin{proposition}[blocks between bands]\label{VIB:prop:blocs}
Let $2\le\beta<\varrho$, $I=[\beta,\varrho)$ and $d$ odd. On tensors of degree at most $d$,
\begin{align*}
 \nn{V_IUV_I}+\nn{V_IU^*V_I}+\nn{V_IHV_I}&\le C(d+3)^2(1+\log\varrho)\,\beta^{-1/2},\\
 \nn{\Pi_{<\beta}UV_I}+\nn{\Pi_{<\beta}U^*V_I}+\nn{\Pi_{<\beta}HV_I}&\le C(d+3)^2(1+\log\varrho).
\end{align*}
\end{proposition}
\begin{proof}
Distinct degrees are orthogonal, and $U$, $U^*$, $H$ change the degree by $+2$, $-2$ and $0$. It therefore suffices to bound each block at fixed degree.

\emph{Creation.} By \eqref{VIB:eq:red1} and \eqref{VIB:eq:star}, we must bound, for $\abs h\in I$,
\[
 \frac1{\abs h}\sum_{\mathsf m:\ \abs{\mathsf m}\in I}\frac{2\tau_*(\mathsf m-h)}{\abs{\mathsf m}} .
\]
The term $\mathsf m=h$ is at most $2/h^2\le2/\beta^2$. For $\mathsf m\ne h$, set $k=\mathsf m-h$. If $\abs{\mathsf m}\ge\abs k/2$, then $1/\abs{\mathsf m}\le2/\abs k$ and $\abs k<2\varrho$. These terms contribute at most $\beta^{-1}\cdot8\sum_{k\le2\varrho}\tau(k)/k\le8(1+\log2\varrho)^2/\beta$. Otherwise $\abs h>\abs k/2$ and $1/\abs{\mathsf m}\le1/\beta$. These terms contribute at most $(\abs h\beta)^{-1}\cdot4D(2\abs h)\le8(1+\log2\varrho)/\beta$. Thus $\nn{V_IT_iV_I}^2\le18(1+\log2\varrho)^2/\beta$. For the low output, $\abs h\in I$ and $\abs{\mathsf m}<\beta$ give $\mathsf m\ne h$ and $0<\abs{\mathsf m-h}\le2\abs h$, hence $\nn{\Pi_{<\beta}T_iV_I}^2\le\sup_{\abs h\in I}4D(2\abs h)/\abs h\le8(1+\log2\varrho)$.

\emph{Merging.} By \eqref{VIB:eq:red1}, $\nn{V_IU^*V_I}=\nn{V_IUV_I}$ between degrees $d-2$ and $d$, and $\nn{\Pi_{<\beta}U^*V_I}=\nn{V_IU\Pi_{<\beta}}$. For the latter, $\abs h<\beta\le\abs{\mathsf m}$ gives $0<\abs k<2\abs{\mathsf m}$, hence
\[
 \nn{V_IT_i\Pi_{<\beta}}^2\le\sup_{\abs h<\beta}\sum_{\abs{\mathsf m}\in I}\frac{2\tau(\mathsf m-h)}{\abs{\mathsf m}}\le8\sum_{k\le2\varrho}\frac{\tau(k)}k\le8(1+\log2\varrho)^2 .
\]

\emph{Pair.} Write $\mathcal N(\bj')$ for the set of preimages of $\bj'$ under $T^{\rm p}=T^{\rm p}_{k,k'}$. For nonnegative multipliers $\Gamma,\Theta$, the Cauchy--Schwarz inequality gives
\begin{equation}\label{VIB:eq:CS}
 \nn{\Gamma T^{\rm p}\Theta}^2\le\Big[\sup_{\bj'}\sum_{\bj\in\mathcal N(\bj')}\Theta(\bj)^2\Big]\Big[\sup_\bj\sum_{\bj':\ \bj\in\mathcal N(\bj')}\Gamma(\bj')^2\Big].
\end{equation}
By \eqref{VIB:eq:modH} and Lemma~\ref{VIB:lem:quad}, for $\Gamma=\Theta=V_I$ each bracket is at most $39\beta^{-1/2}$. For $\Gamma=\Pi_{<\beta}$, the second bracket is at most $8\sqrt\beta$ and the first, with $\Theta=V_I$, at most $39\beta^{-1/2}$. Hence $\nn{V_IT^{\rm p}V_I}\le39\beta^{-1/2}$ and $\nn{\Pi_{<\beta}T^{\rm p}V_I}\le18$. We conclude by \eqref{VIB:eq:redH}. The charge term contributes $2/\beta$ to the first line and nothing to the second.
\end{proof}

We next restrict the spatial frequencies as well as the modulation. This puts the products of the two increments in the range of the short-interval estimate.\par\nopagebreak[3]
\begin{proposition}[local counting]\label{VIB:prop:local}
Let $X\ge2$, $\varrho\ge1$, $d$ odd and $C_1\ge1$ an integer such that $2X+(d+2)^2\varrho^2\le X^{C_1}$. Then, with $K_1=2^{2C_1}$,
\[
 \nn{U^*\,\Pi_X\,Q_\varrho}_{\cH_{d+2}\to\cH_d}\le2^{C_1/2+2}(d+3)^2\sqrt X\,(1+\log X)^{K_1/2}.
\]
\end{proposition}
\begin{proof}
By \eqref{VIB:eq:red1}, the norm is that of $Q_\varrho\Pi_XU$, and by \eqref{VIB:eq:star} it suffices to count, for fixed $\bj$, the transfers such that $\bm=\bj[i;a,b]$ satisfies $\abs{h(\bm)}\in[X,2X)$ and $F(\bm)\le\varrho$. For such an $\bm$, the parent satisfies $\abs J\le3\varrho$, the other frequencies of $\bj$ are at most $\varrho$, $\abs n\le(d+2)\varrho$, and $\abs{h(\bj)}\le(d+2)^2\varrho^2$. The number sought is at most $\sum_{X\le\abs{\mathsf m}<2X}2\tau_*(\mathsf m-h)$. The $\mathsf m-h$ range over two intervals of length $X$ contained in $[-X^{C_1},X^{C_1}]$. Lemma~\ref{VIB:lem:court} with $\lambda=1$ gives $4(2^{C_1+1}X(1+\log X)^{K_1}+1)\le2^{C_1+4}X(1+\log X)^{K_1}$.
\end{proof}

For later use we collect the bounds for transitions between a low modulation region and a single shell.\par\nopagebreak[3]
\begin{corollaire}[unweighted transitions]\label{VIB:cor:six}
Let $1\le M\le X$, $2\le\beta\le X$, $I=[\beta,\varrho)$ and $\rho>0$. Then
\begin{align*}
 \nn{\Pi_XU\Pi_{<M}}+\nn{\Pi_XU^*\Pi_{<M}}&\le C(d+3)^2\sqrt{X(1+\log X)},\\
 \nn{\Pi_{<\beta}U\Pi_X}&\le C_\rho(d+3)^2\beta^{1/2}X^\rho,\\
 \nn{V_IU\Pi_X}&\le C_\rho(d+3)^2\big(X^\rho+1+\log(\varrho+X)\big),\\
 \nn{\Pi_XH\Pi_{<M}}\le C(d+3)^2(MX)^{1/4},\qquad\nn{\Pi_{<\beta}H\Pi_X}&\le C(d+3)^2(\beta X)^{1/4},\\
 \nn{V_IH\Pi_X}&\le C(d+3)^2(X/\beta)^{1/4}.
\end{align*}
\end{corollaire}
\begin{proof}
For the first line, \eqref{VIB:eq:star} reduces to $\sum2\tau(\mathsf m-h)$ over nonzero $\mathsf m-h$ of modulus at most $3X$, that is, at most $4D(3X)$. The case of $U^*$ is obtained by exchanging the roles of the two bands. For the second, $\mathsf m-h$ ranges over at most $2\beta$ nonzero values of modulus at most $3X$, and we use $\tau(k)\le C_\rho(3X)^{2\rho}$. For the third, we take up the splitting of Proposition~\ref{VIB:prop:blocs}. The term $\mathsf m=h$ is at most one, and the terms $\abs{\mathsf m}\ge\abs k/2$ contribute $8(1+\log(2\varrho+4X))^2$. For the others, $\beta\le\abs{\mathsf m}<2X$ and $\abs k<4X$, hence at most $4C_\rho(4X)^\rho(1+\log2X)\le C_\rho X^{2\rho}$ for the square of the norm. The last three bounds follow from \eqref{VIB:eq:CS}, \eqref{VIB:eq:redH} and Lemma~\ref{VIB:lem:quad}. The charge term preserves the modulation and contributes only to the last one, by at most $2\beta^{-1/2}$.
\end{proof}

\endgroup

\begingroup
\providecommand{\Z}{}\renewcommand{\Z}{\mathbb Z}
\providecommand{\ii}{}\renewcommand{\ii}{\mathrm i}
\providecommand{\ind}{}\renewcommand{\ind}{\mathbf 1}
\providecommand{\cX}{}\renewcommand{\cX}{\mathcal X}
\providecommand{\cH}{}\renewcommand{\cH}{\mathcal H}
\providecommand{\cT}{}\renewcommand{\cT}{\mathcal T}
\providecommand{\cA}{}\renewcommand{\cA}{\mathcal A}
\providecommand{\bj}{}\renewcommand{\bj}{\mathbf j}
\providecommand{\bm}{}\renewcommand{\bm}{\mathbf m}
\providecommand{\sR}{}\renewcommand{\sR}{\mathsf R}
\providecommand{\sC}{}\renewcommand{\sC}{\mathsf C}
\providecommand{\nn}{}\renewcommand{\nn}[1]{\|#1\|}
\providecommand{\abs}{}\renewcommand{\abs}[1]{\lvert#1\rvert}
\debutpartie{VI-C}{Cancellation in returns to low modulation}{1}
\noindent A creation followed by division by the modulation and then by a merging gives the operator $E_A=U^*G_AU$. Such a pair of interactions can return to low modulation. Summing absolute values at the intermediate frequency would lose the cancellation we need. We pair terms of opposite sign and estimate both the high-frequency tail and the full signed return.

\medskip\noindent\textbf{Organization.} Section~\ref{VIC:sec:schemas} writes the kernel of a return as a signed sum over the fibres of a scheme. Section~\ref{VIC:sec:queue} bounds the part of a return whose output lies at high frequency (Proposition~\ref{VIC:prop:queue}). Section~\ref{VIC:sec:signe} treats the remaining part. The explicit signed sum of Lemma~\ref{VIC:lem:sN} controls the direct returns (Lemma~\ref{VIC:lem:direct}), and a pairing of opposite terms handles a large intermediate frequency. Proposition~\ref{VIC:prop:retour} is the estimate used in Part~\partref{VI-D}.

\section{Schemes and fibres}\label{VIC:sec:schemas}
We use the notation of Part \partref{VI-B}. A \emph{scheme} is a triple $(i,i',\pi)$ as in inequality~\eqref{VIB:eq:red2}. For $\bj\in\cX_d$ and $(a,b)\in\cT_i(\bj)$, set $\bm=\bj[i;a,b]$. For a multiplier $\Gamma$ on $\cX_{d+2}$, the kernel of $K=T_{i'}^*\Gamma R_\pi T_i$ is
\begin{equation}\label{VIC:eq:noyau}
 K(\bj',\bj)=\sum_{(a,b)}\varepsilon_{ab}\,\Gamma(\bj[i;a,b]),\qquad\varepsilon_{ab}\in\{\pm1\},
\end{equation}
the sum running over the $(a,b)\in\cT_i(\bj)$ such that $\pi^{-1}\bm$ has the form $\bj'[i';a',b']$. For given $(\bj,a,b)$, $\bj'$ is unique if it exists. It is the \emph{merging} of three positions of $\bm$. Write $\sC=\{i,e_1,e_2\}$ for the \emph{created} positions of $\bm$, and $\sR$ for the three positions of $\bm$ that $\pi^{-1}$ sends to those that $T_{i'}^*$ merges. The set $\sR$ depends only on the scheme. It contains two positions of a sign $\sigma'$ and one of sign $-\sigma'$. We set $r=\abs{\sR\cap\sC}\in\{0,1,2,3\}$.

The positions of $\bm$ outside $\sC\cup\sR$ are \emph{spectators}. They are passed from $\bj$ to $\bj'$ by a bijection of positions fixed by the scheme. The \emph{active} positions of $\bj$ are the parent $i$ and the $3-r$ old merged positions. Those of $\bj'$ are the output $i'$ of the merging and the $3-r$ surviving created positions. With spectators fixed, $K$ is a kernel between $4-r$ active input indices and $4-r$ active output indices. It depends on the spectators only through the value of $h$ and through the support constraints. For symmetric multipliers $\Theta,\Theta'$,
\begin{equation}\label{VIC:eq:fibre}
 \nn{\Theta'K\Theta}_{\ell^2\to\ell^2}=\sup_{\text{spectators}}\nn{\Theta'K\Theta\ \text{with spectators fixed}} .
\end{equation}
In what follows, $J$, $\sigma$ and $h$ denote the frequency of the parent, its sign and the modulation of the input.

\emph{Case $r=3$.} Then $\sigma'=\sigma$, the merging undoes the creation, and $\bj'$ is the image of $\bj$ under a fixed bijection of positions. The symbols cancel ($\varepsilon_{ab}=1$), and $K$ is the product of this bijection with the multiplier
\begin{equation}\label{VIC:eq:direct}
 \mu(\bj)=\sum_{(a,b)\in\cT_i(\bj)}\Gamma(\bj[i;a,b]).
\end{equation}

\emph{Case $r\le1$.} For fixed $\bj$ and $\bj'$, the sum \eqref{VIC:eq:noyau} has at most one term. For $r=0$, the three created frequencies can be recovered from $\bj'$. For $r=1$, two of them can be recovered from it, and the third follows from $J=(J-a)+(J-b)-(J-a-b)$.

\emph{Case $r=2$.} Let $s_o$ be the frequency of the old merged position, $\ell$ that of the surviving created position, and $q'$ the frequency resulting from the merging. We have $\abs{s_o}\le F(\bj)$.
\begin{itemize}
\item[(I)] The two merged created positions have the same sign $\sigma$. They carry $J-a$ and $J-b$, and $\ell=J-a-b$, $q'=J+\ell-s_o$. With $\gamma=J-\ell$, the terms of \eqref{VIC:eq:noyau} are indexed by $a$, with $b=\gamma-a$, and the intermediate modulation equals $h+\sigma a(\gamma-a)$.
\item[(II)] They have opposite signs. After exchanging the names of $a$ and $b$ if needed, they carry $J-a$ and $J-a-b$, and $\ell=J-b$, $q'=s_o\pm b$. Thus $b=J-\ell$ is fixed by $(\bj,\bj')$. If $b\ne0$, the terms are indexed by
\[
 a\in\cA=\{a\in\Z:\ a\ne0,\ a\ne a_*,\ \abs{J-a}\le m,\ \abs{J-a-b}\le m\},
\]
where $a_*$ is the unique value excluded by the non-resonance of the merging. Indeed, the old merged position has sign $\sigma'$, like one of the two merged created positions. Non-resonance requires the frequency of sign $-\sigma'$ to differ from the two frequencies of sign $\sigma'$. The two created frequencies are distinct since $b\ne0$. The only condition is therefore that the created frequency of sign $-\sigma'$ differ from $s_o$. The position carrying $J-a$ having sign $\sigma$, this excludes $a_*=J-b-s_o$ if $\sigma'=\sigma$, and $a_*=J-s_o$ if $\sigma'=-\sigma$. On $\cA$, the sign $\varepsilon_{ab}=\varepsilon_0$ is constant and the intermediate modulation equals $h+\sigma ab$. If $b=0$, the only possible term is $a=0$.
\end{itemize}

\section{Tail of the returns}\label{VIC:sec:queue}
We set $E_A=U^*G_AU$ on $\cH_d$.
\begin{proposition}\label{VIC:prop:queue}
Let $d$ be odd, $S\ge1$, $A\ge1$ and $R\ge16d^2S^2$. For every $m$,
\[
 \nn{\ind_{F>R}\,E_A\,Q_S}_{\cH_d\to\cH_d}\le C(d+3)^4(2S+1)^2\,\frac{1+\log R}{\sqrt R}.
\]
\end{proposition}
\begin{proof}
By inequality~\eqref{VIB:eq:red2} and \eqref{VIC:eq:fibre}, we fix a scheme and the spectators, and bound the kernel $K$ of \eqref{VIC:eq:noyau}, with $\Gamma=G_A$, between the active indices. The inputs satisfy $F\le S$, hence $\abs h\le h_*:=d^2S^2$ (inequality~\eqref{VIB:eq:hmax} of \partref{VI-B}). We split the outputs into shells $R'<F(\bj')\le2R'$, $R'=2^lR$. We have $S\le R'/16$ and $h_*\le R'/16$. Let us show that, for every active input,
\begin{equation}\label{VIC:eq:col}
 \sum_{\bj'\ \text{in the shell}}\abs{K(\bj',\bj)}^2\le C\,\frac{(1+\log R')^2}{R'} .
\end{equation}
The case $r=3$ does not contribute, because the output has the frequencies of the input.

\emph{Case $r\le1$.} At least two of the merged positions are old. The frequency resulting from the merging is therefore at most $2S$ plus the modulus of a created frequency. An output frequency greater than $R'$ forces a created frequency of modulus greater than $R'-2S$, hence $\max(\abs a,\abs b)>(R'-3S)/2\ge R'/5$. Diagonal creation is excluded, $\abs{ab}\ge R'/5\ge2h_*$, and $\abs{h+\sigma ab}\ge\abs{ab}/2$. Each coefficient $K(\bj',\bj)$ has at most one term. The left-hand side of \eqref{VIC:eq:col} is therefore at most
\[
 \sum_{\abs{ab}\ge R'/5}\frac4{(ab)^2}=16\sum_{k\ge R'/5}\frac{\tau(k)}{k^2}\le\frac{160\,(2+\log R')}{R'}
\]
by Lemma~\ref{VIB:lem:div}.

\emph{Case $r=2$, type \textup{(I)}.} An output in the shell forces $R'-2S<\abs\ell\le2R'$, hence $13R'/16\le\abs\gamma\le3R'$. Since $\abs{a(\gamma-a)}\ge\abs\gamma-1\ge2h_*$ for $a\notin\{0,\gamma\}$, Lemma~\ref{VIB:lem:conv} gives
\[
 \abs{K(\bj',\bj)}\le\sum_{a\ne0,\gamma}\frac2{\abs{a(\gamma-a)}}\le\frac{8(1+\log3R')}{13R'/16}.
\]
For a fixed input, the output is determined by $\ell$, which takes at most $5R'$ values. This gives \eqref{VIC:eq:col}.

\emph{Case $r=2$, type \textup{(II)}.} Likewise $R'-S<\abs b\le2R'+S$, hence $13R'/16\le\abs b\le3R'$ and $\abs h\le h_*<\abs b/2$. For $a\in\cA$, $\abs{ab}\ge\abs b\ge2\abs h$, and
\[
 \Big|\frac1{h+\sigma ab}-\frac1{\sigma ab}\Big|\le\frac{2\abs h}{a^2b^2},\qquad\sum_{a\ne0}\frac{2\abs h}{a^2b^2}\le\frac{8h_*}{b^2}.
\]
The conditions $\abs{h+\sigma ab}\ge A$ and $\abs{ab}\ge A$ differ only if $\big|\abs a\abs b-A\big|\le\abs h<\abs b/2$, which leaves at most one value of $\abs a$, hence two values of $a$. Each costs at most $2/\abs b$. We obtain
\[
 K(\bj',\bj)=\frac{\varepsilon_0\sigma}b\sum_{a\in\cA,\ \abs a\ge A/\abs b}\frac1a+O\Big(\frac{h_*}{b^2}+\frac1{\abs b}\Big).
\]
The condition $\abs a\ge A/\abs b$ is equivalent to $\abs a\ge t$ for some $t\ge1$, since $a\ne0$. Lemma~\ref{VIB:lem:signe}, with $e_1=J$, $e_2=J-b$, $N=m$ and $\varrho=S+3R'\le4R'$, then the removal of the point $a_*$, give $\abs{\sum1/a}\le3+2\log(1+12R')$. Thus $\abs{K(\bj',\bj)}\le C(1+\log R')/R'$, and there are still at most $5R'$ outputs per input. This proves \eqref{VIC:eq:col}.

\emph{Conclusion.} There are at most $(2S+1)^{4-r}\le(2S+1)^4$ active inputs. The Hilbert--Schmidt norm of the kernel restricted to the shell is therefore at most $C(2S+1)^2(1+\log R')/\sqrt{R'}$. The shells are orthogonal at the output. The sum of the squares over $R'=2^lR$ is at most $C(2S+1)^4(1+\log R)^2/R$. We conclude by \eqref{VIC:eq:fibre} and inequality~\eqref{VIB:eq:red2}.
\end{proof}
\begin{remarque}
The sign cancellation occurs only in type (II), through Lemma~\ref{VIB:lem:signe}: without it, the sum of $1/\abs a$ would be $\log m$. The bound is uniform in the threshold $A$; it therefore applies to $G_{[A,A')}=G_A-G_{A'}$.
\end{remarque}

\section{The signed return}\label{VIC:sec:signe}
The basic cancellation can already be seen in a return to a single frequency $J$. For $J=0$ the sum of absolute values grows quadratically in $\log N$, while the signed sum stays bounded. Keeping $J$ in the calculation will allow us to compare nearby frequencies.
\begin{lemme}\label{VIC:lem:sN}
For $J\in\Z$ and an integer $N\ge\abs J$, let $s_N(J)$ be the sum of $1/(ab)$ over the integer pairs with $ab\ne0$ and $\abs{J-a},\abs{J-b},\abs{J-a-b}\le N$. Put $H_r^{(p)}=\sum_{\ell=1}^r\ell^{-p}$, $H_r=H_r^{(1)}$, with empty sums equal to zero. Then
\[
 s_N(J)=(H_{N+J}-H_{N-J})^2-H_{N+J}^{(2)}-H_{N-J}^{(2)}.
\]
In particular $s_N(0)=-2H_N^{(2)}$, $\abs{s_N(J)}\le C(1+\log(2+\abs J))^2$ and
\[
 \abs{s_N(J)-s_N(0)}\le\frac{64\abs J(1+\log(2N))}{N}
 \qquad (N\ge\max(1,2\abs J)).
\]
Moreover, if $m\ge K\ge4$ and $J^2\le K$, then $\abs{s_m(J)-s_K(J)}\le24/K$.
\end{lemme}
\begin{proof}
Set $A=N+J$ and $B=N-J$. The three cutoff conditions say that $a,b,a+b\in[-B,A]$. The sum over the square $a,b\in[-B,A]$, omitting the axes, is $(H_A-H_B)^2$. The third condition removes two triangles, one with $a,b>0$ and $a+b>A$, the other obtained by reflection with $B$ in place of $A$. Each removed sum has the form
\[
 \sum_{\substack{1\le a,b\le r\\ a+b>r}}\frac1{ab}
 =H_r^2-\sum_{\ell=2}^r\frac{2H_{\ell-1}}{\ell}=H_r^{(2)}.
\]
Here we grouped the complementary triangle by $\ell=a+b$ and used
$H_\ell^2-H_{\ell-1}^2=2H_{\ell-1}/\ell+1/\ell^2$. This gives the identity, including the case of a degenerate triangle.

Write $d=\abs J$ and $D_N=H_{N+d}-H_{N-d}$. Since $0\le D_N\le H_{2d}$, the first bound follows. For $N\ge\max(1,2d)$ we have $D_N\le4d/N$, so
\[
 \abs{s_N(J)-s_N(0)}
 \le D_N^2+H_{N+d}^{(2)}-H_{N-d}^{(2)}
 \le 16d^2/N^2+8d/N^2,
\]
which implies the stated estimate. Finally, $D_N$ decreases in $N$, whereas both second-order harmonic sums increase. For $m\ge K\ge4$ and $d^2\le K$ we obtain
\[
 0\le s_K(J)-s_m(J)
 \le D_K^2+\frac1{K+d}+\frac1{K-d}
 \le\frac{20}{K}\le\frac{24}{K},
\]
using $\sum_{\ell>r}\ell^{-2}\le1/r$ and $d\le K/2$.
\end{proof}

In the return operator the denominator contains the incoming modulation, and a threshold removes small output modulations. For large products of the increments we can compare this sum with the one just evaluated.\par\nopagebreak[3]
\begin{lemme}[direct return]\label{VIC:lem:direct}
Let $M\ge2$, $\abs h<M$, $\abs J\le S$ and $\sigma=\pm1$. Uniformly in $N\ge\abs J$,
\[
 \Big|\sum_{(a,b)}\frac{\ind_{\abs{h+\sigma ab}\ge M}}{h+\sigma ab}\Big|\le C\big(1+\log M\big)^2+C\big(1+\log(2+S)\big)^2,
\]
the sum running over the domain of Lemma~\ref{VIC:lem:sN}.
\end{lemme}
\begin{proof}
For $\abs{ab}>4M$, the threshold is automatic and $\abs{(h+\sigma ab)^{-1}-(\sigma ab)^{-1}}\le\frac43M(ab)^{-2}$, with sum at most $\frac{16}3M\sum_{k>4M}\tau(k)k^{-2}\le C(1+\log M)$. For $\abs{ab}\le4M$, the retained fractions have modulus at most $1/M$ and there are at most $4D(4M)$ pairs. Their contribution is at most $16(1+\log4M)$. Finally $\sum_{\abs{ab}\le4M}1/\abs{ab}\le4(1+\log4M)^2$. The sum under study therefore differs from $\sigma s_N(J)$ by at most $C(1+\log M)^2$, and we apply Lemma~\ref{VIC:lem:sN}.
\end{proof}

The scalar estimate covers a splitting followed by a merging of exactly the three positions just created. The operator bound must also account for mergings that involve one or more of the old positions.\par\nopagebreak[3]
\begin{proposition}[signed return]\label{VIC:prop:retour}
Let $\kappa\ge1$ be an integer, $C_1=16\kappa+54$, $K_1=2^{2C_1}$ and $c_\kappa=\frac12(K_1+3)$. There is $C_\kappa$ such that, for all $m$, $M\ge2$, $1\le S\le M^\kappa$ and odd $d$ with $d\le M$,
\[
 \nn{U^*G_MU\,Q_S\,\Pi_{<M}}_{\cH_d\to\cH_d}\le C_\kappa(d+3)^4(1+\log M)^{c_\kappa}.
\]
\end{proposition}
\begin{proof}
\emph{Parameters.} Set $R_0=\max(16d^2(2S+1)^4,M)$ and $R_1=R_0^4$. Then $R_0\ge16d^2S^2$, $R_0\ge\max(S,M,16)$, $2S+1\le R_0^{1/4}/2$, $R_1\ge16R_0$ and $R_1\ge8M$. Moreover $R_0\le1296M^{4\kappa+2}$, hence $R_1\le M^{16\kappa+50}$, and
\begin{equation}\label{VIC:eq:haut}
 2X+R_1\le X^{C_1}\quad\text{for every }X\ge M,\qquad1+\log(6R_1^2)\le3C_1(1+\log M).
\end{equation}

\setcounter{proofstage}{0}\numberedstep\label{VIC:step:large} \emph{Step~\theproofstage: large outputs.} Proposition~\ref{VIC:prop:queue} with $R=R_0$, $A=M$ gives, since $\sqrt{R_0}\ge4d(2S+1)^2$,
\[
 \nn{\ind_{F>R_0}E_MQ_S}\le C(d+3)^4(2S+1)^2\frac{1+\log R_0}{\sqrt{R_0}}\le C(d+3)^3(1+\log R_0).
\]
It remains to bound $Q_{R_0}E_MQ_S\Pi_{<M}$. By inequality~\eqref{VIB:eq:red2} and \eqref{VIC:eq:fibre}, we fix a scheme and study $K$ defined by \eqref{VIC:eq:noyau} with $\Gamma=G_M$, between inputs satisfying $F\le S$, $\abs h<M$, and outputs satisfying $F\le R_0$. Diagonal creation does not contribute, since its modulation is $h$, of modulus less than $M$.

\numberedstep \emph{Step~\theproofstage: direct returns ($r=3$).} By \eqref{VIC:eq:direct}, $K$ is a multiplier composed with a bijection, and this multiplier is the sum of Lemma~\ref{VIC:lem:direct}. Its norm is at most $C(1+\log M)^2+C(1+\log(2+S))^2\le C\kappa^2(1+\log M)^2$.

\numberedstep \emph{Step~\theproofstage: mixed returns with bounded intermediate frequencies.} For $r\le2$, write $K=K^{\le}+K^{>}$, where $K^{\le}$ retains only the terms for which $F(\bm)\le R_1$. We apply Schur's test to $K^{\le}$, bounding each term by $1/\abs{h(\bm)}$.

For fixed $\bj$, each transfer determines at most one output. The retained transfers satisfy $\abs a,\abs b\le2R_1$, hence $M\le\abs{\mathsf m}<M+4R_1^2$ for $\mathsf m=h+\sigma ab$. With $k=\mathsf m-h$, we have $0<\abs k\le2\abs{\mathsf m}$ and $\abs k\le6R_1^2$, whence
\[
 \sup_\bj\sum_{\bj'}\abs{K^{\le}(\bj',\bj)}\le\sum_k\frac{2\tau(k)\cdot2}{\abs k}\le8\big(1+\log(6R_1^2)\big)^2 .
\]
Fix the output $\bj'$. Each transfer $(a',b')\in\cT_{i'}(\bj')$ determines $\bm$ and hence at most one input. We have $\abs{a'},\abs{b'}\le2R_1$ and $\abs{h(\bj')}\le d^2R_0^2\le R_1$. The diagonal transfer costs at most $1/M$. For the other transfers we divide the modulation into bands $X\le\abs{\mathsf m}<2X$ with $X=2^lM$ and $X\le5R_1^2$.

The advantage of fixing the output is that on each band the integer $\mathsf m-h(\bj')$ ranges over only two intervals of length $X$. Both lie in $[-X^{C_1},X^{C_1}]$ by \eqref{VIC:eq:haut}. The short-interval estimate of Lemma~\ref{VIB:lem:court} therefore gives
\[
 \sum_{X\le\abs{\mathsf m}<2X}\frac{2\tau_*(\mathsf m-h(\bj'))}{\abs{\mathsf m}}\le\frac2X\cdot2\big(2^{C_1+1}X(1+\log X)^{K_1}+1\big)\le2^{C_1+4}(1+\log X)^{K_1}.
\]
The number of bands is at most $2+\log_2(5R_1^2)$. With \eqref{VIC:eq:haut},
\[
 \sup_{\bj'}\sum_\bj\abs{K^{\le}(\bj',\bj)}\le C_\kappa(1+\log M)^{K_1+1},\qquad\nn{K^{\le}}\le C_\kappa(1+\log M)^{(K_1+3)/2}.
\]

\numberedstep \emph{Step~\theproofstage: mixed returns with a large intermediate frequency.} For $r\le1$, all created frequencies can be recovered from $\bj$ and $\bj'$ and have modulus at most $S+2R_0<R_1$. Hence $K^{>}=0$. Let $r=2$, with the notation of \S\ref{VIC:sec:schemas}. Then $\abs J,\abs{s_o}\le S$ and $\abs\ell\le R_0$.

\emph{Type \textup{(I)}.} We have $\abs\gamma\le2R_0$. If one of the frequencies $J-a$, $J-\gamma+a$ exceeds $R_1$, then $\abs a$ and $\abs{\gamma-a}$ are at least $R_1-3R_0\ge R_1/2$, and $\abs{\gamma-a}\ge\abs a/2$. The threshold is automatic and $\abs{h+\sigma a(\gamma-a)}\ge\abs{a(\gamma-a)}/2\ge a^2/4$. Hence $\abs{K^{>}(\bj',\bj)}\le\sum_{\abs a\ge R_1/2}4/a^2\le32/R_1$.

\emph{Type \textup{(II)}.} We have $0<\abs b\le2R_0$, the case $b=0$ being excluded because there is then no large frequency. If $\max(\abs{J-a},\abs{J-a-b})>R_1$, then $\abs a\ge R_1/2$, the threshold is automatic, and
\[
 K^{>}(\bj',\bj)=\varepsilon_0\sum_{a\in\cA^{>}}\frac1{h+\sigma ab},\qquad\cA^{>}=\{a\in\cA:\ \max(\abs{J-a},\abs{J-a-b})>R_1\}.
\]
Let $\cA^+$ be the set of $a\in\Z$ such that $\abs{J-a}\le m$, $\abs{J-a-b}\le m$ and $\max(\abs{J-a},\abs{J-a-b})>R_1$. It does not contain $0$, since for $a=0$, $\abs J\le S<R_1$ and $\abs{J-b}=\abs\ell\le R_0<R_1$. It therefore contains $\cA^{>}$ and at most one more point, $a_*$. The involution $a\mapsto a'=2J-b-a$ exchanges $J-a$ and $-(J-a-b)$, hence preserves $\cA^+$. On $\cA^+$,
\[
 \frac1{h+\sigma ab}+\frac1{h+\sigma a'b}=\frac{2h+\sigma b(2J-b)}{(h+\sigma ab)(h+\sigma a'b)},
\]
with numerator at most $2M+8R_0^2$ in modulus. Since $\abs{a'}\ge\abs a-4R_0\ge\abs a/2$ and $\abs a\ge4M$, the two factors of the denominator are at least $\abs a/2$ and $\abs a/4$. Writing the sum as half the sum of the paired terms,
\[
 \Big|\sum_{a\in\cA^+}\frac1{h+\sigma ab}\Big|\le4(2M+8R_0^2)\sum_{\abs a\ge R_1/2}\frac1{a^2}\le\frac{32(2M+8R_0^2)}{R_1}.
\]
Removing $a_*$, if needed, costs at most $4/R_1$. In both types, $\abs{K^{>}(\bj',\bj)}\le400R_0^2/R_1$.

There are at most $(2S+1)^2$ active inputs and, for each, at most $2R_0+1$ outputs, determined by $\ell$. The Hilbert--Schmidt norm with spectators fixed is therefore at most
\[
 (2S+1)(2R_0+1)^{1/2}\cdot\frac{400R_0^2}{R_1}\le400\,R_0^{1/4+1/2+2-4}\le400 .
\]

\emph{Conclusion.} By inequality~\eqref{VIB:eq:red2},
\[
 \nn{Q_{R_0}E_MQ_S\Pi_{<M}}\le\frac{(d+3)^4}4\Big(C\kappa^2(1+\log M)^2+C_\kappa(1+\log M)^{(K_1+3)/2}+400\Big),
\]
and we add Step~\ref{VIC:step:large}, where $1+\log R_0\le C_\kappa(1+\log M)$.
\end{proof}
\endgroup

\begingroup
\providecommand{\Z}{}\renewcommand{\Z}{\mathbb Z}
\providecommand{\E}{}\renewcommand{\E}{\mathbb E}
\providecommand{\ii}{}\renewcommand{\ii}{\mathrm i}
\providecommand{\ind}{}\renewcommand{\ind}{\mathbf 1}
\providecommand{\cH}{}\renewcommand{\cH}{\mathcal H}
\providecommand{\cJ}{}\renewcommand{\cJ}{\mathcal J}
\providecommand{\cE}{}\renewcommand{\cE}{\mathcal E}
\providecommand{\cD}{}\renewcommand{\cD}{\mathcal D}
\providecommand{\bB}{}\renewcommand{\bB}{\mathbf B}
\providecommand{\bj}{}\renewcommand{\bj}{\mathbf j}
\providecommand{\sP}{}\renewcommand{\sP}{\mathsf P}
\providecommand{\nn}{}\renewcommand{\nn}[1]{\|#1\|}
\providecommand{\abs}{}\renewcommand{\abs}[1]{\lvert#1\rvert}
\renewcommand{\lg}{\ell}
\debutpartie{VI-D}{Descending induction on modulation and the tail estimate}{1}
\noindent We divide the large modulations into successive ranges $[\Lambda,\Lambda^{256})$ and argue downwards from a range beyond the reach of the truncated dynamics. Three terms in the integration by parts gain a power of $\Lambda$. For the fourth we add the returns across ranges before applying the signed estimate of Part~\partref{VI-C}. This order of summation gives a bound independent of the number of ranges, hence of the cutoff. The same estimate identifies the integrated nonlinearity of the limiting trajectory.

\section{Setting}
We use the notation of Parts \partref{VI-B} and \partref{VI-C}: rank $m$, states, modulation $h$, size $F$, multipliers $Q_S$, $\Pi_I$, $G_I=\ind_{\abs h\in I}/h$, $V_I$, blocks $U$, $H$, $U^*$, polynomials with phases, $\bB=q(U+H-U^*)$ degree by degree, and, for fixed $p\in[2,\infty)$ and $T<\infty$,
\[
 \cJ(g)=\sup_{0\le t\le T}\Big\|\int_0^tg(s,v^m(s))\,ds\Big\|_{L^p}.
\]
All polynomials have \emph{charge one}, that is, their states have one more holomorphic letter than antiholomorphic ones. We write $\lg(x)=1+\log x$ and $\bar q=\max(1,q)$. Proposition~\ref{VIB:prop:prim} provides, with $C_0=2\max(1,T)(p-1)^{1/2}$, the \emph{trivial bound} and the \emph{primitive}. For $g$ of degree at most $w$,
\begin{equation}\label{VID:eq:triv}
 \cJ(g)\le C_0^{w+1}\nn g ;
\end{equation}
if $g$ is supported by $h\ne0$ and $f=g/(-2\ii h)$, then
\begin{equation}\label{VID:eq:prim}
 \int_0^tg(s,v^m(s))\,ds=\cE_t(f)-\int_0^t(\bB f)(s,v^m(s))\,ds,\qquad\sup_{t\le T}\nn{\cE_t(f)}_{L^p}\le C_0^{w+1}\nn f .
\end{equation}
The constants $C$ are absolute. We write $C_\star\ge1$ for an upper bound for $\bar q^2$ times the absolute constants of Parts \partref{VI-B} and \partref{VI-C} used below, and for the absolute constants of this part. The block bounds of Parts \partref{VI-B} and \partref{VI-C} apply to $\bB$ and to products of two blocks of $\bB$ at the cost of a factor $\bar q^2$, which $C_\star$ absorbs.

\begin{lemme}[supports]\label{VID:lem:supp}
Let $f$ be a polynomial of degree at most $w$, supported by $\abs h<A$ and $F\le S$, and let $A'\ge A$.
\begin{resultitems}
\item[\textup{(i)}] $\Pi_{<A'}Uf$ and $\Pi_{<A'}U^*f$ are supported by $F\le S+2A'+1$; moreover $U^*f$ is supported by $F\le3S$.
\item[\textup{(ii)}] $\Pi_{<A'}Hf$ is supported by $F\le S+\sqrt{2A'}$.
\item[\textup{(iii)}] $\bB f$ has degree at most $w+2$ and is supported by $\abs h\le(w+2)^2m^2$. In particular $\Pi_{\ge A'}\bB f=0$ as soon as $A'>(w+2)^2m^2$.
\end{resultitems}
\end{lemme}
\begin{proof}
(i) A creation with transfer $(a,b)$ changes the modulation by $\sigma ab$ (equality~\eqref{VIB:eq:mod}). If the input and the output have modulation of modulus less than $A'$, then $\abs{ab}<2A'$, hence $a=b=0$ or $\abs a+\abs b\le\abs{ab}+1\le2A'+1$. The three created frequencies then have modulus at most $S+2A'+1$. For a merging, the produced frequency is $J$, and the three merged frequencies $J-a$, $J-b$, $J-a-b$ have modulus at most $S$. Hence $\abs J\le S+\abs a\le S+2A'+1$, and also $\abs J\le3S$.

(ii) A pair change replaces $(x,y)$ by $(a',s-a')$, $s=x+y$. By equality~\eqref{VIB:eq:modH}, with $t=2a'-s$ and $t_0=x-y$, the modulation changes by $\pm(t^2-t_0^2)/4$. Hence $\abs t\le\abs{t_0}+2\sqrt{2A'}$ and $\abs{a'}\le\max(\abs x,\abs y)+\sqrt{2A'}$. The charge term does not change the state.

(iii) Every state of degree $d$ satisfies $\abs h\le d^2m^2$ (inequality~\eqref{VIB:eq:hmax}).
\end{proof}

\section{The induction}
\subsection{Parameters and statement}
We fix
\[
 a=256,\qquad\alpha=\frac1{32a}=\frac1{8192},\qquad A_0=\max(2,C_0^2).
\]
For a real threshold $M\ge2$, we write $\sP(M)$ for the following assertion, relative to the rank $m$:
\begin{quote}
for every polynomial $g$ of charge one, of degree $w\le24\log M$, supported by $\abs h<M$ and $F\le M^6$,
\begin{equation}\label{VID:eq:PM}
 \cJ(\Pi_{\ge M}\bB g)\le A_0^{w+1}M^\alpha\nn g .
\end{equation}
\end{quote}
\begin{theoreme}\label{VID:th:rec}
There is $M_*$, depending on $p$, $T$ and $q$, such that $\sP(M)$ holds for every $m$ and every $M\ge M_*$.
\end{theoreme}
The factor $M^\alpha$ in \eqref{VID:eq:PM} is a loss. What we gain by integration is uniformity in $m$. Indeed, the block $U$ can create on the order of $m^2$ states, so a direct estimate of $\nn{\Pi_{\ge M}\bB g}$ would depend on the Galerkin cutoff.

\subsection{Rings and descent}\label{VID:sec:descente}
For fixed $M$, the \emph{rings} are the intervals $[\Lambda_k,r_k)$, $k\ge0$, with $\Lambda_k=M^{a^k}$ and $r_k=\Lambda_k^a=\Lambda_{k+1}$. They partition $[M,\infty)$. We write $[\Lambda,r)$ for one of them, and $\beta=\sqrt\Lambda$. Let $k_m(M)$ be the smallest integer $k\ge0$ such that $\Lambda_k>(24\log\Lambda_k+2)^2m^2$. Once this inequality holds, it continues to hold at every larger $k$ provided $M$ is sufficiently large. If $k_m(M)=0$, assertion $\sP(M)$ holds because its left-hand side vanishes (Lemma~\ref{VID:lem:supp}(iii)). We prove $\sP(M)$ by induction on $k_m(M)$. In \S\S\ref{VID:sec:bande} and~\ref{VID:sec:pas} we establish that, for $M\ge M_*$,
\begin{equation}\label{VID:eq:pas}
 \sP(r_k)\ \text{for every }k\ge0\quad\Longrightarrow\quad\sP(M),
\end{equation}
and $k_m(r_k)=\max(k_m(M)-k-1,0)<k_m(M)$ as soon as $k_m(M)\ge1$. Although the number of steps depends on $m$, each application of \eqref{VID:eq:pas} reproduces \eqref{VID:eq:PM} with exactly the same constants $A_0$ and $M_*$. At each cutoff the descent is finite. Figure~\ref{fig:rings} summarizes the scheme.

\schema{rings}{%
\begin{tikzpicture}[x=1mm,y=1mm,font=\small,>={Stealth[length=1.7mm]}]
 \fill[black!12] (0,-1.3) rectangle (20,1.3);
 \draw[->,line width=.4pt] (0,0)--(118,0) node[below]{$\abs h$};
 \foreach \x in {20,44,68,92} \draw[line width=.5pt] (\x,-1.6)--(\x,1.6);
 \begin{scope}[every node/.style={below,text height=1.9ex,text depth=.5ex}]
 \node at (20,-1.5) {$M=\Lambda_0$}; \node at (44,-1.5) {$\Lambda_1=M^{a}$};
 \node at (68,-1.5) {$\Lambda_2=M^{a^2}$}; \node at (92,-1.5) {$\Lambda_3$};
 \end{scope}
 \node[above,font=\footnotesize] at (10,1.5) {support of $g$};
 \node[above,font=\footnotesize] at (32,1.5) {ring $0$}; \node[above,font=\footnotesize] at (56,1.5) {ring $1$};
 \node[above,font=\footnotesize] at (76,1.5) {ring $2$};
 \draw[densely dashed,line width=.4pt] (84,-9)--(84,33);
 \node[below,font=\footnotesize] at (84,-9.5) {largest modulation at rank $m$};
 \draw[->,line width=.45pt] (44,6.5) to[out=90,in=90,looseness=.75] (23.4,6.5);
 \draw[->,line width=.45pt] (68,6.5) to[out=90,in=90,looseness=.75] (20.6,6.5);
 \draw[->,line width=.45pt] (92,6.5) to[out=90,in=90,looseness=.75] (17.8,6.5);
 \node[font=\footnotesize] at (56,38) {$\sP(\Lambda_{k+1})$ for every $k\ge0\ \Longrightarrow\ \sP(M)$};
\end{tikzpicture}}{The descent on modulation (schematic, logarithmic scale). The rings $[\Lambda_k,\Lambda_{k+1})$, $\Lambda_k=M^{a^k}$, partition the modulations above $M$. At rank $m$ only finitely many rings carry states, and beyond them $\sP$ holds trivially. Each application of \eqref{VID:eq:pas} uses the same constants, although the number of steps grows with $m$.}

\subsection{Conditions defining $M_*$}\label{VID:sec:Mstar}
From Part~\partref{VI-B} we use Proposition~\ref{VIB:prop:blocs}, Corollary~\ref{VIB:cor:six} with $\rho=1/16$ and Proposition~\ref{VIB:prop:local} with $C_1=14$. Throughout the descent, $K_1$ denotes the exponent $2^{28}$ from this last estimate. From Part~\partref{VI-C} we use Propositions~\ref{VIC:prop:queue} and~\ref{VIC:prop:retour}. In the latter we take $\kappa=6$. The parameters called $C_1$ and $K_1$ there are $150$ and $2^{300}$, respectively. We retain only $C_6$ and $c_6=\frac12(2^{300}+3)$ from that proposition.

The threshold $M_*\ge 2^{20}$ is chosen so that $24\log M\le M$ for every $M\ge M_*$, and so that, for all $\Lambda\ge M\ge M_*$, $r=\Lambda^a$ and $w\le24\log M$,
\begin{align}
 &144\,C_\star\lg(r)^3\Lambda^{-1/4}\le\frac{\Lambda^{-1/5}}{2A_0^2},\qquad1+72\,C_\star\lg(r)^3\le\tfrac14\Lambda^{1/24},\label{VID:eq:M1}\\
 &C_\star(w+7)^4\lg(r)^{3/2}\le\Lambda^{1/40},\qquad C_\star(w+3)^5M^{12}\lg(r)\le\Lambda^{60},\label{VID:eq:M2}\\
 &2^{10}w^6M^{24}\le M^a,\qquad2X+16(w+2)^2X^{12}\le X^{14}\ \ (X\ge M),\label{VID:eq:M3}\\
 &A_0^4\Big[8M^{-1/20}+C_\star(w+3)^4\lg(M)^{c_6+2}\Big]\le M^\alpha,\label{VID:eq:M4}
\end{align}
and so that the condition defining $k_m$ is hereditary. Each compares a power of a logarithm with a positive power, and holds for large $M$, since $\log r=a\log\Lambda$ and $w\le24\log M$ are logarithms. The last one fixes the order of magnitude of $M_*$ (Remark~\ref{VID:rem:taille}).

\section{Computation in a band}\label{VID:sec:bande}

We first isolate what the induction hypothesis above a threshold tells us about a band immediately below it. Repeated integration by parts within the band yields a gain each time the modulation stays there.\par\nopagebreak[3]
\begin{lemme}\label{VID:lem:bande}
Let $\Lambda\ge M_*$, $r=\Lambda^a$, $\beta=\sqrt\Lambda$ and $I=[\beta,r)$. Assume $\sP(r)$. Let $y$ be a polynomial of charge one, of degree $w_0\le3\log r$, supported by $\abs h\in I$ and $F\le r^2$. Then
\[
 \cJ(y)\le A_0^{w_0+1}\,\Lambda^{1/24}\,\nn{V_Iy}.
\]
\end{lemme}
\begin{proof}
Let $J=\lceil4\log r\rceil$. Set $y_0=y$ and, for $j\ge0$,
\[
 z_j=\frac{y_j}{-2\ii h},\qquad y_{j+1}=\Pi_I\bB z_j,\qquad b_j=\nn{V_Iy_j},\qquad w_j=w_0+2j .
\]
The polynomial $y_j$ has degree at most $w_j$ and is supported by $\abs h\in I$. By \eqref{VID:eq:prim} and the partition $1=\Pi_{<\beta}+\Pi_I+\Pi_{\ge r}$,
\[
 \int_0^ty_j=\cE_t(z_j)-\int_0^t\Pi_{<\beta}\bB z_j-\int_0^t\Pi_{\ge r}\bB z_j-\int_0^ty_{j+1},
\]
whence, iterating $J$ times,
\begin{equation}\label{VID:eq:iter}
 \cJ(y)\le\sum_{j=0}^{J-1}\Big[\sup_t\nn{\cE_t(z_j)}_{L^p}+\cJ(\Pi_{<\beta}\bB z_j)+\cJ(\Pi_{\ge r}\bB z_j)\Big]+\cJ(y_J).
\end{equation}

\emph{Degrees and supports.} For $j\le J$, $w_j\le3\log r+8\log r+2\le11\log r+2$, hence $w_j\le24\log r$ and $w_j+7\le12\lg(r)$. By Lemma~\ref{VID:lem:supp} with $A=A'=r$, each step increases $F$ by at most $2r+1$. Hence $z_j$ is supported by $F\le r^2+J(2r+1)\le r^6$. Thus $z_j$ satisfies the hypotheses of $\sP(r)$.

\emph{Contraction.} We have $z_j=\frac12V_Iu_j$ with $u_j=\ii\,\mathrm{sgn}(h)V_Iy_j$, $\nn{u_j}=b_j$, and in particular $\nn{z_j}\le b_j/(2\sqrt\beta)$. By Proposition~\ref{VIB:prop:blocs} in degree at most $w_j+2$,
\[
 b_{j+1}=\nn{V_I\bB z_j}\le\tfrac12C_\star(w_j+5)^2\lg(r)\,\beta^{-1/2}\,b_j\le\vartheta\,b_j,\qquad\vartheta=72\,C_\star\lg(r)^3\Lambda^{-1/4},
\]
and likewise $\nn{\Pi_{<\beta}\bB z_j}\le72\,C_\star\lg(r)^3\,b_j$. By \eqref{VID:eq:M1}, $A_0^2\vartheta\le\frac14\Lambda^{-1/5}\le\frac12$.

\emph{The three costs.} By \eqref{VID:eq:prim}, \eqref{VID:eq:triv} and $\sP(r)$, using $r^\alpha=\Lambda^{1/32}$,
\begin{align*}
 \sup_t\nn{\cE_t(z_j)}_{L^p}&\le C_0^{w_j+1}\,\tfrac12\Lambda^{-1/4}\,b_j,\\
 \cJ(\Pi_{<\beta}\bB z_j)&\le C_0^{w_j+3}\,72\,C_\star\lg(r)^3\,b_j,\\
 \cJ(\Pi_{\ge r}\bB z_j)&\le A_0^{w_j+1}\,\tfrac12\Lambda^{1/32-1/4}\,b_j .
\end{align*}
Since $A_0\ge C_0^2$ and $w_j\ge1$, $C_0^{w_j+3}\le A_0^{(w_j+3)/2}\le A_0^{w_j+1}=A_0^{w_0+1}A_0^{2j}$. With $b_j\le\vartheta^jb_0$, the sum in \eqref{VID:eq:iter} is therefore at most
\[
 A_0^{w_0+1}b_0\sum_{j\ge0}(A_0^2\vartheta)^j\big[1+72\,C_\star\lg(r)^3\big]\le A_0^{w_0+1}b_0\cdot2\cdot\tfrac14\Lambda^{1/24}
\]
by \eqref{VID:eq:M1}.

\emph{Final term.} On $I$, $\nn{y_J}\le\sqrt r\,b_J$, hence by \eqref{VID:eq:triv}
\[
 \cJ(y_J)\le C_0^{w_J+1}\sqrt r\,\vartheta^Jb_0\le A_0^{w_0+1}\sqrt r\,(A_0^2\vartheta)^Jb_0\le A_0^{w_0+1}\sqrt r\,\Lambda^{-J/5}\,b_0 .
\]
Now $\Lambda^{-J/5}\le\exp(-\frac45\log r\log\Lambda)\le r^{-1}$ for $\log\Lambda\ge5/4$. This term is at most $A_0^{w_0+1}b_0\le\frac12A_0^{w_0+1}\Lambda^{1/24}b_0$, since $\Lambda^{1/24}\ge4$ by \eqref{VID:eq:M1}. Adding the two contributions gives the statement.
\end{proof}

\section{The induction step}\label{VID:sec:pas}
We first work on a single ring. We can sum every contribution that gains a power of its lower endpoint $\Lambda$ as soon as we have estimated it. We keep the return term in operator form until all rings have been combined.

We fix $M\ge M_*$ and $g$ as in $\sP(M)$, and assume $\sP(r_k)$ for every $k\ge0$. The degrees of $g$ are at most $w\le24\log M$.

\subsection{First corrector}
On the ring $[\Lambda,r)$, with bottom $\Lambda\ge M$, we set
\[
 P=\frac{G_{[\Lambda,r)}\bB g}{-2\ii}=P^U+P^H+P^D,\qquad P^U=\frac{q\,G_{[\Lambda,r)}Ug}{-2\ii},\quad P^H=\frac{q\,G_{[\Lambda,r)}Hg}{-2\ii},\quad P^D=\frac{q\,G_{[\Lambda,r)}U^*g}{2\ii}.
\]
It is a polynomial of degree at most $w+2$, and $\Pi_{[\Lambda,r)}\bB g=-2\ii hP$. The \emph{bands} of the ring are the sets $[X,2X)\cap[\Lambda,r)$, $X=2^l\Lambda$, $l\ge0$.
\begin{lemme}\label{VID:lem:P}
For each band $X$ of the ring,
\[
 \nn{\Pi_XP^U}+\nn{\Pi_XP^D}\le C_\star(w+3)^2X^{-1/2}\lg(X)^{1/2}\nn g,\qquad\nn{\Pi_XP^H}\le C_\star(w+3)^2M^{1/4}X^{-3/4}\nn g .
\]
Consequently $\nn P\le\Lambda^{-2/5}\nn g$. The supports satisfy $F(\Pi_XP^U)\le M^6+6X$, $F(\Pi_XP^H)\le M^6+2\sqrt X$ and $F(P^D)\le3M^6$; in particular $P$ is supported by $\abs h<r$ and $F\le r^2$.
\end{lemme}
\begin{proof}
Since $g=\Pi_{<M}g$ and $M\le X$, Corollary~\ref{VIB:cor:six} gives $\nn{\Pi_XUg}+\nn{\Pi_XU^*g}\le C(w+3)^2\sqrt{X\lg(X)}\nn g$ and $\nn{\Pi_XHg}\le C(w+3)^2(MX)^{1/4}\nn g$. We multiply by $q$ and divide by $2X$. Let $C$ dominate both constants in the resulting band estimates. Since $M\le\Lambda\le X$, each band of $P$ has norm at most $2C(w+3)^2X^{-1/2}\lg(X)^{1/2}\nn g$. The bands are orthogonal and
\[
 \sum_{l\ge0}\frac{\lg(2^l\Lambda)}{2^l\Lambda}
 =\frac{2\lg(\Lambda)+2\log 2}{\Lambda}
 \le\frac{4\lg(\Lambda)}{\Lambda}.
\]
Thus $\nn P\le4C(w+3)^2\lg(\Lambda)^{1/2}\Lambda^{-1/2}\nn g$. Taking $C_\star\ge4C$ in \eqref{VID:eq:M2} gives $\nn P\le\Lambda^{-2/5}\nn g$. The supports come from Lemma~\ref{VID:lem:supp} with $A'=2X\ge M$, except that for a creation the change of modulation is at most $2X+M\le3X$.
\end{proof}

\subsection{Decomposition}\label{VID:sec:dec}
By \eqref{VID:eq:prim} applied to $\Pi_{[\Lambda,r)}\bB g$, then the definition of $\bB$ applied to $P$,
\begin{equation}\label{VID:eq:dec}
 \int_0^t\Pi_{[\Lambda,r)}\bB g=\cE_t(P)-\int_0^t\Big[\Pi_{\ge r}\bB P+\Pi_{<\beta}Y+\Pi_{[\beta,r)}Y-q\,\Pi_{<r}U^*P\Big],\qquad Y=q(U+H)P .
\end{equation}
We then sum over the rings $k\ge0$. The sum is finite by Lemma~\ref{VID:lem:supp}(iii). The first four terms are estimated ring by ring. The last is treated in \S\S\ref{VID:sec:creation} and~\ref{VID:sec:autres}. Its part coming from $P^U$ is summed over the rings \emph{before} any bound.
\subsection{Boundary and high output}\label{VID:sec:ab}
By \eqref{VID:eq:prim} and Lemma~\ref{VID:lem:P}, $\sup_t\nn{\cE_t(P)}_{L^p}\le C_0^{w+3}\Lambda^{-2/5}\nn g$. The polynomial $P$ has degree at most $w+2\le24\log r$ and is supported by $\abs h<r$ and $F\le r^6$. Hypothesis $\sP(r)$ therefore gives
\[
 \cJ(\Pi_{\ge r}\bB P)\le A_0^{w+3}r^\alpha\nn P\le A_0^{w+3}\Lambda^{1/32-2/5}\nn g .
\]

\subsection{The two terms in $Y$}\label{VID:sec:Y}
Let $I=[\beta,r)$. By Corollary~\ref{VIB:cor:six} with $\rho=1/16$, on an input supported by the band $X\ge\Lambda\ge\beta$ and of degree at most $w+2$,
\begin{align*}
 \nn{\Pi_{<\beta}U\Pi_X}&\le C(w+5)^2\beta^{1/2}X^{1/16}, & \nn{\Pi_{<\beta}H\Pi_X}&\le C(w+5)^2(\beta X)^{1/4},\\
 \nn{V_IU\Pi_X}&\le C(w+5)^2\big(X^{1/16}+\lg(2r)\big), & \nn{V_IH\Pi_X}&\le C(w+5)^2(X/\beta)^{1/4}.
\end{align*}
With $\nn{\Pi_XP}\le C_\star(w+3)^2X^{-1/2}\lg(X)^{1/2}\nn g$ (Lemma~\ref{VID:lem:P}), the sums over $X=2^l\Lambda$ are geometric and dominated by $X=\Lambda$. This gives
\begin{align*}
 \nn{\Pi_{<\beta}Y}&\le C_\star(w+5)^4\lg(\Lambda)^{1/2}\big[\Lambda^{\frac14+\frac1{16}-\frac12}+\Lambda^{\frac18+\frac14-\frac12}\big]\nn g\le2C_\star(w+5)^4\lg(\Lambda)^{1/2}\Lambda^{-1/8}\nn g,\\
 \nn{V_IY}&\le C_\star(w+5)^4\lg(r)^{3/2}\big[\Lambda^{\frac1{16}-\frac12}+\Lambda^{-\frac12}+\Lambda^{\frac14-\frac18-\frac12}\big]\nn g\le3C_\star(w+5)^4\lg(r)^{3/2}\Lambda^{-3/8}\nn g .
\end{align*}
By \eqref{VID:eq:M2}, after enlarging $C_\star$ if needed, $\nn{\Pi_{<\beta}Y}+\nn{V_IY}\le\Lambda^{-1/10}\nn g$. The polynomial $Y$ has degree at most $w+4$. The low output is evaluated by \eqref{VID:eq:triv}, which gives
\[
 \cJ(\Pi_{<\beta}Y)\le C_0^{w+5}\Lambda^{-1/10}\nn g .
\]
For the intermediate output $\Pi_IY$ we must check the degree and frequency restrictions in Lemma~\ref{VID:lem:bande}. Its degree is bounded by $w+4\le24\log\Lambda+4$, which is below $3\log r=768\log\Lambda$. Lemma~\ref{VID:lem:supp} places its support in $F\le M^6+6r+2r+1\le r^2$. We may therefore apply the lemma to obtain
\[
 \cJ(\Pi_IY)\le A_0^{w+5}\Lambda^{1/24}\nn{V_IY}\le A_0^{w+5}\Lambda^{1/24-1/10}\nn g .
\]

\subsection{Merging after a creation}\label{VID:sec:creation}
The contribution of $P^U$ to the last term of \eqref{VID:eq:dec} is $q\,\Pi_{<r}U^*P^U=\frac{q^2}{-2\ii}\Pi_{<r}U^*G_{[\Lambda,r)}Ug$. The projection on the output depends on the ring, and this is the only obstruction to summing the inner multipliers directly. We remove that projection by subtracting its complement. Since the rings partition $[M,\infty)$, this gives
\begin{equation}\label{VID:eq:anneaux}
 \sum_{k\ge0}\Pi_{<r_k}U^*G_{[\Lambda_k,r_k)}Ug=U^*G_MUg-\sum_{k\ge0}\Pi_{\ge r_k}U^*G_{[\Lambda_k,r_k)}Ug ;
\end{equation}
at fixed Galerkin cutoff all sums are finite. The polynomials have degree at most $w$, so the coefficient identity holds pointwise as an identity of functions.

\emph{The full return.} The first term on the right now has a single threshold. Since $g=Q_{M^6}\Pi_{<M}g$ and the degrees of $g$ are bounded by $24\log M\le M$, Proposition~\ref{VIC:prop:retour} applies with $\kappa=6$ and yields
\[
 \nn{U^*G_MUg}\le C_6(w+3)^4\lg(M)^{c_6}\nn g .
\]
The number of rings has disappeared from this estimate. Only here and in the bounds on the complementary projections below do we use the sign of $1/h$.

\emph{The complementary projections.} We turn high output modulation into high spatial frequency. Each output has the same frequency $n$ as $g$, with $\abs n\le wM^6$, and degree $d\le w$. If its modulation satisfies $\abs{h'}\ge r$, then $2r\le n^2+dF'^2\le w^2M^{12}+wF'^2$. By \eqref{VID:eq:M3} this implies $F'^2\ge r/w$ and hence $F'>R:=\sqrt r/(2w)$. On this support we may therefore write $\Pi_{\ge r}=\Pi_{\ge r}\ind_{F>R}$.

The frequency tail estimate now applies to each of the two terms in $G_{[\Lambda,r)}=G_\Lambda-G_r$. Indeed, \eqref{VID:eq:M3} gives $R\ge16w^2M^{12}$. Applying Proposition~\ref{VIC:prop:queue} twice with $S=M^6$ yields
\[
 \nn{\Pi_{\ge r}U^*G_{[\Lambda,r)}Ug}\le2C(w+3)^4(2M^6+1)^2\frac{\lg(R)}{\sqrt R}\nn g\le C_\star(w+3)^5M^{12}\lg(r)\,r^{-1/4}\nn g\le\Lambda^{-2}\nn g,
\]
where the last inequality follows from \eqref{VID:eq:M2} and the identity $r^{-1/4}=\Lambda^{-64}$. Summing over the rings costs at most $2M^{-2}\nn g$.

\subsection{Merging after a pair change or a merging}\label{VID:sec:autres}
In these two cases we can take absolute values before summing over the modulation bands. We use only that the projection $\Pi_{<r}$ has norm at most one.

\emph{After $H$.} By Lemma~\ref{VID:lem:P}, $\Pi_XP^H$ is supported by $F\le\varrho_X=M^6+2\sqrt X\le4X^6$. The condition $2X+(w+2)^2\varrho_X^2\le X^{14}$ of Proposition~\ref{VIB:prop:local} follows from \eqref{VID:eq:M3}. Hence
\[
 \begin{aligned}\nn{U^*\Pi_XP^H}&\le2^9(w+3)^2\sqrt X\lg(X)^{K_1/2}\cdot C_\star(w+3)^2M^{1/4}X^{-3/4}\nn g\\&=C_\star2^9(w+3)^4\Big(\frac MX\Big)^{1/4}\lg(X)^{K_1/2}\nn g .\end{aligned}
\]
The sum over the bands $X=2^l\Lambda$ of a ring is at most $C(w+3)^4(M/\Lambda)^{1/4}\lg(\Lambda)^{K_1/2}\nn g$, with $C$ depending on $K_1$ and $C_\star$, and the sum over the rings is at most $C(w+3)^4\lg(M)^{K_1/2}\nn g$.

\emph{After $U^*$.} Here the support itself limits the number of bands. The degree of $U^*g$ is at most $w-2$, and $F\le3M^6$ on its support. Consequently $\abs h\le9w^2M^{12}<M^a$. Only the first ring, $k=0$, can contribute, and it contains at most $C\lg(M)$ relevant bands. On each of them Corollary~\ref{VIB:cor:six} and Proposition~\ref{VIB:prop:local} give
\[
 \nn{U^*\Pi_XP^D}\le2^9(w+3)^2\sqrt X\lg(X)^{K_1/2}\cdot C_\star(w+3)^2X^{-1/2}\lg(X)^{1/2}\nn g .
\]
In total, $\sum_X\nn{U^*\Pi_XP^D}\le C(w+3)^4\lg(M)^{(K_1+3)/2}\nn g$.

\subsection{Closing the induction}
Sum \eqref{VID:eq:dec} over the rings. The terms treated in \S\S\ref{VID:sec:creation} and~\ref{VID:sec:autres} have degree at most $w+4$, so we can use \eqref{VID:eq:triv} to estimate their time integrals. Substituting the preceding bounds gives
\begin{align*}
 \frac{\cJ(\Pi_{\ge M}\bB g)}{\nn g}\le{}&\sum_{k\ge0}\Big[C_0^{w+3}\Lambda_k^{-\frac25}+A_0^{w+3}\Lambda_k^{\frac1{32}-\frac25}+C_0^{w+5}\Lambda_k^{-\frac1{10}}+A_0^{w+5}\Lambda_k^{\frac1{24}-\frac1{10}}\Big]\\
 &+C_0^{w+5}\Big[\tfrac{q^2}2C_6(w+3)^4\lg(M)^{c_6}+q^2M^{-2}+C(w+3)^4\lg(M)^{(K_1+3)/2}\Big].
\end{align*}
Every remaining power of $\Lambda_k$ has exponent less than $-1/20$. The sum is easy to control because the lower endpoints grow so rapidly. Indeed, setting $x=M^{-1/20}\le1/2$ gives $\sum_k\Lambda_k^{-1/20}=\sum_{k\ge0}x^{256^k}\le\sum_{k\ge0}x^{k+1}\le2x$. Using also $C_0^{w+5}\le A_0^{w+3}$ and $(K_1+3)/2\le c_6$, we obtain
\[
 \cJ(\Pi_{\ge M}\bB g)\le A_0^{w+1}\nn g\cdot A_0^4\Big[8M^{-1/20}+C_\star(w+3)^4\lg(M)^{c_6+2}\Big]\le A_0^{w+1}M^\alpha\nn g
\]
by \eqref{VID:eq:M4}. This recovers \eqref{VID:eq:PM} with the same constant as in the induction hypothesis. We have proved \eqref{VID:eq:pas} and hence Theorem~\ref{VID:th:rec}.
\begin{remarque}[order of summation]
Estimating the left-hand side of \eqref{VID:eq:anneaux} one ring at a time would produce a sum over $k$ with terms of order $\lg(\Lambda_k)^c$. Such a bound grows with the cutoff $m$. In \eqref{VID:eq:anneaux} we use cancellation across all rings before estimating the full return. The price is a family of complementary projections, for which decay in the spatial frequency $F$ restores summability uniformly in $m$. Every other contribution already gains a power of $\Lambda$.
\end{remarque}

\section{The tail estimate}\label{VID:sec:queue}
Let $e_n\in\cH_1$ be the state of frequency $n$. For $\abs n\le K\le m$, recall the integrated difference of the two drifts from Part~\partref{VI-A},
\[
 I^{m,K}_n(t)=\int_0^t\big[B^m_n(s,v^m(s))-B^K_n(s,v^m(s))\big]\,ds .
\]
\begin{proposition}\label{VID:prop:queue}
For every $\epsilon\in(0,1/4)$, there is $C$, depending on $p$, $T$, $q$ and $\epsilon$, such that, for $K\ge M_*$,
\[
 \sup_{m\ge K}\ \sup_{\abs n\le\sqrt K}\ \sup_{0\le t\le T}\nn{I^{m,K}_n(t)}_{L^p}\le C\,K^{-1/4+\epsilon}.
\]
In particular Theorem~\ref{VIA:th:queue} holds with $\gamma=1/5$ and $K_0=M_*$.
\end{proposition}
\begin{proof}
\emph{The interactions omitted at cutoff $K$.} Recall the definition of $B^K_n$ in Part~\partref{VI-A}, \eqref{VIA:eq:derive}. By Proposition~\ref{VIB:prop:forme}, $\bB e_n=q(Ue_n-2\ii e_n)$. Subtracting the two drifts cancels the diagonal term and gives $B^m_n(s,z)-B^K_n(s,z)=g(s,z)$ with $g=q(1-Q_K)Ue_n$. This is a cubic polynomial with phases. Its states are $(n-a,n-b;n-a-b)$ for $(a,b)\in\cD_m(n)\setminus\cD_K(n)$, each with modulation $h=ab$ and coefficient $\ii q$.

At least one of the three frequencies has modulus greater than $K$. Since $\abs n\le\sqrt K$, this forces $\max(\abs a,\abs b)\ge(K-\sqrt K)/2$. The two differences are nonzero integers, so $\abs h\ge K/4$. We may therefore divide by the modulation. The corrector $f=g/(-2\ii h)$ has coefficients $-q/(2ab)$, and \eqref{VID:eq:prim} gives
\[
 I^{m,K}_n(t)=\cE_t(f)-\int_0^t\big(q\,Uf+q\,Hf-q\,U^*f\big)(s,v^m(s))\,ds .
\]
We decompose the corrector according to its largest frequency. Write $f=\sum_Sf_S$ with $f_S=\ind_{S\le F<2S}f$ for $S=2^lK$, $l\ge0$. On shell $S$ we have $\max(\abs a,\abs b)\ge S/4$. Summing first in the variable with this lower bound and then in the other one gives
\[
 \nn{f_S}^2=\tfrac{q^2}2\sum\frac1{a^2b^2}\le\frac{C\bar q^2}S,\qquad\nn f\le C\bar qK^{-1/2},\qquad\sup_t\nn{\cE_t(f)}_{L^p}\le C_0^4\,C\bar qK^{-1/2}.
\]

\emph{Merging.} The degree-one term can be evaluated before we split into shells. We claim that $U^*f=\ii q(s_m(n)-s_K(n))e_n$. Indeed, the adjoint pairs $-q/(2ab)$ with the conjugate of $\ii$, while the degree-three inner product supplies the factor $2!\,1!$. Subtracting the cutoffs leaves precisely the difference of the two summation domains in Lemma~\ref{VIC:lem:sN}. Since $n^2\le K$ and $m\ge K\ge4$, the lemma together with \eqref{VID:eq:triv} gives
\[
 \abs{s_m(n)-s_K(n)}\le\frac{24}{K},\qquad
 \cJ(qU^*f)\le 24C_0^2\bar q^2 K^{-1}.
\]

\emph{High output modulation.} On shell $S$ put $\beta=\sqrt S$, $r=S^a$, $I=[\beta,r)$ and $Y_S=q(U+H)f_S$. The input $f_S$ has degree three, and on its support $F<2S$ and $\abs h\le9S^2<r$. The term $U^*f_S$ has modulation zero and therefore drops out after projection. Thus $\Pi_{\ge r}\bB f_S=\Pi_{\ge r}Y_S$. Theorem~\ref{VID:th:rec} at threshold $r$ now yields
\[
 \cJ(\Pi_{\ge r}Y_S)\le A_0^4\,S^{1/32}\,C\bar qS^{-1/2}.
\]

\emph{Creation.} The modulations of $f_S$ satisfy $S/4\le\abs h\le9S^2$, so at most $C\lg(S)$ dyadic bands contribute. We apply Corollary~\ref{VIB:cor:six} on each band and then Cauchy--Schwarz in the band index to obtain
\[
 \nn{\Pi_{<\beta}Uf_S}\le C_\rho S^{\frac14+2\rho}\lg(S)^{1/2}\nn{f_S}\le C_\rho\bar qS^{-\frac14+3\rho},\qquad\nn{V_IUf_S}\le C_\rho\bar qS^{-\frac12+3\rho}.
\]

\emph{Redistribution of a pair.} Here the bound in Corollary~\ref{VIB:cor:six} loses too much. We use the explicit coefficients of the corrector. For a cubic state $(x_1,x_2;y)$ of frequency $n$, we have $y=x_1+x_2-n$. Redistribution preserves $x_1+x_2$ and hence also $y$. The coefficient of $T^{\rm p}f_S$ at the output $(a',s'-a';y)$ is therefore a sum of terms $\pm\ii q/(2ab)$ over the pairs $(a,b)$ on the shell satisfying $a+b=k:=n-y$. Its absolute value is at most $\frac q2\sigma_S(k)$, where $\sigma_S(k)=\sum_{a+b=k}1/\abs{ab}$ is restricted to that shell.

To bound this convolution, note first that $\abs k\le3S$. If $\abs k\le S/4$, then $\abs y=\abs{n-k}\le\sqrt K+S/4<S$. Thus one of the two other frequencies must have modulus at least $S$. Since $\abs n\le S/2$, one of $\abs a,\abs b$ is at least $S/2$. The constraint on their sum forces the other to be at least $S/4$. There are $O(S)$ possible pairs, so $\sigma_S(k)\le C/S$. For larger $\abs k$, Lemma~\ref{VIB:lem:conv} gives $\sigma_S(k)\le4\lg(\abs k)/\abs k$. In both cases $\sigma_S(k)\le C\lg(S)/S$.

It remains to count the possible outputs. Their modulation $(a'-n)(s'-a'-n)$ is quadratic in $a'$ with leading coefficient $-1$. Lemma~\ref{VIB:lem:quad} therefore gives
\begin{align*}
 \nn{\Pi_{<\beta}T^{\rm p}f_S}_{\ell^2}^2&\le\sum_{\abs k\le3S}\tfrac{q^2}4\sigma_S(k)^2\cdot8\sqrt\beta\le C\bar q^2\lg(S)^2S^{-3/4},\\
 \nn{V_IT^{\rm p}f_S}_{\ell^2}^2&\le\sum_{\abs k\le3S}\tfrac{q^2}4\sigma_S(k)^2\cdot\frac{39}{\sqrt\beta}\le C\bar q^2\lg(S)^2S^{-5/4}.
\end{align*}
The charge term $-2\ii f_S$ leaves the modulation unchanged. Its lower bound $S/4\ge\beta$ excludes any low output and gives a contribution of at most $C\bar qS^{-1}$ to $\nn{V_IHf_S}$. Combining this with the creation and redistribution estimates gives
\[
 \nn{\Pi_{<\beta}Y_S}\le C_\rho\bar q^2S^{-\frac14+3\rho},\qquad\nn{V_IY_S}\le C_\rho\bar q^2S^{-\frac12+3\rho}.
\]

\emph{Summation over shells.} Since $Y_S$ has degree at most five, \eqref{VID:eq:triv} gives the low-modulation estimate $\cJ(\Pi_{<\beta}Y_S)\le C_0^6C_\rho\bar q^2S^{-1/4+3\rho}$. For the intermediate output $\Pi_IY_S$, Lemma~\ref{VID:lem:supp} gives the support bound $F\le2S+2(r+9S^2)+1\le r^2$. We can therefore apply Lemma~\ref{VID:lem:bande} with $\Lambda=S\ge M_*$ to obtain $\cJ(\Pi_IY_S)\le A_0^6S^{1/24}C_\rho\bar q^2S^{-1/2+3\rho}$.

Returning to the primitive, we have $I^{m,K}_n(t)=\cE_t(f)+\int_0^tqU^*f-\sum_S\int_0^t\big(\Pi_{<\beta}Y_S+\Pi_IY_S+\Pi_{\ge r}Y_S\big)$. The bounds for the three modulation ranges are summable over $S=2^lK$. Taking $\rho=\epsilon/3$ gives the claimed exponent. In particular $\epsilon=1/20$ gives the rate $K^{-1/5}$.
\end{proof}
\begin{remarque}
The dominant term is the low output $\Pi_{<\beta}Uf_S$, evaluated without any further time integration. The boundary term $\cE_t(f)$ has size $K^{-1/2}$.
\end{remarque}

We can now return to the two questions raised in Part~\partref{I}. The first is whether convergence at deterministic times extends to convergence of the paths.\par\nopagebreak[3]
\begin{corollaire}[hypothesis (E)]\label{VID:cor:E}
Hypothesis \textup{(E)} of Part \partref{I} holds: for all $k\in\Z$ and $T<\infty$, there is $C$ such that, for every $m$ and every $a\in(0,1]$, $\E\sup_{s,t\in[-T,T],\,\abs{t-s}\le a}\abs{u^m_k(t)-u^m_k(s)}^2\le Ca^{1/6}$. The conclusions of Theorems~\ref{I:th:traj} and~\ref{I:th:flot}\textup{(iv)} hold for the family of Theorem~\ref{IVQ:th:ST}.
\end{corollaire}
\begin{proof}
By Proposition~\ref{VID:prop:queue}, Theorem~\ref{VIA:th:queue} holds with $\gamma=1/5$. Theorem~\ref{VIA:th:E} and Corollary~\ref{VIA:cor:final} conclude.
\end{proof}

The second question concerns the nonlinear term. We keep the projection rank fixed while passing to the limiting path. The uniform tail estimate then allows us to remove this last projection.\par\nopagebreak[3]
\begin{corollaire}[the nonlinearity of the limit flow]\label{VID:cor:NL}
Let $k\in\Z$ and $T<\infty$, and let $u_k$ and $R_k$ be the continuous processes of Theorem~\ref{I:th:flot}\textup{(iv)}. For $K\ge\abs k$, set
\[
 R^K_k(t)=\int_0^tN^K_k\big(P_Ku(s)\big)\,ds,\qquad P_Ku(s)=\big(u_j(s)\big)_{\abs j\le K},
\]
where $N^K_k$ is the renormalized nonlinearity of rank $K$, defined by equation~\eqref{I:eq:galk}. For every $p\in[2,\infty)$, there is $C$, depending on $p$, $T$, $q$ and $k$, such that, if $K\ge\max(M_*,k^2)$, where $M_*$ is the threshold of Theorem~\ref{VID:th:rec} for these $p$ and $T$,
\[
 \sup_{\abs t\le T}\nn{R_k(t)-R^K_k(t)}_{L^p}\le C\,K^{-1/5}.
\]
In particular, almost surely, for every $t$,
\[
 u_k(t)=g_k+\ii k^2\int_0^tu_k(s)\,ds+\ii q\,R_k(t).
\]
The preceding estimate identifies $R_k(t)$ as the $L^p$ limit of the integrated renormalized nonlinearities of the truncations of the limit solution itself, uniformly for $|t|\le T$.
\end{corollaire}
\begin{proof}
\emph{Positive times.} Fix $p$ and $K\ge\max(M_*,k^2)$, so that $\abs k\le\sqrt K$. For $m\ge K$ write $R^m_k(t)=\int_0^tN^m_k(u^m(s))\,ds$. We first compare the nonlinearities at the two cutoffs along the same Galerkin trajectory. For $u=P_Ku$ we have $N^K_k(u)=\sum'u_{k_1}\overline{u_{k_2}}u_{k_3}-\abs{u_k}^2u_k$, where the primed sum is over $k_1-k_2+k_3=k$ with $\abs{k_i}\le K$ and $k_2\notin\{k_1,k_3\}$ (proof of Lemma~\ref{VIA:lem:profil}). Substituting $u_j=e^{\ii j^2s}v_j$ for $\abs j\le K$ gives $\ii q\,N^K_k(P_Ku)=e^{\ii k^2s}B^K_k(s,v)$ by the phase calculation in that proof. The same identity holds at cutoff $m$.

Apply both identities to $u^m(s)$ and its profile $v^m(s)$. Their difference involves the derivative of the primitive $I^{m,K}_k$ of Part~\partref{VI-A}. Since this primitive is $C^1$, we can integrate by parts to place the derivative on the linear phase,
\begin{align*}
 R^m_k(t)-\int_0^tN^K_k\big(P_Ku^m(s)\big)\,ds&=\frac1{\ii q}\int_0^te^{\ii k^2s}\,\partial_sI^{m,K}_k(s)\,ds\\
 &=\frac1{\ii q}\Big[e^{\ii k^2t}I^{m,K}_k(t)-\ii k^2\int_0^te^{\ii k^2s}I^{m,K}_k(s)\,ds\Big].
\end{align*}
Proposition~\ref{VID:prop:queue} bounds the $L^p$ norm of the right-hand side by $C_1(1+k^2T)q^{-1}K^{-1/5}$ uniformly in $m\ge K$ and $t\in[0,T]$.

\emph{Passage to the limiting trajectory.} We keep the smaller cutoff fixed and let $m$ tend to infinity. By Theorem~\ref{I:th:flot}\textup{(iv)}, $R^m_k(t)\to R_k(t)$ in $L^2$ and $u^m_j\to u_j$ in $L^2(\Omega;C([-T,T]))$ for each $j$. For fixed $s$, both $u^m_j(s)$ and $u_j(s)$ are standard complex Gaussians by Lemma~\ref{I:lem:flot}(ii) and Theorem~\ref{I:th:flot}(i). We use their fourth moments to control the two unchanged factors in each difference of cubic monomials. Since $N^K_k$ involves only the $2K+1$ coordinates of $P_K$, Hölder's inequality gives
\[
 \E\big|N^K_k\big(P_Ku^m(s)\big)-N^K_k\big(P_Ku(s)\big)\big|\le C_K\sum_{\abs j\le K}\nn{u^m_j(s)-u_j(s)}_{L^2},
\]
uniformly in $s$. Integrating gives $\int_0^tN^K_k(P_Ku^m(s))\,ds\to R^K_k(t)$ in $L^1$, where $R^K_k(t)$ is an ordinary pathwise Riemann integral. The left-hand side of the comparison thus converges to $R_k(t)-R^K_k(t)$ in $L^1$. For each fixed time we may pass to an almost surely convergent subsequence. Fatou's lemma preserves the uniform bound and gives $\nn{R_k(t)-R^K_k(t)}_{L^p}\le C_1(1+k^2T)q^{-1}K^{-1/5}$ for $t\in[0,T]$.

\emph{Negative times.} The transformation $g\mapsto\tilde g$ defined by $\tilde g_j=\bar g_{-j}$ preserves $\mu$. Since $P_m$ commutes with complex conjugation, the Galerkin equation~\eqref{I:eq:gal} is invariant under $u(t,x)\mapsto\overline{u(-t,x)}$. Uniqueness at finite cutoff gives $u^m_j(-t;g)=\overline{u^m_{-j}(t;\tilde g)}$ for all $j$ and $t$. Passing to the limit gives $u_j(-t;g)=\overline{u_{-j}(t;\tilde g)}$ almost surely.

For the nonlinearity we have $N^K_k(w)=\overline{N^K_{-k}(\tilde w)}$, where $\tilde w_j=\bar w_{-j}$. Reversing the integration interval therefore gives $R_k(-t;g)=-\overline{R_{-k}(t;\tilde g)}$ and $R^K_k(-t;g)=-\overline{R^K_{-k}(t;\tilde g)}$. The estimate on $[-T,0]$ follows from the estimate on $[0,T]$ at mode $-k$.

Substituting this limit into the integral equation~\eqref{I:eq:int} proves the last assertion.
\end{proof}

\section{Remarks}
\begin{remarque}[size of $M_*$]\label{VID:rem:taille}
Condition \eqref{VID:eq:M4} requires $\lg(M)^{c_6+6}\lesssim M^{1/8192}$ with $c_6\simeq2^{299}$, that is $\log M\gtrsim8192\cdot2^{299}\log\log M$: $\log M_*$ is of the order of $10^{96}$. With Shiu's theorem \cite{Shi80} in place of the short-interval lemma, the exponent of the logarithm would become a small integer $c$, and $\log M_*$ would be of the order of $8192\,c\log(8192\,c)$. In both cases, Theorem~\ref{VID:th:rec} and Proposition~\ref{VID:prop:queue} are asymptotic.
\end{remarque}

\section{Conclusion of the proof}
Table~\ref{tab:tail} traces the tail estimate back to the generator and records its two applications. The threshold $M_*$ is uniform in the Galerkin cutoff. Its size is discussed in Remark~\ref{VID:rem:taille}.
\begin{center}\small
\tableheading{tail}{The tail estimate and its two applications}
\begin{tabular}{@{}>{\raggedright}p{.23\textwidth}>{\raggedright}p{.34\textwidth}>{\raggedright\arraybackslash}p{.36\textwidth}@{}}
\toprule
Part & Input & Conclusion\\
\midrule
\partref{VI-B} & Generator blocks from \partref{III-A}, hypercontractivity and divisor bounds & Integration along the flow and estimates between bands\\[4pt]
Proposition~\ref{VIC:prop:retour} & Sum over the high modulations before taking the norm & Control of the signed return to low modulation\\[4pt]
Proposition~\ref{VID:prop:queue} & Descending induction of Theorem~\ref{VID:th:rec} & Integrated tail of order $K^{-1/4+\epsilon}$\\[4pt]
Theorem~\ref{VIA:th:E} & Tail with $\gamma=1/5$, stationarity and hypercontractivity & Modulus of continuity in Corollary~\ref{VID:cor:E}\\[4pt]
Corollary~\ref{VID:cor:NL} & Same tail estimate and convergence of the paths & Recovery of $R_k$ from $P_Ku$\\
\bottomrule
\end{tabular}
\end{center}
\medskip\noindent\textbf{Returning to the Main Theorem.}
Part~\partref{V-F} recovered the individual Fourier modes from the spectral data. At that stage, Theorems~\ref{I:th:conv} and~\ref{I:th:flot}(i)--(iii) gave the limiting flow, its invariant law and its action on the spectral coordinates. The estimate of Corollary~\ref{VID:cor:E} now controls the oscillations of the Galerkin paths between successive points of any time grid. This completes the passage to continuous trajectories and, through the integrated Galerkin equation, gives the process $R_k$.

\smallskip
There is a final distinction between the last two assertions of the Main Theorem. In (iv) the path and the polynomial giving its drift carry the same cutoff. In (v) we evaluate the truncated polynomial on a projection of the limiting path. Corollary~\ref{VID:cor:NL} identifies the two limits by an estimate uniform in the larger cutoff. Thus the integrated drift can be recovered from the limiting trajectory alone.

\endgroup

\clearpage
\begingroup
\thispagestyle{plain}\markboth{INDEX OF HYPOTHESES AND NOTATION}{\titrecourant}
\phantomsection\label{index:notation}\addcontentsline{toc}{groupe}{\protect\tocnum{}Index of hypotheses and notation}
\hypersetup{bookmarksdepth=0}
\section*{Index of hypotheses and notation}
\hypersetup{bookmarksdepth=1}
\noindent The first table lists the lettered hypotheses and lists of properties, with the place where each is stated. The second lists the notation that is used in more than one part. Notation introduced and used within a single part is not repeated here. For the five parameters $m$, $w$, $L$, $R$, $K$, see the table on page~\pageref{intro:symbols}.

\begin{center}\small
\begin{tabular}{@{}>{\raggedright}p{.17\textwidth}>{\raggedright}p{.55\textwidth}>{\raggedright\arraybackslash}p{.22\textwidth}@{}}
\toprule
Label & Content & Stated in\\
\midrule
(S), (T), (C), (E) & Coordinates, asymptotic transport, completeness, equicontinuity: the four hypotheses to which Part~\partref{I} reduces the Main Theorem & \partref{I}, p.~\pageref{idx:S}\\[3pt]
(R1)--(R4) & Conditions on the chaos coefficients of an observable under which Theorem~\ref{IIIB:th:critere} provides an asymptotic derivative & \partref{III-B}, p.~\pageref{idx:R}\\[3pt]
(F1)--(F6) & Formulas for the blocks of the Galerkin generator and bounds on its graph ball, recalled from Part~\partref{III-A} & \partref{III-B}, p.~\pageref{idx:F}\\[3pt]
(FH1)--(FH3) & Existence, stability and Davie's characterization for rough differential equations & \partref{IV-C}, p.~\pageref{idx:FH}\\[3pt]
(G1)--(G6) & Spectral theory of smooth potentials, quoted from Grébert and Kappeler & \partref{IV-N}, p.~\pageref{idx:G}\\[3pt]
(K1)--(K5) & Birkhoff coordinates and Poisson brackets for smooth potentials, quoted from Grébert and Kappeler & \partref{IV-O}, p.~\pageref{idx:K}\\[3pt]
(F) & Convergence in $L^8(\mu)$ of the frequencies of the filtered potentials & \partref{IV-P}, p.~\pageref{idx:Fhyp}\\[3pt]
(P1)--(P4) & Properties of the equivariant version of the transfer matrix & \partref{V-C}, p.~\pageref{idx:P}\\[3pt]
(H0) & Relation between differences of spectral phases and the divisor & Theorem~\ref{VD:th:H0}\\[3pt]
$\mathsf P(M)$ & Assertion proved by descending induction on the modulation & \eqref{VID:eq:PM}\\
\bottomrule
\end{tabular}
\end{center}
\begin{center}\small
\begin{tabular}{@{}>{\raggedright}p{.24\textwidth}>{\raggedright}p{.48\textwidth}>{\raggedright\arraybackslash}p{.22\textwidth}@{}}
\toprule
Notation & Meaning & Introduced in\\
\midrule
$g=(g_k)_{k\in\mathbb Z}$, $\mu$ & Complex white noise and its law on $\mathbb C^{\mathbb Z}$ & \partref{I}, \S\ref{I:sec:noise}\\[3pt]
$P_m$, $\Phi_m(t)$, $U_m(t)$, $u^m_k$ & Fourier projection, Galerkin flow of rank $m$, its composition group, modes of the Galerkin solution & \partref{I}, \S1\\[3pt]
asymptotic derivative & An observable $G$ with $U_m(t)Y-Y-\int_0^tU_m(s)G\,ds\to0$ in $L^2(\mu)$, uniformly on compact time intervals & Definition~\ref{I:def:da}\\[3pt]
$I_a$, $Z_j$, $\Lambda_j$ & Spectral observables and frequencies of hypothesis (S) & \partref{I}, p.~\pageref{idx:S}\\[3pt]
$b$ & Coupling of the Zakharov--Shabat system, $b^2=2\pi^2q$ & \partref{II-A}, \partref{III-C}\\[3pt]
$F(x,\lambda)$, $T(\lambda)$, $\Delta(\lambda)$ & Transfer matrix, its value over one period, discriminant & \partref{II-A}, \partref{II-C}\\[3pt]
$D(\lambda,\gamma)$, $D^\pm$, $\vartheta$ & Rotation, extreme rotations, rotation of the Dirichlet line & Theorem~\ref{IIC:th:rotation}\\[3pt]
$\lambda_j^\pm$, $G_j$, $\mu_j$, $\rho_j$ & Edges of the gap of rank $j$, the gap, its Dirichlet value and the multiplier there & Theorem~\ref{IIC:th:lacunes}\\[3pt]
$t_j$, $\varrho_j$, $l_j$ & Center and squared half-diameter of $G_j$, and $\log|\rho_j|$ & \partref{II-C}, p.~\pageref{idx:data}\\[3pt]
degree, bidegree, charge, modulation & Invariants of a Wick monomial or of a list of indices & \partref{III-A}, \partref{III-B}\\[3pt]
$A_m$, $\mathcal L^{+}$, $\mathcal L^{0}$, $\mathcal L^{-}$ & Generator of the Galerkin group on Fock space; its splitting, scattering and fusion blocks & \partref{III-A}\\[3pt]
contacts & Symmetric averages prescribing the values of a kernel on diagonals & \partref{III-B}, \S\ref{IIIB:sec:setting}\\[3pt]
$c(w)$ & Area correction of the rough path lift of a filtered noise & \partref{IV-B}, \S\ref{idx:area}\\[3pt]
$W_L$ & Window of ranks $|i|\le L$ & \partref{IV-A}\\[3pt]
$w$, $\mathfrak W$, $\mathfrak W^*$, $u_w$ & Even filters, with $w\equiv1$ for white noise; filtered noise & \partref{IV-J}, \S\ref{IVM:sec:filters}\\[3pt]
class $\mathfrak J_i$, envelope, jet & Functionals with kernels and their bounds & Definition~\ref{IVF:def:J}, \partref{IV-G}\\[3pt]
$\Lambda_j(v)$, $\Lambda_j^\infty$ & Spectral frequency of a potential; its limit for white noise. The Galerkin frequency is $\Lambda_j=\Lambda_j^\infty+2\pi^2q^2/3$ & Definition~\ref{IVO:def:freq}, Theorem~\ref{IVP:th:R4}\\[3pt]
signed divisor & Dirichlet points together with the choice of a multiplier at each & \partref{V-A}, \partref{V-E}\\[3pt]
$\Omega_E$ & Set of full measure on which the reconstruction holds & Theorem~\ref{VE:th:E}\\[3pt]
$B^K_k$, $R^K_k$ & Truncated drift and integrated nonlinearity of rank $K$ & \partref{VI-A}, Corollary~\ref{VID:cor:NL}\\[3pt]
$U$, $H$, $U^*$ & Creation, pair change and merging blocks acting on oscillatory polynomials & \partref{VI-B}\\[3pt]
rings, $M_*$ & Ranges of modulation $[\Lambda_k,\Lambda_{k+1})$ and threshold of the descent & \partref{VI-D}, \S\ref{VID:sec:descente}\\
\bottomrule
\end{tabular}
\end{center}
\endgroup
\clearpage
\linespread{1}\selectfont
\setlength{\parskip}{0pt}\setlength{\parindent}{1em}
\thispagestyle{plain}\markboth{STATEMENTS AND DECLARATIONS}{\titrecourant}
\phantomsection\addcontentsline{toc}{groupe}{\protect\tocnum{}Statements and Declarations}
\hypersetup{bookmarksdepth=0}
\section*{Statements and Declarations}
\subsection*{Funding}
I benefited from Anthropic's \emph{Claude for scientists} program and OpenAI's \emph{ChatGPT for Academic Researchers} program.
\subsection*{Competing interests}
The author has no competing interests to declare that are relevant to the content of this article.
\subsection*{Data and code availability}
This article has no associated data or code.
\subsection*{Use of artificial intelligence}
In carrying out this project, I received assistance from several AI models provided by OpenAI and Anthropic. I take full responsibility for the results.
\bigskip
\markboth{REFERENCES}{\titrecourant}
\phantomsection\addcontentsline{toc}{groupe}{\protect\tocnum{}References}


\begin{thebibliography}{99}\small\setlength{\itemsep}{5pt plus 1pt}\interlinepenalty=10000
\bibitem{Bil95} Billingsley, P.: \emph{Probability and measure}, 3rd ed., Wiley Series in Probability and Mathematical Statistics, Wiley, New York (1995).
\bibitem{Boa54} Boas, R.P.: \emph{Entire functions}, Pure and Applied Mathematics 5, Academic Press, New York (1954).
\bibitem{Bor75} Borell, C.: The Brunn--Minkowski inequality in Gauss space, \emph{Invent. Math.} \textbf{30}, 207--216 (1975). \doilink{10.1007/BF01425510}
\bibitem{Bou94} Bourgain, J.: Periodic nonlinear Schrödinger equation and invariant measures, \emph{Comm. Math. Phys.} \textbf{166}, 1--26 (1994). \doilink{10.1007/BF02099299}
\bibitem{CM99} Cambronero, S., McKean, H.P.: The ground state eigenvalue of Hill's equation with white noise potential, \emph{Comm. Pure Appl. Math.} \textbf{52}, 1277--1294 (1999). \doilink{10.1002/(SICI)1097-0312(199910)52:10<1277::AID-CPA5>3.0.CO;2-L}
\bibitem{CCT03} Christ, M., Colliander, J., Tao, T.: Asymptotics, frequency modulation, and low regularity ill-posedness for canonical defocusing equations, \emph{Amer. J. Math.} \textbf{125}, 1235--1293 (2003). \doilink{10.1353/ajm.2003.0040}
\bibitem{CO12} Colliander, J., Oh, T.: Almost sure well-posedness of the cubic nonlinear Schrödinger equation below $L^2(\mathbb T)$, \emph{Duke Math. J.} \textbf{161}, 367--414 (2012). \doilink{10.1215/00127094-1507400}
\bibitem{Dav08} Davie, A.M.: Differential equations driven by rough paths: an approach via discrete approximation, \emph{Appl. Math. Res. Express. AMRX} \textbf{2008}, abm009 (2008). \doilink{10.1093/amrx/abm009}
\bibitem{dB61} de~Branges, L.: Some Hilbert spaces of entire functions.~II, \emph{Trans. Amer. Math. Soc.} \textbf{99}, 118--152 (1961). \doilink{10.1090/S0002-9947-1961-0133456-2}
\bibitem{dB68} de~Branges, L.: \emph{Hilbert spaces of entire functions}, Prentice-Hall, Englewood Cliffs, N.J. (1968).
\bibitem{DNY22} Deng, Y., Nahmod, A.R., Yue, H.: Random tensors, propagation of randomness, and nonlinear dispersive equations, \emph{Invent. Math.} \textbf{228}, 539--686 (2022). \doilink{10.1007/s00222-021-01084-8}
\bibitem{DNY24} Deng, Y., Nahmod, A.R., Yue, H.: Invariant Gibbs measures and global strong solutions for nonlinear Schrödinger equations in dimension two, \emph{Ann. of Math.} (2) \textbf{200}, 399--486 (2024). \doilink{10.4007/annals.2024.200.2.1}
\bibitem{DM05} Djakov, P., Mityagin, B.: Instability zones of a periodic 1D Dirac operator and smoothness of its potential, \emph{Comm. Math. Phys.} \textbf{259}, 139--183 (2005). \emph{Note:} the statement numbers quoted in Part \partref{IV-O} are those of the 2004 preprint. \doilink{10.1007/s00220-005-1347-0}
\bibitem{DM06} Djakov, P., Mityagin, B.: Instability zones of periodic 1-dimensional Schrödinger and Dirac operators, \emph{Uspekhi Mat. Nauk} \textbf{61}, no.~4, 77--182 (2006); English transl. \emph{Russian Math. Surveys} \textbf{61}, 663--766 (2006). \doilink{10.1070/RM2006v061n04ABEH004343}
\bibitem{EKT18} Eckhardt, J., Kostenko, A., Teschl, G.: Spectral asymptotics for canonical systems, \emph{J. reine angew. Math.} \textbf{736}, 285--315 (2018); \href{https://arxiv.org/abs/1412.0277}{arXiv:1412.0277}. \doilink{10.1515/crelle-2015-0034}
\bibitem{FOW20} Forlano, J., Oh, T., Wang, Y.: Stochastic nonlinear Schrödinger equation with almost space-time white noise, \emph{J. Aust. Math. Soc.} \textbf{109}, 44--67 (2020). \doilink{10.1017/S1446788719000156}
\bibitem{FH20} Friz, P.K., Hairer, M.: \emph{A course on rough paths. With an introduction to regularity structures}, Universitext, Springer, Cham, 2nd ed., 2020 (1st ed. 2014). Statement numbers refer to the second edition. \doilink{10.1007/978-3-030-41556-3}
\bibitem{GG93} Grébert, B., Guillot, J.-C.: Gaps of one dimensional periodic AKNS systems, \emph{Forum Math.} \textbf{5}, 459--504 (1993). \doilink{10.1515/form.1993.5.459}
\bibitem{GK03} Grébert, B., Kappeler, T.: Density of finite gap potentials for the Zakharov--Shabat system, \emph{Asymptot. Anal.} \textbf{33}, 1--8 (2003). \doilink{10.3233/ASY-2003-534}
\bibitem{GK14} Grébert, B., Kappeler, T.: \emph{The defocusing NLS equation and its normal form}, EMS Series of Lectures in Mathematics, European Mathematical Society, Zürich (2014). \doilink{10.4171/131}
\bibitem{GO18} Guo, Z., Oh, T.: Non-existence of solutions for the periodic cubic NLS below $L^2$, \emph{Int. Math. Res. Not. IMRN} \textbf{2018}, no.~6, 1656--1729. \doilink{10.1093/imrn/rnw271}
\bibitem{HW08} Hardy, G.H., Wright, E.M.: \emph{An introduction to the theory of numbers}, 6th ed., revised by D.~R.~Heath-Brown and J.~H.~Silverman, Oxford University Press, Oxford (2008). \doilink{10.1093/oso/9780199219858.001.0001}
\bibitem{Jan97} Janson, S.: \emph{Gaussian Hilbert spaces}, Cambridge Tracts in Mathematics 129, Cambridge University Press, Cambridge (1997). \doilink{10.1017/CBO9780511526169}
\bibitem{KSchT16} Kappeler, T., Schaad, B., Topalov, P.: Semi-linearity of the non-linear Fourier transform of the defocusing NLS equation, \emph{Int. Math. Res. Not. IMRN} \textbf{2016}, no.~23, 7212--7229; \href{https://arxiv.org/abs/1505.04455}{arXiv:1505.04455}. \emph{Note:} the statement number quoted in Part \partref{IV-O} is that of the arXiv version. \doilink{10.1093/imrn/rnv397}
\bibitem{KST09} Kappeler, T., Serier, F., Topalov, P.: On the characterization of the smoothness of skew-adjoint potentials in periodic Dirac operators, \emph{J. Funct. Anal.} \textbf{256}, 2069--2112 (2009). \doilink{10.1016/j.jfa.2009.01.027}
\bibitem{KT06} Kappeler, T., Topalov, P.: Global wellposedness of KdV in $H^{-1}(\mathbb T,\mathbb R)$, \emph{Duke Math. J.} \textbf{135}, 327--360 (2006). \doilink{10.1215/S0012-7094-06-13524-X}
\bibitem{Kec95} Kechris, A.S.: \emph{Classical descriptive set theory}, Graduate Texts in Mathematics 156, Springer, New York (1995). \doilink{10.1007/978-1-4612-4190-4}
\bibitem{KMV20} Killip, R., Murphy, J., Vişan, M.: Invariance of white noise for KdV on the line, \emph{Invent. Math.} \textbf{222}, 203--282 (2020). \doilink{10.1007/s00222-020-00964-9}
\bibitem{Koo88} Koosis, P.: \emph{The logarithmic integral I}, Cambridge Studies in Advanced Mathematics 12, Cambridge University Press, Cambridge (1988). \doilink{10.1017/CBO9780511566196}
\bibitem{Lev96} Levin, B.Ya.: \emph{Lectures on entire functions}, Translations of Mathematical Monographs 150, American Mathematical Society, Providence, RI (1996).
\bibitem{Lyo98} Lyons, T.J.: Differential equations driven by rough signals, \emph{Rev. Mat. Iberoamericana} \textbf{14}, 215--310 (1998). \doilink{10.4171/RMI/240}
\bibitem{MP10} Mörters, P., Peres, Y.: \emph{Brownian motion}, Cambridge Series in Statistical and Probabilistic Mathematics 30, Cambridge University Press, Cambridge (2010). \doilink{10.1017/CBO9780511750489}
\bibitem{Nel73} Nelson, E.: The free Markoff field, \emph{J. Funct. Anal.} \textbf{12}, 211--227 (1973). \doilink{10.1016/0022-1236(73)90025-6}
\bibitem{Oh09} Oh, T.: Invariance of the white noise for KdV, \emph{Comm. Math. Phys.} \textbf{292}, 217--236 (2009). \doilink{10.1007/s00220-009-0856-7}
\bibitem{Oh10} Oh, T.: White noise for KdV and mKdV on the circle, \emph{RIMS Kôkyûroku Bessatsu} \textbf{B18}, 99--124 (2010).
\bibitem{OQ16} Oh, T., Quastel, J.: On the Cameron--Martin theorem and almost-sure global existence, \emph{Proc. Edinb. Math. Soc.} (2) \textbf{59}, 483--501 (2016).
\bibitem{OQV12} Oh, T., Quastel, J., Valkó, B.: Interpolation of Gibbs measures with white noise for Hamiltonian PDE, \emph{J. Math. Pures Appl.} (9) \textbf{97}, 391--410 (2012). \doilink{10.1016/j.matpur.2011.11.003}
\bibitem{OS12} Oh, T., Sulem, C.: On the one-dimensional cubic nonlinear Schrödinger equation below $L^2$, \emph{Kyoto J. Math.} \textbf{52}, 99--115 (2012). \doilink{10.1215/21562261-1503772}
\bibitem{OTW20} Oh, T., Tzvetkov, N., Wang, Y.: Solving the 4NLS with white noise initial data, \emph{Forum Math. Sigma} \textbf{8}, Paper No.~e48 (2020). \doilink{10.1017/fms.2020.51}
\bibitem{OW21} Oh, T., Wang, Y.: Normal form approach to the one-dimensional periodic cubic nonlinear Schrödinger equation in almost critical Fourier--Lebesgue spaces, \emph{J. Anal. Math.} \textbf{143}, 723--762 (2021). \doilink{10.1007/s11854-021-0168-1}
\bibitem{QV08} Quastel, J., Valkó, B.: KdV preserves white noise, \emph{Comm. Math. Phys.} \textbf{277}, 707--714 (2008). \doilink{10.1007/s00220-007-0372-6}
\bibitem{Ran95} Ransford, T.: \emph{Potential theory in the complex plane}, London Mathematical Society Student Texts 28, Cambridge University Press, Cambridge (1995). \doilink{10.1017/CBO9780511623776}
\bibitem{RY99} Revuz, D., Yor, M.: \emph{Continuous martingales and Brownian motion}, 3rd ed., Grundlehren der mathematischen Wissenschaften 293, Springer, Berlin (1999). \doilink{10.1007/978-3-662-06400-9}
\bibitem{Shi80} Shiu, P.: A Brun--Titchmarsh theorem for multiplicative functions, \emph{J. reine angew. Math.} \textbf{313}, 161--170 (1980). \doilink{10.1515/crll.1980.313.161}
\bibitem{ST74} Sudakov, V.N., Tsirel'son, B.S.: Extremal properties of half-spaces for spherically invariant measures, \emph{Zap. Nauchn. Sem. LOMI} \textbf{41}, 14--24 (1974); English transl. \emph{J. Soviet Math.} \textbf{9}, 9--18 (1978). \doilink{10.1007/BF01086099}
\bibitem{Tes14} Teschl, G.: \emph{Mathematical methods in quantum mechanics. With applications to Schrödinger operators}, 2nd ed., Graduate Studies in Mathematics 157, American Mathematical Society, Providence, RI (2014). \doilink{10.1090/gsm/157}
\bibitem{Win95} Winkler, H.: The inverse spectral problem for canonical systems, \emph{Integral Equations Operator Theory} \textbf{22}, 360--374 (1995). \doilink{10.1007/BF01378784}
\bibitem{ZS72} Zakharov, V.E., Shabat, A.B.: Exact theory of two-dimensional self-focusing and one-dimensional self-modulation of waves in nonlinear media, \emph{Soviet Physics JETP} \textbf{34}, 62--69 (1972); translated from \emph{Zh. \`Eksper. Teoret. Fiz.} \textbf{61}, 118--134 (1971).
\end{thebibliography}
\end{document}